\pdfoutput=1
\documentclass[12pt,a4paper,dvipsnames]{amsart}

\usepackage{Mang2026a}

\title{An absolute construction of $\mathbb{N}$-graded algebras}
\author{Alexander Mang}
\address{Saarland University, Mathematics Department, Saarbrücken, Germany,
  \href{mailto:mang@math.uni-saarland.de}{mang@math.uni-saarland.de}}
\email{\href{mailto:alex@alexandermang.net}{alex@alexandermang.net}}
\urladdr{\href{https://alexandermang.net}{https://alexandermang.net}}
\date{\today} 

\newcommand{\frpolys}[2]{#1\langle #2 \rangle}

\newcommand{\clpolys}[2]{#1[#2]}

\newcommand{\Ssymgrp}[1]{S_{#1}}

\newcommand{\frmonoid}[1]{\langle #1\rangle}
\newcommand{\clmonoid}[1]{[#1]}

\newcommand{\themod}{w}
\newcommand{\themodI}[1]{\themod_{#1}}

\newcommand{\Glength}{\ell}
\newcommand{\GlengthI}[1]{\Glength_{#1}}  
\newcommand{\Gquotient}{q}
\newcommand{\Gremainder}{r}

\newcommand{\GremainderI}[1]{\Gremainder_{#1}}
\newcommand{\GquotientI}[1]{\Gquotient_{#1}}

\newcommand{\Glayer}{\mu}
\newcommand{\Glayeralt}{\Glayer'}
\newcommand{\GlayerI}[1]{\Glayer_{#1}}

\newcommand{\GsliceI}[1]{\Gslice_{#1}}

    \newcommand{\Gpos}{k}
    \newcommand{\GposI}[1]{\Gpos_{#1}}

    \newcommand{\Gperm}{\sigma}
    \newcommand{\GpermX}[1]{\Gperm(#1)}    
\newcommand{\Gperminv}{\Gperm\SinverseP}
\newcommand{\GperminvX}[1]{\Gperminv(#1)}
\newcommand{\Gpermalt}{\Gperm'}

    \newcommand{\GpermI}[1]{\Gperm_{#1}}
    \newcommand{\GpermIX}[2]{\Gperm_{#1}(#2)}

  \newcommand{\thefield}{K}
  \newcommand{\theindexset}{I}
  \newcommand{\anyind}{i}
  \newcommand{\anyindX}[1]{\anyind_{#1}}

  \newcommand{\theunknown}[1]{x_{#1}}
  \newcommand{\theunknownsasaset}{\{\theunknown{\anyind}\}_{\anyind\in\theindexset}}
  
  \newcommand{\indexorder}{\mathord{\leq_{\theindexset}}}

\newcommand{\theorder}{\mathord{\leq}}

\newcommand{\theorderstrX}{<}

\newcommand{\Gdegquotient}{q}
\newcommand{\Gdegremainder}{r}

\newcommand{\Gslice}{\nu}
  \newcommand{\Gind}{j}

  \newcommand{\GindIX}[2]{\Gind^{(#1)}_{#2}}

  \newcommand{\Gposalt}{\Gpos'}
  \newcommand{\Glengthalt}{\Glength'}
  \newcommand{\GlengthaltI}[1]{\Glength'_{#1}}  
  \newcommand{\anyindalt}{\anyind'}

  \newcommand{\Gcounter}{t}

\newcommand{\Gnumber}{m}

\newcommand{\Gcounteralt}{\Gcounter'}

\newcommand{\Scardof}[1]{|#1|}

    \newcommand{\Tcg}{\SYnumbers{\themod}}
    \newcommand{\Tslice}{\mathscr{q}}
    
    \newcommand{\TsliceOX}[2]{\Tslice(#1,#2)}
    \newcommand{\TsliceX}[1]{\Tslice(#1,\themod)}
    \newcommand{\Tlayer}{\mathscr{r}}
    \newcommand{\TlayerO}[1]{\Tlayer(\Sargph,#1)}
    \newcommand{\TlayerOX}[2]{\Tlayer(#1,#2)}
    \newcommand{\TlayerX}[1]{\Tlayer(#1,\themod)}

  \newcommand{\Punshuffle}[2]{\mathrm{sh}_{#1,#2}}
  \newcommand{\PunshuffleX}[3]{\Punshuffle{#1}{#2}(#3)}
  \newcommand{\Pcycle}[2]{\mathrm{cy}_{#1,#2}}
  \newcommand{\PcycleX}[3]{\Pcycle{#1}{#2}(#3)}
  \newcommand{\SbraidingM}[2]{\Sbraiding_{#1}(#2)}
  \newcommand{\Spermblocking}[1]{\Phi_{#1}}      
  \newcommand{\SpermblockingX}[2]{\Spermblocking{#1}(#2)}
  \newcommand{\SpermblockingXX}[3]{\Spermblocking{#1}(#2)(#3)}        
    \newcommand{\Tsummer}{\mathscr{s}}
    \newcommand{\TsummerO}[1]{\Tsummer_{#1}}
    \newcommand{\TsummerOX}[2]{\Tsummer_{#1}(#2)}
    \newcommand{\Tblock}{\mathscr{q}}
    
    \newcommand{\TblockOX}[2]{\Tblock_{#1}(#2)}
    \newcommand{\Tplace}{\mathscr{r}}
    
    \newcommand{\TplaceOX}[2]{\Tplace_{#1}(#2)}

    \newcommand{\Tenlarger}{\mathfrak{p}}
    \newcommand{\TenlargerOC}[2]{\Tenlarger_{#1,#2}}
    \newcommand{\TenlargerOCX}[3]{(\TenlargerOC{#1}{#2})_{#3}}
    \newcommand{\TenlargerOCXD}[4]{((\TenlargerOC{#1}{#2})_{#3})_{#4}}

    \newcommand{\Tmodassoc}{\mathfrak{a}}
    \newcommand{\TmodassocC}[1]{\Tmodassoc_{#1}}
    \newcommand{\TmodassocCO}[3]{\Tmodassoc_{#1,#2,#3}}
    \newcommand{\TmodassocCOX}[4]{(\Tmodassoc_{#1,#2,#3})_{#4}}
    \newcommand{\TmodassocCOXD}[5]{((\Tmodassoc_{#1,#2,#3})_{#4})_{#5}}
    \newcommand{\Tnaturalizer}{\mathfrak{n}}
    \newcommand{\TnaturalizerC}[1]{\Tnaturalizer_{#1}}
    \newcommand{\TnaturalizerCO}[2]{\Tnaturalizer_{#1,#2}}
    \newcommand{\TnaturalizerCOX}[3]{(\Tnaturalizer_{#1,#2})_{#3}}
    \newcommand{\TnaturalizerCOXD}[4]{((\Tnaturalizer_{#1,#2})_{#3})_{#4}}

  \newcommand{\Senrcat}[1]{\mathbf{Cat}_{#1}}

\newcommand{\inclusionfunctorC}[2]{\mathbf{i}_{#1,#2}}
\newcommand{\freemonoidfunctor}{\mathbf{m}}
\newcommand{\freemonoidfunctorC}[1]{\freemonoidfunctor_{#1}}
\newcommand{\freemonoidfunctorCX}[2]{\freemonoidfunctor_{#1}(#2)}
  \newcommand{\forgetter}{\mathbf{o}}
  \newcommand{\forgetterC}[1]{\forgetter_{#1}}
  \newcommand{\forgetterCX}[2]{\forgetter_{#1}(#2)}
  \newcommand{\Sterminalmoncat}{\mathbf{I}}
  \newcommand{\freemonoidcounit}{\mathbf{c}}
\newcommand{\freemonoidcounitC}[1]{\freemonoidcounit_{#1}}
\newcommand{\freemonoidcounitCX}[2]{(\freemonoidcounitC{#1})_{#2}}
\newcommand{\freemonoidunit}{\mathbf{n}}
\newcommand{\freemonoidunitC}[1]{\freemonoidunit_{#1}}
\newcommand{\freemonoidunitCX}[2]{(\freemonoidunitC{#1})_{#2}}
  \newcommand{\freemonoidcoproj}{\beta}
  \newcommand{\freemonoidcoprojXI}[2]{\freemonoidcoproj_{#1,#2}}

\newcommand{\SfunctorcatX}[2]{[#1,#2]}
\newcommand{\SmonfunctorcatX}[2]{[#1,#2]_{\mathrm{m}}}
\newcommand{\SsymmonfunctorcatX}[2]{[#1,#2]_{\mathrm{sm}}}
\newcommand{\SstrongmonfunctorcatX}[2]{[#1,#2]_{\mathrm{str.m}}}

\newcommand{\SmodulefunctorcatX}[3]{[#1,#2]_{#3\text{-}\mathrm{eq}}}

\newcommand{\Tcomponentfunctor}[2]{\mathbf{e}_{#1,#2}}

\newcommand{\trees}[1]{\mathcal{T}_{#1}}
\newcommand{\rootofallroots}{\ast}

\newcommand{\Thlfunctor}{\mathfrak{L}}
\newcommand{\ThlfunctorC}[1]{\Thlfunctor_{#1}}
    \newcommand{\ThlfunctorO}[1]{\Thlfunctor_{#1}}
    \newcommand{\ThlfunctorOX}[2]{\Thlfunctor_{#1}(#2)}
    \newcommand{\ThlfunctorOXX}[3]{\Thlfunctor_{#1}(#2)(#3)}
    \newcommand{\ThlfunctorOC}[2]{\Thlfunctor_{#1,#2}}
    
    \newcommand{\ThlfunctorOCO}[3]{\Thlfunctor_{#1,#2,#3}}
    
\newcommand{\TllS}{\mathscr{d}}
\newcommand{\Tll}[1]{\TllS_{#1}}
\newcommand{\TllX}[3]{\Tll{#1}(#2,#3)}
\newcommand{\TllF}[2]{\Tll{#1}(#2,\Sargph)}

\newcommand{\context}{\mathbf{V}}

\newcommand{\coprodmaker}{\mathbf{u}}
\newcommand{\coprodmakerC}[1]{\coprodmaker_{#1}}
    
    \newcommand{\coprodmakercoprojX}[2]{\kappa_{#1,#2}}

    \newcommand{\dayconv}{\SmonoidalproductC{\mathrm{Day}}}
    \newcommand{\dayconvX}{\mathbin{\SmonoidalproductC{\mathrm{Day}}}}
  \newcommand{\dayunit}{\SmonoidalunitC{\mathrm{Day}}}
  \newcommand{\dayunitX}[1]{(\dayunit)_{#1}}
  \newcommand{\daycoproj}[2]{\iota_{#1,#2}}
  \newcommand{\daycoprojX}[4]{\iota_{#1,#2,#3,#4}}      
  \newcommand{\daybraiding}{\SbraidingC{\mathrm{Day}}}
  \newcommand{\daybraidingO}[2]{\SbraidingCO{\mathrm{Day}}{#1}{#2}}

  \newcommand{\dayassociatorO}[3]{\SmonoidalassociatorCO{\mathrm{Day}}{#1}{#2}{#3}}

  \newcommand{\dayleftunitorO}[1]{\SmonoidalleftunitorCO{\mathrm{Day}}{#1}}
  
  \newcommand{\dayrightunitorO}[1]{\SmonoidalrightunitorCO{\mathrm{Day}}{#1}}
   \newcommand{\dayunitmonoid}{\dayunit}

\newcommand{\daymiddleX}[4]{\mu_{\mathrm{Day},#1,#2,#3,#4}}

\newcommand{\segreprod}{\mathnormal{\otimes}_{\mathrm{pw}}}
\newcommand{\segreprodX}{\mathbin{\otimes_{\mathrm{pw}}}}
\newcommand{\segreunit}{\SmonoidalunitC{\mathrm{pw}}}
\newcommand{\segreunitX}[1]{(\segreunit)_{#1}}
\newcommand{\segrebraiding}{\SbraidingC{\mathrm{pw}}}
\newcommand{\segrebraidingO}[2]{\SbraidingCO{\mathrm{pw}}{#1}{#2}}

\newcommand{\segremiddleX}[4]{\mu_{\mathrm{pw},#1,#2,#3,#4}}
\newcommand{\segreunitmonoid}{\segreunit}

\newcommand{\Ssymmoncatcat}{\mathbf{SMC}}

\newcommand{\Ssymmoncatcatstrong}{\mathbf{SMC}_{\mathrm{str}}}

\newcommand{\freefunctor}{\mathbf{t}}
\newcommand{\freefunctorC}[1]{\freefunctor_{#1}}
\newcommand{\freefunctorCX}[2]{\freefunctorC{#1}(#2)}

\newcommand{\Tuncollator}[1]{\mathfrak{s}_{#1}}
\newcommand{\TuncollatorX}[2]{\mathfrak{s}_{#1,#2}}
\newcommand{\TuncollatorXX}[3]{(\mathfrak{s}_{#1,#2})_{#3}}
\newcommand{\TuncollatorXXX}[4]{((\mathfrak{s}_{#1,#2})_{#3})_{#4}}
  \newcommand{\TfakeuncollatorS}{\widetilde{\mathfrak{s}}}
\newcommand{\Tfakeuncollator}[1]{\TfakeuncollatorS_{#1}}
\newcommand{\TfakeuncollatorX}[2]{\TfakeuncollatorS_{#1,#2}}
\newcommand{\TfakeuncollatorXX}[3]{(\TfakeuncollatorS_{#1,#2})_{#3}}
\newcommand{\TfakeuncollatorXXX}[4]{((\TfakeuncollatorS_{#1,#2})_{#3})_{#4}}

\newcommand{\Ppseudounshuffle}[2]{\mathrm{psh}_{#1;#2}}
\newcommand{\PpseudounshuffleX}[3]{\Ppseudounshuffle{#1}{#2}(#3)}

    \newcommand{\TwrpermS}{\tau}
    \newcommand{\Twrperm}[2]{\TwrpermS_{#1,#2}}
    
    \newcommand{\TwrpermM}[3]{\tau^{(#1)}_{#2,#3}}
    
    \newcommand{\concatenation}{\mathnormal{\boxtimes}}
    \newcommand{\concatenationX}{\mathbin{\boxtimes}}
    \newcommand{\ordinalsum}{\mathnormal{\square}}
    \newcommand{\ordinalsumX}{\mathbin{\square}}

  \newcommand{\mybar}{\raisebox{1pt}{\resizebox{3pt}{3pt}{$\mid$}}}

  \newcommand{\genrelsass}{(\mathbb{GR})}
  
\begin{document}
\begin{abstract}
In terms of holomorphic polynomials, Banica and Bichon's operation $X\mapsto X^{\{w\}}$ has a broad generalization if applied to $\mathbb{T}$-invariant closed nc subspaces $X\subseteq S^{n-1}_{\mathbb{C},+}$:
  In absolutely any symmetric monoidal category $\mathbf{V}$ there is a family of analogous 
  \enquote{liberation functors} indexed by $w\in\mathbb{N}\backslash \{0\}$. At the heart of the construction is an endofunctor $\mathfrak{L}_{w,\mathbf{V}}$ of the category of $\mathbb{N}$-graded monoid objects in $\mathbf{V}$ or, geometrically, of nc affine  $\mathbf{V}$-cones. 
  The  liberating effect of $\mathfrak{L}_{w,\mathbf{V}}$ is witnessed by two other pieces of data. A natural transformation $\mathfrak{L}_{w,\mathbf{V}}\Rightarrow\mathrm{id}$ on commutative $\mathbb{N}$-graded monoid objects shows that affine cones are \enquote{enlarged}. Third, a natural isomorphism $\mathrm{id}\Rightarrow \mathfrak{L}_{w,\mathbf{V}}$ on free $\mathbb{N}$-graded monoid objects generated in degree $1$ confirms that free nc affine cones are left invariant.  The liberation functors exhibit several remarkable properties. For example, if $\mathbf{V}$ has a zero object preserved by its monoidal product in each variable,   $\mathfrak{L}_{w,\mathbf{V}}$ has an extension which takes $N$-complexes of module objects to $((N-1)w+1)$-complexes for any $N\geq 2$.  
\end{abstract} 

\maketitle

\section{Introduction}
\label{division:introduction}
{
  
  \newcommand{\Grelations}{R}
  \newcommand{\newrelations}{\Grelations'}
  \newcommand{\Grel}{r}
  \newcommand{\newrel}{r'}
  \newcommand{\Galias}{\mathcal{A}}
  \newcommand{\fillerindex}[2]{j_{#1,#2}}
  \newcommand{\newalias}{\Galias'}
  \newcommand{\anynumber}{d}
  \newcommand{\Gobj}{A}
  \newcommand{\thedim}{n}  
  \newcommand{\GobjX}[1]{\Gobj_{#1}}
  \newcommand{\newobj}{\Gobj'}
  \newcommand{\newobjX}[1]{\newobj_{#1}}
  \newcommand{\Gmult}{m}
  \newcommand{\GmultXX}[2]{\Gmult_{#1,#2}}
  \newcommand{\newmult}{\Gmult'}
  \newcommand{\newmultXX}[2]{\newmult_{#1,#2}}  
  \newcommand{\Gspace}{S^{\thedim-1}_{\Scomps}}
  \newcommand{\newspace}{S^{\thedim-1}_{\Scomps,\themod}}
  \newcommand{\Gbigalias}{C(\Gspace)}
  \newcommand{\newbigalias}{C(\newspace)}
  \newcommand{\freespace}{S^{\thedim-1}_{\Scomps,+}}
  \newcommand{\freebigalias}{C(\freespace)}
  \newcommand{\Gcompspace}{X}
  \newcommand{\newcompspace}{\Gcompspace_{{}^1\hspace{-1pt}/\themod}}
  \newcommand{\goodspace}{T_\Gcompspace}
  \newcommand{\goodfunc}{C(\goodspace)}
  \newcommand{\somespace}{T}
   \newcommand{\circlegroup}{\mathbb{T}}      
      \newcommand{\Gvector}{f}
      \newcommand{\leftvectorI}[1]{a_{#1}}
      \newcommand{\rightvectorI}[1]{b_{#1}}
      \newcommand{\leftexp}{\ell}
      \newcommand{\rightexp}{m}
      \newcommand{\newgen}[1]{z'_{#1}}
      \newcommand{\layerindX}[2]{j_{#1\vert #2}}
      \renewcommand{\GindIX}[2]{j^{#1}_{#2}}      

   Adapting and generalizing an idea by Banica and Bichon
   leads to a certain operation $\Thlfunctor$ on $\Sintegersnn$\-/graded monoid objects. Those objects can belong to truly any symmetric monoidal category. Despite this absolute nature of $\Thlfunctor$, quite a bit can be said about its properties. 
   \begin{itemize}
   \item For a sketch of the definition of $\Thlfunctor$ and an immediate overview of the main results see Section~\ref{division:introduction-main_results}.
   \item Section~\ref{division:introduction-context} recalls Banica and Bichon's idea and explains what $\Thlfunctor$ has to do with it.
   \item The structure of the article is laid out in Section~\ref{division:introduction-structure_of_the_article}.
   \end{itemize}

\subsection{Main results}
\label{division:introduction-main_results}
For any, possibly non\-/commutative, compact subspace $\Gcompspace$ of the free complex sphere $\freespace$ in the sense of \cite{Banica2015} let $\mathcal{H}(\Gcompspace)$ denote the algebra of holomorphic polynomial functions on $\Gcompspace$. 
For any $\themod\in\Sintegersp$ let $\Gcompspace\mapsto \Gcompspace^{\{\themod\}}$ be the operation on such $\Gcompspace$ from \cite[Definition~6.9]{BanicaBichon2017b}.
For $\Gcompspace$ invariant under the scaling action of the circle group $\circlegroup$ on $\freespace$ both $\mathcal{H}(\Gcompspace)$ and $\mathcal{H}(\Gcompspace^{\{\themod\}})$ are naturally $\Sintegersnn$\-/graded. 
For each $\Glength\in\Sintegersnn$ there are non\-/negative integers $\TllX{\themod}{\Glength}{1},\ldots,\TllX{\themod}{\Glength}{\themod}$ with
\begin{IEEEeqnarray*}{rCl}
 \mathcal{H}(\Gcompspace^{\{\themod\}})_{\Glength}\cong\mathcal{H}(\Gcompspace)_{\TllX{\themod}{\Glength}{1}}\Smonoidalproduct\cdots\Smonoidalproduct \mathcal{H}(\Gcompspace)_{\TllX{\themod}{\Glength}{\themod}}. 
\end{IEEEeqnarray*}
And, for any degrees $\ell,m$, if $a_{\Glayer}\in \mathcal{H}(\Gcompspace)_{\TllX{\themod}{\ell}{\Glayer}}$ and $b_{\Glayer}\in \mathcal{H}(\Gcompspace)_{\TllX{\themod}{m}{\Glayer}}$ for any  $\Glayer\in \{1,\ldots,\themod\}$, then in $\mathcal{H}(\Gcompspace^{\{\themod\}})$ under this isomorphism
\begin{IEEEeqnarray*}{rCl}
(  a_{1}\Smonoidalproduct\cdots\Smonoidalproduct a_{\themod})(b_{1}\Smonoidalproduct\cdots\Smonoidalproduct b_{\themod})= a_{1}b_{\TlayerX{1-\ell}}\Smonoidalproduct\cdots\Smonoidalproduct a_{\themod} b_{\TlayerX{\themod-\ell}},
\end{IEEEeqnarray*}
where $\TlayerX{\Glayer}$ is the element of $\{1,\ldots,\themod\}$ congruent with $\Glayer$ modulo $\themod$. This defines $\mathcal{H}(\Gcompspace^{\{\themod\}})$ completely in terms of $\mathcal{H}(\Gcompspace)$ and $\themod$.
\par 
The numbers $\TllX{\themod}{\Glength}{\Glayer}$  do not depend on $\Gcompspace$. Hence, this new definition of $\mathcal{H}(\Gcompspace^{\{\themod\}})$ could also be applied to any arbitrary $\Sintegersnn$\-/graded complex algebra $\Galias$ in the role of $\mathcal{H}(\Gcompspace)$. Let the resulting $\mathcal{H}(\Gcompspace^{\{\themod\}})$ be denoted by $\ThlfunctorOC{\themod}{\SvectcatX{\Scomps}}(\Galias)$. The construction $\ThlfunctorOC{\themod}{\SvectcatX{\Scomps}}$ is functorial for $\Sintegersnn$\-/graded complex algebras. Moreover, it uses only the tensor product of complex vector spaces and the ability to permute the tensor factors.
Therefore,   $\ThlfunctorOC{\themod}{\context}$ can be defined not just for $\context$ equal to $\SvectcatX{\Scomps}$ but for absolutely any symmetric monoidal category $\context$.
\par
It has the following properties.
\begin{itemize}
\item The construction $\ThlfunctorOC{\themod}{\context}$ is an endofunctor of the category  of $\Sintegersnn$\-/graded monoid objects in $\context$. (The\-o\-rem~\ref{result:construction-monoids_functorial}) In fact, it admits the structure of a strong monoidal endofunctor with respect to the Segre product. (Pro\-po\-si\-tion~\ref{result:segre_monoidality}) 
\item The family of all the endofunctors $\ThlfunctorOC{\themod}{\context}$ across the different $\themod\in\Sintegersp$ can be given the structure of a multiplicative action  $\ThlfunctorC{\context}$ of $\Sintegersp$ on the category of $\Sintegersnn$\-/graded monoid objects in $\context$. (The\-o\-rem~\ref{result:pseudoaction})
\item Moreover, the collection of all actions $\ThlfunctorC{\context}$ for symmetric monoidal categories $\context$ admits the structure of a lax pseudoaction $\Thlfunctor$ of multiplicative $\Sintegersp$ on the $2$\-/functor sending a symmetric monoidal category to its category of  $\Sintegersnn$\-/graded monoid objects. (The\-o\-rem~\ref{result:pseudoaction_by_lax_natural_endotransformations})
  \item Remarkably, $\Sintegersnn$\-/graded monoid objects freely generated in degree $1$ are equivariant objects of $\Thlfunctor$. (The\-o\-rem~\ref{result:free_monoids-subcategory_of-fixed_points})
  \item And, commutative  $\Sintegersnn$\-/graded monoid objects are lax equivariant objects of $\Thlfunctor$. (Pro\-po\-si\-tion~\ref{result:commutative_monoids-subcategory-lax_fixed_points})
  \end{itemize}
  \par
  Furthermore, if an $\Sintegersnn$\-/graded monoid object in $\context$ is equipped with certain kinds of ad\-di\-ti\-o\-nal structures, $\ThlfunctorOC{\themod}{\context}$ can be made to act also on these extra structures, to useful effects.
  \begin{itemize}
  \item $\ThlfunctorOC{\themod}{\context}$ can be extended to take any ungraded augmentation of any $\Sintegersnn$\-/graded monoid object $\Galias$  in $\context$ to one of $\ThlfunctorOC{\themod}{\context}(\Galias)$. If $\context$ has an inital object preserved by its monoidal product in each variable, then the same goes for $\Sintegersnn$\-/graded augmentations. (Sec\-tion~\ref{division:monoidality_properties_of_the_endofunctors})
  \item There is a natural way of extending $\ThlfunctorOC{\themod}{\context}$  to $\Sintegersnn$\-/graded module objects in $\context$. In fact, $\ThlfunctorOC{\themod}{\context}$ can form a $\ThlfunctorOC{\themod}{\context}(\Galias)$\-/module from any tuple of $\themod$ many $\Galias$\-/modules. (The\-o\-rem~\ref{result:construction-modules-functorial})
  \item If $\context$ has a zero object preserved by its monoidal product in each variable,  then $\ThlfunctorOC{\themod}{\context}$ can be extended to take $N$\-/complexes of $\Sintegersnn$\-/graded $\Galias$\-/module objects to $((N-1)w+1)$\-/complexes of $\Sintegersnn$\-/graded  $\ThlfunctorOC{\themod}{\context}(\Galias)$\-/module objects for any $N\geq 2$. (Pro\-po\-si\-tion~\ref{result:effect_on_generalized_complexes})
  \item Being a strong Segre-monoidal functor,  $\ThlfunctorOC{\themod}{\context}$ extends to certain ungraded bimonoid objects in $\context$. (Sec\-tion~\ref{division:monoidality_properties_of_the_endofunctors-segre_product-effect_on_segre_comonoids})
  \item Under strong assumptions about $\context$ which guarantee a rich theory of generators and relations of monoid objects in $\context$, the operation $\ThlfunctorOC{\themod}{\context}$ can be extended to presentations of $\Sintegersnn$\-/graded monoid objects in $\context$ generated in degree $1$. (The\-o\-rem~\ref{result:genrels_stretching_theorem})
  \end{itemize}
   \subsection{Context}
   \label{division:introduction-context} As mentioned initially, $\Thlfunctor$ adapts and generalizes a family of what one might call, pars pro toto, \enquote{liberation} functors defined by Banica and Bichon.
\subsubsection{Liberation}
In compact non\-/commutative (nc) topology, Gelfand duality between commutative unital $C^\ast$\-/algebras and compact Hausdorff topological spaces is extended formally to non\-/commutative $C^\ast$\-/algebras and nc compact spaces. An \emph{abelianization} of a $C^\ast$\-/algebra $\mathcal{A}$ is a com\-mu\-ta\-ti\-ve $C^\ast$\-/algebra $\mathcal{A}_{\mathrm{ab}}$ together with a necessarily sur\-jec\-ti\-ve mor\-phism $\mathcal{p}_{\mathcal{A}}:\mathcal{A}\twoheadrightarrow \mathcal{A}_{\mathrm{ab}}$ of $C^\ast$\-/al\-ge\-bras such that for any mor\-phism $\mathcal{f}:\mathcal{A}\to \mathcal{B}$ of $C^\ast$\-/al\-ge\-bras into any com\-mu\-ta\-ti\-ve $C^\ast$\-/al\-ge\-bra $\mathcal{B}$ there is a unique mor\-phism $\mathcal{g}:\mathcal{A}_{\mathrm{ab}}\to \mathcal{B}$ of $C^\ast$\-/al\-ge\-bras with $\mathcal{g}\circ \mathcal{p}_{\mathcal{A}}=\mathcal{f}$.
\par Dually, if $Y$ is the Gelfand spectrum of $\mathcal{A}=C(Y)$, then the abelianization corresponds to a classical compact space $Y_{\mathrm{class}}$, the spectrum of $\mathcal{A}_{\mathrm{ab}}=C(Y_{\mathrm{class}})$, and an embedding $Y_{\mathrm{class}}\hookrightarrow Y$, dual to $\mathcal{p}_{\mathcal{A}}$, through which all continuous maps $X\to Y$ from classical compact spaces $X$ must factor uniquely. Sometimes, e.g., in \cite[Definition~1.17]{Banica2024}, given a classical compact space $X$, an embedding $X\hookrightarrow X_{\mathrm{free}}$ of $X$ into a non\-/classical nc compact space $X_{\mathrm{free}}$ is called a \emph{liberation} of $X$ if the dual morphism $C(X_{\mathrm{free}})\twoheadrightarrow C(X)$ exhibits $C(X)$ as an abelianization of $C(X_{\mathrm{free}})$. (Although, the term is often reserved for cases were $X_{\mathrm{free}}$ is considered to be a \enquote{free analog} of $X$. If so, other liberations $X_{\mathrm{half}\text{-}\mathrm{free}}$ of $X$ with $X\hookrightarrow X_{\mathrm{half}\text{-}\mathrm{free}}\hookrightarrow X_{\mathrm{free}}$ are called \enquote{half\-/liberations} instead.)
\par 
For example, an nc compact space $\freespace$ which liberates the boundary $\Gspace=\{(z_1,\ldots,z_{\thedim})\in \Scomps^{\thedim}\ \vert \ |z_1|^2+\cdots+|z_{\thedim}|^2=1\}$ of the complex unit ball was  defined in \cite{Banica2015}. Its continuous functions are given by the universal $C^\ast$\-/algebra $C(\freespace)=C^\ast\langle z_1,\ldots, z_{\thedim}\, \vert \, \sum_{i=1}^{\thedim} z_iz_i^\ast=1=\sum_{i=1}^{\thedim} z_i^\ast z_i \rangle$. 
Adding to this presentation the commutator relations that $[z_{i_1},z_{i_2}]=0$ and $[z_{i_1},z_{i_2}^\ast]=0$ for all $i_1,i_2$ yields $C(\Gspace)$. This gives rise to the embedding  $\Gspace\hookrightarrow\freespace$. (In fact, $\freespace$ is held to be a free analog of $\Gspace$, based on the impression that it has  \enquote{the same} generators and relations, except that the \enquote{commutativity relations have been  removed}.) 
\subsubsection{Banica and Bichon's construction}
In \cite[Definition~6.9]{BanicaBichon2017b}, Ba\-ni\-ca and Bi\-chon sug\-ges\-ted a way of con\-struc\-ting po\-ten\-tial\-ly in\-te\-res\-ting examples of nc com\-pact spaces and of liberations in particular.
More pre\-cise\-ly, for each $\themod\in\Sintegersp$ they defined an o\-pe\-ra\-tion $\Gcompspace\mapsto\Gcompspace^{\{\themod\}}$ on nc com\-pact subspaces $\Gcompspace$ of $\freespace$, in such a way that $\Gcompspace^{\{1\}}=\Gcompspace$. The functions $C(\Gcompspace^{\{\themod\}})$ are a cer\-tain sub\-al\-ge\-bra of the cros\-sed pro\-duct $C(\Gcompspace)^{\Smonoidalproduct\themod}\rtimes \Scyclicgroup{\themod}$,  where $\Scyclicgroup{\themod}$ per\-mu\-tes the ten\-sor fac\-tors cy\-cli\-cal\-ly. (Here, a tensor product of $C^\ast$\-/algebras must be chosen in order for $C(\Gcompspace)^{\Smonoidalproduct\themod}$  to make sense for general $C(\Gcompspace)$.) Con\-cre\-te\-ly, $C(\Gcompspace^{\{\themod\}})$ is the $C^\ast$\-/sub\-alg\-ebra ge\-ne\-ra\-ted by
$\{z_{i}\Smonoidalproduct 1^{\Smonoidalproduct (\themod-1)}\Smonoidalproduct \tau\}_{i=1}^{\thedim}$, where $z_1,\ldots,z_{\thedim}$ are the coordinate functions of $C(\Gcompspace)$ and where $\tau$ is  the ca\-no\-ni\-cal ge\-ne\-ra\-tor  of $C^{\ast}(\Scyclicgroup{\themod})$. 
There then exists a unique surjective $C^\ast$\-/al\-ge\-bra mor\-phism $C(\freespace)\twoheadrightarrow C(\Gcompspace^{\{\themod\}})$ with
$z_{i}\mapsto z_{i}\Smonoidalproduct 1^{\Smonoidalproduct (\themod-1)}\Smonoidalproduct \tau$
for all $i$, turning $\Gcompspace^{\{\themod\}}$ into a closed nc sub\-space of $\freespace$. The problem posed by Banica and Bichon is to provide a presentation 
of $C(\Gcompspace^{\{\themod\}})$, based on a given presentation of $C(\Gcompspace)$.
\par
They solved the special case $\Gcompspace=\Gspace$,  where they ob\-tained as $(\Gspace)^{\{\themod\}}$ a \emph{$\themod$\-/half\-/li\-be\-ra\-ted sphere} $\newspace$. Spe\-ci\-fi\-cal\-ly, they show\-ed that $C(\newspace)$ is the quo\-tient of $C(\freespace)$ by the com\-mu\-ta\-tor re\-la\-tions that $[z_{i_1}\cdots z_{i_\themod},z_{i_{\themod+1}}\cdots z_{i_{2\themod}}]=0$ and $[z_{i_1}\cdots z_{i_\themod},z_{i_{\themod+1}}^\ast\cdots z_{i_{2\themod}}^\ast]=0$  for any $i_1,\ldots,i_{2\themod}$. More\-o\-ver, they prov\-ed that, with respect to this presentation, the rule $z_i\mapsto z_i$ defines a $C^\ast$\-/al\-ge\-bra mor\-phism $C(\newspace)\twoheadrightarrow C(\Gspace)$ which makes $\newspace$ in\-to a li\-be\-ra\-tion of $\Gspace$.
\par
The operations $\ThlfunctorOC{\themod}{\context}$ studied in the present article are separated from Banica and Bichon's construction $\Gcompspace\mapsto \Gcompspace^{\{\themod\}}$ by two restrictions, a reformulation and two generalizations. 
\subsubsection{Holomorphic polynomials only}
The first and sharpest restriction is one of algebras. Every closed nc subspace $\Gcompspace$ of $\freespace$ is fully determined by the dense $\ast$\-/subalgebra $\mathcal{O}(\Gcompspace)$ of $C(\Gcompspace)$ generated by $\{z_1,\ldots,z_{\thedim}\}$. Among those polynomial functions are the holomorphic ones, those which only depend on the coordinates $z_1,\ldots,z_{\thedim}$ and not on the adjoints $z_1^\ast,\ldots, z_{\thedim}^{\ast}$. They form the mere complex subalgebra  $\mathcal{H}(\Gcompspace)$, not necessarily $\ast$\-/closed, of $\mathcal{O}(\Gcompspace)$ generated by $\{z_1,\ldots,z_{\thedim}\}$. The algebra $\mathcal{H}(\Gcompspace)$ alone is not enough to reconstruct $C(\Gcompspace)$. A significant loss of information is incurred by passing from $C(\Gcompspace)$ to $\mathcal{H}(\Gcompspace)$. How much exactly is lost depends on the particular $\Gcompspace$. 
\par
For any given $\Gcompspace$, the operations $\ThlfunctorOC{\themod}{\context}$ can at most describe $\mathcal{H}(\Gcompspace^{\{\themod\}})$, not $C(\Gcompspace^{\{\themod\}})$. This compromise has a welcome side effect. Yes, $\ThlfunctorOC{\themod}{\context}$ yields only partial information as output. In return, it also only needs partial information as input. If restricted to $\mathcal{H}(\Gcompspace^{\{\themod\}})$, the defining inclusion 
$C(\Gcompspace^{\{\themod\}})\subseteq C(\Gcompspace)^{\Smonoidalproduct \themod}\rtimes \Scyclicgroup{\themod}$ factors through $\mathcal{H}(\Gcompspace)^{\Smonoidalproduct \themod}\rtimes\Scyclicgroup{\themod}$ since $\mathcal{H}(\Gcompspace^{\{\themod\}})$ is generated by $\{z_i\Smonoidalproduct 1^{\Smonoidalproduct (\themod-1)}\Smonoidalproduct \tau\}_{i=1}^{\thedim}$, no adjoints involved. In other words, $\mathcal{H}(\Gcompspace^{\{\themod\}})$ only depends on $\mathcal{H}(\Gcompspace)$. To the extent that $\ThlfunctorOC{\themod}{\context}$ generalizes Banica and Bichon's construction $\Gcompspace\mapsto \Gcompspace^{\{\themod\}}$ it does so only in the sense of generalizing the operation $\mathcal{H}(\Gcompspace)\mapsto \mathcal{H}(\Gcompspace^{\{\themod\}})$.
\subsubsection{Circle symmetry mandatory} The second restriction required to pass from $\Gcompspace\mapsto \Gcompspace^{\{\themod\}}$ to $\ThlfunctorOC{\themod}{\context}$ concerns the kinds of closed nc subspaces $\Gcompspace$ that are considered. The computation of  $C(\Gcompspace^{\{\themod\}})$ for $\Gcompspace=\Gspace$ in \cite{BanicaBichon2017b}  exploits several special properties of $\Gspace$ distinguishing it from other $\Gcompspace$. Perhaps chief among them is the fact that $\Gspace$ has a natural circular symmetry. 
\par
There is a scaling action of the circle group $\circlegroup$ on $\freespace$ analogous to the one on $\Gspace$. On the functions side, it manifests as an action of $\circlegroup$ on $C(\freespace)$ by $C^\ast$\-/algebra automorphisms, with any $\lambda\in\circlegroup$ acting as $z_i\mapsto \lambda\hspace{1pt} z_i$ for any $i$. And, $\Gspace$ is one case of an $\Gcompspace$ which is $\circlegroup$\-/in\-va\-ri\-ant, meaning that the action of $\circlegroup$ on $C(\freespace)$ descends to one on $C(\Gcompspace)$. The construction $\ThlfunctorOC{\themod}{\context}$ only generalizes the restriction of the  operation $\mathcal{H}(\Gcompspace)\mapsto \mathcal{H}(\Gcompspace^{\{\themod\}})$ to $\circlegroup$\-/invariant $\Gcompspace\subseteq \freespace$. 

\subsubsection{As a function of homogeneous components}
\label{division:intro-context-as_a_function_of_homogeneous_components}
Under the restriction to $\circlegroup$\-/invariant $\Gcompspace$ the definition of $\mathcal{H}(\Gcompspace^{\{\themod\}})$ can be reformulated.
The action of $\circlegroup$ on $C(\Gcompspace)$ induces a $\Sintegers$\-/grading on the dense $\ast$\-/subalgebra $\mathcal{O}(\Gcompspace)$ of $C(\Gcompspace)$ generated by $\{z_1,\ldots,z_{\thedim}\}$. A $\ast$\-/mo\-no\-mi\-al $z_{i_1}^{e_1}\cdots z_{i_m}^{e_m}$ is of degree $\Glength\in\Sintegers$ precisely if $\Glength$ is the difference between the numbers of those $k\in\{1,\ldots,m\}$ with $e_k=1$ and those with $e_k=\ast$. In the holomorphic case, where $e_k=1$ for all $k$, this is equivalent to $\Glength$ and $m$ being equal. Thus, the grading is just the monomial length. In particular, negative degrees $\Glength<0$ cannot occur. Thus, $\mathcal{H}(\Gcompspace)$ is actually an $\Sintegersnn$\-/graded algebra generated in degree $1$. 
\par
 As a vector space, $\mathcal{H}(\Gcompspace)^{\Smonoidalproduct\themod}\rtimes \Scyclicgroup{\themod}$ is simply $\mathcal{H}(\Gcompspace)^{\Smonoidalproduct\themod}\Smonoidalproduct \Scomps[\Scyclicgroup{\themod}]$. Therefore,
 if the group algebra $\Scomps[\Scyclicgroup{\themod}]$ is viewed as trivially $\Sintegersnn$\-/graded, then  $\mathcal{H}(\Gcompspace)^{\Smonoidalproduct \themod}\rtimes \Scyclicgroup{\themod}$ can be endowed with the usual $\Sintegersnn$\-/grading of the tensor product of $\Sintegersnn$\-/graded algebras. Because the set $\{z_i\Smonoidalproduct 1^{\Smonoidalproduct (\themod-1)}\Smonoidalproduct \tau\}_{i=1}^{\thedim}$ generating  $\mathcal{H}(\Gcompspace^{\{\themod\}})$ then consists of homogeneous degree\-/$1$ elements, $\mathcal{H}(\Gcompspace^{\{\themod\}})$ is itself $\Sintegersnn$\-/graded and generated in degree $1$. Crucially, it is in fact possible to express the operation $\mathcal{H}(\Gcompspace)\mapsto \mathcal{H}(\Gcompspace^{\{\themod\}})$ purely as a function of the homogeneous components.
 \par
 More precisely, if $\newgen{\anyind}\Seqpd z_\anyind\Smonoidalproduct 1^{\Smonoidalproduct(\themod-1)}\Smonoidalproduct \tau$ for each $\anyind$, then, by definition, for  each degree $\Glength\geq 0$ the homogeneous component $\mathcal{H}(\Gcompspace^{\{\themod\}})_\Glength$ is spanned by the set of all elements of $\mathcal{H}(\Gcompspace)^{\Smonoidalproduct\themod}\rtimes \Scyclicgroup{\themod}$ of the form   $\newgen{\anyindX{1}}\cdots\newgen{\anyindX{\Glength}}$ for any  indices $\anyindX{1},\ldots,\anyindX{\Glength}$.        What do these elements look like?
 \par 
      The only way in which $\mathcal{H}(\Gcompspace)^{\Smonoidalproduct\themod}\rtimes \Scyclicgroup{\themod}$ differs from the tensor product algebra is that the elements of the commutative subalgebras $\mathcal{H}(\Gcompspace)^{\Smonoidalproduct\themod}$ and $\Scomps[\Scyclicgroup{\themod}]$  do not generally commute with each other. Rather,
      the multiplication in $\mathcal{H}(\Gcompspace)^{\Smonoidalproduct\themod}\rtimes \Scyclicgroup{\themod}$ involves the  action of $\tau$ as the cyclic permutation $\Glayer\mapsto \TlayerX{\Glayer+1}$ of $\{1,\ldots,w\}$. In order for one instance of $\tau$ to \enquote{move past} an element of $\mathcal{H}(\Gcompspace)^{\Smonoidalproduct\themod}$ of the  form $\rightvectorI{1}\Smonoidalproduct\cdots \Smonoidalproduct\rightvectorI{\themod}$ the tensor factors are \enquote{rotated forward}, meaning that, if $2\leq \themod$, then 
      \begin{IEEEeqnarray*}{rCl}
        (1^{\Smonoidalproduct \themod}\Smonoidalproduct\tau)(\rightvectorI{1}\Smonoidalproduct\cdots \Smonoidalproduct\rightvectorI{\themod}\Smonoidalproduct 1)=
            \rightvectorI{\themod}\Smonoidalproduct\rightvectorI{1}\Smonoidalproduct\cdots \Smonoidalproduct\rightvectorI{\themod-1}\Smonoidalproduct \tau . 
          \end{IEEEeqnarray*}
Hence, if $2\leq \Glength\leq \themod$, then $\newgen{\anyindX{1}}\newgen{\anyindX{2}}$ is $z_{\anyindX{1}}\Smonoidalproduct z_{\anyindX{2}}\Smonoidalproduct 1^{\Smonoidalproduct(\themod-2)}\Smonoidalproduct \tau^2$ because moving the $\tau$ coming from $\newgen{\anyindX{1}}$ past $z_{\anyindX{2}}\Smonoidalproduct 1^{\Smonoidalproduct (\themod-1)}$ turns the latter into $1\Smonoidalproduct z_{\anyindX{2}}\Smonoidalproduct 1^{\Smonoidalproduct (\themod-2)}$ before it is multiplied with $z_{\anyindX{1}}\Smonoidalproduct 1^{\Smonoidalproduct (\themod-1)}$.
     If $3\leq\Glength\leq \themod$, then multiplying $\newgen{\anyindX{1}}\newgen{\anyindX{2}}$ with $\newgen{\anyindX{3}}$ now requires moving $\tau^2$ past  $z_{\anyindX{3}}\Smonoidalproduct 1^{\Smonoidalproduct (\themod-1)}$. The twice\-/rotated monomial $1^{\Smonoidalproduct 2}\Smonoidalproduct z_{\anyindX{3}}\Smonoidalproduct 1^{\Smonoidalproduct (\themod-3)}$ is then combined  with the $z_{\anyindX{1}}\Smonoidalproduct z_{\anyindX{2}}\Smonoidalproduct  1^{\Smonoidalproduct(\themod-2)}$ in $\newgen{\anyindX{1}}\newgen{\anyindX{2}}$, which leads to $\newgen{\anyindX{1}}\newgen{\anyindX{2}}\newgen{\anyindX{3}}$ being $z_{\anyindX{1}}\Smonoidalproduct z_{\anyindX{2}}\Smonoidalproduct z_{\anyindX{3}}\Smonoidalproduct 1^{\Smonoidalproduct (\themod-3)}\Smonoidalproduct \tau^3$.
 Inductively, for as long as $\Glayer\leq  \themod$ and $\Glayer\leq \Glength$ one obtains
       \begin{IEEEeqnarray*}{rCl}
        \newgen{\anyindX{1}}\cdots\newgen{\anyindX{\Glayer}}= z_{\anyindX{1}}\Smonoidalproduct\cdots\Smonoidalproduct z_{\anyindX{\Glayer}}\Smonoidalproduct 1^{\Smonoidalproduct(\themod-\Glayer)}\Smonoidalproduct\tau^{\Glayer} 
      \end{IEEEeqnarray*}
      \par
      In particular, if $\themod\leq \Glength$, then $\newgen{\anyindX{1}}\cdots\newgen{\anyindX{\themod}}= z_{\anyindX{1}}\Smonoidalproduct\cdots\Smonoidalproduct z_{\anyindX{\themod}} \Smonoidalproduct 1$ since $\tau^\themod=1$.
      Consequently, if $\themod<\Glength$, then multiplying another generator $\newgen{\anyindX{\themod+1}}$ requires no rotation of $z_{\anyindX{\themod+1}}\Smonoidalproduct 1^{\Smonoidalproduct (\themod-1)}$. The result is $\newgen{\anyindX{1}}\cdots\newgen{\anyindX{\themod+1}}= z_{\anyindX{1}}z_{\anyindX{\themod+1}}\Smonoidalproduct z_{\anyindX{2}}\Smonoidalproduct\cdots\Smonoidalproduct z_{\anyindX{\themod}} \Smonoidalproduct \tau$.
      Next, multiplying with $\newgen{\anyindX{\themod+2}}$ means the second tensor factor changes from  $z_{\anyindX{2}}$ to $z_{\anyindX{2}}z_{\anyindX{\themod+2}}$. Following that, $\newgen{\anyindX{\themod+3}}$ causes $z_{\anyindX{3}}$ to change into $z_{\anyindX{3}}z_{\anyindX{\themod+3}}$ in the third copy of $\mathcal{H}(\Gcompspace)$. And so on. Every new $\newgen{\anyindX{\Gpos}}$ contributes $z_{\anyindX{\Gpos}}$ in the $\TlayerX{\Gpos}$\-/th tensor factor. Eventually, with $\newgen{\anyindX{\Glength}}$, the last generator $z_{\anyindX{\Glength}}$ is placed in the $\TlayerX{\Glength}$\-/th factor. This may be the first copy of $\mathcal{H}(\Gcompspace)$, the last, or any in between.  Thus, 
      \begin{IEEEeqnarray*}{rCl}
        \newgen{\anyindX{1}}\cdots\newgen{\anyindX{\Glength}}=\left(\bigotimes_{\Glayer=1}^{\themod} \prod_{\Gslice=1}^{\TllX{\themod}{\Glength}{\Glayer}}z_{\anyindX{(\Gslice-1)\themod+\Glayer}}\right)\Smonoidalproduct \tau^{\TlayerX{\Glength}}, \IEEEyesnumber\label{eq:intro-1}
      \end{IEEEeqnarray*}
      where $\TllX{\themod}{\Glength}{\Glayer}$ is the number of $\Gpos\in\{1,\ldots,\Glength\}$ with $\TlayerX{\Gpos}=\Glayer$. When distributing $\Glength$ items,  one at a time, into $\themod$ numbered pots, in cyclical order $1\to 2\to\ldots\to\themod\to 1 \to \ldots$, starting with pot $1$, then it is exactly  $\TllX{\themod}{\Glength}{\Glayer}$ items that end up in pot $\Glayer$. 
      \par
      The homogeneous component $\mathcal{H}(\Gcompspace)_\Glength$ of any degree $\Glength$ is spanned by the set of all monomials $z_{\anyindX{1}}\cdots z_{\anyindX{\Glength}}$ of length $\Glength$ with arbitrary indices $\anyindX{1},\ldots,\anyindX{\Glength}$. In \eqref{eq:intro-1}, the same $\Glength$ indices $\anyindX{1},\ldots,\anyindX{\Glength}$ appear on the left- and right\-/hand sides,  merely arranged differently. Hence, this equation shows that
      \begin{IEEEeqnarray*}{rCl}
       \mathcal{H}(\Gcompspace^{\{\themod\}})_{\Glength}=\left(\bigotimes_{\Glayer=1}^{\themod}\mathcal{H}(\Gcompspace)_{\TllX{\themod}{\Glength}{\Glayer}}\right)\otimes \tau^{\TlayerX{\Glength}} 
      \end{IEEEeqnarray*}
 for each $\Glength$. Since $\sum_{\Glayer=1}^{\themod}\TllX{\themod}{\Glength}{\Glayer}=\Glength$ the last tensor factor $\tau^{\TlayerX{\Glength}}$ is already fully determined by the preceding $\themod$ factors and thus redundant. In other words, $\mathcal{H}(\Gcompspace^{\{\themod\}})_{\Glength}\cong\bigotimes_{\Glayer=1}^{\themod}\mathcal{H}(\Gcompspace)_{\TllX{\themod}{\Glength}{\Glayer}}$.  And one can similarly express the homogeneous components of the  $\mathcal{H}(\Gcompspace^{\{\themod\}})$\-/multiplication in terms of those of the  $\mathcal{H}(\Gcompspace)$\-/multiplication. 
 It is this reformulation of the restriction of $\mathcal{H}(\Gcompspace)\mapsto\mathcal{H}(\Gcompspace^{\{\themod\}})$ to $\circlegroup$\-/invariant $\Gcompspace$ that is emulated by the definition of $\ThlfunctorOC{\themod}{\context}$.

\subsubsection{Independence from embedding in  free sphere}
The first generalization  $\ThlfunctorOC{\themod}{\context}$  makes over the restriction $\mathcal{H}(\Gcompspace)\mapsto\mathcal{H}(\Gcompspace^{\{\themod\}})$ to $\circlegroup$\-/invariant $\Gcompspace$ is to drop the assumption that $\Gcompspace$ be an nc closed subspace of $\freespace$.
It can be seen that $\mathcal{H}(\freespace)$ is the free complex algebra $\Scomps\langle z_1,\ldots,z_{\thedim}\rangle$ with $\thedim$ generators. Hence, the algebras appearing as $\mathcal{H}(\Gcompspace)$ for $\circlegroup$\-/invariant $\Gcompspace\subseteq \freespace$ are in particular  $\Sintegersnn$\-/graded algebras generated by $\Scomps^\thedim$ in degree $1$.
However, the reformulated definition of $\mathcal{H}(\Gcompspace^{\{\themod\}})$  nowhere refers to any generators of $\mathcal{H}(\Gcompspace)$, only to its homogeneous parts (see Section~\ref{division:introduction-main_results}).
Therefore, it is perfectly possible to apply it to any arbitrary $\Sintegersnn$\-/graded algebra $\Galias$ in the role of $\mathcal{H}(\Gcompspace)$.
 Extended in this way, $\mathcal{H}(\Gcompspace)\mapsto \mathcal{H}(\Gcompspace^{\{\themod\}})$ has become an operation on (possibly non\-/Noe\-the\-ri\-an) nc affine cones over $\Scomps$.
\subsubsection{Change of ambient category}
Now that $\mathcal{H}(\Gcompspace)\mapsto \mathcal{H}(\Gcompspace^{\{\themod\}})$ can be applied to arbitrary nc affine cones $\Gcompspace$ over $\Scomps$, the second generalization involved in the definition of $\ThlfunctorOC{\themod}{\context}$ is to allow the role of $\Scomps$ to be played by the monoidal unit of any symmetric monoidal category $\context$. And, truly any symmetric monoidal category $\context$ is admissible. A list of properties of what results was given in Section~\ref{division:introduction-main_results}.

\subsection{Structure of the article}
\label{division:introduction-structure_of_the_article}
The article is divided into nine
sections
\begin{itemize}
\item Section~\ref{division:graded_monoid_objects} recalls the definition of arbitrary, free and commutative $\Sintegersnn$\-/graded monoid objects in symmetric monoidal categories $\context$.
\item
  The construction  $\ThlfunctorOC{\themod}{\context}$ is explained in detail in Section~\ref{division:the_construction} and shown to extend to module objects.
\item Section~\ref{division:varying_the_modulus} explores the relationship between the functors $\ThlfunctorOC{\themod}{\context}$ for different parameters $\themod$. It is proved that they assemble into an action of multiplicative $\Sintegersp$.
\item The fact that the construction $ \ThlfunctorOC{\themod}{\context}$ is natural in the argument $\context$ is proved in Section~\ref{division:naturality_of_the_construction}
\item In Section~\ref{division:effects_on_special_kinds_of_graded_monoid_objects} it is shown that free $\Sintegersnn$\-/graded monoid objects generated in degree $1$ are equivariant objects of $\Thlfunctor$ and that commutative $\Sintegersnn$\-/graded monoid objects are lax equivariant objects.
\item Section~\ref{division:further_properties} investigates further properties of the construction, like monoidality and an extension to N-complexes of module objects.
\item In Sec\-tion~\ref{division:via_generators_and_relations} it is proved that $\Thlfunctor$ can be extended to act on pre\-sen\-ta\-tions of $\Sintegersnn$\-/graded monoid objects generated in degree $1$.
\item Finally, Section~\ref{division:concluding_remarks} offers some concluding remarks.
\end{itemize}

\subsection{Funding acknowledgment}
Funded by Deutsche Forschungsgemeinschaft (DFG, German Research Foundation) - 549208639.
\subsection{AI statement}
In the research process I used multiple versions of Claude, Gemini, ChatGPT, and R1 to help me  become aware of and understand what was already in the literature. The many ways in which this influenced my thinking are too numerous to list. However, the most important three are  the following.
\begin{itemize}
\item After first formulating the definition of $\ThlfunctorOC{\themod}{\context}$ using Day convolution for only those $\context$ which admit it, I noticed that in proofs I only ever used the homogeneous components of the multiplication, not the assembled coproduct morphism. When I asked Gemini whether there was a more general notion of  $\Sintegersnn$\-/graded monoid objects, it made me aware of the lax monoidal functor definition. Upon learning this, I decided to switch to this framework, causing me to rewrite large parts of the article.
\item After discovering $\Tmodassoc$ and $\Tnaturalizer$ and a first few of their properties I wondered what kind of $2$\-/categorical structure they formed with $\Thlfunctor$, and how $\Tuncollator{}$ and $\Tenlarger$ might fit into the picture. It was from Claude that I learnt about the definitions of lax pseudoactions and equivariant objects after describing abstractly a family of functors and transformations with their properties.  I then made the decision to check and ultimately confirm the remaining properties required for those structures.
\item Upon proving Theo\-rem~\ref{result:genrels_stretching_theorem} in the $\SvectcatX{\Scomps}$ case, I desired a generalization to other $\context$. While I was familiar with regular categories and their calculus of relations, I did not know what  exactly to assume about a monoidal $\context$ in order to guarantee a rich enough theory of generators and relations for monoid objects in $\context$. I asked Claude to teach me about what was known about this question. What I learned shaped my decision to adopt the assumptions $\genrelsass$ and enabled me to prove Theo\-rem~\ref{result:genrels_stretching_theorem} in this setting. 
\end{itemize}
\par
The manuscript was written entirely by me.

}
    
    \section{Preliminaries on graded monoid objects}
    \label{division:graded_monoid_objects}
    {
      
    \newcommand{\Gobj}{A}
    \newcommand{\GobjX}[1]{\Gobj_{#1}}
    \newcommand{\Ganyobj}{X}
    \newcommand{\GanyobjX}[1]{\Ganyobj_{#1}}
    \newcommand{\Ganymorph}{f}    
    \newcommand{\Gdomobj}{\Ganyobj}
    \newcommand{\GdomobjX}[1]{\Gdomobj_{#1}}
    \newcommand{\Gcodobj}{Y}
    \newcommand{\GcodobjX}[1]{\Gcodobj_{#1}}
    \newcommand{\Gmorph}{f}
    \newcommand{\GmorphX}[1]{\Gmorph_{#1}}
    \newcommand{\GmorphXX}[2]{\Gmorph_{#1,#2}}    
    \newcommand{\Gleftobj}{\Ganyobj^1}
    \newcommand{\GleftobjX}[1]{\Gleftobj_{#1}}
    \newcommand{\Grightobj}{\Ganyobj^2}
    \newcommand{\GrightobjX}[1]{\Grightobj_{#1}}
    \newcommand{\Gleftdomobj}{\Gdomobj^1}
    \newcommand{\GleftdomobjX}[1]{\Gleftdomobj_{#1}}
    \newcommand{\Grightdomobj}{\Gdomobj^2}
    \newcommand{\GrightdomobjX}[1]{\Grightdomobj_{#1}}
    \newcommand{\Gleftcodobj}{\Gcodobj^1}
    \newcommand{\GleftcodobjX}[1]{\Gleftcodobj_{#1}}
    \newcommand{\Grightcodobj}{\Gcodobj^2}
    \newcommand{\GrightcodobjX}[1]{\Grightcodobj_{#1}}
    \newcommand{\Gleftmorph}{\Gmorph^1}
    \newcommand{\GleftmorphX}[1]{\Gleftmorph_{#1}}
    \newcommand{\Grightmorph}{\Gmorph^2}
    \newcommand{\GrightmorphX}[1]{\Grightmorph_{#1}}    
  \newcommand{\Galias}{\mathcal{A}}
    \newcommand{\Gmult}{m}
    \newcommand{\GmultX}[1]{\Gmult_{#1}}
    \newcommand{\GmultXX}[2]{\Gmult_{#1,#2}}
    \newcommand{\GmultXZ}[2]{\Gmult^{(#1)}_{#2}}
    \newcommand{\Gunit}{e}
    \newcommand{\GunitX}[1]{\Gunit_{#1}}
    \newcommand{\initialobject}{\emptyset}
    \newcommand{\dummyobject}{X}
    \newcommand{\dummycat}{\mathbf{V}}
    \newcommand{\dummymoncat}{\mathbf{V}}
    \newcommand{\dummysymmoncat}{\mathbf{V}}
    \newcommand{\domalias}{\mathcal{A}}
    \newcommand{\codalias}{\mathcal{B}}
    \newcommand{\domobj}{A}
    \newcommand{\codobj}{B}
    \newcommand{\dommult}{m}
    \newcommand{\dommultXX}[2]{\dommult_{#1,#2}}
    \newcommand{\codmult}{n}
    \newcommand{\codmultXX}[2]{\codmult_{#1,#2}}
    \newcommand{\domunit}{e}
    \newcommand{\domunitX}[1]{\domunit_{#1}}
    \newcommand{\codunit}{f}
    \newcommand{\codunitX}[1]{\codunit_{#1}}
    \newcommand{\Gmonmorph}{\mathcal{g}}
    \newcommand{\GmonmorphX}[1]{\Gmonmorph_{#1}}
    \newcommand{\Gmod}{\mathcal{P}}
    \newcommand{\Gmodobj}{P}
    \newcommand{\GmodobjX}[1]{\Gmodobj_{#1}}
    \newcommand{\Gaction}{g}
    \newcommand{\GactionX}[1]{\Gaction_{#1}}
    \newcommand{\GactionXX}[2]{\Gaction_{#1,#2}}
    \newcommand{\dommod}{\Gmod}    
    \newcommand{\dommodobj}{\Gmodobj}
    \newcommand{\dommodobjX}[1]{\dommodobj_{#1}}
    \newcommand{\domaction}{\Gaction}
    \newcommand{\domactionX}[1]{\domaction_{#1}}
    \newcommand{\domactionXX}[2]{\domaction_{#1,#2}}
    \newcommand{\codmod}{\mathcal{Q}}
    \newcommand{\codmodobj}{Q}
    \newcommand{\codmodobjX}[1]{\codmodobj_{#1}}
    \newcommand{\codaction}{h}
    \newcommand{\codactionX}[1]{\codaction_{#1}}
    \newcommand{\codactionXX}[2]{\codaction_{#1,#2}}
    \newcommand{\Gmodmorph}{\mathcal{d}}
    \newcommand{\GmodmorphX}[1]{\Gmodmorph_{#1}}    
      \renewcommand{\Gnumber}{p}
  \newcommand{\inputobj}{X}
  \newcommand{\inputmorph}{f}
  \newcommand{\dominputobj}{X}
  \newcommand{\codinputobj}{Y}

      The construction $\Thlfunctor$ applies to arbitrary $\Sintegersnn$\-/graded monoid objects in any symmetric monoidal category, and to their $\Sintegersnn$\-/graded module objects. 
      Sec\-tion~\ref{division:graded_monoid_objects} recalls the abstract definitions of \enquote{$\Sintegersnn$\-/graded monoid object} and \enquote{$\Sintegersnn$\-/graded module object} (Sec\-tion~\ref{division:preliminaries-graded_monoid_and_module_objects}) as well as the reasons why those are equivalent  to other, more concrete notions under suitable assumptions on the monoidal category (Sec\-tions~\ref{division:preliminaries-monoidal_product_of_graded_objects} and \ref{division:preliminaries-total_objects}).
This is ensued by a discussion of two special kinds of $\Sintegersnn$\-/graded monoid objects: free and commutative ones (Sec\-tions~\ref{division:preliminaries-free_graded_monoid_objects} and \ref{division:preliminaries-commutativity_of_graded_monoid_objects}). Following that, two product constructions of $\Sintegersnn$\-/graded monoid objects are recalled in Sec\-tion~\ref{division:monoidal_products_of_graded_monoid_objects}, the graded tensor product and the Segre product. Finally, Sec\-tion~\ref{division:examples} lists a number of examples of $\Sintegersnn$\-/graded monoid objects from different monoidal catgories to which one may apply $\Thlfunctor$.
    \subsection{Graded monoid and module objects}
    \label{division:preliminaries-graded_monoid_and_module_objects}
    Sometimes it will be convenient to not just speak about $\Sintegersnn$\-/graded monoid and module objects but also about plain $\Sintegersnn$\-/graded objects.
    \subsubsection{Plain graded objects}
    \label{division:preliminaries-graded_monoid_and_module_objects-plain_graded_objects}
By viewing $\Sintegersnn$ as a discrete category, one may for any arbitrary category $\dummycat$, no mo\-noi\-dal structure assumed,  consider the category $\SfunctorcatX{\Sintegersnn}{\dummycat}$ of functors $\Sfromto{\Sintegersnn}{\dummycat}$ and natural transformations between them.
        Since $\Sintegersnn$ only has identity morphisms, an object of $\SfunctorcatX{\Sintegersnn}{\dummycat}$ is the same thing as an  $\Sintegersnn$\-/indexed family $\Ganyobj=(\GanyobjX{\Glength})_{\Glength\in\Sintegersnn}$ of objects of $\dummycat$. The intended interpretation is that such an $\Ganyobj$ represents an \emph{$\Sintegersnn$\-/graded object} of $\dummycat$. And for any $\Glength\in\Sintegersnn$ the object $\GanyobjX{\Glength}$ of $\dummycat$ will be referred to as the \emph{homogeneous component of degree $\Glength$} of $\Ganyobj$. 
    \par
    A morphism $\Sfromto{\Gdomobj}{\Gcodobj}$ of $\SfunctorcatX{\Sintegersnn}{\dummycat}$ is any collection $\Gmorph=(\GmorphX{\Glength})_{\Glength\in\Sintegersnn}$ of morphisms of $\dummycat$ with $\Sxfromto{\GmorphX{\Glength}}{\GdomobjX{\Glength}}{\GcodobjX{\Glength}}$ for any $\Glength\in\Sintegersnn$. No further re\-quire\-ments. The morphism $\GmorphX{\Glength}$ will be called the \emph{$\Glength$\-/component of $\Gmorph$} for any $\Glength\in\Sintegersnn$.  Com\-po\-si\-tion of two morphisms in $\SfunctorcatX{\Sintegersnn}{\dummycat}$ happens by composing their corresponding components in $\dummycat$.
    \par
    Consequently, for each $\Glength\in\Sintegersnn$ one may define an evaluation functor  $\Sxfromto{\Tcomponentfunctor{\dummycat}{\Glength}}{\SfunctorcatX{\Sintegersnn}{\dummycat}}{\dummycat}$ which maps any $\Sintegersnn$\-/graded $\dummycat$\-/object $\Ganyobj$ to its homogeneous part $\GanyobjX{\Glength}$ of degree $\Glength$ and any morphism $\Sxfromto{\Gmorph}{\Gdomobj}{\Gcodobj}$ of $\Sintegersnn$\-/graded $\dummycat$\-/objects to its $\Glength$\-/component $\GmorphX{\Glength}$. 
    \subsubsection{Graded monoid objects}
    \label{division:preliminaries-graded_monoid_and_module_objects-graded_monoid_objects}
    So far, the addition of natural numbers, the monoid operation of $\Sintegersnn$, has been ignored. By taking it into account, $\Sintegersnn$ can be viewed as a discrete strict monoidal category. Hence, for any arbitrary monoidal category $\dummymoncat$  it makes sense to consider the (plain) category $\SmonfunctorcatX{\Sintegersnn}{\dummymoncat}$ of lax monoidal functors $\Sfromto{\Sintegersnn}{\dummymoncat}$ and monoidal natural transformations. In this article, an \emph{$\Sintegersnn$\-/graded monoid object} in $\dummymoncat$ is precisely an object of $\SmonfunctorcatX{\Sintegersnn}{\dummymoncat}$. Of course, $\Sintegersnn$ still has no morphisms. Hence, a lax monoidal functor $\Sfromto{\Sintegersnn}{\dummymoncat}$ is determined uniquely by its values on objects and its monoidal product  coherence transformation. More explicitly, if $\Smonoidalproduct$ is the monoidal product of $\dummymoncat$, then an $\Sintegersnn$\-/graded monoid object in $\dummymoncat$ is any pair $\Galias=(\Gobj,\Gmult)$ of an $\Sintegersnn$\-/graded object $\Gobj$ of $\dummymoncat$ and a family $\Gmult=(\GmultXX{\GlengthI{1}}{\GlengthI{2}})_{(\GlengthI{1},\GlengthI{2})\in\Sintegersnn^{\Ssetmonoidalproduct 2}}$ of morphisms of $\dummymoncat$, the \emph{multiplication (component) cocomponents}, with $\Sxfromto{\GmultXX{\GlengthI{1}}{\GlengthI{2}}}{\GobjX{\GlengthI{1}}\Smonoidalproduct\GobjX{\GlengthI{2}}}{\GobjX{\GlengthI{1}+\GlengthI{2}}}$ for any elements $\GlengthI{1},\GlengthI{2}$ of $\Sintegersnn$ such that the following conditions are met.
    \begin{itemize}
    \item For any elements $\GlengthI{1}, \GlengthI{2}, \GlengthI{3}$ of $\Sintegersnn$
      \begin{IEEEeqnarray*}{rCl}
        \IEEEeqnarraymulticol{3}{l}{
          \GmultXX{\GlengthI{1}+\GlengthI{2}}{\GlengthI{3}}\Scomposition (\GmultXX{\GlengthI{1}}{\GlengthI{2}}\Smonoidalproduct \SidentityO{\GobjX{\GlengthI{3}}})
        }\\
        \hspace{4em}&=&\GmultXX{\GlengthI{1}}{\GlengthI{2}+\GlengthI{3}}\Scomposition (\SidentityO{\GobjX{\GlengthI{1}}}\Smonoidalproduct \GmultXX{\GlengthI{2}}{\GlengthI{3}})\Scomposition \SmonoidalassociatorO{\GobjX{\GlengthI{1}}}{\GobjX{\GlengthI{2}}}{\GobjX{\GlengthI{3}}},
      \end{IEEEeqnarray*}
      where $\Sxfromto{\SmonoidalassociatorO{\GobjX{\GlengthI{1}}}{\GobjX{\GlengthI{2}}}{\GobjX{\GlengthI{3}}}}{(\GobjX{\GlengthI{1}}\Smonoidalproduct\GobjX{\GlengthI{2}})\Smonoidalproduct\GobjX{\GlengthI{3}}}{\GobjX{\GlengthI{1}}\Smonoidalproduct(\GobjX{\GlengthI{2}}\Smonoidalproduct\GobjX{\GlengthI{3}})}$ is the associator of $(\GobjX{\GlengthI{1}},\GobjX{\GlengthI{2}},\GobjX{\GlengthI{3}})$ in $\dummymoncat$.
    \item There exists a (necessarily unique) morphism $\Sxfromto{\GunitX{0}}{\Smonoidalunit}{\GobjX{0}}$, the \emph{$0$\-/component of the unit}, from the monoidal unit $\Smonoidalunit$ of $\dummymoncat$ such that for any $\Glength\in\Sintegersnn$, cumulatively, 
      \begin{IEEEeqnarray*}{rCl}
        \GmultXX{0}{\Glength}\Scomposition(\GunitX{0}\Smonoidalproduct \SidentityO{\GobjX{\Glength}})&=&\SmonoidalleftunitorO{\GobjX{\Glength}},\\
        \GmultXX{\Glength}{0}\Scomposition( \SidentityO{\GobjX{\Glength}}\Smonoidalproduct\GunitX{0})&=&\SmonoidalrightunitorO{\GobjX{\Glength}},
      \end{IEEEeqnarray*}
      where $\Sxfromto{\SmonoidalleftunitorO{\GobjX{\Glength}}}{\Smonoidalunit\Smonoidalproduct \GobjX{\Glength}}{\GobjX{\Glength}}$ and $\Sxfromto{\SmonoidalrightunitorO{\GobjX{\Glength}}}{\GobjX{\Glength}\Smonoidalproduct\Smonoidalunit}{\GobjX{\Glength}}$ are the left respectively right unitors of $\GobjX{\Glength}$ in $\dummymoncat$.
    \end{itemize}
These conditions are precisely the monoidal coherence laws a monoidal functor $\Sfromto{\Sintegersnn}{\dummymoncat}$ is required to abide by. 
    \par
    Unsurprisingly, morphisms $\Sfromto{\domalias}{\codalias}$ between $\Sintegersnn$\-/graded monoid objects $\domalias$ and $\codalias$ are exactly monoidal natural transformations $\Stwofromto{\domalias}{\codalias}$ if $\domalias$ and $\codalias$ are seen as monoidal functors $\Sfromto{\Sintegersnn}{\dummymoncat}$. Explicitly, if $\domalias=(\domobj,\dommult)$ and $\codalias=(\codobj,\codmult)$ and if $\domunitX{0}$ and $\codunitX{0}$ are the $0$\-/components of the units of $\domalias$ and $\codalias$, respectively, then  a \emph{morphism $\Sxfromto{\Gmonmorph}{\domalias}{\codalias}$ of $\Sintegersnn$\-/graded monoid objects in $\dummymoncat$} is precisely a morphism $\Sfromto{\domobj}{\codobj}$ of $\Sintegersnn$\-/graded objects of $\dummymoncat$ such that the following are true.
    \begin{itemize}
    \item $\codmultXX{\GlengthI{1}}{\GlengthI{2}}\Scomposition (\GmonmorphX{\GlengthI{1}}\Smonoidalproduct \GmonmorphX{\GlengthI{2}})=\GmonmorphX{\GlengthI{1}+\GlengthI{2}}\Scomposition \dommultXX{\GlengthI{1}}{\GlengthI{2}}$ for any elements $\GlengthI{1}$, $\GlengthI{2}$ of $\Sintegersnn$.
    \item $\codunitX{0}=\GmonmorphX{0}\Scomposition\domunitX{0}$.
    \end{itemize}
    \par
    An $\Sintegersnn$\-/graded monoid object $\Galias$ in $\dummymoncat$ is said to be \emph{connected} if, when viewed as a lax monoidal functor $\Sfromto{\Sintegersnn}{\dummymoncat}$, its unit coherence morphism is invertible. Equivalently, $\Galias$ is connected if and only if the $0$-component of its unit $\Galias$ is an isomorphism.

    \subsubsection{Graded module objects}
    \label{division:preliminaries-graded_monoid_and_module_objects-graded_module_objects}    
    Any $\Sintegersnn$\-/graded monoid object $\Galias=(\Gobj,\Gmult)$ in any monoidal category $\dummymoncat$ bestows on $\dummymoncat$ the  structure of a lax right $\Sintegersnn$\-/module category. The right action is the functor $\Sfromto{\dummymoncat\Ssetmonoidalproduct\Sintegersnn}{\dummymoncat}$ with $(\Ganyobj,\Glength)\mapsto \Ganyobj\Smonoidalproduct\GobjX{\Glength}$ and $(\Ganymorph,\SidentityO{\Glength})\mapsto  \Ganymorph\Smonoidalproduct\SidentityO{\GobjX{\Glength}}$ for any $\Glength\in\Sintegersnn$, any object $\Ganyobj$ and any morphism $\Ganymorph$ of $\dummymoncat$. For any elements $\GlengthI{1},\GlengthI{2}$ of $\Sintegersnn$ and any object $\Ganyobj$ of $\dummymoncat$ the $(\Ganyobj,\GlengthI{1},\GlengthI{2})$\-/component $\Sfromto{(\Ganyobj\Smonoidalproduct\GobjX{\GlengthI{1}})\Smonoidalproduct\GobjX{\GlengthI{2}}}{\Ganyobj\Smonoidalproduct\GobjX{\GlengthI{1}+\GlengthI{2}}}$ of the lax associator is $(\SidentityO{\Ganyobj}\Smonoidalproduct\GmultXX{\GlengthI{1}}{\GlengthI{2}})\Scomposition \SmonoidalassociatorO{\Ganyobj}{\GobjX{\GlengthI{1}}}{\GobjX{\GlengthI{2}}}$, where $\SmonoidalassociatorO{\Ganyobj}{\GobjX{\GlengthI{1}}}{\GobjX{\GlengthI{2}}}$ is the associator in $\dummymoncat$. For any object $\Ganyobj$ of $\dummymoncat$ the $\Ganyobj$\-/component $\Sfromto{\Ganyobj}{\Ganyobj\Smonoidalproduct\GobjX{0}}$ of the lax unitor is $(\SidentityO{\Ganyobj}\Smonoidalproduct \GunitX{0})\Scomposition \SmonoidalrightunitorO{\Ganyobj}\SinverseP$, where $\GunitX{0}$ is the $0$\-/component of the unit of $\Galias$ and where $\SmonoidalrightunitorO{\Ganyobj}$ is the right unitor of $\Ganyobj$ in $\dummymoncat$.
    \par
    Since $\Sintegersnn$ is also a right lax module category over itself it is then possible to consider the category $\SmodulefunctorcatX{\Sintegersnn}{\Galias}{\Sintegersnn}$ of lax $\Sintegersnn$\-/equivariant functors $\Sfromto{\Sintegersnn}{\context}$ and $\Sintegersnn$\-/equivariant natural transformations. An \emph{$\Sintegersnn$\-/graded right $\Galias$\-/module object} in $\dummymoncat$ is then exactly an object of  $\SmodulefunctorcatX{\Sintegersnn}{\Galias}{\Sintegersnn}$. Unpacked, this definition means that an $\Sintegersnn$\-/graded $\Galias$\-/module object is precisely any pair $(\Gmodobj,\Gaction)$ of an $\Sintegersnn$\-/graded $\dummymoncat$\-/object $\Gmodobj$ and a family $\Gaction=(\GactionXX{\GlengthI{1}}{\GlengthI{2}})_{(\GlengthI{1},\GlengthI{2})\in\Sintegersnn^{\Ssetmonoidalproduct 2}}$ of morphisms of $\dummymoncat$, the \emph{right action (component) cocomponents}, with  $\Sxfromto{\GactionXX{\GlengthI{1}}{\GlengthI{2}}}{\GmodobjX{\GlengthI{1}}\Smonoidalproduct\GobjX{\GlengthI{2}}}{\GmodobjX{\GlengthI{1}+\GlengthI{2}}}$ for any elements $\GlengthI{1},\GlengthI{2}$ of $\Sintegersnn$ such that the following are true. 
    \begin{itemize}
    \item For any elements $\GlengthI{1},\GlengthI{2},\GlengthI{3}$ of $\Sintegersnn$
      \begin{IEEEeqnarray*}{rCl}
        \IEEEeqnarraymulticol{3}{l}{
          \GactionXX{\GlengthI{1}+\GlengthI{2}}{\GlengthI{3}}\Scomposition (\GactionXX{\GlengthI{1}}{\GlengthI{2}}\Smonoidalproduct \SidentityO{\GobjX{\GlengthI{3}}})
}\\          \hspace{4em}&=&\GactionXX{\GlengthI{1}}{\GlengthI{2}+\GlengthI{3}}\Scomposition(\SidentityO{\GmodobjX{\GlengthI{1}}}\Smonoidalproduct \GmultXX{\GlengthI{2}}{\GlengthI{3}})\Scomposition \SmonoidalassociatorO{\GmodobjX{\GlengthI{1}}}{\GobjX{\GlengthI{2}}}{\GobjX{\GlengthI{3}}} ,
     \end{IEEEeqnarray*}
     where $\Sxfromto{\SmonoidalassociatorO{\GmodobjX{\GlengthI{1}}}{\GobjX{\GlengthI{2}}}{\GobjX{\GlengthI{3}}}}{(\GmodobjX{\GlengthI{1}}\Smonoidalproduct\GobjX{\GlengthI{2}})\Smonoidalproduct\GobjX{\GlengthI{3}}}{\GmodobjX{\GlengthI{1}}\Smonoidalproduct(\GobjX{\GlengthI{2}}\Smonoidalproduct\GobjX{\GlengthI{3}})}$  is the associator of $(\GmodobjX{\GlengthI{1}},\GobjX{\GlengthI{2}},\GobjX{\GlengthI{3}})$ in $\context$, and
   \item For any $\Glength\in\Sintegersnn$
     \begin{IEEEeqnarray*}{rCl}
      \GactionXX{\Glength}{0}\Scomposition (\SidentityO{\GmodobjX{\Glength}}\Smonoidalproduct\GunitX{0})=\SmonoidalrightunitorO{\GmodobjX{\Glength}},  
     \end{IEEEeqnarray*}
   where  $\Sxfromto{\SmonoidalrightunitorO{\GmodobjX{\Glength}}}{\GmodobjX{\Glength}\Smonoidalproduct\Smonoidalunit}{\GmodobjX{\Glength}}$  is the right unitor of $\GmodobjX{\Glength}$ in $\context$.
 \end{itemize}
 \par 
    Given any $\Sintegersnn$\-/graded right $\Galias$\-/module objects $\dommod=(\dommodobj,\domaction)$ and $\codmod=(\codmodobj,\codaction)$ in $\context$, a morphism $\Sxfromto{\Gmodmorph}{\dommod}{\codmod}$ of $\Sintegersnn$\-/graded right $\Galias$\-/module objects in $\context$ is any morphism $\Sfromto{\dommodobj}{\codmodobj}$ of $\Sintegersnn$\-/graded objects in $\context$ such that for any elements $\GlengthI{1},\GlengthI{2}$ of $\Sintegersnn$
    \begin{IEEEeqnarray*}{rCl}
      \codactionXX{\GlengthI{1}}{\GlengthI{2}}\Scomposition (\GmodmorphX{\GlengthI{1}}\Smonoidalproduct \SidentityO{\GobjX{\GlengthI{2}}})=\GmodmorphX{\GlengthI{1}+\GlengthI{2}}\Scomposition \domactionXX{\GlengthI{1}}{\GlengthI{2}}.
    \end{IEEEeqnarray*}
    Of course, this is precisely what it means for $\Gmodmorph$ to be a morphism $\Sfromto{\dommod}{\codmod}$ in $\SmodulefunctorcatX{\Sintegersnn}{\Galias}{\Sintegersnn}$, i.e., an $\Sintegersnn$\-/equivariant natural transformation $\Stwofromto{\dommod}{\codmod}$.
    \par
    An analogous definition yields left $\Sintegersnn$\-/graded $\Galias$\-/module objects in $\dummymoncat$. However, only right modules will be considered in this article.

    \subsection{Monoidal product of graded objects}
    \label{division:preliminaries-monoidal_product_of_graded_objects}    
    The abstract definitions of $\Sintegersnn$\-/graded monoid and module objects in $\dummymoncat$ can be reformulated if the monoidal category $\dummymoncat$ is sufficiently cocomplete and its monoidal product $\Smonoidalproduct$ sufficiently right\-/exact.  Suppose temporarily that
    \begin{itemize}
    \item $\dummymoncat$ has all finite coproducts, including an initial object, and
    \item  $\Smonoidalproduct$ \emph{distributes over finite coproducts}, meaning that 
      for any object $\dummyobject$ of $\dummymoncat$ the endofunctors $(\Sargph)\Smonoidalproduct\dummyobject$ and $\dummyobject\Smonoidalproduct(\Sargph)$ of $\dummymoncat$ preserve finite coproduts, including initial objects. 
    \end{itemize}

    \subsubsection{Day convolution}
    \label{division:preliminaries-monoidal_product_of_graded_objects-day_convolution}        
    Under these assumptions,  the category $\SfunctorcatX{\Sintegersnn}{\dummymoncat}$ of plain functors $\Sfromto{\Sintegersnn}{\dummymoncat}$ will be considered a monoidal category by virtue of Day convolution (the theory of which was developed in \cite{Day1970}). A \emph{Day convolution} or \emph{Cauchy product} with respect to $\Smonoidalproduct$ is any monoidal category structure (with implicit associators and unitors, and with monoidal product $\dayconv$) on $\SfunctorcatX{\Sintegersnn}{\dummymoncat}$ with the following property:
There exists a collection of morphisms $\daycoprojX{\Gleftobj}{\Grightobj}{\GlengthI{1}}{\GlengthI{2}}$ of $\dummymoncat$, one for any combination of pairs  $(\Gleftobj,\Grightobj)$ and $(\GlengthI{1},\GlengthI{2})$ of objects of $\SfunctorcatX{\Sintegersnn}{\dummymoncat}$ and elements of $\Sintegersnn$, respectively, such that the following are true.
\begin{itemize}
\item For any objects $\Gleftobj$, $\Grightobj$ of $\SfunctorcatX{\Sintegersnn}{\dummymoncat}$ and any $\Glength\in\Sintegersnn$ the family of all $\daycoprojX{\Gleftobj}{\Grightobj}{\GlengthI{1}}{\GlengthI{2}}$, acting as coprojections $\Sfromto{\GleftobjX{\GlengthI{1}}\otimes \GrightobjX{\GlengthI{2}}}{(\Gleftobj\dayconvX\Grightobj)_{\Glength}}$, indexed by all pairs $(\GlengthI{1},\GlengthI{2})$ of elements of $\Sintegersnn$ with $\GlengthI{1}+\GlengthI{2}=\Glength$ exhibits the homogeneous component $(\Gleftobj\dayconvX\Grightobj)_{\Glength}$ of the $\Sintegersnn$\-/graded object $\Gleftobj\dayconvX\Grightobj$ of $\dummymoncat$ as a coproduct in $\dummymoncat$ of the family of objects $\GleftobjX{\GlengthI{1}}\otimes \GrightobjX{\GlengthI{2}}$ indexed by all pairs $(\GlengthI{1},\GlengthI{2})$ of elements of  $\Sintegersnn$ with $\GlengthI{1}+\GlengthI{2}=\Glength$. 
\item For any two morphisms $\Sxfromto{\Gleftmorph}{\Gleftdomobj}{\Gleftcodobj}$ and $\Sxfromto{\Grightmorph}{\Grightdomobj}{\Grightcodobj}$ of $\SfunctorcatX{\Sintegersnn}{\dummymoncat}$ and any $\Glength\in\Sintegersnn$ the component $(\Gleftmorph\dayconvX\Grightmorph)_{\Glength}$ of the monoidal product $\Gleftmorph\dayconvX\Grightmorph$ is the unique morphism in $\dummymoncat$ with
\begin{IEEEeqnarray*}{rCl}
 (\Gleftmorph\dayconvX\Grightmorph)_{\Glength}\Scomposition \daycoprojX{\Gleftdomobj}{\Grightdomobj}{\GlengthI{1}}{\GlengthI{2}}=\daycoprojX{\Gleftcodobj}{\Grightcodobj}{\GlengthI{1}}{\GlengthI{2}}\Scomposition (\GleftmorphX{\GlengthI{1}}\Smonoidalproduct\GrightmorphX{\GlengthI{2}}).
\end{IEEEeqnarray*}
for any elements $\GlengthI{1}$, $\GlengthI{2}$ of $\Sintegersnn$ with $\GlengthI{1}+\GlengthI{2}=\Glength$.
\item The homogeneous component $\dayunitX{0}$ of the monoidal unit $\dayunit$  is given by the monoidal unit $\Smonoidalunit$ of $\dummymoncat$, while $\dayunitX{\Glength}$ is an initial object in $\context$ for any $\Glength\in\Sintegersp$.
\item The homogeneous components of the associators and unitors are the unique morphisms induced by the universal properties of the coproducts and the corresponding structural isomorphisms of $\dummymoncat$.
\end{itemize}
Day convolution is unique up to monoidal equivalence.
\subsubsection{Monoid objects with respect to Day convolution}    \label{division:preliminaries-monoidal_product_of_graded_objects-monoid_objects_with_respect_to_day_convolution}        
By the nature of coproducts, for any objects $\Gleftdomobj,\Grightdomobj, \Gcodobj$ of $\SfunctorcatX{\Sintegersnn}{\dummymoncat}$ any morphism $\Sxfromto{\Gmorph}{\Gleftdomobj\dayconvX\Grightdomobj}{\Gcodobj}$ can be specified completely by its  \emph{(component) cocomponents}. I.e., it is enough to give for any elements $\GlengthI{1},\GlengthI{2}$ of $\Sintegersnn$ the morphism $\GmorphX{\GlengthI{1}+\GlengthI{2}}\Scomposition \daycoprojX{\Gleftdomobj}{\Grightdomobj}{\GlengthI{1}}{\GlengthI{2}}$, referred to as $\GmorphXX{\GlengthI{1}}{\GlengthI{2}}$. Such a component cocomponent $\Sxfromto{\GmorphXX{\GlengthI{1}}{\GlengthI{2}}}{\GleftdomobjX{\GlengthI{1}}\Smonoidalproduct\GrightdomobjX{\GlengthI{2}}}{\GcodobjX{\GlengthI{1}+\GlengthI{2}}}$ is not to be confused with the component $\Sxfromto{\GmorphX{\GlengthI{1}+\GlengthI{2}}}{(\Gleftdomobj\dayconvX\Grightdomobj)_{\GlengthI{1}+\GlengthI{2}}}{\GcodobjX{\GlengthI{1}+\GlengthI{2}}}$ itself. Similarly, any morphism $\Sfromto{\dayunit}{\Gcodobj}$ is fully determined by its $0$\-/component $\Sfromto{\Smonoidalunit}{\GcodobjX{0}}$.
\par
In particular, for any $\Sintegersnn$\-/graded monoid object $\Galias=(\Gobj,\Gmult)$ in $\dummymoncat$, the  family  $\Gmult=(\GmultXX{\GlengthI{1}}{\GlengthI{2}})_{(\GlengthI{1},\GlengthI{2})\in\Sintegersnn^{\Ssetmonoidalproduct 2}}$ assembles into an actual morphism $\Sxfromto{(\GmultX{\Glength})_{\Glength\in\Sintegersnn}}{\Gobj\dayconvX\Gobj}{\Gobj}$ of $\SfunctorcatX{\Sintegersnn}{\dummymoncat}$, henceforth also denoted by $\Gmult$, with $\GmultX{\GlengthI{1}+\GlengthI{2}}\Scomposition\daycoprojX{\Gobj}{\Gobj}{\GlengthI{1}}{\GlengthI{2}}=\GmultXX{\GlengthI{1}}{\GlengthI{2}}$ for any elements $\GlengthI{1},\GlengthI{2}$ of $\Sintegersnn$. The name \enquote{multiplication component cocomponents} is now justified since $(\GmultXX{\GlengthI{1}}{\GlengthI{2}})_{(\GlengthI{1},\GlengthI{2})\in\Sintegersnn^{\Ssetmonoidalproduct 2}}$ actually are the component cocomponents of $\Gmult=(\GmultX{\Glength})_{\Glength\in\Sintegersnn}$.  The assumptions on $\Gmult$  ensure  $\Gmult\Scomposition (\Gmult\dayconvX \SidentityO{\Gobj})=\Gmult\Scomposition ( \SidentityO{\Gobj}\dayconvX\Gmult)\Scomposition \dayassociatorO{\Gobj}{\Gobj}{\Gobj}$, where $\dayassociatorO{\Gobj}{\Gobj}{\Gobj}$ is the associator of $(\Gobj,\Gobj,\Gobj)$ of Day convolution.
Likewise, if $\GunitX{0}$ is the $0$\-/component of the unit of $\Galias$, then there is now a unique morphism $\Sxfromto{\Gunit}{\dayunit}{\Gobj}$ of $\SfunctorcatX{\Sintegersnn}{\dummymoncat}$ whose $0$\-/component is $\GunitX{0}$. And, the equations satisfied by $\GunitX{0}$ imply $\Gmult\Scomposition (\Gunit\Smonoidalproduct\SidentityO{\Gobj})=\dayleftunitorO{\Gobj}$ and  $\Gmult\Scomposition (\SidentityO{\Gobj}\Smonoidalproduct\Gunit)=\dayrightunitorO{\Gobj}$, where $\dayleftunitorO{\Gobj}$ and $\dayrightunitorO{\Gobj}$, respectively,   are the left and  right unitors of $\Gobj$ with respect to Day convolution.
\par
\newcommand{\Sterminalcat}{\mathbf{I}}
In other words, if $\dummymoncat$ has finite coproducts and $\Smonoidalproduct$ distributes over them, $\SmonfunctorcatX{\Sintegersnn}{\dummymoncat}$ is  equivalent to the category of monoid objects in $\SfunctorcatX{\Sintegersnn}{\dummymoncat}$ with respect to Day convolution. If $\Sterminalcat$ is the terminal monoidal category, this is an equivalence $\SmonfunctorcatX{\Sterminalcat}{\SfunctorcatX{\Sintegersnn}{\dummymoncat}}\cong \SmonfunctorcatX{\Sintegersnn}{\dummymoncat}$ since lax monoidal functors from $\Sterminalcat$ into any monoidal category are precisely monoid objects in that monoidal category.
\subsubsection{Module objects with respect to Day convolution}
    \label{division:preliminaries-monoidal_product_of_graded_objects-module_objects_with_respect_to_day_convolution}        
In the same way that the multiplication component cocomponents actually deserve their name in the presense of Day convolution, the right action component cocomponents $\Gaction=(\GactionXX{\GlengthI{1}}{\GlengthI{2}})_{(\GlengthI{1},\GlengthI{2})\in\Sintegersnn^{\Ssetmonoidalproduct 2}}$ of any $\Sintegersnn$\-/graded right $\Galias$\-/module object $\Gmod=(\Gmodobj,\Gaction)$ in $\dummymoncat$ assemble into a morphism $\Sxfromto{(\GactionX{\Glength})_{\Glength\in\Sintegersnn}}{\Gmodobj\dayconvX\Gobj}{\Gmodobj}$ of $\SfunctorcatX{\Sintegersnn}{\dummymoncat}$ with $\GactionX{\GlengthI{1}+\GlengthI{2}}\Scomposition\daycoprojX{\Gmodobj}{\Gobj}{\GlengthI{1}}{\GlengthI{2}}=\GactionXX{\GlengthI{1}}{\GlengthI{2}}$ for any elements $\GlengthI{1},\GlengthI{2}$ of $\Sintegersnn$. Writing $\Gaction$ for $(\GactionX{\Glength})_{\Glength\in\Sintegersnn}$, one moreover concludes $\Gaction\Scomposition (\Gaction\dayconvX\SidentityO{\Gobj})=\Gaction\Scomposition (\SidentityO{\Gmodobj}\dayconvX\Gmult)\Scomposition \dayassociatorO{\Gmodobj}{\Gobj}{\Gobj}$, where $\dayassociatorO{\Gmodobj}{\Gobj}{\Gobj}$ is the associator of $(\Gmodobj,\Gobj,\Gobj)$ of Day convolution. Likewise, $\Gaction\Scomposition (\SidentityO{\Gmodobj}\dayconv\Gunit)= \dayrightunitorO{\Gmodobj}$, where $\dayrightunitorO{\Gmodobj}$ is the right unitor of $\Gmodobj$ of Day convolution.
\par
Hence, the equivalence between $\SmonfunctorcatX{\Sintegersnn}{\dummymoncat}$ and the category of monoid objects in $\SfunctorcatX{\Sintegersnn}{\dummymoncat}$ can be extended to an equivalence between $\SmodulefunctorcatX{\Sintegersnn}{\Galias}{\Sintegersnn}$ and the category of  $\Galias$\-/module objects in $\SfunctorcatX{\Sintegersnn}{\dummymoncat}$.

\subsection{Total objects}
    \label{division:preliminaries-total_objects}        
As pointed out earlier, $\Sintegersnn$\-/graded objects are mere $\Sintegersnn$\-/indexed families of individual base objects. Generally, there is no actual combined object uniting all the homogeneous components into one. Such total objects only exist under further assumption about the base category.
\par
\subsubsection{Existence of total objects}
    \label{division:preliminaries-total_objects-existence_of_total_objects}        
    If $\dummycat$ is an arbitrary category with countable coproducts, 
    one may choose a \emph{total object functor} $\Sxfromto{\coprodmakerC{\context}}{\SfunctorcatX{\Sintegersnn}{\dummycat}}{\dummycat}$ with the following properties. There exists a collection of morphisms $\coprodmakercoprojX{\Ganyobj}{\Glength}$, one for each object $\Ganyobj$ of $\SfunctorcatX{\Sintegersnn}{\dummycat}$ and element $\Glength$ of $\Sintegersnn$, such that the following are true.
    \begin{itemize}
    \item For any object $\Ganyobj$ of $\SfunctorcatX{\Sintegersnn}{\dummycat}$ the morphisms $(\coprodmakercoprojX{\Ganyobj}{\Glength})_{\Glength\in\Sintegersnn}$, acting as coprojections, exhibit $\coprodmakerC{\context}(\Ganyobj)$ as a coproduct of $(\GanyobjX{\Glength})_{\Glength\in\Sintegersnn}$ in $\dummycat$. 
    \item For any morphism $\Sxfromto{\Gmorph}{\Gdomobj}{\Gcodobj}$ of $\SfunctorcatX{\Sintegersnn}{\dummycat}$ the morphism $\coprodmakerC{\context}(\Gmorph)$ of $\dummycat$ is the unique one with $\coprodmakerC{\context}(\Gmorph)\Scomposition \coprodmakercoprojX{\Gdomobj}{\Glength}=\coprodmakercoprojX{\Gcodobj}{\Glength}\Scomposition\GmorphX{\Glength}$ for any $\Glength\in\Sintegersnn$.
    \end{itemize}
    A total object functor is essentially unique in the obvious sense.
    \subsubsection{Monoidality of the total objects functor}
    \label{division:preliminaries-total_objects-monoidality_of_the_total_objects_functor}          
    In the case of a monoidal category $\dummymoncat$ with countable coproducts whose monoidal product $\Smonoidalproduct$ distributes over finite coproducts, a total object functor $\Sxfromto{\coprodmakerC{\context}}{\SfunctorcatX{\Sintegersnn}{\dummymoncat}}{\dummymoncat}$ can  be given the structure of an oplax monoidal functor (with respect to Day convolution on $\SfunctorcatX{\Sintegersnn}{\dummymoncat}$).
If $\Smonoidalproduct$ \emph{distributes over countable coproducts} (meaning that $(\Sargph)\Smonoidalproduct\dummyobject$ and $\dummyobject\Smonoidalproduct(\Sargph)$ also preserve countably infinite coproducts for any object $\dummyobject$ of $\dummymoncat$), then $\coprodmakerC{\context}$ is actually strong monoidal. Its monoidal structure is then determined by the following conditions.
    \begin{itemize}
    \item For any objects $\Gleftobj$, $\Grightobj$ of $\SfunctorcatX{\Sintegersnn}{\dummymoncat}$ the product coherence morphism $\Sxfromto{\SmonoidalfunctorproductcoherenceCO{(\coprodmakerC{\context})}{\Gleftobj}{\Grightobj}}{\coprodmakerC{\context}(\Gleftobj)\Smonoidalproduct \coprodmakerC{\context}(\Grightobj)}{\coprodmakerC{\context}(\Gleftobj\dayconvX\Grightobj)}$ of $\context$ is the unique one with
      \begin{IEEEeqnarray*}{rCl}
        \IEEEeqnarraymulticol{3}{l}{
          \SmonoidalfunctorproductcoherenceCO{(\coprodmakerC{\context})}{\Gleftobj}{\Grightobj}\Scomposition (\coprodmakercoprojX{\Gleftobj}{\GlengthI{1}}\Smonoidalproduct \coprodmakercoprojX{\Gleftobj}{\GlengthI{2}})
        }\\
        \hspace{8em}&=&\coprodmakercoprojX{\Gleftobj\dayconvX\Grightobj}{\GlengthI{1}+\GlengthI{2}}\Scomposition \daycoprojX{\Gleftobj}{\Grightobj}{\GlengthI{1}}{\GlengthI{2}}
      \end{IEEEeqnarray*}
       for any elements $\GlengthI{1}$, $\GlengthI{2}$ of $\Sintegersnn$.
    \item The unit coherence morphism $\Sxfromto{\SmonoidalfunctorunitcoherenceC{(\coprodmakerC{\context})}}{\Smonoidalunit}{\coprodmakerC{\context}(\dayunit)}$ is exactly $\coprodmakercoprojX{\dayunit}{0}$.
    \end{itemize}
    \par
    \subsubsection{Total graded monoid  objects}
    \label{division:preliminaries-total_objects-total_graded_monoid_objects}            
The lax monoidal functor structure of $\coprodmakerC{\context}$ enables pushing forward monoid objects in $\SfunctorcatX{\Sintegersnn}{\dummymoncat}$ with $\coprodmakerC{\context}$ to monoid objects in $\dummymoncat$. Explicitly, for any $\Sintegersnn$\-/graded monoid object $\Galias=(\Gobj,\Gmult)$ in $\dummymoncat$, seen as a monoid object in $\SfunctorcatX{\Sintegersnn}{\dummymoncat}$ with respect to Day convolution,  the pair $(\coprodmakerC{\context}(\Gobj),\coprodmakerC{\context}(\Gmult)\Scomposition \SmonoidalfunctorproductcoherenceCO{(\coprodmakerC{\context})}{\Gobj}{\Gobj})$ is a monoid object in $\dummymoncat$. In many contexts it is this monoid object that is regarded as fundamental, with  $(\Gobj,\Gmult)$ seen as the extra structure of an $\Sintegersnn$\-/grading.
\subsubsection{Total graded module objects}
    \label{division:preliminaries-total_objects-total_graded_module_objects}
Analogously to $\Sintegersnn$\-/graded monoid objects $\Galias=(\Gobj,\Gmult)$ in $\dummymoncat$, it is also possible to push forward $\Sintegersnn$\-/graded right $\Galias$\-/module objects $\Gmod=(\Gmodobj,\Gaction)$ in $\dummymoncat$. If $\Gmod$ is seen as a right $\Galias$\-/module object in $\SfunctorcatX{\Sintegersnn}{\dummymoncat}$ with respect to Day convolution, then $(\coprodmakerC{\context}(\Gmodobj),\coprodmakerC{\context}(\Gaction)\Scomposition\SmonoidalfunctorproductcoherenceCO{(\coprodmakerC{\context})}{\Gmodobj}{\Gobj})$ is assured to be a right  $(\coprodmakerC{\context}(\Gobj),\coprodmakerC{\context}(\Gmult)\Scomposition \SmonoidalfunctorproductcoherenceCO{(\coprodmakerC{\context})}{\Gobj}{\Gobj})$\-/module object in $\dummymoncat$.
\subsection{Free graded monoid objects}
\label{division:preliminaries-free_graded_monoid_objects}
There are different senses of the word in which $\Sintegersnn$\-/graded monoid objects can be \enquote{free}. 
An $\Sintegersnn$\-/graded monoid object $\Galias=(\Gobj,\Gmult)$ in any monoidal category $\dummymoncat$ is said to be \emph{freely generated in degree $1$} if $\Galias$ is not just a lax monoidal functor $\Sfromto{\Sintegersnn}{\dummymoncat}$ but a strong monoidal one. Equivalently, both the multiplication component cocomponents $\Sxfromto{\GmultXX{\GlengthI{1}}{\GlengthI{2}}}{\GobjX{\GlengthI{1}}\Smonoidalproduct\GobjX{\GlengthI{2}}}{\GobjX{\GlengthI{1}+\GlengthI{2}}}$ for  any elements $\GlengthI{1},\GlengthI{2}$ of $\Sintegersnn$ and the $0$\-/component $\Sxfromto{\GunitX{0}}{\Smonoidalunit}{\GobjX{0}}$ of its unit need to be invertible.
In other words, the category of $\Sintegersnn$\-/graded monoid objects in $\dummymoncat$ freely generated in degree $1$ is the full subcategory $\SstrongmonfunctorcatX{\Sintegersnn}{\dummymoncat}$ of $\SmonfunctorcatX{\Sintegersnn}{\dummymoncat}$ on strong monoidal functors. Free generation in degree $1$ in particular implies connectedness.
\par
\newcommand{\freepar}[1]{P_{#1}}
Because $\Sintegersnn$ is the free strict monoidal category on a single object, strong monoidal functors $\Sfromto{\Sintegersnn}{\dummymoncat}$ are essentially determined by their value at $1$. More precisely, composing the forgetful functor $\Sfromto{\SstrongmonfunctorcatX{\Sintegersnn}{\dummymoncat}}{\SfunctorcatX{\Sintegersnn}{\dummymoncat}}$ with the evaluation  $\Tcomponentfunctor{\dummymoncat}{1}$ at $1$ yields an equivalence $\Sfromto{ \SstrongmonfunctorcatX{\Sintegersnn}{\dummymoncat}}{\dummymoncat}$ between objects of $\dummymoncat$ and $\Sintegersnn$\-/graded monoid objects in $\dummymoncat$ freely generated in degree $1$. More generally, the composition of the forgetful functor $\Sfromto{\SmonfunctorcatX{\Sintegersnn}{\dummymoncat}}{\SfunctorcatX{\Sintegersnn}{\dummymoncat}}$ with
$\Tcomponentfunctor{\dummymoncat}{1}$ is a right adjoint functor. 
For each $\Gnumber\in\Sintegersnn$ let  $\trees{\Gnumber}$ be the set of isomorphism classes of \emph{proper binary trees} with $\Gnumber$ leaves, i.e., parenthesizations of $\Gnumber$ inputs to a binary operation. More explicitly, let $\trees{1}\Seqpd \{\rootofallroots\}$ and $\trees{\Gnumber}\Seqpd \bigcup_{\Gcounter=1}^{\Gnumber-1}(\trees{\Gnumber-\Gcounter}\Ssetmonoidalproduct\trees{\Gcounter} )$ for $2\leq \Gnumber$. 
For example, the only element $(\rootofallroots,\rootofallroots)$ of $\trees{2}=\trees{1}\Ssetmonoidalproduct\trees{1}$ represents the unique way of applying a binary operation to two inputs, while the two elements $((\rootofallroots,\rootofallroots),\rootofallroots)$ and $(\rootofallroots,(\rootofallroots,\rootofallroots))$ of $\trees{3}=(\trees{2}\Ssetmonoidalproduct\trees{1})\cup(\trees{1}\Ssetmonoidalproduct \trees{2})$ correspond to the two possible parenthesizations of three inputs.
Then one obtains a functor  $\Sxfromto{\freefunctorC{\dummymoncat}}{\dummymoncat}{\SmonfunctorcatX{\Sintegersnn}{\dummymoncat}}$ which is left adjoint to the composition of the forgetful functor $\Sfromto{\SmonfunctorcatX{\Sintegersnn}{\dummymoncat}}{\SfunctorcatX{\Sintegersnn}{\dummymoncat}}$ with
$\Tcomponentfunctor{\dummymoncat}{1}$ whenever there is for each $\Glength\in\Sintegersnn$ some $\freepar{\Glength}\in \trees{\Glength}$ such that the following are true. 
  \begin{itemize}
  \item For any object $\inputobj$ of $\dummymoncat$ the image $\freefunctorCX{\dummymoncat}{\inputobj}$ is the pair $(\Gobj,\Gmult)$ where  $\Gobj$ is the $\Sintegersnn$\-/graded $\dummymoncat$\-/object where $\GobjX{\Glength}$ is the parenthesization $\freepar{\Glength}$ of $\inputobj^{\Smonoidalproduct \Glength}$ for any $\Glength\in\Sintegersnn$ (which means $\GobjX{0}=\Smonoidalunit$ in particular), and where $\Gmult$ is the $\Sintegersnn^{\Ssetmonoidalproduct 2}$\-/indexed family of $\dummymoncat$\-/morphisms $\Sxfromto{\GmultXX{\GlengthI{1}}{\GlengthI{2}}}{\GobjX{\GlengthI{1}}\Smonoidalproduct\GobjX{\GlengthI{2}} }{\GobjX{\GlengthI{1}+\GlengthI{2}}}$  of $\dummymoncat$ where $\GmultXX{\GlengthI{1}}{\GlengthI{2}}$ is the reassociation isomorphism $\Sfromto{(\freepar{\GlengthI{1}},\freepar{\GlengthI{2}})}{\freepar{\GlengthI{1}+\GlengthI{2}}}$  of $(\inputobj,\ldots,\inputobj)$  for any elements $\GlengthI{1}$, $\GlengthI{2}$ of $\Sintegersnn$.
\item The image $\freefunctorCX{\dummymoncat}{\inputmorph}$ of any  morphism $\inputmorph$ of $\dummymoncat$ is the $\Sintegersnn$\-/indexed family of $\dummymoncat$\-/morphisms where   $(\freefunctorCX{\dummymoncat}{\inputmorph})_{\Glength}$ is the parenthesization $\freepar{\Glength}$ of  $\inputmorph^{\Smonoidalproduct\Glength}$ for any $\Glength\in\Sintegersnn$.
\end{itemize}
\par
Another sense in which $\Sintegersnn$\-/graded monoid objects can be \enquote{free} will play a role only in Section~\ref{division:via_generators_and_relations} and will be discussed there.

 \subsection{Commutativity of graded monoid objects}
 \label{division:preliminaries-commutativity_of_graded_monoid_objects}
 Like $\Sintegersnn$\-/graded monoid objects can be defined in any monoidal category, commutative ones make sense in any symmetric monoidal category.
\subsubsection{Commutative graded monoid objects}
\label{division:preliminaries-commutativity_of_graded_monoid_objects_commutative_graded_monoid_objects}
Because the addition of $\Sintegersnn$ is commutative, $\Sintegersnn$ can be viewed as a discrete symmetric monoidal category.  Therefore, 
one may call any $\Sintegersnn$\-/graded  monoid object $\Galias$ in any symmetric monoidal category $\dummysymmoncat$ \emph{commutative} if $\Galias$ is symmetric when interpreted as a lax monoidal functor $\Sfromto{\Sintegersnn}{\dummysymmoncat}$. Explicitly, if $\Sbraiding$ is the symmetry of $\dummysymmoncat$, then  $\Galias=(\Gobj,\Gmult)$ is commutative if and only if for any elements $\GlengthI{1},\GlengthI{2}$ of $\Sintegersnn$
\begin{IEEEeqnarray*}{rCl}
  \GmultXX{\GlengthI{2}}{\GlengthI{1}}\Scomposition\SbraidingO{\GobjX{\GlengthI{1}}}{\GobjX{\GlengthI{2}}}=\GmultXX{\GlengthI{1}}{\GlengthI{2}}.
\end{IEEEeqnarray*}
This makes the full subcategory $\SsymmonfunctorcatX{\Sintegersnn}{\dummysymmoncat}$ of $\SmonfunctorcatX{\Sintegersnn}{\dummysymmoncat}$ on symmetric monoidal functors the category of commutative $\Sintegersnn$\-/graded monoid objects in $\dummysymmoncat$.
\subsubsection{Commutativity with respect to Day convolution}
\label{division:preliminaries-commutativity_of_graded_monoid_objects_commutativity_with_respect_to_day_convolution}
If a symmetric monoidal category $\dummysymmoncat$ has finite coproducts and its monoidal product $\Smonoidalproduct$ distributes over them, ensuring the existence of Day convolution $\dayconv$, then the monoidal category $\SfunctorcatX{\Sintegersnn}{\dummysymmoncat}$ actually admits a symmetry $\daybraiding$. For any $\Sintegersnn$\-/graded objects $\Gleftobj,\Grightobj$ of $\dummysymmoncat$ the morphism $\daybraidingO{\Gleftobj}{\Grightobj}$ is the unique one $\Sfromto{\Gleftobj\dayconvX\Grightobj}{\Grightobj\dayconvX\Gleftobj}$ with for any elements $\GlengthI{1},\GlengthI{2}$ of $\Sintegersnn$
\begin{IEEEeqnarray*}{rCl}
  \daycoprojX{\Grightobj}{\Gleftobj}{\GlengthI{2}}{\GlengthI{1}}\Scomposition \SbraidingO{\GleftobjX{\GlengthI{1}}}{\GrightobjX{\GlengthI{2}}}= \daybraidingO{\Gleftobj}{\Grightobj}\Scomposition \daycoprojX{\Gleftobj}{\Grightobj}{\GlengthI{1}}{\GlengthI{2}},
\end{IEEEeqnarray*}
where $\daycoprojX{\Gleftobj}{\Grightobj}{\GlengthI{1}}{\GlengthI{2}}$ and  $\daycoprojX{\Grightobj}{\Gleftobj}{\GlengthI{2}}{\GlengthI{1}}$ are the coprojections $\Sfromto{\GleftobjX{\GlengthI{1}}\Smonoidalproduct\GrightobjX{\GlengthI{2}}}{\Gleftobj\dayconvX\Grightobj}$ respectively $\Sfromto{\GrightobjX{\GlengthI{2}}\Smonoidalproduct\GleftobjX{\GlengthI{1}}}{\Grightobj\dayconvX\Gleftobj}$ appearing in the definition of $\dayconv$.
\par
Any $\Sintegersnn$\-/graded monoid object $\Galias=(\Gobj,\Gmult)$ in $\dummysymmoncat$ is commutative if and only if it is commutative with respect to $\daybraiding$ if viewed as a monoid object in $\SfunctorcatX{\Sintegersnn}{\dummysymmoncat}$ with respect to $\dayconv$. The definition translates exactly to the condition that $\Gmult \Scomposition \daybraidingO{\Gobj}{\Gobj}=\Gmult$.
\subsubsection{Symmetry of total objects functor}
\label{division:preliminaries-commutativity_of_graded_monoid_objects-symmetry_of_total_objects_functor}
Should the symmetric mo\-noi\-dal ca\-te\-go\-ry $\dummysymmoncat$ additionally admit countably infinite coproducts, then the to\-tal ob\-ject func\-tor $\coprodmakerC{\context}$ becomes an oplax symmetric monoidal functor $\Sfromto{\SfunctorcatX{\Sintegersnn}{\dummysymmoncat}}{\dummysymmoncat}$ with respect to $\daybraiding$. This is irrespective of whether $\Smonoidalproduct$ distributes over countably infinite coproducts. If it does, then $\coprodmakerC{\context}$ is a strong symmetric monoidal functor $\Sfromto{\SfunctorcatX{\Sintegersnn}{\dummysymmoncat}}{\dummysymmoncat}$.
\subsection{Monoidal products of graded monoid objects}
\label{division:monoidal_products_of_graded_monoid_objects}
Two product constructions of $\Sintegersnn$\-/graded monoid objects will be discussed later in the article. 
\subsubsection{Graded tensor product}
\label{division:graded_tensor_product}
\newcommand{\leftalias}{\Galias^1}
\newcommand{\rightalias}{\Galias^2}
\newcommand{\leftobj}{\Gobj^1}
\newcommand{\rightobj}{\Gobj^2}
\newcommand{\leftmult}{\Gmult^1}
\newcommand{\rightmult}{\Gmult^2}
\newcommand{\tenmult}{\Gmult}
\newcommand{\tenobj}{\Gobj}
\newcommand{\segmult}{\Gmult}
\newcommand{\segmultXX}[2]{\segmult_{#1,#2}}
\newcommand{\segobj}{\Gobj}
\newcommand{\segobjX}[1]{\segobj_{#1}}
\newcommand{\Gleftdomalias}{\Gdomalias^{1}}
\newcommand{\Gleftcodalias}{\Gcodalias^{1}}
\newcommand{\Grightdomalias}{\Gdomalias^{2}}
\newcommand{\Grightcodalias}{\Gcodalias^{2}}
\newcommand{\Gleftmonmorph}{\Gmonmorph^{1}}
\newcommand{\Grightmonmorph}{\Gmonmorph^{2}}
The category of monoid objects in any symmetric monoidal category admits itself a canonical symmetric monoidal category structure, often called the \emph{tensor product}. 
As already mentioned, if a symmetric monoidal category $\dummysymmoncat$ has finite coproducts and $\Smonoidalproduct$ distributes over them, then Day convolution $\dayconv$ gives $\SfunctorcatX{\Sintegersnn}{\dummysymmoncat}$ a symmetric monoidal structure. Since the category of monoid objects in $\SfunctorcatX{\Sintegersnn}{\dummysymmoncat}$ is equivalent to $\SmonfunctorcatX{\Sintegersnn}{\context}$ under these assumptions, the tensor product of the category of monoid objects in $\SfunctorcatX{\Sintegersnn}{\dummysymmoncat}$ corresponds to a symmetric monoidal category structure on the category of $\Sintegersnn$\-/graded monoid objects in $\context$, the \emph{graded tensor product}, also denoted by $(\dayconv,\daybraiding)$.
\begin{itemize}
\item For any two $\Sintegersnn$\-/graded monoid objects $\leftalias=(\leftobj,\leftmult)$ and $\rightalias=(\rightobj,\rightmult)$ the graded tensor product $\leftalias\dayconvX\rightalias$ is the pair $(\tenobj,\tenmult)$, where $\tenobj=\leftobj\dayconvX\rightobj$ and $\tenmult=(\leftmult\dayconvX\rightmult)\Scomposition\daymiddleX{\leftobj}{\rightobj}{\leftobj}{\rightobj}$, where $\daymiddleX{\leftobj}{\rightobj}{\leftobj}{\rightobj}$ is the middle four interchange $\Sfromto{(\leftobj\dayconvX\rightobj)\dayconvX(\leftobj\dayconvX\rightobj)}{(\leftobj\dayconvX\leftobj)\dayconvX(\rightobj\dayconvX\rightobj)}$ of $\daybraiding$ at $(\leftobj,\rightobj,\leftobj,\rightobj)$.
\item Given any two morphisms $\Gleftmonmorph$ and $\Grightmonmorph$ of $\Sintegersnn$\-/graded monoid objects in $\context$ the monoidal products of $(\Gleftmonmorph,\Grightmonmorph)$ with respect to the graded tensor product and with respect to Day convolution are identical.
\item The monoidal unit of the graded tensor product is the $\Sintegersnn$\-/graded monoid object with underlying $\Sintegersnn$\-/graded $\dummysymmoncat$\-/object $\dayunit$  whose multiplication is the unitor $\Sfromto{\dayunit\dayconvX\dayunit}{\dayunit}$. It is also denoted by $\dayunitmonoid$.
\item The associators, unitors, and symmetries are inherited from $\dayconv$ and $\daybraiding$.
\end{itemize}
\par
A morphism $\Sfromto{\Galias}{\dayunitmonoid}$ of $\Sintegersnn$\-/graded monoid objects in $\context$ is called a \emph{graded augmentation} of the $\Sintegersnn$\-/graded monoid object $\Galias$ in $\context$.
\subsubsection{Segre product}
\label{division:segre_product}
Day convolution is not the only way of bestowing a monoidal  structure on the category $\SfunctorcatX{\Sintegersnn}{\context}$ of $\Sintegersnn$\-/graded objects in a monoidal category $\dummymoncat$. It is also possible to apply the monoidal product $\Smonoidalproduct$ of $\context$ pointwise to functors $\Sfromto{\Sintegersnn}{\context}$.  The resulting monoidal category structure $\segreprod$ is known as the \emph{pointwise\-/defined} or \emph{Hadamard monoidal product} of $\Smonoidalproduct$.
\begin{itemize}
\item For any two $\Sintegersnn$\-/graded objects  $\Gleftobj,\Grightobj$ of $\context$ the object $\Gleftobj\segreprodX\Grightobj$ is defined by the condition that $(\Gleftobj\segreprodX\Grightobj)_{\Glength}\Seqpd \GleftobjX{\Glength}\Smonoidalproduct\GrightobjX{\Glength}$ for any $\Glength\in\Sintegersnn$.
\item Similarly, for any morphisms $\Sxfromto{\Gleftmorph}{\Gleftdomobj}{\Gleftcodobj}$ and $\Sxfromto{\Grightmorph}{\Grightdomobj}{\Grightcodobj}$ of $\Sintegersnn$\-/graded $\context$\-/objects, $(\Gleftmorph\segreprodX\Grightmorph)_{\Glength}\Seqpd \GleftmorphX{\Glength}\Smonoidalproduct\GrightmorphX{\Glength}$ for any $\Glength\in\Sintegersnn$.
  \item The monoidal unit of $\segreprod$ is the object $\segreunit$ of $\SfunctorcatX{\Sintegersnn}{\context}$ whose homogeneous component of any degree $\Glength\in\Sintegersnn$ is the monoidal unit $\segreunitX{\Glength}\Seqpd \Smonoidalunit$ of $\context$. 
\item The homogeneous components of the associactors and and unitors of $\segreprod$ are the associators respectively unitors of $\context$.  
\end{itemize}
If $\context$ is additionally equipped with a symmetry $\Sbraiding$ of $\Smonoidalproduct$, a corresponding symmetry $\segrebraiding$ of $\segreprod$ is induced. For any two objects $\Gleftobj,\Grightobj$ of  $\SfunctorcatX{\Sintegersnn}{\context}$ then $(\segrebraidingO{\Gleftobj}{\Grightobj})_{\Glength}\Seqpd \SbraidingO{\GleftobjX{\Glength}}{\GrightobjX{\Glength}}$ for any $\Glength\in\Sintegersnn$.
\par
For such symmetric monoidal $\context$ it is then possible to export the symmetric monoidal structure of $\SfunctorcatX{\Sintegersnn}{\context}$ to the category of $\Sintegersnn$\-/graded monoid objects in $\context$, resulting in the \emph{Segre product} with respect to $(\Smonoidalproduct,\Sbraiding)$, also denoted by $(\segreprod,\segrebraiding)$.
\begin{itemize}
\item For any two objects $\leftalias=(\leftobj,\leftmult)$ and $\rightalias=(\rightobj,\rightmult)$ of  $\SmonfunctorcatX{\Sintegersnn}{\context}$, if $\segremiddleX{\leftobj}{\rightobj}{\leftobj}{\rightobj}$ is the middle four interchange of $\segrebraiding$ at $(\leftobj,\rightobj,\leftobj,\rightobj)$, then $\leftalias\segreprodX\rightalias\Seqpd(\segobj,\segmult)$, where $\segobj=\leftobj\segreprodX\rightobj$ and $\segmult=(\leftmult\segreprodX\rightmult)\Scomposition\segremiddleX{\leftobj}{\rightobj}{\leftobj}{\rightobj}$.
\item The Segre product of any pair $(\Gleftmonmorph,\Grightmonmorph)$ of morphisms of $\SmonfunctorcatX{\Sintegersnn}{\context}$ is the pointwise\-/defined monoidal product $\Gleftmonmorph\segreprodX\Grightmonmorph$.
\item Equipping $\segreunit$ with the unitor $\Sfromto{\segreunit\segreprodX\segreunit}{\segreunit}$ as multiplication yields the monoidal unit of the Segre product, also written as $\segreunitmonoid$. 
\item The associators, unitors, and symmetries of the Segre product are the same as the corresponding  structural morphisms of the pointwise\-/defined monoidal product.
\end{itemize}
\par
A morphism $\Sfromto{\Galias}{\segreunitmonoid}$ of $\Sintegersnn$\-/graded monoid objects in $\context$ is called an \emph{ungraded augmentation} of the $\Sintegersnn$\-/graded monoid object $\Galias$ in $\context$. The name is justified because, if $\context$ admits countable coproducts and $\Smonoidalproduct$ distributes over them, then the base change with  $\coprodmakerC{\context}$ of  $\segreunitmonoid$, seen as a monoid object of $\SfunctorcatX{\Sintegersnn}{\context}$ with respect to $\dayconv$, is the monoidal unit of the symmetric monoidal category of monoid objects of $\context$.

}
      \subsection{Examples of graded monoid objects}
      \label{division:examples}
      {
        A number of important structures studied in different areas of algebra and category theory can be understood as $\Sintegersnn$\-/graded monoid objects in symmetric monoidal categories $\context$. 
  \subsubsection{Monoids}
  \label{division:examples-sets}
  {
    \newcommand{\anygrset}{\mathsf{X}}
    \newcommand{\anygrsetX}[1]{\anygrset_{#1}}
    \newcommand{\anyset}{X}
    \newcommand{\anysetX}[1]{\anyset_{#1}}
    \newcommand{\anyelement}{x}
    \newcommand{\anygrading}{|\Sargph|}
    \newcommand{\anygradingX}[1]{|#1|}
    \newcommand{\leftset}{X^1}
    \newcommand{\leftsetX}[1]{\leftset_{#1}}
    \newcommand{\rightset}{X^2}
    \newcommand{\rightsetX}[1]{\rightset_{#1}}    
    \newcommand{\leftgrset}{\anygrset^1}
    \newcommand{\leftgrsetX}[1]{\leftgrset_{#1}}
    \newcommand{\rightgrset}{\anygrset^2}
    \newcommand{\rightgrsetX}[1]{\rightgrset_{#1}}    
    \newcommand{\leftlength}{\GlengthI{1}}
    \newcommand{\rightlength}{\GlengthI{2}}
    \newcommand{\leftelement}{x_1}
    \newcommand{\rightelement}{x_2}
    \newcommand{\anymonoid}{\mathcal{A}}
    \newcommand{\newmonoid}{\mathcal{A}'}        
    \newcommand{\anyel}{a}
    \newcommand{\anyelX}[1]{\anyel_{#1}} 
    \newcommand{\leftel}{a^1}
    \newcommand{\leftelX}[1]{\leftel_{#1}} 
    \newcommand{\rightel}{a^2}
    \newcommand{\rightelX}[1]{\rightel_{#1}}
    \newcommand{\anyunit}{1}
    \newcommand{\cursedset}{X}
    \newcommand{\leftcursedset}{\cursedset^1}
    \newcommand{\rightcursedset}{\cursedset^2}
    \newcommand{\leftgrading}{|\cdot|_{1}}
    \newcommand{\leftgradingX}[1]{|#1|_{1}}
    \newcommand{\rightgrading}{|\cdot|_{2}}
    \newcommand{\rightgradingX}[1]{|#1|_{2}}
    \newcommand{\cursedmonoid}{A}
    \newcommand{\newcursedmonoid}{\cursedmonoid'}
    \newcommand{\newgrading}{|\cdot|'}
    \newcommand{\newgradingX}[1]{|#1|'}    
The category $\Ssetcat$ of \emph{sets} with its cartesian monoidal structure $\Ssetmonoidalproduct$ is a possible choice of base categeory $\context$. It admits arbitrary coproducts and $\Ssetmonoidalproduct$ distributes over them.  A coproduct of  a family of sets is the same thing as a disjoint union. And, the empty set forms an initial element. An ungraded monoid object of $\Ssetcat$ is an ordinary \emph{monoid}, a semigroup with neutral element.
    \par An $\Sintegersnn$\-/graded object $\anygrset$ of $\Ssetcat$ is merely an $\Sintegersnn$\-/indexed family $(\anygrsetX{\Glength})_{\Glength\in\Sintegersnn}$ of sets. However, since $\Ssetcat$ has infinite coproducts and since those are preserved by $\Ssetmonoidalproduct$ in each variable, one may choose a strong monoidal forgetful  functor $\coprodmakerC{\context}$. Hence, there actually is a  combined set $\coprodmakerC{\Ssetcat}(\anygrset)=\coprod_{\Glength\in\Sintegersnn}\anygrsetX{\Glength}$ underlying $\anygrset$. That is why an $\Sintegersnn$\-/graded object of $\Ssetcat$ is effectively the same thing as an \emph{$\Sintegersnn$\-/graded set}.
    Those are often defined as sets $\cursedset$ equipped with a mapping $\Sxfromto{\anygrading}{\cursedset}{\Sintegersnn}$, the \emph{grading}. For any degree $\Glength\in\Sintegersnn$ the homogeneous component $\anygrsetX{\Glength}$ of the object $\anygrset$ of $\SfunctorcatX{\Sintegersnn}{\Ssetcat}$ corresponding to $(\cursedset,\anygrading)$ is recovered as the preimage $\{\anyelement\in\cursedset\Ssetbuilder\anygradingX{\anyelement}=\Glength\}$. 
    \par
    Given a pair  $(\leftgrset, \rightgrset)$ of $\Sintegersnn$\-/graded objects of $\Ssetcat$, the Day convolution $\leftgrset\dayconv\rightgrset$ has as its $\Glength$\-/component the disjoint union 
$(\leftgrset\dayconv\rightgrset)_\Glength=\coprod_{\leftlength+\rightlength=\Glength}(\leftgrsetX{\leftlength}\Ssetmonoidalproduct\rightgrsetX{\rightlength})$ of  cartesian products for each $\Glength\in\Sintegersnn$. If $(\leftcursedset,\leftgrading)$ and $(\rightcursedset,\rightgrading)$ are the $\Sintegersnn$\-/graded sets corresponding to $\leftgrset$ and $\rightgrset$, respectively, then $\leftgrset\dayconv\rightgrset$ corresponds to the set
    $\leftcursedset\Ssetmonoidalproduct\rightcursedset$
    equipped with the grading which assigns to any  $(\leftelement,\rightelement)\in \leftcursedset\Ssetmonoidalproduct\rightcursedset $ the degree $\leftgradingX{\leftelement}+\rightgradingX{\rightelement}$. It follows that an $\Sintegersnn$\-/graded monoid object in $\Ssetcat$ is effectively the same thing as an \emph{$\Sintegersnn$\-/graded monoid}, an ordinary monoid $\cursedmonoid$ (with implicit operation, written as multiplication) equipped with a monoid homomorphism $\Sxfromto{\anygrading}{\cursedmonoid}{\Sintegersnn}$. Examples of $\Sintegersnn$\-/graded monoids include the following.
    \begin{itemize}
    \item The \emph{free monoid} over a given set $\theindexset\cong\theunknownsasaset$, also known as the set of monomials $\frmonoid{\theunknownsasaset}$ in the  non\-/commuting variables $\theunknownsasaset$ or the Kleene star $\theindexset^\ast$ of the alphabet $\theindexset$ is the fundamental example. It is graded by total monomial degree, i.e., word length. The free monoid over a singleton set is isomorphic to $\Sintegersnn$. All examples of $\Sintegersnn$\-/graded monoids  are quotients of a free monoid over some set $\theindexset$ by congruence relations which respect the grading.
    \item The quotient of $\frmonoid{\theunknownsasaset}$ by the commutation relations is the  \emph{free commutative monoid} over $\theindexset\cong\theunknownsasaset$. Synonymously, it is  the monoid of  monomials  $\clmonoid{\theunknownsasaset}$ in the commuting variables $\theunknownsasaset$ or of multisubsets of $\theindexset$. If $\theindexset$ is a countably infinite set, then the free commutative monoid over $\theindexset$ admits further isomorphic presentations: First, it can be seen as multiplicative $\Sintegersp$, which is free commutative over the primes. It is also the monoid of integer partitions if the operation is given by forming the union of the parts. And, it  can be seen as the monoid formed by Young diagrams under row addition, with the isomorphism to the previous presentation given by conjugation.
    \item  Yet another example from representation theory is the \emph{plactic monoid} of a set $\theindexset$ with respect to some total order $\indexorder$ on $\theindexset$, which describes the behavior of Young tableaux under Schensted insertion (by \cite{Knuth1970} and \cite{LascouxSchuetzenberger1981}). The plactic monoid is the quotient of $\frmonoid{\theunknownsasaset}$ by the Knuth relations of $\indexorder$.
    \item In a sense, the structure monoid of a set\-/theoretical solution to the Yang\-/Baxter equation (see \cite{EtingofSchedlerSoloviev1999} and \cite{GatevaIvanovavandenBergh1998}) is the quantum analog of the free commutative monoid. It is also $\mathbb{N}$\-/graded by total degree.
    \end{itemize}
    }
    \subsubsection{Strict monoidal categories}
    \label{division:examples-small_categories}
  {
    \newcommand{\anycat}{X}
    \newcommand{\anycatI}[1]{\anycat^{(i)}}
    \newcommand{\domcat}{\anycat}
    \newcommand{\codcat}{Y}
    \newcommand{\leftcat}{\anycat^1}
    \newcommand{\rightcat}{\anycat^2}
    \newcommand{\leftdomcat}{\domcat^1}
    \newcommand{\rightdomcat}{\domcat^2}
    \newcommand{\leftcodcat}{\codcat^1}
    \newcommand{\rightcodcat}{\codcat^2}
    \newcommand{\anyobj}{x}
    \newcommand{\domobj}{\anyobj}
    \newcommand{\codobj}{y}
    \newcommand{\anymorph}{\varphi}
    \newcommand{\leftobj}{\anyobj^1}
    \newcommand{\rightobj}{\anyobj^2}
    \newcommand{\leftdomobj}{\domobj^1}
    \newcommand{\rightdomobj}{\domobj^2}
    \newcommand{\leftcodobj}{\codobj^1}
    \newcommand{\rightcodobj}{\codobj^2}
    \newcommand{\leftmorph}{\anymorph^1}
    \newcommand{\rightmorph}{\anymorph^2}
    \newcommand{\anyfunctor}{f}
    \newcommand{\leftfunctor}{\anyfunctor^1}
    \newcommand{\rightfunctor}{\anyfunctor^2}
    \newcommand{\anygrading}{|\cdot|}
    \newcommand{\anygradingX}[1]{|#1|}
    \newcommand{\grcat}{\mathsf{X}}
    \newcommand{\grcatX}[1]{\grcat_{#1}}
    \newcommand{\grcatI}[1]{\grcat^{#1}}
    \newcommand{\grcatIX}[2]{\grcat^{#1}_{#2}}
    \newcommand{\grmoncat}{A}
    \newcommand{\newmoncat}{\grmoncat'}
    \newcommand{\grmoncatmonprod}{\mathnormal{\otimes}_{\grmoncat}}
    \newcommand{\grmoncatmonprodX}{\mathbin{\otimes_{\grmoncat}}}
    \newcommand{\grmoncatmonunit}{\SmonoidalunitC{\grmoncat}}
    \newcommand{\newmonprod}{\mathnormal{\otimes}_{\newmoncat}}
    \newcommand{\newmonprodX}{\mathbin{\otimes_{\newmoncat}}}
    \newcommand{\newmonunit}{\SmonoidalunitC{\newmoncat}}
    \newcommand{\newgrading}{\anygrading'}
    \newcommand{\newgradingX}[1]{\anygradingX{#1}'}
    \newcommand{\newobj}{\anyobj}
    \newcommand{\newobjX}[1]{\newobj_{#1}}
    \newcommand{\newleftobj}{\anyobj^1}
    \newcommand{\newleftobjX}[1]{\newleftobj_{#1}}
    \newcommand{\newrightobj}{\anyobj^2}
    \newcommand{\newrightobjX}[1]{\newrightobj_{#1}}
    \newcommand{\newdomobj}{\domobj}
    \newcommand{\newdomobjX}[1]{\newdomobj_{#1}}
    \newcommand{\newcodobj}{\codobj}
    \newcommand{\newcodobjX}[1]{\newcodobj_{#1}}
    \newcommand{\newleftdomobj}{\newdomobj^1}
    \newcommand{\newleftdomobjX}[1]{\newleftdomobj_{#1}}
    \newcommand{\newleftcodobj}{\newcodobj^1}
    \newcommand{\newleftcodobjX}[1]{\newleftcodobj_{#1}}
    \newcommand{\newrightdomobj}{\newdomobj^2}
    \newcommand{\newrightdomobjX}[1]{\newrightdomobj_{#1}}
    \newcommand{\newrightcodobj}{\newcodobj^2}
    \newcommand{\newrightcodobjX}[1]{\newrightcodobj_{#1}}
    \newcommand{\newmorph}{\anymorph}
    \newcommand{\newmorphX}[1]{\newmorph_{#1}}
    \newcommand{\newleftmorph}{\newmorph^1}
    \newcommand{\newleftmorphX}[1]{\newleftmorph_{#1}}
    \newcommand{\newrightmorph}{\newmorph^2}
    \newcommand{\newrightmorphX}[1]{\newleftmorph_{#1}}
    \newcommand{\cursedcat}{X}
    \newcommand{\leftcursedcat}{\cursedcat^1}
    \newcommand{\rightcursedcat}{\cursedcat^2}
    \newcommand{\leftgrading}{|\cdot|^{1}}
    \newcommand{\leftgradingX}[1]{|#1|_{1}}
    \newcommand{\rightgrading}{|\cdot|^{2}}
    \newcommand{\rightgradingX}[1]{|#1|_{2}}
    \newcommand{\cursedmoncat}{A}
    \newcommand{\Galias}{\mathcal{A}}    
    Another possible choice of $\context$ is the category $\Scatcat$ of \emph{small categories}, equipped with its cartesian monoidal structure $\Ssetmonoidalproduct$. (Here, $\Scatcat$ is treated as a symmetric monoidal $1$\-/category.) This means that for small categories $\leftcat$ and $\rightcat$ the objects of $\leftcat\Ssetmonoidalproduct\rightcat$ are all pairs $(\leftobj,\rightobj)$ of objects $\leftobj$ of $\leftcat$ and $\rightobj$ of $\rightcat$. Likewise, the morphisms $\Sfromto{(\leftdomobj,\rightdomobj)}{(\leftcodobj,\rightcodobj)}$ of $\leftcat\Ssetmonoidalproduct\rightcat$ are precisely the pairs $(\leftmorph,\rightmorph)$ of morphisms $\Sxfromto{\leftmorph}{\leftdomobj}{\leftcodobj}$ of $\leftcat$ and $\Sxfromto{\rightmorph}{\rightdomobj}{\rightcodobj}$ of $\rightcat$. Similarly, the monoidal product $\leftfunctor\Ssetmonoidalproduct\rightfunctor$ of functors $\Sxfromto{\leftfunctor}{\leftdomcat}{\leftcodcat}$ and $\Sxfromto{\rightfunctor}{\rightdomcat}{\rightcodcat}$ between small categories acts on pairs of objects or morphisms by applying $\leftfunctor$ in the first and $\rightfunctor$ in the second component.  A monoid object in $\Scatcat$ with respect to $\Ssetmonoidalproduct$ is exactly a \emph{small strict monoidal category}.
    \par
    Like the category of sets, $\Scatcat$ is cocomplete. Since it is even closed symmetric monoidal, the product $\Ssetmonoidalproduct$ distributes over coproducts. The coproduct $\coprod_{\anyind\in\theindexset}\anycatI{\anyind}$ of any family $(\anycatI{\anyind})_{\anyind\in\theindexset}$ is computed as follows. The set of objects is the coproduct in $\Ssetcat$ of the sets of objects of the $(\anycatI{\anyind})_{\anyind\in\theindexset}$. If the coproduct in $\Ssetcat$ is realized as the tagged union, then an object of $\coprod_{\anyind\in\theindexset}\anycatI{\anyind}$ is exactly a pair $(\anyind,\anyobj)$ with $\anyind\in\theindexset$ and $\anyobj\in \anycatI{\anyobj}$. The set of  morphisms $\Sfromto{(\anyind,\domobj)}{(\anyindalt,\codobj)}$ between such objects is empty unless $\anyind=\anyindalt$, in which case it comprises exactly all morphisms $\Sfromto{\domobj}{\codobj}$ of $\anycatI{\anyind}$. In other words, there are no morphisms in $\coprod_{\anyind\in\theindexset}\anycatI{\anyind}$ between objects of different member categories of the family. Hence, the composition in $\coprod_{\anyind\in\theindexset}\anycatI{\anyind}$ can be computed entirely according to the compositions of the categories $(\anycatI{\anyind})_{\anyind\in\theindexset}$.
    An initial object of $\Scatcat$ exists in the form of the empty category, which has no objects and thus also no morphisms.
    \par
    An $\Sintegersnn$\-/graded object of $\Scatcat$ is effectively the same thing as an  \emph{$\Sintegersnn$\-/graded small category} in the usual sense. As in the case of sets one can always find a strong monoidal functor $\coprodmakerC{\Scatcat}$ which sends a family $\grcat=(\grcatX{\Glength})_{\Glength\in\Sintegersnn}$ of small categories to its coproduct $\coprod_{\Glength\in\Sintegersnn}\grcatX{\Glength}$ in $\Scatcat$. For that reason an $\Sintegersnn$\-/graded small category can also be viewed as a small category $\cursedcat$ equipped with a functor $\Sxfromto{\anygrading}{\cursedcat}{\Sintegersnn}$, where $\Sintegersnn$ is seen as a discrete category. If $\grcat$ is the $\Sintegersnn$\-/graded object of $\Scatcat$ corresponding to $(\cursedcat,\anygrading)$, then for any $\Glength\in\Sintegersnn$ the objects of $\grcatX{\Glength}$ are recovered as the set of objects $\anyobj$ of $\cursedcat$ with $\anygradingX{\anyobj}=\Glength$. Since $\Sintegersnn$ is discrete, the only endomorphism of $\Glength$ there is the identity, whose preimage under $\anygrading$ yields the morphisms of $\grcatX{\Glength}$. 
    Morphisms of $\Sintegersnn$\-/graded objects of $\Scatcat$ are one-to-one with morphisms of $\Sintegersnn$\-/graded small categories: functors which preserve the $\Sintegersnn$\-/grading.
    \par
    The Day convolution $\grcatI{1}\dayconv\grcatI{2}$ of a pair $(\grcatI{1},\grcatI{2})$ of $\Sintegersnn$\-/graded objects in $\Scatcat$  is defined by $(\grcatI{1}\dayconv\grcatI{2})_{\Glength}=\coprod_{\GlengthI{1}+\GlengthI{2}=\Glength}(\grcatIX{1}{\GlengthI{1}}\Ssetmonoidalproduct\grcatIX{2}{\GlengthI{2}})$ for any $\Glength\in\Sintegersnn$. Equivalently, if $(\leftcursedcat,\leftgrading)$ and $(\rightcursedcat,\rightgrading)$ are the $\Sintegersnn$\-/graded small categories corresponding to $\grcatI{1}$ and $\grcatI{2}$, respectively, then   $\grcatI{1}\Ssetmonoidalproduct\grcatI{2}$ corresponds to the cartesian product category $\leftcursedcat\Ssetmonoidalproduct\rightcursedcat$ equipped with the grading which gives any pair $(\leftobj,\rightobj)$ of objects $\leftobj$ of $\leftcursedcat$ and $\rightobj$ of $\rightcursedcat$ the degree $\leftgradingX{\leftobj}+\rightgradingX{\rightobj}$ and which likewise gives any morphism $(\leftmorph,\rightmorph)$ of $\leftcursedcat\Ssetmonoidalproduct\rightcursedcat$ the degree $\leftgradingX{\leftmorph}+\rightgradingX{\rightmorph}$.  For that reason an $\Sintegersnn$\-/graded monoid object in $\Scatcat$ is isomorphically an   \emph{$\Sintegersnn$\-/graded small strict monoidal category}, meaning a small strict monoidal category $\cursedmoncat$ equipped with a strict monoidal functor $\Sxfromto{\anygrading}{\cursedmoncat}{\Sintegersnn}$, where now $\Sintegersnn$ is considered a discrete strict monoidal category by virtue of its addition. Morphisms of  $\Sintegersnn$\-/graded monoid objects in $\Scatcat$ correspond to  strict monoidal functors between the $\Sintegersnn$\-/graded small strict monoidal categories which complete the triangle spanned by the grading functors. Among important examples of $\Sintegersnn$\-/graded small strict monoidal categories are the following.
    \begin{itemize}
    \item While it has already been listed as an $\Sintegersnn$\-/graded set, one may count $\Sintegersnn$ also as an example of an  $\Sintegersnn$\-/graded strict monoidal category because it is the strict monoidal category freely generated by a single object (and no morphisms). 
    \item The \emph{symmetric groupoid}, often denoted by $\mathbf{S}$ or $\Sigma$, is the groupoid of permutations with the block sum as monoidal structure.  Equivalently, it is the free symmetric monoidal category generated by a single object (see \cite[Appendix~C.1.3]{AraBurroniGuiraudMalbosMetayerMimram2025}) as well as the core of the cocartesian monoidal category of finite sets. The latter is $\Sintegersnn$\-/graded by the cardinality of the set. 
    \item The \emph{braid groupoid}, often denoted $\mathbf{B}$, is the free braided monoidal category on a single object (by \cite[Theorem~3.1]{JoyalStreet1991b}), i.e., the initial strict monoidal category containing a solution to the Yang\-/Baxter equation. Its objects are multiples of the generating objects, which gives the $\Sintegersnn$\-/grading. 
    \item The three preceding examples $\Sintegersnn$, $\mathbf{B}$ and $\mathbf{S}$ are respectively the initial PRO, the initial PROB, and the initial PROP. Here, a PRO is any strict monoidal category whose monoid of objects is given by $\Sintegersnn$. If a braided or symmetric monoidal structure is present, the names PROB and PROP are used respectively. This naming scheme originates with Mac Lane in \cite{MacLane1965} who first abbreviated \enquote{PROduct and Permutation category} to PROP. While a general PRO need not be an  $\Sintegersnn$\-/graded monoidal category, its monoidal subcategory of endomorphisms always is. 
    \end{itemize}
  }
    \subsubsection{Algebras}
    \label{division:examples-vector_spaces}    
    {
      \newcommand{\monoidbialgebra}{\thefield\hspace{.5pt}\Sintegersnn}
      \newcommand{\anyspace}{X}
      \newcommand{\grspace}{\mathsf{X}}
      \newcommand{\grspaceX}[1]{\grspace_{#1}}
      \newcommand{\anyvector}{x}
      \newcommand{\anyvectorX}[1]{\anyvector_{#1}}      
      \newcommand{\anyvectorIX}[2]{\anyvector^{#1}_{#2}}      
      \newcommand{\anyspaceX}[1]{\anyspace_{#1}}
      \newcommand{\cursedspace}{X}
      \newcommand{\leftcursedspace}{\cursedspace^{1}}
      \newcommand{\rightcursedspace}{\cursedspace^{2}}
      \newcommand{\anycoaction}{\delta}
      \newcommand{\newcoaction}{\anycoaction'}
      \newcommand{\leftcoaction}{\anycoaction^1}
      \newcommand{\rightcoaction}{\anycoaction^2}
      \newcommand{\leftgrspace}{\grspace^1}
      \newcommand{\leftgrspaceX}[1]{\leftgrspace_{#1}}
      \newcommand{\rightgrspace}{\grspace^2}
      \newcommand{\rightgrspaceX}[1]{\rightgrspace_{#1}}
      \newcommand{\leftspace}{\anyspace^1}
      \newcommand{\leftspaceX}[1]{\leftspace_{#1}}
      \newcommand{\rightspace}{\anyspace^2}
      \newcommand{\rightspaceX}[1]{\rightspace_{#1}}
      \newcommand{\anyalgebra}{\mathcal{A}}
      \newcommand{\anyalgebraX}[1]{\anyalgebra_{#1}}
      \newcommand{\leftvector}{\anyvector^1}
      \newcommand{\rightvector}{\anyvector^2}
      \newcommand{\cursedalgebra}{A}
      \newcommand{\newcursedalgebra}{\cursedalgebra'}
      \newcommand{\Galias}{\mathcal{A}}
      \newcommand{\Gobj}{A}
      \newcommand{\GobjX}[1]{\Gobj_{#1}}
      \newcommand{\grobj}{\mathsf{A}}
      \newcommand{\grobjX}[1]{\grobj_{#1}}
      \newcommand{\newgrobj}{\grobj'}
      \newcommand{\newgrobjX}[1]{\newgrobj_{#1}}
      \newcommand{\thedim}{n}      
An example of a  non\-/cartesian symmetric monoidal category $\context$ is, of course, the category  $\SvectcatX{\thefield}$ of \emph{vector spaces} over a field $\thefield$ equipped with the tensor product $\Smonoidalproduct$. This $\context$ is cocomplete and $\Smonoidalproduct$ distributes over arbitrary colimits because $\SvectcatX{\thefield}$ is even closed symmetric monoidal. Coproducts are direct sums, which are biproducts in the finite case. An ungraded monoid object in $\SvectcatX{\thefield}$ is a $\thefield$\-/algebra. 
      \par
      An $\Sintegersnn$\-/graded object in $\SvectcatX{\thefield}$ is an \emph{$\Sintegersnn$\-/graded $\thefield$\-/vector space}. Besides as a $\thefield$\-/vector space $\coprodmakerC{\SvectcatX{\thefield}}(\grspace)=\bigoplus_{\Glength\in\Sintegersnn}\grspaceX{\Glength}$ equipped with a direct sum decomposition into homogeneous components  $\grspace=(\grspaceX{\Glength})_{\Glength\in\Sintegersnn}$ such an object can also be defined as a comodule $(\cursedspace,\anycoaction)$ of the monoid $\thefield$\-/bialgebra $\monoidbialgebra$ of $\Sintegersnn$. For any $\Glength\in\Sintegersnn$ the component $\grspaceX{\Glength}$ is then recovered as the space $ \{\anyvector\in\cursedspace\Ssetbuilder\anycoaction(\anyvector)=\anyvector \Smonoidalproduct \Glength\}$ if $\Sxfromto{\anycoaction}{\cursedspace}{\cursedspace\Smonoidalproduct\monoidbialgebra}$ is the coaction.
      \par
      The Day convolution $\leftgrspace\dayconv\rightgrspace$ of a pair $(\leftgrspace,\rightgrspace)$ of $\Sintegersnn$\-/graded objects in $\SvectcatX{\thefield}$ has as its homogeneous component of any degree $\Glength\in\Sintegersnn$ the direct sum $(\leftgrspace\dayconv\rightgrspace)_{\Glength}=\bigoplus_{\GlengthI{1}+\GlengthI{2}=\Glength}(\leftgrspaceX{\GlengthI{1}}\Smonoidalproduct\rightgrspaceX{\GlengthI{2}})$. Equivalently, if $(\leftcursedspace,\leftcoaction)$ and $(\rightcursedspace,\rightcoaction)$ are the $\monoidbialgebra$\-/comodules corresponding to $\leftgrspace$ and $\rightgrspace$, respectively, then $\leftgrspace\dayconv\rightgrspace$ corresponds to the usual tensor product of $\monoidbialgebra$\-/comodules enabled by the multiplication of $\monoidbialgebra$, the addition of $\Sintegersnn$. It is the $\thefield$\-/vector space $\leftcursedspace\Smonoidalproduct \rightcursedspace$ equipped with the coaction with $\leftvector\Smonoidalproduct\rightvector\mapsto \leftvector\Smonoidalproduct\rightvector\otimes (\GlengthI{1}\Smonoidalproduct\GlengthI{2})$ for any $\leftvector\in\leftcursedspace$ with $\leftcoaction(\leftvector)=\leftvector\Smonoidalproduct\GlengthI{1}$ and $\rightvector\in\rightcursedspace$ with $\rightcoaction(\rightvector)=\rightvector\Smonoidalproduct\GlengthI{2}$ and any elements $\GlengthI{1}$ and $\GlengthI{2}$ of $\Sintegersnn$.
      For that reason, an $\Sintegersnn$\-/graded monoid object in $\SvectcatX{\thefield}$ is effectively the same thing as an \emph{$\Sintegersnn$\-/graded $\thefield$\-/algebra}, namely 
      a comodule algebra of $\monoidbialgebra$, meaning a $\monoidbialgebra$\-/comodule which is also a $\thefield$\-/algebra and whose coaction is a $\thefield$\-/algebra morphism with respect to the  tensor product of $\thefield$\-/algebras. Widely known are in particular the following  $\Sintegersnn$\-/graded $\thefield$\-/algebras.
      \begin{itemize}
      \item The \emph{tensor algebra} $T(V)$ of a $\thefield$\-/vector space $V$ is the free $\thefield$\-/algebra over $V$. If $\theunknownsasaset$ is a $\thefield$\-/basis of $V$, then $T(V)$ is isomorphically the algebra $\frpolys{\thefield}{\theunknownsasaset}$ of polynomials in the non\-/commuting variables $\theunknownsasaset$ with coefficients in $\thefield$. If $\theindexset=\{1,\ldots,\thedim\}$ for $\thedim\in\Sintegersnn$, then this algebra is also known as the coordinate algebra $\mathcal{O}(\mathbb{A}^\thedim_{\thefield,+})$ of free nc affine space $\mathbb{A}^\thedim_{\thefield,+}$. Once more, all other examples of $\Sintegersnn$\-/graded $\thefield$\-/algebras are quotients of $\frpolys{\thefield}{\theunknownsasaset}$ by some homogeneous relations. 
      \item One such algebra is of course the \emph{symmetric algebra} $S(V)$ of a $\thefield$\-/vector space $V$, the free commutative $\thefield$\-/algebra over $V$, also known as the algebra $\clpolys{\thefield}{\theunknownsasaset}$ of polynomials in the commuting variables $\theunknownsasaset$ with coefficients in $\thefield$, and for $\theindexset=\{1,\ldots,\thedim\}$ as the  coordinate algebra $\mathcal{O}(\mathbb{A}^\thedim_\thefield)$ of classical affine space $\mathbb{A}^\thedim_\thefield$. Furthermore, if $V$ is finite\-/dimensional and of quadratic dimension $\thedim^2$, the symmetric algebra $S(V)$  is also isomorphic to  the underlying $\thefield$\-/algebra of the coendomorphism or matrix bialgebra $\mathcal{O}(\mathrm{Mat}(\thedim,\thefield))$.
        \item After tensor and symmetric algebras, the third canonical example of an $\Sintegersnn$\-/graded $\thefield$\-/algebra  is then the \emph{exterior algebra} of a $\thefield$\-/vector space $V$, often written as  $E(V)$ or $\Lambda(V)$. For a  basis $\theunknownsasaset$ of $V$ it is also considered the algebra of polynomials $\bigwedge_\thefield(\theunknownsasaset)$ in anti\-/commuting or, synonymously, Grassmannian  variables $\theunknownsasaset$ with coefficients in $\thefield$.
        \item The \emph{representation ring of the symmetric groupoid} over $\thefield$ inherits an $\Sintegersnn$\-/grading from the symmetric groupoid. Its multiplication is given by forming the induced representation. Via the Frobenius characteristic it is isomorphic to the $\thefield$\-/algebra of symmetric functions (see \cite{MacDonald1995}), usually denoted by $Sym$ or $\Lambda$.
        \item A quantum example of an $\Sintegersnn$\-/graded $\thefield$\-/algebra is the \emph{Nichols algebra} $B(V)$ of a braided $\thefield$\-/vector space $V$ (see \cite{Nichols1978}). Particular Nichols algebras include besides the classical symmetric and exterior algebras also Manin's quantum symmetric and exterior algebras from \cite{Manin1987}. The coordinate ring  $\mathcal{O}_q(\mathbb{A}^{\thedim}_{\thefield})$ of quantum affine space is a special case. 
        \item The underlying $\thefield$\-/algebra of the quantum matrix bialgebra $\mathcal{O}_q(\mathrm{Mat}(\thedim,\thefield))$ from \cite{FaddeevReshetikhinTakhtajan1988} is $\Sintegersnn$\-/graded.
      \end{itemize}
    }
    \subsubsection{Coalgebras}
    \label{division:examples-dual_vector_spaces}
    {
      \newcommand{\anyspace}{X}
      \newcommand{\anyvector}{x}
      \newcommand{\anyspaceX}[1]{\anyspace_{#1}}
      \newcommand{\grspace}{\mathsf{X}}
      \newcommand{\grspaceX}[1]{\grspace_{#1}}
      \newcommand{\leftspace}{\anyspace^1}
      \newcommand{\leftspaceX}[1]{\leftspace_{#1}}
      \newcommand{\rightspace}{\anyspace^2}
      \newcommand{\rightspaceX}[1]{\rightspace_{#1}}
      \newcommand{\leftlength}{\GlengthI{1}}
      \newcommand{\rightlength}{\GlengthI{2}}
      \newcommand{\leftgrspace}{\grspace^1}
      \newcommand{\leftgrspaceX}[1]{\leftgrspace_{#1}}
      \newcommand{\rightgrspace}{\grspace^2}
      \newcommand{\rightgrspaceX}[1]{\rightgrspace_{#1}}
      \newcommand{\thedim}{n}
      Actually, the  category $(\SvectcatX{\thefield})\SoppositeP$ dual to the category of $\thefield$\-/vector spaces is another interesting $\context$. Of course, an ordinary monoid object in $(\SvectcatX{\thefield})\SoppositeP$ is a \emph{$\thefield$\-/coalgebra}.
      \par
      By definition, an $\Sintegersnn$\-/graded object of  $(\SvectcatX{\thefield})\SoppositeP$ is any sequence $\grspace=(\grspaceX{\Glength})_{\Glength\in\Sintegersnn}$ of $\thefield$\-/vector spaces, same as an $\Sintegersnn$\-/graded object of $\SvectcatX{\thefield}$. Moreover, since $\SvectcatX{\thefield}$ has finite biproducts  the Day convolutions of $\Sintegersnn$\-/graded objects of $(\SvectcatX{\thefield})\SoppositeP$ and of $\Sintegersnn$\-/graded objects of $\SvectcatX{\thefield}$ are actually one and the same on the object level. For two sequences $\leftgrspace$ and $\rightgrspace$ of $\thefield$\-/vector spaces the component $(\leftgrspace\dayconv\rightgrspace)_{\Glength}$ is again the direct sum $\bigoplus_{\leftlength+\rightlength=\Glength}(\leftgrspaceX{\leftlength}\Smonoidalproduct\rightgrspaceX{\rightlength})$ for each $\Glength\in\Sintegersnn$. \par
      However, one should be aware of a difference between $\SvectcatX{\thefield}$ and  $(\SvectcatX{\thefield})\SoppositeP$ when it comes to $\Sintegersnn$\-/graded objects. Because even arbitrary products exist in $\SvectcatX{\thefield}$ the functor $\coprodmakerC{(\SvectcatX{\thefield})\SoppositeP}$ exists. Speaking from the perspective of $\SvectcatX{\thefield}$, it forms the direct product $\coprodmakerC{(\SvectcatX{\thefield})\SoppositeP}(\grspace)=\prod_{\Glength\in\Sintegersnn}\grspaceX{\Glength}$ of a sequence $\grspace$ of $\thefield$\-/vector spaces. It is however not strong monoidal but only oplax monoidal since  the tensor product $\Smonoidalproduct$ of $\SvectcatX{\thefield}$ does not distribute over infinite products. So far, for each of the three examples of $\context$, identifying an $\Sintegersnn$\-/graded monoid object in $\context$ with its pushforward by $\coprodmakerC{\context}$ produced the commonly accepted notion of an $\Sintegersnn$\-/graded monoid, strict monoidal category or $\thefield$\-/algebra. This is not the case for $(\SvectcatX{\thefield})\SoppositeP$. By identifying along $\coprodmakerC{(\SvectcatX{\thefield})\SoppositeP}$ one can only produce the definition of an $\Sintegersnn$\-/graded profinite $\thefield$\-/coalgebra (which need not be a $\thefield$\-/coalgebra). In order to arrive at the standard definition of an $\Sintegersnn$\-/graded $\thefield$\-/coalgebra one needs to identify along a different functor. Instead of forming the coproduct in $(\SvectcatX{\thefield})\SoppositeP$, this other functor simply takes the product in $(\SvectcatX{\thefield})\SoppositeP$, i.e., the direct sum of a sequence of vector spaces. It is strong monoidal. 
      \par
      With this caveat, the following $\Sintegersnn$\-/graded $\thefield$\-/coalgebras can now be viewed as examples of $\Sintegersnn$\-/graded monoid objects in $(\SvectcatX{\thefield})\SoppositeP$.
      \begin{enumerate}
      \item The \emph{cofree conilpotent coalgebra} $T^{c}(V)$ cogenerated by a $\thefield$\-/vector space $V$ is naturally $\Sintegersnn$\-/graded. (It must not be confused with the cofree coalgebra cogenerated by $V$, which is not $\Sintegersnn$\-/graded.) It is the same vector space as $T(V)$ with deconcatenation as its comultiplication.
      \item Similarly, the \emph{cofree conilpotent cocommutative coalgebra} $S^{c}(V)$ cogenerated by a $\thefield$\-/vector space $V$ is $\Sintegersnn$\-/graded (while the cofree cocommutative coalgebra cogenerated by $V$ is not).
      \item Its comultiplication turns the algebra of symmetric functions $Sym$ or $\Lambda$ into an $\Sintegersnn$\-/graded $\thefield$\-/coalgebra. 
      \item Any Nichols algebra $B(V)$ of a braided vector space, with its canonical Hopf algebra structure where $V$ is primitive, is in particular an $\Sintegersnn$\-/graded coalgebra.
      \end{enumerate}
    }

}

\section{The main construction}
\label{division:the_construction}
{
    \newcommand{\Galias}{\mathcal{A}}
    \newcommand{\newalias}{\Galias'}    
    \newcommand{\Gobj}{A}        
    \newcommand{\GobjX}[1]{\Gobj_{#1}}        
      \newcommand{\newobj}{\Gobj'}
      \newcommand{\newobjX}[1]{\newobj_{#1}}
      \newcommand{\Gmult}{m}
      \newcommand{\GmultX}[1]{\Gmult_{#1}}
      \newcommand{\GmultXX}[2]{\Gmult_{#1,#2}}
      \newcommand{\newmult}{\Gmult'}
      \newcommand{\newmultX}[1]{\newmult_{#1}}
      \newcommand{\newmultXX}[2]{\newmult_{#1,#2}}
      \newcommand{\Gunit}{e}
      \newcommand{\GunitX}[1]{\Gunit_{#1}}
      \newcommand{\newunit}{\Gunit'}
      \newcommand{\newunitX}[1]{\newunit_{#1}}
    \newcommand{\Gdiff}{d}
    \newcommand{\Gmod}{\mathcal{P}}
    \newcommand{\Gmodobj}{P}
    \newcommand{\GmodobjX}[1]{\Gmodobj_{#1}}    
    \newcommand{\GmodO}[1]{\Gmod^{#1}}
    \newcommand{\GmodobjO}[1]{\Gmodobj^{#1}}
    \newcommand{\GmodobjOX}[2]{\Gmodobj^{#1}_{#2}}    
    \newcommand{\newdiff}{\Gdiff'}
    \newcommand{\newmod}{\Gmod'}
    \newcommand{\newmodobj}{\Gmodobj'}
    \newcommand{\newmodobjX}[1]{\newmodobj_{#1}}    
    \newcommand{\Gaction}{g}
    \newcommand{\GactionX}[1]{\Gaction_{#1}}
    \newcommand{\GactionXX}[2]{\Gaction_{#1,#2}}
    \newcommand{\GactionO}[1]{\Gaction^{#1}}
    \newcommand{\GactionOX}[2]{\Gaction^{#1}_{#2}}
    \newcommand{\GactionOXX}[3]{\Gaction^{#1}_{#2,#3}}
    \newcommand{\newaction}{\Gaction'}
    \newcommand{\newactionX}[1]{\newaction_{#1}}
    \newcommand{\newactionXX}[2]{\newaction_{#1,#2}}
    \newcommand{\dommod}{\Gmod}    
    \newcommand{\dommodobj}{\Gmodobj}
    \newcommand{\dommodobjX}[1]{\dommodobj_{#1}}
    \newcommand{\domaction}{\Gaction}
    \newcommand{\domactionX}[1]{\domaction_{#1}}
    \newcommand{\domactionXX}[2]{\domaction_{#1,#2}}
    \newcommand{\codmod}{\mathcal{Q}}
    \newcommand{\codmodobj}{Q}
    \newcommand{\codmodobjX}[1]{\codmodobj_{#1}}
    \newcommand{\codaction}{h}
    \newcommand{\codactionX}[1]{\codaction_{#1}}
    \newcommand{\codactionXX}[2]{\codaction_{#1,#2}}
    \newcommand{\Gmodmorph}{d}
    \newcommand{\GmodmorphX}[1]{\Gmodmorph_{#1}}
    \newcommand{\GmodmorphO}[1]{\Gmodmorph^{#1}}
    \newcommand{\GmodmorphOX}[2]{\Gmodmorph^{#1}_{#2}}
    \newcommand{\Gdommod}{\mathcal{P}}
    \newcommand{\Gdommodobj}{P}
    \newcommand{\GdommodobjX}[1]{\Gdommodobj_{#1}}
    \newcommand{\Gdomaction}{g}
    \newcommand{\GdomactionX}[1]{\Gdomaction_{#1}}
    \newcommand{\GdomactionXX}[2]{\Gdomaction_{#1,#2}}
    \newcommand{\GdommodO}[1]{\Gdommod^{#1}}
    \newcommand{\GdommodobjO}[1]{\Gdommodobj^{#1}}
    \newcommand{\GdommodobjOX}[2]{\Gdommodobj^{#1}_{#2}}
    \newcommand{\GdomactionO}[1]{\Gdomaction^{#1}}
    \newcommand{\GdomactionOX}[2]{\Gdomaction^{#1}_{#2}}
    \newcommand{\GdomactionOXX}[3]{\Gdomaction^{#1}_{#2,#3}}
    \newcommand{\newdommodobj}{\Gdommodobj'}
    \newcommand{\newdommodobjX}[1]{\newdommodobj_{#1}}
    \newcommand{\newdomaction}{\Gdomaction'}
    \newcommand{\newdomactionX}[1]{\newdomaction_{#1}}
    \newcommand{\newdomactionXX}[2]{\newdomaction_{#1,#2}}
    \newcommand{\Gcodmod}{\mathcal{Q}}
    \newcommand{\Gcodmodobj}{Q}
    \newcommand{\GcodmodobjX}[1]{\Gcodmodobj_{#1}}
    \newcommand{\Gcodaction}{h}
    \newcommand{\GcodactionX}[1]{\Gcodaction_{#1}}
    \newcommand{\GcodactionXX}[2]{\Gcodaction_{#1,#2}}
    \newcommand{\GcodmodO}[1]{\Gcodmod^{#1}}
    \newcommand{\GcodmodobjO}[1]{\Gcodmodobj^{#1}}
    \newcommand{\GcodmodobjOX}[2]{\Gcodmodobj^{#1}_{#2}}
    \newcommand{\GcodactionO}[1]{\Gcodaction^{#1}}
    \newcommand{\GcodactionOX}[2]{\Gcodaction^{#1}_{#2}}
    \newcommand{\GcodactionOXX}[3]{\Gcodaction^{#1}_{#2,#3}}
    \newcommand{\newcodmodobj}{\Gcodmodobj'}
    \newcommand{\newcodmodobjX}[1]{\newcodmodobj_{#1}}
    \newcommand{\newcodaction}{\Gcodaction'}
    \newcommand{\newcodactionX}[1]{\newcodaction_{#1}}
    \newcommand{\newcodactionXX}[2]{\newcodaction_{#1,#2}}
    \newcommand{\newmodmorph}{\Gmodmorph'}
    \newcommand{\newmodmorphX}[1]{\newmodmorph_{#1}}

    \newcommand{\Gdomalias}{\mathcal{A}}
    \newcommand{\Gdomobj}{A}
    \newcommand{\GdomobjX}[1]{\Gdomobj_{#1}}
    \newcommand{\Gdommult}{m}
    \newcommand{\GdommultX}[1]{\Gdommult_{#1}}
    \newcommand{\GdommultXX}[2]{\Gdommult_{#1,#2}}
    \newcommand{\Gdomunit}{e}
    \newcommand{\GdomunitX}[1]{\Gdomunit_{#1}}    
    \newcommand{\newdomobj}{\Gdomobj'}
    \newcommand{\newdomobjX}[1]{\newdomobj_{#1}}
    \newcommand{\newdommult}{\Gdommult'}
    \newcommand{\newdommultX}[1]{\newdommult_{#1}}
    \newcommand{\newdommultXX}[2]{\newdommult_{#1,#2}}
    \newcommand{\newdomunit}{\Gdomunit'}
    \newcommand{\newdomunitX}[1]{\newdomunit_{#1}}
    \newcommand{\Gcodalias}{\mathcal{B}}
    \newcommand{\Gcodobj}{B}
    \newcommand{\GcodobjX}[1]{\Gcodobj_{#1}}
    \newcommand{\Gcodmult}{n}
    \newcommand{\GcodmultX}[1]{\Gcodmult_{#1}}
    \newcommand{\GcodmultXX}[2]{\Gcodmult_{#1,#2}}
    \newcommand{\Gcodunit}{f}
    \newcommand{\GcodunitX}[1]{\Gcodunit_{#1}}    
    \newcommand{\newcodobj}{\Gcodobj'}
    \newcommand{\newcodobjX}[1]{\newcodobj_{#1}}
    \newcommand{\newcodmult}{\Gcodmult'}
    \newcommand{\newcodmultX}[1]{\newcodmult_{#1}}
    \newcommand{\newcodmultXX}[2]{\newcodmult_{#1,#2}}
    \newcommand{\newcodunit}{\Gcodunit'}
    \newcommand{\newcodunitX}[1]{\newcodunit_{#1}}
    \newcommand{\Gmorph}{\mathcal{j}}
    \newcommand{\GmorphX}[1]{\Gmorph_{#1}}    
    \newcommand{\newmorph}{\Gmorph'}
    \newcommand{\newmorphX}[1]{\newmorph_{#1}}

    For any fixed $\themod\in\Sintegersp$ and any fixed symmetric monoidal category $\context$ this section exhibits an endofunctor $\ThlfunctorOC{\themod}{\context}$ of the category of  $\Sintegersnn$\-/graded monoid objects in $\context$. An extension of  $\ThlfunctorOC{\themod}{\context}$ to $\Sintegersnn$\-/graded module objects will be discussed at the same time.  
    \par
      Sec\-tion~\ref{division:the_construction-the_modular_arithmetic_in_the_definition} provides what is necessary in order to state the definition of $\ThlfunctorOC{\themod}{\context}$, which is then given in  Sec\-tion~\ref{division:the_construction-definition}. Finally, the fact that $\ThlfunctorOC{\themod}{\context}$ does produce new $\Sintegersnn$\-/graded monoid and module objects from old is proved in Sec\-tion~\ref{division:the_construction-welldefinedness}.

    \subsection{The modular arithmetic in the definition}
\label{division:the_construction-the_modular_arithmetic_in_the_definition}
    {
      \newcommand{\goodset}[1]{C^{(#1)}}
  \newcommand{\goodlayer}[2]{C^{(#1)}_{#2}}
   \newcommand{\anyset}{C}
   \newcommand{\anysets}[1]{\anyset_{#1}}
    \newcommand{\anyinterval}{C}
    \newcommand{\anyintervals}[1]{\anyinterval_{#1}}    
    \newcommand{\Tleftset}{\anyset_{1}}
    \newcommand{\Trightset}{\anyset_{2}}
    \renewcommand{\ordinalsum}{\square}
    \renewcommand{\ordinalsumX}{\mathbin{\square}}
    \newcommand{\Tsumset}{\Tleftset\ordinalsumX\Trightset}
 \newcommand{\Tleftlength}{\GlengthI{1}}
 \newcommand{\Trightlength}{\GlengthI{2}}
 \newcommand{\Tsumlength}{\Tleftlength+\Trightlength}
 \newcommand{\Tleftquotient}{\GquotientI{1}}
 \newcommand{\Trightquotient}{\GquotientI{2}}
 \newcommand{\Tleftremainder}{\GremainderI{1}}
 \newcommand{\Trightremainder}{\GremainderI{2}} 
    \newcommand{\anyleftel}{s_{1}}
    \newcommand{\anyrightel}{s_{2}}
    \newcommand{\anymidel}{x}
  \newcommand{\firstint}{a}
  \newcommand{\secondint}{b}
  The definition of  $\ThlfunctorOC{\themod}{\context}$ will involve natural numbers $\TllX{\themod}{\Glength}{\Glayer}$ and permutations $\Twrperm{\themod}{\Glength}$ which are defined and interpreted in the following.
    \subsubsection{One-based modular arithmetic}
\label{division:the_construction-the_modular_arithmetic_in_the_definition-onebased_modular_arithmetic}
All indexing in this article will be $1$\-/based. The standard index set of any cardinality $\Glength\in\Sintegersnn$ will be $\SYnumbers{\Glength}\Seqpd \left\{\Gpos\in\Sintegersnn\hspace{1pt}\middle\vert\hspace{1pt} 1\leq  \Gpos\leq \Glength\right\}$, meaning  $\SYnumbers{0}=\emptyset$ in particular. This convention will even extend to arithmetic modulo $\themod$: The underlying set of the cyclic group $\Scyclicgroup{\themod}$ will  be $\SYnumbers{\themod}$, rather than $\{0,\ldots,\themod-1\}$. Moreover, the quotient and remainder maps are chosen in such a way that $1\mapsto (1,1)$. 
\begin{notation}
    \label{definition:quotient-remainder-maps}
      For any $\Gpos\in\Sintegers$ let $(\TsliceOX{\Gpos}{\themod},\TlayerOX{\Gpos}{\themod})$ be the unique  $(\Gslice,\Glayer)\in\Sintegers\Ssetmonoidalproduct\Tcg$ with $\Gpos=(\Gslice-1)\themod+\Glayer$.
    \end{notation}
    In the following, the cartesian product set $\Sintegers\Ssetmonoidalproduct\Tcg$ will be considered to have the lexicographic total order.  For any elements $\GsliceI{1},\GsliceI{2}$ of $\Sintegers$ and $\GlayerI{1},\GlayerI{2}$ of $\Tcg$ then $(\GsliceI{1},\GlayerI{1})\leq (\GsliceI{2},\GlayerI{2})$ if and only if either $\GsliceI{1}<\GsliceI{2}$ or both $\GsliceI{1}=\GsliceI{2}$ and $\GlayerI{1}\leq \GlayerI{2}$.
\par
For the purposes of illustration,  $\Sintegers\Ssetmonoidalproduct\Tcg$ will often be identified in a specific way with a certain tiling of the strip $\Sreals\Ssetmonoidalproduct\left\rbrack0,\themod\right\rbrack$. Namely, any $(\Gslice,\Glayer)\in\Sintegers\Ssetmonoidalproduct \Tcg$ is thought of as indexing the tile $\left\rbrack\Gslice-1,\Gslice\right\rbrack\Ssetmonoidalproduct\left\rbrack\Glayer-1,\Glayer\right\rbrack$. If the first component of $\Sreals\Ssetmonoidalproduct\left\rbrack 0,\themod\right\rbrack$ is drawn horizontally from left to right and the second one vertically from bottom to top, then enumerating the tiles in ascending order of $\Sintegers\Ssetmonoidalproduct \Tcg$ means counting tiles by their upper right corners columnwise from bottom to top and from left to right.
\begin{IEEEeqnarray*}{C}
        \begin{tikzpicture}[baseline = .5*0.6cm - \MathAxis]
        \def\YTboxsize{1.cm}
        \tikzset{YTbox/.style={fill=white, draw=black}}
        \tikzset{YTentry/.style={text width=\YTboxsize, align=center, inner sep=0pt, minimum height=\YTboxsize, anchor=south west}}
        \tikzset{YTnumber/.style={text width={.5*\YTboxsize}, align=center, inner sep=0pt, minimum height={.5*\YTboxsize}, anchor=south west, gray}}
        \draw[->] ({-0.*\YTboxsize},{0.0*\YTboxsize}) -- ({8.*\YTboxsize},{.0*\YTboxsize});
        \draw[->] ({.*\YTboxsize},{-.15*\YTboxsize}) -- ({.*\YTboxsize},{7.0*\YTboxsize});
        \draw[dashed] ({-0.*\YTboxsize},{6.0*\YTboxsize}) -- ({8.*\YTboxsize},{6.0*\YTboxsize});
        \draw [YTbox] ({1.0*\YTboxsize},{5.0*\YTboxsize}) rectangle +({1.0*\YTboxsize},{1.0*\YTboxsize});        
        \draw [YTbox] ({2.0*\YTboxsize},{0.0*\YTboxsize}) rectangle +({1.0*\YTboxsize},{1.0*\YTboxsize});
        \draw [YTbox] ({2.0*\YTboxsize},{1.0*\YTboxsize}) rectangle +({1.0*\YTboxsize},{1.0*\YTboxsize});
        \draw [YTbox] ({2.0*\YTboxsize},{2.0*\YTboxsize}) rectangle +({1.0*\YTboxsize},{1.0*\YTboxsize});
        \draw [YTbox] ({2.0*\YTboxsize},{5.0*\YTboxsize}) rectangle +({1.0*\YTboxsize},{1.0*\YTboxsize});        
        \draw [YTbox] ({3.0*\YTboxsize},{0.0*\YTboxsize}) rectangle +({1.0*\YTboxsize},{1.0*\YTboxsize});
        \draw [YTbox] ({3.0*\YTboxsize},{1.0*\YTboxsize}) rectangle +({1.0*\YTboxsize},{1.0*\YTboxsize});
        \draw [YTbox] ({3.0*\YTboxsize},{2.0*\YTboxsize}) rectangle +({1.0*\YTboxsize},{1.0*\YTboxsize});
        \draw [YTbox] ({3.0*\YTboxsize},{5.0*\YTboxsize}) rectangle +({1.0*\YTboxsize},{1.0*\YTboxsize});
        \draw [YTbox] ({4.0*\YTboxsize},{0.0*\YTboxsize}) rectangle +({1.0*\YTboxsize},{1.0*\YTboxsize});
        \draw ({-0.15*\YTboxsize},{0.0*\YTboxsize}) -- node [pos=-.5, anchor=east] {$0$} ({.15*\YTboxsize},{0.0*\YTboxsize});        
        \draw ({-0.15*\YTboxsize},{1.0*\YTboxsize}) -- node [pos=-.5, anchor=east] {$1$} ({.15*\YTboxsize},{1.0*\YTboxsize});
        \draw ({-0.15*\YTboxsize},{2.0*\YTboxsize}) -- node [pos=-.5, anchor=east] {$2$} ({.15*\YTboxsize},{2.0*\YTboxsize});
        \draw ({-0.15*\YTboxsize},{3.0*\YTboxsize}) -- node [pos=-.5, anchor=east] {$3$} ({.15*\YTboxsize},{3.0*\YTboxsize});
        \draw ({-0.15*\YTboxsize},{5.0*\YTboxsize}) -- node [pos=-.5, anchor=east] {$\themod-1$} ({.15*\YTboxsize},{5.0*\YTboxsize});
        \draw ({-0.15*\YTboxsize},{6.0*\YTboxsize}) -- node [pos=-.5, anchor=east] {$\themod$} ({.15*\YTboxsize},{6.0*\YTboxsize});
        \draw ({2.*\YTboxsize},{-.15*\YTboxsize}) -- node [pos=-.5, anchor=north] {} ({2.*\YTboxsize},{.15*\YTboxsize});
        \draw ({3.*\YTboxsize},{-.15*\YTboxsize}) -- node [pos=-.5, anchor=north] {$\Gslice-1$} ({3.*\YTboxsize},{.15*\YTboxsize});
        \draw ({4.*\YTboxsize},{-.15*\YTboxsize}) -- node [pos=-.5, anchor=north] {$\Gslice\vphantom{-1}$} ({4.*\YTboxsize},{.15*\YTboxsize});
        \draw[loosely dotted, very thick] ({2.5*\YTboxsize},{3.25*\YTboxsize}) to ({2.5*\YTboxsize},{4.75*\YTboxsize});
        \draw[loosely dotted, very thick] ({3.5*\YTboxsize},{3.25*\YTboxsize}) to ({3.5*\YTboxsize},{4.75*\YTboxsize});
        \draw[loosely dotted, very thick] ({1.5*\YTboxsize},{3.25*\YTboxsize}) to ({1.5*\YTboxsize},{4.75*\YTboxsize});
        \draw[loosely dotted, very thick] ({4.5*\YTboxsize},{1.25*\YTboxsize}) to ({4.5*\YTboxsize},{2.75*\YTboxsize});
        \node at ({3.5*\YTboxsize},{4.75*\YTboxsize}) {};
        \node[fill=black, circle, inner sep = .5 mm] at ({2.*\YTboxsize},{6.*\YTboxsize}) {};        
        \node[fill=black, circle, inner sep = .5 mm] at ({3.*\YTboxsize},{1.*\YTboxsize}) {};
        \node[fill=black, circle, inner sep = .5 mm] at ({3.*\YTboxsize},{2.*\YTboxsize}) {};
        \node[fill=black, circle, inner sep = .5 mm] at ({3.*\YTboxsize},{3.*\YTboxsize}) {};
        \node[fill=black, circle, inner sep = .5 mm] at ({3.*\YTboxsize},{6.*\YTboxsize}) {};
        \node[fill=black, circle, inner sep = .5 mm] at ({4.*\YTboxsize},{1.*\YTboxsize}) {};
        \node[fill=black, circle, inner sep = .5 mm] at ({4.*\YTboxsize},{2.*\YTboxsize}) {};
        \node[fill=black, circle, inner sep = .5 mm] at ({4.*\YTboxsize},{3.*\YTboxsize}) {};
        \node[fill=black, circle, inner sep = .5 mm] at ({4.*\YTboxsize},{6.*\YTboxsize}) {};
        \node[fill=black, circle, inner sep = .5 mm] at ({5.*\YTboxsize},{1.*\YTboxsize}) {};
        \node[anchor=west] (tilelabel) at ({6.*\YTboxsize},{.5*\YTboxsize}) {tile $(\nu, 1)$};
        \draw [->] (tilelabel.west) -- ({3.5*\YTboxsize},{.5*\YTboxsize});
        \draw [densely dotted, -Stealth, shorten <= {.25*\YTboxsize}, shorten >= {.25*\YTboxsize}] ({2.*\YTboxsize},{6.*\YTboxsize}) to[out=-40, in=120] ({3.*\YTboxsize},{1.*\YTboxsize});
        \draw [densely dotted, -Stealth, shorten <= {.25*\YTboxsize}, shorten >= {.25*\YTboxsize}] ({3.*\YTboxsize},{1.*\YTboxsize}) to[out=40, in=320] ({3.*\YTboxsize},{2.*\YTboxsize});
        \draw [densely dotted, -Stealth, shorten <= {.25*\YTboxsize}, shorten >= {.25*\YTboxsize}] ({3.*\YTboxsize},{2.*\YTboxsize}) to[out=40, in=320] ({3.*\YTboxsize},{3.*\YTboxsize});
      \end{tikzpicture}
    \end{IEEEeqnarray*}

    \subsubsection{Horizontal sections of lexicographic intervals}
    \label{division:the_construction-the_modular_arithmetic_in_the_definition-horizontal_sections_of_lexicographic_intervals}
    A family of numbers which will appear in the definition of $\ThlfunctorOC{\themod}{\context}$ can be interpreted as the sizes of the horizontal sections of certain finite intervals in $\Sintegers\Ssetmonoidalproduct\Tcg$.
    \par 
For any subset $\anyset$ of $\Sintegers\Ssetmonoidalproduct\Tcg$ let   $\anysets{\Glayer}$ denote the \emph{horizontal $\Glayer$\-/section} $\left\{\Gslice\in\Sintegers\middle\vert(\Gslice,\Glayer)\in \anyset\right\}$ of $\anyset$. Graphically, that is the set of tiles in the single \enquote{layer} $\Sreals\Ssetmonoidalproduct\left\rbrack\Glayer-1,\Glayer\right\rbrack$ which belong to $\anyset$.
A subset $\anyset$ of any ordered set, not necessarily $\Sintegers\Ssetmonoidalproduct\Tcg$, is called an \emph{interval} if  for any elements $\anyleftel$, $\anyrightel$ of $\anyset$ and for arbitrary $\anymidel$, whenever $\anyleftel<\anymidel<\anyrightel$, then also $\anymidel\in\anyset$. General finite intervals of $\Sintegers\Ssetmonoidalproduct\Tcg$ come in a variety of shapes.
    \begin{IEEEeqnarray*}{rCl}
      \begin{tikzpicture}
              \def\YTboxsize{0.6cm}
        \tikzset{YTbox/.style={fill=white, draw=black}}
        \tikzset{YTentry/.style={text width=\YTboxsize, align=center, inner sep=0pt, minimum height=\YTboxsize, anchor=south west}}
        \tikzset{YTnumber/.style={text width={.5*\YTboxsize}, align=center, inner sep=0pt, minimum height={.5*\YTboxsize}, anchor=south west, gray}}                        
        \node[align=center] at ({-2.*\YTboxsize},{1.5*\YTboxsize}) {$\themod=3$};
        \begin{scope}[xshift={0.0*\YTboxsize}]
        \draw [YTbox] ({0.0*\YTboxsize},{1.0*\YTboxsize}) rectangle +({1.0*\YTboxsize},{1.0*\YTboxsize});
        \draw [YTbox] ({0.0*\YTboxsize},{2.0*\YTboxsize}) rectangle +({1.0*\YTboxsize},{1.0*\YTboxsize});
      \end{scope}
      \begin{scope}[xshift={3.0*\YTboxsize}]
        \draw [YTbox] ({0.0*\YTboxsize},{2.0*\YTboxsize}) rectangle +({1.0*\YTboxsize},{1.0*\YTboxsize});
        \draw [YTbox] ({1.0*\YTboxsize},{0.0*\YTboxsize}) rectangle +({1.0*\YTboxsize},{1.0*\YTboxsize});
      \end{scope}
      \begin{scope}[xshift={6.0*\YTboxsize}]
        \draw [YTbox] ({0.0*\YTboxsize},{1.0*\YTboxsize}) rectangle +({1.0*\YTboxsize},{1.0*\YTboxsize});
        \draw [YTbox] ({0.0*\YTboxsize},{2.0*\YTboxsize}) rectangle +({1.0*\YTboxsize},{1.0*\YTboxsize});
        \draw [YTbox] ({1.0*\YTboxsize},{0.0*\YTboxsize}) rectangle +({1.0*\YTboxsize},{1.0*\YTboxsize});
        \draw [YTbox] ({1.0*\YTboxsize},{1.0*\YTboxsize}) rectangle +({1.0*\YTboxsize},{1.0*\YTboxsize});
      \end{scope}
      \begin{scope}[xshift={9.0*\YTboxsize}]
        \draw [YTbox] ({0.0*\YTboxsize},{2.0*\YTboxsize}) rectangle +({1.0*\YTboxsize},{1.0*\YTboxsize});
        \draw [YTbox] ({1.0*\YTboxsize},{0.0*\YTboxsize}) rectangle +({1.0*\YTboxsize},{1.0*\YTboxsize});
        \draw [YTbox] ({1.0*\YTboxsize},{1.0*\YTboxsize}) rectangle +({1.0*\YTboxsize},{1.0*\YTboxsize});
        \draw [YTbox] ({1.0*\YTboxsize},{2.0*\YTboxsize}) rectangle +({1.0*\YTboxsize},{1.0*\YTboxsize});
        \draw [YTbox] ({2.0*\YTboxsize},{0.0*\YTboxsize}) rectangle +({1.0*\YTboxsize},{1.0*\YTboxsize});         
      \end{scope}
      \begin{scope}[xshift={14.0*\YTboxsize}]
        \draw [YTbox] ({0.0*\YTboxsize},{0.0*\YTboxsize}) rectangle +({1.0*\YTboxsize},{1.0*\YTboxsize});
        \draw [YTbox] ({0.0*\YTboxsize},{1.0*\YTboxsize}) rectangle +({1.0*\YTboxsize},{1.0*\YTboxsize});
        \draw [YTbox] ({0.0*\YTboxsize},{2.0*\YTboxsize}) rectangle +({1.0*\YTboxsize},{1.0*\YTboxsize});
        \draw [YTbox] ({1.0*\YTboxsize},{0.0*\YTboxsize}) rectangle +({1.0*\YTboxsize},{1.0*\YTboxsize});
        \draw [YTbox] ({1.0*\YTboxsize},{1.0*\YTboxsize}) rectangle +({1.0*\YTboxsize},{1.0*\YTboxsize});
        \draw [YTbox] ({1.0*\YTboxsize},{2.0*\YTboxsize}) rectangle +({1.0*\YTboxsize},{1.0*\YTboxsize});
        \draw [YTbox] ({2.0*\YTboxsize},{0.0*\YTboxsize}) rectangle +({1.0*\YTboxsize},{1.0*\YTboxsize});         
      \end{scope}
      \end{tikzpicture}
    \end{IEEEeqnarray*}
    \par
    The definition of $\ThlfunctorOC{\themod}{\context}$ is related specifically to finite  intervals $\anyinterval$ whose minimal element is $(1,1)$.  Such a set  $\anyinterval$  is more restricted in its shape and uniquely determined by its size $\Scardof{\anyinterval}$. More precisely, if $\Gquotient=\TsliceX{\Scardof{\anyinterval}}$ and $\Gremainder= \TlayerX{\Scardof{\anyinterval}}$, then there are exactly $\Gquotient$ elements in each of the $\Gremainder$ horizontal sections $\anyintervals{1},\anyintervals{2},\ldots,\anyintervals{\Gremainder}$ and exactly $\Gquotient-1$ in each of the $\themod-\Gremainder$ horizontal sections $\anyintervals{\Gremainder+1},\anyintervals{\Gremainder+2},\ldots,\anyintervals{\themod}$.
\begin{IEEEeqnarray*}{rCl}
            \begin{tikzpicture}[baseline=.3cm-\MathAxis]
        \def\YTboxsize{0.6cm}
        \tikzset{YTbox/.style={fill=white, draw=black}}
        \tikzset{YTentry/.style={text width=\YTboxsize, align=center, inner sep=0pt, minimum height=\YTboxsize, anchor=south west}}
        \draw [YTbox] ({0.0*\YTboxsize},{0.0*\YTboxsize}) rectangle +({1.0*\YTboxsize},{1.0*\YTboxsize});
        \draw [YTbox] ({0.0*\YTboxsize},{3.0*\YTboxsize}) rectangle +({1.0*\YTboxsize},{1.0*\YTboxsize});
        \draw[loosely dotted, thick] ({.5*\YTboxsize},{1.25*\YTboxsize}) to ({.5*\YTboxsize},{2.75*\YTboxsize});
        \draw[decoration=brace, decorate] ({1.0*\YTboxsize},{-.25*\YTboxsize}) to node[below = {.25*\YTboxsize}] {$1$} ({0.0*\YTboxsize},{-.25*\YTboxsize});
        \draw[decoration=brace, decorate] ({1.25*\YTboxsize},{4.*\YTboxsize}) to node[anchor=west, align=left,right = {.25*\YTboxsize}] {$\Gdegremainder$} ({1.25*\YTboxsize},{.*\YTboxsize});
        \draw[decoration=brace, decorate] ({-.25*\YTboxsize},{4.*\YTboxsize}) to node[anchor=east, align=right,left = {.*\YTboxsize}] {$\themod-\Gdegremainder$} ({-.25*\YTboxsize},{8.*\YTboxsize});
        \node at ({.5*\YTboxsize},{-2.5*\YTboxsize}) {Case $\Gdegquotient=1$};
\end{tikzpicture}    
              \begin{tikzpicture}[baseline=.3cm-\MathAxis]
        \def\YTboxsize{0.6cm}
        \tikzset{YTbox/.style={fill=white, draw=black}}
        \tikzset{YTentry/.style={text width=\YTboxsize, align=center, inner sep=0pt, minimum height=\YTboxsize, anchor=south west}}
        \draw [YTbox] ({0.0*\YTboxsize},{0.0*\YTboxsize}) rectangle +({1.0*\YTboxsize},{1.0*\YTboxsize});
        \draw [YTbox] ({0.0*\YTboxsize},{7.0*\YTboxsize}) rectangle +({1.0*\YTboxsize},{1.0*\YTboxsize});
        \draw [YTbox] ({3.0*\YTboxsize},{0.0*\YTboxsize}) rectangle +({1.0*\YTboxsize},{1.0*\YTboxsize});
        \draw [YTbox] ({3.0*\YTboxsize},{7.0*\YTboxsize}) rectangle +({1.0*\YTboxsize},{1.0*\YTboxsize});
        \draw[loosely dotted, thick] ({1.25*\YTboxsize},{.5*\YTboxsize}) to ({2.75*\YTboxsize},{.5*\YTboxsize});
        \draw[loosely dotted, thick] ({1.25*\YTboxsize},{7.5*\YTboxsize}) to ({2.75*\YTboxsize},{7.5*\YTboxsize});
        \draw[loosely dotted, thick] ({.5*\YTboxsize},{1.25*\YTboxsize}) to ({.5*\YTboxsize},{6.75*\YTboxsize});
        \draw[loosely dotted, thick] ({3.5*\YTboxsize},{1.25*\YTboxsize}) to ({3.5*\YTboxsize},{6.75*\YTboxsize});                
        \draw[decoration=brace, decorate] ({4.0*\YTboxsize},{-.25*\YTboxsize}) to node[below = {.25*\YTboxsize}] {$\Gdegquotient$} ({0.0*\YTboxsize},{-.25*\YTboxsize});
        \draw[decoration=brace, decorate] ({-.25*\YTboxsize},{0.*\YTboxsize}) to node[anchor=east, align=right,left = {.*\YTboxsize}] {$\themod$} ({-.25*\YTboxsize},{8.*\YTboxsize});
        \node at ({2.5*\YTboxsize},{-2.5*\YTboxsize}) {Case $ \Gdegremainder=\themod$};
\end{tikzpicture}  
            \begin{tikzpicture}[baseline=.3cm-\MathAxis]
        \def\YTboxsize{0.6cm}
        \tikzset{YTbox/.style={fill=white, draw=black}}
        \tikzset{YTentry/.style={text width=\YTboxsize, align=center, inner sep=0pt, minimum height=\YTboxsize, anchor=south west}}
        \draw [YTbox] ({0.0*\YTboxsize},{0.0*\YTboxsize}) rectangle +({1.0*\YTboxsize},{1.0*\YTboxsize});
        \draw [YTbox] ({0.0*\YTboxsize},{3.0*\YTboxsize}) rectangle +({1.0*\YTboxsize},{1.0*\YTboxsize});
        \draw [YTbox] ({0.0*\YTboxsize},{4.0*\YTboxsize}) rectangle +({1.0*\YTboxsize},{1.0*\YTboxsize});
        \draw [YTbox] ({0.0*\YTboxsize},{7.0*\YTboxsize}) rectangle +({1.0*\YTboxsize},{1.0*\YTboxsize});
        \draw [YTbox] ({3.0*\YTboxsize},{0.0*\YTboxsize}) rectangle +({1.0*\YTboxsize},{1.0*\YTboxsize});
        \draw [YTbox] ({3.0*\YTboxsize},{3.0*\YTboxsize}) rectangle +({1.0*\YTboxsize},{1.0*\YTboxsize});
        \draw [YTbox] ({3.0*\YTboxsize},{4.0*\YTboxsize}) rectangle +({1.0*\YTboxsize},{1.0*\YTboxsize});
        \draw [YTbox] ({3.0*\YTboxsize},{7.0*\YTboxsize}) rectangle +({1.0*\YTboxsize},{1.0*\YTboxsize});
        \draw [YTbox] ({4.0*\YTboxsize},{0.0*\YTboxsize}) rectangle +({1.0*\YTboxsize},{1.0*\YTboxsize});
        \draw [YTbox] ({4.0*\YTboxsize},{3.0*\YTboxsize}) rectangle +({1.0*\YTboxsize},{1.0*\YTboxsize});
        \draw[loosely dotted, thick] ({1.25*\YTboxsize},{.5*\YTboxsize}) to ({2.75*\YTboxsize},{.5*\YTboxsize});
        \draw[loosely dotted, thick] ({1.25*\YTboxsize},{3.5*\YTboxsize}) to ({2.75*\YTboxsize},{3.5*\YTboxsize});
        \draw[loosely dotted, thick] ({1.25*\YTboxsize},{4.5*\YTboxsize}) to ({2.75*\YTboxsize},{4.5*\YTboxsize});
        \draw[loosely dotted, thick] ({1.25*\YTboxsize},{7.5*\YTboxsize}) to ({2.75*\YTboxsize},{7.5*\YTboxsize});
        \draw[loosely dotted, thick] ({.5*\YTboxsize},{1.25*\YTboxsize}) to ({.5*\YTboxsize},{2.75*\YTboxsize});
        \draw[loosely dotted, thick] ({3.5*\YTboxsize},{1.25*\YTboxsize}) to ({3.5*\YTboxsize},{2.75*\YTboxsize});
        \draw[loosely dotted, thick] ({4.5*\YTboxsize},{1.25*\YTboxsize}) to ({4.5*\YTboxsize},{2.75*\YTboxsize});
        \draw[loosely dotted, thick] ({.5*\YTboxsize},{5.25*\YTboxsize}) to ({.5*\YTboxsize},{6.75*\YTboxsize});
        \draw[loosely dotted, thick] ({3.5*\YTboxsize},{5.25*\YTboxsize}) to ({3.5*\YTboxsize},{6.75*\YTboxsize});        
        \draw[decoration=brace, decorate] ({5.0*\YTboxsize},{-.25*\YTboxsize}) to node[below = {.25*\YTboxsize}] {$\Gdegquotient$} ({0.0*\YTboxsize},{-.25*\YTboxsize});
        \draw[decoration=brace, decorate] ({0.0*\YTboxsize},{8.25*\YTboxsize}) to node[above = {.25*\YTboxsize}] {$\Gdegquotient-1$} ({4.0*\YTboxsize},{8.25*\YTboxsize});
        \draw[decoration=brace, decorate] ({5.25*\YTboxsize},{4.*\YTboxsize}) to node[anchor=west, align=left,right = {.25*\YTboxsize}] {$\Gdegremainder$} ({5.25*\YTboxsize},{.*\YTboxsize});
        \draw[decoration=brace, decorate] ({-.25*\YTboxsize},{4.*\YTboxsize}) to node[anchor=east, align=right,left = {.*\YTboxsize}] {$\themod-\Gdegremainder$} ({-.25*\YTboxsize},{8.*\YTboxsize});
        \node at ({2.5*\YTboxsize},{-2.5*\YTboxsize}) {Case $\Gdegquotient\neq 1$ and $ \Gdegremainder\neq \themod$};
      \end{tikzpicture}      
    \end{IEEEeqnarray*}
Case distinctions can be avoided by the following shorthand, where  for any elements $\firstint,\secondint$ of $\Sintegers$ the indicator $\Szeta{\firstint}{\secondint}$ is $1$ if $\firstint\leq\secondint$ and $0$ otherwise.
    \begin{notation}
      \label{definition:magic-numbers}
      For any  $\Glength\in\Sintegers$ and $\Glayer\in\Tcg$ let
      \begin{IEEEeqnarray*}{rCl}
       \TllX{\themod}{\Glength}{\Glayer}&\Seqpd& \TsliceX{\Glength}-1+\Szeta{\Glayer}{\TlayerX{\Glength}} .
      \end{IEEEeqnarray*}
    \end{notation}
    In the following, for each $\Glength\in\Sintegersnn$ let $\goodset{\Glength}$ be the unique interval of $\Sintegers\Ssetmonoidalproduct\Tcg$ with $\min(\goodset{\Glength})=(1,1)$ and $\Scardof{\goodset{\Glength}}=\Glength$.     The above observation about the horizontal sections of finite intervals with minimum $(1,1)$ can then be expressed conveniently
    by saying that for any    $\Glayer\in\Tcg$
    \begin{IEEEeqnarray*}{rCl}
            \goodlayer{\Glength}{\Glayer}=\SYnumbers{\TllX{\themod}{\Glength}{\Glayer}}.\IEEEyesnumber\label{eq:motivation-degree_archetype}
    \end{IEEEeqnarray*}
In particular, the numbers defined in No\-ta\-tion~\ref{definition:magic-numbers} are  always non\-/negative.
\begin{lemma}
  \label{result:congruence_class_sizes-are-nonnegative}
 $ \TllX{\themod}{\Glength}{\Glayer}\in\Sintegersnn$  for any $\Glayer\in\Tcg$ and any $\Glength\in\Sintegersnn$.
\end{lemma}
\begin{proof}
  If $\Gquotient\Seqpd \TsliceX{\Glength}$ and $\Gremainder\Seqpd \TlayerX{\Glength}$, then $ \Glength=(\Gquotient-1)\themod+\Gremainder\leq \Gquotient \themod$ by $\Gremainder\leq \themod$. Hence, $0\leq \Gquotient\themod$ by $0\leq \Glength$. Thus, $0\leq \Gquotient$ by $0< \themod$. Consequently, if $\Glayer\leq \Gremainder$, which is to say $\Szeta{\Glayer}{\Gremainder}=1$, then $0\leq \Gquotient=\Gquotient-1+\Szeta{\Glayer}{\Gremainder}=\TllX{\themod}{\Glength}{\Glayer}$. Should $\Gremainder<\Glayer$, then $\Gremainder<\themod$ by $\Glayer\leq \themod$. It follows that $0\leq \Glength=(\Gquotient-1)\themod+\Gremainder<\Gquotient\themod$ and thus $0<\Gquotient$ by $0<\themod$. This ensures $0\leq \Gquotient -1=\Gquotient -1+\Szeta{\Glayer}{\Gremainder}=\TllX{\themod}{\Glength}{\Glayer}$ by $\Szeta{\Glayer}{\Gremainder}=0$. In conclusion, $0\leq \TllX{\themod}{\Glength}{\Glayer}$ in any case.
\end{proof}

\subsubsection{Disjoint union of lexicographic intervals}
\label{division:the_construction-the_modular_arithmetic_in_the_definition-disjoint_union_of_lexicographic_intervals}
In order to see that the definition of $\ThlfunctorOC{\themod}{\context}$ even makes sense, it will be necessary to appreciate what happens to the horizontal sections of two finite intervals in $\Sintegers\Ssetmonoidalproduct\Tcg$ under \enquote{addition}.
What is meant here by addition is the operation $\ordinalsum$ of taking two finite intervals in a discrete totally ordered set without endpoints which have the same minimum, shifting the second interval by as many positions in the total order as the first interval has elements and then forming the union of the first interval and the image of the second interval. The result is a new interval with the same minimal element.
\par 
For example, if the totally ordered set in question is $\Sintegers$ and the two intervals are $\SYnumbers{\Tleftlength}$ and $\SYnumbers{\Trightlength}$ for elements $\Tleftlength,\Trightlength$ of $\Sintegersnn$, then in order to form their \enquote{sum} $\SYnumbers{\Tleftlength}\ordinalsumX\SYnumbers{\Trightlength}=\SYnumbers{\Tleftlength+\Trightlength}=\SYnumbers{\Tleftlength}\cup (\Tleftlength+\SYnumbers{\Trightlength})$, the number $\Tleftlength$ is added to each element of $\SYnumbers{\Trightlength}$ before the union with $\SYnumbers{\Tleftlength}$ is formed. 
       \begin{IEEEeqnarray*}{C}
      \begin{tikzpicture}
        \def\YTboxsize{0.6cm}
        \tikzset{YTbox/.style={fill=white, draw=black}}
        \tikzset{YTentry/.style={text width=\YTboxsize, align=center, inner sep=0pt, minimum height=\YTboxsize, anchor=south west}}
        \tikzset{YTnumber/.style={text width={.5*\YTboxsize}, align=center, inner sep=0pt, minimum height={.5*\YTboxsize}, anchor=south west, gray}}                
        \draw [YTbox] ({0.0*\YTboxsize},{0.0*\YTboxsize}) rectangle +({1.0*\YTboxsize},{1.0*\YTboxsize});
        \draw [YTbox] ({1.0*\YTboxsize},{0.0*\YTboxsize}) rectangle +({1.0*\YTboxsize},{1.0*\YTboxsize});
        \draw [YTbox] ({2.0*\YTboxsize},{0.0*\YTboxsize}) rectangle +({1.0*\YTboxsize},{1.0*\YTboxsize});
        \draw [thick, dotted] ({3.375*\YTboxsize},{0.5*\YTboxsize}) to ({4.625*\YTboxsize},{0.5*\YTboxsize});
        \draw [YTbox] ({5.0*\YTboxsize},{0.0*\YTboxsize}) rectangle +({1.0*\YTboxsize},{1.0*\YTboxsize});
        \draw [YTbox] ({6.0*\YTboxsize},{0.0*\YTboxsize}) rectangle +({1.0*\YTboxsize},{1.0*\YTboxsize});        
        \node at ({0.5*\YTboxsize},{-0.3*\YTboxsize}) {$\scriptscriptstyle 1$};
        \node at ({1.5*\YTboxsize},{-0.3*\YTboxsize}) {$\scriptscriptstyle 2$};
        \node at ({6.5*\YTboxsize},{-0.3*\YTboxsize}) {$\scriptscriptstyle \Tleftlength$};
         \begin{scope}[xshift={11*\YTboxsize}]
        \draw [YTbox, fill= lightgray] ({0.0*\YTboxsize},{0.0*\YTboxsize}) rectangle +({1.0*\YTboxsize},{1.0*\YTboxsize});
        \draw [YTbox, fill= lightgray] ({1.0*\YTboxsize},{0.0*\YTboxsize}) rectangle +({1.0*\YTboxsize},{1.0*\YTboxsize});
        \draw [YTbox, fill= lightgray] ({2.0*\YTboxsize},{0.0*\YTboxsize}) rectangle +({1.0*\YTboxsize},{1.0*\YTboxsize});
        \draw [YTbox, fill= lightgray] ({3.0*\YTboxsize},{0.0*\YTboxsize}) rectangle +({1.0*\YTboxsize},{1.0*\YTboxsize});
        \draw [thick, dotted] ({4.375*\YTboxsize},{0.5*\YTboxsize}) to ({5.625*\YTboxsize},{0.5*\YTboxsize});
        \draw [YTbox, fill= lightgray] ({6.0*\YTboxsize},{0.0*\YTboxsize}) rectangle +({1.0*\YTboxsize},{1.0*\YTboxsize});
        \draw [YTbox, fill= lightgray] ({7.0*\YTboxsize},{0.0*\YTboxsize}) rectangle +({1.0*\YTboxsize},{1.0*\YTboxsize});
        \node at ({0.5*\YTboxsize},{-0.3*\YTboxsize}) {$\scriptscriptstyle 1$};
        \node at ({1.5*\YTboxsize},{-0.3*\YTboxsize}) {$\scriptscriptstyle 2$};
        \node at ({7.5*\YTboxsize},{-0.3*\YTboxsize}) {$\scriptscriptstyle \Trightlength$};
      \end{scope}
      \draw[->] ({3.*\YTboxsize},{-0.5*\YTboxsize}) to ++({2.0*\YTboxsize},{-1.5*\YTboxsize});
      \draw[->] ({16.*\YTboxsize},{-0.5*\YTboxsize}) to ++({-2.0*\YTboxsize},{-1.5*\YTboxsize});      
       \begin{scope}[xshift={2*\YTboxsize}, yshift={-3.5*\YTboxsize}]
        \draw [YTbox] ({0.0*\YTboxsize},{0.0*\YTboxsize}) rectangle +({1.0*\YTboxsize},{1.0*\YTboxsize});
        \draw [YTbox] ({1.0*\YTboxsize},{0.0*\YTboxsize}) rectangle +({1.0*\YTboxsize},{1.0*\YTboxsize});
        \draw [YTbox] ({2.0*\YTboxsize},{0.0*\YTboxsize}) rectangle +({1.0*\YTboxsize},{1.0*\YTboxsize});
        \draw [thick, dotted] ({3.375*\YTboxsize},{0.5*\YTboxsize}) to ({4.625*\YTboxsize},{0.5*\YTboxsize});
        \draw [YTbox] ({5.0*\YTboxsize},{0.0*\YTboxsize}) rectangle +({1.0*\YTboxsize},{1.0*\YTboxsize});
        \draw [YTbox] ({6.0*\YTboxsize},{0.0*\YTboxsize}) rectangle +({1.0*\YTboxsize},{1.0*\YTboxsize});
        \draw [YTbox, fill= lightgray] ({7.0*\YTboxsize},{0.0*\YTboxsize}) rectangle +({1.0*\YTboxsize},{1.0*\YTboxsize});
        \draw [YTbox, fill= lightgray] ({8.0*\YTboxsize},{0.0*\YTboxsize}) rectangle +({1.0*\YTboxsize},{1.0*\YTboxsize});
        \draw [YTbox, fill= lightgray] ({9.0*\YTboxsize},{0.0*\YTboxsize}) rectangle +({1.0*\YTboxsize},{1.0*\YTboxsize});
        \draw [YTbox, fill= lightgray] ({10.0*\YTboxsize},{0.0*\YTboxsize}) rectangle +({1.0*\YTboxsize},{1.0*\YTboxsize});
        \draw [thick, dotted] ({11.375*\YTboxsize},{0.5*\YTboxsize}) to ({12.625*\YTboxsize},{0.5*\YTboxsize});
        \draw [YTbox, fill= lightgray] ({13.0*\YTboxsize},{0.0*\YTboxsize}) rectangle +({1.0*\YTboxsize},{1.0*\YTboxsize});
        \draw [YTbox, fill= lightgray] ({14.0*\YTboxsize},{0.0*\YTboxsize}) rectangle +({1.0*\YTboxsize},{1.0*\YTboxsize});
        \node at ({0.5*\YTboxsize},{-0.3*\YTboxsize}) {$\scriptscriptstyle 1$};
        \node at ({1.5*\YTboxsize},{-0.3*\YTboxsize}) {$\scriptscriptstyle 2$};
        \node at ({6.5*\YTboxsize},{-0.3*\YTboxsize}) {$\scriptscriptstyle \Tleftlength$};
        \node[gray] at ({0.5*\YTboxsize},{1.3*\YTboxsize}) {$\scriptscriptstyle 1$};
        \node[gray] at ({1.5*\YTboxsize},{1.3*\YTboxsize}) {$\scriptscriptstyle 2$};
        \node[gray] at ({6.5*\YTboxsize},{1.3*\YTboxsize}) {$\scriptscriptstyle \Tleftlength$};
        \node[gray] at ({7.5*\YTboxsize},{1.3*\YTboxsize}) {$\scriptscriptstyle 1$};
        \node[gray] at ({8.5*\YTboxsize},{1.3*\YTboxsize}) {$\scriptscriptstyle 2$};
        \node[gray] at ({14.5*\YTboxsize},{1.3*\YTboxsize}) {$\scriptscriptstyle \Trightlength$};
        \node at ({7.5*\YTboxsize},{-0.3*\YTboxsize}) {$\scriptscriptstyle \Tleftlength+1$};
        \node at ({8.5*\YTboxsize},{-0.3*\YTboxsize}) {$\scriptscriptstyle \Tleftlength+2$};
        \node at ({14.5*\YTboxsize},{-0.3*\YTboxsize}) {$\scriptscriptstyle \Tleftlength+\Trightlength$};
       \end{scope}
\end{tikzpicture}
\end{IEEEeqnarray*}
\par
Likewise, in $\Sintegers\Ssetmonoidalproduct\Tcg$, adding $\goodset{\Tleftlength}$ and $\goodset{\Trightlength}$ yields $\goodset{\Tleftlength}\ordinalsumX\goodset{\Trightlength}=\goodset{\Tleftlength+\Trightlength}$. The well\-/definedness of $\ThlfunctorOC{\themod}{\context}$ hinges on what this addition looks like in terms of the horizontal sections.
\par
Shifting any subset $\anyinterval$ of $\Sintegers\Ssetmonoidalproduct\Tcg$ by a single position is the same thing as cyclically permuting $(\anyintervals{\Glayer})_{\Glayer\in\Tcg}$ once in positive direction  and then shifting the new horizontal $1$\-/section $\anyintervals{\themod}$ by one to the right.    
    \begin{IEEEeqnarray*}{rCl}
      \begin{tikzpicture}
              \def\YTboxsize{0.6cm}
        \tikzset{YTbox/.style={fill=white, draw=black}}
        \tikzset{YTentry/.style={text width=\YTboxsize, align=center, inner sep=0pt, minimum height=\YTboxsize, anchor=south west}}
        \tikzset{YTnumber/.style={text width={.5*\YTboxsize}, align=center, inner sep=0pt, minimum height={.5*\YTboxsize}, anchor=south west, gray}}                        
        \node[align=center] at ({10.*\YTboxsize},{-1.*\YTboxsize}) {$\themod=4$};
        \begin{scope}[xshift={0.0*\YTboxsize}]
        \draw [YTbox] ({0.0*\YTboxsize},{1.0*\YTboxsize}) rectangle +({1.0*\YTboxsize},{1.0*\YTboxsize});
        \draw [YTbox] ({0.0*\YTboxsize},{2.0*\YTboxsize}) rectangle +({1.0*\YTboxsize},{1.0*\YTboxsize});
        \draw [YTbox] ({0.0*\YTboxsize},{3.0*\YTboxsize}) rectangle +({1.0*\YTboxsize},{1.0*\YTboxsize});
        \draw [YTbox] ({1.0*\YTboxsize},{0.0*\YTboxsize}) rectangle +({1.0*\YTboxsize},{1.0*\YTboxsize});
        \draw [YTbox] ({1.0*\YTboxsize},{1.0*\YTboxsize}) rectangle +({1.0*\YTboxsize},{1.0*\YTboxsize});
        \node[fill=black, circle, inner sep = .5 mm] at ({2.*\YTboxsize},{2.*\YTboxsize}) {};
        \draw [densely dotted, -Stealth, shorten <= {.1*\YTboxsize}, shorten >= {.1*\YTboxsize}] ({2.*\YTboxsize},{2.*\YTboxsize}) to[out=40, in=320] ++({0.*\YTboxsize},{1.*\YTboxsize});        
      \end{scope}
        \begin{scope}[xshift={3.5*\YTboxsize}]
        \draw [YTbox] ({0.0*\YTboxsize},{1.0*\YTboxsize}) rectangle +({1.0*\YTboxsize},{1.0*\YTboxsize});
        \draw [YTbox] ({0.0*\YTboxsize},{2.0*\YTboxsize}) rectangle +({1.0*\YTboxsize},{1.0*\YTboxsize});
        \draw [YTbox] ({0.0*\YTboxsize},{3.0*\YTboxsize}) rectangle +({1.0*\YTboxsize},{1.0*\YTboxsize});
        \draw [YTbox] ({1.0*\YTboxsize},{0.0*\YTboxsize}) rectangle +({1.0*\YTboxsize},{1.0*\YTboxsize});
        \draw [YTbox] ({1.0*\YTboxsize},{2.0*\YTboxsize}) rectangle +({1.0*\YTboxsize},{1.0*\YTboxsize});
        \node[fill=black, circle, inner sep = .5 mm] at ({2.*\YTboxsize},{1.*\YTboxsize}) {};
        \draw [densely dotted, -Stealth, shorten <= {.1*\YTboxsize}, shorten >= {.1*\YTboxsize}] ({2.*\YTboxsize},{1.*\YTboxsize}) to[out=40, in=320] ++({0.*\YTboxsize},{1.*\YTboxsize});                
      \end{scope}
        \begin{scope}[xshift={7.0*\YTboxsize}]
        \draw [YTbox] ({0.0*\YTboxsize},{1.0*\YTboxsize}) rectangle +({1.0*\YTboxsize},{1.0*\YTboxsize});
        \draw [YTbox] ({0.0*\YTboxsize},{2.0*\YTboxsize}) rectangle +({1.0*\YTboxsize},{1.0*\YTboxsize});
        \draw [YTbox] ({0.0*\YTboxsize},{3.0*\YTboxsize}) rectangle +({1.0*\YTboxsize},{1.0*\YTboxsize});
        \draw [YTbox] ({1.0*\YTboxsize},{1.0*\YTboxsize}) rectangle +({1.0*\YTboxsize},{1.0*\YTboxsize});
        \draw [YTbox] ({1.0*\YTboxsize},{2.0*\YTboxsize}) rectangle +({1.0*\YTboxsize},{1.0*\YTboxsize});
        \node[fill=black, circle, inner sep = .5 mm] at ({1.*\YTboxsize},{4.*\YTboxsize}) {};
        \draw [densely dotted, -Stealth, shorten <= {.1*\YTboxsize}, shorten >= {.1*\YTboxsize}] ({1.*\YTboxsize},{4.*\YTboxsize}) to[out=40, in=220] ({2.*\YTboxsize},{1.*\YTboxsize});        
      \end{scope}
        \begin{scope}[xshift={10.5*\YTboxsize}]
        \draw [YTbox] ({0.0*\YTboxsize},{1.0*\YTboxsize}) rectangle +({1.0*\YTboxsize},{1.0*\YTboxsize});
        \draw [YTbox] ({0.0*\YTboxsize},{2.0*\YTboxsize}) rectangle +({1.0*\YTboxsize},{1.0*\YTboxsize});
        \draw [YTbox] ({1.0*\YTboxsize},{0.0*\YTboxsize}) rectangle +({1.0*\YTboxsize},{1.0*\YTboxsize});
        \draw [YTbox] ({1.0*\YTboxsize},{1.0*\YTboxsize}) rectangle +({1.0*\YTboxsize},{1.0*\YTboxsize});
        \draw [YTbox] ({1.0*\YTboxsize},{2.0*\YTboxsize}) rectangle +({1.0*\YTboxsize},{1.0*\YTboxsize});
        \node[fill=black, circle, inner sep = .5 mm] at ({1.*\YTboxsize},{3.*\YTboxsize}) {};
        \draw [densely dotted, -Stealth, shorten <= {.1*\YTboxsize}, shorten >= {.1*\YTboxsize}] ({1.*\YTboxsize},{3.*\YTboxsize}) to[out=40, in=320] ++({0.*\YTboxsize},{1.*\YTboxsize});                
      \end{scope}
        \begin{scope}[xshift={14.0*\YTboxsize}]
        \draw [YTbox] ({0.0*\YTboxsize},{1.0*\YTboxsize}) rectangle +({1.0*\YTboxsize},{1.0*\YTboxsize});
        \draw [YTbox] ({0.0*\YTboxsize},{3.0*\YTboxsize}) rectangle +({1.0*\YTboxsize},{1.0*\YTboxsize});
        \draw [YTbox] ({1.0*\YTboxsize},{0.0*\YTboxsize}) rectangle +({1.0*\YTboxsize},{1.0*\YTboxsize});
        \draw [YTbox] ({1.0*\YTboxsize},{1.0*\YTboxsize}) rectangle +({1.0*\YTboxsize},{1.0*\YTboxsize});
        \draw [YTbox] ({1.0*\YTboxsize},{2.0*\YTboxsize}) rectangle +({1.0*\YTboxsize},{1.0*\YTboxsize});
        \node[fill=black, circle, inner sep = .5 mm] at ({1.*\YTboxsize},{2.*\YTboxsize}) {};
        \draw [densely dotted, -Stealth, shorten <= {.1*\YTboxsize}, shorten >= {.1*\YTboxsize}] ({1.*\YTboxsize},{2.*\YTboxsize}) to[out=40, in=320] ++({0.*\YTboxsize},{1.*\YTboxsize});                
      \end{scope}
        \begin{scope}[xshift={17.5*\YTboxsize}]
        \draw [YTbox] ({0.0*\YTboxsize},{2.0*\YTboxsize}) rectangle +({1.0*\YTboxsize},{1.0*\YTboxsize});
        \draw [YTbox] ({0.0*\YTboxsize},{3.0*\YTboxsize}) rectangle +({1.0*\YTboxsize},{1.0*\YTboxsize});
        \draw [YTbox] ({1.0*\YTboxsize},{0.0*\YTboxsize}) rectangle +({1.0*\YTboxsize},{1.0*\YTboxsize});
        \draw [YTbox] ({1.0*\YTboxsize},{1.0*\YTboxsize}) rectangle +({1.0*\YTboxsize},{1.0*\YTboxsize});
        \draw [YTbox] ({1.0*\YTboxsize},{2.0*\YTboxsize}) rectangle +({1.0*\YTboxsize},{1.0*\YTboxsize});        
      \end{scope}
        \begin{scope}[xshift={3.0*\YTboxsize}, yshift={-6.0*\YTboxsize}]
        \draw [YTbox] ({0.0*\YTboxsize},{1.0*\YTboxsize}) rectangle +({1.0*\YTboxsize},{1.0*\YTboxsize});
        \draw [YTbox] ({0.0*\YTboxsize},{2.0*\YTboxsize}) rectangle +({1.0*\YTboxsize},{1.0*\YTboxsize});
        \draw [YTbox] ({0.0*\YTboxsize},{3.0*\YTboxsize}) rectangle +({1.0*\YTboxsize},{1.0*\YTboxsize});
        \draw [YTbox] ({1.0*\YTboxsize},{0.0*\YTboxsize}) rectangle +({1.0*\YTboxsize},{1.0*\YTboxsize});
        \draw [YTbox] ({1.0*\YTboxsize},{1.0*\YTboxsize}) rectangle +({1.0*\YTboxsize},{1.0*\YTboxsize});
        \draw[densely dotted, -Stealth] ({2.25*\YTboxsize},{.5*\YTboxsize}) to  ++({1.5*\YTboxsize},{1.*\YTboxsize});
        \draw[densely dotted, -Stealth] ({2.25*\YTboxsize},{1.5*\YTboxsize}) to  ++({1.5*\YTboxsize},{1.*\YTboxsize});
        \draw[densely dotted, -Stealth] ({2.25*\YTboxsize},{2.5*\YTboxsize}) to  ++({1.5*\YTboxsize},{1.*\YTboxsize});
        \draw[densely dotted, -Stealth] ({2.25*\YTboxsize},{3.5*\YTboxsize}) to  ++({1.5*\YTboxsize},{-3.*\YTboxsize});
      \end{scope}      
        \begin{scope}[xshift={9.25*\YTboxsize}, yshift={-6.*\YTboxsize}]
        \draw [YTbox] ({0.0*\YTboxsize},{0.0*\YTboxsize}) rectangle +({1.0*\YTboxsize},{1.0*\YTboxsize});
        \draw [YTbox] ({0.0*\YTboxsize},{2.0*\YTboxsize}) rectangle +({1.0*\YTboxsize},{1.0*\YTboxsize});
        \draw [YTbox] ({0.0*\YTboxsize},{3.0*\YTboxsize}) rectangle +({1.0*\YTboxsize},{1.0*\YTboxsize});
        \draw [YTbox] ({1.0*\YTboxsize},{1.0*\YTboxsize}) rectangle +({1.0*\YTboxsize},{1.0*\YTboxsize});
        \draw [YTbox] ({1.0*\YTboxsize},{2.0*\YTboxsize}) rectangle +({1.0*\YTboxsize},{1.0*\YTboxsize});
        \draw[|-Stealth] ({.5*\YTboxsize},{0.5*\YTboxsize}) to ++({1.*\YTboxsize},{0.*\YTboxsize});
      \end{scope}
        \begin{scope}[xshift={14.5*\YTboxsize}, yshift={-6.*\YTboxsize}]
        \draw [YTbox] ({0.0*\YTboxsize},{2.0*\YTboxsize}) rectangle +({1.0*\YTboxsize},{1.0*\YTboxsize});
        \draw [YTbox] ({0.0*\YTboxsize},{3.0*\YTboxsize}) rectangle +({1.0*\YTboxsize},{1.0*\YTboxsize});
        \draw [YTbox] ({1.0*\YTboxsize},{0.0*\YTboxsize}) rectangle +({1.0*\YTboxsize},{1.0*\YTboxsize});
        \draw [YTbox] ({1.0*\YTboxsize},{1.0*\YTboxsize}) rectangle +({1.0*\YTboxsize},{1.0*\YTboxsize});
        \draw [YTbox] ({1.0*\YTboxsize},{2.0*\YTboxsize}) rectangle +({1.0*\YTboxsize},{1.0*\YTboxsize});        
      \end{scope}      
    \end{tikzpicture}
  \end{IEEEeqnarray*}
  By induction, shifting $\goodset{\Trightlength}$ by $\Tleftlength$ positions in $\Sintegers\Ssetmonoidalproduct\Tcg$ first  permutes  $(\goodlayer{\Trightlength}{\Glayer})_{\Glayer\in\Tcg}$ cyclically $\TlayerX{\Tleftlength}$ times and then indents for any $\Glayer\in\Tcg$ the new horizontal $\Glayer$\-/section $\goodlayer{\Trightlength}{\TlayerX{\Glayer-\Tleftlength}}$ by  $\Scardof{\goodlayer{\Tleftlength}{\Glayer}}=\TllX{\themod}{\Tleftlength}{\Glayer}$.      
    \begin{IEEEeqnarray*}{rCl}
        \begin{tikzpicture}[baseline = 1.5*0.6cm - \MathAxis]
        \def\YTboxsize{0.6cm}
        \tikzset{YTbox/.style={fill=white, draw=black}}
        \tikzset{YTentry/.style={text width=\YTboxsize, align=center, inner sep=0pt, minimum height=\YTboxsize, anchor=south west}}
        \tikzset{YTnumber/.style={text width={.5*\YTboxsize}, align=center, inner sep=0pt, minimum height={.5*\YTboxsize}, anchor=south west, gray}}                        
        \draw [YTbox] ({0.0*\YTboxsize},{0.0*\YTboxsize}) rectangle +({1.0*\YTboxsize},{1.0*\YTboxsize});
        \draw [YTbox] ({0.0*\YTboxsize},{1.0*\YTboxsize}) rectangle +({1.0*\YTboxsize},{1.0*\YTboxsize});
        \draw [YTbox] ({0.0*\YTboxsize},{2.0*\YTboxsize}) rectangle +({1.0*\YTboxsize},{1.0*\YTboxsize});
        \draw [YTbox] ({1.0*\YTboxsize},{0.0*\YTboxsize}) rectangle +({1.0*\YTboxsize},{1.0*\YTboxsize});
        \draw [YTbox] ({1.0*\YTboxsize},{1.0*\YTboxsize}) rectangle +({1.0*\YTboxsize},{1.0*\YTboxsize});
        \draw [YTbox] ({1.0*\YTboxsize},{2.0*\YTboxsize}) rectangle +({1.0*\YTboxsize},{1.0*\YTboxsize});
        \draw [YTbox] ({2.0*\YTboxsize},{0.0*\YTboxsize}) rectangle +({1.0*\YTboxsize},{1.0*\YTboxsize});
        \node[align=center] at ({1.5*\YTboxsize},{-.75*\YTboxsize}) {$\Tleftlength=7$};        
        \node[align=center] at ({1.*\YTboxsize},{-3.5*\YTboxsize}) {$\themod=3$};
        \node at ({16.*\YTboxsize},{-3.5*\YTboxsize}) {};                
        \draw[->] ({1.5*\YTboxsize},{-1.5*\YTboxsize}) to ++({5.0*\YTboxsize},{-2.0*\YTboxsize});
        \draw[->] ({17.*\YTboxsize},{-1.5*\YTboxsize}) to ++({-5.0*\YTboxsize},{-2.0*\YTboxsize});
        \begin{scope}[xshift={7*\YTboxsize}]
        \draw [YTbox, fill=lightgray] ({0.0*\YTboxsize},{0.0*\YTboxsize}) rectangle +({1.0*\YTboxsize},{1.0*\YTboxsize});
        \draw [YTbox, fill=lightgray] ({0.0*\YTboxsize},{1.0*\YTboxsize}) rectangle +({1.0*\YTboxsize},{1.0*\YTboxsize});
        \draw [YTbox, fill=lightgray] ({0.0*\YTboxsize},{2.0*\YTboxsize}) rectangle +({1.0*\YTboxsize},{1.0*\YTboxsize});
        \draw [YTbox, fill=lightgray] ({1.0*\YTboxsize},{0.0*\YTboxsize}) rectangle +({1.0*\YTboxsize},{1.0*\YTboxsize});
        \node[align=center] at ({1.*\YTboxsize},{-.75*\YTboxsize}) {$\Trightlength=4$};        
        \node at ({3.0*\YTboxsize},{1.5*\YTboxsize}) {$\leadsto$};
        \end{scope}
        \begin{scope}[xshift={11*\YTboxsize}]
          \draw [YTbox, fill=lightgray] ({0.0*\YTboxsize},{0.0*\YTboxsize}) rectangle +({1.0*\YTboxsize},{1.0*\YTboxsize});
          \draw [YTbox, fill=lightgray] ({0.0*\YTboxsize},{1.0*\YTboxsize}) rectangle +({1.0*\YTboxsize},{1.0*\YTboxsize});
        \draw [YTbox, fill=lightgray] ({0.0*\YTboxsize},{2.0*\YTboxsize}) rectangle +({1.0*\YTboxsize},{1.0*\YTboxsize});
        \draw [YTbox, fill=lightgray] ({1.0*\YTboxsize},{1.0*\YTboxsize}) rectangle +({1.0*\YTboxsize},{1.0*\YTboxsize});        
        \node at ({3.0*\YTboxsize},{1.5*\YTboxsize}) {$\leadsto$};        
      \end{scope}
      \begin{scope}[xshift={15*\YTboxsize}, yshift={.*\YTboxsize}]
        \draw [YTbox, dotted] ({0.0*\YTboxsize},{0.0*\YTboxsize}) rectangle +({1.0*\YTboxsize},{1.0*\YTboxsize});
        \draw [YTbox, dotted] ({0.0*\YTboxsize},{1.0*\YTboxsize}) rectangle +({1.0*\YTboxsize},{1.0*\YTboxsize});
        \draw [YTbox, dotted] ({0.0*\YTboxsize},{2.0*\YTboxsize}) rectangle +({1.0*\YTboxsize},{1.0*\YTboxsize});
        \draw [YTbox, dotted] ({1.0*\YTboxsize},{0.0*\YTboxsize}) rectangle +({1.0*\YTboxsize},{1.0*\YTboxsize});
        \draw [YTbox, dotted] ({1.0*\YTboxsize},{1.0*\YTboxsize}) rectangle +({1.0*\YTboxsize},{1.0*\YTboxsize});
        \draw [YTbox, dotted] ({1.0*\YTboxsize},{2.0*\YTboxsize}) rectangle +({1.0*\YTboxsize},{1.0*\YTboxsize});
        \draw [YTbox, dotted] ({2.0*\YTboxsize},{0.0*\YTboxsize}) rectangle +({1.0*\YTboxsize},{1.0*\YTboxsize});
        \draw [YTbox, fill=lightgray] ({2.0*\YTboxsize},{1.0*\YTboxsize}) rectangle +({1.0*\YTboxsize},{1.0*\YTboxsize});
        \draw [YTbox, fill=lightgray] ({2.0*\YTboxsize},{2.0*\YTboxsize}) rectangle +({1.0*\YTboxsize},{1.0*\YTboxsize});
        \draw [YTbox, fill=lightgray] ({3.0*\YTboxsize},{0.0*\YTboxsize}) rectangle +({1.0*\YTboxsize},{1.0*\YTboxsize});
        \draw [YTbox, fill=lightgray] ({3.0*\YTboxsize},{1.0*\YTboxsize}) rectangle +({1.0*\YTboxsize},{1.0*\YTboxsize});        
      \end{scope}
      \begin{scope}[xshift={7.25*\YTboxsize}, yshift={-5*\YTboxsize}]
                \draw [YTbox] ({0.0*\YTboxsize},{0.0*\YTboxsize}) rectangle +({1.0*\YTboxsize},{1.0*\YTboxsize});
        \draw [YTbox] ({0.0*\YTboxsize},{1.0*\YTboxsize}) rectangle +({1.0*\YTboxsize},{1.0*\YTboxsize});
        \draw [YTbox] ({0.0*\YTboxsize},{2.0*\YTboxsize}) rectangle +({1.0*\YTboxsize},{1.0*\YTboxsize});
        \draw [YTbox] ({1.0*\YTboxsize},{0.0*\YTboxsize}) rectangle +({1.0*\YTboxsize},{1.0*\YTboxsize});
        \draw [YTbox] ({1.0*\YTboxsize},{1.0*\YTboxsize}) rectangle +({1.0*\YTboxsize},{1.0*\YTboxsize});
        \draw [YTbox] ({1.0*\YTboxsize},{2.0*\YTboxsize}) rectangle +({1.0*\YTboxsize},{1.0*\YTboxsize});
        \draw [YTbox] ({2.0*\YTboxsize},{0.0*\YTboxsize}) rectangle +({1.0*\YTboxsize},{1.0*\YTboxsize});
        \draw [YTbox, fill=lightgray] ({2.0*\YTboxsize},{1.0*\YTboxsize}) rectangle +({1.0*\YTboxsize},{1.0*\YTboxsize});
        \draw [YTbox, fill=lightgray] ({2.0*\YTboxsize},{2.0*\YTboxsize}) rectangle +({1.0*\YTboxsize},{1.0*\YTboxsize});
        \draw [YTbox, fill=lightgray] ({3.0*\YTboxsize},{0.0*\YTboxsize}) rectangle +({1.0*\YTboxsize},{1.0*\YTboxsize});
        \draw [YTbox, fill=lightgray] ({3.0*\YTboxsize},{1.0*\YTboxsize}) rectangle +({1.0*\YTboxsize},{1.0*\YTboxsize});        
        \node[align=center] at ({2.*\YTboxsize},{-.75*\YTboxsize}) {$\Tsumlength=11$};        
      \end{scope}
      \end{tikzpicture}
    \end{IEEEeqnarray*}
    This means that for any $\Glayer\in\Tcg$,  the horizontal section $\goodlayer{\Tsumlength}{\Glayer}$ of the addition $\goodset{\Tleftlength}\ordinalsumX\goodset{\Trightlength}$ is 
    \begin{IEEEeqnarray*}{rCl}
     (\goodset{\Tleftlength}\ordinalsumX\goodset{\Trightlength})_{\Glayer}= \goodlayer{\Tleftlength}{\Glayer}\ordinalsumX \goodlayer{\Trightlength}{\TlayerX{\Glayer-\Tleftlength}},\IEEEyesnumber\label{eq:motivation-multiplication_archetype}
   \end{IEEEeqnarray*}
   where $\ordinalsum$ is the addition of intervals in $\Sintegers\Ssetmonoidalproduct\Tcg$ on the left\-/hand side and in $\Sintegers$ on the right\-/hand side. In particular, applying $\Scardof{\Sargph}$ on both sides of \eqref{eq:motivation-multiplication_archetype} and using \eqref{eq:motivation-degree_archetype} yields  the special  case where $0\leq \Tleftlength$ and $0\leq \Trightlength$ of the following identity.

 \begin{lemma}
   \label{result:layer-length-addition-formula}
     For any elements $\Tleftlength$, $\Trightlength$ of $\Sintegers$ and any $\Glayer\in\Tcg$
      \begin{IEEEeqnarray*}{rCl}
\TllX{\themod}{\Tsumlength}{\Glayer}=\TllX{\themod}{\Tleftlength}{\Glayer}+\TllX{\themod}{\Trightlength}{\TlayerX{\Glayer-\Tleftlength}}.
      \end{IEEEeqnarray*}    
    \end{lemma}
    \begin{proof}
      \newcommand{\Tsumquotient}{\tilde{\Gquotient}}
      \newcommand{\Tsumremainder}{\tilde{\Gremainder}}
      If $\Tleftquotient\Seqpd \TsliceX{\Tleftlength}$ and $\Tleftremainder\Seqpd \TlayerX{\Tleftlength}$ and likewise $\Trightquotient\Seqpd \TsliceX{\Trightlength}$ and $\Trightremainder\Seqpd \TlayerX{\Trightlength}$ as well as $\Tsumquotient\Seqpd\TsliceX{\Tsumlength}$ and $\Tsumremainder\Seqpd \TlayerX{\Tsumlength}$, then the assertion means that
      \begin{IEEEeqnarray*}{rCl}
       \Tsumquotient-1+\Szeta{\Glayer}{\Tsumremainder} =(\Tleftquotient-1+\Szeta{\Glayer}{\Tleftremainder})+(\Trightquotient-1+\Szeta{\TlayerX{\Glayer-\Tleftremainder}}{\Trightremainder}).
     \end{IEEEeqnarray*}
     Since $\Tsumquotient=\TsliceX{(\Tleftquotient-1)\themod+\Tleftremainder+(\Trightquotient-1)\themod+\Trightremainder}=\Tleftquotient+\Trightquotient-2+\TsliceX{\Tleftremainder+\Trightremainder}$ and, of course, $\Tsumremainder=\TlayerX{\Tsumlength}=\TlayerX{\Tleftremainder+\Trightremainder}$,  the claim is equivalent to the identity
\begin{IEEEeqnarray*}{rCl}
  \IEEEeqnarraymulticol{3}{l}{
    \Tleftquotient+\Trightquotient-3+\TsliceX{\Tleftremainder+\Trightremainder}+\Szeta{\Glayer}{\TlayerX{\Tleftremainder+\Trightremainder}}
  }\\
 \hspace{9em} &=&\Tleftquotient+\Trightquotient-2+\Szeta{\Glayer}{\Tleftremainder}+\Szeta{\TlayerX{\Glayer-\Tleftremainder}}{\Trightremainder}.
     \end{IEEEeqnarray*}
     Because $\Tleftremainder$ and $\Trightremainder$ are elements of $\Tcg$ the inequality $2\leq \Tleftremainder+\Trightremainder\leq 2\themod$ holds and implies that $\TsliceX{\Tleftremainder+\Trightremainder}$ is either $1$ or $2$ and is $2$ if and only if $\themod<\Tleftremainder+\Trightremainder$. Consequently, what needs to be proved is that
     \begin{IEEEeqnarray*}{rCl}
       \Szeta{\themod+1}{\Tleftremainder+\Trightremainder}+\Szeta{\Glayer}{\TlayerX{\Tleftremainder+\Trightremainder}}=\Szeta{\Glayer}{\Tleftremainder}+\Szeta{\TlayerX{\Glayer-\Tleftremainder}}{\Trightremainder}.\IEEEyesnumber \label{eq:layer-length-addition-formula-1}
     \end{IEEEeqnarray*}     
     Two main cases can be distinguished.
     \par
     \emph{Case~1.} In the first, $\Tleftremainder+\Trightremainder\leq \themod$ holds. This requires $2\leq \themod$. It follows that,   $\TlayerX{\Tleftremainder+\Trightremainder}=\Tleftremainder+\Trightremainder$ and $\Szeta{\themod+1}{\Tleftremainder+\Trightremainder}=0$, which is why  \eqref{eq:layer-length-addition-formula-1} specializes to the claim that
     \begin{IEEEeqnarray*}{rCl}
\Szeta{\Glayer}{\Tleftremainder+\Trightremainder}=\Szeta{\Glayer}{\Tleftremainder}+\Szeta{\TlayerX{\Glayer-\Tleftremainder}}{\Trightremainder}.\IEEEyesnumber \label{eq:layer-length-addition-formula-2}
\end{IEEEeqnarray*}
One may then consider three subcases based on the value of $\Glayer$. 
    \begin{IEEEeqnarray*}{rCl}
        \begin{tikzpicture}[baseline=.3cm-\MathAxis]
        \def\YTboxsize{0.6cm}
        \tikzset{YTbox/.style={fill=white, draw=black}}
        \tikzset{YTentry/.style={text width=\YTboxsize, align=center, inner sep=0pt, minimum height=\YTboxsize, anchor=south west}}
        \draw [YTbox] ({0.0*\YTboxsize},{0.0*\YTboxsize}) rectangle +({1.0*\YTboxsize},{1.0*\YTboxsize});
        \draw [YTbox] ({0.0*\YTboxsize},{3.0*\YTboxsize}) rectangle +({1.0*\YTboxsize},{1.0*\YTboxsize});
        \draw [YTbox] ({0.0*\YTboxsize},{4.0*\YTboxsize}) rectangle +({1.0*\YTboxsize},{1.0*\YTboxsize});
        \draw [YTbox] ({0.0*\YTboxsize},{7.0*\YTboxsize}) rectangle +({1.0*\YTboxsize},{1.0*\YTboxsize});
        \draw [YTbox] ({0.0*\YTboxsize},{8.0*\YTboxsize}) rectangle +({1.0*\YTboxsize},{1.0*\YTboxsize});
        \draw [YTbox] ({0.0*\YTboxsize},{11.0*\YTboxsize}) rectangle +({1.0*\YTboxsize},{1.0*\YTboxsize});        
        \draw [YTbox] ({3.0*\YTboxsize},{0.0*\YTboxsize}) rectangle +({1.0*\YTboxsize},{1.0*\YTboxsize});
        \draw [YTbox] ({3.0*\YTboxsize},{3.0*\YTboxsize}) rectangle +({1.0*\YTboxsize},{1.0*\YTboxsize});
        \draw [YTbox] ({3.0*\YTboxsize},{4.0*\YTboxsize}) rectangle +({1.0*\YTboxsize},{1.0*\YTboxsize});
        \draw [YTbox] ({3.0*\YTboxsize},{7.0*\YTboxsize}) rectangle +({1.0*\YTboxsize},{1.0*\YTboxsize});
        \draw [YTbox] ({3.0*\YTboxsize},{8.0*\YTboxsize}) rectangle +({1.0*\YTboxsize},{1.0*\YTboxsize});
        \draw [YTbox] ({3.0*\YTboxsize},{11.0*\YTboxsize}) rectangle +({1.0*\YTboxsize},{1.0*\YTboxsize});                
        \draw [YTbox] ({4.0*\YTboxsize},{0.0*\YTboxsize}) rectangle +({1.0*\YTboxsize},{1.0*\YTboxsize});
        \draw [YTbox] ({4.0*\YTboxsize},{3.0*\YTboxsize}) rectangle +({1.0*\YTboxsize},{1.0*\YTboxsize});
        \draw [YTbox, fill=lightgray] ({4.0*\YTboxsize},{4.0*\YTboxsize}) rectangle +({1.0*\YTboxsize},{1.0*\YTboxsize});
        \draw [YTbox, fill=lightgray] ({4.0*\YTboxsize},{7.0*\YTboxsize}) rectangle +({1.0*\YTboxsize},{1.0*\YTboxsize});
        \draw [YTbox, fill=lightgray] ({4.0*\YTboxsize},{8.0*\YTboxsize}) rectangle +({1.0*\YTboxsize},{1.0*\YTboxsize});
        \draw [YTbox, fill=lightgray] ({4.0*\YTboxsize},{11.0*\YTboxsize}) rectangle +({1.0*\YTboxsize},{1.0*\YTboxsize});
        \draw [YTbox, fill=lightgray] ({5.0*\YTboxsize},{0.0*\YTboxsize}) rectangle +({1.0*\YTboxsize},{1.0*\YTboxsize});
        \draw [YTbox, fill=lightgray] ({5.0*\YTboxsize},{3.0*\YTboxsize}) rectangle +({1.0*\YTboxsize},{1.0*\YTboxsize});
        \draw [YTbox, fill=lightgray] ({5.0*\YTboxsize},{4.0*\YTboxsize}) rectangle +({1.0*\YTboxsize},{1.0*\YTboxsize});
        \draw [YTbox, fill=lightgray] ({5.0*\YTboxsize},{7.0*\YTboxsize}) rectangle +({1.0*\YTboxsize},{1.0*\YTboxsize});
        \draw [YTbox, fill=lightgray] ({5.0*\YTboxsize},{8.0*\YTboxsize}) rectangle +({1.0*\YTboxsize},{1.0*\YTboxsize});
        \draw [YTbox, fill=lightgray] ({5.0*\YTboxsize},{11.0*\YTboxsize}) rectangle +({1.0*\YTboxsize},{1.0*\YTboxsize});
        \draw [YTbox, fill=lightgray] ({8.0*\YTboxsize},{0.0*\YTboxsize}) rectangle +({1.0*\YTboxsize},{1.0*\YTboxsize});
        \draw [YTbox, fill=lightgray] ({8.0*\YTboxsize},{3.0*\YTboxsize}) rectangle +({1.0*\YTboxsize},{1.0*\YTboxsize});
        \draw [YTbox, fill=lightgray] ({8.0*\YTboxsize},{4.0*\YTboxsize}) rectangle +({1.0*\YTboxsize},{1.0*\YTboxsize});
        \draw [YTbox, fill=lightgray] ({8.0*\YTboxsize},{7.0*\YTboxsize}) rectangle +({1.0*\YTboxsize},{1.0*\YTboxsize});
        \draw [YTbox, fill=lightgray] ({8.0*\YTboxsize},{8.0*\YTboxsize}) rectangle +({1.0*\YTboxsize},{1.0*\YTboxsize});
        \draw [YTbox, fill=lightgray] ({8.0*\YTboxsize},{11.0*\YTboxsize}) rectangle +({1.0*\YTboxsize},{1.0*\YTboxsize});
        \draw [YTbox, fill=lightgray] ({9.0*\YTboxsize},{0.0*\YTboxsize}) rectangle +({1.0*\YTboxsize},{1.0*\YTboxsize});
        \draw [YTbox, fill=lightgray] ({9.0*\YTboxsize},{3.0*\YTboxsize}) rectangle +({1.0*\YTboxsize},{1.0*\YTboxsize});
        \draw [YTbox, fill=lightgray] ({9.0*\YTboxsize},{4.0*\YTboxsize}) rectangle +({1.0*\YTboxsize},{1.0*\YTboxsize});
        \draw [YTbox, fill=lightgray] ({9.0*\YTboxsize},{7.0*\YTboxsize}) rectangle +({1.0*\YTboxsize},{1.0*\YTboxsize});
        \draw[loosely dotted, thick] ({1.25*\YTboxsize},{.5*\YTboxsize}) to ({2.75*\YTboxsize},{.5*\YTboxsize});
        \draw[loosely dotted, thick] ({1.25*\YTboxsize},{3.5*\YTboxsize}) to ({2.75*\YTboxsize},{3.5*\YTboxsize});
        \draw[loosely dotted, thick] ({1.25*\YTboxsize},{4.5*\YTboxsize}) to ({2.75*\YTboxsize},{4.5*\YTboxsize});
        \draw[loosely dotted, thick] ({1.25*\YTboxsize},{7.5*\YTboxsize}) to ({2.75*\YTboxsize},{7.5*\YTboxsize});
        \draw[loosely dotted, thick] ({1.25*\YTboxsize},{8.5*\YTboxsize}) to ({2.75*\YTboxsize},{8.5*\YTboxsize});
        \draw[loosely dotted, thick] ({1.25*\YTboxsize},{11.5*\YTboxsize}) to ({2.75*\YTboxsize},{11.5*\YTboxsize});
        \draw[loosely dotted, thick] ({6.25*\YTboxsize},{.5*\YTboxsize}) to ({7.75*\YTboxsize},{.5*\YTboxsize});
        \draw[loosely dotted, thick] ({6.25*\YTboxsize},{3.5*\YTboxsize}) to ({7.75*\YTboxsize},{3.5*\YTboxsize});
        \draw[loosely dotted, thick] ({6.25*\YTboxsize},{4.5*\YTboxsize}) to ({7.75*\YTboxsize},{4.5*\YTboxsize});
        \draw[loosely dotted, thick] ({6.25*\YTboxsize},{7.5*\YTboxsize}) to ({7.75*\YTboxsize},{7.5*\YTboxsize});
        \draw[loosely dotted, thick] ({6.25*\YTboxsize},{8.5*\YTboxsize}) to ({7.75*\YTboxsize},{8.5*\YTboxsize});
        \draw[loosely dotted, thick] ({6.25*\YTboxsize},{11.5*\YTboxsize}) to ({7.75*\YTboxsize},{11.5*\YTboxsize});
        \draw[loosely dotted, thick] ({.5*\YTboxsize},{1.25*\YTboxsize}) to ({.5*\YTboxsize},{2.75*\YTboxsize});
        \draw[loosely dotted, thick] ({3.5*\YTboxsize},{1.25*\YTboxsize}) to ({3.5*\YTboxsize},{2.75*\YTboxsize});
        \draw[loosely dotted, thick] ({4.5*\YTboxsize},{1.25*\YTboxsize}) to ({4.5*\YTboxsize},{2.75*\YTboxsize});
        \draw[loosely dotted, thick] ({5.5*\YTboxsize},{1.25*\YTboxsize}) to ({5.5*\YTboxsize},{2.75*\YTboxsize});
        \draw[loosely dotted, thick] ({8.5*\YTboxsize},{1.25*\YTboxsize}) to ({8.5*\YTboxsize},{2.75*\YTboxsize});
        \draw[loosely dotted, thick] ({9.5*\YTboxsize},{1.25*\YTboxsize}) to ({9.5*\YTboxsize},{2.75*\YTboxsize});        
        \draw[loosely dotted, thick] ({.5*\YTboxsize},{5.25*\YTboxsize}) to ({.5*\YTboxsize},{6.75*\YTboxsize});
        \draw[loosely dotted, thick] ({3.5*\YTboxsize},{5.25*\YTboxsize}) to ({3.5*\YTboxsize},{6.75*\YTboxsize});
        \draw[loosely dotted, thick] ({4.5*\YTboxsize},{5.25*\YTboxsize}) to ({4.5*\YTboxsize},{6.75*\YTboxsize});
        \draw[loosely dotted, thick] ({5.5*\YTboxsize},{5.25*\YTboxsize}) to ({5.5*\YTboxsize},{6.75*\YTboxsize});
        \draw[loosely dotted, thick] ({8.5*\YTboxsize},{5.25*\YTboxsize}) to ({8.5*\YTboxsize},{6.75*\YTboxsize});
        \draw[loosely dotted, thick] ({9.5*\YTboxsize},{5.25*\YTboxsize}) to ({9.5*\YTboxsize},{6.75*\YTboxsize});                
        \draw[loosely dotted, thick] ({.5*\YTboxsize},{9.25*\YTboxsize}) to ({.5*\YTboxsize},{10.75*\YTboxsize});
        \draw[loosely dotted, thick] ({3.5*\YTboxsize},{9.25*\YTboxsize}) to ({3.5*\YTboxsize},{10.75*\YTboxsize});
        \draw[loosely dotted, thick] ({4.5*\YTboxsize},{9.25*\YTboxsize}) to ({4.5*\YTboxsize},{10.75*\YTboxsize});
        \draw[loosely dotted, thick] ({5.5*\YTboxsize},{9.25*\YTboxsize}) to ({5.5*\YTboxsize},{10.75*\YTboxsize});
        \draw[loosely dotted, thick] ({8.5*\YTboxsize},{9.25*\YTboxsize}) to ({8.5*\YTboxsize},{10.75*\YTboxsize});           
        \draw[decoration=brace, decorate] ({4.0*\YTboxsize},{-.25*\YTboxsize}) to node[below = {.25*\YTboxsize}] {$\Tleftquotient-1$} ({0.0*\YTboxsize},{-.25*\YTboxsize});
        \draw[decoration=brace, decorate] ({5.0*\YTboxsize},{-.25*\YTboxsize}) to node[below = {.25*\YTboxsize}] {$1$} ({4.0*\YTboxsize},{-.25*\YTboxsize});
        \draw[decoration=brace, decorate] ({9.0*\YTboxsize},{-.25*\YTboxsize}) to node[below = {.25*\YTboxsize}] {$\Trightquotient-2$} ({5.0*\YTboxsize},{-.25*\YTboxsize});
        \draw[decoration=brace, decorate] ({10.0*\YTboxsize},{-.25*\YTboxsize}) to node[below = {.25*\YTboxsize}] {$1$} ({9.0*\YTboxsize},{-.25*\YTboxsize});        
        \draw[decoration=brace, decorate] ({-.25*\YTboxsize},{4.*\YTboxsize}) to node[anchor=east, align=right,left = {.*\YTboxsize}] {$\Trightremainder$} ({-.25*\YTboxsize},{8.*\YTboxsize});
        \draw[decoration=brace, decorate] ({-.25*\YTboxsize},{8.*\YTboxsize}) to node[anchor=east, align=right,left = {.*\YTboxsize}] {$\themod-\Tleftremainder-\Trightremainder$} ({-.25*\YTboxsize},{12.*\YTboxsize});
        \draw[decoration=brace, decorate] ({-.25*\YTboxsize},{0.*\YTboxsize}) to node[anchor=east, align=right,left = {.*\YTboxsize}] {$\Tleftremainder$} ({-.25*\YTboxsize},{4.*\YTboxsize});
        \node at ({5*\YTboxsize},{-2.5*\YTboxsize}) {Case $\Tleftremainder+\Trightremainder\leq\themod$ and $\Trightquotient\neq 1$};
        \draw [densely dotted] ({11.*\YTboxsize},{0.*\YTboxsize}) -- ({16.5*\YTboxsize},{0.*\YTboxsize});
        \draw [densely dotted] ({11.*\YTboxsize},{4.*\YTboxsize}) -- ({16.5*\YTboxsize},{4.*\YTboxsize});
        \draw [densely dotted] ({11.*\YTboxsize},{8.*\YTboxsize}) -- ({16.5*\YTboxsize},{8.*\YTboxsize});
        \draw [densely dotted] ({11.*\YTboxsize},{12.*\YTboxsize}) -- ({16.5*\YTboxsize},{12.*\YTboxsize});
        \node[anchor=west, align=left] at ({11.*\YTboxsize},{2.*\YTboxsize}) {$\Glayer\leq \Tleftremainder$};
        \node[anchor=west, align=left] at ({11.*\YTboxsize},{6.*\YTboxsize}) {$\Tleftremainder< \Glayer\leq \Tleftremainder+\Trightremainder$};
        \node[anchor=west, align=left] at ({11.*\YTboxsize},{10.*\YTboxsize}) {$\Tleftremainder+\Trightremainder< \Glayer$};
\end{tikzpicture}  
\end{IEEEeqnarray*}
\par
\emph{Case~1.1.} If $\Glayer\leq\Tleftremainder$, then the first summand $\Szeta{\Glayer}{\Tleftremainder}$  on the right\-/hand side of \eqref{eq:layer-length-addition-formula-2} is $1$. The same is true of the left\-/hand side $\Szeta{\Glayer}{\Tleftremainder+\Trightremainder}$ because $\Glayer\leq \Tleftremainder$ and $0 \leq \Trightremainder$ imply $\Glayer\leq \Tleftremainder+\Trightremainder$. Hence, in order to prove \eqref{eq:layer-length-addition-formula-2} it is enough to see that the second summand $\Szeta{\TlayerX{\Glayer-\Tleftremainder}}{\Trightremainder}$ on the right\-/hand side is zero, i.e., that $\Trightremainder< \TlayerX{\Glayer-\Tleftremainder}$. From the fact that $1\leq \Glayer-\Tleftremainder+\themod\leq \themod$ by $1\leq\Glayer\leq\Tleftremainder \leq\themod$ one infers $\TlayerX{\Glayer-\Tleftremainder}=\Glayer-\Tleftremainder+\themod$ and thus has to prove $\Trightremainder+1\leq \Glayer-\Tleftremainder+\themod$ or, equivalently, $0\leq(\Glayer-1)+(\themod-\Tleftremainder-\Trightremainder)$ which is true since $1\leq \Glayer$ and since $\Tleftremainder+\Trightremainder\leq \themod$ by assumption. Hence, \eqref{eq:layer-length-addition-formula-2} holds if $\Glayer\leq \Tleftremainder$.
\par
\emph{Case~1.2.} The next possibility is that $\Tleftremainder< \Glayer\leq\Tleftremainder
+\Trightremainder$. In that instance, the left\-/hand side $\Szeta{\Glayer}{\Tleftremainder+\Trightremainder}$ of \eqref{eq:layer-length-addition-formula-2} is still $1$ but the first summand $\Szeta{\Glayer}{\Tleftremainder}$ on the right\-/hand side has changed its value to $0$. The truth of \eqref{eq:layer-length-addition-formula-2} thus now depends on $\Szeta{\TlayerX{\Glayer-\Tleftremainder}}{\Trightremainder}$ being $1$. Because $1\leq \Glayer-\Tleftremainder \leq\themod$ by $0\leq \Tleftremainder< \Glayer\leq\themod$ and because thus $\TlayerX{\Glayer-\Tleftremainder}=\Glayer-\Tleftremainder$ this is the case if and only if $\Glayer-\Tleftremainder\leq \Trightremainder$. Since this is ensured by the assumption $\Glayer\leq\Tleftremainder
+\Trightremainder$ the identity \eqref{eq:layer-length-addition-formula-2} is valid in this case.
\par
\emph{Case~1.3.} The only alternative is that $\Tleftremainder+\Trightremainder< \Glayer$. In that case the left\-/hand side $\Szeta{\Glayer}{\Tleftremainder+\Trightremainder}$ of \eqref{eq:layer-length-addition-formula-2} is zero, as is the first summand $\Szeta{\Glayer}{\Tleftremainder}$ on the right\-/hand side since $\Tleftremainder\leq \Tleftremainder+\Trightremainder< \Glayer$ by $0\leq \Trightremainder$. Hence, in order for \eqref{eq:layer-length-addition-formula-2} to hold, also the second summand $\Szeta{\TlayerX{\Glayer-\Tleftremainder}}{\Trightremainder}$ on the right\-/hand side must vanish. It is still the case that $\TlayerX{\Glayer-\Tleftremainder}=\Glayer-\Tleftremainder$ because $1\leq \Glayer-\Tleftremainder \leq\themod$ by $1\leq \Tleftremainder\leq \Tleftremainder+\Trightremainder< \Glayer\leq\themod$. Hence, the assumption $\Trightremainder< \Glayer-\Tleftremainder$ renders $\Szeta{\TlayerX{\Glayer-\Tleftremainder}}{\Trightremainder}$ zero indeed. In conclusion, \eqref{eq:layer-length-addition-formula-1} is satisfied whenever $\Tleftremainder+\Trightremainder\leq\themod$.
    \par
    \emph{Case~2.} It remains to check  \eqref{eq:layer-length-addition-formula-1} in the other main case that $\themod< \Tleftremainder+\Trightremainder$. Then, $\TlayerX{\Tleftremainder+\Trightremainder}=\Tleftremainder+\Trightremainder-\themod$ because at least $\Tleftremainder+\Trightremainder\leq 2\themod$. Therefore  \eqref{eq:layer-length-addition-formula-1} becomes the assertion that
    \begin{IEEEeqnarray*}{rCl}       1+\Szeta{\Glayer}{\Tleftremainder+\Trightremainder-\themod}=\Szeta{\Glayer}{\Tleftremainder}+\Szeta{\TlayerX{\Glayer-\Tleftremainder}}{\Trightremainder}\IEEEyesnumber \label{eq:layer-length-addition-formula-3}
    \end{IEEEeqnarray*}
    Once more, three possibilities based on the value of $\Glayer$ may be considered.
    \begin{IEEEeqnarray*}{rCl}
        \begin{tikzpicture}[baseline=.3cm-\MathAxis]
        \def\YTboxsize{0.6cm}
        \tikzset{YTbox/.style={fill=white, draw=black}}
        \tikzset{YTentry/.style={text width=\YTboxsize, align=center, inner sep=0pt, minimum height=\YTboxsize, anchor=south west}}
        \draw [YTbox] ({0.0*\YTboxsize},{0.0*\YTboxsize}) rectangle +({1.0*\YTboxsize},{1.0*\YTboxsize});
        \draw [YTbox] ({0.0*\YTboxsize},{3.0*\YTboxsize}) rectangle +({1.0*\YTboxsize},{1.0*\YTboxsize});
        \draw [YTbox] ({0.0*\YTboxsize},{4.0*\YTboxsize}) rectangle +({1.0*\YTboxsize},{1.0*\YTboxsize});
        \draw [YTbox] ({0.0*\YTboxsize},{7.0*\YTboxsize}) rectangle +({1.0*\YTboxsize},{1.0*\YTboxsize});
        \draw [YTbox] ({0.0*\YTboxsize},{8.0*\YTboxsize}) rectangle +({1.0*\YTboxsize},{1.0*\YTboxsize});
        \draw [YTbox] ({0.0*\YTboxsize},{11.0*\YTboxsize}) rectangle +({1.0*\YTboxsize},{1.0*\YTboxsize});        
        \draw [YTbox] ({3.0*\YTboxsize},{0.0*\YTboxsize}) rectangle +({1.0*\YTboxsize},{1.0*\YTboxsize});
        \draw [YTbox] ({3.0*\YTboxsize},{3.0*\YTboxsize}) rectangle +({1.0*\YTboxsize},{1.0*\YTboxsize});
        \draw [YTbox] ({3.0*\YTboxsize},{4.0*\YTboxsize}) rectangle +({1.0*\YTboxsize},{1.0*\YTboxsize});
        \draw [YTbox] ({3.0*\YTboxsize},{7.0*\YTboxsize}) rectangle +({1.0*\YTboxsize},{1.0*\YTboxsize});
        \draw [YTbox] ({3.0*\YTboxsize},{8.0*\YTboxsize}) rectangle +({1.0*\YTboxsize},{1.0*\YTboxsize});
        \draw [YTbox] ({3.0*\YTboxsize},{11.0*\YTboxsize}) rectangle +({1.0*\YTboxsize},{1.0*\YTboxsize});                
        \draw [YTbox] ({4.0*\YTboxsize},{0.0*\YTboxsize}) rectangle +({1.0*\YTboxsize},{1.0*\YTboxsize});
        \draw [YTbox] ({4.0*\YTboxsize},{3.0*\YTboxsize}) rectangle +({1.0*\YTboxsize},{1.0*\YTboxsize});
        \draw [YTbox] ({4.0*\YTboxsize},{4.0*\YTboxsize}) rectangle +({1.0*\YTboxsize},{1.0*\YTboxsize});
        \draw [YTbox] ({4.0*\YTboxsize},{7.0*\YTboxsize}) rectangle +({1.0*\YTboxsize},{1.0*\YTboxsize});
        \draw [YTbox, fill=lightgray] ({4.0*\YTboxsize},{8.0*\YTboxsize}) rectangle +({1.0*\YTboxsize},{1.0*\YTboxsize});
        \draw [YTbox, fill=lightgray] ({4.0*\YTboxsize},{11.0*\YTboxsize}) rectangle +({1.0*\YTboxsize},{1.0*\YTboxsize});
        \draw [YTbox, fill=lightgray] ({5.0*\YTboxsize},{0.0*\YTboxsize}) rectangle +({1.0*\YTboxsize},{1.0*\YTboxsize});
        \draw [YTbox, fill=lightgray] ({5.0*\YTboxsize},{3.0*\YTboxsize}) rectangle +({1.0*\YTboxsize},{1.0*\YTboxsize});
        \draw [YTbox, fill=lightgray] ({5.0*\YTboxsize},{4.0*\YTboxsize}) rectangle +({1.0*\YTboxsize},{1.0*\YTboxsize});
        \draw [YTbox, fill=lightgray] ({5.0*\YTboxsize},{7.0*\YTboxsize}) rectangle +({1.0*\YTboxsize},{1.0*\YTboxsize});
        \draw [YTbox, fill=lightgray] ({5.0*\YTboxsize},{8.0*\YTboxsize}) rectangle +({1.0*\YTboxsize},{1.0*\YTboxsize});
        \draw [YTbox, fill=lightgray] ({5.0*\YTboxsize},{11.0*\YTboxsize}) rectangle +({1.0*\YTboxsize},{1.0*\YTboxsize});
        \draw [YTbox, fill=lightgray] ({8.0*\YTboxsize},{0.0*\YTboxsize}) rectangle +({1.0*\YTboxsize},{1.0*\YTboxsize});
        \draw [YTbox, fill=lightgray] ({8.0*\YTboxsize},{3.0*\YTboxsize}) rectangle +({1.0*\YTboxsize},{1.0*\YTboxsize});
        \draw [YTbox, fill=lightgray] ({8.0*\YTboxsize},{4.0*\YTboxsize}) rectangle +({1.0*\YTboxsize},{1.0*\YTboxsize});
        \draw [YTbox, fill=lightgray] ({8.0*\YTboxsize},{7.0*\YTboxsize}) rectangle +({1.0*\YTboxsize},{1.0*\YTboxsize});
        \draw [YTbox, fill=lightgray] ({8.0*\YTboxsize},{8.0*\YTboxsize}) rectangle +({1.0*\YTboxsize},{1.0*\YTboxsize});
        \draw [YTbox, fill=lightgray] ({8.0*\YTboxsize},{11.0*\YTboxsize}) rectangle +({1.0*\YTboxsize},{1.0*\YTboxsize});
        \draw [YTbox, fill=lightgray] ({9.0*\YTboxsize},{0.0*\YTboxsize}) rectangle +({1.0*\YTboxsize},{1.0*\YTboxsize});
        \draw [YTbox, fill=lightgray] ({9.0*\YTboxsize},{3.0*\YTboxsize}) rectangle +({1.0*\YTboxsize},{1.0*\YTboxsize});
        \draw[loosely dotted, thick] ({1.25*\YTboxsize},{.5*\YTboxsize}) to ({2.75*\YTboxsize},{.5*\YTboxsize});
        \draw[loosely dotted, thick] ({1.25*\YTboxsize},{3.5*\YTboxsize}) to ({2.75*\YTboxsize},{3.5*\YTboxsize});
        \draw[loosely dotted, thick] ({1.25*\YTboxsize},{4.5*\YTboxsize}) to ({2.75*\YTboxsize},{4.5*\YTboxsize});
        \draw[loosely dotted, thick] ({1.25*\YTboxsize},{7.5*\YTboxsize}) to ({2.75*\YTboxsize},{7.5*\YTboxsize});
        \draw[loosely dotted, thick] ({1.25*\YTboxsize},{8.5*\YTboxsize}) to ({2.75*\YTboxsize},{8.5*\YTboxsize});
        \draw[loosely dotted, thick] ({1.25*\YTboxsize},{11.5*\YTboxsize}) to ({2.75*\YTboxsize},{11.5*\YTboxsize});
        \draw[loosely dotted, thick] ({6.25*\YTboxsize},{.5*\YTboxsize}) to ({7.75*\YTboxsize},{.5*\YTboxsize});
        \draw[loosely dotted, thick] ({6.25*\YTboxsize},{3.5*\YTboxsize}) to ({7.75*\YTboxsize},{3.5*\YTboxsize});
        \draw[loosely dotted, thick] ({6.25*\YTboxsize},{4.5*\YTboxsize}) to ({7.75*\YTboxsize},{4.5*\YTboxsize});
        \draw[loosely dotted, thick] ({6.25*\YTboxsize},{7.5*\YTboxsize}) to ({7.75*\YTboxsize},{7.5*\YTboxsize});
        \draw[loosely dotted, thick] ({6.25*\YTboxsize},{8.5*\YTboxsize}) to ({7.75*\YTboxsize},{8.5*\YTboxsize});
        \draw[loosely dotted, thick] ({6.25*\YTboxsize},{11.5*\YTboxsize}) to ({7.75*\YTboxsize},{11.5*\YTboxsize});
        \draw[loosely dotted, thick] ({.5*\YTboxsize},{1.25*\YTboxsize}) to ({.5*\YTboxsize},{2.75*\YTboxsize});
        \draw[loosely dotted, thick] ({3.5*\YTboxsize},{1.25*\YTboxsize}) to ({3.5*\YTboxsize},{2.75*\YTboxsize});
        \draw[loosely dotted, thick] ({4.5*\YTboxsize},{1.25*\YTboxsize}) to ({4.5*\YTboxsize},{2.75*\YTboxsize});
        \draw[loosely dotted, thick] ({5.5*\YTboxsize},{1.25*\YTboxsize}) to ({5.5*\YTboxsize},{2.75*\YTboxsize});
        \draw[loosely dotted, thick] ({8.5*\YTboxsize},{1.25*\YTboxsize}) to ({8.5*\YTboxsize},{2.75*\YTboxsize});
        \draw[loosely dotted, thick] ({9.5*\YTboxsize},{1.25*\YTboxsize}) to ({9.5*\YTboxsize},{2.75*\YTboxsize});        
        \draw[loosely dotted, thick] ({.5*\YTboxsize},{5.25*\YTboxsize}) to ({.5*\YTboxsize},{6.75*\YTboxsize});
        \draw[loosely dotted, thick] ({3.5*\YTboxsize},{5.25*\YTboxsize}) to ({3.5*\YTboxsize},{6.75*\YTboxsize});
        \draw[loosely dotted, thick] ({4.5*\YTboxsize},{5.25*\YTboxsize}) to ({4.5*\YTboxsize},{6.75*\YTboxsize});
        \draw[loosely dotted, thick] ({5.5*\YTboxsize},{5.25*\YTboxsize}) to ({5.5*\YTboxsize},{6.75*\YTboxsize});
        \draw[loosely dotted, thick] ({8.5*\YTboxsize},{5.25*\YTboxsize}) to ({8.5*\YTboxsize},{6.75*\YTboxsize});        
        \draw[loosely dotted, thick] ({.5*\YTboxsize},{9.25*\YTboxsize}) to ({.5*\YTboxsize},{10.75*\YTboxsize});
        \draw[loosely dotted, thick] ({3.5*\YTboxsize},{9.25*\YTboxsize}) to ({3.5*\YTboxsize},{10.75*\YTboxsize});
        \draw[loosely dotted, thick] ({4.5*\YTboxsize},{9.25*\YTboxsize}) to ({4.5*\YTboxsize},{10.75*\YTboxsize});
        \draw[loosely dotted, thick] ({5.5*\YTboxsize},{9.25*\YTboxsize}) to ({5.5*\YTboxsize},{10.75*\YTboxsize});
        \draw[loosely dotted, thick] ({8.5*\YTboxsize},{9.25*\YTboxsize}) to ({8.5*\YTboxsize},{10.75*\YTboxsize});           
        \draw[decoration=brace, decorate] ({4.0*\YTboxsize},{-.25*\YTboxsize}) to node[below = {.25*\YTboxsize}] {$\Tleftquotient-1$} ({0.0*\YTboxsize},{-.25*\YTboxsize});
        \draw[decoration=brace, decorate] ({5.0*\YTboxsize},{-.25*\YTboxsize}) to node[below = {.25*\YTboxsize}] {$1$} ({4.0*\YTboxsize},{-.25*\YTboxsize});
        \draw[decoration=brace, decorate] ({9.0*\YTboxsize},{-.25*\YTboxsize}) to node[below = {.25*\YTboxsize}] {$\Trightquotient-1$} ({5.0*\YTboxsize},{-.25*\YTboxsize});
        \draw[decoration=brace, decorate] ({10.0*\YTboxsize},{-.25*\YTboxsize}) to node[below = {.25*\YTboxsize}] {$1$} ({9.0*\YTboxsize},{-.25*\YTboxsize});        
        \draw[decoration=brace, decorate] ({-.25*\YTboxsize},{4.*\YTboxsize}) to node[anchor=east, align=right,left = {.*\YTboxsize}] {$\themod-\Trightremainder$} ({-.25*\YTboxsize},{8.*\YTboxsize});
        \draw[decoration=brace, decorate] ({-.25*\YTboxsize},{8.*\YTboxsize}) to node[anchor=east, align=right,left = {.*\YTboxsize}] {$\themod-\Tleftremainder$} ({-.25*\YTboxsize},{12.*\YTboxsize});
        \draw[decoration=brace, decorate] ({-.25*\YTboxsize},{0.*\YTboxsize}) to node[anchor=east, align=right,left = {.*\YTboxsize}] {$\Tleftremainder+\Trightremainder-\themod$} ({-.25*\YTboxsize},{4.*\YTboxsize});
        \node at ({5*\YTboxsize},{-2.5*\YTboxsize}) {Case $\themod< \Tleftremainder+\Trightremainder$};
        \draw [densely dotted] ({11.*\YTboxsize},{0.*\YTboxsize}) -- ({16.5*\YTboxsize},{0.*\YTboxsize});
        \draw [densely dotted] ({11.*\YTboxsize},{4.*\YTboxsize}) -- ({16.5*\YTboxsize},{4.*\YTboxsize});
        \draw [densely dotted] ({11.*\YTboxsize},{8.*\YTboxsize}) -- ({16.5*\YTboxsize},{8.*\YTboxsize});
        \draw [densely dotted] ({11.*\YTboxsize},{12.*\YTboxsize}) -- ({16.5*\YTboxsize},{12.*\YTboxsize});
        \node[anchor=west, align=left] at ({11.*\YTboxsize},{2.*\YTboxsize}) {$ \Glayer\leq \Tleftremainder+\Trightremainder-\themod$};
        \node[anchor=west, align=left] at ({10.*\YTboxsize},{6.*\YTboxsize}) {$ \Tleftremainder+\Trightremainder-\themod< \Glayer\leq \Tleftremainder$};
        \node[anchor=west, align=left] at ({11.*\YTboxsize},{10.*\YTboxsize}) {$ \Tleftremainder< \Glayer$};
\end{tikzpicture}  
\end{IEEEeqnarray*}
\par
\emph{Case~2.1.} First, it might be that $\Glayer\leq\Tleftremainder+\Trightremainder-\themod$. If so, it follows that the left\-/hand side of \eqref{eq:layer-length-addition-formula-3} is $2$ because $\Szeta{\Glayer}{\Tleftremainder+\Trightremainder-\themod}$ is $1$. Hence, both summands on the right\-/hand side must equal $1$ in order  for \eqref{eq:layer-length-addition-formula-3} to hold. In the case of the first summand $\Szeta{\Glayer}{\Tleftremainder}$ this is true because  $\Glayer\leq\Tleftremainder+\Trightremainder-\themod\leq \Tleftremainder$ by $\Trightremainder\leq\themod$. The fact that $\Glayer-\Tleftremainder\leq 0$ also implies that $\TlayerX{\Glayer-\Tleftremainder}=\Glayer-\Tleftremainder+\themod$ because $-\themod<\Glayer-\Tleftremainder$ by $1\leq \Glayer$ and $\Tleftremainder\leq\themod$. Hence, the second summand on the right\-/hand side $\Szeta{\TlayerX{\Glayer-\Tleftremainder}}{\Trightremainder}$ of  \eqref{eq:layer-length-addition-formula-3} is actually $\Szeta{\Glayer-\Tleftremainder+\themod}{\Trightremainder}$, which is indeed $1$ because $\Glayer-\Tleftremainder+\themod\leq \Trightremainder$ per assumption. Thus,  \eqref{eq:layer-length-addition-formula-3} is true in this instance.
\par
\emph{Case~2.2.} If, next, $\Tleftremainder+\Trightremainder-\themod< \Glayer\leq\Tleftremainder$, then  the second summand $\Szeta{\Glayer}{\Tleftremainder+\Trightremainder-\themod}$ on the left\-/hand side of \eqref{eq:layer-length-addition-formula-3} vanishes which renders the  left\-/hand side $1$. Because by $\Glayer\leq\Tleftremainder$ the first summand $\Szeta{\Glayer}{\Tleftremainder}$ on the right\-/hand side is still  $1$. What needs to be proved is that the second summand $\Szeta{\TlayerX{\Glayer-\Tleftremainder}}{\Trightremainder}$ is zero. Nothing has changed about the fact that $\TlayerX{\Glayer-\Tleftremainder}=\Glayer-\Tleftremainder+\themod$ since $\Glayer\leq\Tleftremainder$ remains true. Hence, the second summand is still $\Szeta{\Glayer-\Tleftremainder+\themod}{\Trightremainder}$ which, however, now equals zero, as desired, because $\Trightremainder< \Glayer-\Tleftremainder+\themod$. This confirms \eqref{eq:layer-length-addition-formula-3} in this case.
\par
\emph{Case~2.3.} The final possibility is that $\Tleftremainder<\Glayer$. In this instance, the left\-/hand side of \eqref{eq:layer-length-addition-formula-3} is $1$ also because $\Szeta{\Glayer}{\Tleftremainder+\Trightremainder-\themod}=0$ due to the fact that $\Tleftremainder+\Trightremainder-\themod\leq\Tleftremainder< \Glayer$  by $\Trightremainder-\themod\leq 0$. On the right\-/hand side of \eqref{eq:layer-length-addition-formula-3} the assumption that $\Tleftremainder< \Glayer$ has turned the first summand $\Szeta{\Glayer}{\Tleftremainder}$ zero. Hence, it needs to be proved that the second summand $\Szeta{\TlayerX{\Glayer-\Tleftremainder}}{\Trightremainder}$ is $1$, i.e., that $ \TlayerX{\Glayer-\Tleftremainder}\leq\Trightremainder$. From the fact that $1\leq \Glayer-\Tleftremainder\leq\themod$ by  $0\leq \Tleftremainder< \Glayer\leq\themod$ one deduces $\TlayerX{\Glayer-\Tleftremainder}=\Glayer-\Tleftremainder$. Hence, the asserted inequality holds if and only if  $\Glayer\leq \Tleftremainder+\Trightremainder$. And this is guaranteed since  $\Glayer\leq\themod$ and $\themod< \Tleftremainder+\Trightremainder$ by assumption. In conclusion, \eqref{eq:layer-length-addition-formula-1} is true irrespective of the value of $\Tleftremainder+\Trightremainder$, which concludes the proof.
\end{proof}

\subsubsection{Shuffles and cycles}
\label{division:the_construction-the_modular_arithmetic_in_the_definition-long_cycle_and_shuffle}    
    \newcommand{\anynumber}{d}
    The definition of $\ThlfunctorOC{\themod}{\context}$ also involves certain symmetry morphisms of the symmetric monoidal category $\context$ dependent on $\themod$, built from shuffles and cycles.
      \par 
      For any $\Glength\in\Sintegersnn$ let  $\Ssymgrp{\Glength}$ denote the permutation group of $\SYnumbers{\Glength}$. And for any elements $\GlengthI{1}$, $\GlengthI{2}$ of $\Sintegersnn$ and any  $\GpermI{1}\in \Ssymgrp{\GlengthI{1}}$ and $\GpermI{2}\in \Ssymgrp{\GlengthI{2}}$ let $\GpermI{1}\Smonoidalproduct\GpermI{2}\in \Ssymgrp{\GlengthI{1}+\GlengthI{2}}$ be the block sum of $(\GpermI{1},\GpermI{2})$, the mapping with $\Gpos\mapsto \GpermIX{1}{\Gpos}$ if $\Gpos\leq \GlengthI{1}$ and $\Gpos\mapsto \GlengthI{1}+\GpermIX{2}{\Gpos-\GlengthI{1}}$ if $ \GlengthI{1}<\Gpos$. 
    \par
 Moreover,  for any $\anynumber\in\Sintegersnn$ the symbol $\Punshuffle{\anynumber}{\themod}$ will stand for the $\themod\to\anynumber$ \emph{shuffle}, the permutation in $\Ssymgrp{\anynumber\themod}$ with for any $\Gpos\in\SYnumbers{\anynumber\themod}$
  \begin{IEEEeqnarray*}{rCl}    \PunshuffleX{\anynumber}{\themod}{\Gpos}&=&(\TlayerOX{\Gpos}{\themod}-1)\anynumber+\TsliceOX{\Gpos}{\themod}.
  \end{IEEEeqnarray*}
An equivalent way of expressing this definition is to say that $\Punshuffle{\anynumber}{\themod}$ is the unique element of $\Ssymgrp{\anynumber\themod}$ with  $\PunshuffleX{\anynumber}{\themod}{(\Gslice-1)\themod+\Glayer}=(\Glayer-1)\anynumber+\Gslice$ for any $\Gslice\in\SYnumbers{\anynumber}$ and  $\Glayer\in\Tcg$. In this formulation, the effect of $\Punshuffle{\anynumber}{\themod}$ becomes particularly clear: In terms of \enquote{sums} $\ordinalsum$, the  set $\SYnumbers{\anynumber\themod}$ may be written as both $\Tcg^{\ordinalsumX\anynumber}$  and $\SYnumbers{\anynumber}^{\ordinalsumX \themod}$, by segementing it into, respectively,  $\anynumber$ consecutive subsets of size $\themod$ or  $\themod$ consecutive subsets of size $\anynumber$. And, $\Punshuffle{\anynumber}{\themod}$ sends the $\Glayer$\-/th element of the $\Gslice$\-/th $\themod$\-/sized set to the $\Gslice$\-/th element of the $\Glayer$\-/th $\anynumber$\-/sized set.  
    \begin{IEEEeqnarray*}{rCl}
      \begin{tikzpicture}
        \def\dx{0.9cm}
        \def\dy{0.9cm}
        \draw[ultra thick] ({0.*\dx},{.*\dy})  -- ({0.*\dx},{2.*\dy});
        \draw[ultra thick] ({1.*\dx},{.*\dy})  -- ({3.*\dx},{2.*\dy});
        \draw[ultra thick] ({2.*\dx},{.*\dy})  -- ({6.*\dx},{2.*\dy});
        \draw[ultra thick] ({3.*\dx},{.*\dy})  -- ({9.*\dx},{2.*\dy});
        \draw[thick] ({4.*\dx},{.*\dy})  -- ({1.*\dx},{2.*\dy});
        \draw[thick] ({5.*\dx},{.*\dy})  -- ({4.*\dx},{2.*\dy});
        \draw[thick] ({6.*\dx},{.*\dy})  -- ({7.*\dx},{2.*\dy});
        \draw[thick] ({7.*\dx},{.*\dy})  -- ({10.*\dx},{2.*\dy});
        \draw[very thin] ({8.*\dx},{.*\dy})  -- ({2.*\dx},{2.*\dy});
        \draw[very thin] ({9.*\dx},{.*\dy})  -- ({5.*\dx},{2.*\dy});
        \draw[very thin] ({10.*\dx},{.*\dy})  -- ({8.*\dx},{2.*\dy});
        \draw[very thin] ({11.*\dx},{.*\dy})  -- ({11.*\dx},{2.*\dy});
        \draw[dotted] ({3.5*\dx},{-.25*\dy})  -- ({3.5*\dx},{.25*\dy});
        \draw[dotted] ({7.5*\dx},{-.25*\dy})  -- ({7.5*\dx},{.25*\dy});
        \draw[dotted] ({2.5*\dx},{1.75*\dy})  -- ({2.5*\dx},{2.25*\dy});
        \draw[dotted] ({5.5*\dx},{1.75*\dy})  -- ({5.5*\dx},{2.25*\dy});
        \draw[dotted] ({8.5*\dx},{1.75*\dy})  -- ({8.5*\dx},{2.25*\dy});
        \node[anchor=center, align=center] at ({5.5*\dx},{-.75*\dy}) {$\Punshuffle{3}{4}$};
      \end{tikzpicture}
    \end{IEEEeqnarray*}
    \par
    Finally, for any $\Glength\in\Sintegers$ let $\Pcycle{\themod}{\Glength}\in\Ssymgrp{\themod}$ be the $\Glength$\-/th power of the long \emph{cycle} of $\Ssymgrp{\themod}$, the permutation with for any $\Gpos\in\Tcg$
    \begin{IEEEeqnarray*}{rCl}
      \PcycleX{\themod}{\Glength}{\Gpos}\Seqpd\TlayerOX{\Gpos+\Glength}{\themod}.
    \end{IEEEeqnarray*}
    \begin{IEEEeqnarray*}{rCl}
      \begin{tikzpicture}
        \def\dx{0.9cm}
        \def\dy{0.9cm}
        \draw ({0.*\dx},{.*\dy})  -- ({3.*\dx},{2.*\dy});
        \draw ({1.*\dx},{.*\dy})  -- ({4.*\dx},{2.*\dy});
        \draw ({2.*\dx},{.*\dy})  -- ({5.*\dx},{2.*\dy});
        \draw ({3.*\dx},{.*\dy})  -- ({6.*\dx},{2.*\dy});
        \draw ({4.*\dx},{.*\dy})  -- ({0.*\dx},{2.*\dy});
        \draw ({5.*\dx},{.*\dy})  -- ({1.*\dx},{2.*\dy});
        \draw ({6.*\dx},{.*\dy})  -- ({2.*\dx},{2.*\dy});
        \node[anchor=center, align=center] at ({3.5*\dx},{-.75*\dy}) {$\Pcycle{7}{3}$};
      \end{tikzpicture}
    \end{IEEEeqnarray*}
    \par
    The exact permutations appearing in the definition of $\ThlfunctorOC{\themod}{\context}$ are then built from shuffles and cyclic permutations.
    \begin{notation}
      \label{definition:twisted_shuffle}
      For any $\Glength\in\Sintegers$ let
      \begin{IEEEeqnarray*}{rCl}
        \Twrperm{\themod}{\Glength}\Seqpd \Punshuffle{2}{\themod}\Scomposition (\SidentityO{\themod}\Smonoidalproduct\Pcycle{\themod}{\Glength}).
      \end{IEEEeqnarray*}
    \end{notation}
    Note that $\Twrperm{\themod}{\Glength}$ is a permutation of $2\themod$ points, irrespective of the particular value of $\Glength\in\Sintegersnn$.
}
\subsection{The definition}
\label{division:the_construction-definition}
The effect of $\ThlfunctorOC{\themod}{\context}$ on underlying $\Sintegersnn$\-/graded $\context$\-/objects and on multiplication respectively action component cocomponents is explained below in  separate sections.
\par
{
  \newcommand{\dummyobj}[1]{X_{#1}}
  As Maclane's coherence theorem permits, it will from now on be assumed that $\context$ is a strict symmetric monoidal category. In the following,  for any $\Gnumber\in\Sintegersnn$ and any $\Gperm\in \Ssymgrp{\Gnumber}$ let $\Sbraiding(\Gperm)$ be the natural transformation of functors $\Sfromto{\context^{\Ssetmonoidalproduct \Gnumber}}{\context}$ from the functor which maps any tuple $(\dummyobj{1},\ldots,\dummyobj{\Gnumber})$ of objects of $\context$ to $\bigotimes_{\Gpos=1}^{\Gnumber}\dummyobj{\Gpos}$ to the one which maps it to $\bigotimes_{\Gpos=1}^{\Gnumber}\dummyobj{\GperminvX{\Gpos}}$.
  }
\subsubsection{Underlying objects}
\label{division:the_construction-definition-underlying_objects}
{
    \newcommand{\Gplainobj}{X}
    \newcommand{\GplainobjO}[1]{\Gplainobj^{#1}}
    \newcommand{\GplainobjOX}[2]{\Gplainobj^{#1}_{#2}}    
    \newcommand{\newplainobj}{\Gplainobj'}
    \newcommand{\newplainobjX}[1]{\newplainobj_{#1}}
    \newcommand{\Gdomplainobj}{\Gplainobj}
    \newcommand{\GdomplainobjO}[1]{\Gdomplainobj^{#1}}
    \newcommand{\GdomplainobjOX}[2]{\Gdomplainobj^{#1}_{#2}}
    \newcommand{\Gcodplainobj}{Y}
    \newcommand{\GcodplainobjO}[1]{\Gcodplainobj^{#1}}
    \newcommand{\GcodplainobjOX}[2]{\Gcodplainobj^{#1}_{#2}}
    \newcommand{\Gplainmorph}{f}
    \newcommand{\GplainmorphO}[1]{\Gplainmorph^{#1}}
    \newcommand{\GplainmorphOX}[2]{\Gplainmorph^{#1}_{#2}}
    \newcommand{\newplainmorph}{\Gplainmorph'}
    \newcommand{\newplainmorphX}[1]{\newplainmorph_{#1}}
    It is convenient to first introduce an auxiliary barebones version of $\ThlfunctorOC{\themod}{\context}$, denoted by the same symbol. One could define this $\ThlfunctorOC{\themod}{\context}$ even if $\context$ did not have a symmetry. It accepts as input tuples of $\themod$ plain $\Sintegersnn$\-/graded objects of $\context$ and combines those into a single one.
    \par
    That the definition makes sense is guaranteed by Lem\-ma~\ref{result:congruence_class_sizes-are-nonnegative}. Recall No\-ta\-tion~\ref{definition:magic-numbers}.
    \begin{definition}
      \label{definition:main_functor-plain_object_version}
     \begin{enumerate}
     \item      For each $\Glayer\in\Tcg$ let $\GplainobjO{\Glayer}$ be any $\Sintegersnn$\-/graded object of $\context$. Let $\ThlfunctorOC{\themod}{\context}((\GplainobjO{\Glayer})_{\Glayer\in \Tcg})$ be the $\Sintegersnn$\-/graded $\context$\-/object $\newplainobj$ with for any $\Glength\in\Sintegersnn$
     \begin{IEEEeqnarray*}{rCl}
       \newplainobjX{\Glength}&\Seqpd & \textstyle \bigotimes_{\Glayer=1}^{\themod}\GplainobjOX{\Glayer}{\TllX{\themod}{\Glength}{\Glayer}}.
     \end{IEEEeqnarray*}
   \item For each $\Glayer\in\Tcg$ let $\Sxfromto{\GplainmorphO{\Glayer}}{\GdomplainobjO{\Glayer}}{\GcodplainobjO{\Glayer}}$ be any morphism of $\Sintegersnn$\-/graded objects of $\context$ between any $\Sintegersnn$\-/graded objects $\GdomplainobjO{\Glayer},\GcodplainobjO{\Glayer}$ of $\context$. Let $\ThlfunctorOC{\themod}{\context}((\GplainmorphO{\Glayer})_{\Glayer\in \Tcg})$ be the morphism $\newplainmorph$ of $\Sintegersnn$\-/graded $\context$\-/objects  with for any $\Glength\in\Sintegersnn$
     \begin{IEEEeqnarray*}{rCl}
       \newplainmorphX{\Glength}&\Seqpd & \textstyle \bigotimes_{\Glayer=1}^{\themod}\GplainmorphOX{\Glayer}{\TllX{\themod}{\Glength}{\Glayer}}.
     \end{IEEEeqnarray*}
     \end{enumerate}
   \end{definition}
     On the object level the definition of $\ThlfunctorOC{\themod}{\context}$ generalizes the relationship expressed  in \eqref{eq:motivation-degree_archetype}. The  input objects correspond to intervals in $\Sintegers$ and the output object to invervals in $\Sintegers\Ssetmonoidalproduct\Tcg$. The monoidal product $\Smonoidalproduct$ is an abstraction of how the horizontal sections, subsets of $\Sintegers$, combine into a subset of $\Sintegers\Ssetmonoidalproduct\Tcg$.
     \par 
     Thus, in a sense, the output object can be decomposed into congruence classes modulo $\themod$, with the congruence class of any $\Glayer\in\Tcg$ being the $\Glayer$\-/th input object. And the decomposition respects the $\Sintegersnn$\-/grading: In each degree $\Glength\in\Sintegersnn$ any class $\Glayer$ only receives that part $\TllX{\themod}{\Glength}{\Glayer}$ of the total mass $\Glength$ that  it has a right to.
}

\subsubsection{Multiplication}
\label{division:the_construction-definition-multiplication}
By precomposing  the version of $\ThlfunctorOC{\themod}{\context}$ just defined with the diagonal functor $\Sfromto{\SfunctorcatX{\Sintegersnn}{\context}}{\SfunctorcatX{\Sintegersnn}{\context}^{\Ssetmonoidalproduct\themod}}$, the former can be turned into an endofunctor of the category  $\SfunctorcatX{\Sintegersnn}{\context}$ of plain $\Sintegersnn$\-/graded $\context$\-/objects. In order to extend this restricted $\ThlfunctorOC{\themod}{\context}$ to an operation on $\Sintegersnn$\-/graded monoid objects in $\context$, one needs to construct a mul\-ti\-pli\-ca\-tion on the output  from the mul\-ti\-pli\-ca\-tion on the input.
\par
The fact that the output multiplication pro\-po\-sed below has the right co\-do\-main is a con\-se\-quen\-ce of Lem\-ma~\ref{result:layer-length-addition-formula}. Recall No\-ta\-tion~\ref{definition:twisted_shuffle}.
\begin{definition}
  \label{definition:main_functor-monoid_version}
      \begin{enumerate}
      \item
        {
    \newcommand{\dummyseq}{X}
    \newcommand{\dummyseqX}[1]{\dummyseq_{#1}}
    For any  $\Sintegersnn$\-/graded monoid object $\Galias=(\Gobj,\Gmult)$ in $\context$ let $\ThlfunctorOC{\themod}{\context}(\Galias)$ be the pair $(\newobj,\newmult)$, where
    \begin{itemize}
    \item $\newobj$ is the family $(\newobjX{\Glength})_{\Glength \in\Sintegersnn}$ with for any  $\Glength\in\Sintegersnn$ 
      \begin{IEEEeqnarray*}{rCl}
        \newobjX{\Glength}&= &\textstyle \bigotimes_{\Glayer=1}^{\themod}\GobjX{\TllX{\themod}{\Glength}{\Glayer}},
      \end{IEEEeqnarray*}
    \item $\newmult$ is the family $(\newmultXX{\GlengthI{1}}{\GlengthI{2}})_{(\GlengthI{1},\GlengthI{2})\in\Sintegersnn^{\Ssetmonoidalproduct 2}}$ with for any   $\GlengthI{1}, \GlengthI{2}$ in $\Sintegersnn$ 
      \begin{IEEEeqnarray*}{rCl}
        \newmultXX{\GlengthI{1}}{\GlengthI{2}}&=&\textstyle         \left(\bigotimes_{\Glayer=1}^{\themod} \GmultXX{\TllX{\themod}{\GlengthI{1}}{\Glayer}}{\TllX{\themod}{\GlengthI{2}}{\TlayerX{\Glayer-\GlengthI{1}}}}\right)
        \Scomposition
        \SbraidingM{\dummyseq
        }{\Twrperm{\themod}{\GlengthI{1}}
        },
\end{IEEEeqnarray*}
where $\dummyseqX{\Gpos}$ is $\GobjX{\TllX{\themod}{\GlengthI{1}}{\TlayerX{\Gpos}}}$ if $\TsliceX{\Gpos}=1$ and $\GobjX{\TllX{\themod}{\GlengthI{2}}{\TlayerX{\Gpos}}}$ if $\TsliceX{\Gpos}=2$.
    \end{itemize}
    }
  \item
    {
    For any $\Sintegersnn$\-/graded monoid objects $\Gdomalias$ and $\Gcodalias$  in $\context$ and any morphism $\Sxfromto{\Gmorph}{\Gdomalias}{\Gcodalias}$ of $\Sintegersnn$\-/graded monoid objects in $\context$ let $\ThlfunctorOC{\themod}{\context}(\Gmorph)$ denote the unique morphism $\Sxfromto{\newmorph}{\newdomobj}{\newcodobj}$ of $\Sintegersnn$\-/graded objects of $\context$ with for any $\Glength\in\Sintegersnn$
    \begin{IEEEeqnarray*}{rCl}
      \newmorphX{\Glength}&=&\textstyle \bigotimes_{\Glayer=1}^{\themod} \GmorphX{\TllX{\themod}{\Glength}{\Glayer}},
    \end{IEEEeqnarray*}
    where  $\newdomobj$ and $\newcodobj$ are the underlying $\Sintegersnn$\-/graded $\context$\-/objects of $\ThlfunctorOC{\themod}{\context}(\Gdomalias)$ and $\ThlfunctorOC{\themod}{\context}(\Gcodalias)$, respectively.
}
      \end{enumerate}
  \end{definition}
  Although it might not look like it at first, this definition is a generalization of \eqref{eq:motivation-multiplication_archetype}. The multiplications of the output and input correspond to the \enquote{addition} of intervals in $\Sintegers\Ssetmonoidalproduct\Tcg$ respectively $\Sintegers$. 
  \subsubsection{Action}
  \label{division:the_construction-definition-action}

While the barebones version of $\ThlfunctorOC{\themod}{\context}$ had to be restricted to the diagonal in order to extend it to multiplications, this is not necessary for actions.
\begin{definition}
  \label{definition:main_functor-module_version}
  Let $\Galias$ be any  $\Sintegersnn$\-/graded monoid object in $\context$ and let $\Gobj$ be its underlying $\Sintegersnn$\-/graded $\context$\-/object.
  \begin{enumerate}
  \item\label{definition:main_functor-module_version-1}
    {
      \newcommand{\leftlength}{\GlengthI{1}}
      \newcommand{\rightlength}{\GlengthI{2}}
      \newcommand{\dummyseq}{X}
      \newcommand{\dummyseqX}[1]{\dummyseq_{#1}}
      For each $\Glayer\in \Tcg$ let  $\GmodO{\Glayer}=(\GmodobjO{\Glayer},\GactionO{\Glayer})$ be any $\Sintegersnn$\-/graded right $\Galias$\-/module object in $\context$. Let  $\ThlfunctorOCO{\themod}{\context}{\Galias}((\GmodO{\Glayer})_{\Glayer\in\Tcg})$ be the pair $(\newmodobj,\newaction)$, where
      \begin{itemize}
      \item $\newmodobj$ is the family $(\newmodobjX{\Glength})_{\Glength\in\Sintegersnn}$ with for any $\Glength\in\Sintegersnn$ 
        \begin{IEEEeqnarray*}{rCl}
          \newmodobjX{\Glength}&=&\textstyle\bigotimes_{\Glayer=1}^{\themod} \GmodobjOX{\Glayer}{\TllX{\themod}{\Glength}{\Glayer}}
        \end{IEEEeqnarray*}
      \item $\newaction$ is the family $(\newactionXX{\leftlength}{\rightlength})_{(\leftlength,\rightlength)\in\Sintegersnn^{\Ssetmonoidalproduct 2}}$  with for any  $\leftlength,\rightlength$ in $\Sintegersnn$
        \begin{IEEEeqnarray*}{rCl}
          \newactionXX{\leftlength}{\rightlength}&=&\textstyle\left(\bigotimes_{\Glayer=1}^{\themod}\GactionOXX{\Glayer}{\TllX{\themod}{\leftlength}{\Glayer}}{\TllX{\themod}{\rightlength}{\TlayerX{\Glayer-\leftlength}}}\right)
          \Scomposition \SbraidingM{\dummyseq}{\Twrperm{\themod}{\GlengthI{1}}
          },
        \end{IEEEeqnarray*}
        where $\dummyseqX{\Gpos}$ is  $\GmodobjOX{\TlayerX{\Gpos}}{\TllX{\themod}{\leftlength}{\TlayerX{\Gpos}}}$ if $\TsliceX{\Gpos}=1$ and is $\GobjX{\TllX{\themod}{\rightlength}{\TlayerX{\Gpos}}}$ if $\TsliceX{\Gpos}=2$.
      \end{itemize}
    }
    \item\label{definition:main_functor-module_version-2}
      {
      For any $\Glayer\in \Tcg$ let $\GdommodO{\Glayer}$ and $\GcodmodO{\Glayer}$ be  any $\Sintegersnn$\-/graded right $\Galias$\-/module objects in $\context$ and let $\Sxfromto{\GmodmorphO{\Glayer}}{\GdommodO{\Glayer}}{\GcodmodO{\Glayer}}$ be any morphism of $\Sintegersnn$\-/graded right $\Galias$\-/module objects in $\context$. If  $\newdommodobj$ and $\newcodmodobj$ are the underlying $\Sintegersnn$\-/graded $\context$\-/objects of $\ThlfunctorOCO{\themod}{\context}{\Galias}((\GdommodO{\Glayer})_{\Glayer\in\Tcg})$ and $\ThlfunctorOCO{\themod}{\context}{\Galias}((\GcodmodO{\Glayer})_{\Glayer\in \Tcg})$, respectively, then let $\ThlfunctorOCO{\themod}{\context}{\Galias}((\GmodmorphO{\Glayer})_{\Glayer\in \Tcg})$ denote the unique morphism $\Sxfromto{\newmodmorph}{\newdommodobj}{\newcodmodobj}$ of $\Sintegersnn$\-/graded objects of $\context$ with for any $\Glength\in\Sintegersnn$
    \begin{IEEEeqnarray*}{rCl}
      \newmodmorphX{\Glength}&=&\textstyle \bigotimes_{\Glayer=1}^{\themod} \GmodmorphOX{\Glayer}{\TllX{\themod}{\Glength}{\Glayer}}.
    \end{IEEEeqnarray*}
      }
  \end{enumerate}
\end{definition}
\begin{remark}
  It would also be possible to define the module version of $\ThlfunctorOC{\themod}{\context}$ more broadly on the morphism level. In the situation of Definition~\hyperref[definition:main_functor-module_version-2]{\ref*{definition:main_functor-module_version}~\ref*{definition:main_functor-module_version-2}} one might as well assume that there is a second $\Sintegersnn$\-/graded monoid object $\Gcodalias$ in $\context$ as well as a morphism $\Sxfromto{\Gmorph}{\Gdomalias}{\Gcodalias}$ of $\Sintegersnn$\-/graded monoid objects in $\context$. One would then require that 
  $(\GcodmodO{\Glayer}) _{\Glayer\in \Tcg}$ be a family of $\Sintegersnn$\-/graded right module objects not over $\Galias$ but over $\Gcodalias$. And, for each $\Glayer\in\Tcg$ the $\Sintegersnn$\-/graded $\context$\-/morphism $\GmodmorphO{\Glayer}$ would have to be a morphism of $\Sintegersnn$\-/graded right $\Gdomalias$\-/module objects in $\context$ from  $\GdommodO{\Glayer}$  not to $\GcodmodO{\Glayer}$ but to the restriction of scalars $\Gmorph^{\ast}(\GcodmodO{\Glayer})$ of $\GcodmodO{\Glayer}$ along $\Gmorph$. The formula defining $\newmodmorph$ would remain the same. 
\end{remark}

{
  \subsubsection{Examples}
  \label{division:the_construction-definition-examples}
  In  the different cases of $\context$ discussed in Sec\-tion~\ref{division:examples} the construction $\ThlfunctorOC{\themod}{\context}$ transforms any $\Sintegersnn$\-/graded monoid object $\Galias$ in $\context$ as follows.
  \begin{itemize}
  \item 
  {
    \newcommand{\anygrset}{\mathsf{X}}
    \newcommand{\anygrsetX}[1]{\anygrset_{#1}}
    \newcommand{\anyset}{X}
    \newcommand{\anysetX}[1]{\anyset_{#1}}
    \newcommand{\anyelement}{x}
    \newcommand{\anygrading}{|\Sargph|}
    \newcommand{\anygradingX}[1]{|#1|}
    \newcommand{\leftset}{X^1}
    \newcommand{\leftsetX}[1]{\leftset_{#1}}
    \newcommand{\rightset}{X^2}
    \newcommand{\rightsetX}[1]{\rightset_{#1}}    
    \newcommand{\leftgrset}{\anygrset^1}
    \newcommand{\leftgrsetX}[1]{\leftgrset_{#1}}
    \newcommand{\rightgrset}{\anygrset^2}
    \newcommand{\rightgrsetX}[1]{\rightgrset_{#1}}    
    \newcommand{\leftlength}{\GlengthI{1}}
    \newcommand{\rightlength}{\GlengthI{2}}
    \newcommand{\leftelement}{x_1}
    \newcommand{\rightelement}{x_2}
    \newcommand{\anymonoid}{\mathcal{A}}
    \newcommand{\newmonoid}{\mathcal{A}'}        
    \newcommand{\anyel}{a}
    \newcommand{\anyelX}[1]{\anyel_{#1}} 
    \newcommand{\leftel}{a^1}
    \newcommand{\leftelX}[1]{\leftel_{#1}} 
    \newcommand{\rightel}{a^2}
    \newcommand{\rightelX}[1]{\rightel_{#1}}
    \newcommand{\anyunit}{1}
    \newcommand{\cursedset}{X}
    \newcommand{\leftcursedset}{\cursedset^1}
    \newcommand{\rightcursedset}{\cursedset^2}
    \newcommand{\leftgrading}{|\cdot|_{1}}
    \newcommand{\leftgradingX}[1]{|#1|_{1}}
    \newcommand{\rightgrading}{|\cdot|_{2}}
    \newcommand{\rightgradingX}[1]{|#1|_{2}}
    \newcommand{\cursedmonoid}{A}
    \newcommand{\newcursedmonoid}{\cursedmonoid'}
    \newcommand{\newgrading}{|\cdot|'}
    \newcommand{\newgradingX}[1]{|#1|'}    
If $\context$ is $\Ssetcat$ and if $(\cursedmonoid,\anygrading)$ is the $\Sintegersnn$\-/graded monoid corresponding to $\anymonoid$, then  $\ThlfunctorOC{\themod}{\Ssetcat}(\anymonoid)$ as an $\Sintegersnn$\-/graded set $(\newcursedmonoid,\newgrading)$ consists exactly of all  $\anyel=(\anyelX{1},\ldots,\anyelX{\themod})\in \cursedmonoid^{\Ssetmonoidalproduct\themod}$ with $\anygradingX{\anyelX{\Glayer}}=\TllX{\themod}{\newgradingX{\anyel}}{\Glayer}$ for any $\Glayer\in\Tcg$, where 
     $\newgradingX{\anyel}\Seqpd \sum_{\Glayer=1}^\themod \anygradingX{\anyelX{\Glayer}}$ is then the  degree of $\anyel$. The product $\leftel\rightel$ in $\newcursedmonoid$ of any pair  $(\leftel,\rightel)$ of elements of $\newcursedmonoid$ is the tuple with $(\leftel\rightel)_{\Glayer}=\leftelX{\Glayer}\rightelX{\TlayerX{\Glayer-\newgradingX{\leftel}}}$ for any $\Glayer\in\Tcg$. If $\anyunit$ is the unit of $\cursedmonoid$, then  $(\anyunit,\ldots,\anyunit)$ is the unit of $\newcursedmonoid$.
   }
   \item
  {
    \newcommand{\anycat}{X}
    \newcommand{\anycatI}[1]{\anycat^{(i)}}
    \newcommand{\domcat}{\anycat}
    \newcommand{\codcat}{Y}
    \newcommand{\leftcat}{\anycat^1}
    \newcommand{\rightcat}{\anycat^2}
    \newcommand{\leftdomcat}{\domcat^1}
    \newcommand{\rightdomcat}{\domcat^2}
    \newcommand{\leftcodcat}{\codcat^1}
    \newcommand{\rightcodcat}{\codcat^2}
    \newcommand{\Eanyobj}{x}
    \newcommand{\Edomobj}{\Eanyobj}
    \newcommand{\Ecodobj}{y}
    \newcommand{\Eanymorph}{\varphi}
    \newcommand{\leftobj}{\anyobj^1}
    \newcommand{\rightobj}{\anyobj^2}
    \newcommand{\leftdomobj}{\domobj^1}
    \newcommand{\rightdomobj}{\domobj^2}
    \newcommand{\leftcodobj}{\codobj^1}
    \newcommand{\rightcodobj}{\codobj^2}
    \newcommand{\Eleftmorph}{\Eanymorph^1}
    \newcommand{\Erightmorph}{\Eanymorph^2}
    \newcommand{\anygrading}{|\cdot|}
    \newcommand{\anygradingX}[1]{|#1|}
    \newcommand{\grcat}{\mathsf{X}}
    \newcommand{\grcatX}[1]{\grcat_{#1}}
    \newcommand{\grcatI}[1]{\grcat^{#1}}
    \newcommand{\grcatIX}[2]{\grcat^{#1}_{#2}}
    \newcommand{\grmoncat}{A}
    \newcommand{\newmoncat}{\grmoncat'}
    \newcommand{\grmoncatmonprod}{\mathnormal{\otimes}_{\grmoncat}}
    \newcommand{\grmoncatmonprodX}{\mathbin{\otimes_{\grmoncat}}}
    \newcommand{\grmoncatmonunit}{\SmonoidalunitC{\grmoncat}}
    \newcommand{\newmonprod}{\mathnormal{\otimes}_{\newmoncat}}
    \newcommand{\newmonprodX}{\mathbin{\otimes_{\newmoncat}}}
    \newcommand{\newmonunit}{\SmonoidalunitC{\newmoncat}}
    \newcommand{\newgrading}{\anygrading'}
    \newcommand{\newgradingX}[1]{\anygradingX{#1}'}
    \newcommand{\Enewobj}{\Eanyobj}
    \newcommand{\EnewobjX}[1]{\Enewobj_{#1}}
    \newcommand{\Enewleftobj}{\Eanyobj^1}
    \newcommand{\EnewleftobjX}[1]{\Enewleftobj_{#1}}
    \newcommand{\Enewrightobj}{\Eanyobj^2}
    \newcommand{\EnewrightobjX}[1]{\Enewrightobj_{#1}}
    \newcommand{\Enewdomobj}{\Edomobj}
    \newcommand{\EnewdomobjX}[1]{\Enewdomobj_{#1}}
    \newcommand{\Enewcodobj}{\Ecodobj}
    \newcommand{\EnewcodobjX}[1]{\Enewcodobj_{#1}}
    \newcommand{\Enewleftdomobj}{\Enewdomobj^1}
    \newcommand{\EnewleftdomobjX}[1]{\Enewleftdomobj_{#1}}
    \newcommand{\Enewleftcodobj}{\Enewcodobj^1}
    \newcommand{\EnewleftcodobjX}[1]{\Enewleftcodobj_{#1}}
    \newcommand{\Enewrightdomobj}{\Enewdomobj^2}
    \newcommand{\EnewrightdomobjX}[1]{\Enewrightdomobj_{#1}}
    \newcommand{\Enewrightcodobj}{\Enewcodobj^2}
    \newcommand{\EnewrightcodobjX}[1]{\Enewrightcodobj_{#1}}
    \newcommand{\Enewmorph}{\Eanymorph}
    \newcommand{\EnewmorphX}[1]{\Enewmorph_{#1}}
    \newcommand{\Enewleftmorph}{\Enewmorph^1}
    \newcommand{\EnewleftmorphX}[1]{\Enewleftmorph_{#1}}
    \newcommand{\Enewrightmorph}{\Enewmorph^2}
    \newcommand{\EnewrightmorphX}[1]{\Enewleftmorph_{#1}}
    \newcommand{\cursedcat}{X}
    \newcommand{\leftcursedcat}{\cursedcat^1}
    \newcommand{\rightcursedcat}{\cursedcat^2}
    \newcommand{\leftgrading}{|\cdot|^{1}}
    \newcommand{\leftgradingX}[1]{|#1|_{1}}
    \newcommand{\rightgrading}{|\cdot|^{2}}
    \newcommand{\rightgradingX}[1]{|#1|_{2}}
    \newcommand{\cursedmoncat}{A}
In the case where $\context$ is $\Scatcat$, and if  $(\grmoncat,\anygrading)$ is the $\Sintegersnn$\-/graded small strict monoidal category corresponding to  $\Galias$, then the objects of the $\Sintegersnn$\-/graded small strict monoidal category $(\newmoncat,\newgrading)$ corresponding to $ \ThlfunctorOC{\themod}{\Scatcat}(\Galias)$ are all tuples $\Enewobj=(\EnewobjX{1},\ldots,\EnewobjX{\themod})$ of objects of $\grmoncat$ such that $\anygradingX{\EnewobjX{\Glayer}}=\TllX{\themod}{\newgradingX{\Enewobj}}{\Glayer}$ for any $\Glayer\in \Tcg$, where $\newgradingX{\Enewobj}\Seqpd\sum_{\Glayer=1}^{\themod}\anygradingX{\EnewobjX{\Glayer}}$ is the degree of $\Enewobj$. For any such objects $\Enewdomobj$ and $\Enewcodobj$ the set of morphisms $\Sfromto{\Enewdomobj}{\Enewcodobj}$ in $\newmoncat$ is empty unless $\newgradingX{\Enewdomobj}=\newgradingX{\Enewcodobj}$ (and thus $\anygradingX{\EnewdomobjX{\Glayer}}=\anygradingX{\EnewcodobjX{\Glayer}}$ for any $\Glayer\in \Tcg$). In that case it consists exactly of all tuples $\Enewmorph=(\EnewmorphX{1},\ldots,\EnewmorphX{\themod})$ where  $\EnewmorphX{\Glayer}$ is a morphism $\Sfromto{\EnewdomobjX{\Glayer}}{\EnewcodobjX{\Glayer}}$ in $\grmoncat$ for each $\Glayer\in \Tcg$. As with objects, $\newgradingX{\Enewmorph}\Seqpd\sum_{\Glayer=1}^\themod \anygradingX{\EnewmorphX{\Glayer}}$. Morphisms are composed in $\newmoncat$ by composing their respective components in $\grmoncat$. If $\grmoncatmonprod$ is the monoidal product of $\grmoncat$,  then the monoidal product $\newmonprod$ of $\newmoncat$ operates as follows. For any pair  $(\Enewleftobj,\Enewrightobj)$ of objects of $\newmoncat$ the object $\Enewleftobj\newmonprodX\Enewrightobj$ of $\newmoncat$ has the entry $(\Enewleftobj\newmonprodX\Enewrightobj)_{\Glayer}=\EnewleftobjX{\Glayer}\grmoncatmonprodX\EnewrightobjX{\TlayerX{\Glayer-\newgradingX{\Enewleftobj}}}$ for any $\Glayer\in \Tcg$. Likewise, $(\Enewleftmorph\newmonprodX\Enewrightmorph)_{\Glayer}= \EnewleftmorphX{\Glayer}\grmoncatmonprodX\EnewrightmorphX{\TlayerX{\Glayer-\newgradingX{\Enewleftmorph}}}$ for any $\Glayer\in\Tcg$ and any morphisms $\Enewleftmorph$ and $\Enewrightmorph$ of $\newmoncat$. The monoidal unit of $\newmoncat$ is simply the tuple $\newmonunit=(\grmoncatmonunit,\ldots,\grmoncatmonunit)$ containing $\themod$ copies of the monoidal unit $\grmoncatmonunit$ of $\grmoncat$.
}
\item
    {
      \newcommand{\monoidbialgebra}{\thefield\hspace{.5pt}\Sintegersnn}
      \newcommand{\anyspace}{X}
      \newcommand{\grspace}{\mathsf{X}}
      \newcommand{\grspaceX}[1]{\grspace_{#1}}
      \newcommand{\anyvector}{x}
      \newcommand{\anyvectorX}[1]{\anyvector_{#1}}      
      \newcommand{\anyvectorIX}[2]{\anyvector^{#1}_{#2}}      
      \newcommand{\anyspaceX}[1]{\anyspace_{#1}}
      \newcommand{\cursedspace}{X}
      \newcommand{\leftcursedspace}{\cursedspace^{1}}
      \newcommand{\rightcursedspace}{\cursedspace^{2}}
      \newcommand{\anycoaction}{\delta}
      \newcommand{\newcoaction}{\anycoaction'}
      \newcommand{\leftcoaction}{\anycoaction^1}
      \newcommand{\rightcoaction}{\anycoaction^2}
      \newcommand{\leftgrspace}{\grspace^1}
      \newcommand{\leftgrspaceX}[1]{\leftgrspace_{#1}}
      \newcommand{\rightgrspace}{\grspace^2}
      \newcommand{\rightgrspaceX}[1]{\rightgrspace_{#1}}
      \newcommand{\leftspace}{\anyspace^1}
      \newcommand{\leftspaceX}[1]{\leftspace_{#1}}
      \newcommand{\rightspace}{\anyspace^2}
      \newcommand{\rightspaceX}[1]{\rightspace_{#1}}
      \newcommand{\anyalgebra}{\mathcal{A}}
      \newcommand{\anyalgebraX}[1]{\anyalgebra_{#1}}
      \newcommand{\leftvector}{\anyvector^1}
      \newcommand{\rightvector}{\anyvector^2}
      \newcommand{\cursedalgebra}{A}
      \newcommand{\newcursedalgebra}{\cursedalgebra'}
      \newcommand{\grobj}{\mathsf{A}}
      \newcommand{\grobjX}[1]{\grobj_{#1}}
      \newcommand{\newgrobj}{\grobj'}
      \newcommand{\newgrobjX}[1]{\newgrobj_{#1}}
      \newcommand{\thedim}{n}      
      If $\context$ is $\SvectcatX{\thefield}$ and if $\grobj$ is the  $\Sintegersnn$\-/graded object of $\SvectcatX{\thefield}$ underlying $\anyalgebra$, then the $\Sintegersnn$\-/graded object $\newgrobj$ of $\SvectcatX{\thefield}$ on which $\ThlfunctorOC{\themod}{\SvectcatX{\thefield}}(\anyalgebra)$ lives has  $\newgrobjX{\Glength}=\bigotimes_{\Glayer=1}^{\themod}\grobjX{\TllX{\themod}{\Glength}{\Glayer}}$ as homogeneous component of any degree  $\Glength\in\Sintegersnn$. Put another way, if $(\cursedalgebra,\anycoaction)$ and $(\newcursedalgebra,\newcoaction)$ are the $\Sintegersnn$\-/graded $\thefield$\-/algebras corresponding to $\anyalgebra$ and $\ThlfunctorOC{\themod}{\SvectcatX{\thefield}}(\anyalgebra)$, respectively, then $\newcursedalgebra$ can be understood as the $\thefield$\-/vector subspace of $\cursedalgebra^{\Smonoidalproduct\themod}$ spanned by all elements $\anyvectorX{1}\Smonoidalproduct\cdots\Smonoidalproduct\anyvectorX{\themod}$ for which  there is some $\Glength\in\Sintegersnn$ with
      $\anyvectorX{\Glayer}\in \cursedalgebra$ and  $\anycoaction(\anyvectorX{\Glayer})=\anyvectorX{\Glayer}\Smonoidalproduct\TllX{\themod}{\Glength}{\Glayer}$ for any $\Glayer\in\Tcg$. And, $\newcoaction$ would be the $\thefield$\-/linear extension of the map with $\anyvectorX{1}\Smonoidalproduct\cdots\Smonoidalproduct\anyvectorX{\themod}\mapsto(\anyvectorX{1}\Smonoidalproduct\cdots\Smonoidalproduct\anyvectorX{\themod})\Smonoidalproduct\Glength$ for such $\anyvectorX{1},\ldots,\anyvectorX{\themod}$. Either way $\newcursedalgebra$ is equipped with the multiplication which is the unique $\thefield$\-/linear map with
      \begin{IEEEeqnarray*}{rCl}
        \textstyle
(\anyvectorIX{1}{1}\Smonoidalproduct\cdots\Smonoidalproduct\anyvectorIX{1}{\themod})(\anyvectorIX{2}{1}\Smonoidalproduct\cdots\Smonoidalproduct\anyvectorIX{2}{\themod})&\Seqpd &\textstyle\bigotimes_{\Glayer=1}^{\themod} (\anyvectorIX{1}{\Glayer}\anyvectorIX{2}{\TlayerX{\Glayer-\GlengthI{1}}})           \end{IEEEeqnarray*}
      for any elements $\GlengthI{1},\GlengthI{2}$ of $\Sintegersnn$ and any vectors $\anyvectorIX{1}{1},\ldots,\anyvectorIX{1}{\themod},\anyvectorIX{2}{1},\ldots,\anyvectorIX{2}{\themod}$ with $\anyvectorIX{1}{\Glayer}\in \grobjX{\TllX{\themod}{\GlengthI{1}}{\Glayer}}$ and $\anyvectorIX{2}{\Glayer}\in \grobjX{\TllX{\themod}{\GlengthI{2}}{\Glayer}}$ for each $\Glayer\in\Tcg$.  If $1$ is the unit of $\anyalgebra$, then $1^{\otimes \themod}$ is the unit of $\ThlfunctorOC{\themod}{\SvectcatX{\thefield}}(\anyalgebra)$.
}
\item
    {
      \newcommand{\anyspace}{X}
      \newcommand{\anyvector}{x}
      \newcommand{\anyspaceX}[1]{\anyspace_{#1}}
      \newcommand{\grspace}{\mathsf{X}}
      \newcommand{\grspaceX}[1]{\grspace_{#1}}
      \newcommand{\leftspace}{\anyspace^1}
      \newcommand{\leftspaceX}[1]{\leftspace_{#1}}
      \newcommand{\rightspace}{\anyspace^2}
      \newcommand{\rightspaceX}[1]{\rightspace_{#1}}
      \newcommand{\leftlength}{\GlengthI{1}}
      \newcommand{\rightlength}{\GlengthI{2}}
      \newcommand{\leftgrspace}{\grspace^1}
      \newcommand{\leftgrspaceX}[1]{\leftgrspace_{#1}}
      \newcommand{\rightgrspace}{\grspace^2}
      \newcommand{\rightgrspaceX}[1]{\rightgrspace_{#1}}
      \newcommand{\thedim}{n}
      \newcommand{\cursedalgebra}{A}
      \newcommand{\newcursedalgebra}{\cursedalgebra'}
      \newcommand{\grobj}{\mathsf{A}}
      \newcommand{\grobjX}[1]{\grobj_{#1}}
      \newcommand{\newgrobj}{\grobj'}
      \newcommand{\newgrobjX}[1]{\newgrobj_{#1}}
      \newcommand{\anyvectorX}[1]{\anyvector_{#1}}      
      \newcommand{\swanyvectorIXXX}[4]{(\anyvector_{#1})_{(#2,#3\vert #4)}}
      \newcommand{\EdegI}[1]{k_{#1}}
      \newcommand{\EdegIX}[2]{k_{#1,#2}}
      \newcommand{\Eleftdeg}{k_1}
      \newcommand{\EleftdegX}[1]{k_{#1}^1}
      \newcommand{\Erightdeg}{k_2}
      \newcommand{\ErightdegX}[1]{k_{#1}^2}
      Should $\context$ be $(\SvectcatX{\thefield})\SoppositeP$, then it is already clear that the underlying $\Sintegersnn$\-/graded  $\SvectcatX{\thefield}$\-/objects $\grobj$ and $\newgrobj$ of $\Galias$ respectively $\ThlfunctorOC{\themod}{(\SvectcatX{\thefield})\SoppositeP}(\Galias)$ satisfy $\newgrobjX{\Glength}=\bigotimes_{\Glayer=1}^{\themod}\grobjX{\TllX{\themod}{\Glength}{\Glayer}}$. As  $\SfunctorcatX{\Sintegersnn}{\SvectcatX{\thefield}}\SoppositeP\cong \SfunctorcatX{\Sintegersnn}{(\SvectcatX{\thefield})\SoppositeP}$ by $\Sintegersnn\cong\Sintegersnn \SoppositeP$, total vector spaces can be  assembled in a strongly monoidal way with the help of $(\coprodmakerC{\SvectcatX{\thefield}})\SoppositeP$ instead of $\coprodmakerC{(\SvectcatX{\thefield})\SoppositeP}$. 
      Using Sweedler notation reduces the number of indices  a little. For any elements $\GlengthI{1},\GlengthI{2}$ of $\Sintegersnn$ and any $\Gcounter\in\SYnumbers{2}$ a triple $(\GlengthI{1},\GlengthI{2}\vert\Gcounter)$ indicates the $\Gcounter$\-/th leg with respect to the comultiplication component in degrees $(\GlengthI{1},\GlengthI{2})$.
      For any $\Glength\in\Sintegersnn$ and any vectors $\anyvectorX{1},\ldots,\anyvectorX{\themod}$ with $\anyvectorX{\Glayer}\in \grobjX{\TllX{\themod}{\Glength}{\Glayer}}$ for each $\Glayer\in\Tcg$ then 
      \begin{IEEEeqnarray*}{rCl}
        \anyvectorX{\Glayer}\mapsto \sum_{\substack{(\EleftdegX{\Glayer},\ErightdegX{\Glayer})\in\Sintegersnn^{\Ssetmonoidalproduct 2}\\ \EleftdegX{\Glayer}+\ErightdegX{\Glayer}=\TllX{\themod}{\Glength}{\Glayer}}} \swanyvectorIXXX{\Glayer}{\EleftdegX{\Glayer}}{\ErightdegX{\Glayer}}{1}\Smonoidalproduct \swanyvectorIXXX{\Glayer}{\EleftdegX{\Glayer}}{\ErightdegX{\Glayer}}{2}.
      \end{IEEEeqnarray*}
             in $\Galias$ for each $\Glayer\in \Tcg$.  
And, in $\ThlfunctorOC{\themod}{(\SvectcatX{\thefield})\SoppositeP}(\Galias)$  then 
      \begin{IEEEeqnarray*}{rCl}
        \IEEEeqnarraymulticol{3}{l}{    \anyvectorX{1}\Smonoidalproduct\cdots\Smonoidalproduct\anyvectorX{\themod}
        }\\
        \hspace{.5em}        &\mapsto& \sum_{\substack{(\GlengthI{1},\GlengthI{2})\in\Sintegersnn^{\Ssetmonoidalproduct 2}\\ \GlengthI{1}+\GlengthI{2}=\Glength}} \left(\bigotimes_{\Glayer=1}^{\themod}\swanyvectorIXXX{\Glayer}{\TllX{\themod}{\GlengthI{1}}{\Glayer}}{\TllX{\themod}{\GlengthI{2}}{\TlayerX{\Glayer-\GlengthI{1}}}}{1}\right)\\
        &&\hspace{3em}{}\Smonoidalproduct \left(\bigotimes_{\Glayer=1}^{\themod}\swanyvectorIXXX{\TlayerX{\Glayer+\GlengthI{1}}}{\TllX{\themod}{\GlengthI{1}}{\TlayerX{\Glayer+\GlengthI{1}}}}{\TllX{\themod}{\GlengthI{2}}{\Glayer}}{2}\right).
     \end{IEEEeqnarray*}
    }
  \end{itemize}
}

  \subsection{Well-definedness}
  \label{division:the_construction-welldefinedness} The first claim about the constructions defined in Section~\ref{division:the_construction-definition} is that they produce 
new $\Sintegersnn$\-/graded monoid and module objects from old. More precisely, the objective of
  Section~\ref{division:the_construction-welldefinedness} is
to verify the fol\-lowing two lemmata.
    \begin{lemma}
      \label{result:monoid_version-welldefinedness}
      \begin{enumerate}
      \item\label{result:monoid_version-welldefinedness-object_level}     $\ThlfunctorOC{\themod}{\context}(\Galias)$ is an $\Sintegersnn$\-/graded monoid object in $\context$ for each $\Sintegersnn$\-/graded monoid object $\Galias$ in $\context$. If $\GunitX{0}$ is the $0$\-/component of the unit of $\Galias$, then $(\GunitX{0})^{\Smonoidalproduct\themod}$ is the $0$\-/component of the unit of $\ThlfunctorOC{\themod}{\context}(\Galias)$.
      \item\label{result:monoid_version-welldefinedness-morphism_level}         $\ThlfunctorOC{\themod}{\context}(\Gmorph)$ is a morphism $\Sfromto{\ThlfunctorOC{\themod}{\context}(\Gdomalias)}{\ThlfunctorOC{\themod}{\context}(\Gcodalias)}$ of $\Sintegersnn$\-/graded monoid objects in $\context$ for any $\Sintegersnn$\-/graded monoid objects $\Gdomalias,\Gcodalias$ in $\context$ and any morphism $\Sxfromto{\Gmorph}{\Gdomalias}{\Gcodalias}$ of $\Sintegersnn$\-/graded monoid objects in $\context$.
      \end{enumerate}
  \end{lemma}
    \begin{lemma}
      \label{result:module_version-welldefinedness}
      \begin{enumerate}
      \item\label{result:module_version-welldefinedness-object_level}     $\ThlfunctorOCO{\themod}{\context}{\Galias}((\GmodO{\Glayer})_{\Glayer\in  \Tcg})$ is an $\Sintegersnn$\-/graded right module object of $\ThlfunctorOC{\themod}{\context}(\Galias)$ in $\context$ 
        for any $\Sintegersnn$\-/graded monoid object $\Galias$ in $\context$ and any family $(\GmodO{\Glayer})_{\Glayer\in  \Tcg}$ of $\Sintegersnn$\-/graded right $\Galias$\-/module objects in $\context$.
      \item\label{result:module_version-welldefinedness-morphism_level}         $\ThlfunctorOCO{\themod}{\context}{\Galias}((\GmodmorphO{\Glayer})_{\Glayer\in\Tcg})$ is a morphism 
        of $\Sintegersnn$\-/graded right $\ThlfunctorOC{\themod}{\context}(\Galias)$\-/module objects in $\context$         from $\ThlfunctorOCO{\themod}{\context}{\Galias}((\GdommodO{\Glayer})_{\Glayer\in\Tcg})$ to $\ThlfunctorOCO{\themod}{\context}{\Galias}((\GcodmodO{\Glayer})_{\Glayer\in \Tcg})$ for any $\Sintegersnn$\-/graded monoid object $\Galias$ in $\context$, any families $(\GdommodO{\Glayer})_{\Glayer\in\Tcg}$ and $(\GcodmodO{\Glayer})_{\Glayer\in\Tcg}$ of  $\Sintegersnn$\-/graded right $\Galias$\-/module objects in $\context$ and any family $(\GmodmorphO{\Glayer})_{\Glayer\in\Tcg}$ where $\GmodmorphO{\Glayer}$ is a morphism $\Sfromto{\GdommodO{\Glayer}}{\GcodmodO{\Glayer}}$ of  $\Sintegersnn$\-/graded right $\Galias$\-/module objects in $\context$ for each $\Glayer\in\Tcg$.
      \end{enumerate}
  \end{lemma}  
  To a large extent, Lem\-ma~\ref{result:monoid_version-welldefinedness} is just Lem\-ma~\ref{result:module_version-welldefinedness} applied diagonally to the regular module. This fact will be exploited heavily in the proofs.
  \subsubsection{Operadic composition of permutations}
\label{division:the_construction-welldefinedness-operadic_composition_of_permutations}
Additional language for the algebraic manipulation of permutations is required in order to make the arguments.
Specifically, for any $\Gnumber\in\Sintegersnn$ and any elements $\GlengthI{1}$, $\ldots$, $\GlengthI{\Gnumber}$ of $\Sintegersnn$ the composition
  \begin{IEEEeqnarray*}{rCl}    \Sfromto{\Ssymgrp{\Gnumber}\Ssetmonoidalproduct\Ssymgrp{\GlengthI{1}}\Ssetmonoidalproduct\cdots\Ssetmonoidalproduct\Ssymgrp{\GlengthI{\Gnumber}}}{\Ssymgrp{\GlengthI{1}+\cdots+\GlengthI{\Gnumber}}}
  \end{IEEEeqnarray*}
  in the associative operad will be employed. However, it will be enough to refer to this composition in the special case where the last $\Gnumber$ arguments are identities. 
  \begin{notation}
    \label{definition:counting-functions}
    For any  $\Gnumber\in\Sintegersnn$, any $\Glength\in\Sintegersnn^{\Ssetmonoidalproduct\Gnumber}$, any $\Gcounter\in\{0,\ldots,\Gnumber\}$, any $\Gpos\in\SYnumbers{\GlengthI{1}+\cdots+\GlengthI{\Gnumber}}$ and any $\Gperm\in\Ssymgrp{\Gnumber}$ let
    \begin{enumerate}
    \item $\Glength\Scomposition \Gperminv\Seqpd(\GlengthI{\GperminvX{1}},\cdots,\GlengthI{\GperminvX{\Gnumber}})$.
    \item 
      $\TsummerOX{\Glength}{\Gcounter}\Seqpd \sum_{\Gcounteralt=1}^{\Gcounter}\GlengthI{\Gcounteralt}$ .
    \item $\TblockOX{\Glength}{\Gpos}\Seqpd \min\{\Gcounteralt\in\SYnumbers{\Gnumber}\Ssetbuilder \Gpos\leq \TsummerOX{\Glength}{\Gcounteralt}\}$. 
    \item $\TplaceOX{\Glength}{\Gpos}\Seqpd \Gpos-\TsummerOX{\Glength}{\TblockOX{\Glength}{\Gpos}-1}$. 
    \item $\SpermblockingXX{\Glength}{\Gperm}{\Gpos}\Seqpd \TsummerOX{\Glength\Scomposition \Gperminv }{\GpermX{\TblockOX{\Glength}{\Gpos}}-1}+\TplaceOX{\Glength}{\Gpos}$.
  \begin{IEEEeqnarray*}{rCl}
  \end{IEEEeqnarray*}
    \end{enumerate}
  \end{notation}
With these abbreviations, for any $\Gnumber\in\Sintegersnn$, any $\Glength\in\Sintegersnn^{\Ssetmonoidalproduct \Gnumber}$ and any $\Gperm\in\Ssymgrp{\Gnumber}$ the permutation $\SpermblockingX{(\GlengthI{1},\ldots,\GlengthI{\Gnumber})}{\Gperm}$  is exactly the operadic composition of $\Gperm$ with $(\SidentityO{\GlengthI{1}},\ldots, \SidentityO{\GlengthI{\Gnumber}})$.
      \begin{IEEEeqnarray*}{rCl}
      \begin{tikzpicture}[baseline=1.*0.9cm -\MathAxis]
        \def\dx{0.9cm}
        \def\dy{0.9cm}
        \draw ({0.*\dx},{.*\dy})  -- ({3.*\dx},{2.*\dy});
        \draw ({1.*\dx},{.*\dy})  -- ({0.*\dx},{2.*\dy});
        \draw ({2.*\dx},{.*\dy})  -- ({2.*\dx},{2.*\dy});
        \draw ({3.*\dx},{.*\dy})  -- ({1.*\dx},{2.*\dy});
        \node[anchor=center, align=center] at ({1.5*\dx},{-.75*\dy}) {$\Gperm$};
      \end{tikzpicture}
      &\hspace{1em}\mapsto\hspace{1em}&
      \begin{tikzpicture}[baseline=1.*0.9cm -\MathAxis]
        \def\dx{0.9cm}
        \def\dy{0.9cm}
        \draw ({0.*\dx},{.*\dy})  -- ({6.*\dx},{2*\dy});
        \draw ({1.*\dx},{.*\dy})  -- ({7.*\dx},{2*\dy});
        \draw ({2.*\dx},{.*\dy})  -- ({0.*\dx},{2*\dy});
        \draw ({3.*\dx},{.*\dy})  -- ({4.*\dx},{2*\dy});
        \draw ({4.*\dx},{.*\dy})  -- ({5.*\dx},{2*\dy});
        \draw ({5.*\dx},{.*\dy})  -- ({1.*\dx},{2*\dy});
        \draw ({6.*\dx},{.*\dy})  -- ({2.*\dx},{2*\dy});
        \draw ({7.*\dx},{.*\dy})  -- ({3.*\dx},{2*\dy});
        \draw[dotted] ({1.5*\dx},{-.25*\dy})  -- ({1.5*\dx},{.25*\dy});
        \draw[dotted] ({2.5*\dx},{-.25*\dy})  -- ({2.5*\dx},{.25*\dy});
        \draw[dotted] ({4.5*\dx},{-.25*\dy})  -- ({4.5*\dx},{.25*\dy});
        \draw[dotted] ({.5*\dx},{1.75*\dy})  -- ({.5*\dx},{2.25*\dy});
        \draw[dotted] ({3.5*\dx},{1.75*\dy})  -- ({3.5*\dx},{2.25*\dy});
        \draw[dotted] ({5.5*\dx},{1.75*\dy})  -- ({5.5*\dx},{2.25*\dy});
        \node[anchor=center, align=center] at ({3.5*\dx},{-.75*\dy}) {$\SpermblockingX{(2,1,2,3)}{\Gperm}$};
      \end{tikzpicture}
    \end{IEEEeqnarray*}
    The operation $\Spermblocking{}$ behaves favorably with respect to the monoidal category operations of the symmetric groupoid.
    \begin{remark}
      \label{result:main-lemma-operad-helper-functions-restricted-homomorphism}
      For any $\Gnumber\in\Sintegersnn$ and $\Glength\in\Sintegersnn^{\Ssetmonoidalproduct \Gnumber}$ and  elements $\Gperm$, $\Gpermalt$ of $\Ssymgrp{\Gnumber}$
      \begin{enumerate}
      \item $\SpermblockingX{\Glength}{\Gpermalt\Scomposition\Gperm}=\SpermblockingX{\Glength\Scomposition\Gperminv}{\Gpermalt}\Scomposition\SpermblockingX{\Glength}{\Gperm}$.
      \item $\SpermblockingX{\Glength}{\SidentityO{\Gnumber}}=\SidentityO{\TsummerOX{\Glength}{\Gnumber}}$.
      \end{enumerate}
    \end{remark}

  \begin{remark}
    \label{result:main-lemma-operad-helper-functions-properties}
    \newcommand{\leftnumber}{\Gnumber_1}
    \newcommand{\rightnumber}{\Gnumber_2}
    \newcommand{\leftlengths}{\Glength^1}
    \newcommand{\leftlengthsX}[1]{\leftlengths_{#1}}
    \newcommand{\rightlengths}{\Glength^2}
    \newcommand{\rightlengthsX}[1]{\rightlengths_{#1}}
    \newcommand{\prodlengths}{\leftlengths\concatenationX\rightlengths}
    \newcommand{\prodnumber}{\leftnumber+\rightnumber}
    \newcommand{\leftperm}{\GpermI{1}}
    \newcommand{\rightperm}{\GpermI{2}}
    For any elements $\leftnumber$, $\rightnumber$ of $\Sintegersnn$ and any $\leftlengths\in \Sintegersnn^{\Ssetmonoidalproduct\leftnumber}$ and $\rightlengths\in \Sintegersnn^{\Ssetmonoidalproduct\rightnumber}$, if $\prodlengths$ is the concatenation $(\leftlengthsX{1},\ldots,\leftlengthsX{\leftnumber},\rightlengthsX{1},\ldots,\rightlengthsX{\rightnumber})$, then the following are true for any $\Gcounter\in \SYnumbers{\prodnumber}$, any  $\Gpos\in \SYnumbers{\TsummerOX{\prodlengths}{\prodnumber}}$, any $\leftperm\in\Ssymgrp{\leftnumber}$ and any $\rightperm\in\Ssymgrp{\rightnumber}$. 
    \begin{enumerate}
    \item\label{result:main-lemma-operad-helper-functions-properties-1}  $\TsummerOX{\prodlengths}{\Gcounter}$ is $\TsummerOX{\leftlengths}{\Gcounter}$ if $\Gcounter\leq \leftnumber$ and $\TsummerOX{\leftlengths}{\leftnumber}+\TsummerOX{\rightlengths}{\Gcounter-\leftnumber}$ otherwise.
    \item\label{result:main-lemma-operad-helper-functions-properties-2} $\TblockOX{\prodlengths}{\Gpos}$ is  $\TblockOX{\leftlengths}{\Gpos}$ if $\Gpos\leq \TsummerOX{\leftlengths}{\leftnumber}$ and  $\leftnumber+\TblockOX{\rightlengths}{\Gpos-\TsummerOX{\leftlengths}{\leftnumber}}$ otherwise.
    \item\label{result:main-lemma-operad-helper-functions-properties-3} $\TplaceOX{\prodlengths}{\Gpos}$ is $\TplaceOX{\leftlengths}{\Gpos}$ if $\Gpos\leq \TsummerOX{\leftlengths}{\leftnumber}$ and  $\TplaceOX{\rightlengths}{\Gpos- \TsummerOX{\leftlengths}{\leftnumber}}$ otherwise.
    \item\label{result:main-lemma-operad-helper-functions-properties-4}      $\SpermblockingX{\prodlengths}{\leftperm\Smonoidalproduct\rightperm}=\SpermblockingX{\leftlengths}{\leftperm}\Smonoidalproduct \SpermblockingX{\rightlengths}{\rightperm}$.
    \end{enumerate}
  \end{remark}
If all inputs to the operadic composition have the same arity, the formula for $\Spermblocking{}$ simplifies significantly.
  \begin{remark}
    \label{result:main-lemma-operad-helper-functions-constant-lengths}
    \newcommand{\anynumber}{d}
    For any $\anynumber\in\Sintegersnn$, if $(\anynumber,\ldots,\anynumber)$ has $\themod$ entries, then the following are true for any $\Gslice\in\{0,\ldots,\themod\}$, any $\Gpos\in \SYnumbers{\anynumber\themod}$ and any $\Gperm\in\Ssymgrp{\themod}$.
    \begin{enumerate}
    \item\label{result:main-lemma-operad-helper-functions-constant-lengths-1} $\TsummerOX{(\anynumber,\ldots,\anynumber)}{\Gslice}=\Gslice\anynumber$.
    \item\label{result:main-lemma-operad-helper-functions-constant-lengths-2} $\TblockOX{(\anynumber,\ldots,\anynumber)}{\Gpos}=\TsliceOX{\Gpos}{\anynumber}$.
    \item\label{result:main-lemma-operad-helper-functions-constant-lengths-3} $\TplaceOX{(\anynumber,\ldots,\anynumber)}{\Gpos}=\TlayerOX{\Gpos}{\anynumber}$.
    \item\label{result:main-lemma-operad-helper-functions-constant-lengths-4} $\SpermblockingXX{(\anynumber,\ldots,\anynumber)}{\Gperm}{\Gpos} = 
      (\GpermX{\TsliceOX{\Gpos}{\anynumber}}-1)\anynumber+\TlayerOX{\Gpos}{\anynumber}$.
    \end{enumerate}
  \end{remark}  
    By the way, the counting functions $\Tsummer$, $\Tblock$ and $\Tplace$ also help with expressing the values of a block sum of permutations.
    \begin{remark}
      \label{result:monoidal_product_of_permutations}
 For any $\Gnumber\in\Sintegersnn$, any $\Glength\in\Sintegersnn^{\Ssetmonoidalproduct\Gnumber}$ and any permutations $\GpermI{1},\ldots,\GpermI{\Gnumber}$  with $\GpermI{\Gcounter}\in \Ssymgrp{\GlengthI{\Gcounter}}$ for any $\Gcounter\in\SYnumbers{\Glength}$, if $\Gpos\in\SYnumbers{\TsummerOX{\Glength}{\Gnumber}}$, then 
  \begin{IEEEeqnarray*}{rCl}
    (\GpermI{1}\Smonoidalproduct\cdots\Smonoidalproduct\GpermI{\Gnumber})(\Gpos)=\TsummerOX{\Glength}{\TblockOX{\Glength}{\Gpos}-1}+\GpermIX{\TblockOX{\Glength}{\Gpos}}{\TplaceOX{\Glength}{\Gpos}}.
  \end{IEEEeqnarray*}
  \end{remark}

  \subsubsection{Shuffle properties}
  \label{division:the_construction-welldefinedness-shuffle_properties}
With respect to  $\Spermblocking{}$ the shuffles satisfy three well\-/known properties. Since these are at the heart of the well\-/definedness of $\ThlfunctorOC{\themod}{\context}$ full proofs are provided.
    \begin{lemma}
      \label{result:main-lemma-shuffle-identities}
      \newcommand{\anynumber}{d}
      \begin{enumerate}
      \item\label{result:main-lemma-shuffle-identities-1} If $(1,\ldots,1)$ and $(2,\ldots,2)$ each have $\themod$ entries, then 
        \begin{IEEEeqnarray*}{rCl}
          \IEEEeqnarraymulticol{3}{l}{
            \SpermblockingX{(2,\ldots,2,1, \ldots,1)}{\Punshuffle{2}{\themod}}       \Scomposition (\Punshuffle{2}{\themod}\Smonoidalproduct \SidentityO{\themod})
          }\\
          \hspace{4em}&=&\Punshuffle{3}{\themod}=\SpermblockingX{(1,\ldots,1,2, \ldots,2)}{\Punshuffle{2}{\themod}}       \Scomposition ( \SidentityO{\themod}\Smonoidalproduct\Punshuffle{2}{\themod}).
        \end{IEEEeqnarray*}
        \begin{IEEEeqnarray*}{rCl}
          \begin{tikzpicture}[baseline=1.5*0.6cm -\MathAxis]
            \def\dx{0.6cm}
            \def\dy{0.6cm}
            \draw ({0.*\dx},{.*\dy})  -- ({0.*\dx},{1.5*\dy}) -- ({0.*\dx},{3.*\dy});
            \draw ({1.*\dx},{.*\dy})  -- ({2.*\dx},{1.5*\dy}) -- ({3.*\dx},{3.*\dy});
            \draw ({2.*\dx},{.*\dy})  -- ({1.*\dx},{1.5*\dy}) -- ({1.*\dx},{3.*\dy});
            \draw ({3.*\dx},{.*\dy})  -- ({3.*\dx},{1.5*\dy}) -- ({4.*\dx},{3.*\dy});
            \draw ({4.*\dx},{.*\dy})  -- ({4.*\dx},{1.5*\dy}) -- ({2.*\dx},{3.*\dy});
            \draw ({5.*\dx},{.*\dy})  -- ({5.*\dx},{1.5*\dy}) -- ({5.*\dx},{3.*\dy});
          \end{tikzpicture}
          =
          \begin{tikzpicture}[baseline=.75*0.6cm -\MathAxis]
            \def\dx{0.6cm}
            \def\dy{0.6cm}
            \draw ({0.*\dx},{.*\dy})  -- ({0.*\dx},{1.5*\dy});
            \draw ({1.*\dx},{.*\dy})  -- ({3.*\dx},{1.5*\dy});
            \draw ({2.*\dx},{.*\dy})  -- ({1.*\dx},{1.5*\dy});
            \draw ({3.*\dx},{.*\dy})  -- ({4.*\dx},{1.5*\dy});
            \draw ({4.*\dx},{.*\dy})  -- ({2.*\dx},{1.5*\dy});
            \draw ({5.*\dx},{.*\dy})  -- ({5.*\dx},{1.5*\dy});
            \node[anchor=center, align=center] at ({2.5*\dx},{-.5*\dy}) {$\themod=2$};
          \end{tikzpicture}
          =
          \begin{tikzpicture}[baseline=1.5*0.6cm -\MathAxis]
            \def\dx{0.6cm}
            \def\dy{0.6cm}
            \draw ({0.*\dx},{.*\dy})  -- ({0.*\dx},{1.5*\dy}) -- ({0.*\dx},{3.*\dy});
            \draw ({1.*\dx},{.*\dy})  -- ({1.*\dx},{1.5*\dy}) -- ({3.*\dx},{3.*\dy});
            \draw ({2.*\dx},{.*\dy})  -- ({2.*\dx},{1.5*\dy}) -- ({1.*\dx},{3.*\dy});
            \draw ({3.*\dx},{.*\dy})  -- ({4.*\dx},{1.5*\dy}) -- ({4.*\dx},{3.*\dy});
            \draw ({4.*\dx},{.*\dy})  -- ({3.*\dx},{1.5*\dy}) -- ({2.*\dx},{3.*\dy});
            \draw ({5.*\dx},{.*\dy})  -- ({5.*\dx},{1.5*\dy}) -- ({5.*\dx},{3.*\dy});
          \end{tikzpicture}
        \end{IEEEeqnarray*}
      \item\label{result:main-lemma-shuffle-identities-2}       For any  $\anynumber\in\Sintegersnn$ and any $\Gperm\in\Ssymgrp{\themod}$, if $(\anynumber,\ldots,\anynumber)$ has $\themod$ entries, then 
      \begin{IEEEeqnarray*}{rCl}
\SpermblockingX{(\anynumber,\ldots,\anynumber)}{\Gperm}        \Scomposition\Punshuffle{\anynumber}{\themod} = \Punshuffle{\anynumber}{\themod}\Scomposition\Gperm^{\Smonoidalproduct \anynumber}.
\end{IEEEeqnarray*}
\item \label{result:main-lemma-shuffle-identities-3} If $(0,\ldots,0)$ and $(1,\ldots,1)$ each have $\themod$ entries, then
  \begin{IEEEeqnarray*}{rCl}
    \SpermblockingX{(0,\ldots,0,1,\ldots,1)}{\Punshuffle{2}{\themod}}=\SidentityO{\themod}=\SpermblockingX{(1,\ldots,1,0,\ldots,0)}{\Punshuffle{2}{\themod}}.
  \end{IEEEeqnarray*}
      \end{enumerate}
    \end{lemma}
    \begin{proof}
            \newcommand{\anynumber}{d}
      \newcommand{\aliasnumber}{x}
      \newcommand{\aliasnumberalt}{y}      
      \begin{enumerate}[wide]
      \item The two identities are proved separately. Let $\Gpos\in \SYnumbers{3\themod}$ and  $\Gslice\Seqpd\TsliceX{\Gpos} $ and $\Glayer\Seqpd \TlayerX{\Gpos}$.
        \par 
        \emph{Part~1: First identity.} If $\aliasnumber\Seqpd (\Punshuffle{2}{\themod}\Smonoidalproduct \SidentityO{\themod})(\Gpos)$, then the assertion that $\SpermblockingXX{(2,\ldots,2,1, \ldots,1)}{\Punshuffle{2}{\themod}}{\aliasnumber}$ is $\PunshuffleX{3}{\themod}{\Gpos}$ can be proved by distinguishing the following two cases.
        \par
        \emph{Case~1.1:} If $\Gslice\leq 2$, then $\Gpos\leq 2\themod$ and thus $\aliasnumber=\Punshuffle{2}{\themod}(\Gpos)=(\Glayer-1)2+\Gslice$ since $\Gpos=(\Gslice-1)\themod+\Glayer$. Applying Re\-marks~\ref{result:main-lemma-operad-helper-functions-properties} and \ref{result:main-lemma-operad-helper-functions-constant-lengths}        shows $\TsummerOX{(2,\ldots,2,1,\ldots,1)}{\themod}=\TsummerOX{(2,\ldots,2)}{\themod}=2\themod$.
Hence, by the same remarks the fact that  $\aliasnumber\leq 2\themod$ implies 
$\TblockOX{(2,\ldots,2,1,\ldots,1)}{\aliasnumber}=\TsliceOX{(\Glayer-1)2+\Gslice}{2}=\Glayer$ and $\TplaceOX{(2,\ldots,2,1,\ldots,1)}{\aliasnumber}=\TlayerOX{(\Glayer-1)2+\Gslice}{2}=\Gslice$ by $\Gslice\in\SYnumbers{2}$. Thus, in particular, $\PunshuffleX{2}{\themod}{\TblockOX{(2,\ldots,2,1,\ldots,1)}{\aliasnumber}}=(\Glayer-1)2+1$ by $\Glayer=(1-1)\themod+\Glayer$ and $\Glayer\in\Tcg$. Because $(2,\ldots,2,1,\ldots,1)\Scomposition \Punshuffle{2}{\themod}\SinverseP=(2,1,2,1,\ldots,2,1)$ it follows
\begin{IEEEeqnarray*}{rCl}
  \IEEEeqnarraymulticol{3}{l}{
    \SpermblockingXX{(2,\ldots,2,1, \ldots,1)}{\Punshuffle{2}{\themod}}{\aliasnumber}
  }\\
  \hspace{1em}&=&\TsummerOX{(2,1,\ldots,2,1)}{\PunshuffleX{2}{\themod}{\TblockOX{(2,\ldots,2,1,\ldots,1)}{\aliasnumber}}-1}+\TplaceOX{(2,\ldots,2,1,\ldots,1)}{\aliasnumber}\\
  &=&\TsummerOX{(2,1,\ldots,2,1)}{(\Glayer-1)2}+\Gslice\\
  &=&(\Glayer-1)3+\Gslice.
\end{IEEEeqnarray*}
Since $\PunshuffleX{3}{\themod}{\Gpos}=(\Glayer-1)3+\Gslice$, this proves the first identity in this case.
        \par
        \emph{Case~1.2:} If $\Gslice=3$ instead, then $2\themod<\Gpos$ and thus $\aliasnumber=\Gpos=2\themod+\Glayer$. Using  Re\-marks~\ref{result:main-lemma-operad-helper-functions-properties} and \ref{result:main-lemma-operad-helper-functions-constant-lengths} one infers $\TblockOX{(2,\ldots,2,1,\ldots,1)}{\aliasnumber}=\themod+\TsliceOX{\Glayer}{1}=\themod+\Glayer=(2-1)\themod+\Glayer$ and $\TplaceOX{(2,\ldots,2,1,\ldots,1)}{\aliasnumber}=\TlayerOX{\Glayer}{1}=1$. Therefore, $\PunshuffleX{2}{\themod}{\TblockOX{(2,\ldots,2,1,\ldots,1)}{\aliasnumber}}=(\Glayer-1)2+2$ and thus
        \begin{IEEEeqnarray*}{rCl}
    \SpermblockingXX{(2,\ldots,2,1, \ldots,1)}{\Punshuffle{2}{\themod}}{\aliasnumber}
  &=&\TsummerOX{(2,1,\ldots,2,1)}{(\Glayer-1)2+1}+1\\
  &=&(\Glayer -1)3+2+1.
\end{IEEEeqnarray*}
The fact that this number is exactly $\PunshuffleX{3}{\themod}{\Gpos}=(\Glayer-1)3+\Gslice$ hence verifies the first identity.
        \par
        \emph{Second identity.} Similarly, if  $\aliasnumberalt\Seqpd(\SidentityO{\themod}\Smonoidalproduct\Punshuffle{2}{\themod})(\Gpos)$, then $\PunshuffleX{3}{\themod}{\Gpos}$ and $\SpermblockingXX{(1,\ldots,1,2, \ldots,2)}{\Punshuffle{2}{\themod}}{\aliasnumberalt}$ are equal  by the ensuing case analysis.
        \par
        \emph{Case~2.1:} If $\Gslice=1$ or, equivalently, $\Gpos\leq \themod$, then $\aliasnumberalt=\Gpos=\Glayer$. Hence, $\TblockOX{(1,\ldots,1,2,\ldots,2)}{\aliasnumberalt}=\TsliceOX{\Glayer}{1}=\Glayer=(1-1)\themod+\Glayer$ and $\TplaceOX{(1,\ldots,1,2,\ldots,2)}{\aliasnumberalt}=\TlayerOX{\Glayer}{1}=1$ and in particular $\PunshuffleX{2}{\themod}{\TblockOX{(1,\ldots,1,2,\ldots,2)}{\aliasnumberalt}}=(\Glayer-1)2+1$. Since, moreover, $(1,\ldots,1,2,\ldots,2)\Scomposition \Punshuffle{2}{\themod}\SinverseP=(1,2,1,2,\ldots,1,2)$ then
        \begin{IEEEeqnarray*}{rCl}
          \IEEEeqnarraymulticol{3}{l}{
\SpermblockingXX{(1,\ldots,1,2, \ldots,2)}{\Punshuffle{2}{\themod}}{\aliasnumberalt}            
          }\\
          \hspace{1em}&=&\TsummerOX{(1,2,\ldots,1,2)}{\PunshuffleX{2}{\themod}{\TblockOX{(1,\ldots,1,2,\ldots,2)}{\aliasnumberalt}}-1}+\TplaceOX{(1,\ldots,1,2,\ldots,2)}{\aliasnumberalt}\\
          &=&\TsummerOX{(1,2,\ldots,1,2)}{(\Glayer-1)2}+1\\
            &=&(\Glayer-1)3+1,
          \end{IEEEeqnarray*}
          which is $\PunshuffleX{3}{\themod}{\Gpos}$.
        \par
        \emph{Case~2.2:} If, alternatively, $2\leq \Gslice$, which is to say $\themod<\Gpos$, then $\Gpos-\themod=((\Gslice-1)-1)\themod+\Glayer$ and thus         $\aliasnumberalt=\themod+\PunshuffleX{2}{\themod}{\Gpos-\themod}=\themod+(\Glayer-1)2+(\Gslice-1)$. In consequence, the assumption that $\Gslice-1\in \SYnumbers{2}$ implies $\TblockOX{(1,\ldots,1,2,\ldots,2)}{\aliasnumberalt}=\themod+\TsliceOX{\aliasnumberalt-\themod}{2}=\themod+\TsliceOX{(\Glayer-1)2+\Gslice-1}{2}=\themod+\Glayer=(2-1)\themod+\Glayer$ and $\TplaceOX{(1,\ldots,1,2,\ldots,2)}{\aliasnumberalt}=\TlayerOX{\aliasnumberalt-\themod}{2}=\TlayerOX{(\Glayer-1)2+\Gslice-1}{2}=\Gslice-1$. Thus, $\PunshuffleX{2}{\themod}{\TblockOX{(1,\ldots,1,2,\ldots,2)}{\aliasnumberalt}}=(\Glayer-1)2+2$ and hence
        \begin{IEEEeqnarray*}{rCl}
          \SpermblockingXX{(1,\ldots,1,2, \ldots,2)}{\Punshuffle{2}{\themod}}{\aliasnumberalt}&=&\TsummerOX{(1,2,\ldots,1,2)}{(\Glayer-1)2+1}+(\Gslice-1)\\
            &=&(\Glayer-1)3+1+(\Gslice-1).
        \end{IEEEeqnarray*}
        This proves the second identity and thus concludes the proof of \ref{result:main-lemma-shuffle-identities-1}.
      \item For any $\Gpos\in\SYnumbers{\anynumber\themod}$ both $\SpermblockingXX{(\anynumber,\ldots,\anynumber)}{\Gperm}{\PunshuffleX{\anynumber}{\themod}{\Gpos}}$ and $\PunshuffleX{\anynumber}{\themod}{\Gperm^{\Smonoidalproduct \anynumber}(\Gpos)}$ are $(\GpermX{\TlayerX{\Gpos}}-1)\anynumber+\TsliceX{\Gpos}$, as shown hereafter.
        \par
        \emph{Left\-/hand side.} 
For any $\Gpos\in\SYnumbers{\anynumber\themod}$, if $\Gslice\Seqpd\TsliceX{\Gpos}$ and  $\Glayer\Seqpd \TlayerX{\Gpos}$, then by the definition of $\Punshuffle{\anynumber}{\themod}$ and Re\-mark~\ref{result:main-lemma-operad-helper-functions-constant-lengths} 
        \begin{IEEEeqnarray*}{rCl}
          \SpermblockingXX{(\anynumber,\ldots,\anynumber)}{\Gperm}{\PunshuffleX{\anynumber}{\themod}{\Gpos}}&=&\SpermblockingXX{(\anynumber,\ldots,\anynumber)}{\Gperm}{(\Glayer-1)\anynumber+\Gslice}\\
          &=&(\GpermX{\Glayer}-1)\anynumber+\Gslice
        \end{IEEEeqnarray*}
        because $\TsliceOX{(\Glayer-1)\anynumber+\Gslice}{\anynumber}=\Glayer$ and $\TlayerOX{(\Glayer-1)\anynumber+\Gslice}{\anynumber}=\Gslice$. This proves the  claim in the case of the left\-/hand side of the asserted identity.
        \par
        \emph{Right\-/hand side.} If $(\themod,\ldots,\themod)$ has $\anynumber$ entries, then  for any $\Gpos\in\SYnumbers{\anynumber\themod}$
        \begin{IEEEeqnarray*}{rCl}
          \Gperm^{\Smonoidalproduct \anynumber}(\Gpos)&=&\TsummerOX{(\themod,\ldots,\themod)}{\TblockOX{(\themod,\ldots,\themod)}{\Gpos}-1}+\GpermX{\TplaceOX{(\themod,\ldots,\themod)}{\Gpos}}\\
          &=&(\TsliceOX{\Gpos}{\themod}-1)\themod+\GpermX{\TlayerOX{\Gpos}{\themod}}.
        \end{IEEEeqnarray*}
        Therefore, if $\Gslice\Seqpd \TsliceX{\Gpos}$ and $\Glayer\Seqpd \TlayerX{\Gpos}$, then by the definition of $\Punshuffle{\anynumber}{\themod}$
        \begin{IEEEeqnarray*}{rCl}
          \PunshuffleX{\anynumber}{\themod}{\Gperm^{\Smonoidalproduct \anynumber}(\Gpos)}&=&\PunshuffleX{\anynumber}{\themod}{(\Gslice-1)\themod+\GpermX{\Glayer}}\\
          &=&(\GpermX{\Glayer}-1)\anynumber+\Gslice.
        \end{IEEEeqnarray*}
        In conclusion, \ref{result:main-lemma-shuffle-identities-2} is true as well.
      \item 
        The ensuing argument proves  $\SpermblockingXX{(0,\ldots,0,1,\ldots,1)}{\Punshuffle{2}{\themod}}{\Glayer}=\Glayer$ for any $\Glayer\in\SYnumbers{\themod}$. For any $\Gpos\in\SYnumbers{2\themod}$  Remarks~\ref{result:main-lemma-operad-helper-functions-properties} and \ref{result:main-lemma-operad-helper-functions-constant-lengths} show $\TsummerOX{(0,\ldots,0,1,\ldots,1)}{\Gpos}=\TsummerOX{(0,\ldots,0)}{\themod}+\TsummerOX{(1,\ldots,1)}{\Gpos-\themod}=\Gpos-\themod$ since $\TsummerOX{(0,\ldots,0)}{\themod}=0$. Hence, by the same remarks, $\TblockOX{(0,\ldots,0,1,\ldots,1)}{\Glayer}=\themod+\TblockOX{(1,\ldots,1)}{\Glayer-\TsummerOX{(0,\ldots,0)}{\themod}}=\themod+\TsliceOX{\Glayer}{1}=\themod+\Glayer$ and $\TplaceOX{(0,\ldots,0,1,\ldots,1)}{\Glayer}=\TplaceOX{(1,\ldots,1)}{\Glayer-\TsummerOX{(0,\ldots,0)}{\themod}}=\TlayerOX{\Glayer}{1}=1$. Moreover,  $\PunshuffleX{2}{\themod}{\themod+\Glayer}=(\Glayer-1)2+2$. Hence, it follows from  $(0,\ldots,0,1,\ldots,1)\Scomposition\Punshuffle{2}{\themod}\SinverseP=(0,1,0,1,\ldots,0,1)$ that
        \begin{IEEEeqnarray*}{rCl}
          \IEEEeqnarraymulticol{3}{l}{ \SpermblockingXX{(0,\ldots,0,1,\ldots,1)}{\Punshuffle{2}{\themod}}{\Glayer}
          }\\
          \hspace{1em}&=&\textstyle\TsummerOX{(0,\ldots,0,1,\ldots,1)\Scomposition \Punshuffle{2}{\themod}\SinverseP}{\PunshuffleX{2}{\themod}{\TblockOX{(0,\ldots,0,1,\ldots,1)}{\Glayer}}-1}+\TplaceOX{(0,\ldots,0,1,\ldots,1)}{\Glayer}\\
          &=&\TsummerOX{(0,1,0,1,\ldots,0,1)}{(\Glayer-1)2+1}+1\\
          &=&\Glayer.
        \end{IEEEeqnarray*}
        The proof that also $\SpermblockingXX{(1,\ldots,1,0,\ldots,0)}{\Punshuffle{2}{\themod}}{\Glayer}=\Glayer$  is similar.
        \qedhere
      \end{enumerate}
    \end{proof}
  \par
  With the help of Lem\-ma~\ref{result:main-lemma-shuffle-identities} one can prove certain properties of the permutations from Notation~\ref{definition:twisted_shuffle}. 
  {
    \newcommand{\leftlength}{\GlengthI{1}}
    \newcommand{\midlength}{\GlengthI{2}}
    \begin{lemma}
      \label{result:main-lemma-helper-permutation-identities}
      Let each of $(0,\ldots,0)$, $(1,\ldots,1)$ and $(2,\ldots,2)$ have $\themod$ entries.
    \begin{enumerate}
    \item\label{result:main-lemma-helper-permutation-identities-1} For any elements $\leftlength,\midlength$ of $\Sintegers$
      \begin{IEEEeqnarray*}{rCl}
        \IEEEeqnarraymulticol{3}{l}{ \SpermblockingX{(2,\ldots,2,1\ldots,1)}{\Twrperm{\themod}{\leftlength+\midlength}}\Scomposition (\Twrperm{\themod}{\leftlength}\Smonoidalproduct\SidentityO{\themod})
}\\
\hspace{7em}        &=&\SpermblockingX{(1,\ldots,1,2,\ldots,2)}{\Twrperm{\themod}{\leftlength}}\Scomposition (\SidentityO{\themod}\Smonoidalproduct \Twrperm{\themod}{\midlength}).
      \end{IEEEeqnarray*}
    \item\label{result:main-lemma-helper-permutation-identities-2} For any $\Glength\in\Sintegers$
      \begin{IEEEeqnarray*}{rCl}
        \SpermblockingX{(0,\ldots,0,1,\ldots,1)}{\Twrperm{\themod}{0}}=\SidentityO{\themod}=\SpermblockingX{(1,\ldots,1,0,\ldots,0)}{\Twrperm{\themod}{\Glength}}.
      \end{IEEEeqnarray*}
    \end{enumerate}
  \end{lemma}
  \begin{proof}
    \begin{enumerate}[wide]
    \item Since $(2,\ldots,2,1,\ldots,1)\Scomposition (\SidentityO{\themod}\Smonoidalproduct\Pcycle{\themod}{\leftlength+\midlength})\SinverseP$ is equal to $(2,\ldots,2,1,\ldots,1)$ Lem\-ma~\ref{result:main-lemma-operad-helper-functions-restricted-homomorphism} can be applied to infer
\begin{IEEEeqnarray*}{rCl}
  \IEEEeqnarraymulticol{3}{l}{
    \SpermblockingX{(2,\ldots,2,1,\ldots,1)}{\Twrperm{\themod}{\leftlength+\midlength}}
  }\\
  \hspace{2em} &=&\SpermblockingX{(2,\ldots,2,1,\ldots,1)}{\Punshuffle{2}{\themod}}\Scomposition\SpermblockingX{(2,\ldots,2,1,\ldots,1)}{\SidentityO{\themod}\Smonoidalproduct \Pcycle{\themod}{\leftlength+\midlength}}\\
  &=&\SpermblockingX{(2,\ldots,2,1,\ldots,1)}{\Punshuffle{2}{\themod}}\Scomposition(\SpermblockingX{(2,\ldots,2)}{\SidentityO{\themod}}\Smonoidalproduct \SpermblockingX{(1,\ldots,1)}{\Pcycle{\themod}{\leftlength+\midlength}})\\
  &=&\SpermblockingX{(2,\ldots,2,1,\ldots,1)}{\Punshuffle{2}{\themod}}\Scomposition(\SidentityO{\themod}\Smonoidalproduct\SidentityO{\themod}\Smonoidalproduct \Pcycle{\themod}{\leftlength+\midlength}),
\end{IEEEeqnarray*}
where the second step is justified by Lem\-ma~\hyperref[result:main-lemma-operad-helper-functions-properties-4]{\ref*{result:main-lemma-operad-helper-functions-properties}~\ref*{result:main-lemma-operad-helper-functions-properties-4}} and the last one by the fact that
$\SpermblockingX{(2,\ldots,2)}{\SidentityO{\themod}}=\SidentityO{2\themod}=\SidentityO{\themod}\Smonoidalproduct\SidentityO{\themod}$.
In consequence, the definition of $\Twrperm{\themod}{\leftlength}$ implies that, on the one hand, 
\begin{IEEEeqnarray*}{rCl}
  \IEEEeqnarraymulticol{3}{l}{
    \SpermblockingX{(2,\ldots,2,1,\ldots,1)}{\Twrperm{\themod}{\leftlength+\midlength}}\Scomposition (\Twrperm{\themod}{\leftlength}\Smonoidalproduct\SidentityO{\themod})
  }\\
  \hspace{1em}&=&\SpermblockingX{(2,\ldots,2,1,\ldots,1)}{\Punshuffle{2}{\themod}}\Scomposition(\Punshuffle{2}{\themod}\Smonoidalproduct \SidentityO{\themod})  
  \Scomposition (\SidentityO{\themod}\Smonoidalproduct \Pcycle{\themod}{\leftlength}\Smonoidalproduct \Pcycle{\themod}{\leftlength+\midlength}).\IEEEyesnumber\IEEEeqnarraynumspace\label{eq:main-lemma-helper-permutation-identities-1}
\end{IEEEeqnarray*}
\par 
On the other hand, since also $(1,\ldots,1,2,\ldots,2)$ is invariant under $\SidentityO{\themod}\Smonoidalproduct\Pcycle{\themod}{\leftlength}$ a second application of Lem\-mata~\ref{result:main-lemma-operad-helper-functions-restricted-homomorphism} and \hyperref[result:main-lemma-operad-helper-functions-properties-4]{\ref*{result:main-lemma-operad-helper-functions-properties}~\ref*{result:main-lemma-operad-helper-functions-properties-4}} shows 
\begin{IEEEeqnarray*}{rCl}
    \IEEEeqnarraymulticol{3}{l}{
      \SpermblockingX{(1,\ldots,1,2,\ldots,2)}{\Twrperm{\themod}{\leftlength}}
        }\\
        \hspace{2em}        &=&\SpermblockingX{(1,\ldots,1,2,\ldots,2)}{\Punshuffle{2}{\themod}}\Scomposition(\SpermblockingX{(1,\ldots,1)}{\SidentityO{\themod}}\Smonoidalproduct \SpermblockingX{(2,\ldots,2)}{\Pcycle{\themod}{\leftlength}})\\
        &=&\SpermblockingX{(1,\ldots,1,2,\ldots,2)}{\Punshuffle{2}{\themod}}\Scomposition(\SidentityO{\themod}\Smonoidalproduct \SpermblockingX{(2,\ldots,2)}{\Pcycle{\themod}{\leftlength}}).
      \end{IEEEeqnarray*}
      By Lem\-ma~\hyperref[result:main-lemma-shuffle-identities-2]{\ref*{result:main-lemma-shuffle-identities}~\ref*{result:main-lemma-shuffle-identities-2}}, moreover,
      \begin{IEEEeqnarray*}{rCl}
        \IEEEeqnarraymulticol{3}{l}{
          (\SidentityO{\themod}\Smonoidalproduct \SpermblockingX{(2,\ldots,2)}{\Pcycle{\themod}{\leftlength}})\Scomposition (\SidentityO{\themod}\Smonoidalproduct\Twrperm{\themod}{\midlength})
        }\\
\hspace{1em}&=&(\SidentityO{\themod}\Smonoidalproduct \SpermblockingX{(2,\ldots,2)}{\Pcycle{\themod}{\leftlength}})\Scomposition (\SidentityO{\themod}\Smonoidalproduct\Punshuffle{2}{\themod})\Scomposition (\SidentityO{\themod}\Smonoidalproduct\SidentityO{\themod}\Smonoidalproduct\Pcycle{\themod}{\midlength})\\
\hspace{2em}&=&(\SidentityO{\themod}\Smonoidalproduct \Punshuffle{2}{\themod})\Scomposition (\SidentityO{\themod}\Smonoidalproduct\Pcycle{\themod}{\leftlength}\Smonoidalproduct\Pcycle{\themod}{\leftlength})\Scomposition (\SidentityO{\themod}\Smonoidalproduct\SidentityO{\themod}\Smonoidalproduct\Pcycle{\themod}{\midlength})\\
&=&(\SidentityO{\themod}\Smonoidalproduct \Punshuffle{2}{\themod})\Scomposition (\SidentityO{\themod}\Smonoidalproduct \Pcycle{\themod}{\leftlength}\Smonoidalproduct \Pcycle{\themod}{\leftlength+\midlength})        
      \end{IEEEeqnarray*}
      since $\Pcycle{\themod}{\leftlength}\Scomposition \Pcycle{\themod}{\midlength}=\Pcycle{\themod}{\leftlength+\midlength}$.
      Hence,
\begin{IEEEeqnarray*}{rCl}
  \IEEEeqnarraymulticol{3}{l}{
  \SpermblockingX{(1,\ldots,1,2,\ldots,2)}{\Twrperm{\themod}{\leftlength}}\Scomposition (\SidentityO{\themod}\Smonoidalproduct\Twrperm{\themod}{\midlength})
}\\
\hspace{1em}
&=&\SpermblockingX{(1,\ldots,1,2,\ldots,2)}{\Punshuffle{2}{\themod}}\Scomposition(\SidentityO{\themod}\Smonoidalproduct \Punshuffle{2}{\themod})\Scomposition (\SidentityO{\themod}\Smonoidalproduct \Pcycle{\themod}{\leftlength}\Smonoidalproduct \Pcycle{\themod}{\leftlength+\midlength}).\IEEEyesnumber\IEEEeqnarraynumspace\label{eq:main-lemma-helper-permutation-identities-2}
\end{IEEEeqnarray*}
By Lem\-ma~\hyperref[result:main-lemma-shuffle-identities-1]{\ref*{result:main-lemma-shuffle-identities}~\ref*{result:main-lemma-shuffle-identities-1}} comparing \eqref{eq:main-lemma-helper-permutation-identities-1} and \eqref{eq:main-lemma-helper-permutation-identities-2} thus proves \ref{result:main-lemma-helper-permutation-identities-1}.
\item On the one hand, since  $\Pcycle{\themod}{0}=\SidentityO{\themod}$ and thus $\Twrperm{\themod}{0}=\Punshuffle{2}{\themod}$ it follows $\SpermblockingX{(0,\ldots,0,1,\ldots,1)}{\Twrperm{\themod}{0}}=\SidentityO{\themod}$ by Lem\-ma~\hyperref[result:main-lemma-shuffle-identities-3]{\ref*{result:main-lemma-shuffle-identities}~\ref*{result:main-lemma-shuffle-identities-3}}.
\par
On the other hand, since $(1,\ldots,1,0,\ldots,0)\Scomposition(\SidentityO{\themod}\Smonoidalproduct\Pcycle{\themod}{\Glength})\SinverseP=(1,\ldots,1,0,\ldots,0)$  Re\-marks~\ref{result:main-lemma-operad-helper-functions-restricted-homomorphism} implies
\begin{IEEEeqnarray*}{rCl}
  \SpermblockingX{(1,\ldots,1,0,\ldots,0)}{\Twrperm{\themod}{\Glength}}&=&\SpermblockingX{(1,\ldots,1,0,\ldots,0)}{\Punshuffle{2}{\themod}}\Scomposition \SpermblockingX{(1,\ldots,1,0,\ldots,0)}{\SidentityO{\themod}\Smonoidalproduct\Pcycle{\themod}{\Glength}}\\
  &=&\SpermblockingX{(1,\ldots,1)}{\SidentityO{\themod}}\Smonoidalproduct\SpermblockingX{(0,\ldots,0)}{\Pcycle{\themod}{\Glength}}\\
  &=&\SidentityO{\themod},
\end{IEEEeqnarray*}
where the second step is justified by  Lem\-ma~\ref{result:main-lemma-operad-helper-functions-properties} and the facts that
 $\SpermblockingX{(1,\ldots,1,0,\ldots,0)}{\Punshuffle{2}{\themod}}=\SidentityO{\themod}$ by Lem\-ma~\hyperref[result:main-lemma-shuffle-identities-3]{\ref*{result:main-lemma-shuffle-identities}~\ref*{result:main-lemma-shuffle-identities-3}} and that $\SpermblockingX{0,\ldots,0}{\Pcycle{\themod}{\Glength}}=\SidentityO{0}$. 
  \qedhere
    \end{enumerate}
  \end{proof}
  }
    {
      \newcommand{\anydomobj}{X}
      \newcommand{\anydomobjX}[1]{\anydomobj_{#1}}
      \newcommand{\anycodobj}{Y}
      \newcommand{\anycodobjX}[1]{\anycodobj_{#1}}
      \newcommand{\anymorph}{f}
      \newcommand{\anymorphX}[1]{\anymorph_{#1}}
      \newcommand{\anyobj}{X}
      \newcommand{\anyobjX}[1]{\anyobj_{#1}}
      \newcommand{\bigobj}[1]{Y_{#1}}
      \newcommand{\smallobj}[2]{X_{#1,#2}}
      \newcommand{\bigind}{\Gcounter}
      \newcommand{\smallind}{p}
      \newcommand{\dummyseq}[1]{Z_{#1}}
      \newcommand{\dummylength}{n}
      \newcommand{\preperm}{\Gperm}
      \newcommand{\preperminvX}[1]{\preperm\SinverseP(#1)}      
      \newcommand{\postperm}{\Gpermalt}
      \newcommand{\anyperm}{\sigma}
      \newcommand{\anyperminvX}[1]{\anyperm\SinverseP(#1)}      
      \newcommand{\smallperm}[1]{\tau_{#1}}
      \subsubsection{Reminder about symmetric monoidal categories}
\label{division:the_construction-welldefinedness-reminder_about_symmetric_monoidal_categories}
      In the proof that $\ThlfunctorOC{\themod}{\context}$ creates $\Sintegersnn$\-/graded monoid and module  objects of $\context$ the following properties of the symmetries $\Sbraiding$ of $\context$ will be used heavily.
  \begin{remark}
    \label{result:main-lemma-symmetry-properties}
Let $\Gnumber\in\Sintegersnn$ and $\Glength\in\Sintegersnn^{\Ssetmonoidalproduct\Gnumber}$ be arbitrary and let $\dummylength=\TsummerOX{\Glength}{\Gnumber}$.
        \begin{enumerate}
        \item\label{result:main-lemma-symmetry-properties-naturality} If $\anydomobjX{\Gcounter},\anycodobjX{\Gcounter}$ are any objects and $\anymorphX{\Gcounter}$ any morphism $\Sfromto{\anydomobjX{\Gcounter}}{\anycodobjX{\Gcounter}}$ of $\context$ for any $\Gcounter\in\SYnumbers{\Gnumber}$, then for any $\Gperm\in\Ssymgrp{\Gnumber}$
          \begin{IEEEeqnarray*}{rCl}
            \IEEEeqnarraymulticol{3}{l}{
              \SbraidingM{\anycodobjX{1},\ldots,\anycodobjX{\Gnumber}}{\Gperm}\Scomposition (\anymorphX{1}\Smonoidalproduct\cdots\Smonoidalproduct\anymorphX{\Gnumber})
            }\\
            \hspace{4em}&=& (\anymorphX{\GperminvX{1}}\Smonoidalproduct\cdots\Smonoidalproduct\anymorphX{\GperminvX{\Gnumber}})\Scomposition\SbraidingM{\anydomobjX{1},\ldots,\anydomobjX{\Gnumber}}{\Gperm}.
          \end{IEEEeqnarray*}
        \item\label{result:main-lemma-symmetry-properties-functoriality} For any objects $\anyobjX{1},\ldots,\anyobjX{\Gnumber}$ of $\context$ and any elements $\preperm,\postperm$ of $\Ssymgrp{\Gnumber}$
          \begin{IEEEeqnarray*}{rCl}
            \SbraidingM{\anyobjX{1},\ldots,\anyobjX{\Gnumber}}{\postperm\Scomposition\preperm}&=&\SbraidingM{\anyobjX{\preperminvX{1}},\ldots,\anyobjX{\preperminvX{\Gnumber}}}{\postperm}\Scomposition \SbraidingM{\anyobjX{1},\ldots,\anyobjX{\Gnumber}}{\preperm}.
          \end{IEEEeqnarray*}
        \item\label{result:main-lemma-symmetry-properties-monoidality} If $\smallobj{\Gcounter}{1},\ldots,\smallobj{\Gcounter}{\GlengthI{\Gcounter}}$ are any objects of $\context$ and $\smallperm{\Gcounter}\in \Ssymgrp{\GlengthI{\Gcounter}}$ for any $\Gcounter\in\SYnumbers{\Gnumber}$, then
          \begin{IEEEeqnarray*}{rCl}
            \IEEEeqnarraymulticol{3}{l}{
              \SbraidingM{\smallobj{1}{1},\ldots,\smallobj{1}{\GlengthI{1}}}{\smallperm{1}}\Smonoidalproduct\cdots\Smonoidalproduct\SbraidingM{\smallobj{\Gnumber}{1},\ldots,\smallobj{\Gnumber}{\GlengthI{\Gnumber}}}{\smallperm{\Gnumber}}
  }            \\\hspace{10em}{}=\SbraidingM{\dummyseq{1},\ldots,\dummyseq{\dummylength}}{\smallperm{1}\Smonoidalproduct\cdots\Smonoidalproduct\smallperm{\Gnumber}}, 
          \end{IEEEeqnarray*}
          where  $\dummyseq{\Gpos}=\smallobj{\TblockOX{\Glength}{\Gpos}}{\TplaceOX{\Glength}{\Gpos}}$ for any $\Gpos\in\SYnumbers{\dummylength}$.
        \item\label{result:main-lemma-symmetry-properties-operadicity} For any objects $\bigobj{1}$, $\ldots$, $\bigobj{\Gnumber}$ of $\context$, if for each $\bigind\in\SYnumbers{\Gnumber}$ the objects $\smallobj{\bigind}{1}$, $\ldots$, $\smallobj{\bigind}{\GlengthI{\bigind}}$ of $\context$ are such that $\bigobj{\bigind}=\smallobj{\bigind}{1}\Smonoidalproduct\cdots\Smonoidalproduct \smallobj{\bigind}{\GlengthI{\bigind}}$ (meaning $\bigobj{\bigind}=\Smonoidalunit$ if $\GlengthI{\bigind}=0$), then for any $\anyperm\in\Ssymgrp{\Gnumber}$
      \begin{IEEEeqnarray*}{rCl}
        \SbraidingM{\bigobj{1},\ldots,\bigobj{\Gnumber}}{\anyperm}=\SbraidingM{\dummyseq{1},\ldots,\dummyseq{\dummylength}}{\SpermblockingX{\Glength}{\anyperm}},
      \end{IEEEeqnarray*}
      where $\dummyseq{\Gpos}=\smallobj{\TblockOX{\Glength}{\Gpos}}{\TplaceOX{\Glength}{\Gpos}}$ for any $\Gpos\in\SYnumbers{\dummylength}$.
        \end{enumerate}
      \end{remark}
    }
    \subsubsection{Well-definedness on the object level}
    \label{division:the_construction-welldefinedness-welldefinedness_on_the_object_level}
    {
    \newcommand{\leftlength}{\GlengthI{1}}
    \newcommand{\midlength}{\GlengthI{2}}
    \newcommand{\rightlength}{\GlengthI{3}}
    \newcommand{\lhsstageone}{a_{\Sleft}}
    \newcommand{\lhsstagetwo}{u_{\Sleft}}
    \newcommand{\lhsstagetwoX}[1]{h^{\Sleft}_{#1}}
    \newcommand{\lhsstagethree}{b_{\Sleft}}
    \newcommand{\lhsstagefour}{v_{\Sleft}}
    \newcommand{\lhsstagetwonew}{\tilde{b}_{\Sleft}}
    \newcommand{\lhsstagetwonewX}[1]{\widetilde{h}^{\Sleft}_{#1}}
    \newcommand{\lhsstagethreenew}{\tilde{u}_{\Sleft}}
    \newcommand{\rhsstageone}{a_{\Sright}}
    \newcommand{\rhsstagetwo}{u_{\Sright}}
    \newcommand{\rhsstagetwoX}[1]{h^{\Sright}_{#1}}    
    \newcommand{\rhsstagethree}{b_{\Sright}}
    \newcommand{\rhsstagefour}{v_{\Sright}}
    \newcommand{\rhsstagetwonew}{\tilde{b}_{\Sright}}
    \newcommand{\rhsstagetwonewX}[1]{\widetilde{h}^{\Sright}_{#1}}    
    \newcommand{\rhsstagethreenew}{\tilde{u}_{\Sright}}
    \newcommand{\lhspermone}{\Twrperm{\themod}{\leftlength}}
    \newcommand{\lhspermonenew}{\Twrperm{\themod}{\leftlength}\Smonoidalproduct\SidentityO{\themod}}
    \newcommand{\rhspermone}{\Twrperm{\themod}{\midlength}}
    \newcommand{\rhspermonenew}{\SidentityO{\themod}\Smonoidalproduct\Twrperm{\themod}{\midlength}}
    \newcommand{\lhspermtwo}{\Twrperm{\themod}{\leftlength+\midlength}}
    \newcommand{\rhspermtwo}{\Twrperm{\themod}{\leftlength}}
    \newcommand{\objone}{D}
    \newcommand{\objoneX}[1]{\objone_{#1}}
    \newcommand{\lhsobjtwo}{Y^{\Sleft}}
    \newcommand{\lhsobjtwoX}[1]{\lhsobjtwo_{#1}}
    \newcommand{\lhsobjthree}{Z^{\Sleft}}
    \newcommand{\lhsobjthreeX}[1]{\lhsobjthree_{#1}}
    \newcommand{\lhsobjfour}{Q^{\Sleft}}
    \newcommand{\lhsobjfourX}[1]{\lhsobjfour_{#1}}
    \newcommand{\lhsobjtwonew}{\tilde{Z}^{\Sleft}}
    \newcommand{\lhsobjtwonewX}[1]{\lhsobjtwonew_{#1}}
    \newcommand{\lhsobjthreenew}{\tilde{Y}^{\Sleft}}
    \newcommand{\lhsobjthreenewX}[1]{\lhsobjthreenew_{#1}}
    \newcommand{\rhsobjtwo}{Y^{\Sright}}
    \newcommand{\rhsobjtwoX}[1]{\rhsobjtwo_{#1}}
    \newcommand{\rhsobjthree}{Z^{\Sright}}
    \newcommand{\rhsobjthreeX}[1]{\rhsobjthree_{#1}}
    \newcommand{\rhsobjfour}{Q^{\Sright}}
    \newcommand{\rhsobjfourX}[1]{\rhsobjfour_{#1}}
    \newcommand{\rhsobjtwonew}{\tilde{Z}^{\Sright}}
    \newcommand{\rhsobjtwonewX}[1]{\rhsobjtwonew_{#1}}
    \newcommand{\rhsobjthreenew}{\tilde{Y}^{\Sright}}
    \newcommand{\rhsobjthreenewX}[1]{\rhsobjthreenew_{#1}}
    \newcommand{\lhsminobjX}[2]{X^{\Sleft}_{#1,#2}}
    \newcommand{\rhsminobjX}[2]{X^{\Sright}_{#1,#2}}
    \newcommand{\bettermultalias}[3]{\tilde{m}_{#1,#2}(#3)}
    \newcommand{\betterobjalias}[2]{\tilde{A}_{#1}(#2)}
    \newcommand{\seqalias}[1]{\tilde{A}_{#1}}
    \newcommand{\betteractionalias}[3]{\tilde{g}_{#1,#2}(#3)}
    \newcommand{\bettermodobjalias}[2]{\tilde{P}_{#1}(#2)}
    \newcommand{\modseqalias}[1]{\tilde{P}_{#1}}    
      With the necessary preparations made, the proof can now be given that the respective parts \ref*{result:monoid_version-welldefinedness-object_level} of Lem\-ma~\ref*{result:monoid_version-welldefinedness} and Lem\-ma~\ref*{result:module_version-welldefinedness} are true.
      \par
      In this section, let $\Galias=(\Gobj,\Gmult)$ be any $\Sintegersnn$\-/graded monoid object in $\context$, let $\GunitX{0}$ be the $0$\-/component of its unit, and  for each $\Glayer\in\Tcg$ let $\GmodO{\Glayer}=(\GmodobjO{\Glayer},\GactionO{\Glayer})$ be any $\Sintegersnn$\-/graded right $\Galias$\-/module object in $\context$. Furthermore, let $(\newobj,\newmult)\Seqpd \ThlfunctorOC{\themod}{\context}(\Galias)$ and $\newunitX{0}\Seqpd (\GunitX{0})^{\Smonoidalproduct \themod}$ and   $(\newmodobj,\newaction)\Seqpd\ThlfunctorOCO{\themod}{\context}{\Galias}((\GmodO{\Glayer})_{\Glayer\in \Tcg})$.
      \par
      For any elements $\Glength$, $\GlengthI{1}$, $\GlengthI{2}$ of $\Sintegersnn$ and any  $\Glayer\in\Tcg$ let 
\begin{IEEEeqnarray*}{rClCrCl}
 \betterobjalias{\Glength}{\Glayer}&\Seqpd& \GobjX{\TllX{\themod}{\Glength}{\Glayer}} & \hspace{1em}\Stand\hspace{1em} &
  \bettermultalias{\GlengthI{1}}{\GlengthI{2}}{\Glayer}\Seqpd \GmultXX{\TllX{\themod}{\GlengthI{1}}{\Glayer}}{\TllX{\themod}{\GlengthI{2}}{\TlayerX{\Glayer-\GlengthI{1}}}}.
\end{IEEEeqnarray*}
as well as
\begin{IEEEeqnarray*}{rClCrCl}
 \bettermodobjalias{\Glength}{\Glayer}&\Seqpd& \GmodobjOX{\Glayer}{\TllX{\themod}{\Glength}{\Glayer}} & \hspace{1em}\Stand\hspace{1em} &
  \betteractionalias{\GlengthI{1}}{\GlengthI{2}}{\Glayer}\Seqpd \GactionOXX{\Glayer}{\TllX{\themod}{\GlengthI{1}}{\Glayer}}{\TllX{\themod}{\GlengthI{2}}{\TlayerX{\Glayer-\GlengthI{1}}}}.
\end{IEEEeqnarray*}
Moreover, let $\seqalias{\Glength}\Seqpd (\betterobjalias{\Glength}{1},\ldots,\betterobjalias{\Glength}{\themod})$ and $\modseqalias{\Glength}\Seqpd (\bettermodobjalias{\Glength}{1},\ldots,\bettermodobjalias{\Glength}{\themod})$ for any $\Glength\in \Sintegersnn$ and let $\concatenation$ denote the operation of concatenating tuples of arbitrary entries. Then, by definition, for any elements $\GlengthI{1}$, $\GlengthI{2}$ of $\Sintegersnn$
\begin{IEEEeqnarray*}{rcl}
  \newmultXX{\GlengthI{1}}{\GlengthI{2}}&=&\textstyle(\bigotimes_{\Glayer=1}^{\themod} \bettermultalias{\GlengthI{1}}{\GlengthI{2}}{\Glayer})\Scomposition \SbraidingM{\seqalias{\GlengthI{1}}\concatenationX\seqalias{\GlengthI{2}}}{\Twrperm{\themod}{\GlengthI{1}}}.
\end{IEEEeqnarray*}
and
\begin{IEEEeqnarray*}{rcl}
  \newactionXX{\GlengthI{1}}{\GlengthI{2}}&=&\textstyle(\bigotimes_{\Glayer=1}^{\themod} \betteractionalias{\GlengthI{1}}{\GlengthI{2}}{\Glayer})\Scomposition \SbraidingM{\modseqalias{\GlengthI{1}}\concatenationX\seqalias{\GlengthI{2}}}{\Twrperm{\themod}{\GlengthI{1}}}.
\end{IEEEeqnarray*}
\par
\begin{lemma}
  \label{result:main_construction-welldefinedness-associativity}
        For any elements $\leftlength$, $\midlength$, $\rightlength$  of $\Sintegersnn$ 
\begin{IEEEeqnarray*}{rCl}
  \newactionXX{\leftlength+\midlength}{\rightlength}\Scomposition (\newactionXX{\leftlength}{\midlength}\Smonoidalproduct \SidentityO{\newobjX{\rightlength}}) =\newactionXX{\leftlength}{\midlength+\rightlength}\Scomposition (\SidentityO{\newmodobjX{\leftlength}}\Smonoidalproduct \newmultXX{\midlength}{\rightlength}).
\end{IEEEeqnarray*}
\end{lemma}
\begin{proof}      Let
\begin{IEEEeqnarray*}{rClCrCl}
  \lhsstageone &\Seqpd &\textstyle \SbraidingM{\modseqalias{\leftlength}\concatenationX\seqalias{\midlength}}{\lhspermone}\Smonoidalproduct  \SidentityO{\newobjX{\rightlength}},
  &\hspace{1em}&
  \rhsstageone &\Seqpd &\textstyle \SidentityO{\newmodobjX{\leftlength}}\Smonoidalproduct  \SbraidingM{\seqalias{\midlength}\concatenationX\seqalias{\rightlength}}{\rhspermone},
  \\
  \lhsstagetwo &\Seqpd &\textstyle (\bigotimes_{\Glayer=1}^{\themod} \betteractionalias{\leftlength}{\midlength}{\Glayer})\Smonoidalproduct \SidentityO{\newobjX{\rightlength}},
  &&
  \rhsstagetwo &\Seqpd &\textstyle \SidentityO{\newmodobjX{\leftlength}}  \Smonoidalproduct (\bigotimes_{\Glayer=1}^{\themod} \bettermultalias{\midlength}{\rightlength}{\Glayer})
  \\
  \lhsstagethree &\Seqpd &\textstyle \SbraidingM{\modseqalias{\leftlength+\midlength}\concatenationX\seqalias{\rightlength}}{\lhspermtwo},
  &&
  \rhsstagethree &\Seqpd &\textstyle \SbraidingM{\modseqalias{\leftlength}\concatenationX\seqalias{\midlength+\rightlength}}{\rhspermtwo}
  \\
  \lhsstagefour &\Seqpd &\textstyle \bigotimes_{\Glayer=1}^{\themod} \betteractionalias{\leftlength+\midlength}{\rightlength}{\Glayer},
  &&
    \rhsstagefour &\Seqpd &\textstyle \bigotimes_{\Glayer=1}^{\themod} \betteractionalias{\leftlength}{\midlength+\rightlength}{\Glayer}.
  \end{IEEEeqnarray*}  
Then, the assertion takes the compact form
\begin{IEEEeqnarray*}{rCl}
  \lhsstagefour\Scomposition \lhsstagethree\Scomposition\lhsstagetwo\Scomposition \lhsstageone=  \rhsstagefour\Scomposition \rhsstagethree\Scomposition\rhsstagetwo\Scomposition \rhsstageone. \IEEEyesnumber\label{eq:main-lemma-functor-creates-graded-monoid-objects-2}
\end{IEEEeqnarray*}
Its proof is organized in three steps. The first one consists in showing $\lhsstagethree\Scomposition\lhsstagetwo=\lhsstagethreenew\Scomposition\lhsstagetwonew$ and $\rhsstagethree\Scomposition\rhsstagetwo=\rhsstagethreenew\Scomposition\rhsstagetwonew$ for certain morphisms $\lhsstagetwonew$, $\rhsstagetwonew$, $\lhsstagethreenew$, $\rhsstagethreenew$ of $\context$. The remaining two are the respective verifications of the identities $\lhsstagetwonew\Scomposition \lhsstageone=\rhsstagetwonew\Scomposition \rhsstageone$ and $\lhsstagefour\Scomposition \lhsstagethreenew=\rhsstagefour\Scomposition \rhsstagethreenew$. Taking the three together then confirms \eqref{eq:main-lemma-functor-creates-graded-monoid-objects-2}.
\par
\emph{Step~1: Commuting in the middles.}
For any $\Gpos\in\SYnumbers{\themod}$ let $\lhsminobjX{\Gpos}{1}\Seqpd  \bettermodobjalias{\leftlength}{\Gpos}$ and $\lhsminobjX{\Gpos}{2}\Seqpd \betterobjalias{\midlength}{\TlayerX{\Gpos-\leftlength}}$ as well as  $\rhsminobjX{\Gpos}{1}\Seqpd \bettermodobjalias{\leftlength}{\Gpos}$. And, for any $\Gpos\in\{\themod+1,\ldots,2\themod\}$ let $\lhsminobjX{\Gpos}{1}\Seqpd \betterobjalias{\rightlength}{\TlayerX{\Gpos}}$ as well as $\rhsminobjX{\Gpos}{1}\Seqpd \betterobjalias{\midlength}{\TlayerX{\Gpos}}$ and $\rhsminobjX{\Gpos}{2}\Seqpd \betterobjalias{\rightlength}{\TlayerX{\Gpos-\midlength}}$.
\par
For any $\Gpos\in\SYnumbers{2\themod}$ one can then  define  $\lhsobjtwoX{\Gpos}$  as $\lhsminobjX{\TlayerX{\Gpos}}{1}\Smonoidalproduct\lhsminobjX{\TlayerX{\Gpos}}{2}$ if $\TsliceX{\Gpos}=1$ and as $\lhsminobjX{\TlayerX{\Gpos}}{1}$ if $\TsliceX{\Gpos}=2$. And, likewise, let $\rhsobjtwoX{\Gpos}$ be $\rhsminobjX{\TlayerX{\Gpos}}{1}$ if $\TsliceX{\Gpos}=1$ and $\rhsminobjX{\TlayerX{\Gpos}}{1}\Smonoidalproduct\rhsminobjX{\TlayerX{\Gpos}}{2}$ if $\TsliceX{\Gpos}=2$. Then, $\bigotimes_{\Gpos=1}^{2\themod}\lhsobjtwoX{\Gpos}$ and $\bigotimes_{\Gpos=1}^{2\themod}\rhsobjtwoX{\Gpos}$ are the domains of $\lhsstagetwo$ and $\rhsstagetwo$, respectively.
\par
Moreover, if $\lhsstagetwoX{\Gpos}$ is $\betteractionalias{\leftlength}{\midlength}{\TlayerX{\Gpos}}$ if $\TsliceX{\Gpos}=1$ and $\SidentityO{\betterobjalias{\rightlength}{\TlayerX{\Gpos}}}$ if $\TsliceX{\Gpos}=2$ and, if, likewise, $\rhsstagetwoX{\Gpos}$ is $\SidentityO{\bettermodobjalias{\leftlength}{\TlayerX{\Gpos}}}$ if $\TsliceX{\Gpos}=1$ and $\bettermultalias{\midlength}{\rightlength}{\TlayerX{\Gpos}}$ if $\TsliceX{\Gpos}=2$, then
\begin{IEEEeqnarray*}{rClCrCl}
  \lhsstagetwo&=&\textstyle\bigotimes_{\Gpos=1}^{2\themod}\lhsstagetwoX{\Gpos}, &\hspace{1em}\hspace{2em}& \rhsstagetwo&=&\textstyle\bigotimes_{\Gpos=1}^{2\themod}\rhsstagetwoX{\Gpos}.
\end{IEEEeqnarray*}
\par 
Finally, if $\lhsstagetwonewX{\Gpos}\Seqpd \lhsstagetwoX{\lhspermtwo\SinverseP(\Gpos)}$ and $\rhsstagetwonewX{\Gpos}\Seqpd \rhsstagetwoX{\rhspermtwo\SinverseP(\Gpos)}$ for any $\Gpos\in\SYnumbers{2\themod}$,  and if
\begin{IEEEeqnarray*}{rClCrCl}
  \lhsstagetwonew &\Seqpd  & \SbraidingM{\lhsobjtwo}{\lhspermtwo}, &\hspace{3em}& \rhsstagetwonew &\Seqpd  & \SbraidingM{\rhsobjtwo}{\rhspermtwo},\\
  \lhsstagethreenew &\Seqpd  & \textstyle\bigotimes_{\Gpos=1}^{2\themod} \lhsstagetwonewX{\Gpos}, && \rhsstagethreenew &\Seqpd  & \textstyle\bigotimes_{\Gpos=1}^{2\themod} \rhsstagetwonewX{\Gpos},
\end{IEEEeqnarray*}
then $\lhsstagethree\Scomposition \lhsstagetwo=\lhsstagethreenew\Scomposition \lhsstagetwonew$ and $\rhsstagethree\Scomposition \rhsstagetwo=\rhsstagethreenew\Scomposition \rhsstagetwonew$ by Re\-mark~\hyperref[result:main-lemma-symmetry-properties-naturality]{\ref*{result:main-lemma-symmetry-properties}~\ref*{result:main-lemma-symmetry-properties-naturality}}. 
\par
\emph{Step~2: Comparing the symmetries.} The morphisms  $\lhsstagetwonew\Scomposition \lhsstageone$ and $\rhsstagetwonew\Scomposition\rhsstageone$ are equal by the following argument.
Abbreviating $\objone\Seqpd \seqalias{\leftlength}\concatenationX\seqalias{\midlength}\concatenationX\seqalias{\rightlength}$ 
one may write
\begin{IEEEeqnarray*}{rClCrCl}
  \lhsstageone=\SbraidingM{\objone}{\lhspermonenew},  &\hspace{3em}&   \rhsstageone=\SbraidingM{\objone}{\rhspermonenew}.
\end{IEEEeqnarray*}
by Re\-mark~\hyperref[result:main-lemma-symmetry-properties-monoidality]{\ref*{result:main-lemma-symmetry-properties}~\ref*{result:main-lemma-symmetry-properties-monoidality}}.
\par
Also, Re\-mark~\hyperref[result:main-lemma-symmetry-properties-operadicity]{\ref*{result:main-lemma-symmetry-properties}~\ref*{result:main-lemma-symmetry-properties-operadicity}} can be used to rewrite $\lhsstagetwonew$ and $\rhsstagetwonew$. Let  $(1,\ldots,1)$ and $(2,\ldots,2)$ have $\themod$ entries each. If $\lhsobjtwonewX{\Gpos}\Seqpd \lhsminobjX{\TblockOX{(2,\ldots,2,1\ldots,1)}{\Gpos}}{\TplaceOX{(2,\ldots,2,1\ldots,1)}{\Gpos}}$ and $\rhsobjtwonewX{\Gpos}\Seqpd \rhsminobjX{\TblockOX{(1,\ldots,1,2\ldots,2)}{\Gpos}}{\TplaceOX{(1,\ldots,1,2\ldots,2)}{\Gpos}}$ for any $\Gpos\in\SYnumbers{3\themod}$, then
\begin{IEEEeqnarray*}{rCCCl}
 \lhsstagetwonew&=&\SbraidingM{\lhsobjtwo}{\lhspermtwo}&=&\SbraidingM{\lhsobjtwonew}{\SpermblockingX{(2,\ldots,2,1,\ldots,1)}{\lhspermtwo}} ,\\ \rhsstagetwonew&=&\SbraidingM{\rhsobjtwo}{\rhspermtwo}&=&\SbraidingM{\rhsobjtwonew}{\SpermblockingX{(1,\ldots,1,2,\ldots,2)}{\rhspermtwo}} .
\end{IEEEeqnarray*}
Re\-mark~\hyperref[result:main-lemma-symmetry-properties-functoriality]{\ref*{result:main-lemma-symmetry-properties}~\ref*{result:main-lemma-symmetry-properties-functoriality}} implies
\begin{IEEEeqnarray*}{rCl}
  \lhsstagetwonew\Scomposition \lhsstageone&=&\SbraidingM{\lhsobjtwonew}{\SpermblockingX{(2,\ldots,2,1,\ldots,1)}{\lhspermtwo}}\Scomposition \SbraidingM{\objone}{\lhspermonenew}\\
  &=&\SbraidingM{\objone}{\SpermblockingX{(2,\ldots,2,1,\ldots,1)}{\lhspermtwo}\Scomposition(\lhspermonenew)} 
\end{IEEEeqnarray*}
since $\lhsobjtwonewX{\Gpos}=\objoneX{(\lhspermonenew)\SinverseP(\Gpos)}$  for any $\Gpos\in\SYnumbers{3\themod}$. By the same remark, the fact that  $\rhsobjtwonewX{\Gpos}=\objoneX{(\rhspermonenew)\SinverseP(\Gpos)}$  for any $\Gpos\in\SYnumbers{3\themod}$ has the consequence that
\begin{IEEEeqnarray*}{rCl}
  \rhsstagetwonew\Scomposition\rhsstageone&=&\SbraidingM{\rhsobjtwonew}{\SpermblockingX{(1,\ldots,1,2,\ldots,2)}{\rhspermtwo}}\Scomposition \SbraidingM{\objone}{\rhspermonenew}\\
  &=&\SbraidingM{\objone}{\SpermblockingX{(1,\ldots,1,2,\ldots,2)}{\rhspermtwo}\Scomposition(\rhspermonenew)} .
\end{IEEEeqnarray*}
Thus $\lhsstagetwonew\Scomposition \lhsstageone=\rhsstagetwonew\Scomposition\rhsstageone$ holds by  Lem\-ma~\hyperref[result:main-lemma-helper-permutation-identities-1]{\ref*{result:main-lemma-helper-permutation-identities}~\ref*{result:main-lemma-helper-permutation-identities-1}}. 
\par
\emph{Step~3: Comparing the multiplications products.} Finally, $\lhsstagefour\Scomposition\lhsstagethreenew$ and $\rhsstagefour\Scomposition\rhsstagethreenew$ are equal for the following reasons. Using that $\Punshuffle{2}{\themod}\SinverseP=\Punshuffle{\themod}{2}$ and $\Pcycle{\themod}{\Glength}\SinverseP=\Pcycle{\themod}{-\Glength}$ for any $\Glength\in\Sintegersnn$ one can check  for any $\Glayer\in\SYnumbers{\themod}$ that $\lhsstagetwonewX{(\Glayer-1)2+1}=\lhsstagetwoX{\Glayer}=\betteractionalias{\leftlength}{\midlength}{\Glayer}$ and  $\lhsstagetwonewX{(\Glayer-1)2+2}=\lhsstagetwoX{\themod+\TlayerX{\Glayer-\leftlength-\midlength}}=\SidentityO{\betterobjalias{\rightlength}{\TlayerX{\Glayer-\leftlength-\midlength}}}$. Likewise, one sees $\rhsstagetwonewX{(\Glayer-1)2+1}=\rhsstagetwoX{\Glayer}=\SidentityO{\bettermodobjalias{\leftlength}{\Glayer}}$ and $\rhsstagetwonewX{(\Glayer-1)2+2}=\rhsstagetwoX{\themod+\TlayerX{\Glayer-\leftlength}}=\bettermultalias{\midlength}{\rightlength}{\TlayerX{\Glayer-\leftlength}}$.
It follows that, on the one hand, 
\begin{IEEEeqnarray*}{rCl}  \lhsstagetwonew&=&\textstyle\bigotimes_{\Gpos=1}^{2\themod}\lhsstagetwonewX{\Gpos}\\
  &=&\textstyle\bigotimes_{\Glayer=1}^{\themod}(\lhsstagetwonewX{(\Glayer-1)2+1}\Smonoidalproduct \lhsstagetwonewX{(\Glayer-1)2+2})\\
  &=&\textstyle\bigotimes_{\Glayer=1}^{\themod}(\betteractionalias{\leftlength}{\midlength}{\Glayer}\Smonoidalproduct\SidentityO{\betterobjalias{\rightlength}{\TlayerX{\Glayer-\leftlength-\midlength}}})
\end{IEEEeqnarray*}
and in the same way, on the other hand,
\begin{IEEEeqnarray*}{rCl}  \rhsstagetwonew &=&\textstyle\bigotimes_{\Glayer=1}^{\themod}(\SidentityO{\bettermodobjalias{\leftlength}{\Glayer}}\Smonoidalproduct\bettermultalias{\midlength}{\rightlength}{\TlayerX{\Glayer-\leftlength}}).
\end{IEEEeqnarray*}
Consequently, by using the functoriality of $\Smonoidalproduct$, 
\begin{IEEEeqnarray*}{rCl}
  \lhsstagefour\Scomposition\lhsstagetwonew&=&\textstyle\bigotimes_{\Glayer=1}^{\themod}\left(\betteractionalias{\leftlength+\midlength}{\rightlength}{\Glayer}\Scomposition (\betteractionalias{\leftlength}{\midlength}{\Glayer}\Smonoidalproduct\SidentityO{\betterobjalias{\rightlength}{\TlayerX{\Glayer-\leftlength-\midlength}}})\right)
\end{IEEEeqnarray*}
and
\begin{IEEEeqnarray*}{rCl}
  \rhsstagefour\Scomposition\rhsstagetwonew&=&\textstyle\bigotimes_{\Glayer=1}^{\themod}\left(\betteractionalias{\leftlength}{\midlength+\rightlength}{\Glayer}\Scomposition (\SidentityO{\bettermodobjalias{\leftlength}{\Glayer}}\Smonoidalproduct\bettermultalias{\midlength}{\rightlength}{\TlayerX{\Glayer-\leftlength}})\right).
\end{IEEEeqnarray*}
 For any $\Glayer\in\Tcg$ it is the assumption that $\GmodO{\Glayer}$ is an $\Sintegersnn$\-/graded right $\Galias$\-/module object in $\context$ which implies that the two morphisms
\begin{IEEEeqnarray*}{rCl}
  \IEEEeqnarraymulticol{3}{l}{
    \betteractionalias{\leftlength+\midlength}{\rightlength}{\Glayer}\Scomposition (\betteractionalias{\leftlength}{\midlength}{\Glayer}\Smonoidalproduct\SidentityO{\betterobjalias{\rightlength}{\TlayerX{\Glayer-\leftlength-\midlength}}})
  }\\
\hspace{2em}  &=&  \GactionOXX{\Glayer}{\TllX{\themod}{\leftlength+\midlength}{\Glayer}}{\TllX{\themod}{\rightlength}{\TlayerX{\Glayer-\leftlength-\midlength}}}\\
  &&\hspace{5em}{}\Scomposition (\GactionOXX{\Glayer}{\TllX{\themod}{\leftlength}{\Glayer}}{\TllX{\themod}{\midlength}{\TlayerX{\Glayer-\leftlength}}}\Smonoidalproduct \SidentityO{\GobjX{\TllX{\themod}{\rightlength}{\TlayerX{\Glayer-\leftlength-\midlength}}}})
\end{IEEEeqnarray*}
and
\begin{IEEEeqnarray*}{rCl}
  \IEEEeqnarraymulticol{3}{l}{
    \betteractionalias{\leftlength}{\midlength+\rightlength}{\Glayer}\Scomposition (\SidentityO{\bettermodobjalias{\leftlength}{\Glayer}}\Smonoidalproduct\bettermultalias{\midlength}{\rightlength}{\TlayerX{\Glayer-\leftlength}})
  }\\
\hspace{2em}  &=&\GactionOXX{\Glayer}{\TllX{\themod}{\leftlength}{\Glayer}}{\TllX{\themod}{\midlength+\rightlength}{\TlayerX{\Gpos-\leftlength}}}\\
  &&\hspace{5em}{}\Scomposition (\SidentityO{\GmodobjOX{\Glayer}{\TllX{\themod}{\leftlength}{\Glayer}}}\Smonoidalproduct \GmultXX{\TllX{\themod}{\midlength}{\TlayerX{\Glayer-\leftlength}}}{\TllX{\themod}{\rightlength}{\TlayerX{\Glayer-\leftlength-\midlength}}})
\end{IEEEeqnarray*}
are identical. Hence, comparing shows $\lhsstagefour\Scomposition\lhsstagetwonew=\rhsstagefour\Scomposition\rhsstagetwonew$ and thus the claim.
\end{proof}

 Lem\-ma~\hyperref[result:monoid_version-welldefinedness-object_level]{\ref*{result:monoid_version-welldefinedness}~\ref*{result:monoid_version-welldefinedness-object_level}} claims  that the morphism $\Sxfromto{\newunitX{0}=(\GunitX{0})^{\Smonoidalproduct\themod}}{\Smonoidalunit}{(\GobjX{0})^{\Smonoidalproduct\themod}}$ is the $0$\-/component of the unit of the alleged $\Sintegersnn$\-/graded monoid object $\ThlfunctorOC{\themod}{\context}(\Galias)$ in $\context$. In order for that to be true, $\newunitX{0}$ would  have to be a morphism $\Sfromto{\Smonoidalunit}{\newobjX{0}=\bigotimes_{\Glayer=1}^{\themod}\GobjX{\TllX{\themod}{0}{\Glayer}}}$ in particular. And, the objects $(\GobjX{0})^{\Smonoidalproduct\themod}$ and $\bigotimes_{\Glayer=1}^{\themod}\GobjX{\TllX{\themod}{0}{\Glayer}}$ are indeed one and the same.
 \begin{lemma}
   \label{result:magic_numbers-zero}
  $\TllX{\themod}{0}{\Glayer}=0$ for any $\Glayer\in\Tcg$.
\end{lemma}
\begin{proof}
  Since $0=(0-1)\themod+\themod$ and thus $\TsliceX{0}=0$ and $\TlayerX{0}=\themod$ the definition  $\TllX{\themod}{0}{\Glayer}=\TsliceX{0}-1+\Szeta{\Glayer}{\TlayerX{0}}$ proves the claim.
\end{proof}

\newcommand{\luperm}{\Twrperm{\themod}{0}}
\newcommand{\ruperm}{\Twrperm{\themod}{\Glength}}
\newcommand{\lustageone}{u}
\newcommand{\lustageonenew}{\tilde{b}}
\newcommand{\lustagetwo}{b}
\newcommand{\lustagetwonew}{\tilde{u}}
\newcommand{\lustagethree}{v}
\newcommand{\rustageone}{u}
\newcommand{\rustageonenew}{\tilde{b}}
\newcommand{\rustagetwo}{b}
\newcommand{\rustagetwonew}{\tilde{u}}
\newcommand{\rustagethree}{v}
\begin{lemma}
  \label{result:main_construction-welldefinedness-unitality}
  For any $\Glength\in\Sintegersnn$
  \begin{enumerate}
  \item\label{result:main_construction-welldefinedness-unitality-1} $\newactionXX{\Glength}{0}\Scomposition (\SidentityO{\newmodobjX{\Glength}}\Smonoidalproduct\newunitX{0})=\SidentityO{\newmodobjX{\Glength}}$.
  \item\label{result:main_construction-welldefinedness-unitality-2} $\newmultXX{0}{\Glength}\Scomposition (\newunitX{0}\Smonoidalproduct\SidentityO{\newobjX{\Glength}}) =\SidentityO{\newobjX{\Glength}}$.
  \end{enumerate}
 \end{lemma}
 \begin{proof}
   \begin{enumerate}[wide]
   \item Using the abbreviations
\begin{IEEEeqnarray*}{rCl}
  \rustageone  &\Seqpd &\textstyle \left(\bigotimes_{\Glayer=1}^{\themod}\SidentityO{\bettermodobjalias{\Glength}{\Glayer}}\right)
  \Smonoidalproduct\left((\GunitX{0})^{\Smonoidalproduct\themod}\right),
  \\
  \rustagetwo  &\Seqpd& \SbraidingM{\modseqalias{\Glength}\concatenationX\seqalias{0}}{\ruperm}
  \\
  \rustagethree  &\Seqpd& \textstyle\bigotimes_{\Glayer=1}^{\themod} \betteractionalias{\Glength}{0}{\Glayer},
\end{IEEEeqnarray*}
this means showing
\begin{IEEEeqnarray*}{rCl}
\rustagethree\Scomposition \rustagetwo\Scomposition\rustageone = \textstyle\bigotimes_{\Glayer=1}^{\themod}\SidentityO{\bettermodobjalias{\Glength}{\Glayer}}.
\end{IEEEeqnarray*}
Once more the first step towards proving this will be to give morphisms  $\rustageonenew$,  $\rustagetwonew$ of $\context$ with  $\rustagetwo\Scomposition \rustageone=\rustagetwonew\Scomposition \rustageonenew$. With those at hand, it will then be enough to show that each of  $\rustageonenew$ and  $\rustagethree\Scomposition\rustagetwonew$ is equal to $\bigotimes_{\Glayer=1}^{\themod}\SidentityO{\bettermodobjalias{\Glength}{\Glayer}}$.
\par
\emph{Step~2.1: Moving the isomorphism.} If $(\Smonoidalunit,\ldots,\Smonoidalunit)$ has $\themod$ entries and if
\begin{IEEEeqnarray*}{rCl}
  \rustageonenew &\Seqpd & \SbraidingM{\modseqalias{\Glength}\concatenationX(\Smonoidalunit,\ldots,\Smonoidalunit)}{\ruperm},
  \\
  \rustagetwonew &\Seqpd & \textstyle\bigotimes_{\Glayer=1}^{\themod} (\SidentityO{\bettermodobjalias{\Glength}{\Glayer}}\Smonoidalproduct \GunitX{0}),
\end{IEEEeqnarray*}
then  $\rustagetwo\Scomposition \rustageone=\rustagetwonew\Scomposition \rustageonenew$
by Re\-mark~\hyperref[result:main-lemma-symmetry-properties-naturality]{\ref*{result:main-lemma-symmetry-properties}~\ref*{result:main-lemma-symmetry-properties-naturality}}. 
\par
\emph{Step~2.2: Comparing the isomorphism to the identity.} If $(0,\ldots,0)$ and $(1,\ldots,1)$ each have $\themod$ entries, then, using Re\-mark~\hyperref[result:main-lemma-symmetry-properties-operadicity]{\ref*{result:main-lemma-symmetry-properties}~\ref*{result:main-lemma-symmetry-properties-operadicity}}, one sees that  $\rustageonenew=\SbraidingM{\modseqalias{\Glength}}{\SpermblockingX{(1,\ldots,1,0,\ldots,0)}{\ruperm}}$. According to Lem\-ma~\hyperref[result:main-lemma-helper-permutation-identities-2]{\ref*{result:main-lemma-helper-permutation-identities}~\ref*{result:main-lemma-helper-permutation-identities-2}} this proves  $\rustageonenew=\bigotimes_{\Glayer=1}^{\themod}\SidentityO{\bettermodobjalias{\Glength}{\Glayer}}$.
\par
\emph{Step~2.3: Comparing the remainder to the identity.} 
Lastly, 
\begin{IEEEeqnarray*}{rCl}
\textstyle  \rustagethree\Scomposition\rustagetwonew&=&\textstyle\bigotimes_{\Glayer=1}^{\themod}\left(\betteractionalias{\Glength}{0}{\Glayer}\Scomposition \left(\SidentityO{\bettermodobjalias{\Glength}{\Glayer}}\Smonoidalproduct\GunitX{0}\right)\right)
\end{IEEEeqnarray*}
is equal to $\bigotimes_{\Glayer=1}^{\themod}\SidentityO{\bettermodobjalias{\Glength}{\Glayer}}$ since the assumption that $\GmodO{\Glayer}$ is an $\Sintegersnn$\-/graded right $\Galias$\-/monoid object in $\context$ ensures that for any $\Glayer\in\Tcg$  the morphism
\begin{IEEEeqnarray*}{rCl}
  \betteractionalias{\Glength}{0}{\Glayer}\Scomposition (\SidentityO{\bettermodobjalias{\Glength}{\Glayer}}\Smonoidalproduct\GunitX{0})&=&\GactionOXX{\Glayer}{\TllX{\themod}{\Glength}{\Glayer}}{0}\Scomposition (\SidentityO{\GmodobjOX{\Glayer}{\TllX{\themod}{\Glength}{\Glayer}}}\Smonoidalproduct\GunitX{0})
\end{IEEEeqnarray*}
is equal to $\SidentityO{\bettermodobjalias{\Glength}{\Glayer}}=\SidentityO{\GmodobjOX{\Glayer}{\TllX{\themod}{\Glength}{\Glayer}}}$.
   \item The proof is verry similar to that of \ref{result:main_construction-welldefinedness-unitality-1}. If now, instead,
\begin{IEEEeqnarray*}{rClCrCl}
  \lustageone  &\Seqpd &\textstyle \left((\GunitX{0})^{\Smonoidalproduct\themod}\right)\Smonoidalproduct\left(\bigotimes_{\Glayer=1}^{\themod}\SidentityO{\betterobjalias{\Glength}{\Glayer}}\right)
  \\
  \lustagetwo  &\Seqpd&  \SbraidingM{\seqalias{0}\concatenationX\seqalias{\Glength}}{\luperm}   \\
  \lustagethree  &\Seqpd& \textstyle\bigotimes_{\Glayer=1}^{\themod} \bettermultalias{0}{\Glength}{\Glayer}, 
\end{IEEEeqnarray*}
then what must be proved is that
\begin{IEEEeqnarray*}{rCl}
  \lustagethree\Scomposition \lustagetwo\Scomposition\lustageone&=&\textstyle\bigotimes_{\Glayer=1}^{\themod}\SidentityO{\betterobjalias{\Glength}{\Glayer}}.
\end{IEEEeqnarray*}
This will be accomplished by giving  morphisms $\lustageonenew$, $\lustagetwonew$ with $\lustagetwo\Scomposition \lustageone=\lustagetwonew\Scomposition \lustageonenew$ and $\lustageonenew=\lustagethree\Scomposition\lustagetwonew= \bigotimes_{\Glayer=1}^{\themod}\SidentityO{\betterobjalias{\Glength}{\Glayer}}$.
\par
\emph{Step~2.1: Moving the isomorphisms.} Applying Re\-mark~\hyperref[result:main-lemma-symmetry-properties-naturality]{\ref*{result:main-lemma-symmetry-properties}~\ref*{result:main-lemma-symmetry-properties-naturality}} yields $\lustagetwo\Scomposition \lustageone=\lustagetwonew\Scomposition \lustageonenew$ for
\begin{IEEEeqnarray*}{rClCrCl}
  \lustageonenew &\Seqpd & \SbraidingM{(\Smonoidalunit,\ldots,\Smonoidalunit)\concatenationX\seqalias{\Glength}}{\luperm},
  \\
  \lustagetwonew &\Seqpd & \textstyle\bigotimes_{\Glayer=1}^{\themod} (\GunitX{0}\Smonoidalproduct \SidentityO{\betterobjalias{\Glength}{\Glayer}}).
\end{IEEEeqnarray*}
\par
\emph{Step~2.2: Comparing the isomorphisms to the identity.} From Re\-mark~\hyperref[result:main-lemma-symmetry-properties-operadicity]{\ref*{result:main-lemma-symmetry-properties}~\ref*{result:main-lemma-symmetry-properties-operadicity}} it follows that $\lustageonenew=\SbraidingM{\seqalias{\Glength}}{\SpermblockingX{(0,\ldots,0,1,\ldots,1)}{\luperm}}$  and thus  $\lustageonenew=\bigotimes_{\Glayer=1}^{\themod}\SidentityO{\betterobjalias{\Glength}{\Glayer}}$ by Lem\-ma~\hyperref[result:main-lemma-helper-permutation-identities-2]{\ref*{result:main-lemma-helper-permutation-identities}~\ref*{result:main-lemma-helper-permutation-identities-2}}.
\par
\emph{Step~2.3: Comparing the remainders to the identity.} Finally, 
\begin{IEEEeqnarray*}{rCl}
\textstyle  \lustagethree\Scomposition\lustagetwonew&=&\textstyle\bigotimes_{\Glayer=1}^{\themod}\left(\bettermultalias{0}{\Glength}{\Glayer}\Scomposition \left(\GunitX{0}\Smonoidalproduct\SidentityO{\betterobjalias{\Glength}{\Glayer}}\right)\right)
\end{IEEEeqnarray*}
equals $\bigotimes_{\Glayer=1}^{\themod}\SidentityO{\betterobjalias{\Glength}{\Glayer}}$ since $\Galias$ being an $\Sintegersnn$\-/graded monoid object in $\context$ ensures that for any $\Glayer\in\Tcg$ 
\begin{IEEEeqnarray*}{rCl}
  \bettermultalias{0}{\Glength}{\Glayer}\Scomposition (\GunitX{0}\Smonoidalproduct\SidentityO{\betterobjalias{\Glength}{\Glayer}})&=&\GmultXX{0}{\TllX{\themod}{\Glength}{\Glayer}}\Scomposition (\GunitX{0}\Smonoidalproduct\SidentityO{\GobjX{\TllX{\themod}{\Glength}{\Glayer}}})
\end{IEEEeqnarray*}
is equal to $\SidentityO{\betterobjalias{\Glength}{\Glayer}}=\SidentityO{\GobjX{\TllX{\themod}{\Glength}{\Glayer}}}$. \qedhere
   \end{enumerate}
\end{proof}

\begin{proof}[Proof of Lemma~\ref*{result:monoid_version-welldefinedness}~\ref*{result:monoid_version-welldefinedness-object_level}]
Since $(\GmodO{\Glayer})_{\Glayer\in \Tcg}$ was arbitrary and since  $\Galias$ is itself an $\Sintegersnn$\-/graded right $\Galias$\-/module object in $\context$ it is possible to specialize to the case  where $\GmodO{\Glayer}=\Galias$ for each $\Glayer\in\Tcg$. Then, actually, $\newmodobj=\newobj$ and $\newaction=\newmult$ since $\GmodobjO{\Glayer}=\Gobj$ and  $\GactionO{\Glayer}=\Gmult$  for each $\Glayer\in\Tcg$. Hence,
  Lem\-ma~\ref{result:main_construction-welldefinedness-associativity} yields
  \begin{IEEEeqnarray*}{rCl}
  \newmultXX{\leftlength+\midlength}{\rightlength}\Scomposition (\newmultXX{\leftlength}{\midlength}\Smonoidalproduct \SidentityO{\newobjX{\rightlength}}) =\newmultXX{\leftlength}{\midlength+\rightlength}\Scomposition (\SidentityO{\newobjX{\leftlength}}\Smonoidalproduct \newmultXX{\midlength}{\rightlength})
\end{IEEEeqnarray*}
for any elements $\leftlength,\midlength,\rightlength$ of $\Sintegersnn$.
Likewise, Part~\ref{result:main_construction-welldefinedness-unitality-1} of Lem\-ma~\ref{result:main_construction-welldefinedness-unitality} gives
\begin{IEEEeqnarray*}{rCl}
  \newmultXX{\Glength}{0}\Scomposition(\SidentityO{\newobjX{\Glength}}\Smonoidalproduct\newunitX{0}).
\end{IEEEeqnarray*}
Given that also $\newmultXX{0}{\Glength}\Scomposition (\newunitX{0}\Smonoidalproduct\SidentityO{\newobjX{\Glength}}) =\SidentityO{\newobjX{\Glength}}$ by Part~\ref{result:main_construction-welldefinedness-unitality-2} of the same lemma, this confirms that $\ThlfunctorOC{\themod}{\context}(\Galias)=(\newobj,\newmult)$ is an $\Sintegersnn$\-/graded monoid object in $\context$ and that $\newunitX{0}=(\GunitX{0})^{\Smonoidalproduct\themod}$  is the $0$\-/component of its unit. 
\end{proof}

\begin{proof}[Proof of Lemma~\ref*{result:module_version-welldefinedness}~\ref*{result:module_version-welldefinedness-object_level}]
  Follows immediately from   Lem\-ma~\ref{result:main_construction-welldefinedness-associativity} and Lem\-ma~\hyperref[result:main_construction-welldefinedness-unitality-1]{\ref*{result:main_construction-welldefinedness-unitality}~\ref*{result:main_construction-welldefinedness-unitality-1}}.
\end{proof}
}

  \subsubsection{Well-definedness on the morphism level}
  \label{division:the_construction-welldefinedness-welldefinedness_on_the_morphism_level}
  {
    What the previous section did for the parts  \ref*{result:monoid_version-welldefinedness-object_level} of Lem\-ma~\ref*{result:monoid_version-welldefinedness} and Lem\-ma~\ref*{result:module_version-welldefinedness}, the present one aims to accomplish for the parts \ref*{result:monoid_version-welldefinedness-morphism_level}.
    \par
    \newcommand{\leftlength}{\GlengthI{1}}
    \newcommand{\rightlength}{\GlengthI{2}}
\newcommand{\domtuple}{X}
\newcommand{\domtupleX}[1]{\domtuple_{#1}}    \newcommand{\codtuple}{Y}
\newcommand{\codtupleX}[1]{\codtuple_{#1}}
    \newcommand{\morphalias}[1]{\tilde{\varphi}(#1)}
    \newcommand{\doublemorphalias}[1]{\bar{\varphi}(#1)}
    Let $(\Gdomobj,\Gdommult)\Seqpd \Gdomalias$ and $(\Gcodobj,\Gcodmult)\Seqpd \Gcodalias$ be any $\Sintegersnn$\-/graded monoid objects in $\context$ and let  $(\newdomobj,\newdommult)\Seqpd \ThlfunctorOC{\themod}{\context}(\Gdomalias)$ and $(\newcodobj,\newcodmult)\Seqpd \ThlfunctorOC{\themod}{\context}(\Gcodalias)$. Let $\GdomunitX{0}$ and $\GcodunitX{0}$ be the $0$\-/components of the respective units of $\Gdomalias$ and $\Gcodalias$. And, let $\newdomunitX{0}$ and $\newcodunitX{0}$ be those of $\ThlfunctorOC{\themod}{\context}(\Gdomalias)$ and $\ThlfunctorOC{\themod}{\context}(\Gcodalias)$, respectively.  Moreover, let $\Gmorph$ be any morphism $\Sfromto{\Gdomalias}{\Gcodalias}$ of $\Sintegersnn$\-/graded monoid objects in $\context$, and let $\newmorph\Seqpd\ThlfunctorOC{\themod}{\context}(\Gmorph)$. Furthermore, for each $\Glayer\in\Tcg$ let $\GdommodO{\Glayer}=(\GdommodobjO{\Glayer},\GdomactionO{\Glayer})$ and $\GcodmodO{\Glayer}=(\GcodmodobjO{\Glayer},\GcodactionO{\Glayer})$ be any $\Sintegersnn$\-/graded right module objects in $\context$ over $\Gdomalias$ and $\Gcodalias$, respectively. And, let $(\newdommodobj,\newdomaction)\Seqpd \ThlfunctorOCO{\themod}{\context}{\Gdomalias}((\GdommodO{\Glayer})_{\Glayer\in \Tcg})$ and $(\newcodmodobj,\newcodaction)\Seqpd \ThlfunctorOCO{\themod}{\context}{\Gcodalias}((\GcodmodO{\Glayer})_{\Glayer\in \Tcg})$. Finally, for each $\Glayer\in\Tcg$, let $\GmodmorphO{\Glayer}$ be any morphism $\Sfromto{\GdommodobjO{\Glayer}}{\GcodmodobjO{\Glayer}}$ of $\Sintegersnn$\-/graded $\context$\-/objects such that for any elements $\leftlength,\rightlength$ of $\Sintegersnn$
    \begin{IEEEeqnarray*}{rCl}
     \GmodmorphOX{\Glayer}{\leftlength+\rightlength}\Scomposition\GdomactionOXX{\Glayer}{\leftlength}{\rightlength} &=&\GcodactionOXX{\Glayer}{\leftlength}{\rightlength}\Scomposition \left(\GmodmorphOX{\Glayer}{\leftlength}\Smonoidalproduct\GmorphX{\rightlength}\right).\IEEEyesnumber\label{eq:main_functor-module_version-morphism_level-0}
   \end{IEEEeqnarray*}
If  $\newmodmorphX{\Glength}\Seqpd \bigotimes_{\Glayer=1}^{\themod}\GmodmorphOX{\Glayer}{\TllX{\themod}{\Glength}{\Glayer}}$ for any $\Glength\in\Sintegersnn$, then $\newmodmorph$ is a morphism $\Sfromto{\newdommodobj}{\newcodmodobj}$ of $\Sintegersnn$\-/graded $\context$\-/objects.
\begin{lemma}
  \label{result:main_construction-welldefinedness-morphism_level-equivariance}
     For any elements $\leftlength,\rightlength$ of $\Sintegersnn$
     \begin{IEEEeqnarray*}{rCl}
       \newmodmorphX{\leftlength+\rightlength}\Scomposition \newdomactionXX{\leftlength}{\rightlength}=\newcodactionXX{\leftlength}{\rightlength}\Scomposition (\newmodmorphX{\leftlength}\Smonoidalproduct\newmorphX{\rightlength}).
     \end{IEEEeqnarray*}
   \end{lemma}
   \begin{proof}
Let the $2\themod$\-/tuples $\domtuple$ and $\codtuple$ of objects of $\context$ be defined as follows. For each $\Gpos\in \SYnumbers{2\themod}$ let $\domtupleX{\Gpos}$ be $\GdommodobjOX{\Glayer}{\TllX{\themod}{\leftlength}{\TlayerX{\Gpos}}}$  if $\TsliceX{\Gpos}=1$ and $\GdomobjX{\TllX{\themod}{\rightlength}{\TlayerX{\Gpos}}}$ if $\TsliceX{\Gpos}=2$. Similarly, for any $\Gpos\in \SYnumbers{2\themod}$ let $\codtupleX{\Gpos}$  be $\GcodmodobjOX{\Glayer}{\TllX{\themod}{\leftlength}{\TlayerX{\Gpos}}}$  if  $\TsliceX{\Gpos}=1$ and $\GcodobjX{\TllX{\themod}{\rightlength}{\TlayerX{\Gpos}}}$ if $\TsliceX{\Gpos}=2$.
    Then, by Re\-mark~\hyperref[result:main-lemma-symmetry-properties-naturality]{\ref*{result:main-lemma-symmetry-properties}~\ref*{result:main-lemma-symmetry-properties-naturality}}
    \begin{IEEEeqnarray*}{rCl}
      \IEEEeqnarraymulticol{3}{l}{ \SbraidingM{\codtuple}{\Twrperm{\themod}{\leftlength}}\Scomposition(\newmodmorphX{\leftlength}\Smonoidalproduct\newmorphX{\rightlength})      }\\
      \hspace{5em}      &=&\textstyle\left(\bigotimes_{\Glayer=1}^{\themod}\left(\GmodmorphOX{\Glayer}{\TllX{\themod}{\leftlength}{\Glayer}}\Smonoidalproduct\GmorphX{\TllX{\themod}{\rightlength}{\TlayerX{\Glayer-\leftlength}}}\right)\right)\Scomposition\SbraidingM{\domtuple}{\Twrperm{\themod}{\leftlength}}.
    \end{IEEEeqnarray*}
    since 
   $\newmorphX{\rightlength}=\bigotimes_{\Glayer=1}^{\themod}\GmorphX{\TllX{\themod}{\rightlength}{\Glayer}}$.  For any $\Glayer\in\Tcg$ the assumption 
\eqref{eq:main_functor-module_version-morphism_level-0} moreover implies
    \begin{IEEEeqnarray*}{rCl}
      \IEEEeqnarraymulticol{3}{l}{ \textstyle\GcodactionOXX{\Glayer}{\TllX{\themod}{\leftlength}{\Glayer}}{\TllX{\themod}{\rightlength}{\TlayerX{\Glayer-\leftlength}}}\Scomposition \left(\GmodmorphOX{\Glayer}{\TllX{\themod}{\leftlength}{\Glayer}}\Smonoidalproduct\GmorphX{\TllX{\themod}{\rightlength}{\TlayerX{\Glayer-\leftlength}}}\right)
      }\\      \hspace{10em}&=&\textstyle\GmodmorphOX{\Glayer}{\TllX{\themod}{\leftlength+\rightlength}{\Glayer}}\Scomposition \GdomactionOXX{\Glayer}{\TllX{\themod}{\leftlength}{\Glayer}}{\TllX{\themod}{\rightlength}{\TlayerX{\Glayer-\leftlength}}}.
    \end{IEEEeqnarray*}
    Thus, by $\newcodactionXX{\leftlength}{\rightlength}=\bigotimes_{\Glayer=1}^{\themod}\GcodactionOXX{\Glayer}{\TllX{\themod}{\leftlength}{\Glayer}}{\TllX{\themod}{\rightlength}{\TlayerX{\Glayer-\leftlength}}}\Scomposition \SbraidingM{\codtuple}{\Twrperm{\themod}{\leftlength}}$,
    \begin{IEEEeqnarray*}{rCl}
      \IEEEeqnarraymulticol{3}{l}{ \newcodactionXX{\leftlength}{\rightlength}\Scomposition(\newmodmorphX{\leftlength}\Smonoidalproduct\newmorphX{\rightlength})
      }
      \\ \hspace{1em}
      &=&\textstyle \left(\bigotimes_{\Glayer=1}^{\themod}\GmodmorphOX{\Glayer}{\TllX{\themod}{\leftlength+\rightlength}{\Glayer}}\Scomposition \GdomactionOXX{\Glayer}{\TllX{\themod}{\leftlength}{\Glayer}}{\TllX{\themod}{\rightlength}{\TlayerX{\Glayer-\leftlength}}}\right)\Scomposition \SbraidingM{\domtuple}{\Twrperm{\themod}{\leftlength}}\\
&=&\newmodmorphX{\leftlength+\rightlength}\Scomposition \newdomactionXX{\leftlength}{\rightlength}
\end{IEEEeqnarray*}
since $\newdomactionXX{\leftlength}{\rightlength}=\bigotimes_{\Glayer=1}^{\themod}\GdomactionOXX{\Glayer}{\TllX{\themod}{\leftlength}{\Glayer}}{\TllX{\themod}{\rightlength}{\TlayerX{\Glayer-\leftlength}}}\Scomposition \SbraidingM{\domtuple}{\Twrperm{\themod}{\leftlength}}$.
  \end{proof}
  \begin{lemma}
    \label{result:main_construction-welldefinedness-morphism_level-unitality}
    $\newmorphX{0}\Scomposition \newdomunitX{0}=\newcodunitX{0}$ .
  \end{lemma}
  \begin{proof}
    By definition, $\newmorphX{0}=\bigotimes_{\Glayer=1}^{\themod}\GmorphX{\TllX{\themod}{0}{\Glayer}}=(\GmorphX{0})^{\Smonoidalproduct\themod}$ and $\newdomunitX{0}= (\GdomunitX{0})^{\Smonoidalproduct\themod}$ and $\newcodunitX{0}=(\GcodunitX{0})^{\Smonoidalproduct\themod}$. The assumption that $\Gmorph$ is a morphism $\Sfromto{\Gdomalias}{\Gcodalias}$ of $\Sintegersnn$\-/graded monoid objects in $\context$ ensures $\GmorphX{0}\Scomposition\GdomunitX{0}=\GcodunitX{0}$. Hence, $\newmorphX{0}\Scomposition \newdomunitX{0}=(\GmorphX{0})^{\Smonoidalproduct\themod}\Scomposition(\GdomunitX{0})^{\Smonoidalproduct\themod}=(\GmorphX{0}\Scomposition\GdomunitX{0})^{\Smonoidalproduct\themod}=(\GcodunitX{0})^{\Smonoidalproduct\themod}=\newcodunitX{0}$. 
  \end{proof}

  \begin{proof}[Proof of Lemma~\ref*{result:monoid_version-welldefinedness}~\ref*{result:monoid_version-welldefinedness-morphism_level}]
    Since $(\GdommodO{\Glayer})_{\Glayer\in\Tcg}$ was arbitrary, one may in particular choose $\GdommodO{\Glayer}$ as  $\Gdomalias$, seen as an $\Sintegersnn$\-/graded right module  over itself, for every $\Glayer\in \Tcg$. Likewise, the above  applies especially in the case where $\GcodmodO{\Glayer}=\Gcodalias$ for each $\Glayer\in\Tcg$. Then $\Gmorph$ is a morphism $\Sfromto{\GdommodobjO{\Glayer}}{\GcodmodobjO{\Glayer}}$ of $\Sintegersnn$\-/graded $\context$\-/objects for every $\Glayer\in\Tcg$. For any $\Glayer\in\Tcg$, if $\Gmorph$ assumes the role of $\GmodmorphO{\Glayer}$, then for any elements $\leftlength,\rightlength$ of $\Sintegersnn$ equation \eqref{eq:main_functor-module_version-morphism_level-0} becomes
    \begin{IEEEeqnarray*}{rCl}
      \GmorphX{\leftlength+\rightlength}\Scomposition \GdommultXX{\leftlength}{\rightlength}=\GcodmultXX{\leftlength}{\rightlength}\Scomposition (\GmorphX{\leftlength}\Smonoidalproduct\GmorphX{\rightlength})
    \end{IEEEeqnarray*}
    since $\GdomactionO{\Glayer}=\Gdommult$ and $\GcodactionO{\Glayer}=\Gcodmult$. And $\Gmorph$, being a morphism $\Sfromto{\Gdomalias}{\Gcodalias}$  of $\Sintegersnn$\-/graded monoid objects in $\context$ does satisfy this condition. Hence, $\Gmorph$ is an admissible choice of $\GmodmorphO{\Glayer}$ for every $\Glayer\in\Tcg$. Thus, Lem\-ma~\ref{result:main_construction-welldefinedness-morphism_level-equivariance} is applicable and yields for any elements $\leftlength,\rightlength$ of $\Sintegersnn$
         \begin{IEEEeqnarray*}{rCl}
       \newmorphX{\leftlength+\rightlength}\Scomposition \newdommultXX{\leftlength}{\rightlength}=\newcodmultXX{\leftlength}{\rightlength}\Scomposition (\newmorphX{\leftlength}\Smonoidalproduct\newmorphX{\rightlength}).
     \end{IEEEeqnarray*}
     because $\newdommodobj=\newdomobj$ and $\newdomaction=\newdommult$, because $\newcodmodobj=\newcodobj$ and  $\newcodaction=\newcodmult$, and because $\newmodmorph=\newmorph$. Together with Lem\-ma~\ref{result:main_construction-welldefinedness-morphism_level-unitality} this proves that $\newmorph$ is a morphism $\Sfromto{\ThlfunctorOC{\themod}{\context}(\Gdomalias)}{\ThlfunctorOC{\themod}{\context}(\Gcodalias)}$ of $\Sintegersnn$\-/graded monoid objects in $\context$.
  \end{proof}
  \begin{proof}[Proof of Lemma~\ref*{result:module_version-welldefinedness}~\ref*{result:module_version-welldefinedness-morphism_level}]
    As $\Gcodalias$ and $\Gmorph$ were arbitrary, the above covers in particular the  case where $\Gcodalias=\Gdomalias$ and  $\Gmorph=\SidentityO{\Gdomobj}$. For each $\Glayer\in\Tcg$ then both $\GdommodO{\Glayer}$ and $\GcodmodO{\Glayer}$ are $\Sintegersnn$\-/graded    right $\Gdomalias$\-/module objects in $\context$. And for each $\Glayer\in \Tcg$ and any elements $\leftlength,\rightlength$ of $\Sintegersnn$ the assumption \eqref{eq:main_functor-module_version-morphism_level-0} simplifies to
    \begin{IEEEeqnarray*}{rCl}      \GmodmorphOX{\Glayer}{\leftlength+\rightlength}\Scomposition\GdomactionOXX{\Glayer}{\leftlength}{\rightlength} &=&\GcodactionOXX{\Glayer}{\leftlength}{\rightlength}\Scomposition \left(\GmodmorphOX{\Glayer}{\leftlength}\Smonoidalproduct\SidentityO{\GdomobjX{\rightlength}}\right).
    \end{IEEEeqnarray*}
    In other words,  for each $\Glayer\in \Tcg$ what is required of $\GmodmorphO{\Glayer}$ is that $\GmodmorphO{\Glayer}$ be a morphism $\Sfromto{\GdommodO{\Glayer}}{\GcodmodO{\Glayer}}$ of $\Sintegersnn$\-/graded right $\Gdomalias$\-/module objects in $\context$. In that case  Lem\-ma~\ref{result:main_construction-welldefinedness-morphism_level-equivariance} implies for any elements $\leftlength,\rightlength$ of $\Sintegersnn$
    \begin{IEEEeqnarray*}{rCl}
             \newmodmorphX{\leftlength+\rightlength}\Scomposition \newdomactionXX{\leftlength}{\rightlength}=\newcodactionXX{\leftlength}{\rightlength}\Scomposition (\newmodmorphX{\leftlength}\Smonoidalproduct\SidentityO{\newdomobjX{\rightlength}})
           \end{IEEEeqnarray*}
           because $\newmorph=\SidentityO{\newdomobj}$. Since $\newmodmorph=\ThlfunctorOCO{\themod}{\context}{\Gdomalias}((\GmodmorphO{\Glayer})_{\Glayer\in\Tcg})$ this proves that $\ThlfunctorOCO{\themod}{\context}{\Gdomalias}((\GmodmorphO{\Glayer})_{\Glayer\in\Tcg})$ is a morphism $\Sfromto{\ThlfunctorOCO{\themod}{\context}{\Gdomalias}((\GdommodO{\Glayer})_{\Glayer\in\Tcg})}{\ThlfunctorOCO{\themod}{\context}{\Gdomalias}((\GcodmodO{\Glayer})_{\Glayer\in\Tcg})}$ of $\Sintegersnn$\-/graded right $\ThlfunctorOC{\themod}{\context}(\Gdomalias)$\-/module objects in $\context$.
  \end{proof}
  }

  \subsection{Functoriality}
   \label{division:the_construction-functoriality}
  The construction $\ThlfunctorOC{\themod}{\context}$   is functorial. This is already a property of the barebones version which operates on tuples of plain $\Sintegersnn$\-/graded $\context$\-/objects.
   \begin{lemma}
     \label{result:barebones_version-functorial}
The version of      $\ThlfunctorOC{\themod}{\context}$ from De\-fi\-ni\-tion~\ref{definition:main_functor-plain_object_version} is a functor  $\Sfromto{\SfunctorcatX{\Sintegersnn}{\context}^{\Ssetmonoidalproduct \themod}}{\SfunctorcatX{\Sintegersnn}{\context}}$.
     \end{lemma}
     \begin{proof}
       Clear by the interchange law between $\Smonoidalproduct$ and $\circ$ because $\context$ is a monoidal category.
     \end{proof}
The monoid and module versions of $\ThlfunctorOC{\themod}{\context}$ inherit this property.
  \begin{theorem}
    \label{result:construction-monoids_functorial}
 $\ThlfunctorOC{\themod}{\context}$ is an endofunctor of the category $\SmonfunctorcatX{\Sintegersnn}{\context}$ of $\Sintegersnn$\-/graded monoid objects in $\context$.
  \end{theorem}
  \begin{proof}
Since $\Sxfromto{\ThlfunctorOC{\themod}{\context}}{(\SfunctorcatX{\Sintegersnn}{\context})^{\Ssetmonoidalproduct\themod}}{\SfunctorcatX{\Sintegersnn}{\context}}$ is a functor by Lem\-ma~\ref{result:barebones_version-functorial}, so is its restriction $\Sfromto{\SfunctorcatX{\Sintegersnn}{\context}}{\SfunctorcatX{\Sintegersnn}{\context}}$ to the diagonal $\Sfromto{\SfunctorcatX{\Sintegersnn}{\context}}{(\SfunctorcatX{\Sintegersnn}{\context})^{\Ssetmonoidalproduct\themod}}$. Because  $\ThlfunctorOC{\themod}{\context}$ in the sense of De\-fi\-ni\-tion~\ref{definition:main_functor-monoid_version} is effectively a further restriction (to $\Sintegersnn$\-/graded $\context$\-/objects additionally equipped with a \enquote{multiplication}) of  this restriction it too must be a functor.
  \end{proof}
  \begin{proposition}
    \label{result:construction-modules-functorial}  For any $\Sintegersnn$\-/graded monoid object $\Galias$ in  $\context$ the module version
    $\ThlfunctorOCO{\themod}{\context}{\Galias}$ is a functor $\Sfromto{(\SmodulefunctorcatX{\Sintegersnn}{\Galias}{\Sintegersnn})^{\Ssetmonoidalproduct\themod}}{\SmodulefunctorcatX{\Sintegersnn}{\ThlfunctorOC{\themod}{\context}(\Galias)}{\Sintegersnn}}$.    
  \end{proposition}
  \begin{proof}
    Likewise, $\SmodulefunctorcatX{\Sintegersnn}{\Galias}{\Sintegersnn}$ is a restriction of $\Sxfromto{\ThlfunctorOC{\themod}{\context}}{(\SfunctorcatX{\Sintegersnn}{\context})^{\Ssetmonoidalproduct\themod}}{\SfunctorcatX{\Sintegersnn}{\context}}$ and thus functorial.
  \end{proof}
}

  \section{Varying the modulus}
  \label{division:varying_the_modulus}
  {
    \newcommand{\firstmod}{\themod_1}
    \newcommand{\secondmod}{\themod_2}
    \newcommand{\thirdmod}{\themod_3}
    \newcommand{\firstlayer}{\GlayerI{1}}
    \newcommand{\secondlayer}{\GlayerI{2}}
    \newcommand{\Galias}{\mathcal{A}}
    \newcommand{\Gobj}{A}
    \newcommand{\GobjX}[1]{\Gobj_{#1}}
    \newcommand{\Gmult}{m}
    \newcommand{\GmultX}[1]{\Gmult_{#1}}
    \newcommand{\GmultXX}[2]{\Gmult_{#1,#2}}
    \newcommand{\Gunit}{e}
    \newcommand{\GunitX}[1]{\Gunit_{#1}}
    Thus far, for each symmetric monoidal category $\context$ a family of endofunctors $\ThlfunctorOC{\themod}{\context}$ of $\SmonfunctorcatX{\Sintegersnn}{\context}$ indexed by positive integers $\themod\in\Sintegersp$ has been constructed. Sec\-tion~\ref{division:varying_the_modulus} asks about the monoid formed by all these functors under composition. More precisely, it is shown that the family $\ThlfunctorC{\context}$ can be given the structure $\TmodassocC{\context}$ of a normalized multiplicative action of $\Sintegersp$ on $\SmonfunctorcatX{\Sintegersnn}{\context}$. 
    
    \begin{definition}
      \newcommand{\dummytuple}{X}
      \newcommand{\dummytupleX}[1]{\dummytuple_{#1}}
          For any elements $\firstmod,\secondmod$  of $\Sintegersp$ and any $\Sintegersnn$\-/graded monoid object $\Galias$ in $\context$, with any underlying  $\Sintegersnn$\-/graded $\context$\-/object $\Gobj$, let the $\Sintegersnn$\-/indexed family  $\TmodassocCOX{\firstmod}{\secondmod}{\context}{\Galias}$ of morphisms of $\context$ be such that $\TmodassocCOXD{\firstmod}{\secondmod}{\context}{\Galias}{\Glength}\Seqpd \SbraidingM{\dummytuple}{\Punshuffle{\firstmod}{\secondmod}}$ for any $\Glength\in\Sintegersnn$, where $\dummytuple$ is the tuple of objects of $\context$ with $\dummytupleX{\Glayer}=\GobjX{\TllX{\secondmod}{\TllX{\firstmod}{\Glength}{\TsliceOX{\Glayer}{\secondmod}}}{\TlayerOX{\Glayer}{\secondmod}}}$ for any $\Glayer\in\SYnumbers{\firstmod\secondmod}$.
    \end{definition}

    \subsection{Well-definedness}
    In order to prove that $\TmodassocC{\context}$ consists of well\-/defined isomorphisms of $\Sintegersnn$\-/graded monoid objects in $\context$ two auxiliary results are needed, Lem\-ma\-ta~\ref{result:main-lemma-layer-lengths-composition-formula} and \ref{result:main-lemma-numerical-monoidality-permutation-identity} below. Their proofs themselves will use the following lemma.

\begin{lemma}
  \label{result:main-lemma-layer-lengths-further-properties}
    For any two elements $\Glength$ and $\Gpos$ of $\Sintegers$ the following are true.
  \begin{enumerate}
  \item\label{result:main-lemma-layer-lengths-further-properties-1} $1\leq \Gpos$ if and only if $1\leq \TsliceX{\Gpos}$.
  \item\label{result:main-lemma-layer-lengths-further-properties-2} $\Gpos\leq \Glength$ if and only if $\TsliceX{\Gpos}\leq \TllX{\themod}{\Glength}{\TlayerX{\Gpos}}$.
  \item\label{result:main-lemma-layer-lengths-further-properties-3}  $\TsliceX{\Gpos-\Glength}=\TsliceX{\Gpos}-\TllX{\themod}{\Glength}{\TlayerX{\Gpos}}$.
  \end{enumerate}
\end{lemma}
\begin{proof}
  If $\Gquotient\Seqpd \TsliceX{\Glength}$ and $\Gremainder\Seqpd \TlayerX{\Glength}$ and $\Gslice\Seqpd \TsliceX{\Gpos}$ and  $\Glayer\Seqpd\TlayerX{\Gpos}$, then $\TllX{\themod}{\Glength}{\Glayer}$ is $\Gquotient$ if $\Glayer\leq \Gremainder$ and $\Gquotient-1$ otherwise.
  \begin{enumerate}[wide]
  \item If $1\leq \Gslice$, then $0\leq (\Gslice-1)\themod$ and thus $1\leq (\Gslice-1)\themod+\Glayer=\Gpos $ by $1\leq \Glayer$. Conversely, if $\Gslice\leq 0$, then $\Gpos=(\Gslice-1)\themod+\Glayer\leq -\themod+\Glayer\leq 0$ by $\Glayer\leq \themod$.
  \item \emph{First implication.} First, suppose $\Gslice\leq \TllX{\themod}{\Glength}{\Glayer}$.
    If $\Glayer\leq \Gremainder$, then $\Gslice\leq \Gquotient$ by $\TllX{\themod}{\Glength}{\Glayer}=\Gquotient$. Thus $\Gpos=(\Gslice-1)\themod+\Glayer\leq (\Gquotient-1)\themod+\Glayer\leq (\Gquotient-1)\themod+\Gremainder=\Glength$ since $\Glayer\leq \Gremainder$.
    If, alternatively, $\Gremainder<\Glayer$, then $\Gslice\leq \Gquotient-1$ and thus $\Gpos=(\Gslice-1)\themod+\Glayer\leq (\Gquotient-2)\themod+\Glayer\leq (\Gquotient-1)\themod\leq (\Gquotient-1)\themod+\Gremainder=\Glength$ by $\Glayer\leq \themod$ and $0\leq \Gremainder$.
    \par
    \emph{Second implication.} 
    Now, conversely, assume  $\Gpos\leq \Glength$, which is to say $(\Gslice-1)\themod+\Glayer\leq (\Gquotient-1)\themod+\Gremainder$, i.e., $(\Gslice-\Gquotient)\themod\leq \Gremainder-\Glayer$.
    If $\Glayer\leq \Gremainder$, then $\Gslice\leq \Gquotient=\TllX{\themod}{\Glength}{\Glayer}$ since otherwise $1\leq \Gslice-\Gquotient$ and thus $\themod\leq  (\Gslice-\Gquotient)\themod\leq \Gremainder-\Glayer\leq \themod-1$ by $\Gremainder\leq \themod$ and $1\leq \Glayer$.
    If $\Gremainder<\Glayer$, instead, then $(\Gslice-\Gquotient)\themod<0$
    and thus $\Gslice<\Gquotient$. 
    Hence, $\Gslice\leq \Gquotient-1=\TllX{\themod}{\Glength}{\Glayer}$.
  \item     The fact that both $\Glayer$ and $\Gremainder$ are elements of $\Tcg$ implies $\TlayerX{\Glayer-\Gremainder}=\Glayer-\Gremainder+\Szeta{\Glayer}{\Gremainder}\themod$. Indeed, if $\Glayer\leq\Gremainder$, then $\TlayerX{\Glayer-\Gremainder}=\Glayer-\Gremainder+\themod$ since $-\themod+1\leq \Glayer-\Gremainder\leq 0$ by $1\leq \Glayer$ and $\Gremainder\leq\themod$. Likewise, if $\Gremainder< \Glayer$, then $\TlayerX{\Glayer-\Gremainder}=\Glayer-\Gremainder$  since $1\leq \Glayer-\Gremainder\leq\themod$ by $\Glayer\leq\themod$ and $1\leq \Gremainder$.
    \par
From    $\TlayerX{\Glayer-\Gremainder}=\Glayer-\Gremainder+\Szeta{\Glayer}{\Gremainder}\themod$ it follows that $\Glayer-\Gremainder=-\Szeta{\Glayer}{\Gremainder}\themod+\TlayerX{\Glayer-\Gremainder}$. Subtracting $(\Gquotient-1)\themod$ from both sides of this equation transforms the left hand side into  $\Glayer-\Glength$ and the right\-/hand side into $-(\Gquotient-1+\Szeta{\Glayer}{\Gremainder})\themod+\TlayerX{\Glayer-\Gremainder}$. Thus, $\Glayer-\Glength=-\TllX{\themod}{\Glength}{\Glayer}\themod+\TlayerX{\Glayer-\Gremainder}$.
    \par
    Adding $(\Gslice-1)\themod$ to this equation yields $\Gpos-\Glength=(\Gslice-\TllX{\themod}{\Glength}{\Glayer}-1)\themod+\TlayerX{\Glayer-\Gremainder}$. Because $\TlayerX{\Glayer-\Glength}\in \Tcg$ this proves $\TsliceX{\Gpos-\Glength}=\Gslice-\TllX{\themod}{\Glength}{\Glayer}$. 
    \qedhere
  \end{enumerate}
\end{proof}

    \begin{remark}
  \label{result:main-lemma-quotient-remainder-functions-composition-rules}
  For any elements $\firstmod,\secondmod$ of $\Sintegersp$ and any $\Gpos\in\Sintegers$
  \begin{enumerate}
  \item\label{result:main-lemma-quotient-remainder-functions-composition-rules-1} $    \TsliceOX{\Gpos}{\firstmod\secondmod}=\TsliceOX{\TsliceOX{\Gpos}{\firstmod}}{\secondmod}$.
  \item\label{result:main-lemma-quotient-remainder-functions-composition-rules-2} $\TlayerOX{\Gpos}{\firstmod\secondmod}=(\TlayerOX{\TsliceOX{\Gpos}{\firstmod}}{\secondmod}-1)\firstmod+\TlayerOX{\Gpos}{\firstmod}$.
  \end{enumerate}
\end{remark}
The first of the two announced auxiliary results is then a kind of composition law for the numbers of De\-fi\-ni\-tion~\ref{definition:magic-numbers}.
\begin{lemma}
  \label{result:main-lemma-layer-lengths-composition-formula}
      For any elements $\firstmod,\secondmod$ of $\Sintegersp$, any $\Glength\in\Sintegers$ and any $\Glayer\in \SYnumbers{\firstmod\secondmod}$
      \begin{IEEEeqnarray*}{rCl}
        \TllX{\firstmod\secondmod}{\Glength}{\Glayer}=\TllX{\secondmod}{\TllX{\firstmod}{\Glength}{\TlayerOX{\Glayer}{\firstmod}}}{\TsliceOX{\Glayer}{\firstmod}}.
      \end{IEEEeqnarray*}
    \end{lemma}
    \begin{proof}
      If $\firstlayer\Seqpd \TlayerOX{\Glayer}{\firstmod}$ and $\secondlayer\Seqpd \TsliceOX{\Glayer}{\firstmod}$, then $\Glayer=(\secondlayer-1)\firstmod+\firstlayer$. Thus Lem\-ma~\hyperref[result:main-lemma-layer-lengths-further-properties-3]{\ref*{result:main-lemma-layer-lengths-further-properties}~\ref*{result:main-lemma-layer-lengths-further-properties-3}} implies $\TsliceOX{\Glayer-\Glength}{\firstmod}=\secondlayer-\TllX{\firstmod}{\Glength}{\firstlayer}$. By applying the same lemma a second time it follows from this that $\TsliceOX{\TsliceOX{\Glayer-\Glength}{\firstmod}}{\secondmod}=\TsliceOX{\secondlayer}{\secondmod}-\TllX{\secondmod}{\TllX{\firstmod}{\Glength}{\firstlayer}}{\TlayerOX{\secondlayer}{\secondmod}}$. Since $1\leq \Glayer\leq \firstmod\secondmod$ and $\TllX{\themod}{\firstmod\secondmod}{\firstmod}=\secondmod$, Parts \ref{result:main-lemma-layer-lengths-further-properties-1} and \ref{result:main-lemma-layer-lengths-further-properties-2} of Lem\-ma~\ref{result:main-lemma-layer-lengths-further-properties}  guarantee  $1\leq \secondlayer\leq \secondmod$. Hence, $\TlayerOX{\secondlayer}{\secondmod}=\secondlayer$ and thus $\TsliceOX{\TsliceOX{\Glayer-\Glength}{\firstmod}}{\secondmod}=\TsliceOX{\secondlayer}{\secondmod}-\TllX{\secondmod}{\TllX{\firstmod}{\Glength}{\firstlayer}}{\secondlayer}$. According to Re\-mark~\ref{result:main-lemma-quotient-remainder-functions-composition-rules}, moreover, $\TsliceOX{\TsliceOX{\Glayer-\Glength}{\firstmod}}{\secondmod}=\TsliceOX{\Glayer-\Glength}{\firstmod\secondmod}$. Thus it has been shown that $\TllX{\secondmod}{\TllX{\firstmod}{\Glength}{\firstlayer}}{\secondlayer}=\TsliceOX{\secondlayer}{\secondmod}-\TsliceOX{\Glayer-\Glength}{\firstmod\secondmod}$. Since $\TsliceOX{\Glayer}{\firstmod\secondmod}=\TsliceOX{\secondlayer}{\secondmod}$ by Re\-mark~\ref{result:main-lemma-quotient-remainder-functions-composition-rules} and since  $\TllX{\firstmod\secondmod}{\Glength}{\Glayer}=\TsliceOX{\Glayer}{\firstmod\secondmod}-\TsliceOX{\Glayer-\Glength}{\firstmod\secondmod}$ by Lem\-ma~\hyperref[result:main-lemma-layer-lengths-further-properties-3]{\ref*{result:main-lemma-layer-lengths-further-properties}~\ref*{result:main-lemma-layer-lengths-further-properties-3}}  this proves the claim.
    \end{proof}
Likewise, the second prerequisite is a corresponding composition law for the permutations from Definition~\ref{definition:twisted_shuffle}.
    \begin{lemma}
      \label{result:main-lemma-numerical-monoidality-permutation-identity}
      For any elements $\firstmod,\secondmod$ of $\Sintegersp$ and any  $\Glength\in\Sintegers$
      \begin{IEEEeqnarray*}{rCl}
        \IEEEeqnarraymulticol{3}{l}{
          \textstyle        \SpermblockingX{2,\ldots,2}{\Punshuffle{\firstmod}{\secondmod}}\Scomposition \left(\bigotimes_{\firstlayer=1}^{\firstmod}\Twrperm{\secondmod}{\TllX{\firstmod}{\Glength}{\firstlayer}}\right)\Scomposition \SpermblockingX{\secondmod,\ldots,\secondmod}{\Twrperm{\firstmod}{\Glength}}
        }\\
\hspace{15em}        &=& \Twrperm{\firstmod\secondmod}{\Glength}\Scomposition (\Punshuffle{\firstmod}{\secondmod}\Smonoidalproduct \Punshuffle{\firstmod}{\secondmod}),
\end{IEEEeqnarray*}
where $(2,\ldots,2)$ has $\firstmod\secondmod$ many entries and $(\secondmod,\ldots,\secondmod)$ has $2\firstmod$ many. 
    \end{lemma}
    \begin{proof}
      \newcommand{\leftperm}{\rho}
      \newcommand{\rightperm}{\sigma}
      \newcommand{\dummyfirstlayer}{\tilde{\mu}_1}
      \newcommand{\helpername}{\nu}
      \newcommand{\modifiedfirstlayer}{\mu_1'}
      \newcommand{\modifiedsecondlayer}{\mu_2'}
      \newcommand{\modifiedlayer}{\mu'}
      \newcommand{\modifiedpos}{\Gpos'}            
      Let $\leftperm$ and $\rightperm$ denote the permutations on the left\-/hand respectively right\-/hand sides of the claimed identity.
      Given any $\Gpos\in \SYnumbers{2\firstmod\secondmod}$, there exist $\firstlayer\in\SYnumbers{\firstmod}$ and $\secondlayer\in\SYnumbers{\secondmod}$ such that $\Gpos$ is $(\firstlayer-1)\secondmod+\secondlayer$ or $\firstmod\secondmod+(\firstlayer-1)\secondmod+\secondlayer$. In order to prove $\leftperm(\Gpos)=\rightperm(\Gpos)$ one may distinguish these two cases.
      \par 
      \emph{Case~1.} First, let $\Gpos=(\firstlayer-1)\secondmod+\secondlayer$. If $\Glayer\Seqpd (\secondlayer-1)\firstmod+\firstlayer$, then $(\Punshuffle{\firstmod}{\secondmod}\Smonoidalproduct\Punshuffle{\firstmod}{\secondmod})(\Gpos)=\Punshuffle{\firstmod}{\secondmod}((\firstlayer-1)\secondmod+\secondlayer)=\Glayer$ since $\TsliceOX{\Gpos}{\firstmod\secondmod}=1$. In consequence, on the one hand, 
      \begin{IEEEeqnarray*}{rCl}
        \rightperm(\Gpos)&=&\Twrperm{\firstmod\secondmod}{\Glength}(\Glayer)\\
        &=&(\Punshuffle{2}{\firstmod\secondmod}\Scomposition (\SidentityO{\firstmod\secondmod}\Smonoidalproduct\Pcycle{\firstmod\secondmod}{\Glength}))(\Glayer)\\
        &=&\Punshuffle{2}{\firstmod\secondmod}((1-1)\firstmod\secondmod+\Glayer)\\
        &=&(\Glayer-1)2+1\IEEEyesnumber\label{eq:main-lemma-numerical-monoidality-permutation-identity-1}
      \end{IEEEeqnarray*}
      since $\Glayer\in\SYnumbers{\firstmod\secondmod}$.
      \par
      On the other hand, $\TsliceOX{\Gpos}{\secondmod}=\firstlayer$ and $\TlayerOX{\Gpos}{\secondmod}=\secondlayer$ and thus by Re\-mark~\hyperref[result:main-lemma-operad-helper-functions-constant-lengths-4]{\ref*{result:main-lemma-operad-helper-functions-constant-lengths}~\ref*{result:main-lemma-operad-helper-functions-constant-lengths-4}}
      \begin{IEEEeqnarray*}{rCl}
        (\SpermblockingX{\secondmod,\ldots,\secondmod}{\Twrperm{\firstmod}{\Glength}})(\Gpos)&=&(\Twrperm{\firstmod}{\Glength}(\TsliceOX{\Gpos}{\secondmod})-1)\secondmod+\TlayerOX{\Gpos}{\secondmod}\\
        &=&((\Punshuffle{2}{\firstmod}\Scomposition (\SidentityO{\firstmod}\Smonoidalproduct\Pcycle{\firstmod}{\Glength}))(\firstlayer)-1)\secondmod+\secondlayer\\
        &=&(\Punshuffle{2}{\firstmod}((1-1)\firstmod+\firstlayer)-1)\secondmod+\secondlayer\\
        &=&(((\firstlayer-1)2+1)-1)\secondmod+\secondlayer\\
        &=&(\firstlayer-1)2\secondmod+\secondlayer
      \end{IEEEeqnarray*}
      since $(\SidentityO{\firstmod}\Smonoidalproduct\Pcycle{\firstmod}{\Glength})(\firstlayer)=\firstlayer$ by $\TsliceOX{\firstlayer}{\firstmod}=1$.
      \par
      As, moreover,  $\Twrperm{\secondmod}{\TllX{\firstmod}{\Glength}{\firstlayer}}(\secondlayer)=(\Punshuffle{2}{\secondmod}\Scomposition(\SidentityO{\secondmod}\Smonoidalproduct\Pcycle{\secondmod}{\TllX{\firstmod}{\Glength}{\firstlayer}}))(\secondlayer)=\Punshuffle{2}{\secondmod}((1-1)\secondmod+\secondlayer)=(\secondlayer-1)2+1$ by $\TsliceOX{\secondlayer}{\secondmod}=1$ 
      it follows that
      \begin{IEEEeqnarray*}{rCl}
        \IEEEeqnarraymulticol{3}{l}{
          \textstyle\left(\left(\bigotimes_{\dummyfirstlayer=1}^{\firstmod}\Twrperm{\secondmod}{\TllX{\firstmod}{\Glength}{\dummyfirstlayer}}\right)\Scomposition \SpermblockingX{\secondmod,\ldots,\secondmod}{\Twrperm{\firstmod}{\Glength}}\right)(\Gpos)
        }\\
        \hspace{10em}&=&\textstyle\left(\bigotimes_{\dummyfirstlayer=1}^{\firstmod}\Twrperm{\secondmod}{\TllX{\firstmod}{\Glength}{\dummyfirstlayer}}\right)((\firstlayer-1)2\secondmod+\secondlayer)\\
        &=&(\firstlayer-1)2\secondmod+\Twrperm{\secondmod}{\TllX{\firstmod}{\Glength}{\firstlayer}}(\secondlayer)\\
        &=&(\firstlayer-1)2\secondmod+((\secondlayer-1)2+1)\\
        &=&((\firstlayer-1)\secondmod+\secondlayer-1)2+1\\
        &=&(\Gpos-1)2+1
        \end{IEEEeqnarray*}
        since  $\TsliceOX{(\firstlayer-1)2\secondmod+\secondlayer}{2\secondmod}=\firstlayer$ and $\TlayerOX{(\firstlayer-1)2\secondmod+\secondlayer}{2\secondmod}=\secondlayer$.
        \par 
        In light of the facts that $\TsliceOX{(\Gpos-1)2+1}{2}=\Gpos$  and $\TlayerOX{(\Gpos-1)2+1}{2}=1$, another application of Re\-mark~\hyperref[result:main-lemma-operad-helper-functions-constant-lengths-4]{\ref*{result:main-lemma-operad-helper-functions-constant-lengths}~\ref*{result:main-lemma-operad-helper-functions-constant-lengths-4}} thus shows
        \begin{IEEEeqnarray*}{rCl}
          \leftperm(\Gpos)&=&(\SpermblockingX{2,\ldots,2}{\Punshuffle{\firstmod}{\secondmod}})((\Gpos-1)2+1)\\
          &=&(\Punshuffle{\firstmod}{\secondmod}(\TsliceOX{(\Gpos-1)2+1}{2})-1)2+\TlayerOX{(\Gpos-1)2+1}{2}\\
          &=&(\Punshuffle{\firstmod}{\secondmod}(\Gpos)-1)2+1\\
          &=&(\Glayer-1)2+1\IEEEyesnumber\label{eq:main-lemma-numerical-monoidality-permutation-identity-2}
        \end{IEEEeqnarray*}
        by $\Glayer=\PunshuffleX{\firstmod}{\secondmod}{\Gpos}$. Comparing \eqref{eq:main-lemma-numerical-monoidality-permutation-identity-1} and \eqref{eq:main-lemma-numerical-monoidality-permutation-identity-2} hence proves $\leftperm(\Gpos)=\rightperm(\Gpos)$ in this case.
        \par
        \emph{Case~2.} Now, suppose $\Gpos=\firstmod\secondmod+(\firstlayer-1)\secondmod+\secondlayer$  instead. If, here too, $\Glayer\Seqpd (\secondlayer-1)\firstmod+\firstlayer$, then $(\Punshuffle{\firstmod}{\secondmod}\Smonoidalproduct\Punshuffle{\firstmod}{\secondmod})(\Gpos)=\firstmod\secondmod+\PunshuffleX{\firstmod}{\secondmod}{(\firstlayer-1)\secondmod+\secondlayer}=\firstmod\secondmod+\Glayer$ by $\TsliceOX{\Gpos}{\firstmod\secondmod}=2$. For that reason, if $\modifiedlayer\Seqpd \TlayerOX{\Glayer+\Glength}{\firstmod\secondmod}$, then, on the one hand, 
        \begin{IEEEeqnarray*}{rCl}
          \rightperm(\Gpos)&=&\Twrperm{\firstmod\secondmod}{\Glength}(\firstmod\secondmod+\Glayer)\\
          &=&(\Punshuffle{2}{\firstmod\secondmod}\Scomposition(\SidentityO{\firstmod\secondmod}\Smonoidalproduct\Pcycle{\firstmod\secondmod}{\Glength}))(\firstmod\secondmod+\Glayer)\\
          &=&\Punshuffle{2}{\firstmod\secondmod}((2-1)\firstmod\secondmod+\TlayerOX{\Glayer+\Glength}{\firstmod\secondmod})\\
          &=&(\modifiedlayer-1)2+2\IEEEyesnumber\label{eq:main-lemma-numerical-monoidality-permutation-identity-3}
        \end{IEEEeqnarray*}
        since $\TsliceOX{\firstmod\secondmod+\Glayer}{\firstmod\secondmod}=2$ and since $\TlayerOX{\Glayer+\Glength}{\firstmod\secondmod}\in\SYnumbers{\firstmod\secondmod}$.
        \par
        On the other hand, the fact that $\Gpos=((\firstmod+\firstlayer)-1)\secondmod+\secondlayer$ implies  $\TsliceOX{\Gpos}{\secondmod}=\firstmod+\firstlayer$ and $\TlayerOX{\Gpos}{\firstmod}=\secondlayer$. Hence, if $\modifiedfirstlayer\Seqpd \TlayerOX{\firstlayer+\Glength}{\firstmod}$, then using Re\-mark~\hyperref[result:main-lemma-operad-helper-functions-constant-lengths-4]{\ref*{result:main-lemma-operad-helper-functions-constant-lengths}~\ref*{result:main-lemma-operad-helper-functions-constant-lengths-4}} shows 
      \begin{IEEEeqnarray*}{rCl}
        (\SpermblockingX{\secondmod,\ldots,\secondmod}{\Twrperm{\firstmod}{\Glength}})(\Gpos)&=&(\Twrperm{\firstmod}{\Glength}(\TsliceOX{\Gpos}{\secondmod})-1)\secondmod+\TlayerOX{\Gpos}{\secondmod}\\
        &=&((\Punshuffle{2}{\firstmod}\Scomposition (\SidentityO{\firstmod}\Smonoidalproduct\Pcycle{\firstmod}{\Glength}))(\firstmod+\firstlayer)-1)\secondmod+\secondlayer\\
        &=&(\Punshuffle{2}{\firstmod}((2-1)\firstmod+\TlayerOX{\firstlayer+\Glength}{\firstmod})-1)\secondmod+\secondlayer\\
        &=&(((\TlayerOX{\firstlayer+\Glength}{\firstmod}-1)2+2)-1)\secondmod+\secondlayer\\
        &=&(\modifiedfirstlayer-1)2\secondmod+(\secondmod+\secondlayer)
      \end{IEEEeqnarray*}
      since $(\SidentityO{\firstmod}\Smonoidalproduct\Pcycle{\firstmod}{\Glength})(\firstmod+\firstlayer)=\firstmod+\Pcycle{\firstmod}{\Glength}(\firstlayer)$.
      \par
      Furthermore, since $\TsliceOX{\secondmod+\secondlayer}{\secondmod}=2$, if $\modifiedsecondlayer\Seqpd \TlayerOX{\secondlayer+\TllX{\firstmod}{\Glength}{\modifiedfirstlayer}}{\secondmod}$, then 
      \begin{IEEEeqnarray*}{rCl}
        \Twrperm{\secondmod}{\TllX{\firstmod}{\Glength}{\modifiedfirstlayer}}(\secondmod+\secondlayer)
&=&(\Punshuffle{2}{\secondmod}\Scomposition(\SidentityO{\secondmod}\Smonoidalproduct\Pcycle{\secondmod}{\TllX{\firstmod}{\Glength}{\modifiedfirstlayer}}))(\secondmod+\secondlayer)\\
        &=&\Punshuffle{2}{\secondmod}((2-1)\secondmod+\TlayerOX{\secondlayer+\TllX{\firstmod}{\Glength}{\modifiedfirstlayer}}{\secondmod})\\
        &=& (\modifiedsecondlayer-1)2+2.
     \end{IEEEeqnarray*}
     Therefore and since $\TsliceOX{(\modifiedfirstlayer-1)2\secondmod+(\secondmod+\secondlayer)}{2\secondmod}=\modifiedfirstlayer$  and $\TlayerOX{(\modifiedfirstlayer-1)2\secondmod+(\secondmod+\secondlayer)}{2\secondmod}=\secondmod+\secondlayer$, if $\modifiedpos\Seqpd (\modifiedfirstlayer-1)\secondmod+\modifiedsecondlayer$, then 
      \begin{IEEEeqnarray*}{rCl}
        \IEEEeqnarraymulticol{3}{l}{
          \textstyle\left(\left(\bigotimes_{\dummyfirstlayer=1}^{\firstmod}\Twrperm{\secondmod}{\TllX{\firstmod}{\Glength}{\dummyfirstlayer}}\right)\Scomposition \SpermblockingX{\secondmod,\ldots,\secondmod}{\Twrperm{\firstmod}{\Glength}}\right)(\Gpos)
        }\\
        \hspace{5em}&=&\textstyle\left(\bigotimes_{\dummyfirstlayer=1}^{\firstmod}\Twrperm{\secondmod}{\TllX{\firstmod}{\Glength}{\dummyfirstlayer}}\right)((\modifiedfirstlayer-1)2\secondmod+(\secondmod+\secondlayer))\\
        &=&(\modifiedfirstlayer-1)2\secondmod+\Twrperm{\secondmod}{\TllX{\firstmod}{\Glength}{\modifiedfirstlayer}}(\secondmod+\secondlayer)\\
        &=&(\modifiedfirstlayer-1)2\secondmod+(\modifiedsecondlayer-1)2+2\\
        &=&((\modifiedfirstlayer-1)\secondmod+\modifiedsecondlayer-1)2+2\\
        &=&(\modifiedpos-1)2+2.
      \end{IEEEeqnarray*}
      Given that $\TsliceOX{(\modifiedpos-1)2+2}{2}=\modifiedpos$ and $\TlayerOX{(\modifiedpos-1)2+2}{2}=2$, Re\-mark~\hyperref[result:main-lemma-operad-helper-functions-constant-lengths-4]{\ref*{result:main-lemma-operad-helper-functions-constant-lengths}~\ref*{result:main-lemma-operad-helper-functions-constant-lengths-4}} implies
      \begin{IEEEeqnarray*}{rCl}
        \leftperm(\Gpos)&=&(\SpermblockingX{2,\ldots,2}{\Punshuffle{\firstmod}{\secondmod}})((\modifiedpos-1)2+2)\\
          &=&(\Punshuffle{\firstmod}{\secondmod}(\TsliceOX{(\modifiedpos-1)2+2}{2})-1)2+\TlayerOX{(\modifiedpos-1)2+2}{2}\\
          &=&(\Punshuffle{\firstmod}{\secondmod}(\modifiedpos)-1)2+2\\
          &=&(((\modifiedsecondlayer-1)\firstmod+\modifiedfirstlayer)-1)2+2\IEEEyesnumber\label{eq:main-lemma-numerical-monoidality-permutation-identity-4}
        \end{IEEEeqnarray*}
        since $\Punshuffle{\firstmod}{\secondmod}(\modifiedpos)=(\modifiedsecondlayer-1)\firstmod+\modifiedfirstlayer$ by $\modifiedpos= (\modifiedfirstlayer-1)\secondmod+\modifiedsecondlayer$. Together, \eqref{eq:main-lemma-numerical-monoidality-permutation-identity-3} and \eqref{eq:main-lemma-numerical-monoidality-permutation-identity-4} show that in order to prove $ \leftperm(\Gpos)=\rightperm(\Gpos)$ it is enough to verify $\modifiedlayer=(\modifiedsecondlayer-1)\firstmod+\modifiedfirstlayer$.
        \par
        And this is indeed true since applying Remark~\ref{result:main-lemma-quotient-remainder-functions-composition-rules} to the definition of $\modifiedlayer$ yields
        \begin{IEEEeqnarray*}{rCl}
          \modifiedlayer&=&\TlayerOX{\Glayer+\Glength}{\firstmod\secondmod}\\
          &=& (\TlayerOX{\TsliceOX{\Glayer+\Glength}{\firstmod}}{\secondmod}-1)+\TlayerOX{\Glayer+\Glength}{\firstmod}\\
          &=&(\TlayerOX{\TsliceOX{\Glayer}{\firstmod}+\TllX{\firstmod}{\Glength}{\TlayerOX{\Glayer+\Glength}{\firstmod}}}{\secondmod}-1)+\TlayerOX{\Glayer+\Glength}{\firstmod}\\
          &=&(\modifiedsecondlayer-1)\firstmod+\modifiedfirstlayer
        \end{IEEEeqnarray*}
        where the third step is due to the fact that $\TsliceOX{\Glayer}{\firstmod}=\TsliceOX{(\Glayer+\Glength)-\Glength}{\firstmod}=\TsliceOX{\Glayer+\Glength}{\firstmod}-\TllX{\firstmod}{\Glength}{\TlayerOX{\Glayer+\Glength}{\firstmod}}$ by Lem\-ma~\hyperref[result:main-lemma-layer-lengths-further-properties-3]{\ref*{result:main-lemma-layer-lengths-further-properties}~\ref*{result:main-lemma-layer-lengths-further-properties-3}} and the last step  to $\modifiedfirstlayer=\TlayerOX{\Glayer+\Glength}{\firstmod}$. Hence, $\leftperm=\rightperm$, as claimed.
      \end{proof}
      Using the preceding two lemmata it is now possible to verify that $\TmodassocC{\context}$ is an admissible candidate for turning the family $(\ThlfunctorOC{\themod}{\context})_{\themod\in\Sintegersp}$ into an action of $\Sintegersp$ on $\SmonfunctorcatX{\Sintegersnn}{\context}$.
    \begin{lemma}
      \label{result:main-lemma-numberical-monoidality-helper}
The family      $\TmodassocCOX{\firstmod}{\secondmod}{\context}{\Galias}$ of $\context$\-/morphisms is a well\-/defined isomorphism
      $\Sfromto{\ThlfunctorOC{\firstmod}{\context}(\ThlfunctorOC{\secondmod}{\context}(\Galias))}{\ThlfunctorOC{\firstmod\secondmod}{\context}(\Galias)}$ of $\Sintegersnn$\-/graded monoid objects in $\context$      for any elements $\firstmod,\secondmod$  of $\Sintegersp$ and any $\Sintegersnn$\-/graded monoid object $\Galias$ in $\context$.
    \end{lemma}
    \begin{proof}
      \newcommand{\secondsym}{2}
      \newcommand{\firstsecondsym}{\circ}
      \newcommand{\prodsym}{\prime}
      \newcommand{\secondobj}{\Gobj^{\secondsym}}
      \newcommand{\secondobjX}[1]{\secondobj_{#1}}
      \newcommand{\secondmult}{\Gmult^{\secondsym}}
      \newcommand{\secondmultX}[1]{\secondmult_{#1}}
      \newcommand{\secondmultXX}[2]{\secondmult_{#1,#2}}
      \newcommand{\secondunit}{\Gunit^{\secondsym}}
      \newcommand{\secondunitX}[1]{\secondunit_{#1}}      
      \newcommand{\firstsecondobj}{\Gobj^{\firstsecondsym}}
      \newcommand{\firstsecondobjX}[1]{\firstsecondobj_{#1}}
      \newcommand{\firstsecondmult}{\Gmult^{\firstsecondsym}}
      \newcommand{\firstsecondmultX}[1]{\firstsecondmult_{#1}}
      \newcommand{\firstsecondmultXX}[2]{\firstsecondmult_{#1,#2}}
      \newcommand{\firstsecondunit}{\Gunit^{\firstsecondsym}}
      \newcommand{\firstsecondunitX}[1]{\firstsecondunit_{#1}}
      \newcommand{\prodobj}{\Gobj^{\prodsym}}
      \newcommand{\prodobjX}[1]{\prodobj_{#1}}
      \newcommand{\prodmult}{\Gmult^{\prodsym}}
      \newcommand{\prodmultX}[1]{\prodmult_{#1}}
      \newcommand{\prodmultXX}[2]{\prodmult_{#1,#2}}
      \newcommand{\produnit}{\Gunit^{\prodsym}}
      \newcommand{\produnitX}[1]{\produnit_{#1}}
      \newcommand{\dummytuple}{X}
      \newcommand{\dummytupleX}[1]{\dummytuple_{#1}}
      \newcommand{\Gmorph}{\mathcal{j}}
      \newcommand{\GmorphX}[1]{\Gmorph_{#1}}
      \newcommand{\leftlength}{\GlengthI{1}}
      \newcommand{\rightlength}{\GlengthI{2}}
      \newcommand{\almosttuple}{Z}
      \newcommand{\almosttupleX}[1]{\almosttuple_{#1}}
      \newcommand{\almostperm}{\rho}
      \newcommand{\pairalias}{u}
      \newcommand{\pairaliasX}[1]{\pairalias(#1)}
      \newcommand{\pairaliasone}{u^1}
      \newcommand{\pairaliasoneX}[1]{\pairaliasone(#1)}
      \newcommand{\pairaliastwo}{u^2}
      \newcommand{\pairaliastwoX}[1]{\pairaliastwo(#1)}
      \newcommand{\bigtuple}{Y}
      \newcommand{\bigtupleX}[1]{\bigtuple_{#1}}
      \newcommand{\smalltuple}[1]{V(#1)}
      \newcommand{\smalltupleX}[2]{\smalltuple{#1}_{#2}}
      \newcommand{\yettuple}{U}
      \newcommand{\yettupleX}[1]{\yettuple_{#1}}
      \newcommand{\moretuple}{T}
      \newcommand{\moretupleX}[1]{\moretuple_{#1}}
      \newcommand{\nexttuple}{S}
      \newcommand{\nexttupleX}[1]{\nexttuple_{#1}}
      \newcommand{\lasttuple}{R}
      \newcommand{\lasttupleX}[1]{\lasttuple_{#1}}
      \newcommand{\lefttuple}{E^1}
      \newcommand{\lefttupleX}[1]{\lefttuple_{#1}}
      \newcommand{\righttuple}{E^2}
      \newcommand{\righttupleX}[1]{\righttuple_{#1}}
      \newcommand{\combtuple}{P}
      \newcommand{\combtupleX}[1]{\combtuple_{#1}}
      Let $\Gmorph\Seqpd \TmodassocCOX{\firstmod}{\secondmod}{\context}{\Galias}$, let $(\Gobj,\Gmult)\Seqpd\Galias$ and  $(\secondobj,\secondmult)\Seqpd\ThlfunctorOC{\secondmod}{\context}(\Galias)$ and $(\firstsecondobj,\firstsecondmult)\Seqpd\ThlfunctorOC{\firstmod}{\context}(\ThlfunctorOC{\secondmod}{\context}(\Galias))$ and $(\prodobj,\prodmult)\Seqpd\ThlfunctorOC{\firstmod\secondmod}{\context}(\Galias)$. Moreover, let $\GunitX{0}$ be the $0$\-/com\-po\-nent of the unit of $(\Gobj,\Gmult)$, and $\secondunitX{0}$ that of $(\secondobj,\secondmult)$, and $\firstsecondunitX{0}$ that of $(\firstsecondobj,\firstsecondmult)$, and $\produnitX{0}$ that of $(\prodobj,\prodmult)$.  
      \par
      \emph{Well\-/definedness.} For any $\Glength\in\Sintegersnn$ the homogeneous component $\firstsecondobjX{\Glength}$ is by definition $\bigotimes_{\firstlayer=1}^{\firstmod}\secondobjX{\TllX{\firstmod}{\Glength}{\firstlayer}}$, which is equal to the nested monoidal product $\bigotimes_{\firstlayer=1}^{\firstmod}(\bigotimes_{\secondlayer=1}^{\secondmod}(\GobjX{\TllX{\secondmod}{\TllX{\firstmod}{\Glength}{\firstlayer}}{\secondlayer}}))$. Since the latter can also be written as $\bigotimes_{\Glayer=1}^{\firstmod\secondmod}\dummytupleX{\Glayer}$, where $\dummytupleX{\Glayer}\Seqpd \GobjX{\TllX{\secondmod}{\TllX{\firstmod}{\Glength}{\TsliceOX{\Glayer}{\secondmod}}}{\TlayerOX{\Glayer}{\secondmod}}}$ for any $\Glayer\in\SYnumbers{\firstmod\secondmod}$,  the domain of $\GmorphX{\Glength}=\SbraidingM{\dummytuple}{\Punshuffle{\firstmod}{\secondmod}}$ is indeed $\firstsecondobjX{\Glength}$.
      \par
Since $\Punshuffle{\firstmod}{\secondmod}\SinverseP=\Punshuffle{\secondmod}{\firstmod}$ and since $\PunshuffleX{\secondmod}{\firstmod}{\Glayer}=(\TlayerOX{\Glayer}{\firstmod}-1)\secondmod+\TsliceOX{\Glayer}{\firstmod}$ and thus  $\TsliceOX{\PunshuffleX{\secondmod}{\firstmod}{\Glayer}}{\secondmod}=\TlayerOX{\Glayer}{\firstmod}$ and $\TlayerOX{\PunshuffleX{\secondmod}{\firstmod}{\Glayer}}{\secondmod}=\TsliceOX{\Glayer}{\firstmod}$ the object $\dummytupleX{\Punshuffle{\firstmod}{\secondmod}\SinverseP(\Glayer)}$ is exactly $\GobjX{\TllX{\secondmod}{\TllX{\firstmod}{\Glength}{\TlayerOX{\Glayer}{\firstmod}}}{\TsliceOX{\Glayer}{\firstmod}}}$  for any $\Glayer\in\SYnumbers{\firstmod\secondmod}$. Because $\TllX{\secondmod}{\TllX{\firstmod}{\Glength}{\TlayerOX{\Glayer}{\firstmod}}}{\TsliceOX{\Glayer}{\firstmod}}=\TllX{\firstmod\secondmod}{\Glength}{\Glayer}$ for any $\Glayer\in\SYnumbers{\firstmod\secondmod}$ by Lem\-ma~\ref{result:main-lemma-layer-lengths-composition-formula} this proves that the codomain $\bigotimes_{\Glayer=1}^{\firstmod\secondmod}\dummytupleX{\Punshuffle{\firstmod}{\secondmod}\SinverseP(\Glayer)}$ of  $\GmorphX{\Glength}$  is exactly $\prodobjX{\Glength}=\bigotimes_{\Glayer=1}^{\firstmod\secondmod}\GobjX{\TllX{\firstmod\secondmod}{\Glength}{\Glayer}}$. Hence, $\Gmorph$ is a morphism $\Sfromto{\firstsecondobj}{\prodobj}$ of $\Sintegersnn$\-/graded objects of $\context$.
      \par
      \emph{Invertibility.}  Its components being symmetry isomorphisms of $\context$, the morphism $\Gmorph$ of $\Sintegersnn$\-/graded objects of $\context$ is invertible. 
      \par
      \emph{Multiplicativity.} It must be proved that $\prodmultXX{\leftlength}{\rightlength}\Scomposition (\GmorphX{\leftlength}\Smonoidalproduct\GmorphX{\rightlength})= \GmorphX{\leftlength+\rightlength}\Scomposition \firstsecondmultXX{\leftlength}{\rightlength}$ for any elements $\leftlength,\rightlength$ of $\Sintegersnn$. The first step is to unpack and simplify the definition of $\firstsecondmult$. Following that the right\-/hand and left\-/hand sides of the asserted identity need to be rewritten in a second and third step, respectively, before equality can be inferred in the final fourth step.
      
      \par
      \emph{Step~1: Formula for $\firstsecondmult$.} As an auxiliary result, the ensuing argument proves that
      \begin{IEEEeqnarray*}{rCl}
        \firstsecondmultXX{\leftlength}{\rightlength}&=&\textstyle\left(\bigotimes_{\Glayer=1}^{\firstmod\secondmod}\GmultXX{\pairaliasoneX{\Glayer}}{\pairaliastwoX{\Glayer}}\right)\IEEEyesnumber\label{eq:main-lemma-numberical-monoidality-helper-0}\\
        &&\hspace{5em}\textstyle{}\Scomposition \Sbraiding_{\almosttuple}\left(\left(\bigotimes_{\firstlayer=1}^{\firstmod}\Twrperm{\secondmod}{\TllX{\firstmod}{\Glength}{\firstlayer}}\right)\Scomposition \SpermblockingX{\secondmod,\ldots,\secondmod}{\Twrperm{\firstmod}{\leftlength}}\right),
      \end{IEEEeqnarray*}
      where
      \begin{IEEEeqnarray*}{rCl}
        \pairaliasoneX{\Glayer}&\Seqpd & \TllX{\firstmod\secondmod}{\leftlength}{\PunshuffleX{\firstmod}{\secondmod}{\Glayer}},\\
        \pairaliastwoX{\Glayer}&\Seqpd & \TllX{\firstmod\secondmod}{\rightlength}{\TlayerOX{\PunshuffleX{\firstmod}{\secondmod}{\Glayer}-\leftlength}{\firstmod\secondmod}}
      \end{IEEEeqnarray*}
      and where the tuple $\almosttuple$ is such that $\almosttupleX{\Gpos}=\GobjX{\TllX{\firstmod\secondmod}{\GlengthI{\TsliceOX{\Gpos}{\firstmod\secondmod}}}{\PunshuffleX{\firstmod}{\secondmod}{\TlayerOX{\Gpos}{\firstmod\secondmod}}}}$ for any $\Gpos\in\SYnumbers{2\firstmod\secondmod}$.
      \par
      \emph{Step~1.1.} According to the definition of $\ThlfunctorOC{\firstmod}{\context}$,
      \begin{IEEEeqnarray*}{rCl}
        \firstsecondmultXX{\leftlength}{\rightlength}&=&\textstyle\left(\bigotimes_{\firstlayer=1}^{\firstmod}\secondmultXX{\TllX{\firstmod}{\leftlength}{\firstlayer}}{\TllX{\firstmod}{\rightlength}{\TlayerOX{\firstlayer-\leftlength}{\firstmod}}}\right)\Scomposition \SbraidingM{\bigtuple}{\Twrperm{\firstmod}{\leftlength}}, \IEEEyesnumber\label{eq:main-lemma-numberical-monoidality-helper-1}
      \end{IEEEeqnarray*}
      where $\bigtupleX{\Gpos}=\secondobjX{\TllX{\firstmod}{\GlengthI{\TsliceOX{\Gpos}{\firstmod}}}{\TlayerOX{\Gpos}{\firstmod}}}$ for any $\Gpos\in\SYnumbers{2\firstmod}$. Here, for any $\firstlayer\in\SYnumbers{\firstmod}$ it is the definition of the endofunctor $\ThlfunctorOC{\secondmod}{\context}$ which implies
      \begin{IEEEeqnarray*}{rCl}
        \IEEEeqnarraymulticol{3}{l}{
          \secondmultXX{\TllX{\firstmod}{\leftlength}{\firstlayer}}{\TllX{\firstmod}{\rightlength}{\TlayerOX{\firstlayer-\leftlength}{\firstmod}}}\IEEEyesnumber\label{eq:main-lemma-numberical-monoidality-helper-2}
        }\\
        \hspace{.5em}        &=&\textstyle \left(\bigotimes_{\secondlayer=1}^{\secondmod} \GmultXX{\TllX{\secondmod}{\TllX{\firstmod}{\leftlength}{\firstlayer}}{\secondlayer}}{\TllX{\secondmod}{\TllX{\firstmod}{\rightlength}{\TlayerOX{\firstlayer-\leftlength}{\firstmod}}}{\TlayerOX{\secondlayer-\TllX{\firstmod}{\leftlength}{\firstlayer} }{\secondmod}}}\right)  \\
        &&\hspace{18.5em}{}\Scomposition \SbraidingM{\smalltuple{\firstlayer}}{\Twrperm{\secondmod}{\TllX{\firstmod}{\leftlength}{\firstlayer}}},
      \end{IEEEeqnarray*}
      where for any $\Gpos\in\SYnumbers{2\secondmod}$ the object $\smalltupleX{\firstlayer}{\Gpos}$ is  $\GobjX{\TllX{\secondmod}{\TllX{\firstmod}{\leftlength}{\firstlayer}}{\TlayerOX{\Gpos}{\secondmod}}}$ if $\TsliceOX{\Gpos}{\firstmod}=1$ and is $\GobjX{\TllX{\secondmod}{\TllX{\firstmod}{\rightlength}{\TlayerOX{\firstlayer-\leftlength}{\firstmod}}}{\TlayerOX{\Gpos}{\secondmod}}}$ if $\TsliceOX{\Gpos}{\firstmod}=2$. 
      \par 
\emph{Step~1.2}      For any  $\firstlayer\in\SYnumbers{\firstmod}$ and $\secondlayer\in\SYnumbers{\secondmod}$ consider $\Glayer=(\firstlayer-1)\secondmod+\secondlayer$ and $\Gpos=\PunshuffleX{\firstmod}{\secondmod}{\Glayer}=(\secondlayer-1)\firstmod+\firstlayer$. Then by Lem\-ma~\ref{result:main-lemma-layer-lengths-composition-formula}, on the one hand,
      \begin{IEEEeqnarray*}{rCl}
        \TllX{\secondmod}{\TllX{\firstmod}{\leftlength}{\firstlayer}}{\secondlayer}=\TllX{\firstmod\secondmod}{\leftlength}{\Gpos}=\pairaliasoneX{\Glayer}.
        \IEEEyesnumber\label{eq:main-lemma-numberical-monoidality-helper-3}
      \end{IEEEeqnarray*}
The same lemma also shows that, on the other hand,  
\begin{IEEEeqnarray*}{rCl}
  \IEEEeqnarraymulticol{3}{l}{
    \TllX{\secondmod}{\TllX{\firstmod}{\rightlength}{\TlayerOX{\firstlayer-\leftlength}{\firstmod}}}{\TlayerOX{\secondlayer-\TllX{\firstmod}{\leftlength}{\firstlayer} }{\secondmod}}
  }\\
  \hspace{1em}  &=&\TllX{\firstmod\secondmod}{\rightlength}{(\TlayerOX{\secondlayer-\TllX{\firstmod}{\leftlength}{\firstlayer}}{\secondmod}-1)\firstmod+\TlayerOX{\firstlayer-\leftlength}{\firstmod}}\\
  &=&\TllX{\firstmod\secondmod}{\rightlength}{(\TlayerOX{\TsliceOX{\Gpos-\leftlength}{\firstmod}}{\secondmod}-1)\firstmod+\TlayerOX{\Gpos-\leftlength}{\firstmod}}\\ &=&\TllX{\firstmod\secondmod}{\rightlength}{\TlayerOX{\Gpos-\leftlength}{\firstmod\secondmod}},\\
  &=&\pairaliastwoX{\Glayer}
  ,\IEEEyesnumber\label{eq:main-lemma-numberical-monoidality-helper-4}
\end{IEEEeqnarray*}
where the second step is justified by the identity $\TsliceOX{\Gpos-\leftlength}{\firstmod}=\secondlayer-\TllX{\firstmod}{\leftlength}{\firstlayer}$, valid by Lem\-ma~\hyperref[result:main-lemma-layer-lengths-further-properties-3]{\ref*{result:main-lemma-layer-lengths-further-properties}~\ref*{result:main-lemma-layer-lengths-further-properties-3}}, and the third by Remark~\ref{result:main-lemma-quotient-remainder-functions-composition-rules}.
\par
\emph{Step~1.3.} For any $\firstlayer\in \SYnumbers{\firstmod}$ the equations \eqref{eq:main-lemma-numberical-monoidality-helper-3} and \eqref{eq:main-lemma-numberical-monoidality-helper-4} make it possible to rewrite \eqref{eq:main-lemma-numberical-monoidality-helper-2} as
      \begin{IEEEeqnarray*}{rCl}
        \IEEEeqnarraymulticol{3}{l}{
          \secondmultXX{\TllX{\firstmod}{\leftlength}{\firstlayer}}{\TllX{\firstmod}{\rightlength}{\TlayerOX{\firstlayer-\leftlength}{\firstmod}}}
        }\\
        \hspace{.5em}        &=&\textstyle \left(\bigotimes_{\secondlayer=1}^{\secondmod} \GmultXX{\pairaliasoneX{(\firstlayer-1)\secondmod+\secondlayer}}{\pairaliastwoX{(\firstlayer-1)\secondmod+\secondlayer}}\right)  \Scomposition \SbraidingM{\smalltuple{\firstlayer}}{\Twrperm{\secondmod}{\TllX{\firstmod}{\leftlength}{\firstlayer}}}.
      \end{IEEEeqnarray*}
      Combining this with \eqref{eq:main-lemma-numberical-monoidality-helper-1} yields
      \begin{IEEEeqnarray*}{rCl}
        \firstsecondmultXX{\leftlength}{\rightlength}&=& \textstyle\left(\bigotimes_{\Glayer=1}^{\firstmod\secondmod}\GmultXX{\pairaliasoneX{\Glayer}}{\pairaliastwoX{\Glayer}}\right) \IEEEyesnumber \label{eq:main-lemma-numberical-monoidality-helper-5}\\
        &&\hspace{5em}\textstyle{}\Scomposition \left(\bigotimes_{\firstlayer=1}^{\firstmod}\SbraidingM{\smalltuple{\firstlayer}}{\Twrperm{\secondmod}{\TllX{\firstmod}{\leftlength}{\firstlayer}}}\right)\Scomposition \SbraidingM{\bigtuple}{\Twrperm{\firstmod}{\leftlength}}.
      \end{IEEEeqnarray*}
      \par
      \emph{Step~1.4.} By using  Re\-mark~\hyperref[result:main-lemma-symmetry-properties-monoidality]{\ref*{result:main-lemma-symmetry-properties}~\ref*{result:main-lemma-symmetry-properties-monoidality}} together with \eqref{eq:main-lemma-numberical-monoidality-helper-3} and \eqref{eq:main-lemma-numberical-monoidality-helper-4} as well as Re\-mark~\ref{result:main-lemma-quotient-remainder-functions-composition-rules} one now infers 
      \begin{IEEEeqnarray*}{rCl}
\textstyle        \bigotimes_{\firstlayer=1}^{\firstmod}\SbraidingM{\smalltuple{\firstlayer}}{\Twrperm{\secondmod}{\TllX{\firstmod}{\leftlength}{\firstlayer}}}&=&\textstyle \Sbraiding_{\yettuple}\left(\bigotimes_{\firstlayer=1}^{\firstmod}\Twrperm{\secondmod}{\TllX{\firstmod}{\leftlength}{\firstlayer}}\right),\IEEEyesnumber \label{eq:main-lemma-numberical-monoidality-helper-6}
\end{IEEEeqnarray*}
where  $\yettupleX{\Gpos}=\GobjX{\TllX{\firstmod\secondmod}{\leftlength}{(\TlayerOX{\Gpos}{\secondmod}-1)\firstmod+\TsliceOX{\Gpos}{2\secondmod}}}$ if $\TsliceOX{\Gpos}{2\firstmod\secondmod}=1$ and  $\yettupleX{\Gpos}=\GobjX{\TllX{\firstmod\secondmod}{\rightlength}{(\TlayerOX{\Gpos}{\secondmod}-1)\firstmod+\TlayerOX{\TsliceOX{\Gpos}{2\secondmod}}{\firstmod}}}$ if   $\TsliceOX{\Gpos}{2\firstmod\secondmod}=2$ for any $\Gpos\in \SYnumbers{2\firstmod\secondmod}$.
      \par
      \emph{Step~1.5.} By definition,   $\bigtupleX{\Gpos}=\bigotimes_{\secondlayer=1}^{\secondmod} \GobjX{\TllX{\secondmod}{\TllX{\firstmod}{\GlengthI{\TsliceOX{\Gpos}{\firstmod}}}{\TlayerOX{\Gpos}{\firstmod}}}{\secondlayer}}$ for any $\Gpos\in\SYnumbers{2\firstmod}$. 
      Hence, Re\-mark~\hyperref[result:main-lemma-symmetry-properties-operadicity]{\ref*{result:main-lemma-symmetry-properties}~\ref*{result:main-lemma-symmetry-properties-operadicity}}, in combination with Lem\-ma~\ref{result:main-lemma-layer-lengths-composition-formula}, shows
      \begin{IEEEeqnarray*}{rCl}
        \SbraidingM{\bigtuple}{\Twrperm{\firstmod}{\leftlength}}=\SbraidingM{\almosttuple}{\SpermblockingX{\secondmod,\ldots,\secondmod}{\Twrperm{\firstmod}{\leftlength}}}.\IEEEyesnumber \label{eq:main-lemma-numberical-monoidality-helper-7}
      \end{IEEEeqnarray*}
      \par
      \emph{Step~1.6.} Thus, by Re\-mark~\hyperref[result:main-lemma-symmetry-properties-functoriality]{\ref*{result:main-lemma-symmetry-properties}~\ref*{result:main-lemma-symmetry-properties-functoriality}} the asserted identity \eqref{eq:main-lemma-numberical-monoidality-helper-0} follows from \eqref{eq:main-lemma-numberical-monoidality-helper-5} by \eqref{eq:main-lemma-numberical-monoidality-helper-6} and \eqref{eq:main-lemma-numberical-monoidality-helper-7}. 
      \par
      \emph{Step~2: Transforming the right\-/hand side.} By definition,  the  component $\GmorphX{\leftlength+\rightlength}$ is given by $\SbraidingM{\moretuple}{\Punshuffle{\firstmod}{\secondmod}}$, where for any $\Glayer\in \SYnumbers{\firstmod\secondmod}$ the object $\moretupleX{\Glayer}$ is $\GobjX{\TllX{\secondmod}{\TllX{\firstmod}{\leftlength+\rightlength}{\TsliceOX{\Glayer}{\secondmod}}}{\TlayerOX{\Glayer}{\secondmod}}}$ or, by Lem\-ma~\ref{result:main-lemma-layer-lengths-composition-formula} identically, $\GobjX{\TllX{\firstmod\secondmod}{\leftlength+\rightlength}{\PunshuffleX{\firstmod}{\secondmod}{\Glayer}}}$. Therefore, Re\-mark~\hyperref[result:main-lemma-symmetry-properties-naturality]{\ref*{result:main-lemma-symmetry-properties}~\ref*{result:main-lemma-symmetry-properties-naturality}} shows
      \begin{IEEEeqnarray*}{rCl}
        \IEEEeqnarraymulticol{3}{l}{          \textstyle\GmorphX{\leftlength+\rightlength}\Scomposition\left(\bigotimes_{\Glayer=1}^{\firstmod\secondmod}\GmultXX{\pairaliasoneX{\Glayer}}{\pairaliastwoX{\Glayer}}\right)
        }\\  \hspace{3em}&=&\textstyle\left(\bigotimes_{\Glayer=1}^{\firstmod\secondmod}\GmultXX{\TllX{\firstmod\secondmod}{\leftlength}{\Glayer}}{\TllX{\firstmod\secondmod}{\rightlength}{\TlayerOX{\Glayer-\leftlength}{\firstmod}}}\right)\Scomposition \SbraidingM{\nexttuple}{\Punshuffle{\firstmod}{\secondmod}},\IEEEyesnumber\IEEEeqnarraynumspace\label{eq:main-lemma-numberical-monoidality-helper-8}
      \end{IEEEeqnarray*}
      where $\nexttupleX{\Glayer}=\GobjX{\TllX{\firstmod\secondmod}{\leftlength}{\PunshuffleX{\firstmod}{\secondmod}{\Glayer}}}\Smonoidalproduct\GobjX{\TllX{\firstmod\secondmod}{\rightlength}{\TlayerOX{\PunshuffleX{\firstmod}{\secondmod}{\Glayer}-\leftlength}{\firstmod\secondmod}}}$ for any $\Glayer\in \SYnumbers{\firstmod\secondmod}$.
      \par
      If $\lasttupleX{\Gpos}$ is defined as $\GobjX{\TllX{\firstmod\secondmod}{\leftlength}{\PunshuffleX{\firstmod}{\secondmod}{\TlayerOX{\Gpos}{2\firstmod\secondmod}}}}$ if $\TsliceOX{\Gpos}{2\firstmod\secondmod}=1$ and as $\GobjX{\TllX{\firstmod\secondmod}{\rightlength}{\TlayerOX{\PunshuffleX{\firstmod}{\secondmod}{\TlayerOX{\Gpos}{\firstmod\secondmod}}-\leftlength}{\firstmod\secondmod}}}$ if $\TsliceOX{\Gpos}{2\firstmod\secondmod}=2$, then by Re\-mark~\hyperref[result:main-lemma-symmetry-properties-operadicity]{\ref*{result:main-lemma-symmetry-properties}~\ref*{result:main-lemma-symmetry-properties-operadicity}} 
      \begin{IEEEeqnarray*}{rCl}
\SbraidingM{\nexttuple}{\Punshuffle{\firstmod}{\secondmod}}=\SbraidingM{\lasttuple}{\SpermblockingX{2,\ldots,2}{\Punshuffle{\firstmod}{\secondmod}}}.       \IEEEyesnumber\IEEEeqnarraynumspace\label{eq:main-lemma-numberical-monoidality-helper-9}
\end{IEEEeqnarray*}
\par 
Together with Re\-mark~\hyperref[result:main-lemma-symmetry-properties-functoriality]{\ref*{result:main-lemma-symmetry-properties}~\ref*{result:main-lemma-symmetry-properties-functoriality}} the identities  \eqref{eq:main-lemma-numberical-monoidality-helper-8} and \eqref{eq:main-lemma-numberical-monoidality-helper-9} show that 
      composing  $\GmorphX{\leftlength+\rightlength}$ with \eqref{eq:main-lemma-numberical-monoidality-helper-0} from the left yields
      \begin{IEEEeqnarray*}{rCl}
        \IEEEeqnarraymulticol{3}{l}{
          \GmorphX{\leftlength+\rightlength}\Scomposition \firstsecondmultXX{\leftlength}{\rightlength}
        }\\        \hspace{.5em}&=&\textstyle\left(\bigotimes_{\Glayer=1}^{\firstmod\secondmod}\GmultXX{\TllX{\firstmod\secondmod}{\leftlength}{\Glayer}}{\TllX{\firstmod\secondmod}{\rightlength}{\TlayerOX{\Glayer-\leftlength}{\firstmod}}}\right)\IEEEyesnumber\label{eq:main-lemma-numberical-monoidality-helper-10}\\
        &&\hspace{.5em}\textstyle{}\Scomposition \Sbraiding_{\almosttuple}\left(\SpermblockingX{2,\ldots,2}{\Punshuffle{\firstmod}{\secondmod}}\Scomposition\left(\bigotimes_{\firstlayer=1}^{\firstmod}\Twrperm{\secondmod}{\TllX{\firstmod}{\Glength}{\firstlayer}}\right)\Scomposition \SpermblockingX{\secondmod,\ldots,\secondmod}{\Twrperm{\firstmod}{\leftlength}}\right).
\end{IEEEeqnarray*}
      \par
      \emph{Step~3. Transforming the right\-/hand side.} Resolving the definitions of $\prodmult$ and $\Gmorph$ immediately  gives
      \begin{IEEEeqnarray*}{rCl}
\prodmultXX{\leftlength}{\rightlength}\Scomposition(\GmorphX{\leftlength}\Smonoidalproduct\GmorphX{\rightlength})&=&\textstyle\left(\bigotimes_{\Glayer=1}^{\firstmod\secondmod}\GmultXX{\TllX{\firstmod\secondmod}{\leftlength}{\Glayer}}{\TllX{\firstmod\secondmod}{\rightlength}{\TlayerOX{\Glayer-\leftlength}{\firstmod}}}\right)
        \\
        &&\hspace{.5em}\textstyle{}\Scomposition\SbraidingM{\combtuple}{\Twrperm{\firstmod\secondmod}{\leftlength}}\Scomposition (\SbraidingM{\lefttuple}{\Punshuffle{\firstmod}{\secondmod}}\Smonoidalproduct\SbraidingM{\righttuple}{\Punshuffle{\firstmod}{\secondmod}}),
      \end{IEEEeqnarray*}
      where $\combtupleX{\Gpos}=\GobjX{\TllX{\firstmod\secondmod}{\GlengthI{\TsliceOX{\Gpos}{\firstmod\secondmod}}}{\TlayerOX{\Gpos}{\firstmod\secondmod}}}$ for any $\Gpos\in \SYnumbers{2\firstmod\secondmod}$ and where  $\lefttupleX{\Glayer}=\GobjX{\TllX{\secondmod}{\TllX{\firstmod}{\leftlength}{\TsliceOX{\Glayer}{\secondmod}}}{\TlayerOX{\Glayer}{\secondmod}}}$ and $\righttupleX{\Glayer}=\GobjX{\TllX{\secondmod}{\TllX{\firstmod}{\rightlength}{\TsliceOX{\Glayer}{\secondmod}}}{\TlayerOX{\Glayer}{\secondmod}}}$ for any $\Glayer\in\SYnumbers{\firstmod\secondmod}$.
      \par 
      Using parts \ref{result:main-lemma-symmetry-properties-monoidality} and \ref{result:main-lemma-symmetry-properties-functoriality} of Re\-mark~\ref{result:main-lemma-symmetry-properties} one concludes from this that
            \begin{IEEEeqnarray*}{rCl}
\prodmultXX{\leftlength}{\rightlength}\Scomposition(\GmorphX{\leftlength}\Smonoidalproduct\GmorphX{\rightlength})&=&\textstyle\left(\bigotimes_{\Glayer=1}^{\firstmod\secondmod}\GmultXX{\TllX{\firstmod\secondmod}{\leftlength}{\Glayer}}{\TllX{\firstmod\secondmod}{\rightlength}{\TlayerOX{\Glayer-\leftlength}{\firstmod}}}\right)\IEEEyesnumber\label{eq:main-lemma-numberical-monoidality-helper-12}\\
        &&\hspace{2.em}\textstyle{}\Scomposition\Sbraiding_{\almosttuple}\left(\Twrperm{\firstmod\secondmod}{\leftlength}\Scomposition (\Punshuffle{\firstmod}{\secondmod}\Smonoidalproduct\Punshuffle{\firstmod}{\secondmod})\right).
      \end{IEEEeqnarray*}
      \par 
      \emph{Step~4. Comparing both sides.} Comparing \eqref{eq:main-lemma-numberical-monoidality-helper-10} and \eqref{eq:main-lemma-numberical-monoidality-helper-12} reveals that  $\GmorphX{\leftlength+\rightlength}\Scomposition \firstsecondmultXX{\leftlength}{\rightlength}=\prodmultXX{\leftlength}{\rightlength}\Scomposition(\GmorphX{\leftlength}\Smonoidalproduct\GmorphX{\rightlength})$ follows from Lem\-ma~\ref{result:main-lemma-numerical-monoidality-permutation-identity}.
      \par
      \emph{Unitality.} The fact that $\TllX{\secondmod}{\TllX{\firstmod}{0}{\TsliceOX{\Glayer}{\secondmod}}}{\TlayerOX{\Glayer}{\firstmod}}=0$ by Lem\-ma~\ref{result:magic_numbers-zero} shows that $\GmorphX{0}=\SbraidingM{\GobjX{0},\ldots,\GobjX{0}}{\Punshuffle{\firstmod}{\secondmod}}$. Furthermore,  $\firstsecondunitX{0}=(\secondunitX{0})^{\Smonoidalproduct\firstmod}=((\GunitX{0})^{\Smonoidalproduct\secondmod})^{\Smonoidalproduct\firstmod}=(\GunitX{0})^{\Smonoidalproduct\firstmod\secondmod}$ by the definition of $\firstsecondunit$.  Thus $\GmorphX{0}\Scomposition \firstsecondunitX{0}=\SbraidingM{\GobjX{0},\ldots,\GobjX{0}}{\Punshuffle{\firstmod}{\secondmod}}\Scomposition (\GunitX{0})^{\Smonoidalproduct\firstmod\secondmod}=(\GunitX{0})^{\Smonoidalproduct\firstmod\secondmod}\Scomposition\SbraidingM{\Smonoidalunit,\ldots,\Smonoidalunit}{\Punshuffle{\firstmod}{\secondmod}}$ by Re\-mark~\hyperref[result:main-lemma-symmetry-properties-naturality]{\ref*{result:main-lemma-symmetry-properties}~\ref*{result:main-lemma-symmetry-properties-naturality}}. Since $\SbraidingM{\Smonoidalunit,\ldots,\Smonoidalunit}{\Punshuffle{\firstmod}{\secondmod}}=\SidentityO{\Smonoidalunit}$ and since  $\produnitX{0}=(\GunitX{0})^{\Smonoidalproduct\firstmod\secondmod}$, this proves $\produnitX{0}=\GmorphX{0}\Scomposition\firstsecondunitX{0}$. Hence, $\Gmorph$ is  an isomorphism from $\ThlfunctorOC{\firstmod}{\context}(\ThlfunctorOC{\secondmod}{\context}(\Galias))$ $\ThlfunctorOC{\firstmod\secondmod}{\context}(\Galias)$, as asserted. 
    \end{proof}
    \subsection{Monoidality}
    With Lem\-ma~\ref{result:main-lemma-numberical-monoidality-helper} establishing that $\TmodassocC{\context}$ is the right sort of object for making the family $(\ThlfunctorOC{\themod}{\context})_{\themod\in\Sintegersp}$ into a normalized multiplicative action of $\Sintegersp$, what is still left to do is to check that $\TmodassocC{\context}$ satisfies the coherence axioms of such an action. 
    \begin{lemma}
      \label{result:magic_numbers_modulus_one}
      $\TllX{1}{\Glength}{1}=\Glength$ for any $\Glength\in\Sintegers$.
    \end{lemma}
    \begin{proof}
      From $\Glength=(\Glength-1)1+1$ it follows $\TsliceOX{\Glength}{1}=\Glength$ and $\TlayerOX{\Glength}{1}=1$ and thus $\TllX{1}{\Glength}{1}=\TsliceOX{\Glength}{1}-1+\Szeta{1}{\TlayerOX{\Glength}{1}}=\Glength$.
    \end{proof}
    \begin{lemma}
      \label{result:wreath_permutations_modulus_one}
      $\Twrperm{1}{\Glength}=\SidentityO{2}$ for any $\Glength\in\Sintegers$.
    \end{lemma}
    \begin{proof}
      As $\TlayerO{1}=1$, of course, $\Pcycle{1}{\Glength}=\SidentityO{1}$. For  any $\Gpos\in\SYnumbers{2}$, moreover, $\PunshuffleX{2}{1}{\Gpos}=(\TlayerOX{\Gpos}{1}-1)2+\TsliceOX{\Gpos}{1}=\Gpos$ for the same reason and for $\TsliceOX{\Gpos}{1}=\Gpos$.
    \end{proof}
    
    \begin{lemma}
      $\ThlfunctorOC{1}{\context}$ is the identity endofunctor of $\SmonfunctorcatX{\Sintegersnn}{\context}$.
    \end{lemma}
    \begin{proof}
      \newcommand{\leftlength}{\GlengthI{1}}
      \newcommand{\rightlength}{\GlengthI{2}}
      \newcommand{\newobj}{\Gobj'}
      \newcommand{\newobjX}[1]{\newobj_{#1}}
      \newcommand{\newmult}{\Gmult'}
      \newcommand{\newmultXX}[2]{\newmult_{#1,#2}}
      For any $\Sintegersnn$\-/graded monoid object $\Galias=(\Gobj,\Gmult)$ in $\context$, if  $(\newobj,\newmult)\Seqpd\break \ThlfunctorOC{\themod}{1}(\Galias)$, then  $\newobjX{\Glength}=\bigotimes_{\Glayer=1}^1\GobjX{\TllX{1}{\Glength}{\Glayer}}=\GobjX{\Glength}$ for any $\Glength\in\Sintegersnn$ by Lem\-ma~\ref{result:magic_numbers_modulus_one}. By the same lemma, for any elements $\leftlength,\rightlength$ of $\Sintegersnn$, on the one hand,   $\TlayerOX{1-\leftlength}{1}=1$ and thus $\GmultXX{\TllX{1}{\leftlength}{1}}{\TllX{1}{\rightlength}{\TlayerOX{1-\leftlength}{1}}}=\GmultXX{\leftlength}{\rightlength}$. On the other hand,  $\SbraidingM{\GobjX{\TllX{1}{\leftlength}{1}},\GobjX{\TllX{1}{\rightlength}{1}}}{\Twrperm{1}{\leftlength}}=\SidentityO{\GobjX{\leftlength}\Smonoidalproduct\GobjX{\rightlength}}$ by Lem\-ma~\ref{result:wreath_permutations_modulus_one}. Thus $\newmultXX{\leftlength}{\rightlength}=\GmultXX{\leftlength}{\rightlength}$.
    \end{proof}

    \begin{lemma}
      \label{result:main-lemma-numerical-monoidality-second-helper}
      \begin{enumerate}
      \item\label{result:main-lemma-numerical-monoidality-second-helper-1}       For any elements $\firstmod,\secondmod,\thirdmod$ of $\Sintegersp$, if the tuple $(\thirdmod,\ldots,\thirdmod)$ has  $\firstmod\secondmod$ entries, then 
      \begin{IEEEeqnarray*}{rCl}
\textstyle        \Punshuffle{\firstmod}{\secondmod\thirdmod}\Scomposition (\Punshuffle{\secondmod}{\thirdmod})^{\Smonoidalproduct\firstmod}=\Punshuffle{\firstmod\secondmod}{\thirdmod}\Scomposition \SpermblockingX{\thirdmod,\ldots,\thirdmod}{\Punshuffle{\firstmod}{\secondmod}}.
      \end{IEEEeqnarray*}
    \item\label{result:main-lemma-numerical-monoidality-second-helper-2} $\Punshuffle{1}{\themod}=\SidentityO{\themod}=\Punshuffle{\themod}{1}$.
    \end{enumerate}    
    \end{lemma}
    \begin{proof}
      \newcommand{\firstsecondlayer}{\GlayerI{1,2}}
      \newcommand{\secondthirdlayer}{\GlayerI{2,3}}
      \newcommand{\thirdlayer}{\GlayerI{3}}      
      \begin{enumerate}[wide]
      \item For any $\Gpos\in \SYnumbers{\firstmod\secondmod\thirdmod}$, on the one hand, if $\firstlayer\Seqpd \TsliceOX{\Gpos}{\secondmod\thirdmod}$ and $\secondthirdlayer\Seqpd \TlayerOX{\Gpos}{\secondmod\thirdmod}$, then
        \begin{IEEEeqnarray*}{rCl}
          \IEEEeqnarraymulticol{3}{l}{
            \textstyle\left(\Punshuffle{\firstmod}{\secondmod\thirdmod}\Scomposition (\Punshuffle{\secondmod}{\thirdmod})^{\Smonoidalproduct\firstmod}\right)(\Gpos)
          } \\
          \hspace{1em}&=&\Punshuffle{\firstmod}{\secondmod\thirdmod}\left((\firstlayer-1)\secondmod\thirdmod+\PunshuffleX{\secondmod}{\thirdmod}{\secondthirdlayer}\right)\\
          &=&\Punshuffle{\firstmod}{\secondmod\thirdmod}\left((\firstlayer-1)\secondmod\thirdmod+(\TlayerOX{\secondthirdlayer}{\thirdmod}-1)\secondmod+\TsliceOX{\secondthirdlayer}{\thirdmod}\right)\\
          &=&\left(\left((\TlayerOX{\secondthirdlayer}{\thirdmod}-1)\secondmod+\TsliceOX{\secondthirdlayer}{\thirdmod}\right)-1\right)\firstmod+\firstlayer\\
          &=&(\TlayerOX{\secondthirdlayer}{\thirdmod}-1)\firstmod\secondmod+(\TsliceOX{\secondthirdlayer}{\thirdmod}-1)\firstmod+\firstlayer.\IEEEyesnumber\label{eq:main-lemma-numerical-monoidality-second-helper-1-1}
        \end{IEEEeqnarray*}
        \par 
        On the other hand, if $\firstsecondlayer\Seqpd \TsliceOX{\Gpos}{\thirdmod}$ and  $\thirdlayer\Seqpd \TlayerOX{\Gpos}{\thirdmod}$, then  by Re\-mark~\hyperref[result:main-lemma-operad-helper-functions-constant-lengths-4]{\ref*{result:main-lemma-operad-helper-functions-constant-lengths}~\ref*{result:main-lemma-operad-helper-functions-constant-lengths-4}}
        \begin{IEEEeqnarray*}{rCl}
          \IEEEeqnarraymulticol{3}{l}{
            \left(\Punshuffle{\firstmod\secondmod}{\thirdmod}\Scomposition \SpermblockingX{\thirdmod,\ldots,\thirdmod}{\Punshuffle{\firstmod}{\secondmod}}\right)(\Gpos)
          }\\
          \hspace{1em}&=&\Punshuffle{\firstmod\secondmod}{\thirdmod}\left(\left(\PunshuffleX{\firstmod}{\secondmod}{\firstsecondlayer}-1\right)\thirdmod+\thirdlayer\right)\\
          &=&(\thirdlayer-1)\firstmod\secondmod+ \PunshuffleX{\firstmod}{\secondmod}{\firstsecondlayer}\\
          &=&(\thirdlayer-1)\firstmod\secondmod+ (\TlayerOX{\firstsecondlayer}{\secondmod}-1)\firstmod+\TsliceOX{\firstsecondlayer}{\secondmod}.\IEEEyesnumber\label{eq:main-lemma-numerical-monoidality-second-helper-1-2}
        \end{IEEEeqnarray*}
        \par
        Comparing \eqref{eq:main-lemma-numerical-monoidality-second-helper-1-1} and \eqref{eq:main-lemma-numerical-monoidality-second-helper-1-2} now proves the claim for three reasons. First, since $\TlayerOX{\Gpos}{\secondmod\thirdmod}=(\TlayerOX{\TsliceOX{\Gpos}{\thirdmod}}{\secondmod}-1)\thirdmod+\TlayerOX{\Gpos}{\thirdmod}$ by Re\-mark~\hyperref[result:main-lemma-quotient-remainder-functions-composition-rules-2]{\ref*{result:main-lemma-quotient-remainder-functions-composition-rules}~\ref*{result:main-lemma-quotient-remainder-functions-composition-rules-2}} it is true that $\TlayerOX{\secondthirdlayer}{\thirdmod}=\TlayerOX{\TlayerOX{\Gpos}{\secondmod\thirdmod}}{\thirdmod}=\TlayerOX{\Gpos}{\thirdmod}=\thirdlayer$. Second, since $\TlayerOX{\Gpos}{\secondmod\thirdmod}=(\TlayerOX{\TsliceOX{\Gpos}{\thirdmod}}{\secondmod}-1)\thirdmod+\TlayerOX{\Gpos}{\thirdmod}$ by the same remark, $\TsliceOX{\secondthirdlayer}{\thirdmod}=\TsliceOX{\TlayerOX{\Gpos}{\secondmod\thirdmod}}{\thirdmod}=\TlayerOX{\TsliceOX{\Gpos}{\thirdmod}}{\secondmod}=\TlayerOX{\firstsecondlayer}{\thirdmod}$. And, third, $\TsliceOX{\firstsecondlayer}{\secondmod}=\TsliceOX{\TsliceOX{\Gpos}{\thirdmod}}{\secondmod}=\TsliceOX{\Gpos}{\secondmod\thirdmod}=\firstlayer$ by Re\-mark~\hyperref[result:main-lemma-quotient-remainder-functions-composition-rules-1]{\ref*{result:main-lemma-quotient-remainder-functions-composition-rules}~\ref*{result:main-lemma-quotient-remainder-functions-composition-rules-1}}.
      \item For any $\Glayer\in\Tcg$ one has  $\PunshuffleX{\themod}{1}{\Glayer}=(\TlayerOX{\Glayer}{1}-1)\themod+\TsliceOX{\Glayer}{1}= \Glayer$ by  $\TlayerOX{\Glayer}{1}=1$ and $\TsliceOX{\Glayer}{1}=\Glayer$. Similarly, $\PunshuffleX{1}{\themod}{\Glayer}=(\TlayerOX{\Glayer}{\themod}-1)1+\TsliceOX{\Glayer}{\themod}= \Glayer$ by $\TlayerOX{\Glayer}{\themod}=\Glayer$ and $\TsliceOX{\Glayer}{\themod}=1$. \qedhere
      \end{enumerate}
    \end{proof}

    \begin{lemma}
      For any $\Sintegersnn$\-/graded monoid object $\Galias$ in $\context$ the following are true.
      \begin{enumerate}
      \item For any elements $\firstmod,\secondmod,\thirdmod$ of $\Sintegersp$
      \begin{IEEEeqnarray*}{rCl}
        \IEEEeqnarraymulticol{3}{l}{ \TmodassocCOX{\firstmod}{\secondmod\thirdmod}{\context}{\Galias}\Scomposition \ThlfunctorOC{\firstmod}{\context}(\TmodassocCOX{\secondmod}{\thirdmod}{\context}{\Galias})
}\\          \hspace{7em}&=&\TmodassocCOX{\firstmod\secondmod}{\thirdmod}{\context}{\Galias}\Scomposition \TmodassocCOX{\firstmod}{\secondmod}{\context}{\ThlfunctorOC{\thirdmod}{\context}(\Galias)}.
      \end{IEEEeqnarray*}
    \item $\TmodassocCOX{1}{\themod}{\context}{\Galias}=\SidentityO{\ThlfunctorOC{\themod}{\context}(\Galias)}=\TmodassocCOX{\themod}{1}{\context}{\Galias}$.
      \end{enumerate}
    \end{lemma}
    \begin{proof}
      \newcommand{\newobj}{\Gobj'}
      \newcommand{\newobjX}[1]{\newobj_{#1}}
      \newcommand{\goodtuple}{X}
      \newcommand{\goodtupleX}[1]{\goodtuple_{#1}}
      \newcommand{\othergoodtuple}{Y}
      \newcommand{\othergoodtupleX}[1]{\othergoodtuple_{#1}}
      \newcommand{\newtoptuple}{T}
      \newcommand{\newtoptupleX}[1]{\newtoptuple_{#1}}
      \newcommand{\toptuple}{S}
      \newcommand{\toptupleX}[1]{\toptuple_{#1}}
      \newcommand{\lefttuple}{L}
      \newcommand{\lefttupleX}[1]{\lefttuple_{#1}}
      \newcommand{\smalllefttuple}[1]{P(#1)}      
      \newcommand{\smalllefttupleX}[2]{\smalllefttuple{#1}_{#2}}
      \newcommand{\righttuple}{R}
      \newcommand{\righttupleX}[1]{\righttuple_{#1}}
      \newcommand{\bottomtuple}{B}
      \newcommand{\bottomtupleX}[1]{\bottomtuple_{#1}}
      \newcommand{\thirdobj}{A'}
      \newcommand{\thirdobjX}[1]{\thirdobj_{#1}}
      \newcommand{\firstsecondlayer}{\mu_{1,2}}
      \newcommand{\secondthirdlayer}{\mu_{2,3}}
      \newcommand{\thirdlayer}{\mu_{3}}            
      Let $\Gobj$ be the underlying $\Sintegersnn$\-/graded object of $\Galias$ and let $\Glength\in\Sintegersnn$ be arbitrary.
      \begin{enumerate}[wide]
      \item The assertion is that the diagram 
        \begin{IEEEeqnarray*}{rCl}
          \begin{tikzpicture}
            \node (1-1) at (0,2) {$\ThlfunctorOC{\firstmod}{\context}(\ThlfunctorOC{\secondmod}{\context}(\ThlfunctorOC{\thirdmod}{\context}(\Galias)))$};
            \node (1-2) at (6,2) {$\ThlfunctorOC{\firstmod\secondmod}{\context}(\ThlfunctorOC{\thirdmod}{\context}(\Galias))$};
            \node (2-1) at (0,0) {$\ThlfunctorOC{\firstmod}{\context}(\ThlfunctorOC{\secondmod\thirdmod}{\context}(\Galias))$};
            \node (2-2) at (6,0) {$\ThlfunctorOC{\firstmod\secondmod\thirdmod}{\context}(\Galias)$};
            \draw[commutative diagrams/to head] (1-1) to node [above =5pt] {$\TmodassocCOX{\firstmod}{\secondmod}{\context}{\ThlfunctorOC{\thirdmod}{\context}(\Galias)}$} (1-2);
            \draw[commutative diagrams/to head] (1-1) to node [left] {$\ThlfunctorOC{\firstmod}{\context}(\TmodassocCOX{\secondmod}{\thirdmod}{\context}{\Galias})$} (2-1);
            \draw[commutative diagrams/to head] (1-2) to node [right] {$\TmodassocCOX{\firstmod\secondmod}{\thirdmod}{\context}{\Galias}$} (2-2);
            \draw[commutative diagrams/to head] (2-1) to node [below] {$\TmodassocCOX{\firstmod}{\secondmod\thirdmod}{\context}{\Galias}$} (2-2);
          \end{tikzpicture}
        \end{IEEEeqnarray*}
        of morphisms of $\Sintegersnn$\-/graded monoid objects in $\context$ is commutative. In the light of Lem\-ma~\ref{result:main-lemma-layer-lengths-composition-formula} the definition implies 
        \begin{IEEEeqnarray*}{rCl}
\TmodassocCOXD{\firstmod\secondmod}{\thirdmod}{\context}{\Galias}{\Glength}&=&\SbraidingM{\righttuple}{\Punshuffle{\firstmod\secondmod}{\thirdmod}}, \\ \TmodassocCOXD{\firstmod}{\secondmod\thirdmod}{\context}{\Galias}{\Glength}&=&\SbraidingM{\bottomtuple}{\Punshuffle{\firstmod}{\secondmod\thirdmod}},
        \end{IEEEeqnarray*}
        where for any $\Glayer\in \SYnumbers{\firstmod\secondmod\thirdmod}$
        \begin{IEEEeqnarray*}{rCl}
          \righttupleX{\Glayer}&\Seqpd &\GobjX{\TllX{\firstmod\secondmod\thirdmod}{\Glength}{\PunshuffleX{\firstmod\secondmod}{\thirdmod}{\Glayer}}}, \\
          \bottomtupleX{\Glayer}&\Seqpd  &\GobjX{\TllX{\firstmod\secondmod\thirdmod}{\Glength}{\PunshuffleX{\firstmod}{\secondmod\thirdmod}{\Glayer}}}.
        \end{IEEEeqnarray*}
Likewise, if $\thirdobj$ is the underlying $\Sintegersnn$\-/graded object of $\ThlfunctorOC{\thirdmod}{\context}(\Galias)$ and if
        \begin{IEEEeqnarray*}{rCl}
         \toptupleX{\firstsecondlayer}\Seqpd \thirdobjX{\TllX{\firstmod\secondmod}{\Glength}{\PunshuffleX{\firstmod}{\secondmod}{\firstsecondlayer}}}=\textstyle\bigotimes_{\thirdlayer=1}^{\thirdmod}\GobjX{\TllX{\thirdmod}{\TllX{\firstmod\secondmod}{\Glength}{\PunshuffleX{\firstmod}{\secondmod}{\firstsecondlayer}}}{\thirdlayer}} 
        \end{IEEEeqnarray*}
 for any $\firstsecondlayer\in \SYnumbers{\firstmod\secondmod}$, then
        \begin{IEEEeqnarray*}{rCl}
\TmodassocCOXD{\firstmod}{\secondmod}{\context}{\ThlfunctorOC{\thirdmod}{\context}(\Galias)}{\Glength}          &=&\SbraidingM{\toptuple}{\Punshuffle{\firstmod}{\secondmod}}=\SbraidingM{\newtoptuple}{\SpermblockingX{\thirdmod,\ldots,\thirdmod}{\Punshuffle{\firstmod}{\secondmod}}},
        \end{IEEEeqnarray*}
        where $(\thirdmod,\ldots,\thirdmod)$ has $\firstmod\secondmod$ entries, and where for any $\Glayer\in\SYnumbers{\firstmod\secondmod\thirdmod}$
        \begin{IEEEeqnarray*}{rCl}
         \newtoptupleX{\Glayer}&\Seqpd& \TllX{\firstmod\secondmod\thirdmod}{\Glength}{(\TsliceOX{\Glayer}{\thirdmod}-1)\firstmod\secondmod+\PunshuffleX{\firstmod}{\secondmod}{\TlayerOX{\Glayer}{\thirdmod}}} .
        \end{IEEEeqnarray*}
        There, the second identity results from applying  Re\-mark~\hyperref[result:main-lemma-symmetry-properties-operadicity]{\ref*{result:main-lemma-symmetry-properties}~\ref*{result:main-lemma-symmetry-properties-operadicity}} and Lem\-ma~\ref{result:main-lemma-layer-lengths-composition-formula}. Finally, for any $\firstlayer\in\SYnumbers{\firstmod}$, if
        \begin{IEEEeqnarray*}{rCl}
          \smalllefttupleX{\firstlayer}{\secondthirdlayer}&\Seqpd& \GobjX{\TllX{\secondmod\thirdmod}{\TllX{\firstmod}{\Glength}{\firstlayer}}{\PunshuffleX{\secondmod}{\thirdmod}{\secondthirdlayer}}}
        \end{IEEEeqnarray*}
        for any $\secondthirdlayer\in \SYnumbers{\secondmod\thirdmod}$, then
        \begin{IEEEeqnarray*}{Rcl}
         \TmodassocCOXD{\secondmod}{\thirdmod}{\context}{\Galias}{\TllX{\firstmod}{\Glength}{\firstlayer}} &=&\SbraidingM{\smalllefttuple{\firstlayer}}{\Punshuffle{\secondmod}{\thirdmod}}.
        \end{IEEEeqnarray*}
        It follows from the definition of $\ThlfunctorOC{\firstmod}{\context}$ that
        \begin{IEEEeqnarray*}{rCl}
          (\ThlfunctorOC{\firstmod}{\context}(\TmodassocCOX{\secondmod}{\thirdmod}{\context}{\Galias}))_{\Glength}&=&\textstyle\bigotimes_{\firstlayer=1}^{\firstmod}(\TmodassocCOX{\secondmod}{\thirdmod}{\context}{\Galias})_{\TllX{\firstmod}{\Glength}{\firstlayer}}\\
          &=&\textstyle\bigotimes_{\firstlayer=1}^{\firstmod}\SbraidingM{\smalllefttuple{\firstlayer}}{\Punshuffle{\secondmod}{\thirdmod}}\\
          &=&\textstyle\Sbraiding_{\newtoptuple}\left((\Punshuffle{\secondmod}{\thirdmod})^{\Smonoidalproduct\firstmod}\right),
        \end{IEEEeqnarray*}
        where the last step is justified by Re\-mark~\hyperref[result:main-lemma-symmetry-properties-monoidality]{\ref*{result:main-lemma-symmetry-properties}~\ref*{result:main-lemma-symmetry-properties-monoidality}}. In conclusion, on the one hand,
        \begin{IEEEeqnarray*}{rCl}
          \IEEEeqnarraymulticol{3}{l}{
            \textstyle
\left(\TmodassocCOX{\firstmod}{\secondmod\thirdmod}{\context}{\Galias}\Scomposition \ThlfunctorOC{\firstmod}{\context}(\TmodassocCOX{\secondmod}{\thirdmod}{\context}{\Galias})
\right)          _{\Glength}
}\\
\hspace{12em}&=&\textstyle \SbraidingM{\bottomtuple}{\Punshuffle{\firstmod}{\secondmod\thirdmod}}\Scomposition \Sbraiding_{\toptuple}\left((\Punshuffle{\secondmod}{\thirdmod})^{\Smonoidalproduct\firstmod}\right)\\
&=&\textstyle\Sbraiding_{\newtoptuple}\left(\Punshuffle{\firstmod}{\secondmod\thirdmod}\Scomposition(\Punshuffle{\secondmod}{\thirdmod})^{\Smonoidalproduct\firstmod}\right),
\end{IEEEeqnarray*}
where Re\-mark~\hyperref[result:main-lemma-symmetry-properties-functoriality]{\ref*{result:main-lemma-symmetry-properties}~\ref*{result:main-lemma-symmetry-properties-functoriality}} was used in the last step. The same remark also shows that, on the other hand,
\begin{IEEEeqnarray*}{rCl}
  \IEEEeqnarraymulticol{3}{l}{\textstyle
    \left(  \TmodassocCOX{\firstmod\secondmod}{\thirdmod}{\context}{\Galias}\Scomposition\TmodassocCOX{\firstmod}{\secondmod}{\context}{\ThlfunctorOC{\thirdmod}{\context}(\Galias)} \right)_{\Glength}}\\
  \hspace{10em}&=&\SbraidingM{\righttuple}{\Punshuffle{\firstmod\secondmod}{\thirdmod}}\Scomposition\SbraidingM{\newtoptuple}{\SpermblockingX{\thirdmod,\ldots,\thirdmod}{\Punshuffle{\firstmod}{\secondmod}}}\\
  &=&\SbraidingM{\newtoptuple}{\Punshuffle{\firstmod\secondmod}{\thirdmod}\Scomposition \SpermblockingX{\thirdmod,\ldots,\thirdmod}{\Punshuffle{\firstmod}{\secondmod}}}.
\end{IEEEeqnarray*}
Hence, the asserted identity follows from Lem\-ma~\hyperref[result:main-lemma-numerical-monoidality-second-helper-1]{\ref*{result:main-lemma-numerical-monoidality-second-helper}~\ref*{result:main-lemma-numerical-monoidality-second-helper-1}}.
      \item If $\newobj$ is the underlying $\Sintegersnn$\-/graded $\context$\-/object of $\ThlfunctorOC{\themod}{\context}(\Galias)$, then, by de\-fi\-ni\-tion,  $\TmodassocCOXD{1}{\themod}{\context}{\Galias}{\Glength}=\SbraidingM{\goodtuple}{\Punshuffle{1}{\themod}}$, where $\goodtupleX{\Glayer}=\GobjX{\TllX{\themod}{\TllX{1}{\Glength}{\TsliceOX{\Glayer}{\themod}}}{\TlayerOX{\Glayer}{\themod}}}=\GobjX{\TllX{\themod}{\Glength}{\Glayer}}$ for any $\Glayer\in\SYnumbers{\themod}$, and  $\TmodassocCOXD{\themod}{1}{\context}{\Galias}{\Glength}=\SbraidingM{\othergoodtuple}{\Punshuffle{\themod}{1}}$, where $\othergoodtupleX{\Glayer}=\GobjX{\TllX{1}{\TllX{\themod}{\Glength}{\TsliceOX{\Glayer}{1}}}{\TlayerOX{\Glayer}{1}}}=\GobjX{\TllX{\themod}{\Glength}{\Glayer}}$ for any $\Glayer\in\SYnumbers{\themod}$. Since $\Punshuffle{1}{\themod}$ and $\Punshuffle{\themod}{1}$ are both equal to $\SidentityO{\themod}$ by Lem\-ma~\hyperref[result:main-lemma-numerical-monoidality-second-helper-2]{\ref*{result:main-lemma-numerical-monoidality-second-helper}~\ref*{result:main-lemma-numerical-monoidality-second-helper-2}} and since $\newobjX{\Glength}=\bigotimes_{\Glayer=1}^{\themod}\GobjX{\TllX{\themod}{\Glength}{\Glayer}}$ this proves the claim. \qedhere
      \end{enumerate}
    \end{proof}
Taken together, the results of this section imply that $\TmodassocC{\context}$ does make $\ThlfunctorC{\context}$ into a normalized multiplicative action of $\Sintegersp$ on $\SmonfunctorcatX{\Sintegersnn}{\context}$.
    \begin{theorem}
      \label{result:pseudoaction}
      With $(\TmodassocCO{\firstmod}{\secondmod}{\context})_{(\firstmod,\secondmod)\in (\Sintegersp)^{\Ssetmonoidalproduct 2}}$ as product coherence and $\SidentityO{\ThlfunctorOC{1}{\context}}$ as unit coherence, $(\ThlfunctorOC{\themod}{\context})_{\themod\in\Sintegersp}$ is a strong monoidal functor from $\Sintegersp$, seen as a discrete strict monoidal category via multiplication, to the endofunctors of $\SmonfunctorcatX{\Sintegersnn}{\context}$, seen as a strict monoidal category via composition. 
\end{theorem}
\begin{proof}
  \emph{Associativity.}
  First, it needs to be proved  that for any elements $\firstmod,\secondmod,\thirdmod$ of $\Sintegersp$ the diagram of natural transformations
          \begin{IEEEeqnarray*}{rCl}
          \begin{tikzpicture}
            \node (1-1) at (0,1.5) {$\ThlfunctorOC{\firstmod}{\context}\Scomposition\ThlfunctorOC{\secondmod}{\context}\Scomposition\ThlfunctorOC{\thirdmod}{\context}$};
            \node (1-2) at (6,1.5) {$\ThlfunctorOC{\firstmod\secondmod}{\context}\Scomposition \ThlfunctorOC{\thirdmod}{\context}$};
            \node (2-1) at (0,0) {$\ThlfunctorOC{\firstmod}{\context}\Scomposition\ThlfunctorOC{\secondmod\thirdmod}{\context}$};
            \node (2-2) at (6,0) {$\ThlfunctorOC{\firstmod\secondmod\thirdmod}{\context}$};
            \draw[commutative diagrams/to head] (1-1) to node [above] {$\TmodassocCO{\firstmod}{\secondmod}{\context}\Scomposition\SidentityO{\ThlfunctorOC{\thirdmod}{\context}} $} (1-2);
            \draw[commutative diagrams/to head] (1-1) to node [left] {$\SidentityO{\ThlfunctorOC{\firstmod}{\context}}\Scomposition\TmodassocCO{\secondmod}{\thirdmod}{\context}$} (2-1);
            \draw[commutative diagrams/to head] (1-2) to node [right] {$\TmodassocCO{\firstmod\secondmod}{\thirdmod}{\context}$} (2-2);
            \draw[commutative diagrams/to head] (2-1) to node [below] {$\TmodassocCO{\firstmod}{\secondmod\thirdmod}{\context}$} (2-2);
          \end{tikzpicture}
        \end{IEEEeqnarray*}
        commutes, i.e., that
        \begin{IEEEeqnarray*}{rCl}
\TmodassocCO{\firstmod}{\secondmod\thirdmod}{\context}          \Sverticalcomposition\left(\SidentityO{\ThlfunctorOC{\firstmod}{\context}}\Scomposition\TmodassocCO{\secondmod}{\thirdmod}{\context}\right)=\TmodassocCO{\firstmod\secondmod}{\thirdmod}{\context}\Sverticalcomposition\left(\TmodassocCO{\firstmod}{\secondmod}{\context}\Scomposition\SidentityO{\ThlfunctorOC{\thirdmod}{\context}}\right),
        \end{IEEEeqnarray*}
        where $\Sverticalcomposition$ is vertical and $\Scomposition$ horizontal composition. Evaluated pointwise, this is exactly what  Lem\-ma~\hyperref[result:main-lemma-numerical-monoidality-second-helper-1]{\ref*{result:main-lemma-numerical-monoidality-second-helper}~\ref*{result:main-lemma-numerical-monoidality-second-helper-1}} showed.
        \par 
        \emph{Unitality.}   Furthermore, it is claimed that for any $\themod\in\Sintegersp$
        \begin{IEEEeqnarray*}{rCl}
\TmodassocCO{\themod}{1}{\context}\Sverticalcomposition(\SidentityO{\ThlfunctorOC{\themod}{\context}}\Scomposition\SidentityO{\ThlfunctorOC{1}{\context}})=\SidentityO{\ThlfunctorOC{\themod}{\context}}=\TmodassocCO{1}{\themod}{\context}\Sverticalcomposition(\SidentityO{\ThlfunctorOC{1}{\context}}\Scomposition\SidentityO{\ThlfunctorOC{\themod}{\context}}).
        \end{IEEEeqnarray*}
        In other words, each of $\TmodassocCO{\themod}{1}{\context}$ and $\TmodassocCO{1}{\themod}{\context}$ must be the identity transformation on $\ThlfunctorO{\themod}$, which is true by Lem\-ma~\hyperref[result:main-lemma-numerical-monoidality-second-helper-2]{\ref*{result:main-lemma-numerical-monoidality-second-helper}~\ref*{result:main-lemma-numerical-monoidality-second-helper-2}}. 
      \end{proof}
      Another way of interpreting Theorem~\ref{result:pseudoaction} is to say that by $(\ThlfunctorC{\context},\TmodassocC{\context})$ the category $\SmonfunctorcatX{\Sintegersnn}{\context}$ is equipped with the structure of a module category over $\Sintegersp$, the latter seen as a discrete strict monoidal category via multiplication.
    }  

  \section{Naturality of the construction}
  \label{division:naturality_of_the_construction}
  {
    \newcommand{\firstmod}{\themod_{1}}
    \newcommand{\secondmod}{\themod_{2}}
    \newcommand{\domcontext}{\mathbf{U}}
    \newcommand{\codcontext}{\context}
    \newcommand{\dommonoidalproduct}{\mathnormal{\otimes}_{\domcontext}}
    \newcommand{\dommonoidalproductX}{\mathbin{\otimes_{\domcontext}}}
    \newcommand{\codmonoidalproduct}{\mathnormal{\otimes}_{\codcontext}}
    \newcommand{\codmonoidalproductX}{\mathbin{\otimes_{\codcontext}}}
    \newcommand{\dommonoidalunit}{\SmonoidalunitC{\domcontext}}
    \newcommand{\codmonoidalunit}{\SmonoidalunitC{\codcontext}}
    \newcommand{\domfunctorcat}{\SfunctorcatX{\Sintegersnn}{\domcontext}}
    \newcommand{\codfunctorcat}{\SfunctorcatX{\Sintegersnn}{\codcontext}}
    \newcommand{\Gfunctor}{\mathbf{g}}
    \newcommand{\functorfunctor}{\SfunctorcatX{\Sintegersnn}{\Gfunctor}}
    \newcommand{\domdayconv}{\mathnormal{\otimes}_{\mathrm{Day},\domcontext}}
    \newcommand{\domdayconvX}{\mathbin{\otimes_{\mathrm{Day},\domcontext}}}
    \newcommand{\coddayconv}{\mathnormal{\otimes}_{\mathrm{Day},\codcontext}}
    \newcommand{\coddayconvX}{\mathbin{\otimes_{\mathrm{Day},\codcontext}}}
    \newcommand{\domdayunit}{\mathbb{I}_{\mathrm{Day},\domcontext}}
    \newcommand{\coddayunit}{\mathbb{I}_{\mathrm{Day},\codcontext}}
  \newcommand{\domdaycoproj}[2]{\iota_{\domcontext,#1,#2}}
  \newcommand{\domdaycoprojX}[4]{\iota_{\domcontext,#1,#2,#3,#4}}      
  \newcommand{\coddaycoproj}[2]{\iota_{\codcontext,#1,#2}}
  \newcommand{\coddaycoprojX}[4]{\iota_{\codcontext,#1,#2,#3,#4}}      
  \newcommand{\Galias}{\mathcal{A}}  
  \newcommand{\Gobj}{A}
  \newcommand{\GobjX}[1]{\Gobj_{#1}}  
  \newcommand{\Ganyobj}{X}
  \newcommand{\GanyobjX}[1]{\Ganyobj_{#1}}  
  \newcommand{\Gmult}{m}
  \newcommand{\GmultX}[1]{\Gmult_{#1}}
  \newcommand{\GmultXX}[2]{\Gmult_{#1,#2}}
  \newcommand{\Gunit}{e}
  \newcommand{\GunitX}[1]{\Gunit_{#1}}  
    \newcommand{\newdomleftobj}{\Ganyobj^1}
    \newcommand{\newdomleftobjX}[1]{\newdomleftobj_{#1}}
    \newcommand{\newdomrightobj}{\Ganyobj^2}
    \newcommand{\newdomrightobjX}[1]{\newdomrightobj_{#1}}
      \newcommand{\domalias}{\mathcal{A}}
      \newcommand{\codalias}{\mathcal{B}}
      \newcommand{\Gdomalias}{\mathcal{A}}
      \newcommand{\Gcodalias}{\mathcal{B}}
      \newcommand{\domobj}{A}
      \newcommand{\domobjX}[1]{\domobj_{#1}}
      \newcommand{\codobj}{B}
      \newcommand{\codobjX}[1]{\codobj_{#1}}
      \newcommand{\Gmorph}{\varphi}
      \newcommand{\GmorphX}[1]{\Gmorph_{#1}}
      \newcommand{\composedobj}{\Gobj^{\triangleleft}}
      \newcommand{\composedobjX}[1]{\composedobj_{#1}}
      \newcommand{\composedmult}{\Gmult^{\triangleleft}}
      \newcommand{\composedmultXX}[2]{\composedmult_{#1,#2}}
      \newcommand{\composedmorph}{\Gmorph^{\triangleleft}}
      \newcommand{\composedmorphX}[1]{\composedmorph_{#1}}
      \newcommand{\Gdomanyobj}{X}
      \newcommand{\GdomanyobjI}[1]{X_{#1}}
      \newcommand{\Gdomanyleftobj}{X_1}
      \newcommand{\Gdomanyrightobj}{X_2}
  \newcommand{\GfunctorI}[1]{\Gfunctor_{#1}}
  \newcommand{\leftfunctor}{\GfunctorI{1}}
  \newcommand{\rightfunctor}{\GfunctorI{2}}
  \newcommand{\Gtransf}{\mathbf{\alpha}}
  \newcommand{\GtransfX}[1]{\Gtransf_{#1}}  
      In this section it is pointed out that the construction $\context\mapsto(\ThlfunctorC{\context},\TmodassocC{\context})$ is natural in $\context$. More precisely, $(\Thlfunctor,\Tmodassoc)$ admits the structure $\Tnaturalizer$ of a lax pseudoaction of multiplicative $\Sintegersp$ on $\SmonfunctorcatX{\Sintegersnn}{\Sargph}$. 
  \subsection{Induced functors}
  \label{division:naturality_of_the_construction-induced_functors}
Monoidal functors between base categories induce functors between the corresponding categories of $\Sintegersnn$\-/graded monoid objects.
  \subsubsection{Monoidal functors between base categories}
  For any monoidal categories $\domcontext$ and $\codcontext$ and any lax monoidal functors $\Sxfromto{\Gfunctor}{\domcontext}{\codcontext}$ the monoidal coherence transformations of $\Gfunctor$ will be denoted by $\SmonoidalfunctorcoherenceC{\Gfunctor}$. For any two objects $\Gdomanyleftobj,\Gdomanyrightobj$ of $\domcontext$ this means that $\SmonoidalfunctorcoherenceCO{\Gfunctor}{\Gdomanyleftobj,\Gdomanyrightobj}$ is the coherence morphism $\Sfromto{\Gfunctor(\Gdomanyleftobj)\codmonoidalproductX\Gfunctor(\Gdomanyrightobj)}{\Gfunctor(\Gdomanyleftobj\dommonoidalproductX\Gdomanyrightobj)}$. And, $\SmonoidalfunctorcoherenceCO{\Gfunctor}{\emptyset}$ is the coherence morphism $\Sfromto{\codmonoidalunit}{\Gfunctor(\dommonoidalunit)}$ between the monoidal units. If $\domcontext$ and $\codcontext$ are both strict monoidal, then  $\SmonoidalfunctorcoherenceCO{\Gfunctor}{\GdomanyobjI{1},\ldots,\GdomanyobjI{\Gnumber}}$ is the iterated coherence morphism $\Sfromto{\Gfunctor(\GdomanyobjI{1})\codmonoidalproductX\cdots\codmonoidalproductX\Gfunctor(\GdomanyobjI{\Gnumber})}{\Gfunctor(\GdomanyobjI{1}\dommonoidalproductX\cdots\dommonoidalproductX\GdomanyobjI{\Gnumber})}$ for any $\Gnumber\in\Sintegersnn$ and any objects $\GdomanyobjI{1},\ldots,\GdomanyobjI{\Gnumber}$ of $\domcontext$.     From now on, $\Smonoidalproduct$ will stand for both $\dommonoidalproduct$ and $\codmonoidalproduct$. Likewise, $\Smonoidalunit$ will be used both for $\dommonoidalunit$ and $\codmonoidalunit$. If $\domcontext$ and $\codcontext$ are both symmetric monoidal, then $\Sbraiding$ will denote both their symmetries. The  following properties of the iterated coherences will be required.
  \begin{remark}
    \label{result:monoidal_functor_coherence_properties}
        \newcommand{\bigobj}[1]{Y_{#1}}
      \newcommand{\smallobj}[2]{X_{#1,#2}}
      \newcommand{\bigind}{\Gcounter}
      \newcommand{\smallind}{p}
      \newcommand{\dummyseq}[1]{Z_{#1}}
      \newcommand{\dummylength}{n}
      \newcommand{\Gdomanymorph}{f}
      \newcommand{\GdomanymorphI}[1]{f_{#1}}
      \newcommand{\Gdomanydomobj}{X}
      \newcommand{\GdomanydomobjI}[1]{\Gdomanydomobj_{#1}}
      \newcommand{\Gdomanycodobj}{Y}
      \newcommand{\GdomanycodobjI}[1]{\Gdomanycodobj_{#1}}
      \newcommand{\GanyobjI}[1]{X_{#1}}      
      \begin{enumerate}
      \item\label{result:monoidal_functor_coherence_properties-naturality} If $\Sxfromto{\GdomanymorphI{\Gcounter}}{\GdomanydomobjI{\Gcounter}}{\GdomanycodobjI{\Gcounter}}$ is any morphism of $\domcontext$ between any objects $\GdomanydomobjI{\Gcounter},\GdomanycodobjI{\Gcounter}$ of $\domcontext$ for each $\Gcounter\in\SYnumbers{\Gnumber}$, then
        \begin{IEEEeqnarray*}{rCl}          \textstyle\SmonoidalfunctorcoherenceCO{\Gfunctor}{\GdomanycodobjI{1},\ldots,\GdomanycodobjI{\Gnumber}}\Scomposition \left(\bigotimes_{\Gcounter=1}^{\Gnumber}\Gfunctor(\GdomanymorphI{\Gcounter})\right)&=&\textstyle\Gfunctor(\bigotimes_{\Gcounter=1}^{\Glength}\GdomanymorphI{\Gcounter})\Scomposition \SmonoidalfunctorcoherenceCO{\Gfunctor}{\GdomanydomobjI{1},\ldots,\GdomanydomobjI{\Gnumber}}.
        \end{IEEEeqnarray*}
      \item\label{result:monoidal_functor_coherence_properties-symmetry} If $\domcontext$ and $\codcontext$ are symmetric monoidal and  $\Gfunctor$ symmetric lax monoidal, then for any $\Gnumber\in\Sintegersnn$, any $\Gperm\in\Ssymgrp{\Gnumber}$, and any objects $\GdomanyobjI{1},\ldots,\GdomanyobjI{\Gnumber}$ of $\domcontext$
        \begin{IEEEeqnarray*}{rCl}
          \IEEEeqnarraymulticol{3}{l}{
          \Gfunctor(\SbraidingM{\GdomanyobjI{1},\ldots,\GdomanyobjI{\Gnumber}}{\Gperm})\Scomposition \SmonoidalfunctorcoherenceCO{\Gfunctor}{\GdomanyobjI{1},\ldots,\GdomanyobjI{\Gnumber}}
         }\\ \hspace{5em}&=&\SmonoidalfunctorcoherenceCO{\Gfunctor}{\GdomanyobjI{\GperminvX{1}},\ldots,\GdomanyobjI{\GperminvX{\Gnumber}}}\Scomposition \SbraidingM{\Gfunctor(\GdomanyobjI{1}),\ldots,\Gfunctor(\GdomanyobjI{\Gnumber})}{\Gperm}.
        \end{IEEEeqnarray*}
      \item\label{result:monoidal_functor_coherence_properties-operadicity}     For any $\Gnumber\in\Sintegersnn$, any $\Glength\in\Sintegersnn^{\Ssetmonoidalproduct\Gnumber}$ and any objects $\bigobj{1}, \ldots, \bigobj{\Gnumber}$ of $\domcontext$, if for each $\Gcounter\in\SYnumbers{\Gnumber}$ the objects $\smallobj{\Gcounter}{1},\ldots,\smallobj{\Gcounter}{\GlengthI{\Gcounter}}$ of $\domcontext$ are such that $\bigobj{\Gcounter}=\smallobj{\Gcounter}{1}\Smonoidalproduct\cdots\Smonoidalproduct\smallobj{\Gcounter}{\GlengthI{\Gcounter}}$ (meaning $\bigobj{\Gcounter}=\SmonoidalunitC{\domcontext}$ if $\GlengthI{\Gcounter}=0$), then
      \begin{IEEEeqnarray*}{rCl}
\textstyle        \SmonoidalfunctorcoherenceCO{\Gfunctor}{\bigobj{1},\ldots,\bigobj{\Gnumber}}\Scomposition(\bigotimes_{\Gcounter=1}^{\Gnumber}\SmonoidalfunctorcoherenceCO{\Gfunctor}{\smallobj{\Gcounter}{1},\ldots,\smallobj{\Gcounter}{\GlengthI{\Gcounter}}})&=&\textstyle\SmonoidalfunctorcoherenceCO{\Gfunctor}{\dummyseq{1},\ldots,\dummyseq{\dummylength}},
      \end{IEEEeqnarray*}
      where $\dummylength=\TsummerOX{\Glength}{\Gnumber}$ and $\dummyseq{\Gpos}=\smallobj{\TblockOX{\Glength}{\Gpos}}{\TplaceOX{\Glength}{\Gpos}}$ for any $\Gpos\in \SYnumbers{\dummylength}$.
    \item\label{result:monoidal_functor_coherence_properties-transformations} If $\leftfunctor=\Gfunctor$ and if $\rightfunctor$ is any second lax monoidal functor $\Sfromto{\domcontext}{\codcontext}$, then for any monoidal natural transformation $\Stwoxfromto{\Gtransf}{\leftfunctor}{\rightfunctor}$, any $\Gnumber\in\Sintegersnn$ and any objects $\GanyobjI{1},\ldots,\GanyobjI{\Gnumber}$ of $\domcontext$
      \begin{IEEEeqnarray*}{rCl}
        \IEEEeqnarraymulticol{3}{l}{
          \textstyle        \SmonoidalfunctorcoherenceCO{(\rightfunctor)}{\GanyobjI{1},\ldots,\GanyobjI{\Gnumber}}\Scomposition \left(\bigotimes_{\Gcounter=1}^{\Gnumber}\GtransfX{\GanyobjI{\Gcounter}}\right)
        }\\
        \hspace{7em}&=&\GtransfX{\GanyobjI{1}\Smonoidalproduct\cdots\Smonoidalproduct\GanyobjI{\Gnumber}}\Scomposition \SmonoidalfunctorcoherenceCO{(\leftfunctor)}{\GanyobjI{1},\ldots,\GanyobjI{\Gnumber}}.
      \end{IEEEeqnarray*}
      \end{enumerate}
    \end{remark}

  \subsubsection{Induced functors between categories of graded monoid objects}  
By postcomposition   any lax monoidal functor $\Sxfromto{\Gfunctor}{\domcontext}{\codcontext}$ between monoidal categories $\domcontext$ and $\codcontext$ induces a functor $\Sxfromto{\SmonfunctorcatX{\Sintegersnn}{\Gfunctor}}{\SmonfunctorcatX{\Sintegersnn}{\domcontext}}{\SmonfunctorcatX{\Sintegersnn}{\codcontext}}$ between the  categories of $\Sintegersnn$\-/graded monoid objects in $\domcontext$ and $\codcontext$.
  \begin{itemize}
  \item For any $\Sintegersnn$\-/graded monoid object $\Galias=(\Gobj,\Gmult)$ in $\domcontext$ the image $\SmonfunctorcatX{\Sintegersnn}{\Gfunctor}(\Galias)$ is the pair $(\composedobj,\composedmult)$, where $\composedobjX{\Glength}=\Gfunctor(\GobjX{\Glength})$ for any $\Glength\in\Sintegersnn$ and $\composedmultXX{\GlengthI{1}}{\GlengthI{2}}=\Gfunctor(\GmultXX{\GlengthI{1}}{\GlengthI{2}})\Scomposition \SmonoidalfunctorproductcoherenceCO{\Gfunctor}{\GobjX{\GlengthI{1}}}{\GobjX{\GlengthI{2}}}$ for any elements $\GlengthI{1},\GlengthI{2}$ of $\Sintegersnn$. If $\GunitX{0}$ is the $0$\-/component of the unit of $\Galias$, then $\Gfunctor(\GunitX{0})\Scomposition \SmonoidalfunctorcoherenceCO{\Gfunctor}{\emptyset}$ is that of $\SmonfunctorcatX{\Sintegersnn}{\Gfunctor}(\Galias)$. 
\item For any morphism $\Sxfromto{\Gmorph}{\Gdomalias}{\Gcodalias}$ of $\Sintegersnn$\-/graded monoid objects $\Gdomalias,\Gcodalias$ in $\domcontext$ the image $\SmonfunctorcatX{\Sintegersnn}{\Gfunctor}(\Gmorph)$ is $\composedmorph$, where $\composedmorphX{\Glength}=\Gfunctor(\GmorphX{\Glength})$ for any $\Glength\in\Sintegersnn$.
\end{itemize}
\par
If $\Gfunctor$ is in fact strong monoidal, then $\SmonfunctorcatX{\Sintegersnn}{\Gfunctor}$ restricts to a functor $\Sxfromto{\SstrongmonfunctorcatX{\Sintegersnn}{\Gfunctor}}{\SstrongmonfunctorcatX{\Sintegersnn}{\domcontext}}{\SstrongmonfunctorcatX{\Sintegersnn}{\codcontext}}$ between the categories of $\Sintegersnn$\-/graded monoid objects freely generated in degree $1$. Similarly, if $\domcontext$ and $\codcontext$ are symmetric monoidal categories and $\Gfunctor$ symmetric lax monoidal, then $\SmonfunctorcatX{\Sintegersnn}{\Gfunctor}$ restricts to a functor
$\Sxfromto{\SsymmonfunctorcatX{\Sintegersnn}{\Gfunctor}}{\SsymmonfunctorcatX{\Sintegersnn}{\domcontext}}{\SsymmonfunctorcatX{\Sintegersnn}{\codcontext}}$ between the categories of commutative $\Sintegersnn$\-/graded monoid objects.
\par
Moreover, any monoidal natural transformation $\Stwoxfromto{\Gtransf}{\leftfunctor}{\rightfunctor}$ between any lax monoidal functors $\leftfunctor,\rightfunctor$ from $\domcontext$ to $\codcontext$ induces a natural transformation $\Stwoxfromto{\SmonfunctorcatX{\Sintegersnn}{\Gtransf}}{\SmonfunctorcatX{\Sintegersnn}{\leftfunctor}}{\SmonfunctorcatX{\Sintegersnn}{\rightfunctor}}$ with $((\SmonfunctorcatX{\Sintegersnn}{\Gtransf})_{\Galias})_{\Glength}=\GtransfX{\GobjX{\Glength}}$ for any $\Sintegersnn$\-/graded monoid object $\Galias$ in $\domcontext$ with any underlying $\Sintegersnn$\-/graded $\domcontext$\-/object $\Gobj$ of $\Galias$, and any $\Glength\in\Sintegersnn$.
  \subsubsection{Base change functors with respect to Day convolution}
  Of course, any functor $\Sxfromto{\Gfunctor}{\domcontext}{\codcontext}$ between any categories $\domcontext$ and $\codcontext$ gives rise to a functor $\Sxfromto{\SfunctorcatX{\Sintegersnn}{\Gfunctor}}{\SfunctorcatX{\Sintegersnn}{\domcontext}}{\SfunctorcatX{\Sintegersnn}{\codcontext}}$ between the categories of $\Sintegersnn$\-/graded objects. 
  If  $\domcontext$ and $\codcontext$ are monoidal categories and each of them has finite coproducts over which its monoidal product distributes, then the categories $\SfunctorcatX{\Sintegersnn}{\domcontext}$ and $\SfunctorcatX{\Sintegersnn}{\codcontext}$ can be equipped with monoidal category structures $\domdayconv$ respectively $\coddayconv$ via Day convolution. Under those circumstances, if $\Gfunctor$ is a lax monoidal functor, the plain functor $\SfunctorcatX{\Sintegersnn}{\Gfunctor}$ can be upgraded into a lax monoidal one.
    \begin{itemize}
    \item For any objects $\newdomleftobj$, $\newdomrightobj$ of $\domfunctorcat$ the product coherence morphism $\SmonoidalfunctorproductcoherenceCO{(\functorfunctor)}{\newdomleftobj}{\newdomrightobj}$ between  $\functorfunctor(\newdomleftobj)\coddayconvX\functorfunctor(\newdomrightobj)$ and $\functorfunctor(\newdomleftobj\domdayconvX\newdomrightobj)$  for any elements $\GlengthI{1}$, $\GlengthI{2}$ of $\Sintegersnn$ has the component cocomponent
      \begin{IEEEeqnarray*}{rCl}        (\SmonoidalfunctorproductcoherenceCO{(\functorfunctor)}{\newdomleftobj}{\newdomrightobj})_{\GlengthI{1},\GlengthI{2}}=\Gfunctor(\domdaycoprojX{\newdomleftobj}{\newdomrightobj}{\GlengthI{1}}{\GlengthI{2}})\Scomposition\SmonoidalfunctorproductcoherenceCO{\Gfunctor}{\newdomleftobjX{\GlengthI{1}}}{\newdomrightobjX{\GlengthI{2}}},
      \end{IEEEeqnarray*}
      where $\domdaycoprojX{\newdomleftobj}{\newdomrightobj}{\GlengthI{1}}{\GlengthI{2}}$ is the coprojection $\Sfromto{\newdomleftobjX{\GlengthI{1}}\Smonoidalproduct\newdomrightobjX{\GlengthI{2}}}{(\newdomleftobj\domdayconvX\newdomrightobj)_{\GlengthI{1}+\GlengthI{2}}}$ from the definition of $\domdayconv$.
    \item The unit coherence  $\SmonoidalfunctorunitcoherenceC{(\functorfunctor)}$ from $\coddayunit$ to $\functorfunctor(\domdayunit)$  is the unique morphism with the $0$\-/component $(\SmonoidalfunctorcoherenceCO{\functorfunctor}{\emptyset})_0=\SmonoidalfunctorcoherenceCO{\Gfunctor}{\emptyset}$.
    \end{itemize}
    The lax monoidal functor $\functorfunctor$ is strong monoidal if $\Gfunctor$ is strong monoidal and preserves finite coproducts. If $\domcontext$ and $\codcontext$ are symmetric monoidal and $\Gfunctor$ is symmetric lax monoidal, then $\functorfunctor$ is symmetric lax monoidal as well.
    \par
    In any case, the base change functor induced by $\SfunctorcatX{\Sintegersnn}{\Gfunctor}$ between the categories of monoid objects in the monoidal categories $\SfunctorcatX{\Sintegersnn}{\domcontext}$ and $\SfunctorcatX{\Sintegersnn}{\codcontext}$ then coincides with $\SmonfunctorcatX{\Sintegersnn}{\Gfunctor}$ under the identification from Section~\ref{division:preliminaries-monoidal_product_of_graded_objects-monoid_objects_with_respect_to_day_convolution}.
    \subsection{The natural transformation}
    \label{division:naturality_of_the_construction-the_natural_isomorphism} In the following, let $\domcontext$ and $\codcontext$ be any strict symmetric monoidal categories and  $\Sxfromto{\Gfunctor}{\domcontext}{\codcontext}$ any lax monoidal functor.
    \begin{definition}
      Let $\TnaturalizerCO{\themod}{\Gfunctor}$ denote the following family of morphisms of $\Sintegersnn$\-/graded $\codcontext$\-/objects,  indexed by  all $\Sintegersnn$\-/graded monoid objects in $\domcontext$: For any $\Sintegersnn$\-/graded monoid object  $\Galias$ in $\domcontext$ 
      the member  $\TnaturalizerCOX{\themod}{\Gfunctor}{\Galias}$ is the morphism with $\TnaturalizerCOXD{\themod}{\Gfunctor}{\Galias}{\Glength}\Seqpd \SmonoidalfunctorcoherenceCO{\Gfunctor}{\GobjX{\TllX{\themod}{\Glength}{1}},\ldots,\GobjX{\TllX{\themod}{\Glength}{\themod}}}$ for any $\Glength\in\Sintegersnn$, 
      where $\Gobj$ is the underlying $\Sintegersnn$\-/graded $\domcontext$\-/object of $\Galias$.
\end{definition}

\begin{lemma} 
  \label{result:main-lemma-naturality-of-construction-helper}
For any $\Sintegersnn$\-/graded monoid object $\Galias$ in $\domcontext$ the family   $\TnaturalizerCOX{\themod}{\Gfunctor}{\Galias}$ is a morphism $\Sfromto{\ThlfunctorOC{\themod}{\codcontext}( \SmonfunctorcatX{\Sintegersnn}{\Gfunctor}(\Galias))}{\SmonfunctorcatX{\Sintegersnn}{\Gfunctor}( \ThlfunctorOC{\themod}{\domcontext}(\Galias))}$ of  $\Sintegersnn$\-/graded monoid objects in $\codcontext$.
\end{lemma}
\begin{proof}

  \newcommand{\hlmarker}{^{\mybar}}
  \newcommand{\pfhlmarker}{^{\triangleleft \mybar}}
  \newcommand{\pfmarker}{^{\triangleleft}}
  \newcommand{\hlpfmarker}{^{\mybar \triangleleft}}
  \newcommand{\hlobj}{\Gobj\hlmarker}
  \newcommand{\hlobjX}[1]{\hlobj_{#1}}
  \newcommand{\hlmult}{\Gmult\hlmarker}
  \newcommand{\hlmultX}[1]{\hlmult_{#1}}
  \newcommand{\hlmultXX}[2]{\hlmult_{#1,#2}}
  \newcommand{\hlunit}{\Gunit\hlmarker}
  \newcommand{\hlunitX}[1]{\hlunit_{#1}}
  \newcommand{\pfhlobj}{\Gobj\pfhlmarker}
  \newcommand{\pfhlobjX}[1]{\pfhlobj_{#1}}
  \newcommand{\pfhlmult}{\Gmult\pfhlmarker}
  \newcommand{\pfhlmultX}[1]{\pfhlmult_{#1}}
  \newcommand{\pfhlmultXX}[2]{\pfhlmult_{#1,#2}}
  \newcommand{\pfhlunit}{\Gunit\pfhlmarker}
  \newcommand{\pfhlunitX}[1]{\pfhlunit_{#1}}
  \newcommand{\pfobj}{\Gobj\pfmarker}
  \newcommand{\pfobjX}[1]{\pfobj_{#1}}
  \newcommand{\pfmult}{\Gmult\pfmarker}
  \newcommand{\pfmultX}[1]{\pfmult_{#1}}
  \newcommand{\pfmultXX}[2]{\pfmult_{#1,#2}}
  \newcommand{\pfunit}{\Gunit\pfmarker}
  \newcommand{\pfunitX}[1]{\pfunit_{#1}}
  \newcommand{\hlpfobj}{\Gobj\hlpfmarker}
  \newcommand{\hlpfobjX}[1]{\hlpfobj_{#1}}
  \newcommand{\hlpfmult}{\Gmult\hlpfmarker}
  \newcommand{\hlpfmultX}[1]{\hlpfmult_{#1}}
  \newcommand{\hlpfmultXX}[2]{\hlpfmult_{#1,#2}}
  \newcommand{\hlpfunit}{\Gunit\hlpfmarker}
  \newcommand{\hlpfunitX}[1]{\hlpfunit_{#1}}
  \newcommand{\leftlength}{\GlengthI{1}}
  \newcommand{\rightlength}{\GlengthI{2}}
  \newcommand{\sumlength}{\leftlength+\rightlength}
  \newcommand{\goodperm}{\Twrperm{\themod}{\leftlength}}
  \newcommand{\bigseq}{Y}
  \newcommand{\bigobj}[1]{Y_{#1}}
  \newcommand{\smallseq}[1]{X_{#1}}
  \newcommand{\smallobj}[2]{X_{#1,#2}}
  \newcommand{\dummyseq}{Z}
  \newcommand{\dummyobj}[1]{Z_{#1}}
  Five $\Sintegersnn$\-/graded monoid objects need to be discussed in the following. 
  Let $(\Gobj,\Gmult)\Seqpd \Galias$ and let $\GunitX{0}$ be the $0$\-/component of the unit of $\Galias$. Moreover, let $(\pfobj,\pfmult)\Seqpd \SmonfunctorcatX{\Sintegersnn}{\Gfunctor}(\Galias)$ and  $(\hlpfobj,\hlpfmult)\Seqpd\ThlfunctorOC{\themod}{\domcontext}(\SmonfunctorcatX{\Sintegersnn}{\Gfunctor}(\Galias))$ and let $\pfunitX{0}$ and $\hlpfunitX{0}$ be the  $0$\-/components of the units of $(\pfobj,\pfmult)$ and $(\hlpfobj,\hlpfmult)$, respectively.
Furthermore, let $(\hlobj,\hlmult)\Seqpd \ThlfunctorOC{\themod}{\domcontext}(\Galias)$ as well as  $(\pfhlobj,\pfhlmult)\Seqpd\SmonfunctorcatX{\Sintegersnn}{\Gfunctor}( \ThlfunctorOC{\themod}{\domcontext}(\Galias))$ and let $\hlunitX{0}$ and $\pfhlunitX{0}$ be the $0$\-/components of their respective units.  
  \par
  \emph{Multiplicativity.} For any two elements $\leftlength$, $\rightlength$ of $\Sintegersnn$
  \begin{IEEEeqnarray*}{rCl}
   \TnaturalizerCOXD{\themod}{\Gfunctor}{\Galias}{\sumlength}\Scomposition \hlpfmultXX{\leftlength}{\rightlength}= \pfhlmultXX{\leftlength}{\rightlength}\Scomposition (\TnaturalizerCOXD{\themod}{\Gfunctor}{\Galias}{\leftlength}\Smonoidalproduct\TnaturalizerCOXD{\themod}{\Gfunctor}{\Galias}{\rightlength}),\IEEEyesnumber\IEEEeqnarraynumspace\label{eq:main-lemma-naturality-of-construction-helper-1}
  \end{IEEEeqnarray*}
  as explained hereafter. 
  \par
  \emph{Step~1.} If $\pfobjX{\TllF{\themod}{\leftlength}}$ and $\pfobjX{\TllF{\themod}{\rightlength}}$ denote  $(\pfobjX{\TllX{\themod}{\leftlength}{1}},\ldots,\pfobjX{\TllX{\themod}{\leftlength}{\themod}})$ and   $(\pfobjX{\TllX{\themod}{\rightlength}{1}},\ldots, \pfobjX{\TllX{\themod}{\rightlength}{\themod}})$, respectively, and if $\concatenation$ indicates the concatenation of tuples, then by definition
  \begin{IEEEeqnarray*}{rCl}
    \hlpfmultXX{\leftlength}{\rightlength}&=&\textstyle\left(\bigotimes_{\Glayer=1}^{\themod}\pfmultXX{\TllX{\themod}{\leftlength}{\Glayer}}{\TllX{\themod}{\rightlength}{\TlayerX{\Glayer-\leftlength}}}\right)\Scomposition \SbraidingM{\pfobjX{\TllF{\themod}{\leftlength}}\concatenationX\pfobjX{\TllF{\themod}{\rightlength}}}{\goodperm}.
  \end{IEEEeqnarray*}
  Here, for any $\Glayer\in\Tcg$ 
\begin{IEEEeqnarray*}{rCl}
  \IEEEeqnarraymulticol{3}{l}{ \pfmultXX{\TllX{\themod}{\leftlength}{\Glayer}}{\TllX{\themod}{\rightlength}{\TlayerX{\Glayer-\leftlength}}}
  }\\
  &=&\Gfunctor(\GmultXX{\TllX{\themod}{\leftlength}{\Glayer}}{\TllX{\themod}{\rightlength}{\TlayerX{\Glayer-\leftlength}}})\Scomposition \SmonoidalfunctorproductcoherenceCO{\Gfunctor}{\GobjX{\TllX{\themod}{\leftlength}{\Glayer}}}{\GobjX{\TllX{\themod}{\rightlength}{\TlayerX{\Glayer-\leftlength}}}}.
\end{IEEEeqnarray*}
Hence, and since $\TnaturalizerCOXD{\themod}{\Gfunctor}{\Galias}{\sumlength}=\SmonoidalfunctorcoherenceCO{\Gfunctor}{\GobjX{\TllF{\themod}{\sumlength}}}$  the left\-/hand side of \eqref{eq:main-lemma-naturality-of-construction-helper-1} is equal to 
\begin{IEEEeqnarray*}{rCl}
  \IEEEeqnarraymulticol{3}{l}{
    \TnaturalizerCOXD{\themod}{\Gfunctor}{\Galias}{\sumlength}\Scomposition \hlpfmultXX{\leftlength}{\rightlength}
  }\\
\hspace{.5em}  &=&
\textstyle    \SmonoidalfunctorcoherenceCO{\Gfunctor}{\GobjX{\TllF{\themod}{\sumlength}}}\Scomposition
\left(\bigotimes_{\Glayer=1}^{\themod}\Gfunctor(\GmultXX{\TllX{\themod}{\leftlength}{\Glayer}}{\TllX{\themod}{\rightlength}{\TlayerX{\Glayer-\leftlength}}})\right)  \IEEEyesnumber\label{eq:main-lemma-naturality-of-construction-helper-2} \\
&&\textstyle\hspace{.5em} {}\Scomposition\left(\bigotimes_{\Glayer=1}^{\themod} \SmonoidalfunctorproductcoherenceCO{\Gfunctor}{\GobjX{\TllX{\themod}{\leftlength}{\Glayer}}}{\GobjX{\TllX{\themod}{\rightlength}{\TlayerX{\Glayer-\leftlength}}}}\right)\Scomposition \SbraidingM{\pfobjX{\TllF{\themod}{\leftlength}}\concatenationX\pfobjX{\TllF{\themod}{\rightlength}}}{\goodperm},
\end{IEEEeqnarray*}
where $\GobjX{\TllF{\themod}{\sumlength}}$ is the tuple $(\GobjX{\TllX{\themod}{\sumlength}{1}},\ldots,\GobjX{\TllX{\themod}{\sumlength}{\themod}})$.
\par
\emph{Step~2.} Moreover, since $\Gfunctor$ is lax monoidal Re\-mark~\hyperref[result:monoidal_functor_coherence_properties-naturality]{\ref*{result:monoidal_functor_coherence_properties}~\ref*{result:monoidal_functor_coherence_properties-naturality}} implies
\begin{IEEEeqnarray*}{l}
\textstyle  \SmonoidalfunctorcoherenceCO{\Gfunctor}{\GobjX{\TllF{\themod}{\sumlength}}}\Scomposition
  \left(\bigotimes_{\Glayer=1}^{\themod}\Gfunctor(\GmultXX{\TllX{\themod}{\leftlength}{\Glayer}}{\TllX{\themod}{\rightlength}{\TlayerX{\Glayer-\leftlength}}})\right)\\
  \hspace{5em}{}=\textstyle\Gfunctor\left(\bigotimes_{\Glayer=1}^{\themod}\GmultXX{\TllX{\themod}{\leftlength}{\Glayer}}{\TllX{\themod}{\rightlength}{\TlayerX{\Glayer-\leftlength}}}\right)\Scomposition \SmonoidalfunctorcoherenceCO{\Gfunctor}{\bigobj{1},\ldots,\bigobj{\themod}},
\end{IEEEeqnarray*}
where $\bigobj{\Glayer}\Seqpd \GobjX{\TllX{\themod}{\leftlength}{\Glayer}}\Smonoidalproduct\GobjX{\TllX{\themod}{\rightlength}{\TlayerX{\Glayer-\leftlength}}}$ for any $\Glayer\in \Tcg$. 
Furthermore, by Re\-mark~\hyperref[result:monoidal_functor_coherence_properties-operadicity]{\ref*{result:monoidal_functor_coherence_properties}~\ref*{result:monoidal_functor_coherence_properties-operadicity}}, 
\begin{IEEEeqnarray*}{rCl}
 \textstyle \SmonoidalfunctorcoherenceCO{\Gfunctor}{\bigobj{1},\ldots,\bigobj{\themod}}\Scomposition\left(\bigotimes_{\Glayer=1}^{\themod} \SmonoidalfunctorproductcoherenceCO{\Gfunctor}{\GobjX{\TllX{\themod}{\leftlength}{\Glayer}}}{\GobjX{\TllX{\themod}{\rightlength}{\TlayerX{\Glayer-\leftlength}}}}\right) &=&\SmonoidalfunctorcoherenceCO{\Gfunctor}{\dummyobj{1},\ldots,\dummyobj{2\themod}}.
\end{IEEEeqnarray*}
where for any $\Gpos\in\SYnumbers{2\themod}$ the object $\dummyobj{\Gpos}$ is given by  $\GobjX{\TllX{\themod}{\leftlength}{\TsliceOX{\Gpos}{2}}}$ if $\TlayerOX{\Gpos}{2}=1$ and by $\GobjX{\TllX{\themod}{\rightlength}{\TlayerX{\TsliceOX{\Gpos}{2}}-\leftlength}}$ if $\TlayerOX{\Gpos}{2}=2$. Successively inserting these two identities into \eqref{eq:main-lemma-naturality-of-construction-helper-2} shows that the left\-/hand side of \eqref{eq:main-lemma-naturality-of-construction-helper-1} is given by
\begin{IEEEeqnarray*}{rCl}
  \IEEEeqnarraymulticol{3}{l}{
    \TnaturalizerCOXD{\themod}{\Gfunctor}{\Galias}{\sumlength}\Scomposition \hlpfmultXX{\leftlength}{\rightlength}
  }\\
\hspace{.5em}  &=&
\textstyle\Gfunctor\left(\bigotimes_{\Glayer=1}^{\themod}\GmultXX{\TllX{\themod}{\leftlength}{\Glayer}}{\TllX{\themod}{\rightlength}{\TlayerX{\Glayer-\leftlength}}}\right)\Scomposition \SmonoidalfunctorcoherenceCO{\Gfunctor}{\dummyobj{1},\ldots,\dummyobj{2\themod}} \IEEEyesnumber\label{eq:main-lemma-naturality-of-construction-helper-3} \\
&&\textstyle\hspace{16em} {}\Scomposition \SbraidingM{\pfobjX{\TllF{\themod}{\leftlength}}\concatenationX\pfobjX{\TllF{\themod}{\rightlength}}}{\goodperm}.
\end{IEEEeqnarray*}
\par
\emph{Step~3.} If $\GobjX{\TllF{\themod}{\leftlength}}$ and $\GobjX{\TllF{\themod}{\rightlength}}$ denote $(\GobjX{\TllX{\themod}{\leftlength}{1}},\ldots,\GobjX{\TllX{\themod}{\leftlength}{\themod}})$ and $(\GobjX{\TllX{\themod}{\rightlength}{1}},\ldots,\GobjX{\TllX{\themod}{\rightlength}{\themod}})$, respectively, then it is the assumption that $\Gfunctor$ is not just a lax monoidal functor but also symmetric that by Re\-mark~\hyperref[result:monoidal_functor_coherence_properties-symmetry]{\ref*{result:monoidal_functor_coherence_properties}~\ref*{result:monoidal_functor_coherence_properties-symmetry}} implies
\begin{IEEEeqnarray*}{l}
  \SmonoidalfunctorcoherenceCO{\Gfunctor}{\dummyobj{1},\ldots,\dummyobj{2\themod}}\Scomposition \SbraidingM{\pfobjX{\TllF{\themod}{\leftlength}}\concatenationX\pfobjX{\TllF{\themod}{\rightlength}}}{\goodperm}\\
\hspace{5em}  {}= \Gfunctor(\SbraidingM{\GobjX{\TllF{\themod}{\leftlength}}\concatenationX\GobjX{\TllF{\themod}{\rightlength}}}{\goodperm})\Scomposition\SmonoidalfunctorcoherenceCO{\Gfunctor}{\GobjX{\TllF{\themod}{\leftlength}}\concatenationX\GobjX{\TllF{\themod}{\rightlength}}}
\end{IEEEeqnarray*}
since for any $\Gpos\in\SYnumbers{\themod}$ the object $\dummyobj{\goodperm(\Gpos)}$ is $\GobjX{\TllX{\themod}{\leftlength}{\TlayerX{\Gpos}}}$ if $\TsliceX{\Gpos}=1$ and $\GobjX{\TllX{\themod}{\rightlength}{\TlayerX{\Gpos}}}$ if $\TsliceX{\Gpos}=2$.
Moreover, by the definition of $\ThlfunctorOC{\themod}{\domcontext}$,
\begin{IEEEeqnarray*}{rCl}
\hlmultXX{\leftlength}{\rightlength}&=&\textstyle  (\bigotimes_{\Glayer=1}^{\themod}\GmultXX{\TllX{\themod}{\leftlength}{\Glayer}}{\TllX{\themod}{\rightlength}{\TlayerX{\Glayer-\leftlength}}})\Scomposition\SbraidingM{\GobjX{\TllF{\themod}{\leftlength}}\concatenationX\GobjX{\TllF{\themod}{\rightlength}}}{\goodperm}.
\end{IEEEeqnarray*}
Combining these two identities with  \eqref{eq:main-lemma-naturality-of-construction-helper-3} thus shows
\begin{IEEEeqnarray*}{rCl}
    ((\ThlfunctorOC{\themod}{\Gfunctor})_{\Galias})_{\sumlength}\Scomposition \hlpfmultXX{\leftlength}{\rightlength}
&=&\Gfunctor(\hlmultXX{\leftlength}{\rightlength})\Scomposition\SmonoidalfunctorcoherenceCO{\Gfunctor}{\GobjX{\TllF{\themod}{\leftlength}}\concatenationX\GobjX{\TllF{\themod}{\rightlength}}}. \IEEEyesnumber\label{eq:main-lemma-naturality-of-construction-helper-4}
\end{IEEEeqnarray*}
\par
\emph{Step~4.} Applying Re\-mark~\hyperref[result:monoidal_functor_coherence_properties-operadicity]{\ref*{result:monoidal_functor_coherence_properties}~\ref*{result:monoidal_functor_coherence_properties-operadicity}} a second time permits one to infer
\begin{IEEEeqnarray*}{rCl}
  \SmonoidalfunctorproductcoherenceCO{\Gfunctor}{\hlobjX{\leftlength}}{\hlobjX{\rightlength}}\Scomposition (\SmonoidalfunctorcoherenceCO{\Gfunctor}{\GobjX{\TllF{\themod}{\leftlength}}}\Smonoidalproduct\SmonoidalfunctorcoherenceCO{\Gfunctor}{\GobjX{\TllF{\themod}{\rightlength}}})=\SmonoidalfunctorcoherenceCO{\Gfunctor}{\GobjX{\TllF{\themod}{\leftlength}}\concatenationX\GobjX{\TllF{\themod}{\rightlength}}}.
\end{IEEEeqnarray*}
since $\hlobjX{\leftlength}=\bigotimes_{\Glayer=1}^\themod\GobjX{\TllX{\themod}{\leftlength}{\Glayer}}$ and $\hlobjX{\rightlength}=\bigotimes_{\Glayer=1}^\themod\GobjX{\TllX{\themod}{\rightlength}{\Glayer}}$. Given that,  furthermore, $\SmonoidalfunctorcoherenceCO{\Gfunctor}{\GobjX{\TllF{\themod}{\leftlength}}}=\TnaturalizerCOXD{\themod}{\Gfunctor}{\Galias}{\leftlength}$ and $\SmonoidalfunctorcoherenceCO{\Gfunctor}{\GobjX{\TllF{\themod}{\rightlength}}}=\TnaturalizerCOXD{\themod}{\Gfunctor}{\Galias}{\rightlength}$, it thus follows from \eqref{eq:main-lemma-naturality-of-construction-helper-4} that 
\begin{IEEEeqnarray*}{rCl}
  \TnaturalizerCOXD{\themod}{\Gfunctor}{\Galias}{\sumlength}\Scomposition \hlpfmultXX{\leftlength}{\rightlength}
  &=&\Gfunctor(\hlmultXX{\leftlength}{\rightlength})\Scomposition
  \SmonoidalfunctorproductcoherenceCO{\Gfunctor}{\hlobjX{\leftlength}}{\hlobjX{\rightlength}}   \\
  &&\hspace{4em}{}\Scomposition (\TnaturalizerCOXD{\themod}{\Gfunctor}{\Galias}{\leftlength}\Smonoidalproduct\TnaturalizerCOXD{\themod}{\Gfunctor}{\Galias}{\rightlength})\\
  &=&\pfhlmultXX{\leftlength}{\rightlength}\Scomposition (\TnaturalizerCOXD{\themod}{\Gfunctor}{\Galias}{\leftlength}\Smonoidalproduct\TnaturalizerCOXD{\themod}{\Gfunctor}{\Galias}{\rightlength}).
\end{IEEEeqnarray*}
Thus, \eqref{eq:main-lemma-naturality-of-construction-helper-1} has been verified.
  \par
  \emph{Unitality.} It is also true that
  \begin{IEEEeqnarray*}{rCl}
    \TnaturalizerCOXD{\themod}{\Gfunctor}{\Galias}{0}\Scomposition \hlpfunitX{0} = \pfhlunitX{0}.
  \end{IEEEeqnarray*}
  Since $\hlpfunitX{0}=(\pfunitX{0})^{\Smonoidalproduct \themod}$  and $\hlunitX{0}=(\GunitX{0})^{\Smonoidalproduct\themod}$ by Lem\-ma~\hyperref[result:monoid_version-welldefinedness-object_level]{\ref*{result:monoid_version-welldefinedness}~\ref*{result:monoid_version-welldefinedness-object_level}} and since $\pfunitX{0}=\Gfunctor(\GunitX{0})\Scomposition\SmonoidalfunctorcoherenceCO{\Gfunctor}{\emptyset}$ by  and $\pfhlunitX{0}=\Gfunctor(\hlunitX{0})\Scomposition \SmonoidalfunctorcoherenceCO{\Gfunctor}{\emptyset}$ by definition   the above means 
  \begin{IEEEeqnarray*}{rCl}
    \SmonoidalfunctorcoherenceCO{\Gfunctor}{\GobjX{0},\ldots,\GobjX{0}}\Scomposition (\Gfunctor(\GunitX{0})\Scomposition \SmonoidalfunctorcoherenceCO{\Gfunctor}{\emptyset})^{\Smonoidalproduct \themod }=\Gfunctor((\GunitX{0})^{\Smonoidalproduct \themod})\Scomposition \SmonoidalfunctorcoherenceCO{\Gfunctor}{\emptyset}.
  \end{IEEEeqnarray*}
  And this holds since $\SmonoidalfunctorcoherenceCO{\Gfunctor}{\GobjX{0},\ldots,\GobjX{0}}\Scomposition \Gfunctor(\GunitX{0})^{\Smonoidalproduct \themod }= \Gfunctor((\GunitX{0})^{\Smonoidalproduct \themod })\Scomposition\SmonoidalfunctorcoherenceCO{\Gfunctor}{\Smonoidalunit,\ldots,\Smonoidalunit}$ by Re\-mark~\hyperref[result:monoidal_functor_coherence_properties-naturality]{\ref*{result:monoidal_functor_coherence_properties}~\ref*{result:monoidal_functor_coherence_properties-naturality}} and $\SmonoidalfunctorcoherenceCO{\Gfunctor}{\Smonoidalunit,\ldots,\Smonoidalunit}\Scomposition (\SmonoidalfunctorcoherenceCO{\Gfunctor}{\emptyset})^{\Smonoidalproduct \themod }=\SmonoidalfunctorcoherenceCO{\Gfunctor}{\emptyset}$ by Re\-mark~\hyperref[result:monoidal_functor_coherence_properties-operadicity]{\ref*{result:monoidal_functor_coherence_properties}~\ref*{result:monoidal_functor_coherence_properties-operadicity}}.
\end{proof}
  
\begin{proposition}
  \label{result:main-lemma-naturality-of-construction}
  \begin{enumerate}
  \item The family $\TnaturalizerCO{\themod}{\Gfunctor}$ is a natural transformation from $\ThlfunctorOC{\themod}{\codcontext}\Scomposition \SmonfunctorcatX{\Sintegersnn}{\Gfunctor}$ to $\SmonfunctorcatX{\Sintegersnn}{\Gfunctor}\Scomposition \ThlfunctorOC{\themod}{\domcontext}$.
  \item If $\Gfunctor$ is strong monoidal, then $\TnaturalizerCO{\themod}{\Gfunctor}$ is even a natural isomorphism. 
  \end{enumerate}
    \end{proposition}
    \begin{proof}
      \begin{enumerate}[wide]
      \item Let $\domalias$ and $\codalias$ be any $\Sintegersnn$\-/graded monoid objects in $\domcontext$ with underlying $\Sintegersnn$\-/graded $\domcontext$\-/objects $\domobj$ respectively $\codobj$. Then, for any morphism $\Sxfromto{\Gmorph}{\domalias}{\codalias}$ of $\Sintegersnn$\-/graded monoid objects in $\domcontext$ what needs to be proved is that
        \begin{IEEEeqnarray*}{rCl}
          \TnaturalizerCOX{\themod}{\Gfunctor}{\codalias}\Scomposition \ThlfunctorOC{\themod}{\codcontext}( \SmonfunctorcatX{\Sintegersnn}{\Gfunctor}(\Gmorph))=\SmonfunctorcatX{\Sintegersnn}{\Gfunctor}( \ThlfunctorOC{\themod}{\domcontext}(\Gmorph))\Scomposition \TnaturalizerCOX{\themod}{\Gfunctor}{\domalias}.
        \end{IEEEeqnarray*}
Unwinding the definitions shows that this is true if and only if for any $\Glength\in\Sintegersnn$
        \begin{IEEEeqnarray*}{l}
          \textstyle \SmonoidalfunctorcoherenceCO{\Gfunctor}{\codobjX{\TllX{\themod}{\Glength}{1}},\ldots,\codobjX{\TllX{\themod}{\Glength}{\themod}}}\Scomposition\left(\bigotimes_{\Glayer=1}^{\themod} \Gfunctor(\GmorphX{\TllX{\themod}{\Glength}{\Glayer}})\right)\\
\hspace{10em}          {}=\textstyle\Gfunctor(\bigotimes_{\Glayer=1}^{\themod} \GmorphX{\TllX{\themod}{\Glength}{\Glayer}})\Scomposition \SmonoidalfunctorcoherenceCO{\Gfunctor}{\domobjX{\TllX{\themod}{\Glength}{1}},\ldots,\domobjX{\TllX{\themod}{\Glength}{\themod}}},
        \end{IEEEeqnarray*}
        which holds by Re\-mark~\hyperref[result:monoidal_functor_coherence_properties-naturality]{\ref*{result:monoidal_functor_coherence_properties}~\ref*{result:monoidal_functor_coherence_properties-naturality}}.
      \item Every member of the family $\TnaturalizerCO{\themod}{\Gfunctor}$ is a coherence morphism of $\Gfunctor$. Hence,  $\TnaturalizerCO{\themod}{\Gfunctor}$ consists of isomorphisms if $\Gfunctor$ is strong monoidal.
        \qedhere
      \end{enumerate}
    \end{proof}

    \begin{lemma}
      \label{result:naturalizer-equivariance-helper}
      For any $\Sintegersnn$\-/graded monoid object $\Galias$ in $\domcontext$ the following are true.
      \begin{enumerate}
      \item\label{result:naturalizer-equivariance-helper-1} For any elements $\firstmod,\secondmod$ of $\Sintegersp$
        \begin{IEEEeqnarray*}{rCl}
          \IEEEeqnarraymulticol{3}{l}{ \SmonfunctorcatX{\Sintegersnn}{\Gfunctor}(\TmodassocCOX{\firstmod}{\secondmod}{\domcontext}{\Galias})\Scomposition \TnaturalizerCOX{\firstmod}{\Gfunctor}{\ThlfunctorOC{\secondmod}{\domcontext}(\Galias)}\Scomposition\ThlfunctorOC{\firstmod}{\codcontext}(\TnaturalizerCOX{\secondmod}{\Gfunctor}{\Galias})
            }\\
\hspace{10em}          &=&\TnaturalizerCOX{\firstmod\secondmod}{\Gfunctor}{\Galias}\Scomposition \TmodassocCOX{\firstmod}{\secondmod}{\codcontext}{\SmonfunctorcatX{\Sintegersnn}{\Gfunctor}(\Galias)}.
        \end{IEEEeqnarray*}
      \item\label{result:naturalizer-equivariance-helper-2}   $\TnaturalizerCOX{1}{\Gfunctor}{\Galias}=\SidentityO{\SmonfunctorcatX{\Sintegersnn}{\Gfunctor}(\Galias)}$.
      \end{enumerate}
    \end{lemma}
    \begin{proof}
      \newcommand{\firstlayer}{\GlayerI{1}}
      \newcommand{\secondlayer}{\GlayerI{2}}
      \newcommand{\newobj}{\Gobj'}
      \newcommand{\newobjX}[1]{\newobj_{#1}}
      \newcommand{\pfobj}{\Gobj^{\triangleleft}}
      \newcommand{\pfobjX}[1]{\pfobj_{#1}}
      \newcommand{\smallobjX}[2]{X_{#1,#2}}
      \newcommand{\bigobjX}[1]{Y_{#1}}
      \newcommand{\compobjX}[1]{Z_{#1}}
      \newcommand{\helpobjX}[1]{T_{#1}}
      \newcommand{\invhelpobjX}[1]{R_{#1}}                  
      Let $\Gobj$ be the underlying $\Sintegersnn$\-/graded $\domcontext$\-/object of $\Galias$ and let $\Glength\in\Sintegersnn$ be arbitrary. 
      \begin{enumerate}[wide]
      \item The claim is equivalent to saying that the diagram
        \begin{IEEEeqnarray*}{rCl}
          \begin{tikzpicture}
            \def\dx{1cm}
            \def\dy{1cm}
            \node (startnode) at ({0*\dx},{3*\dy}) {$\ThlfunctorOC{\firstmod}{\codcontext}(\ThlfunctorOC{\secondmod}{\codcontext}(\SmonfunctorcatX{\Sintegersnn}{\Gfunctor}(\Galias)))$};
            \node (endnode) at ({5.25*\dx},{0*\dy}) {$\SmonfunctorcatX{\Sintegersnn}{\Gfunctor}(\ThlfunctorOC{\firstmod\secondmod}{\domcontext}(\Galias))$};
            \node (first-1) at ({0*\dx},{0*\dy}) {$\ThlfunctorOC{\firstmod\secondmod}{\codcontext}(\SmonfunctorcatX{\Sintegersnn}{\Gfunctor}(\Galias))$};
            \node (second-1) at ({5.25*\dx},{3*\dy}) {$\ThlfunctorOC{\firstmod}{\codcontext}(\SmonfunctorcatX{\Sintegersnn}{\Gfunctor}(\ThlfunctorOC{\secondmod}{\domcontext}(\Galias)))$}; 
            \node (second-2) at ({5.25*\dx},{1.5*\dy}) {$\SmonfunctorcatX{\Sintegersnn}{\Gfunctor}(\ThlfunctorOC{\firstmod}{\domcontext}(\ThlfunctorOC{\secondmod}{\domcontext}(\Galias)))$};
            \draw[commutative diagrams/to head] (startnode) to node[left] {$\TmodassocCOX{\firstmod}{\secondmod}{\codcontext}{\SmonfunctorcatX{\Sintegersnn}{\Gfunctor}(\Galias)}$} (first-1);
            \draw[commutative diagrams/to head] (first-1) to node[below={.25*\dy}] {$\TnaturalizerCOX{\firstmod\secondmod}{\Gfunctor}{\Galias}$} (endnode);
            \draw[commutative diagrams/to head] (startnode) to node[above = {.25*\dy}] {$\ThlfunctorOC{\firstmod}{\codcontext}(\TnaturalizerCOX{\secondmod}{\Gfunctor}{\Galias}$} (second-1);
            \draw[commutative diagrams/to head] (second-1) to node[right] {$\TnaturalizerCOX{\firstmod}{\Gfunctor}{\ThlfunctorOC{\secondmod}{\domcontext}(\Galias)}$} (second-2);
            \draw[commutative diagrams/to head] (second-2) to node[right] {$\SmonfunctorcatX{\Sintegersnn}{\Gfunctor}(\TmodassocCOX{\firstmod}{\secondmod}{\domcontext}{\Galias})$} (endnode);
          \end{tikzpicture}
        \end{IEEEeqnarray*}
        of morphisms of $\Sintegersnn$\-/graded monoid objects in $\codcontext$ commutes.
        \par
        If $\smallobjX{\firstlayer}{\secondlayer}\Seqpd \GobjX{\TllX{\secondmod}{\TllX{\firstmod}{\Glength}{\firstlayer}}{\secondlayer}}$ for any $\firstlayer\in \SYnumbers{\firstmod}$ and $\secondlayer\in \SYnumbers{\secondmod}$, then by definition 
        \begin{IEEEeqnarray*}{rCl}
          \left(\ThlfunctorOC{\firstmod}{\codcontext}(\TnaturalizerCOX{\secondmod}{\Gfunctor}{\Galias})\right)_{\Glength}&=&\textstyle\bigotimes_{\firstlayer=1}^{\firstmod}\TnaturalizerCOXD{\secondmod}{\Gfunctor}{\Galias}{\TllX{\firstmod}{\Glength}{\firstlayer}}\\
          &=&\textstyle\bigotimes_{\firstlayer=1}^{\firstmod}\SmonoidalfunctorcoherenceCO{\Gfunctor}{\smallobjX{\firstlayer}{1},\ldots,\smallobjX{\firstlayer}{\themod}}\IEEEyesnumber\label{eq:naturalizer-equivariance-helper-1}.
        \end{IEEEeqnarray*}
        Moreover, if $\newobj$ is the underlying $\Sintegersnn$\-/graded $\domcontext$\-/object of $\ThlfunctorOC{\secondmod}{\domcontext}(\Galias)$ and if $\bigobjX{\firstlayer}\Seqpd \newobjX{\TllX{\firstmod}{\Glength}{\firstlayer}}$ for any $\firstlayer\in\SYnumbers{\firstmod}$, then $\TnaturalizerCOXD{\firstmod}{\Gfunctor}{\ThlfunctorOC{\secondmod}{\domcontext}(\Galias)}{\Glength}=\SmonoidalfunctorcoherenceCO{\Gfunctor}{\bigobjX{1},\ldots,\bigobjX{\firstmod}}$. Combining this with \eqref{eq:naturalizer-equivariance-helper-1} shows
        \begin{IEEEeqnarray*}{rCl}
          \IEEEeqnarraymulticol{3}{l}{
            \TnaturalizerCOXD{\firstmod}{\Gfunctor}{\ThlfunctorOC{\secondmod}{\domcontext}(\Galias)}{\Glength}\Scomposition\left(\ThlfunctorOC{\firstmod}{\codcontext}(\TnaturalizerCOX{\secondmod}{\Gfunctor}{\Galias})\right)_{\Glength}
          }\\
          \hspace{11em}&=&\textstyle\SmonoidalfunctorcoherenceCO{\Gfunctor}{\bigobjX{1},\ldots,\bigobjX{\firstmod}}\Scomposition \left(\bigotimes_{\firstlayer=1}^{\firstmod}\SmonoidalfunctorcoherenceCO{\Gfunctor}{\smallobjX{\firstlayer}{1},\ldots,\smallobjX{\firstlayer}{\secondmod}}\right)\\
          &=&\textstyle \SmonoidalfunctorcoherenceCO{\Gfunctor}{\compobjX{1},\ldots,\compobjX{\firstmod\secondmod}},\IEEEyesnumber\label{eq:naturalizer-equivariance-helper-2}
        \end{IEEEeqnarray*}
        where $\compobjX{\Glayer}\Seqpd \smallobjX{\TsliceOX{\Glayer}{\secondmod}}{\TlayerOX{\Glayer}{\secondmod}}$ for any $\Glayer\in\SYnumbers{\firstmod\secondmod}$ and where the last identity holds by Re\-mark~\hyperref[result:monoidal_functor_coherence_properties-operadicity]{\ref*{result:monoidal_functor_coherence_properties}~\ref*{result:monoidal_functor_coherence_properties-operadicity}} since
        \begin{IEEEeqnarray*}{rCl}
         \bigobjX{\firstlayer}=\newobjX{\TllX{\firstmod}{\Glength}{\firstlayer}}=\textstyle\bigotimes_{\secondlayer=1}^{\secondmod}\GobjX{\TllX{\secondmod}{\TllX{\firstmod}{\Glength}{\firstlayer}}{\secondlayer}}=\textstyle\bigotimes_{\secondlayer=1}^{\secondmod}\smallobjX{\firstlayer}{\secondlayer} 
        \end{IEEEeqnarray*}
        for any $\firstlayer\in\SYnumbers{\firstmod}$.
        \par
        Furthermore, if $\helpobjX{\Glayer}\Seqpd \GobjX{\TllX{\secondmod}{\TllX{\firstmod}{\Glength}{\TsliceOX{\Glayer}{\secondmod}}}{\TlayerOX{\Glayer}{\secondmod}}}$ for any $\Glayer\in\SYnumbers{\firstmod\secondmod}$, then 
        \begin{IEEEeqnarray*}{rCl}
          \left(\SmonfunctorcatX{\Sintegersnn}{\Gfunctor}(\TmodassocCOX{\firstmod}{\secondmod}{\domcontext}{\Galias})\right)_{\Glength}&=&\Gfunctor\left(\TmodassocCOXD{\firstmod}{\secondmod}{\domcontext}{\Galias}{\Glength}\right)\\
          &=&\Gfunctor(\SbraidingM{\helpobjX{1},\ldots,\helpobjX{\firstmod\secondmod}}{\Punshuffle{\firstmod}{\secondmod}})
        \end{IEEEeqnarray*}
        according to the definitions. Hence,  by \eqref{eq:naturalizer-equivariance-helper-2} 
        \begin{IEEEeqnarray*}{rCl}
          \IEEEeqnarraymulticol{3}{l}{
            (\SmonfunctorcatX{\Sintegersnn}{\Gfunctor}(\TmodassocCOX{\firstmod}{\secondmod}{\domcontext}{\Galias}))_{\Glength}\Scomposition\TnaturalizerCOXD{\firstmod}{\Gfunctor}{\ThlfunctorOC{\secondmod}{\domcontext}(\Galias)}{\Glength}\Scomposition(\ThlfunctorOC{\firstmod}{\codcontext}(\TnaturalizerCOX{\secondmod}{\Gfunctor}{\Galias}))_{\Glength}          }\\
          \hspace{2em}&=&\Gfunctor(\SbraidingM{\helpobjX{1},\ldots,\helpobjX{\firstmod\secondmod}}{\Punshuffle{\firstmod}{\secondmod}})\Scomposition \SmonoidalfunctorcoherenceCO{\Gfunctor}{\compobjX{1},\ldots,\compobjX{\firstmod\secondmod}}\\
          &=&\SmonoidalfunctorcoherenceCO{\Gfunctor}{\invhelpobjX{1},\ldots,\invhelpobjX{\firstmod\secondmod}}\Scomposition \SbraidingM{\Gfunctor(\compobjX{1}),\ldots,\Gfunctor(\compobjX{\firstmod\secondmod})}{\Punshuffle{\firstmod}{\secondmod}},\IEEEyesnumber\label{eq:naturalizer-equivariance-helper-3}
        \end{IEEEeqnarray*}
      where $\invhelpobjX{\Glayer}\Seqpd \compobjX{(\Punshuffle{\firstmod}{\secondmod})\SinverseP(\Glayer)}$ for any $\Glayer\in\SYnumbers{\firstmod\secondmod}$, and where
      the last identity is due to Re\-mark~\hyperref[result:monoidal_functor_coherence_properties-naturality]{\ref*{result:monoidal_functor_coherence_properties}~\ref*{result:monoidal_functor_coherence_properties-naturality}} since $\helpobjX{\Glayer}=\GobjX{\TllX{\secondmod}{\TllX{\firstmod}{\Glength}{\TsliceOX{\Glayer}{\secondmod}}}{\TlayerOX{\Glayer}{\secondmod}}}=\smallobjX{\TsliceOX{\Glayer}{\secondmod}}{\TlayerOX{\Glayer}{\secondmod}}=\compobjX{\Glayer}$ for any $\Glayer\in \SYnumbers{\firstmod\secondmod}$.
      \par
      If $\pfobj$ is the underlying $\Sintegersnn$\-/graded $\codcontext$\-/object of $\SmonfunctorcatX{\Sintegersnn}{\Gfunctor}(\Galias)$, then the fact that $\Gfunctor(\compobjX{\Glayer})=\Gfunctor(\GobjX{\TllX{\secondmod}{\TllX{\firstmod}{\Glength}{\TsliceOX{\Glayer}{\secondmod}}}{\TlayerOX{\Glayer}{\secondmod}}})=\pfobjX{\TllX{\secondmod}{\TllX{\firstmod}{\Glength}{\TsliceOX{\Glayer}{\secondmod}}}{\TlayerOX{\Glayer}{\secondmod}}}$ for any $\Glayer\in\SYnumbers{\firstmod\secondmod}$ proves
      \begin{IEEEeqnarray*}{rCl}
       \SbraidingM{\Gfunctor(\compobjX{1}),\ldots,\Gfunctor(\compobjX{\firstmod\secondmod})}{\Punshuffle{\firstmod}{\secondmod}}=\TmodassocCOXD{\firstmod}{\secondmod}{\codcontext}{\SmonfunctorcatX{\Sintegersnn}{\Gfunctor}(\Galias)}{\Glength}.\IEEEyesnumber\label{eq:naturalizer-equivariance-helper-4}
     \end{IEEEeqnarray*}
     Since, moreover, $\invhelpobjX{\Glayer}=\compobjX{\PunshuffleX{\secondmod}{\firstmod}{\Glayer}}=\smallobjX{\TsliceOX{\PunshuffleX{\secondmod}{\firstmod}{\Glayer}}{\secondmod}}{\TlayerOX{\PunshuffleX{\secondmod}{\firstmod}{\Glayer}}{\secondmod}}=\smallobjX{\TlayerOX{\Glayer}{\firstmod}}{\TsliceOX{\Glayer}{\firstmod}}=\GobjX{\TllX{\secondmod}{\TllX{\firstmod}{\Glength}{\TlayerOX{\Glayer}{\firstmod}}}{\TsliceOX{\Glayer}{\firstmod}}}=\GobjX{\TllX{\firstmod\secondmod}{\Glength}{\Glayer}}$ for any $\Glayer\in \Tcg$ by Lem\-ma~\ref{result:main-lemma-layer-lengths-composition-formula} the definition implies  $\TnaturalizerCOXD{\firstmod\secondmod}{\Gfunctor}{\Galias}{\Glength}=\SmonoidalfunctorcoherenceCO{\Gfunctor}{\invhelpobjX{1},\ldots,\invhelpobjX{\firstmod\secondmod}}$. Together with \eqref{eq:naturalizer-equivariance-helper-4} this last identity shows that the right\-/hand side of \eqref{eq:naturalizer-equivariance-helper-3} is $\TnaturalizerCOXD{\firstmod\secondmod}{\Gfunctor}{\Galias}{\Glength}\Scomposition \TmodassocCOXD{\firstmod}{\secondmod}{\codcontext}{\SmonfunctorcatX{\Sintegersnn}{\Gfunctor}(\Galias)}{\Glength}$. And, this proves \ref{result:naturalizer-equivariance-helper-1} because $\Glength$ was arbitrary.
   \item By definition, $\TnaturalizerCOXD{1}{\Gfunctor}{\Galias}{\Glength}=\SmonoidalfunctorcoherenceCO{\Gfunctor}{\GobjX{\Glength}}=\SidentityO{\Gfunctor(\GobjX{\Glength})}=(\SidentityO{\SmonfunctorcatX{\Sintegersnn}{\Gfunctor}(\Galias)})_{\Glength}$ since $\TllX{1}{\Glength}{1}=\Glength$. \qedhere
     \end{enumerate}
    \end{proof}

    \begin{proposition}
      \label{result:pseudoaction_equivariance}
The family      $\TnaturalizerC{\Gfunctor}=(\ThlfunctorOC{\themod}{\Gfunctor})_{\themod\in\Sintegersp}$ equips $\SmonfunctorcatX{\Sintegersnn}{\Gfunctor}$ with the structure of a lax $\Sintegersp$\-/equivariant functor $\Sfromto{\SmonfunctorcatX{\Sintegersnn}{\domcontext}}{\SmonfunctorcatX{\Sintegersnn}{\codcontext}}$ where the former is seen as an $\Sintegersp$\-/module category via $(\ThlfunctorC{\domcontext},\TmodassocC{\domcontext})$ and the latter via $(\ThlfunctorC{\codcontext},\TmodassocC{\codcontext})$.
\end{proposition}
\begin{proof}
  \emph{Equivariance.} The first part of the claim is that for any two elements $\firstmod,\secondmod$ of $\Sintegersp$ the diagram
        \begin{IEEEeqnarray*}{rCl}
          \begin{tikzpicture}
            \def\dx{1cm}
            \def\dy{1cm}
            \node (startnode) at ({0*\dx},{3*\dy}) {$\ThlfunctorOC{\firstmod}{\codcontext}\Scomposition\ThlfunctorOC{\secondmod}{\codcontext}\Scomposition\SmonfunctorcatX{\Sintegersnn}{\Gfunctor}$};
            \node (endnode) at ({5.5*\dx},{0*\dy}) {$\SmonfunctorcatX{\Sintegersnn}{\Gfunctor}\Scomposition\ThlfunctorOC{\firstmod\secondmod}{\domcontext}$};
            \node (first-1) at ({0*\dx},{0*\dy}) {$\ThlfunctorOC{\firstmod\secondmod}{\codcontext}\Scomposition \SmonfunctorcatX{\Sintegersnn}{\Gfunctor}$};
            \node (second-1) at ({5.5*\dx},{3*\dy}) {$\ThlfunctorOC{\firstmod}{\codcontext}\Scomposition \SmonfunctorcatX{\Sintegersnn}{\Gfunctor}\Scomposition \ThlfunctorOC{\secondmod}{\domcontext}$}; 
            \node (second-2) at ({5.5*\dx},{1.5*\dy}) {$\SmonfunctorcatX{\Sintegersnn}{\Gfunctor}\Scomposition \ThlfunctorOC{\firstmod}{\domcontext}\Scomposition \ThlfunctorOC{\secondmod}{\domcontext}$};
            \draw[commutative diagrams/to head] (startnode) to node[left] {$\TmodassocCO{\firstmod}{\secondmod}{\codcontext}\Scomposition \SmonfunctorcatX{\Sintegersnn}{\Gfunctor}$} (first-1);
            \draw[commutative diagrams/to head] (first-1) to node[below] {$\TnaturalizerCO{\firstmod\secondmod}{\Gfunctor}$} (endnode);
            \draw[commutative diagrams/to head] (startnode) to node[above = {.25*\dy}] {$\ThlfunctorOC{\firstmod}{\codcontext}\Scomposition \TnaturalizerCO{\secondmod}{\Gfunctor}$} (second-1);
            \draw[commutative diagrams/to head] (second-1) to node[right] {$\TnaturalizerCO{\firstmod}{\Gfunctor}\Scomposition \ThlfunctorOC{\secondmod}{\domcontext}$} (second-2);
            \draw[commutative diagrams/to head] (second-2) to node[right] {$\SmonfunctorcatX{\Sintegersnn}{\Gfunctor}\Scomposition \TmodassocCO{\firstmod}{\secondmod}{\domcontext}$} (endnode);
          \end{tikzpicture}
        \end{IEEEeqnarray*}
        of natural transformations commutes. Equivalently, if $\Sverticalcomposition$ is vertical composition, then the equality
        \begin{IEEEeqnarray*}{rCl}
          \IEEEeqnarraymulticol{3}{l}{
            (\SmonfunctorcatX{\Sintegersnn}{\Gfunctor}\Scomposition \TmodassocCO{\firstmod}{\secondmod}{\domcontext})       \Sverticalcomposition  (\TnaturalizerCO{\firstmod}{\Gfunctor}\Scomposition \ThlfunctorOC{\secondmod}{\domcontext}) \Sverticalcomposition (\ThlfunctorOC{\firstmod}{\codcontext}\Scomposition \TnaturalizerCO{\secondmod}{\Gfunctor})
          }\\
          \hspace{14em}&=&\TnaturalizerCO{\firstmod\secondmod}{\Gfunctor}\Sverticalcomposition(\TmodassocCO{\firstmod}{\secondmod}{\codcontext}\Scomposition \SmonfunctorcatX{\Sintegersnn}{\Gfunctor})
        \end{IEEEeqnarray*}
        must hold. Lem\-ma~\hyperref[result:naturalizer-equivariance-helper-1]{\ref*{result:naturalizer-equivariance-helper}~\ref*{result:naturalizer-equivariance-helper-1}} says precisely that this is the case.
        \par  
  \emph{Unitality.} Since the unit coherences of $\ThlfunctorC{\domcontext}$ and $\ThlfunctorC{\codcontext}$ are identities, the second part of the claim reduces to the identity $\TnaturalizerCO{1}{\Gfunctor}=\SidentityO{\SmonfunctorcatX{\Sintegersnn}{\Gfunctor}}$, which holds by Lem\-ma~\hyperref[result:naturalizer-equivariance-helper-2]{\ref*{result:naturalizer-equivariance-helper}~\ref*{result:naturalizer-equivariance-helper-2}}.
\end{proof}

\subsection{Pseudonaturality}
Beyond the properties already established, for each  $\themod\in\Sintegersp$ the assignment $\Gfunctor\mapsto \TnaturalizerCO{\themod}{\Gfunctor}$ is pseudonatural in  $\Gfunctor$.
\begin{lemma}
\label{result:pseudoaction-pseudonaturality-identities}   $\TnaturalizerCOX{\themod}{\SidentityO{\context}}{\Galias}=\SidentityO{\ThlfunctorOC{\themod}{\context}(\Galias)}$ for any $\themod\in\Sintegersp$, any symmetric monoidal category $\context$ and any   $\Sintegersnn$\-/graded monoid object $\Galias$ in $\context$.
\end{lemma}
\begin{proof}
  If $\Gobj$ is the underlying $\Sintegersnn$\-/graded $\context$\-/object of $\Galias$, then  for any $\Glength\in\Sintegersnn$  by definition $\TnaturalizerCOXD{\themod}{\SidentityO{\context}}{\Galias}{\Glength}=\SmonoidalfunctorcoherenceCO{(\SidentityO{\context})}{\GobjX{\TllX{\themod}{\Glength}{1}},\ldots,\GobjX{\TllX{\themod}{\Glength}{\themod}}}=\SidentityO{\bigotimes_{\Glayer=1}^{\themod}\GobjX{\TllX{\themod}{\Glength}{\GobjX}}}=(\SidentityO{\ThlfunctorOC{\themod}{\context}(\context)})_{\Glength}$.
\end{proof}

{
\newcommand{\firstcontext}{\mathbf{U}}
\newcommand{\secondcontext}{\mathbf{V}}
\newcommand{\thirdcontext}{\mathbf{W}}
\newcommand{\firstfunctor}{\mathbf{g}}
\newcommand{\secondfunctor}{\mathbf{h}}
\begin{lemma}
  \label{result:pseudoaction-pseudonaturality-composition} For any $\themod\in\Sintegersp$, any symmetric monoidal categories $\firstcontext,\secondcontext,\thirdcontext$, any lax symmetric monoidal functors $\Sxfromto{\firstfunctor}{\firstcontext}{\secondcontext}$ and $\Sxfromto{\secondfunctor}{\secondcontext}{\thirdcontext}$ and any $\Sintegersnn$\-/graded monoid object $\Galias$ in $\firstcontext$
  \begin{IEEEeqnarray*}{rCl}
    \TnaturalizerCOX{\themod}{\secondfunctor}{\SmonfunctorcatX{\Sintegersnn}{\firstfunctor}(\Galias)}\Scomposition \SmonfunctorcatX{\Sintegersnn}{\secondfunctor}(\TnaturalizerCOX{\themod}{\firstfunctor}{\Galias})=\TnaturalizerCOX{\themod}{\secondfunctor\Scomposition\firstfunctor}{\Galias}.
  \end{IEEEeqnarray*}
\end{lemma}
\begin{proof}
     \newcommand{\pfobj}{\Gobj^{\triangleleft}}
      \newcommand{\pfobjX}[1]{\pfobj_{#1}}
  
      Let $\Gobj$ be the underlying $\Sintegersnn$\-/graded $\firstcontext$\-/object of $\Galias$ and  $\pfobj$  the underlying $\Sintegersnn$\-/graded $\secondcontext$\-/object of $\SmonfunctorcatX{\Sintegersnn}{\firstfunctor}(\Galias)$. For any $\Glength\in\Sintegersnn$ then, on the one hand,
      \begin{IEEEeqnarray*}{rCl}       \TnaturalizerCOXD{\themod}{\secondfunctor}{\SmonfunctorcatX{\Sintegersnn}{\firstfunctor}(\Galias)}{\Glength}&=&\SmonoidalfunctorcoherenceCO{\secondfunctor}{\pfobjX{\TllX{\themod}{\Glength}{1}},\ldots,\pfobjX{\TllX{\themod}{\Glength}{\themod}}}=\SmonoidalfunctorcoherenceCO{\secondfunctor}{\firstfunctor(\GobjX{\TllX{\themod}{\Glength}{1}}),\ldots,\firstfunctor(\GobjX{\TllX{\themod}{\Glength}{\themod}})} 
      \end{IEEEeqnarray*}
      and, on the other hand,
      \begin{IEEEeqnarray*}{rCl}
       (\SmonfunctorcatX{\Sintegersnn}{\secondfunctor}(\TnaturalizerCOX{\themod}{\firstfunctor}{\Galias}))_{\Glength}&=& \secondfunctor(\TnaturalizerCOXD{\themod}{\firstfunctor}{\Galias}{\Glength})=\secondfunctor(\SmonoidalfunctorcoherenceCO{\firstfunctor}{\GobjX{\TllX{\themod}{\Glength}{1}},\ldots,\GobjX{\TllX{\themod}{\Glength}{\themod}}}).
      \end{IEEEeqnarray*}      
      Since also
      \begin{IEEEeqnarray*}{rCl}
        \TnaturalizerCOXD{\themod}{\secondfunctor\Scomposition\firstfunctor}{\Galias}{\Glength} &=&\SmonoidalfunctorcoherenceCO{(\secondfunctor\Scomposition\firstfunctor)}{\GobjX{\TllX{\themod}{\Glength}{1}},\ldots,\GobjX{\TllX{\themod}{\Glength}{\themod}}}\\
        &=&\secondfunctor(\SmonoidalfunctorcoherenceCO{\firstfunctor}{\GobjX{\TllX{\themod}{\Glength}{1}},\ldots,\GobjX{\TllX{\themod}{\Glength}{\themod}}})\Scomposition\SmonoidalfunctorcoherenceCO{\secondfunctor}{\firstfunctor(\GobjX{\TllX{\themod}{\Glength}{1}}),\ldots,\firstfunctor(\GobjX{\TllX{\themod}{\Glength}{\themod}})} 
      \end{IEEEeqnarray*}
 this proves the claim. 
\end{proof}
}
{
  \newcommand{\newobj}{\Gobj'}
  \newcommand{\newobjX}[1]{\newobj_{#1}}
  \begin{lemma}
  \label{result:pseudoaction-pseudonaturality-modification}
  For any symmetric monoidal categories $\domcontext,\codcontext$, any symmetric monoidal functors $\leftfunctor,\rightfunctor$ from $\domcontext$ to $\codcontext$, any monoidal natural transformation $\Stwoxfromto{\Gtransf}{\leftfunctor}{\rightfunctor}$ and any $\Sintegersnn$\-/graded monoid object $\Galias$ in $\domcontext$
  \begin{IEEEeqnarray*}{rCl}    \TnaturalizerCOX{\themod}{\rightfunctor}{\Galias}\Scomposition\ThlfunctorOC{\themod}{\codcontext}((\SmonfunctorcatX{\Sintegersnn}{\Gtransf})_{\Galias})=(\SmonfunctorcatX{\Sintegersnn}{\Gtransf})_{\ThlfunctorOC{\themod}{\domcontext}(\Galias)}\Scomposition \TnaturalizerCOX{\themod}{\leftfunctor}{\Galias}.
  \end{IEEEeqnarray*}
\end{lemma}
\begin{proof}
  Let $\Gobj$ be the underlying $\Sintegersnn$\-/graded $\domcontext$\-/object of $\Galias$ and  $\newobj$ that of $\ThlfunctorOC{\themod}{\domcontext}(\Galias)$. Then, for any $\Glength\in\Sintegersnn$
  \begin{IEEEeqnarray*}{rCl}
    \IEEEeqnarraymulticol{3}{l}{ \textstyle\TnaturalizerCOXD{\themod}{\rightfunctor}{\Galias}{\Glength})\Scomposition\left(\ThlfunctorOC{\themod}{\codcontext}\left(\left(\SmonfunctorcatX{\Sintegersnn}{\Gtransf}\right)_{\Galias}\right)\right)_{\Glength}
    } \\
    \hspace{2em}    &=&\textstyle \SmonoidalfunctorcoherenceCO{(\rightfunctor)}{\GobjX{\TllX{\themod}{\Glength}{1}},\ldots, \GobjX{\TllX{\themod}{\Glength}{\themod}}}\Scomposition\left(\bigotimes_{\Glayer=1}^{\themod}\left((\SmonfunctorcatX{\Sintegersnn}{\Gtransf})_{\Galias}\right)_{\TllX{\themod}{\Glength}{\Glayer}}\right)\\
    &=&\textstyle\SmonoidalfunctorcoherenceCO{(\rightfunctor)}{\GobjX{\TllX{\themod}{\Glength}{1}},\ldots, \GobjX{\TllX{\themod}{\Glength}{\themod}}}\Scomposition\left(\bigotimes_{\Glayer=1}^{\themod}\GtransfX{\GobjX{\TllX{\themod}{\Glength}{\Glayer}}}\right)
    \\
    &=&\GtransfX{\newobjX{\Glength}}\Scomposition\SmonoidalfunctorcoherenceCO{(\leftfunctor)}{\GobjX{\TllX{\themod}{\Glength}{1}},\ldots, \GobjX{\TllX{\themod}{\Glength}{\themod}}}  \\ &=&((\SmonfunctorcatX{\Sintegersnn}{\Gtransf})_{\ThlfunctorOC{\themod}{\domcontext}(\Galias)})_{\Glength}\Scomposition \TnaturalizerCOXD{\themod}{\leftfunctor}{\Galias}{\Glength},
  \end{IEEEeqnarray*}
  where the third step is justified by Re\-mark~\hyperref[result:monoidal_functor_coherence_properties-transformations]{\ref*{result:monoidal_functor_coherence_properties}~\ref*{result:monoidal_functor_coherence_properties-transformations}} since $\Gtransf$ is monoidal and since $\newobjX{\Glength}=\bigotimes_{\Glayer=1}^{\themod}\GobjX{\TllX{\themod}{\Glength}{\Glayer}}$.
\end{proof}
}
Below, let $\Ssymmoncatcat$ be the $2$\-/category of symmetric monoidal categories, lax symmetric monoidal functors and monoidal natural transformations. Moreover, let $\Ssymmoncatcatstrong$ be the sub\-/$2$\-/category of  $\Ssymmoncatcat$ where only strong symmetric monoidal functors are allowed. Finally, $\Scatcat$ denotes the $2$\-/category of categories.
\begin{theorem}
  \label{result:pseudoaction_by_lax_natural_endotransformations}
Altogether, $\Thlfunctor$, $\Tmodassoc$ and $\Tnaturalizer$ lift $\SmonfunctorcatX{\Sintegersnn}{\Sargph}$ from a $2$\-/functor $\Sfromto{\Ssymmoncatcat}{\Scatcat}$ to a $2$\-/functor from $\Ssymmoncatcat$ to the $2$\-/category of module categories, lax module functors and module transformations over multiplicative $\Sintegersp$.
\end{theorem}
\begin{proof}
  Follows by Proposition~\ref{result:pseudoaction_equivariance} and Lemmata~\ref{result:pseudoaction-pseudonaturality-identities}, \ref{result:pseudoaction-pseudonaturality-composition} and \ref{result:pseudoaction-pseudonaturality-modification}.
\end{proof}
Equivalently, with $\Tmodassoc$ and $\Tnaturalizer$ the construction $\Thlfunctor$ constitutes a lax pseudoaction of the multiplicative monoid $\Sintegersp$ on the $2$\-/functor $\Sxfromto{\SmonfunctorcatX{\Sintegersnn}{\Sargph}}{\Ssymmoncatcat}{\Scatcat}$. Moreover, it restricts to a pseudoaction of $\Sintegersp$ on the restriction of $\SmonfunctorcatX{\Sintegersnn}{\Sargph}$ to $\Ssymmoncatcatstrong$.
  }

{
    \newcommand{\Galias}{\mathcal{A}}
    \newcommand{\Gobj}{A}
    \newcommand{\GobjX}[1]{\Gobj_{#1}}
    \newcommand{\Gmult}{m}
    \newcommand{\GmultX}[1]{\Gmult_{#1}}
    \newcommand{\GmultXX}[2]{\Gmult_{#1,#2}}
    \newcommand{\GmultXZ}[2]{\Gmult^{(#1)}_{#2}}
    \newcommand{\Gunit}{e}
    \newcommand{\GunitX}[1]{\Gunit_{#1}}
    \newcommand{\newalias}{\Galias'}
    \newcommand{\newobj}{\Gobj'}
    \newcommand{\newobjX}[1]{\newobj_{#1}}
    \newcommand{\newmult}{\Gmult'}
    \newcommand{\newmultX}[1]{\newmult_{#1}}
    \newcommand{\newmultXX}[2]{\newmult_{#1,#2}}
    \newcommand{\newunit}{\Gunit'}
    \newcommand{\newunitX}[1]{\newunit_{#1}}
  \newcommand{\Gdomalias}{\mathcal{A}}
  \newcommand{\Gcodalias}{\mathcal{B}}
  \newcommand{\Gmorph}{\mathcal{j}}
  \newcommand{\GmorphX}[1]{\Gmorph_{#1}}
  \newcommand{\newmorph}{\Gmorph'}
  \newcommand{\newmorphX}[1]{\newmorph_{#1}}
  \newcommand{\Gdomobj}{\Gobj}
  \newcommand{\GdomobjX}[1]{\Gdomobj_{#1}}
  \newcommand{\Gdommult}{\Gmult}
  \newcommand{\GdommultXZ}[2]{\Gdommult^{(#1)}_{#2}}
  \newcommand{\Gcodobj}{B}
  \newcommand{\GcodobjX}[1]{\Gcodobj_{#1}}
  \newcommand{\Gcodmult}{n}
  \newcommand{\GcodmultXZ}[2]{\Gcodmult^{(#1)}_{#2}}
  \newcommand{\firstmod}{\themodI{1}}
  \newcommand{\secondmod}{\themodI{2}}
  \newcommand{\firstlayer}{\GlayerI{1}}
  \newcommand{\secondlayer}{\GlayerI{2}}
    \newcommand{\dommult}{m}
    \newcommand{\dommultXX}[2]{\dommult_{#1,#2}}
    \newcommand{\codmult}{n}
    \newcommand{\codmultXX}[2]{\codmult_{#1,#2}}
    \newcommand{\domunit}{e}
    \newcommand{\domunitX}[1]{\domunit_{#1}}
    \newcommand{\codunit}{f}
    \newcommand{\codunitX}[1]{\codunit_{#1}}

  \section{Effects on special kinds of graded monoid objects}
  \label{division:effects_on_special_kinds_of_graded_monoid_objects}
  With respect to the pseudo\-/action $(\Thlfunctor,\Tmodassoc,\Tnaturalizer)$ the two special kinds of $\Sintegersnn$\-/graded monoid objects discussed in Sec\-tions~\ref{division:preliminaries-free_graded_monoid_objects} and \ref{division:preliminaries-commutativity_of_graded_monoid_objects}  admit certain equivariant structures. More precisely, for any symmetric monoidal category $\context$ the subcategories $\SstrongmonfunctorcatX{\Sintegersnn}{\context}$  and $\SsymmonfunctorcatX{\Sintegersnn}{\context}$ of $\SmonfunctorcatX{\Sintegersnn}{\context}$ can be lifted $\context$\-/naturally to subcategories of the strong respectively lax equivariant objects of $(\ThlfunctorC{\context},\TmodassocC{\context})$, as shown in Sections~\ref{division:fixation_of_free_monoids} and \ref{division:effect_on_commutative_graded_monoid_objects}. 
  The notion of equivariant objects is recalled in Section~\ref{division:effects_on_special_kinds_of_graded_monoid_objects-equivariant_objects}.
  Iterated multiplications, discussed in Section~\ref{division:iterated_multiplications}, are critical in both of the two special cases of $\Sintegersnn$\-/graded monoid objects.  Moreover, Section~\ref{division:effect_on_connected_graded_monoid_objects} offers a remark about connected $\Sintegersnn$\-/graded monoid objects.

  \subsection{Equivariant objects}
  \label{division:effects_on_special_kinds_of_graded_monoid_objects-equivariant_objects}
  {
    \newcommand{\dummycat}{\mathbf{C}}
    \newcommand{\dummymonoid}{\mathbf{M}}
    \newcommand{\dummymonoidobj}{M}
    \newcommand{\dummymonoidmult}{m}
    \newcommand{\dummymonoidmultX}[2]{#1#2}
    \newcommand{\dummyaction}{\mathbf{f}}
    \newcommand{\dummyactionX}[1]{\dummyaction_{#1}}
    \newcommand{\dummyactionXX}[2]{\dummyactionX{#1}(#2)}
    \newcommand{\dummyobject}{A}
    \newcommand{\dummymultiplicator}{\SmonoidalfunctorproductcoherenceC{\dummyaction}}
    \newcommand{\dummymultiplicatorX}[2]{\SmonoidalfunctorproductcoherenceCO{\dummyaction}{#1}{#2}}
    \newcommand{\dummymultiplicatorXX}[3]{(\dummymultiplicatorX{#1}{#2})_{#3}}
    \newcommand{\dummyunitor}{\SmonoidalfunctorunitcoherenceC{\dummyaction}}
    \newcommand{\dummyequiv}{s}
    \newcommand{\dummyequivX}[1]{\dummyequiv_{#1}}
    \newcommand{\dummyop}{\themod}
    \newcommand{\dummyopI}[1]{\dummyop_{#1}}
    \newcommand{\dummydomobj}{A}
    \newcommand{\dummycodobj}{B}
    \newcommand{\dummydomequiv}{s}
    \newcommand{\dummydomequivX}[1]{\dummydomequiv_{#1}}
    \newcommand{\dummycodequiv}{t}
    \newcommand{\dummycodequivX}[1]{\dummycodequiv_{#1}}
    \newcommand{\dummymorph}{f}
    Lax, oplax and strong equivariant objects of monoid actions on categories are special cases of the  bicategorical limits introduced by Street in \cite{Street1976}. In the context of fusion categories, strong equivariant objects of group actions were used by Drinfeld, Gelaki, Nikshych and Ostrik in \cite{DrinfeldGelakiNikshychOstrik2010}. For any monoid $\dummymonoid$ (with implicit opration, written as multiplication) and any strong monoidal functor $\dummyaction$ from $\dummymonoid$, seen as a discrete strict monoidal category,  to the category of endofunctors of $\dummycat$, with composition as monoidal product, the category of \emph{lax $\dummyaction$\-/equivariant objects} is defined as follows.
    \begin{itemize}
    \item Its objects are all pairs $(\dummyobject,\dummyequiv)$ of objects $\dummyobject$ of $\dummycat$ and families $\dummyequiv$ of morphisms $\Sxfromto{\dummyequivX{\dummyop}}{\dummyobject}{\dummyactionXX{\dummyop}{\dummyobject}}$ of $\dummycat$ indexed by the elements $\dummyop$ of $\dummymonoid$ such that      for any two elements $\dummyopI{1},\dummyopI{2}$ of $\dummymonoid$ 
      \begin{IEEEeqnarray*}{rCl}
        \dummyequivX{\dummymonoidmultX{\dummyopI{1}}{\dummyopI{2}}}=\dummymultiplicatorXX{\dummyopI{1}}{\dummyopI{2}}{\dummyobject}\Scomposition \dummyactionXX{\dummyopI{1}}{\dummyequivX{\dummyopI{2}}}\Scomposition\dummyequivX{\dummyopI{1}}
      \end{IEEEeqnarray*}
and such that $\dummyequivX{1}=\dummyunitor$. Here, $(\dummyobject,\dummyequiv)$ is called a \emph{strong $\dummyaction$\-/equivariant object} or, more simply,  just an \emph{$\dummyaction$\-/equivariant object} if $\dummyequivX{\dummyop}$ is an isomorphism of $\dummycat$ for each element $\dummyop$ of $\dummymonoid$.
\item For any two lax $\dummyaction$\-/equivariant objects $(\dummydomobj,\dummydomequiv)$ and $(\dummycodobj,\dummycodequiv)$ a morphism $\Sfromto{(\dummydomobj,\dummydomequiv)}{(\dummycodobj,\dummycodequiv)}$ is any morphism $\Sxfromto{\dummymorph}{\dummydomobj}{\dummycodobj}$ of $\dummycat$ such that for any element $\dummyop$ of $\dummymonoid$
  \begin{IEEEeqnarray*}{rCl}
    \dummyactionXX{\dummyop}{\dummymorph}\Scomposition\dummydomequivX{\dummyop}=\dummycodequivX{\dummyop}\Scomposition \dummymorph.
  \end{IEEEeqnarray*}
\end{itemize}
\par 
In order to define the category of \emph{oplax $\dummyaction$\-/equivariant objects}, the above definition is modified as follows. The morphism $\dummyequivX{\dummyop}$ now points $\Sfromto{\dummyactionXX{\dummyop}{\dummyobject}}{\dummyobject}$ instead. And, $\dummyequivX{\dummymonoidmultX{\dummyopI{1}}{\dummyopI{2}}}\Scomposition\dummymultiplicatorXX{\dummyopI{1}}{\dummyopI{2}}{\dummyobject}= \dummyequivX{\dummyopI{1}}\Scomposition\dummyactionXX{\dummyopI{1}}{\dummyequivX{\dummyopI{2}}}$ replaces the required identity. The morphism $\dummymorph$ keeps its direction but now has to satisfy $\dummycodequivX{\dummyop}\Scomposition\dummyactionXX{\dummyop}{\dummymorph}=\dummymorph\Scomposition\dummydomequivX{\dummyop}$.
}

  \subsection{Iterated multiplications}
  \label{division:iterated_multiplications}
\renewcommand{\Gnumber}{p}
As in the previous sections, $\context$ will be assumed to be strict monoidal in the following.
For any $\Sintegersnn$\-/graded monoid object $\Galias=(\Gobj,\Gmult)$, any $\Gnumber\in\Sintegersnn$ and any elements $\GlengthI{1},\ldots,\GlengthI{\Gnumber}$ of $\Sintegersnn$ the \emph{iterated multiplication (component) cocomponent $\GmultXZ{\Gnumber}{\GlengthI{1},\ldots,\GlengthI{\Gnumber}}$} is the monoidal product coherence $\Sfromto{\GobjX{\GlengthI{1}}\Smonoidalproduct\cdots\Smonoidalproduct \GobjX{\GlengthI{\Gnumber}}}{\GobjX{\GlengthI{1}+\cdots+\GlengthI{\Gnumber}}}$ of the lax monoidal functor $\Sxfromto{\Galias}{\Sintegersnn}{\context}$ for the tuple $(\GlengthI{1},\ldots,\GlengthI{\Gnumber})$ of objects of $\Sintegersnn$. This means that, if $\GunitX{0}$ is the $0$\-/component of the unit of $\Galias$, then 
      \begin{itemize}
      \item       $\GmultXZ{0}{}=\GunitX{0}$ for $\Gnumber=0$,
      \item       $\GmultXZ{1}{\GlengthI{1}}=\SidentityO{\GobjX{\GlengthI{1}}}$ for  $\Gnumber=1$, and
      \item $\GmultXZ{\Gnumber}{\GlengthI{1},\ldots,\GlengthI{\Gnumber}}=\GmultXX{\GlengthI{1}+\cdots+\GlengthI{\Gnumber-1}}{\GlengthI{\Gnumber}}\Scomposition (\GmultXZ{\Gnumber-1}{\GlengthI{1},\ldots,\GlengthI{\Gnumber-1}}\Smonoidalproduct\SidentityO{\GobjX{\GlengthI{\Gnumber}}})$ if $2\leq \Gnumber$.
      \end{itemize}
      In particular, $\GmultXZ{2}{\GlengthI{1},\GlengthI{2}}=\GmultXX{\GlengthI{1}}{\GlengthI{2}}$ if $\Gnumber=2$.
      \par
      The  properties of lax monoidal functors and monoidal natural transformations between them translate to well\-/known properties of the iterated multiplication cocomponents.
      {
        \newcommand{\firstcounter}{s}
        \newcommand{\firstnumber}{g}        
        \newcommand{\firstnumberI}[1]{\firstnumber_{#1}}
        \newcommand{\firstlengthII}[2]{k_{#1,#2}}
        \newcommand{\secondcounter}{t}
        \newcommand{\secondnumber}{h}
        \newcommand{\secondlengthI}[1]{\ell_{#1}}
        \newcommand{\compcounter}{u}
        \newcommand{\compnumber}{d}
        \newcommand{\complength}{j}
        \newcommand{\complengthI}[1]{\complength_{#1}}
        \newcommand{\sumnumber}{\GlengthI{1}+\ldots+\GlengthI{\Gnumber}}        
        \begin{remark}
          \label{result:iterated_multiplication-properties}
          The following are true for any $\Sintegersnn$\-/graded monoid object $\Galias=(\Gobj,\Gmult)$ in $\context$.
        \begin{enumerate}
        \item\label{result:iterated_multiplication-properties-1} For any $\secondnumber\in\Sintegersnn$ and any elements $\firstnumberI{1},\ldots,\firstnumberI{\secondnumber}$ of $\Sintegersnn$, if $\firstlengthII{\secondcounter}{1},\ldots,\firstlengthII{\secondcounter}{\firstnumberI{\secondcounter}}$ are any elements of $\Sintegersnn$ and if  $\secondlengthI{\secondcounter}=\sum_{\firstcounter=1}^{\firstnumberI{\secondcounter}}\firstlengthII{\secondcounter}{\firstcounter}$ for each $\secondcounter\in\SYnumbers{\secondnumber}$, then 
          \begin{IEEEeqnarray*}{rCl}
            \textstyle\GmultXZ{\secondnumber}{\secondlengthI{1},\ldots,\secondlengthI{\secondnumber}}\Scomposition \bigotimes_{\Gcounter=1}^{\secondnumber} \GmultXZ{\firstnumberI{\secondcounter}}{\firstlengthII{\secondcounter}{1},\ldots,\firstlengthII{\secondcounter}{\firstnumberI{\secondcounter}}}=\GmultXZ{\compnumber}{\complengthI{1},\ldots,\complengthI{\compnumber}},
            \end{IEEEeqnarray*}
            where $\compnumber=\TsummerOX{\firstnumberI{1},\ldots,\firstnumberI{\secondnumber}}{\secondnumber}$ and $\complengthI{\compcounter}=\firstlengthII{\TblockOX{\firstnumberI{1},\ldots,\firstnumberI{\secondnumber}}{\compcounter}}{\TplaceOX{\firstnumberI{1},\ldots,\firstnumberI{\secondnumber}}{\compcounter}}$ for any $\compcounter\in\SYnumbers{\compnumber}$.
          \item\label{result:iterated_multiplication-properties-2}  If $\Galias$ is commutative, then for any $\Gnumber\in\Sintegersnn$, any elements $\GlengthI{1},\ldots,\GlengthI{\Gnumber}$ of $\Sintegersnn$ and any $\Gperm\in\Ssymgrp{\Gnumber}$
            \begin{IEEEeqnarray*}{rCl}
              \GmultXZ{\Gnumber}{\GlengthI{\GperminvX{1}},\ldots,\GlengthI{\GperminvX{\Gnumber}}}\Scomposition \SbraidingM{\GobjX{\GlengthI{1}},\ldots,\GobjX{\GlengthI{\Gnumber}}}{\Gperm}=\GmultXZ{\Gnumber}{\GlengthI{1},\ldots,\GlengthI{\Gnumber}}.
            \end{IEEEeqnarray*}
          \item\label{result:iterated_multiplication-properties-3} For any second $\Sintegersnn$\-/graded monoid object $\Gcodalias=(\Gcodobj,\Gcodmult)$ in $\context$, any morphism $\Sxfromto{\Gmorph}{\Gdomalias}{\Gcodalias}$ of $\Sintegersnn$\-/graded monoid objects in $\context$, any $\Gnumber\in\Sintegersnn$ and any elements $\GlengthI{1},\ldots,\GlengthI{\Gnumber}$ of $\Sintegersnn$
            \begin{IEEEeqnarray*}{rCl}
              \GcodmultXZ{\Gnumber}{\GlengthI{1},\ldots,\GlengthI{\Gnumber}}\Scomposition(\GmorphX{\GlengthI{1}}\Smonoidalproduct\cdots\Smonoidalproduct\GmorphX{\GlengthI{\Gnumber}}) =\GmorphX{\sumnumber}\Scomposition \GdommultXZ{\Gnumber}{\GlengthI{1},\ldots,\GlengthI{\Gnumber}}.
            \end{IEEEeqnarray*}
        \end{enumerate}
      \end{remark}
    }

By the way, the iterated multiplications of the $\Sintegersnn$\-/graded monoid objects produced  by  $\ThlfunctorC{\context}$ can be described as follows.
  \begin{notation}
  \newcommand{\anyarity}{p}
  For any $\themod\in\Sintegersp$, any $\anyarity\in\Sintegersnn$ with $2\leq \anyarity$ and any $\Glength\in\Sintegersnn^{\Ssetmonoidalproduct(\anyarity-1)}$ let
  \begin{IEEEeqnarray*}{rCl}
    \TwrpermM{\anyarity}{\themod}{\GlengthI{1},\ldots,\GlengthI{\anyarity-1}}&\Seqpd& \textstyle \Punshuffle{\anyarity}{\themod}\Scomposition \left( \bigotimes_{\Gcounter=1}^{\anyarity}\Pcycle{\themod}{\GlengthI{1}+\cdots+\GlengthI{\Gcounter-1}}\right).
  \end{IEEEeqnarray*}
\end{notation}
\begin{remark}
  \label{result:formula_for_iterated_multiplications}
      \newcommand{\anyarity}{p}
      \newcommand{\objtuple}{X}
      \newcommand{\objtupleX}[1]{\objtuple_{#1}}
      \newcommand{\newmultXZ}[2]{(\Gmult')^{(#1)}_{#2}}
      For any $\themod\in\Sintegersp$,  any $\Sintegersnn$\-/graded monoid object $\Galias=(\Gobj,\Gmult)$ in $\context$, any $\anyarity\in\Sintegersnn$ with $2\leq \anyarity$ and any $\Glength\in\Sintegersnn^{\Ssetmonoidalproduct \anyarity}$, if $\newmult$ is the multiplication of $\ThlfunctorOC{\themod}{\context}(\Galias)$, then 
  \begin{IEEEeqnarray*}{rCl}
    \newmultXZ{\anyarity}{\GlengthI{1},\ldots,\GlengthI{\anyarity}}&=&\textstyle \left(\bigotimes_{\Glayer=1}^{\themod} \GmultXZ{\anyarity}{(\TllX{\themod}{\GlengthI{\Gcounter}}{\TlayerOX{\Glayer-\GlengthI{1}-\cdots-\GlengthI{\Gcounter-1}}{\themod}})_{\Gcounter\in\SYnumbers{\anyarity}}}\right)\Scomposition \SbraidingM{\objtuple}{\TwrpermM{\anyarity}{\themod}{\GlengthI{1},\ldots,\GlengthI{\anyarity-1}}},
  \end{IEEEeqnarray*}
  where  $\objtupleX{\Gpos}=\GobjX{\TllX{\themod}{\GlengthI{\TsliceX{\Gpos}}}{\TlayerX{\Gpos}}}$ for any $\Gpos\in\SYnumbers{\anyarity\themod}$.
\end{remark}

  \subsection{Effect on graded monoid objects freely generated in degree one}
  \label{division:fixation_of_free_monoids}
  {
In this section it will be proved that $(\ThlfunctorC{\context},\TmodassocC{\context})$ leaves $\Sintegersnn$\-/gra\-ded mo\-noid objects in $ \context$  freely  generated in degree $1$ essentially invariant. More precisely, there is a way of viewing $\SstrongmonfunctorcatX{\Sintegersnn}{\context}$ as consisting of equivariant objects.
    \par 
    \subsubsection{Preservation of free generation in degree one}
    \label{division:fixation_of_free_monoids-preservation_of_free_generation_in_degree_one}
    It is immediate from the definition of $\ThlfunctorC{\context}$ that the property of being freely generated in degree $1$ is preserved.
    \begin{lemma}
      \label{result:fixation_of_free_monoids-preservation_of_free_generation_in_degree_one}
      For any $\Sintegersnn$\-/graded monoid object $\Galias$ in $\context$, if $\Galias$ is freely generated in degree $1$, then so is $\ThlfunctorOC{\themod}{\context}(\Galias)$ for any $\themod\in\Sintegersp$.
    \end{lemma}
    \begin{proof}
      \newcommand{\leftlength}{\GlengthI{1}}
      \newcommand{\rightlength}{\GlengthI{2}}
      \newcommand{\multprod}{h}
      \newcommand{\symmorph}{g}
      Let $(\newobj,\newmult)\Seqpd \ThlfunctorOC{\themod}{\context}(\Galias)$. 
      For any elements $\GlengthI{1},\GlengthI{2}$ of $\Sintegersnn$ the assumption that $(\Gobj,\Gmult)\Seqpd \Galias$ be freely generated in degree $1$ makes the multiplication component cocomponent $\GmultXX{\TllX{\themod}{\leftlength}{\Glayer}}{\TllX{\themod}{\rightlength}{\TlayerX{\Glayer-\leftlength}}}$ invertible for each $\Glayer\in \Tcg$. As a monoidal product of invertible morphisms, $\multprod\Seqpd \bigotimes_{\Glayer=1}^\themod\GmultXX{\TllX{\themod}{\leftlength}{\Glayer}}{\TllX{\themod}{\rightlength}{\TlayerX{\Glayer-\leftlength}}}$ is invertible as well.  Furthermore, $\symmorph\Seqpd \SbraidingM{\GobjX{\TllX{\themod}{\leftlength}{1}},\ldots,\GobjX{\TllX{\themod}{\leftlength}{\themod}},\GobjX{\TllX{\themod}{\rightlength}{1}},\ldots,\GobjX{\TllX{\themod}{\rightlength}{\themod}}}{\Twrperm{\themod}{\leftlength}}$ is invertible too, being a symmetry of $\context$. Hence, $\newmultXX{\leftlength}{\rightlength}=\multprod\Scomposition\symmorph$ is invertible, as a composition of invertible morphisms.
      \par
      By Lem\-ma~\hyperref[result:monoid_version-welldefinedness-object_level]{\ref*{result:monoid_version-welldefinedness}~\ref*{result:monoid_version-welldefinedness-object_level}}, if  $\GunitX{0}$ is the $0$\-/component of the unit of $\Galias$, then $\newunitX{0}\Seqpd (\GunitX{0})^{\Smonoidalproduct\themod}$ is the $0$\-/component of the unit of $\ThlfunctorOC{\themod}{\context}(\Galias)$. Since monoidal products of invertibles are invertible $\newunitX{0}$ is invertible since  $\GunitX{0}$ is.  Thus, $\ThlfunctorOC{\themod}{\context}(\Galias)$ is indeed freely generated in degree $1$.
    \end{proof}
    In other words, $(\ThlfunctorC{\context},\TmodassocC{\context})$ restricts to an action of $\Sintegersp$ on $\SstrongmonfunctorcatX{\Sintegersnn}{\context}$.
\subsubsection{Pseudoshuffles}
\label{division:fixation_of_free_monoids-pseudoshuffles}
\newcommand{\anynumber}{d}
The definition of the particular $(\ThlfunctorC{\context},\TmodassocC{\context})$\-/equivariant structures on the objects of $\SstrongmonfunctorcatX{\Sintegersnn}{\context}$ will involve certain symmetries of $\context$. 
\begin{notation}
For any $\themod\in\Sintegersp$ and any $\Glength\in\Sintegersnn$ let $\Ppseudounshuffle{\Glength}{\themod}$ denote the \emph{(left) pseudoshuffle} $\themod\to\frac{\Glength}{\themod}$, the mapping which sends any element $\Gpos$ of $\SYnumbers{\Glength}$ to
  \begin{IEEEeqnarray*}{rCl}
    \PpseudounshuffleX{\Glength}{\themod}{\Gpos}\Seqpd \TsummerOX{\TllF{\themod}{\Glength}}{\TlayerOX{\Gpos}{\themod}-1}+\TsliceOX{\Gpos}{\themod},
  \end{IEEEeqnarray*}
  where $\TllF{\themod}{\Glength}$ is short for the tuple $(\TllX{\themod}{\Glength}{1},\ldots,\TllX{\themod}{\Glength}{\themod})$.
\end{notation}
For any $\Glength\in\Sintegersnn$ and $\themod\in\Sintegersp$ the interval $\SYnumbers{\Glength}$ can be viewed as each of the two  sums $\SYnumbers{\themod}^{\ordinalsumX (\TsliceX{\Glength}-1)}\ordinalsumX\SYnumbers{\TlayerX{\Glength}}$ and $\SYnumbers{\TllX{\themod}{\Glength}{1}}\ordinalsumX\cdots\ordinalsumX \SYnumbers{\TllX{\themod}{\Glength}{\themod}}$. 
For any $\Gslice\in \SYnumbers{\TsliceX{\Glength}}$ and $\Glayer\in\SYnumbers{\themod-\Skronecker{\Gslice}{\TsliceX{\Glength}}(\TlayerX{\Glength}-\themod)}$ the permutation $\Ppseudounshuffle{\Glength}{\themod}$ maps the $\Glayer$\-/th element of the $\Gslice$\-/th set in the first decomposition to the $\Gslice$\-/th element of the $\Glayer$\-/th set in the second decomposition.
    \begin{IEEEeqnarray*}{rCl}
      \begin{tikzpicture}
        \def\dx{0.9cm}
        \def\dy{0.9cm}
        \draw[ultra thick] ({0.*\dx},{.*\dy})  -- ({0.*\dx},{2.*\dy});
        \draw[ultra thick] ({1.*\dx},{.*\dy})  -- ({3.*\dx},{2.*\dy});
        \draw[ultra thick] ({2.*\dx},{.*\dy})  -- ({6.*\dx},{2.*\dy});
        \draw[ultra thick] ({3.*\dx},{.*\dy})  -- ({8.*\dx},{2.*\dy});
        \draw[thick] ({4.*\dx},{.*\dy})  -- ({1.*\dx},{2.*\dy});
        \draw[thick] ({5.*\dx},{.*\dy})  -- ({4.*\dx},{2.*\dy});
        \draw[thick] ({6.*\dx},{.*\dy})  -- ({7.*\dx},{2.*\dy});
        \draw[thick] ({7.*\dx},{.*\dy})  -- ({9.*\dx},{2.*\dy});
        \draw[very thin] ({8.*\dx},{.*\dy})  -- ({2.*\dx},{2.*\dy});
        \draw[very thin] ({9.*\dx},{.*\dy})  -- ({5.*\dx},{2.*\dy});
        \draw[dotted] ({3.5*\dx},{-.25*\dy})  -- ({3.5*\dx},{.25*\dy});
        \draw[dotted] ({7.5*\dx},{-.25*\dy})  -- ({7.5*\dx},{.25*\dy});
        \draw[dotted] ({2.5*\dx},{1.75*\dy})  -- ({2.5*\dx},{2.25*\dy});
        \draw[dotted] ({5.5*\dx},{1.75*\dy})  -- ({5.5*\dx},{2.25*\dy});
        \draw[dotted] ({7.5*\dx},{1.75*\dy})  -- ({7.5*\dx},{2.25*\dy});
        \node[anchor=center, align=center] at ({4.5*\dx},{-.75*\dy}) {$\Ppseudounshuffle{10}{4}$};
      \end{tikzpicture}
    \end{IEEEeqnarray*}
    \par
    Proving that pseudoshuffles are indeed permutations requires the following property of the numbers from De\-fi\-ni\-tion~\ref{definition:magic-numbers}.
\begin{lemma}
  \label{result:sum_of_magic_numbers}
  $\sum_{\Glayer=1}^{\themod}\TllX{\themod}{\Glength}{\Glayer}=\Glength$ for any $\Glength\in\Sintegers$ and any $\themod\in\Sintegersp$.
\end{lemma}
\begin{proof}
From the definition that $\TllX{\themod}{\Glength}{\Glayer}=\TsliceX{\Glength}-1+\Szeta{\Glayer}{\TlayerX{\Glength}}$ for any $\Glayer\in \Tcg$ it follows   $\sum_{\Glayer=1}^{\themod}\TllX{\themod}{\Glength}{\Glayer}=\sum_{\Glayer=1}^{\themod}(\TsliceX{\Glength}-1+\Szeta{\Glayer}{\TlayerX{\Glength}})=(\TsliceX{\Glength}-1)\themod +\TlayerX{\Glength}=\Glength$.
\end{proof}
Note that the formula for the alleged inverse pseudoshuffles below only makes sense due to Lem\-ma~\ref{result:sum_of_magic_numbers}.
\begin{lemma}
  \label{result:main-lemma-pseudoshuffles-properties}
  For any $\themod\in\Sintegersp$ and any $\Glength\in\Sintegersnn$ the following are true.
  \begin{enumerate}
  \item\label{result:main-lemma-pseudoshuffles-properties-1} $\Ppseudounshuffle{\Glength}{\themod}\in\Ssymgrp{\Glength}$.
  \item\label{result:main-lemma-pseudoshuffles-properties-2} $\Ppseudounshuffle{\Glength}{\themod}\SinverseP(\Gpos)=(\TplaceOX{\TllF{\themod}{\Glength}}{\Gpos}-1)\themod+\TblockOX{\TllF{\themod}{\Glength}}{\Gpos}$ for any $\Gpos\in\SYnumbers{\Glength}$.
  \item\label{result:main-lemma-pseudoshuffles-properties-3} If $\Glength=\anynumber\themod$ for some $\anynumber\in\Sintegersnn$, then $\Ppseudounshuffle{\Glength}{\themod}=\Punshuffle{\anynumber}{\themod}$.
  \end{enumerate}
\end{lemma}
\begin{proof}
  \newcommand{\invalias}{\tau}
  \newcommand{\invaliasX}[1]{\invalias(#1)}
  \begin{enumerate}[wide]
  \item [\ref*{result:main-lemma-pseudoshuffles-properties-1}+\ref*{result:main-lemma-pseudoshuffles-properties-2}] If $\invalias$ denotes the alleged inverse of   $\Ppseudounshuffle{\Glength}{\themod}$, the mapping with $\invaliasX{\Gpos}\Seqpd(\TplaceOX{\TllF{\themod}{\Glength}}{\Gpos}-1)\themod+\TblockOX{\TllF{\themod}{\Glength}}{\Gpos}$ for any $\Gpos\in\SYnumbers{\Glength}$, then both \ref{result:main-lemma-pseudoshuffles-properties-1} and \ref{result:main-lemma-pseudoshuffles-properties-2} can be proved by showing that $\Ppseudounshuffle{\Glength}{\themod}$ and $\invalias$ are self\-/mappings of $\SYnumbers{\Glength}$ with $\invalias\Scomposition\Ppseudounshuffle{\Glength}{\themod}=\SidentityO{\Glength}$. Let $\Gquotient\Seqpd \TsliceX{\Glength}$ and $\Gremainder\Seqpd \TlayerX{\Glength}$.
    \par
    \emph{Step~1: $\Ppseudounshuffle{\Glength}{\themod}$ maps $\SYnumbers{\Glength}$ into itself.}
    For any $\Gpos\in\SYnumbers{\Glength}$, if $\Gslice\Seqpd \TsliceX{\Gpos}$  and $\Glayer\Seqpd \TlayerX{\Gpos}$, then the assumption $0\leq \Glength$ and
     Lem\-ma~\ref{result:congruence_class_sizes-are-nonnegative} imply $0\leq\sum_{\Gcounter=1}^{\Glayer-1}\TllX{\themod}{\Glength}{\Gcounter}=\TsummerOX{\TllF{\themod}{\Glength}}{\Glayer-1}$, and thus $\Gslice\leq \TsummerOX{\TllF{\themod}{\Glength}}{\Glayer-1}+\Gslice=\PpseudounshuffleX{\Glength}{\themod}{\Gpos}$.
     Since $1\leq \Gslice$ by $1\leq \Gpos$ according to  Lem\-ma~\hyperref[result:main-lemma-layer-lengths-further-properties-2]{\ref*{result:main-lemma-layer-lengths-further-properties}~\ref*{result:main-lemma-layer-lengths-further-properties-2}} this proves $1\leq \PpseudounshuffleX{\Glength}{\themod}{\Gpos}$ on the one hand.
     \par
     On the other hand, by definition,     
    $ \TsummerOX{\TllF{\themod}{\Glength}}{\Glayer-1}=\sum_{\Gcounter=1}^{\Glayer-1}(\Gquotient-1+\Szeta{\Gcounter}{\Gremainder})=(\Gquotient-1)\Glayer +\min\{\Glayer-1,\Gremainder\}$. Thus,  $\PpseudounshuffleX{\Glength}{\themod}{\Gpos}=\TsummerOX{\TllF{\themod}{\Glength}}{\Glayer-1}+\Gslice=(\Gquotient-1)(\Glayer-1)+\Gslice+\min\{\Glayer-1,\Gremainder\}$. Since $\Gpos\leq \Glength$ implies $\Gslice\leq \TllX{\themod}{\Glength}{\Glayer}=\Gquotient-1+\Szeta{\Glayer}{\Gremainder}$ by  Lem\-ma~\hyperref[result:main-lemma-layer-lengths-further-properties-2]{\ref*{result:main-lemma-layer-lengths-further-properties}~\ref*{result:main-lemma-layer-lengths-further-properties-2}} this leads one to deduce $\PpseudounshuffleX{\Glength}{\themod}{\Gpos}\leq (\Gquotient-1)(\Glayer-1)+\Gquotient-1+\Szeta{\Glayer}{\Gremainder}+\min\{\Glayer-1,\Gremainder\}=(\Gquotient-1)\Glayer +\min\{\Glayer,\Gremainder\}$ and thus in particular $\PpseudounshuffleX{\Glength}{\themod}{\Gpos}\leq(\Gquotient-1)\themod+\Gremainder=\Glength$ by $\Glayer\leq \themod$. In conclusion, $\Ppseudounshuffle{\Glength}{\themod}$ maps $\SYnumbers{\Glength}$ into itself.
    \par
    \emph{Step~2: $\invalias$ maps $\SYnumbers{\Glength}$ into itself.} For any $\Gpos\in\SYnumbers{\Glength}$, if $\Gslice\Seqpd\TsliceX{\invaliasX{\Gpos}}$ and $\Glayer\Seqpd \TlayerOX{\invaliasX{\Gpos}}{\themod}$, then the definition of $\invalias$ shows $\Gslice=\TplaceOX{\TllF{\themod}{\Glength}}{\Gpos}$ and $\Glayer=\TblockOX{\TllF{\themod}{\Glength}}{\Gpos}$ since $\TblockOX{\TllF{\themod}{\Glength}}{\Gpos}\in \Tcg$. Hence, $\Gslice=\TplaceOX{\TllF{\themod}{\Glength}}{\Gpos}\leq \TllX{\themod}{\Glength}{\TblockOX{\TllF{\themod}{\Glength}}{\Gpos}}=\TllX{\themod}{\Glength}{\Glayer}$ by the definition of $\TplaceOX{\TllF{\themod}{\Glength}}{\Gpos}$. Because $\invaliasX{\Gpos}=(\Gslice-1)\themod+\Glayer$ this proves $\invaliasX{\Gpos}\leq \Glength$  by Lem\-ma~\hyperref[result:main-lemma-layer-lengths-further-properties-2]{\ref*{result:main-lemma-layer-lengths-further-properties}~\ref*{result:main-lemma-layer-lengths-further-properties-2}}.
    \par 
    \emph{Step~3: $\invalias$ is a left inverse of $\Ppseudounshuffle{\Glength}{\themod}$.} For any $\Gpos\in\SYnumbers{\Glength}$, if $\Gslice\Seqpd \TsliceX{\Gpos}$ and $\Glayer\Seqpd \TlayerX{\Gpos}$, then $\Gposalt\Seqpd \PpseudounshuffleX{\Glength}{\themod}{\Gpos}=\TsummerOX{\TllF{\themod}{\Glength}}{\Glayer-1}+\Gslice$ and thus $\TblockOX{\TllF{\themod}{\Glength}}{\Gposalt}=\Glayer$ and $\TplaceOX{\TllF{\themod}{\Glength}}{\Gposalt}=\Gslice$. Hence, $\invaliasX{\Gposalt}=(\Gslice-1)\themod+\Glayer=\Gpos$. This proves $\invalias\Scomposition \Ppseudounshuffle{\Glength}{\themod}=\SidentityO{\Glength}$ and thus \ref{result:main-lemma-pseudoshuffles-properties-1} and \ref{result:main-lemma-pseudoshuffles-properties-2}.
      \item[\ref*{result:main-lemma-pseudoshuffles-properties-3}] The assumption that $\Glength=\anynumber\themod$ implies $\TsliceX{\Glength}=\anynumber$ and $\TlayerX{\Glength}=\themod$ and thus $\TllX{\themod}{\Glength}{\Glayer}=\TsliceX{\Glength}-1+\Szeta{\Glayer}{\TlayerX{\Glength}}=\anynumber$ for any $\Glayer\in\Tcg$. Hence, $\TllF{\themod}{\Glength}=(\anynumber,\ldots,\anynumber)$. Now, the claim follows by Re\-mark~\ref{result:main-lemma-operad-helper-functions-constant-lengths}. \qedhere
  \end{enumerate}
\end{proof}

\subsubsection{Definition of the equivariant structures}
\label{division:fixation_of_free_monoids-the_natural_isomorphism}

\newcommand{\inputobj}{X}
As explained in Sec\-tion~\ref{division:preliminaries-free_graded_monoid_objects}, the category $\SstrongmonfunctorcatX{\Sintegersnn}{\context}$ is equivalent to $\context$. Moreover, since $\context$ is strict monoidal, in the construction of the left adjoint functor $\Sxfromto{\freefunctorC{\context}}{\context}{\SmonfunctorcatX{\Sintegersnn}{\context}}$ the parenthesization no longer matters. This makes it particularly convenient to first construct equivariant structures for the objects in the image of $\freefunctorC{\context}$. 
\par
For any $\themod\in\Sintegersp$ and any object $\inputobj$ of $\context$ the $\Sintegersnn$\-/graded monoid objects  $\freefunctorCX{\context}{\inputobj}$ and  $\ThlfunctorOC{\themod}{\context}(\freefunctorCX{\context}{\inputobj})$ in $\context$ have the same underlying $\Sintegersnn$\-/graded  $\context$\-/object: By definition, the homogeneous part of $\freefunctorCX{\context}{\inputobj}$ of any degree $\Glength\in\Sintegersnn$ is $\inputobj^{\Smonoidalproduct\Glength}$, which by Lem\-ma~\ref{result:sum_of_magic_numbers} can also be written as $\bigotimes_{\Glayer=1}^{\themod} \inputobj^{\Smonoidalproduct \TllX{\themod}{\Glength}{\Glayer}}$, the homogeneous part of $\ThlfunctorOC{\themod}{\context}(\freefunctorCX{\context}{\inputobj})$ of degree $\Glength$. Thus, specifying for each $\Glength\in\Sintegersnn$ an endomorphism of $\inputobj^{\Smonoidalproduct\Glength}$ yields a morphism between the underlying $\Sintegersnn$\-/graded $\context$\-/objects of $\freefunctorCX{\context}{\inputobj}$ and $\ThlfunctorOC{\themod}{\context}(\freefunctorCX{\context}{\inputobj})$.
\begin{definition}
  For any $\themod\in\Sintegersp$ and any object $\inputobj$ of $\context$ let $\TfakeuncollatorXX{\themod}{\context}{\inputobj}$ denote the morphism  of $\Sintegersnn$\-/graded $\context$\-/objects which for any $\Glength\in\Sintegersnn$ has the $\Glength$\-/component $\TfakeuncollatorXXX{\themod}{\context}{\inputobj}{\Glength}\Seqpd \SbraidingM{\inputobj,\ldots,\inputobj}{\Ppseudounshuffle{\Glength}{\themod}}$, where $(\inputobj,\ldots,\inputobj)$ has $\Glength$ entries.
\end{definition}
In order to show that $\Tfakeuncollator{\context}$ consists of morphisms of $\SstrongmonfunctorcatX{\Sintegersnn}{\context}$, the following property of the family of pseudoshuffles is required.
{
  \newcommand{\leftlength}{\GlengthI{1}}
  \newcommand{\rightlength}{\GlengthI{2}}
  \newcommand{\dummyseq}{d}
  \newcommand{\dummyseqX}[1]{\dummyseq_{#1}}
  \begin{lemma}
    \label{result:main-lemma-uncollator-helper}
  For any elements $\leftlength$, $\rightlength$ of $\Sintegersnn$
  \begin{IEEEeqnarray*}{rCl}    \SpermblockingX{\dummyseq}{\Twrperm{\themod}{\leftlength}}\Scomposition (\Ppseudounshuffle{\leftlength}{\themod}\Smonoidalproduct\Ppseudounshuffle{\rightlength}{\themod})=\Ppseudounshuffle{\leftlength+\rightlength}{\themod},
  \end{IEEEeqnarray*}
  where $\dummyseq\in\Sintegersnn^{\Ssetmonoidalproduct 2\themod}$ is the tuple
  \begin{IEEEeqnarray*}{rCl}
    (\TllX{\themod}{\leftlength}{1},\ldots,\TllX{\themod}{\leftlength}{\themod},\TllX{\themod}{\rightlength}{1},\ldots,\TllX{\themod}{\rightlength}{\themod}).
  \end{IEEEeqnarray*}
\end{lemma}
\begin{proof}
  \newcommand{\leftseq}{\dummyseq^1}
  \newcommand{\leftseqX}[1]{\leftseq_{#1}}  
  \newcommand{\rightseq}{\dummyseq^2}
  \newcommand{\rightseqX}[1]{\rightseq_{#1}}
  \newcommand{\sumseq}{p}
  \newcommand{\sumseqX}[1]{\sumseq_{#1}}
  \newcommand{\permseq}{e}
  \newcommand{\sumperm}{\pi}
  \newcommand{\sumpermX}[1]{\pi(#1)}
  \newcommand{\shortterm}{t}    
  Let  $\sumperm\Seqpd \Ppseudounshuffle{\leftlength}{\themod}\Smonoidalproduct\Ppseudounshuffle{\rightlength}{\themod}$, and let the elements  $\leftseq, \rightseq,\sumseq$ of $\Sintegersnn^{\Ssetmonoidalproduct\themod}$ be such that $\leftseqX{\Glayer}\Seqpd \TllX{\themod}{\leftlength}{\Glayer}$ and $\rightseqX{\Glayer}\Seqpd \TllX{\themod}{\rightlength}{\Glayer}$ and $\sumseqX{\Glayer}\Seqpd \TllX{\themod}{\leftlength+\rightlength}{\Glayer}$ for each $\Glayer\in\Tcg$. 
  The proof is divided into four steps. 
  \par 
  \emph{Step~1: Permuted sizes.} First, note that for any $\Gslice\in\SYnumbers{2}$ and $\Glayer\in\Tcg$, if $\Gpos=(\Glayer-1)2+\Gslice$, then $(\dummyseq\circ(\Twrperm{\themod}{\leftlength})\SinverseP)_{\Gpos}$ is  $\TllX{\themod}{\leftlength}{\Glayer}$ if $\Gslice=1$ and is  $\TllX{\themod}{\rightlength}{\TlayerX{\Glayer-\leftlength}}$ if $\Gslice=2$. Indeed, it follows from $\Pcycle{\themod}{\leftlength}\SinverseP=\Pcycle{\themod}{-\leftlength}$ and $\Punshuffle{2}{\themod}\SinverseP=\Punshuffle{\themod}{2}$ that $(\Twrperm{\themod}{\leftlength})\SinverseP(\Gpos)=(\SidentityO{\themod}\Smonoidalproduct\Pcycle{\themod}{-\leftlength})(\PunshuffleX{\themod}{2}{(\Glayer-1)2+\Gslice})=(\SidentityO{\themod}\Smonoidalproduct\Pcycle{\themod}{-\leftlength})((\Gslice-1)\themod+\Glayer)$, which is $\Glayer$ if $\Gslice=1$ and $\themod+\TlayerX{\Glayer-\leftlength}$ otherwise. Thus, the definition of $\dummyseq$ proves the claim about $(\dummyseq\circ(\Twrperm{\themod}{\leftlength})\SinverseP)_{\Gpos}$.
  \par
  \emph{Step~2: Sums of permuted sizes.} For the following reasons it is true for any $\Gslice\in\SYnumbers{2}$ and $\Glayer\in \Tcg$ that, if $\Gpos=(\Glayer-1)2+\Gslice$, the number $\TsummerOX{\dummyseq\Scomposition(\Twrperm{\themod}{\leftlength})\SinverseP}{\Gpos}$ is given by $\TsummerOX{\sumseq}{\Glayer-1}+\TllX{\themod}{\leftlength}{\Glayer}$ if $\Gslice=1$ and  by $\TsummerOX{\sumseq}{\Glayer}$ if $\Gslice=2$. By the definition of $\TsummerO{\dummyseq\Scomposition\Gperminv}$,
  \begin{IEEEeqnarray*}{rCl}
    \IEEEeqnarraymulticol{3}{l}{    \TsummerOX{\dummyseq\Scomposition(\Twrperm{\themod}{\leftlength})\SinverseP}{\Gpos}
}\\      \hspace{2em}&=&\textstyle\sum_{\Gposalt=1}^{\Gpos}\dummyseqX{(\Twrperm{\themod}{\leftlength})\SinverseP(\Gposalt)}\\
    &=&\textstyle\sum_{\Glayeralt=1}^{\Glayer}\dummyseqX{(\Twrperm{\themod}{\leftlength})\SinverseP((\Glayeralt-1)2+1)}+\sum_{\Glayeralt=1}^{\Glayer-1+\Skronecker{\Gslice}{2}}\dummyseqX{(\Twrperm{\themod}{\leftlength})\SinverseP((\Glayeralt-1)2+2)}\\
    &=&\textstyle\sum_{\Glayeralt=1}^{\Glayer}\TllX{\themod}{\leftlength}{\Glayeralt}+\sum_{\Glayeralt=1}^{\Glayer-1+\Skronecker{\Gslice}{2}}\TllX{\themod}{\rightlength}{\TlayerX{\Glayeralt-\leftlength}},
  \end{IEEEeqnarray*}
  where the last equality holds by Step~1. By Lem\-ma~\ref{result:layer-length-addition-formula} for any $\Glayeralt\in \Tcg$ the sum $\TllX{\themod}{\leftlength}{\Glayeralt}+\TllX{\themod}{\rightlength}{\TlayerX{\Glayeralt-\leftlength}}$ is $\TllX{\themod}{\leftlength+\rightlength}{\Glayeralt}$. Hence, the above computation proves that   $\TsummerOX{\dummyseq\Scomposition(\Twrperm{\themod}{\leftlength})\SinverseP}{\Gpos}$ equals $\sum_{\Glayeralt=1}^{\Glayer-1}\TllX{\themod}{\leftlength+\rightlength}{\Glayeralt}+\TllX{\themod}{\leftlength}{\Glayer}$ if $\Gslice=1$ and equals $\sum_{\Glayeralt=1}^{\Glayer}\TllX{\themod}{\leftlength+\rightlength}{\Glayeralt}$ otherwise. By the definition of $\sumseq$ this is precisely what was asserted about $\TsummerOX{\dummyseq\Scomposition(\Twrperm{\themod}{\leftlength})\SinverseP}{\Gpos}$.
  \par
  \emph{Step~3: Tracking the effects of the parallel pseudoshuffles.} The third and final auxiliary claim is that for any $\Gpos\in\SYnumbers{\leftlength+\rightlength}$, if $\Gslice=\TsliceX{\Gpos}$ and $\Glayer=\TlayerX{\Gpos}$, then $(\TblockOX{\dummyseq}{\sumpermX{\Gpos}},\TplaceOX{\dummyseq}{\sumpermX{\Gpos}})$ is $(\Glayer,\Gslice)$ if $\Gpos\leq \leftlength$ and is $(\themod+\TlayerX{\Glayer-\leftlength},\Gslice-\TllX{\themod}{\leftlength}{\Glayer})$ if $\leftlength<\Gpos$. Note that $\dummyseq$ is the concatenation of $\leftseq$ and $\rightseq$.
  \par
\emph{Case~3.1.}  If $\Gpos\leq \leftlength$, then $\sumpermX{\Gpos}=\PpseudounshuffleX{\leftlength}{\themod}{\Gpos}\leq \leftlength$. Hence, Re\-mark~\ref{result:main-lemma-operad-helper-functions-properties} shows $\TblockOX{\dummyseq}{\sumpermX{\Gpos}}=\TblockOX{\leftseq}{\PpseudounshuffleX{\leftlength}{\themod}{\Gpos}}$ and $\TplaceOX{\dummyseq}{\sumpermX{\Gpos}}=\TplaceOX{\leftseq}{\PpseudounshuffleX{\leftlength}{\themod}{\Gpos}}$. Therefore and because $\Gpos\leq \leftlength$ ensures $\Gslice\leq \TllX{\themod}{\leftlength}{\Glayer}$ by Lem\-ma~\hyperref[result:main-lemma-layer-lengths-further-properties-2]{\ref*{result:main-lemma-layer-lengths-further-properties}~\ref*{result:main-lemma-layer-lengths-further-properties-2}} the equality $\PpseudounshuffleX{\leftlength}{\themod}{\Gpos}=\TsummerOX{\leftseq}{\Glayer-1}+\Gslice$ proves that indeed $\TblockOX{\dummyseq}{\sumpermX{\Gpos}}=\Glayer$ and  $\TplaceOX{\dummyseq}{\sumpermX{\Gpos}}=\Gslice$.
  \par
  \emph{Case~3.2.}  In the alternative case that $\leftlength<\Gpos$ the number $\sumpermX{\Gpos}=\leftlength+\PpseudounshuffleX{\rightlength}{\themod}{\Gpos-\leftlength}$ is likewise greater than $\leftlength$. Applying Re\-mark~\ref{result:main-lemma-operad-helper-functions-properties} therefore yields $\TblockOX{\dummyseq}{\sumpermX{\Gpos}}=\themod+\TblockOX{\rightseq}{\PpseudounshuffleX{\rightlength}{\themod}{\Gpos-\leftlength}}$ and $\TplaceOX{\dummyseq}{\sumpermX{\Gpos}}=\TplaceOX{\rightseq}{\PpseudounshuffleX{\rightlength}{\themod}{\Gpos-\leftlength}}$. The presentation  $\PpseudounshuffleX{\rightlength}{\themod}{\Gpos-\leftlength}=\TsummerOX{\rightseq}{\TlayerX{\Gpos-\leftlength}-1}+\TsliceX{\Gpos-\leftlength}$ then reveals $\TblockOX{\dummyseq}{\sumpermX{\Gpos}}=\themod+\TlayerX{\Glayer-\leftlength}$ and $\TplaceOX{\dummyseq}{\sumpermX{\Gpos}}=\Gslice-\TllX{\themod}{\leftlength}{\Glayer}$ because $\TsliceX{\Gpos-\leftlength}=\Gslice-\TllX{\themod}{\leftlength}{\Glayer}\leq \TllX{\themod}{\rightlength}{\TlayerX{\Glayer-\leftlength}}$ by Parts \ref{result:main-lemma-layer-lengths-further-properties-2} and \ref{result:main-lemma-layer-lengths-further-properties-3} of Lem\-ma~\ref*{result:main-lemma-layer-lengths-further-properties}  and by Lem\-ma~\ref{result:layer-length-addition-formula}.
  \par 
  \emph{Step~4: Synthesis.} It remains to combine the results of the previous steps to prove $\SpermblockingXX{\dummyseq}{\Twrperm{\themod}{\leftlength}}{\sumpermX{\Gpos}}=\PpseudounshuffleX{\leftlength+\rightlength}{\themod}{\Gpos}$ for any $\Gpos\in\SYnumbers{\leftlength+\rightlength}$. Let $\Gslice=\TsliceX{\Gpos}$ and $\Glayer=\TlayerX{\Gpos}$. If $\shortterm\Seqpd \Twrperm{\themod}{\leftlength}(\TblockOX{\dummyseq}{\sumpermX{\Gpos}})-1$, then by definition $\SpermblockingXX{\dummyseq}{\Twrperm{\themod}{\leftlength}}{\sumpermX{\Gpos}}=\TsummerOX{\dummyseq\Scomposition (\Twrperm{\themod}{\leftlength})\SinverseP}{\shortterm}+\TplaceOX{\dummyseq}{\sumpermX{\Gpos}}$.
  \par
  \emph{Case~4.1.} If $\Gpos\leq \leftlength$, then $\TblockOX{\dummyseq}{\sumpermX{\Gpos}}=\Glayer$ by Step~3 and thus $(\Twrperm{\themod}{\leftlength})(\TblockOX{\dummyseq}{\sumpermX{\Gpos}})=\Punshuffle{2}{\themod}((\SidentityO{\themod}\Smonoidalproduct\Pcycle{\themod}{\leftlength})(\Glayer))=\Punshuffle{2}{\themod}((1-1)\themod+\Glayer)=(\Glayer-1)2+1$ or, e\-qui\-va\-lent\-ly, $\shortterm=((\Glayer-1)-1)2+2$. According to Step~2 this implies $\TsummerOX{\dummyseq\Scomposition (\Twrperm{\themod}{\leftlength})\SinverseP}{\shortterm}=\TsummerOX{\sumseq}{\Glayer-1}$. Since, moreover, $\TplaceOX{\dummyseq}{\sumpermX{\Gpos}}=\Gslice$ by Step~3 it follows $\SpermblockingXX{\dummyseq}{\Twrperm{\themod}{\leftlength}}{\sumpermX{\Gpos}}=\TsummerOX{\sumseq}{\Glayer-1}+\Gslice=\PpseudounshuffleX{\leftlength+\rightlength}{\themod}{\Gpos}$, as claimed.
  \par
  \emph{Case~4.2.} If, alternatively, $\leftlength<\Gpos$, then Step~3 showed $\TblockOX{\dummyseq}{\sumpermX{\Gpos}}=\themod+\TlayerX{\Glayer-\leftlength}$ instead. Hence, $(\SidentityO{\themod}\Smonoidalproduct\Pcycle{\themod}{\leftlength})(\TblockOX{\dummyseq}{\sumpermX{\Gpos}})=\themod+\Glayer$ and thus  $\Twrperm{\themod}{\leftlength}(\TblockOX{\dummyseq}{\sumpermX{\Gpos}})=\PunshuffleX{2}{\themod}{(2-1)\themod+\Glayer}=(\Glayer-1)2+2$, i.e., $\shortterm=(\Glayer-1)2+1$. By Step~2 this means  $\TsummerOX{\dummyseq\Scomposition (\Twrperm{\themod}{\leftlength})\SinverseP}{\shortterm}=\TsummerOX{\sumseq}{\Glayer-1}+\TllX{\themod}{\leftlength}{\Glayer}$. The result of Step~3 that $\TplaceOX{\dummyseq}{\sumpermX{\Gpos}}=\Gslice-\TllX{\themod}{\leftlength}{\Glayer}$ hence yields $\SpermblockingXX{\dummyseq}{\Twrperm{\themod}{\leftlength}}{\sumpermX{\Gpos}}=(\TsummerOX{\sumseq}{\Glayer-1}+\TllX{\themod}{\leftlength}{\Glayer})+(\Gslice-\TllX{\themod}{\leftlength}{\Glayer})=\TsummerOX{\sumseq}{\Glayer-1}+\Gslice=\PpseudounshuffleX{\leftlength+\rightlength}{\themod}{\Gpos}$ in this case also. 
\end{proof}
}

\begin{lemma}
  \label{result:main-lemma-uncollator-has-isic-components}
$\TfakeuncollatorXX{\themod}{\context}{\inputobj}$ is an isomorphism $\Sfromto{\freefunctorCX{\context}{\inputobj}}{\ThlfunctorOC{\themod}{\context}(\freefunctorCX{\context}{\inputobj})}$ of $\Sintegersnn$\-/graded monoid objects in $\context$ for each object $\inputobj$ of $\context$ and any $\themod\in\Sintegersp$.
\end{lemma}
\begin{proof}
    \newcommand{\leftlength}{\GlengthI{1}}
    \newcommand{\rightlength}{\GlengthI{2}}
    \newcommand{\lefttuple}{E(\leftlength,\rightlength)}
    \newcommand{\jointtuple}{E(\leftlength,\rightlength)}
\newcommand{\dummyseq}{d}
The morphism $\TfakeuncollatorXX{\themod}{\context}{\inputobj}$ of $\SfunctorcatX{\Sintegersnn}{\context}$ is invertible since for each $\Glength\in \Sintegersnn$ the component $\TfakeuncollatorXXX{\themod}{\context}{\inputobj}{\Glength}$ is invertible in $\context$ with inverse  $\SbraidingM{\inputobj,\ldots,\inputobj}{\Ppseudounshuffle{\Glength}{\themod}\SinverseP}$. Let $(\Gobj,\Gmult)\Seqpd\freefunctorCX{\context}{\inputobj}$ and $(\newobj,\newmult)\Seqpd\ThlfunctorOC{\themod}{\context}(\freefunctorCX{\context}{\inputobj})$ and let $\GunitX{0}$ and $\newunitX{0}$ be the $0$\-/components of the units of $(\Gobj,\Gmult)$ and $(\newobj,\newmult)$ respectively.
  \par
  \emph{Multiplicativity.}
  First it needs to be proved for any elements $\leftlength$, $\rightlength$ of $\Sintegersnn$ that
  \begin{IEEEeqnarray*}{rCl}
     \newmultXX{\leftlength}{\rightlength}\Scomposition (\TfakeuncollatorXXX{\themod}{\context}{\inputobj}{\leftlength}\Smonoidalproduct\TfakeuncollatorXXX{\themod}{\context}{\inputobj}{\rightlength} )&=&\TfakeuncollatorXXX{\themod}{\context}{\inputobj}{\leftlength+\rightlength}\Scomposition \GmultXX{\leftlength}{\rightlength}.\IEEEyesnumber\label{eq:main-lemma-uncollator-has-isic-components-0}
   \end{IEEEeqnarray*}
   Because, by definition,   $\GmultXX{\leftlength}{\rightlength}=\SidentityO{\inputobj^{\Smonoidalproduct(\leftlength+\rightlength)}}$ the right\-/hand side of \eqref{eq:main-lemma-uncollator-has-isic-components-0} is simply
   \begin{IEEEeqnarray*}{rCl}
     \TfakeuncollatorXXX{\themod}{\context}{\inputobj}{\leftlength+\rightlength}\Scomposition \GmultXX{\leftlength}{\rightlength}&=&\SbraidingM{\inputobj,\ldots,\inputobj}{\Ppseudounshuffle{\leftlength+\rightlength}{\themod}}.\IEEEyesnumber\label{eq:main-lemma-uncollator-has-isic-components-1}
   \end{IEEEeqnarray*}
   Similarly, if $\jointtuple$ is  the tuple $(\inputobj^{\Smonoidalproduct\TllX{\themod}{\leftlength}{1}},\ldots,\inputobj^{\Smonoidalproduct\TllX{\themod}{\leftlength}{\themod}},\inputobj^{\Smonoidalproduct\TllX{\themod}{\rightlength}{1}},\break\ldots,\inputobj^{\Smonoidalproduct\TllX{\themod}{\rightlength}{\themod}})$, then the fact that all components of $\Gmult$ are identities implies $\newmultXX{\leftlength}{\rightlength}=\SbraidingM{\jointtuple}{\Twrperm{\themod}{\leftlength}}$ by the definition of $\ThlfunctorOC{\themod}{\context}(\freefunctorCX{\context}{\inputobj})$. By Re\-mark~\hyperref[result:main-lemma-symmetry-properties-operadicity]{\ref*{result:main-lemma-symmetry-properties}~\ref*{result:main-lemma-symmetry-properties-operadicity}} it follows $\newmultXX{\leftlength}{\rightlength}=\SbraidingM{\inputobj,\ldots,\inputobj}{\SpermblockingX{\dummyseq}{\Twrperm{\themod}{\leftlength}}}$, where $\dummyseq$ is the tuple $(\TllX{\themod}{\leftlength}{1},\ldots,\TllX{\themod}{\leftlength}{\themod},\TllX{\themod}{\rightlength}{1},\ldots,\TllX{\themod}{\rightlength}{\themod})$. In consequence, the left\-/hand side of \eqref{eq:main-lemma-uncollator-has-isic-components-0} is given by 
   \begin{IEEEeqnarray*}{rCl}
     \IEEEeqnarraymulticol{3}{l}{
       \newmultXX{\leftlength}{\rightlength}\Scomposition (\TfakeuncollatorXXX{\themod}{\context}{\inputobj}{\leftlength}\Smonoidalproduct\TfakeuncollatorXXX{\themod}{\context}{\inputobj}{\rightlength} )}\\
     \hspace{1em}&=&\SbraidingM{\inputobj,\ldots,\inputobj}{\SpermblockingX{\dummyseq}{\Twrperm{\themod}{\leftlength}}}\Scomposition (\SbraidingM{\inputobj,\ldots,\inputobj}{\Ppseudounshuffle{\leftlength}{\themod}}\Smonoidalproduct\SbraidingM{\inputobj,\ldots,\inputobj}{\Ppseudounshuffle{\rightlength}{\themod}})\\
     &=&\SbraidingM{\inputobj,\ldots,\inputobj}{\SpermblockingX{\dummyseq}{\Twrperm{\themod}{\leftlength}}\Scomposition(\Ppseudounshuffle{\leftlength}{\themod}\Smonoidalproduct\Ppseudounshuffle{\rightlength}{\themod})}, \IEEEyesnumber\label{eq:main-lemma-uncollator-has-isic-components-2}
   \end{IEEEeqnarray*}
   where Parts~\ref{result:main-lemma-symmetry-properties-functoriality} and \ref{result:main-lemma-symmetry-properties-monoidality} of Re\-mark~\ref{result:main-lemma-symmetry-properties} were used  in the last step.
Since $\SpermblockingX{\dummyseq}{\Twrperm{\themod}{\leftlength}}\Scomposition(\Ppseudounshuffle{\leftlength}{\themod}\Smonoidalproduct\Ppseudounshuffle{\rightlength}{\themod})=\SbraidingM{\inputobj,\ldots,\inputobj}{\Ppseudounshuffle{\leftlength+\rightlength}{\themod}}$ by Lem\-ma~\ref{result:main-lemma-uncollator-helper} comparing \eqref{eq:main-lemma-uncollator-has-isic-components-1} and \eqref{eq:main-lemma-uncollator-has-isic-components-2} proves \eqref{eq:main-lemma-uncollator-has-isic-components-0}.
  \par
  \emph{Unitality.} By definition, $\GobjX{0}=\Smonoidalunit$ and $\GunitX{0}=\SidentityO{\Smonoidalunit}$. Hence, also $\newunitX{0}=(\GunitX{0})^{\Smonoidalproduct\themod}=\SidentityO{\Smonoidalunit}$.  Moreover,  $\Ppseudounshuffle{0}{\themod}=\SidentityO{0}$ and $\TfakeuncollatorXXX{\themod}{\context}{\inputobj}{0}=\SbraidingM{}{\Ppseudounshuffle{0}{\themod}}=\SidentityO{\Smonoidalunit}$. Thus, $\newunitX{0}\Scomposition\TfakeuncollatorXXX{\themod}{\context}{\inputobj}{0}=\GunitX{0}$. In conclusion, $\TfakeuncollatorXXX{\themod}{\context}{\inputobj}{0}$ is an isomorphism of $\Sintegersnn$\-/graded monoid objects in $\context$.
\end{proof}
\begin{lemma}
  \label{result:main-lemma-uncollator-is-natural-isomorphism}
  $\TfakeuncollatorX{\themod}{\context}$ is a natural isomorphism $\Stwofromto{\freefunctorC{\context}}{\ThlfunctorOC{\themod}{\context}\Scomposition \freefunctorC{\context}}$ between functors  $\Sfromto{\context}{\SmonfunctorcatX{\Sintegersnn}{\context}}$ for any $\themod\in\Sintegersp$.
\end{lemma}
\begin{proof}
  \newcommand{\dominputobj}{X}
  \newcommand{\codinputobj}{Y}
  \newcommand{\anymorph}{f}
  \renewcommand{\ThlfunctorOXX}[3]{\ThlfunctorOX{#1}{#2}_{#3}}
  For any
  morphism $\Sxfromto{\anymorph}{\dominputobj}{\codinputobj}$ of $\context$ between any objects $\dominputobj,\codinputobj$ of $\context$, if $\Gmorph\Seqpd \freefunctorCX{\context}{\anymorph}$ and $\newmorph\Seqpd \ThlfunctorOC{\themod}{\context}(\Gmorph)$, then  for any $\Glength\in\Sintegersnn$
  \begin{IEEEeqnarray*}{rCl}
 \newmorphX{\Glength}=\textstyle\bigotimes_{\Glayer=1}^{\themod}\GmorphX{\TllX{\themod}{\Glength}{\Glayer}}=\textstyle\bigotimes_{\Glayer=1}^{\themod}    \anymorph^{\Smonoidalproduct \TllX{\themod}{\Glength}{\Glayer}}=\anymorph^{\Smonoidalproduct \Glength}=\GmorphX{\Glength}   .
  \end{IEEEeqnarray*}
  As 
Re\-mark~\hyperref[result:main-lemma-symmetry-properties-naturality]{\ref*{result:main-lemma-symmetry-properties}~\ref*{result:main-lemma-symmetry-properties-naturality}}
  guarantees $\anymorph^{\Smonoidalproduct\Glength}\Scomposition \SbraidingM{\dominputobj,\ldots,\dominputobj}{\Ppseudounshuffle{\Glength}{\themod}}= \SbraidingM{\codinputobj,\ldots,\codinputobj}{\Ppseudounshuffle{\Glength}{\themod}}\Scomposition\anymorph^{\Smonoidalproduct\Glength}$  for any $\Glength\in\Sintegersnn$ it follows
 $\ThlfunctorOC{\themod}{\context}(\freefunctorCX{\context}{\anymorph})\Scomposition \TfakeuncollatorXX{\themod}{\context}{\dominputobj}=\TfakeuncollatorXX{\themod}{\context}{\codinputobj}\Scomposition \freefunctorCX{\context}{\anymorph}$. And, in  light of Lem\-ma~\ref{result:main-lemma-uncollator-has-isic-components} nothing else needed proving. 
\end{proof}
The equivariant structures for the remaining objects of $\SstrongmonfunctorcatX{\Sintegersnn}{\context}$ can now be constructed from  $\Tfakeuncollator{\context}$. The notation in the following definition was introduced in Sec\-tion~\ref{division:iterated_multiplications}.
\begin{definition}
  For any $\themod\in\Sintegersp$ and any $\Sintegersnn$\-/graded monoid object $\Galias=(\Gobj,\Gmult)$ in $\context$ freely generated in degree $1$ let  $\TuncollatorXX{\themod}{\context}{\Galias}$ denote the morphism  of $\Sintegersnn$\-/graded $\context$\-/objects which for any $\Glength\in\Sintegersnn$ has the $\Glength$\-/component
  \begin{IEEEeqnarray*}{rCl}
   \TuncollatorXXX{\themod}{\context}{\Galias}{\Glength}\Seqpd \textstyle\left(\bigotimes_{\Glayer=1}^{\themod}\GmultXZ{\TllX{\themod}{\Glength}{\Glayer}}{1,\ldots,1}\right)\Scomposition\SbraidingM{\GobjX{1},\ldots,\GobjX{1}}{\Ppseudounshuffle{\Glength}{\themod}}\Scomposition \left(\GmultXZ{\Glength}{1,\ldots,1}\right)\SinverseP .
  \end{IEEEeqnarray*}
\end{definition}

\begin{proposition}
For any $\themod\in\Sintegersp$ the family  $\TuncollatorX{\themod}{\context}$ is a natural isomorphism from the identity on $\SstrongmonfunctorcatX{\Sintegersnn}{\context}$ to $\ThlfunctorOC{\themod}{\context}$ if the latter is seen as an endofunctor of $\SstrongmonfunctorcatX{\Sintegersnn}{\context}$.
\end{proposition}
\begin{proof}
  \newcommand{\helperiso}{\mathcal{e}_{\Galias}}
  \newcommand{\domhelperiso}{\mathcal{e}_{\Gdomalias}}
  \newcommand{\codhelperiso}{\mathcal{e}_{\Gcodalias}}
  \newcommand{\helperisoS}{\mathcal{e}}
  \par 
\emph{Well-definedness and invertibility.} For any  $\Sintegersnn$\-/graded monoid object $\Galias=(\Gobj,\Gmult)$ in $\context$ freely generated in degree $1$ it follows from Re\-mark~\hyperref[result:iterated_multiplication-properties-1]{\ref*{result:iterated_multiplication-properties}~\ref*{result:iterated_multiplication-properties-1}} that  $\helperiso= (\GmultXZ{\Glength}{1,\ldots,1})_{\Glength\in\Sintegersnn}$ is an isomorphism $\Sfromto{\freefunctorCX{\context}{\GobjX{1}}}{\Galias}$ of $\Sintegersnn$\-/graded monoid objects in $\context$.  Hence, $ \ThlfunctorOC{\themod}{\context}(\helperiso)$ is an isomorphism $\Sfromto{\ThlfunctorOC{\themod}{\context}(\freefunctorCX{\context}{\GobjX{1}})}{\ThlfunctorOC{\themod}{\context}(\Galias)}$ by The\-o\-rem~\ref{result:construction-monoids_functorial}. Since, by definition,   $\TuncollatorXX{\themod}{\context}{\Galias}= \ThlfunctorOC{\themod}{\context}(\helperiso)\Scomposition\TfakeuncollatorXX{\themod}{\context}{\GobjX{1}}\Scomposition \helperiso\SinverseP$ Lem\-ma~\ref{result:main-lemma-uncollator-has-isic-components} proves that $\TuncollatorXX{\themod}{\context}{\Galias}$ is an isomorphism $\Sfromto{\Galias}{\ThlfunctorOC{\themod}{\context}(\Galias)}$ of $\Sintegersnn$\-/graded monoid objects in $\context$.
  \par
  \emph{Naturality.}
  Let $\Gcodalias$ be any second $\Sintegersnn$\-/graded monoid object in $\context$ freely generated in degree $1$ and $\Gmorph$ any morphism $\Sfromto{\Gdomalias}{\Gcodalias}$ of $\Sintegersnn$\-/graded monoid object in $\context$. Then, with the help of  Re\-mark~\hyperref[result:iterated_multiplication-properties-3]{\ref*{result:iterated_multiplication-properties}~\ref*{result:iterated_multiplication-properties-3}} one proves $\codhelperiso\Scomposition \freefunctorCX{\context}{\GmorphX{1}}=\Gmorph\Scomposition \domhelperiso$.
  It follows
  \begin{IEEEeqnarray*}{rCl}
    \TuncollatorXX{\themod}{\context}{\Gcodalias}\Scomposition \Gmorph &=& \ThlfunctorOC{\themod}{\context}(\codhelperiso)\Scomposition \TfakeuncollatorXX{\themod}{\context}{\GcodobjX{1}}\Scomposition\domhelperiso\SinverseP\Scomposition \Gmorph\\
    &=&\ThlfunctorOC{\themod}{\context}(\codhelperiso)\Scomposition \TfakeuncollatorXX{\themod}{\context}{\GcodobjX{1}}\Scomposition \freefunctorCX{\context}{\GmorphX{1}}\Scomposition\codhelperiso\SinverseP\\
    &=&\ThlfunctorOC{\themod}{\context}(\codhelperiso\Scomposition \freefunctorCX{\context}{\GmorphX{1}})\Scomposition\TfakeuncollatorXX{\themod}{\context}{\GdomobjX{1}}\Scomposition \codhelperiso\SinverseP\\
    &=&\ThlfunctorOC{\themod}{\context}(\Gmorph\Scomposition\domhelperiso)\Scomposition\TfakeuncollatorXX{\themod}{\context}{\GdomobjX{1}}\Scomposition \codhelperiso\SinverseP\\
    &=&\ThlfunctorOC{\themod}{\context}(\Gmorph)\Scomposition \TuncollatorXX{\themod}{\context}{\Gdomalias}
 \end{IEEEeqnarray*}
 where the third step is justified by Lem\-ma~\ref{result:main-lemma-uncollator-is-natural-isomorphism}.
  This proves the asserted naturality of   $\TuncollatorX{\themod}{\context}$. 
\end{proof}

\subsubsection{Equivariant structures}
{
    \newcommand{\pretuple}{\Glength}
  \newcommand{\pretupleI}[1]{\pretuple^{#1}}
  \newcommand{\pretupleIX}[2]{\pretuple^{#1}_{#2}}
  \newcommand{\postnumber}{p}
  \newcommand{\prenumber}{m}
  \newcommand{\prenumberI}[1]{\prenumber_{#1}}
  \newcommand{\helptuple}{n}
  \newcommand{\helptupleX}[1]{\helptuple_{#1}}
  \newcommand{\postcounter}{i} \newcommand{\contuple}{\pretupleI{1}\concatenationX\cdots\concatenationX\pretupleI{\postnumber}}
  It remains to show that $\Tuncollator{\context}$ truly does furnish the objects of $\SstrongmonfunctorcatX{\Sintegersnn}{\context}$ with $(\ThlfunctorC{\context},\TmodassocC{\context})$\-/equivariant structures. Doing so requires another property of the family of pseudoshuffles.
  \par 
 Re\-mark~\ref{result:main-lemma-operad-helper-functions-properties} is the special case $\postnumber=2$ of the following lemma describing the behaviour under operadic composition of the counting functions from No\-ta\-tion~\ref{definition:counting-functions}.
 \begin{remark}
   \label{result:helper-functions-operadic-composition}
  For any $\postnumber\in\Sintegersnn$, any $\prenumber\in\Sintegersnn^{\Ssetmonoidalproduct\Gnumber}$, if $\pretupleI{\postcounter}\in\Sintegersnn^{\Ssetmonoidalproduct\prenumberI{\postcounter}}$  and $\helptupleX{\postcounter}=\TsummerOX{\pretupleI{\postcounter}}{\prenumberI{\postcounter}}$ for any $\postcounter\in\SYnumbers{\Gnumber}$, and if $\contuple$ is the flattening of the nested tuple $(\pretupleI{1},\ldots,\pretupleI{\postnumber})$, then 
  \begin{enumerate}
  \item $\TsummerOX{\contuple}{\Gcounter}=\TsummerOX{\helptuple}{\TblockOX{\prenumber}{\Gcounter}-1}+\TplaceOX{\prenumber}{\Gcounter}$ for any $\Gcounter\in\SYnumbers{\TsummerOX{\prenumber}{\postnumber}}$.
  \item $\TblockOX{\contuple}{\Gpos}=\TsummerOX{\pretuple}{\TblockOX{\helptuple}{\Gpos}-1}+\TblockOX{\pretupleI{\TblockOX{\helptuple}{\Gpos}}}{\TplaceOX{\helptuple}{\Gpos}}$ for any $\Gpos\in\SYnumbers{\TsummerOX{\helptuple}{\postnumber}}$.
  \item $\TplaceOX{\contuple}{\Gpos}=\TplaceOX{\pretupleI{\TblockOX{\helptuple}{\Gpos}}}{\TplaceOX{\helptuple}{\Gpos}}$ for any $\Gpos\in\SYnumbers{\TsummerOX{\helptuple}{\postnumber}}$.
  \item $\SpermblockingX{\contuple}{\GpermI{1}\Smonoidalproduct\cdots\Smonoidalproduct\GpermI{\postnumber}}=\SpermblockingX{\pretupleI{1}}{\GpermI{1}}\Smonoidalproduct\cdots\Smonoidalproduct\SpermblockingX{\pretupleI{\postnumber}}{\GpermI{\postnumber}}$ for any tuple $(\GpermI{1},\ldots,\GpermI{\postnumber})$ with $\GpermI{\Gcounter}\in \Ssymgrp{\prenumberI{\Gcounter}}$ for any $\Gcounter\in\SYnumbers{\postnumber}$.
  \end{enumerate}
\end{remark}

  \newcommand{\shuffledtuple}{d}
  \newcommand{\shuffledtupleX}[1]{\shuffledtuple_{#1}}
  \begin{lemma}
    \label{result:varying_moduli-of-pseudo_shuffles}
  For any elements $\firstmod,\secondmod$ of $\Sintegersp$ and any $\Glength\in\Sintegersnn$
  \begin{IEEEeqnarray*}{rCl}
    \IEEEeqnarraymulticol{3}{l}{
      \Ppseudounshuffle{\Glength}{\firstmod\secondmod}
    }\\    \hspace{.5em}&=&\textstyle\SpermblockingX{\TllX{\firstmod\secondmod}{\Glength}{\PunshuffleX{\firstmod}{\secondmod}{\Sargph}}}{\Punshuffle{\firstmod}{\secondmod}}\Scomposition\left(\bigotimes_{\firstlayer=1}^{\firstmod}\Ppseudounshuffle{\TllX{\firstmod}{\Glength}{\firstlayer}}{\secondmod}\right)\Scomposition \Ppseudounshuffle{\Glength}{\firstmod}.
  \end{IEEEeqnarray*}
\end{lemma}
\begin{proof}
  \newcommand{\firstpos}{\GposI{1}}
  \newcommand{\secondpos}{\GposI{2}}
  Let    $\shuffledtupleX{\Glayer}=\TllX{\firstmod\secondmod}{\Glength}{\PunshuffleX{\firstmod}{\secondmod}{\Glayer}}$ for any $\Glayer\in\SYnumbers{\firstmod\secondmod}$. Moreover, let $\Gpos\in\SYnumbers{\Glength}$ and $\Gslice\Seqpd \TsliceOX{\Gpos}{\firstmod\secondmod}$ and $\Glayer\Seqpd\TlayerOX{\Gpos}{\firstmod\secondmod}$. What needs to be proved is that the permutation on the right\-/hand side of the asserted identity maps $\Gpos$ to $\TsummerOX{\TllF{\firstmod\secondmod}{\Glength}}{\Glayer-1}+\Gslice$.
  \par
  \emph{Step~1.} Let $\firstpos\Seqpd \PpseudounshuffleX{\Glength}{\firstmod}{\Gpos}=\TsummerOX{\TllF{\firstmod}{\Glength}}{\TlayerOX{\Gpos}{\firstmod}-1}+\TsliceOX{\Gpos}{\firstmod}$. Equivalently, 
  \begin{IEEEeqnarray*}{rCl}
   \TblockOX{\TllF{\firstmod}{\Glength}}{\firstpos}=\TlayerOX{\Gpos}{\firstmod}=\TlayerOX{\TlayerOX{\Gpos}{\firstmod\secondmod}}{\firstmod}=\TlayerOX{\Glayer}{\firstmod} 
  \end{IEEEeqnarray*}
  and
  \begin{IEEEeqnarray*}{rCl}
   \TsliceOX{\TplaceOX{\TllF{\firstmod}{\Glength}}{\firstpos}}{\secondmod}=\TsliceOX{\TsliceOX{\Gpos}{\firstmod}}{\secondmod}=\TsliceOX{\Gpos}{\firstmod\secondmod}=\Gslice 
  \end{IEEEeqnarray*}
  and
  \begin{IEEEeqnarray*}{rCl}
    \IEEEeqnarraymulticol{3}{l}{    \TlayerOX{\TplaceOX{\TllF{\firstmod}{\Glength}}{\firstpos}}{\secondmod}
    }\\
    \hspace{6em}&=&\TlayerOX{\TsliceOX{\Gpos}{\firstmod}}{\secondmod}=\TsliceOX{\TlayerOX{\Gpos}{\firstmod\secondmod}}{\firstmod}=\TsliceOX{\Glayer}{\firstmod}.
  \end{IEEEeqnarray*}
  where   Re\-mark~\ref{result:main-lemma-quotient-remainder-functions-composition-rules} was used to change variables from $\Gpos$ to $(\Gslice,\Glayer)$.
  \par 
\emph{Step~2.} The results of Step~1 imply in particular 
  \begin{IEEEeqnarray*}{rCl}
    \IEEEeqnarraymulticol{3}{l}{ \PpseudounshuffleX{\TllX{\firstmod}{\Glength}{\TblockOX{\TllF{\firstmod}{\Glength}}{\firstpos}}}{\secondmod}{\TplaceOX{\TllF{\firstmod}{\Glength}}{\firstpos}}
    }\\
    \hspace{1.5em}
    &=&\TsummerOX{\TllF{\secondmod}{\TllX{\firstmod}{\Glength}{\TblockOX{\TllF{\firstmod}{\Glength}}{\firstpos}}}}{\TlayerOX{\TplaceOX{\TllF{\firstmod}{\Glength}}{\firstpos}}{\secondmod}-1}\\
    &&\hspace{16em}{}+\TsliceOX{\TplaceOX{\TllF{\firstmod}{\Glength}}{\firstpos}}{\secondmod}\\
    &=&\TsummerOX{\TllF{\secondmod}{\TllX{\firstmod}{\Glength}{\TlayerOX{\Glayer}{\firstmod}}}}{\TsliceOX{\Glayer}{\firstmod}-1}+\Gslice
  \end{IEEEeqnarray*}
  and thus by Re\-mark~\ref{result:monoidal_product_of_permutations}
  \begin{IEEEeqnarray*}{rCl}
    \IEEEeqnarraymulticol{3}{l}{
      \secondpos\Seqpd\textstyle \left(\bigotimes_{\firstlayer=1}^{\firstmod}\Ppseudounshuffle{\TllX{\firstmod}{\Glength}{\firstlayer}}{\secondmod}\right)(\firstpos)
    }\\    \hspace{1em}&=&\TsummerOX{\TllF{\firstmod}{\Glength}}{\TblockOX{\TllF{\firstmod}{\Glength}}{\firstpos}-1}\\
    &&\hspace{8em}{}+\PpseudounshuffleX{\TllX{\firstmod}{\Glength}{\TblockOX{\TllF{\firstmod}{\Glength}}{\firstpos}}}{\secondmod}{\TplaceOX{\TllF{\firstmod}{\Glength}}{\firstpos}}\\
    &=&\TsummerOX{\TllF{\firstmod}{\Glength}}{\TlayerOX{\Glayer}{\firstmod}-1}+\TsummerOX{\TllF{\secondmod}{\TllX{\firstmod}{\Glength}{\TlayerOX{\Glayer}{\firstmod}}}}{\TsliceOX{\Glayer}{\firstmod}-1}+\Gslice.
  \end{IEEEeqnarray*}
  Re\-mark~\ref{result:main-lemma-layer-lengths-further-properties} and Lem\-ma~\ref{result:main-lemma-layer-lengths-composition-formula} together show that the premise $1\leq \Gpos\leq \Glength$ guarantees $1\leq \Gslice\leq \TllX{\firstmod\secondmod}{\Glength}{\Glayer}=\TllX{\secondmod}{\TllX{\firstmod}{\Glength}{\TlayerOX{\Glayer}{\firstmod}}}{\TsliceOX{\Glayer}{\firstmod}}$. This proves the second inequality in the chain 
  \begin{IEEEeqnarray*}{rCl}
    1&\leq & \TsummerOX{\TllF{\secondmod}{\TllX{\firstmod}{\Glength}{\TlayerOX{\firstmod}{\Glayer}}}}{\TsliceOX{\Glayer}{\firstmod}-1}+\Gslice\\
    &\leq &\TsummerOX{\TllF{\secondmod}{\TllX{\firstmod}{\Glength}{\TlayerOX{\firstmod}{\Glayer}}}}{\TsliceOX{\Glayer}{\firstmod}}\\
    &\leq &\TsummerOX{\TllF{\secondmod}{\TllX{\firstmod}{\Glength}{\TlayerOX{\firstmod}{\Glayer}}}}{\secondmod}\\
    &=&\TllX{\firstmod}{\Glength}{\TlayerOX{\firstmod}{\Glayer}},
  \end{IEEEeqnarray*}
  where the third holds since $\TsliceOX{\Glayer}{\firstmod}\leq \secondmod$ by $\Glayer=\TlayerOX{\Gpos}{\firstmod\secondmod}\in \SYnumbers{\firstmod\secondmod}$ and since $\TsummerO{\TllF{\secondmod}{\TllX{\firstmod}{\Glength}{\TlayerOX{\firstmod}{\Glayer}}}}$ is non\-/decreasing. In conclusion, it has been proved that
  \begin{IEEEeqnarray*}{rCl}
    \TblockOX{\TllF{\firstmod}{\Glength}}{\secondpos}=\TlayerOX{\Glayer}{\firstmod}
  \end{IEEEeqnarray*}
  and that $\TplaceOX{\TllF{\firstmod}{\Glength}}{\secondpos}=\TsummerOX{\TllF{\secondmod}{\TllX{\firstmod}{\Glength}{\TlayerOX{\Glayer}{\firstmod}}}}{\TsliceOX{\Glayer}{\firstmod}-1}+\Gslice$, as well as
  \begin{IEEEeqnarray*}{rCl}
    \TblockOX{\TllF{\secondmod}{\TllX{\firstmod}{\Glength}{\TblockOX{\TllF{\firstmod}{\Glength}}{\secondpos}}}}{\TplaceOX{\TllF{\firstmod}{\Glength}}{\secondpos}}=\TsliceOX{\Glayer}{\firstmod}
  \end{IEEEeqnarray*}
  and
  \begin{IEEEeqnarray*}{rCl}
\TplaceOX{\TllF{\secondmod}{\TllX{\firstmod}{\Glength}{\TblockOX{\TllF{\firstmod}{\Glength}}{\secondpos}}}}{\TplaceOX{\TllF{\firstmod}{\Glength}}{\secondpos}}=\Gslice.
\end{IEEEeqnarray*}
\par
Re\-mark~\ref{result:helper-functions-operadic-composition} can now be applied with the roles of $\postcounter,\postnumber,\prenumberI{\postcounter},\pretupleI{\postcounter}$  there respectively  taken by $\firstlayer,\firstmod,\secondmod,\TllF{\secondmod}{\TllX{\firstmod}{\Glength}{\firstlayer}}$ here. It is then exactly  $\shuffledtuple$ which corresponds to the concatenated tuple $\contuple$ since  $\shuffledtupleX{\Glayer}=\TllX{\firstmod\secondmod}{\Glength}{\PunshuffleX{\firstmod}{\secondmod}{\Glayer}}=\TllX{\secondmod}{\TllX{\firstmod}{\Glength}{\TsliceOX{\Glayer}{\secondmod}}}{\TlayerOX{\Glayer}{\secondmod}}$ by Lem\-ma~\ref{result:main-lemma-layer-lengths-composition-formula}. And, $\helptupleX{\postcounter}=\TsummerOX{\pretupleI{\postcounter}}{\prenumberI{\postcounter}}$ translates to $\TsummerOX{\TllF{\secondmod}{\TllX{\firstmod}{\Glength}{\firstlayer}}}{\secondmod}=\sum_{\secondlayer=1}^{\secondmod}\TllX{\secondmod}{\TllX{\firstmod}{\Glength}{\firstlayer}}{\secondlayer}=\TllX{\firstmod}{\Glayer}{\firstlayer}$ by Lem\-ma~\ref{result:sum_of_magic_numbers}. Hence, the implication of Re\-mark~\ref{result:helper-functions-operadic-composition} (in combination with Re\-mark~\ref{result:main-lemma-operad-helper-functions-constant-lengths}) is that
\begin{IEEEeqnarray*}{rCl}  \TblockOX{\shuffledtuple}{\secondpos}&=&(\TblockOX{\TllF{\firstmod}{\Glength}}{\secondpos}-1)\secondmod\\  &&\hspace{6em}{}+\TblockOX{\TllF{\secondmod}{\TllX{\firstmod}{\Glength}{\TblockOX{\TllF{\firstmod}{\Glength}}{\secondpos}}}}{\TplaceOX{\TllF{\firstmod}{\Glength}}{\secondpos}}\\
  &=&(\TlayerOX{\Glayer}{\firstmod}-1)\secondmod+\TsliceOX{\Glayer}{\firstmod}
\end{IEEEeqnarray*}
and
\begin{IEEEeqnarray*}{rCl}  \TplaceOX{\shuffledtuple}{\secondpos}&=&\TplaceOX{\TllF{\secondmod}{\TllX{\firstmod}{\Glength}{\TblockOX{\TllF{\firstmod}{\Glength}}{\secondpos}}}}{\TplaceOX{\TllF{\firstmod}{\Glength}}{\secondpos}}=\Gslice.
\end{IEEEeqnarray*}
In particular, $\TsliceOX{\TblockOX{\shuffledtuple}{\secondpos}}{\secondmod}= \TlayerOX{\Glayer}{\firstmod}$ and $\TlayerOX{\TblockOX{\shuffledtuple}{\secondpos}}{\secondmod}=\TsliceOX{\Glayer}{\firstmod}$.
  \par
  \emph{Step~3.} Step~2 shows in particular that
  \begin{IEEEeqnarray*}{rCl}
    \PunshuffleX{\firstmod}{\secondmod}{\TblockOX{\shuffledtuple}{\secondpos}}&=&(\TsliceOX{\Glayer}{\firstmod}-1)\firstmod+\TlayerOX{\Glayer}{\firstmod}=\Glayer.
  \end{IEEEeqnarray*}
  Since the definition of $\shuffledtuple$ is expressed equivalently as  $\shuffledtuple\Scomposition (\Punshuffle{\firstmod}{\secondmod})\SinverseP=\TllF{\firstmod\secondmod}{\Glength}$ it follows from  this and from  Step~2  that
  \begin{IEEEeqnarray*}{rCl}
    \textstyle\SpermblockingXX{\shuffledtuple}{\Punshuffle{\firstmod}{\secondmod}}{\secondpos}&=&\TsummerOX{\shuffledtuple\Scomposition (\Punshuffle{\firstmod}{\secondmod})\SinverseP}{\PunshuffleX{\firstmod}{\secondmod}{\TblockOX{\shuffledtuple}{\secondpos}}-1}+\TplaceOX{\shuffledtuple}{\secondpos}\\
    &=&\TsummerOX{\TllF{\firstmod\secondmod}{\Glength}}{\Glayer-1}+\Gslice, 
  \end{IEEEeqnarray*}
  which concludes the proof.
\end{proof}

\begin{lemma}
  \label{result:free_monoids-fixed_points-helper}
  For any $\Sintegersnn$\-/graded monoid object $\Galias$ in $\context$ freely generated in degree $1$ the following are true.
  \begin{enumerate}
  \item\label{result:free_monoids-fixed_points-helper-1} For any elements $\firstmod,\secondmod$ of $\Sintegersp$
    \begin{IEEEeqnarray*}{rCl}
      \TuncollatorXX{\firstmod\secondmod}{\context}{\Galias}&=&\TmodassocCOX{\firstmod}{\secondmod}{\context}{\Galias}\Scomposition\ThlfunctorOC{\firstmod}{\context}(\TuncollatorXX{\secondmod}{\context}{\Galias})\Scomposition\TuncollatorXX{\firstmod}{\context}{\Galias}.
    \end{IEEEeqnarray*}
    \item\label{result:free_monoids-fixed_points-helper-2} $\TuncollatorXX{1}{\context}{\Galias}=\SidentityO{\Galias}$.
  \end{enumerate}
\end{lemma}
\begin{proof}
  \begin{enumerate}[wide]
  \item The claim is that the diagram
    \begin{IEEEeqnarray*}{rCl}
      \begin{tikzpicture}
         \def\dx{1cm}
         \def\dy{1cm}
         \node (1-1) at ({.*\dx},{2.*\dx}) {$\Galias$};
         \node (1-2) at ({5.*\dx},{2.*\dx}) {$\ThlfunctorOC{\firstmod}{\context}(\Galias)$};
         \node (2-1) at ({.*\dx},{.*\dx}) {$\ThlfunctorOC{\firstmod\secondmod}{\context}(\Galias)$};
         \node (2-2) at ({5.*\dx},{.*\dx}) {$\ThlfunctorOC{\firstmod}{\context}(\ThlfunctorOC{\secondmod}{\context}(\Galias))$};
         \draw[commutative diagrams/to head] (1-1) to node [above] {$\TuncollatorXX{\firstmod}{\context}{\Galias}$} (1-2);
         \draw[commutative diagrams/to head] (1-2) to node [right] {$\ThlfunctorOC{\firstmod}{\context}(\TuncollatorXX{\secondmod}{\context}{\Galias})$} (2-2);
         \draw[commutative diagrams/to head] (1-1) to node [left] {$\TuncollatorXX{\firstmod\secondmod}{\context}{\Galias}$} (2-1);
         \draw[commutative diagrams/to head] (2-2) to node [below] {$\TmodassocCOX{\firstmod}{\secondmod}{\context}{\Galias}$} (2-1);
      \end{tikzpicture}
    \end{IEEEeqnarray*}
    of morphisms of $\Sintegersnn$\-/graded monoid objects in $\context$ is commutative. If $(\Gobj,\Gmult)\Seqpd \Galias$, then for any $\Glength\in\Sintegersnn$, by definition, 
    \begin{IEEEeqnarray*}{rCl}
      \IEEEeqnarraymulticol{3}{l}{
        \left(\ThlfunctorOC{\firstmod}{\context}(\TuncollatorXX{\secondmod}{\context}{\Galias})\right)_{\Glength}
      }\\
      \hspace{2em}&=&\textstyle\bigotimes_{\firstlayer=1}^{\firstmod}\TuncollatorXXX{\secondmod}{\context}{\Galias}{\TllX{\firstmod}{\Glength}{\firstlayer}}\\
      &=&\bigotimes_{\firstlayer=1}^{\firstmod}\textstyle\left(\left(\bigotimes_{\secondlayer=1}^{\secondmod}\GmultXZ{\TllX{\secondmod}{\TllX{\firstmod}{\Glength}{\firstlayer}}{\secondlayer}}{1,\ldots,1}\right)\vphantom{\left(\GmultXZ{\TllX{\firstmod}{\Glength}{\firstlayer}}{1,\ldots,1}\right)\SinverseP}\right. \IEEEyesnumber\label{eq:free_monoids-fixed_points-helper-1} \\[-.5em]
        &&\hspace{6em}\left.{}\Scomposition \SbraidingM{\GobjX{1},\ldots,\GobjX{1}}{\Ppseudounshuffle{\TllX{\firstmod}{\Glength}{\firstlayer}}{\secondmod}}\Scomposition \left(\GmultXZ{\TllX{\firstmod}{\Glength}{\firstlayer}}{1,\ldots,1}\right)\SinverseP\right).
      \end{IEEEeqnarray*}
If $\shuffledtupleX{\Glayer}\Seqpd \TllX{\firstmod\secondmod}{\Glength}{\PunshuffleX{\firstmod}{\secondmod}{\Glayer}}$, then  $\shuffledtupleX{\Glayer}=\TllX{\secondmod}{\TllX{\firstmod}{\Glength}{\TsliceOX{\Glayer}{\secondmod}}}{\TlayerOX{\Glayer}{\secondmod}}$ by Lem\-ma~\ref{result:main-lemma-layer-lengths-composition-formula} for any $\Glayer\in \SYnumbers{\firstmod\secondmod}$. Hence, in particular, 
        \begin{IEEEeqnarray*}{rCl}    \textstyle\bigotimes_{\firstlayer=1}^{\firstmod}\left(\bigotimes_{\secondlayer=1}^{\secondmod}\GmultXZ{\TllX{\secondmod}{\TllX{\firstmod}{\Glength}{\firstlayer}}{\secondlayer}}{1,\ldots,1}\right)
          &=&\textstyle\bigotimes_{\Glayer=1}^{\firstmod\secondmod}\GmultXZ{\shuffledtupleX{\Glayer}}{1,\ldots,1}.\IEEEyesnumber\label{eq:free_monoids-fixed_points-helper-2}
        \end{IEEEeqnarray*}
        Moreover, according to Re\-mark~\hyperref[result:main-lemma-symmetry-properties-monoidality]{\ref*{result:main-lemma-symmetry-properties}~\ref*{result:main-lemma-symmetry-properties-monoidality}},
        \begin{IEEEeqnarray*}{rCl}
          \IEEEeqnarraymulticol{3}{l}{ \textstyle\bigotimes_{\firstlayer=1}^{\firstmod}\left(\bigotimes_{\secondlayer=1}^{\secondmod}\SbraidingM{\GobjX{1},\ldots,\GobjX{1}}{\Ppseudounshuffle{\TllX{\firstmod}{\Glength}{\firstlayer}}{\secondmod}}\right)
          }\\
\hspace{10em}          &=&\textstyle\SbraidingM{\GobjX{1},\ldots,\GobjX{1}}{\bigotimes_{\firstlayer=1}^{\firstmod}\Ppseudounshuffle{\TllX{\firstmod}{\Glength}{\firstlayer}}{\secondmod}},\IEEEyesnumber\label{eq:free_monoids-fixed_points-helper-3}
\end{IEEEeqnarray*}
where there are $\TllX{\firstmod}{\Glength}{\firstlayer}$ many entries $\GobjX{1}$ on the left\-/hand side and $\Glength$ many on the right\-/hand side.
\par
Since moreover,  $\TmodassocCOXD{\firstmod}{\secondmod}{\context}{\Galias}{\Glength}=\SbraidingM{\GobjX{\shuffledtupleX{1}},\ldots,\GobjX{\shuffledtupleX{\firstmod\secondmod}}}{\Punshuffle{\firstmod}{\secondmod}}$ and
\begin{IEEEeqnarray*}{rCl}  \textstyle\TuncollatorXXX{\firstmod}{\context}{\Galias}{\Glength}&=&\textstyle\left(\bigotimes_{\firstlayer=1}^{\firstmod}\GmultXZ{\TllX{\firstmod}{\Glength}{\firstlayer}}{1,\ldots,1}\right)\Scomposition \SbraidingM{\GobjX{1},\ldots,\GobjX{1}}{\Ppseudounshuffle{\Glength}{\firstmod}}\Scomposition \left(\GmultXZ{\Glength}{1,\ldots,1}\right)\SinverseP
\end{IEEEeqnarray*}
inserting \eqref{eq:free_monoids-fixed_points-helper-2} and \eqref{eq:free_monoids-fixed_points-helper-3} in \eqref{eq:free_monoids-fixed_points-helper-1} shows that the $\Glength$\-/component of the right\-/hand side of the claimed identity is given by 
\begin{IEEEeqnarray*}{rCl}
  \IEEEeqnarraymulticol{3}{l}{
    \left(    \TmodassocCOX{\firstmod}{\secondmod}{\context}{\Galias}\Scomposition\ThlfunctorOC{\firstmod}{\context}(\TuncollatorXX{\secondmod}{\context}{\Galias})\Scomposition\TuncollatorXX{\firstmod}{\context}{\Galias}
      \right)_{\Glength}
  }\\
  \hspace{1em}&=& \textstyle\SbraidingM{\GobjX{\shuffledtupleX{1}},\ldots,\GobjX{\shuffledtupleX{\firstmod\secondmod}}}{\Punshuffle{\firstmod}{\secondmod}}\Scomposition\left(\bigotimes_{\Glayer=1}^{\firstmod\secondmod}\GmultXZ{\shuffledtupleX{\Glayer}}{1,\ldots,1}\right)\IEEEyesnumber\label{eq:free_monoids-fixed_points-helper-4}\\
  &&\textstyle{}\Scomposition\SbraidingM{\GobjX{1},\ldots,\GobjX{1}}{\bigotimes_{\firstlayer=1}^{\firstmod}\Ppseudounshuffle{\TllX{\firstmod}{\Glength}{\firstlayer}}{\secondmod}}\Scomposition \SbraidingM{\GobjX{1},\ldots,\GobjX{1}}{\Ppseudounshuffle{\Glength}{\firstmod}}\Scomposition \left(\GmultXZ{\Glength}{1,\ldots,1}\right)\SinverseP,
\end{IEEEeqnarray*}
where an instance each of $\bigotimes_{\firstlayer=1}^{\firstmod}\GmultXZ{\TllX{\firstmod}{\Glength}{\firstlayer}}{1,\ldots,1}$ and its inverse have canceled each other.
\par
Since $\shuffledtuple\Scomposition (\Punshuffle{\firstmod}{\secondmod})\SinverseP=\TllF{\firstmod\secondmod}{\Glength}$, 
applying Re\-mark~\hyperref[result:main-lemma-symmetry-properties-naturality]{\ref*{result:main-lemma-symmetry-properties}~\ref*{result:main-lemma-symmetry-properties-naturality}} moreover yields
\begin{IEEEeqnarray*}{rCl}
  \IEEEeqnarraymulticol{3}{l}{    \textstyle\SbraidingM{\GobjX{\shuffledtupleX{1}},\ldots,\GobjX{\shuffledtupleX{\firstmod\secondmod}}}{\Punshuffle{\firstmod}{\secondmod}}\Scomposition\left(\bigotimes_{\Glayer=1}^{\firstmod\secondmod}\GmultXZ{\shuffledtupleX{\Glayer}}{1,\ldots,1}\right)
  }\\
\hspace{2em}&=&\textstyle  \left(\bigotimes_{\Glayer=1}^{\firstmod\secondmod}\GmultXZ{\TllX{\firstmod\secondmod}{\Glength}{\Glayer}}{1,\ldots,1}\right)\Scomposition\SbraidingM{(\GobjX{1})^{\Smonoidalproduct\shuffledtupleX{1}},\ldots,(\GobjX{1})^{\Smonoidalproduct\shuffledtupleX{\firstmod\secondmod}}}{\Punshuffle{\firstmod}{\secondmod}}.\IEEEeqnarraynumspace\IEEEyesnumber\label{eq:free_monoids-fixed_points-helper-5}
\end{IEEEeqnarray*}
The right\-/hand side of this equality can be further rewritten using the fact that
\begin{IEEEeqnarray*}{rCl}
  \SbraidingM{(\GobjX{1})^{\Smonoidalproduct\shuffledtupleX{1}},\ldots,(\GobjX{1})^{\Smonoidalproduct\shuffledtupleX{\firstlayer\secondlayer}}}{\Punshuffle{\firstmod}{\secondmod}}&=&\SbraidingM{\GobjX{1},\ldots,\GobjX{1}}{\SpermblockingX{\shuffledtuple}{\Punshuffle{\firstmod}{\secondmod}}}
\end{IEEEeqnarray*}
by Re\-mark~\hyperref[result:main-lemma-symmetry-properties-operadicity]{\ref*{result:main-lemma-symmetry-properties}~\ref*{result:main-lemma-symmetry-properties-operadicity}}. Hence, by inserting \eqref{eq:free_monoids-fixed_points-helper-5} and using  Re\-mark~\hyperref[result:main-lemma-symmetry-properties-functoriality]{\ref*{result:main-lemma-symmetry-properties}~\ref*{result:main-lemma-symmetry-properties-functoriality}} one deduces
\begin{IEEEeqnarray*}{rCl}
  \IEEEeqnarraymulticol{3}{l}{
    \left(    \TmodassocCOX{\firstmod}{\secondmod}{\context}{\Galias}\Scomposition\ThlfunctorOC{\firstmod}{\context}(\TuncollatorXX{\secondmod}{\context}{\Galias})\Scomposition\TuncollatorXX{\firstmod}{\context}{\Galias}
      \right)_\Glength
  }\\
  \hspace{3em}&=&\textstyle \left(\bigotimes_{\Glayer=1}^{\firstmod\secondmod}\GmultXZ{\TllX{\firstmod\secondmod}{\Glength}{\Glayer}}{1,\ldots,1}\right)\Scomposition \SbraidingM{\GobjX{1},\ldots,\GobjX{1}}{\Gperm}\Scomposition \left(\GmultXZ{\Glength}{1,\ldots,1}\right)\SinverseP,\IEEEeqnarraynumspace\IEEEyesnumber\label{eq:free_monoids-fixed_points-helper-6}
\end{IEEEeqnarray*}
where $\Gperm\Seqpd\SpermblockingX{\shuffledtuple}{\Punshuffle{\firstmod}{\secondmod}}\Scomposition \left(\bigotimes_{\firstlayer=1}^{\firstmod}\Ppseudounshuffle{\TllX{\firstmod}{\Glength}{\firstlayer}}{\secondmod}\right)\Scomposition\Ppseudounshuffle{\Glength}{\firstmod}$. And, since $\Gperm=\Ppseudounshuffle{\Glength}{\firstmod\secondmod}$ by Lem\-ma~\ref{result:varying_moduli-of-pseudo_shuffles}, the right\-/hand side of \eqref{eq:free_monoids-fixed_points-helper-6} is exactly $\TuncollatorXXX{\firstmod\secondmod}{\context}{\Galias}{\Glength}$. This proves \ref{result:free_monoids-fixed_points-helper-1}.
      \item Clear by definition. \qedhere
  \end{enumerate}
\end{proof}
}

\begin{lemma}
  \label{result:free_monoids-fixed_points}
  For any $\Sintegersnn$\-/graded monoid object $\Galias$ in $\context$ freely generated in degree $1$ the family $(\TuncollatorXX{\themod}{\context}{\Galias})_{\themod\in\Sintegersp}$ bestows on $\Galias$ the structure of an oplax equivariant object of the action $(\ThlfunctorC{\context},\TmodassocC{\context})$ of $\Sintegersp$, a strong one, in fact.
\end{lemma}
\begin{proof}
This is just a reformulation of Lem\-ma~\ref{result:free_monoids-fixed_points-helper}.
\end{proof}
\begin{theorem}
  \label{result:free_monoids-subcategory_of-fixed_points}
  The rule $\Galias\mapsto (\Galias,(\TuncollatorXX{\themod}{\context}{\Galias})_{\themod\in\Sintegersp})$ for  $\Sintegersnn$\-/graded monoid objects $\Galias$ in $\context$ freely generated in degree $1$ defines an injective\-/on\-/objects full and faithful functor from $\SstrongmonfunctorcatX{\Sintegersnn}{\context}$ to the category of equivariant objects of the action $(\ThlfunctorC{\context},\TmodassocC{\context})$ of $\Sintegersp$ on $\SmonfunctorcatX{\Sintegersnn}{\context}$.
\end{theorem}
\begin{proof}
  In view of Lem\-ma~\ref{result:free_monoids-fixed_points} all that is still required to show is that morphisms of  $\SstrongmonfunctorcatX{\Sintegersnn}{\context}$ are automatically morphisms in the category of oplax equivariant objects of $(\ThlfunctorC{\context},\TmodassocC{\context})$. Let $\Gdomalias=(\Gdomobj,\Gdommult)$ and $\Gcodalias=(\Gcodobj,\Gcodmult)$ be any $\Sintegersnn$\-/graded monoid objects $\Galias$ in $\context$ freely generated in degree $1$ and let $\Gmorph$ be any morphism $\Sfromto{\Gdomalias}{\Gcodalias}$ of $\Sintegersnn$\-/graded monoid objects in $\context$. It must be proved that for any $\themod\in\Sintegersp$ the diagram
  \begin{IEEEeqnarray*}{rCl}
    \begin{tikzpicture}
      \def\dx{1cm}
      \def\dy{1cm}
      \node (1-1) at ({.*\dx},{1.5*\dy}) {$\Gdomalias$};
      \node (1-2) at ({4.*\dx},{1.5*\dy}) {$\Gcodalias$};
      \node (2-1) at ({.*\dx},{0.*\dy}) {$\ThlfunctorOC{\themod}{\context}(\Gdomalias)$};
      \node (2-2) at ({4.*\dx},{0.*\dy}) {$\ThlfunctorOC{\themod}{\context}(\Gcodalias)$};
      \draw[commutative diagrams/to head] (1-1) to node [above] {$\Gmorph$} (1-2);
      \draw[commutative diagrams/to head] (2-1) to node [below] {$\ThlfunctorOC{\themod}{\context}(\Gmorph)$} (2-2);
      \draw[commutative diagrams/to head] (1-1) to node [left] {$\TuncollatorXX{\themod}{\context}{\Gdomalias}$} (2-1);
      \draw[commutative diagrams/to head] (1-2) to node [right] {$\TuncollatorXX{\themod}{\context}{\Gcodalias}$} (2-2);
    \end{tikzpicture}
  \end{IEEEeqnarray*}
  commutes. For any $\Glength\in \Sintegersnn$ it follows from Re\-mark~\hyperref[result:iterated_multiplication-properties-3]{\ref*{result:iterated_multiplication-properties}~\ref*{result:iterated_multiplication-properties-3}} that
  \begin{IEEEeqnarray*}{rCl}
\textstyle\bigotimes_{\Glayer=1}^{\themod}\left(\GmorphX{\TllX{\themod}{\Glength}{\Glayer}}\Scomposition\GdommultXZ{\TllX{\themod}{\Glength}{\Glayer}}{1,\ldots,1}\right)
   &=&\textstyle\bigotimes_{\Glayer=1}^{\themod}\left(\GcodmultXZ{\TllX{\themod}{\Glength}{\Glayer}}{1,\ldots,1}\Scomposition(\GmorphX{1})^{\Smonoidalproduct\TllX{\themod}{\Glength}{\Glayer}}\right)\\
   &=&\textstyle\left(\bigotimes_{\Glayer=1}^{\themod}\GcodmultXZ{\TllX{\themod}{\Glength}{\Glayer}}{1,\ldots,1}\right)\Scomposition\left((\GmorphX{1})^{\Smonoidalproduct\Glength}\right).
 \end{IEEEeqnarray*}
 Moreover, Re\-mark~\hyperref[result:main-lemma-symmetry-properties-naturality]{\ref*{result:main-lemma-symmetry-properties}~\ref*{result:main-lemma-symmetry-properties-naturality}} shows 
 \begin{IEEEeqnarray*}{rCl}
   \left((\GmorphX{1})^{\Smonoidalproduct\Glength}\right)\Scomposition \SbraidingM{\GdomobjX{1},\ldots,\GdomobjX{1}}{\Ppseudounshuffle{\Glength}{\themod}}=\SbraidingM{\GcodobjX{1},\ldots,\GcodobjX{1}}{\Ppseudounshuffle{\Glength}{\themod}}\Scomposition \left((\GmorphX{1})^{\Smonoidalproduct\Glength}\right).
 \end{IEEEeqnarray*}
 And, by a second application of Re\-mark~\hyperref[result:iterated_multiplication-properties-3]{\ref*{result:iterated_multiplication-properties}~\ref*{result:iterated_multiplication-properties-3}}, furthermore,
 \begin{IEEEeqnarray*}{rCl}
   \left((\GmorphX{1})^{\Smonoidalproduct\Glength}\right)\Scomposition\left(\GdommultXZ{\Glength}{1,\ldots,1}\right)\SinverseP=\left(\GcodmultXZ{\Glength}{1,\ldots,1}\right)\SinverseP\Scomposition\left((\GmorphX{1})^{\Smonoidalproduct\Glength}\right).
 \end{IEEEeqnarray*}
In consequence,
\begin{IEEEeqnarray*}{rCl}
  \IEEEeqnarraymulticol{3}{l}{
    (\ThlfunctorOC{\themod}{\context}(\Gmorph)\Scomposition \TuncollatorXX{\themod}{\context}{\Gdomalias})_{\Glength}
  }\\
  \hspace{.5em}&=&\textstyle\left(\bigotimes_{\Glayer=1}^{\themod}\left(\GmorphX{\TllX{\themod}{\Glength}{\Glayer}}   \Scomposition \GdommultXZ{\TllX{\themod}{\Glength}{\Glayer}}{1,\ldots,1}\right)\right)\Scomposition \SbraidingM{\GdomobjX{1},\ldots,\GdomobjX{1}}{\Ppseudounshuffle{\Glength}{\themod}}\Scomposition \left(\GdommultXZ{\Glength}{1,\ldots,1}\right)\SinverseP\\
  &=&\textstyle\left(\bigotimes_{\Glayer=1}^{\themod}\GcodmultXZ{\TllX{\themod}{\Glength}{\Glayer}}{1,\ldots,1}\right)\Scomposition\SbraidingM{\GcodobjX{1},\ldots,\GcodobjX{1}}{\Ppseudounshuffle{\Glength}{\themod}}\Scomposition  \left(\GcodmultXZ{\Glength}{1,\ldots,1}\right)\SinverseP\Scomposition\left((\GmorphX{1})^{\Smonoidalproduct\Glength}\right)\\
  &=&( \TuncollatorXX{\themod}{\context}{\Gcodalias}\Scomposition\Gmorph)_{\Glength}.
 \end{IEEEeqnarray*}
 Hence, the claim is true.
\end{proof}
}

  \subsection{Effect on commutative graded monoid objects}
  \label{division:effect_on_commutative_graded_monoid_objects}
  {

    Liberation seeks to construct preimages of commutative monoid objects under abelianization. The construction $\Thlfunctor$, being merely a simp\-li\-fied and re\-stric\-ted ver\-sion of a li\-be\-ra\-tion operator, is itself not one. However, a shadow of the liberating effect survives:
    The present section shows how to turn $\SsymmonfunctorcatX{\Sintegersnn}{\context}$ into a subcategory of the lax equivariant objects of $(\ThlfunctorC{\context},\TmodassocC{\context})$.
\par
\begin{definition}
For any $\themod\in\Sintegersp$ and any commutative $\Sintegersnn$\-/graded monoid object   $\Galias=(\Gobj,\Gmult)$ in $\context$, if  $\newobj$ is the underlying $\Sintegersnn$\-/graded $\context$\-/object of $\ThlfunctorOC{\themod}{\context}(\Galias)$, let $\TenlargerOCX{\themod}{\context}{\Galias}$ be the morphism $\Sfromto{\newobj}{\Gobj}$ of $\Sintegersnn$\-/graded  $\context$\-/objects with for any $\Glength\in\Sintegersnn$
  \begin{IEEEeqnarray*}{rCl}
    \TenlargerOCXD{\themod}{\context}{\Galias}{\Glength}\Seqpd \GmultXZ{\themod}{\TllX{\themod}{\Glength}{1},\ldots,\TllX{\themod}{\Glength}{\themod}}.
  \end{IEEEeqnarray*}
\end{definition}
 
\begin{lemma}
  \label{result:classical_enlarger-welldefined}
  $\TenlargerOCX{\themod}{\context}{\Galias}$ is a morphism $\Sfromto{\ThlfunctorOC{\themod}{\context}(\Galias)}{\Galias}$ of $\Sintegersnn$\-/graded monoid objects in $\context$ for any $\Sintegersnn$\-/graded monoid object $\Galias$ in $\context$ and any $\themod\in\Sintegersp$.
\end{lemma}
\begin{proof}
  \newcommand{\leftlength}{\GlengthI{1}}
  \newcommand{\rightlength}{\GlengthI{2}}
  \newcommand{\helpernumberI}[1]{j_{#1}}
  \newcommand{\helperprenumberI}[1]{i_{#1}}    
  Let $(\Gobj,\Gmult)\Seqpd \Galias$ and $(\newobj,\newmult)\Seqpd \ThlfunctorOC{\themod}{\context}(\Galias)$  and let $\GunitX{0}$ and $\newunitX{0}$ be the $0$\-/components of the units of $(\Gobj,\Gmult)$ and $(\newobj,\newmult)$, respectively.
  \par 
  \emph{Multiplicativity.} First, it needs to be proved that for any elements $\leftlength,\rightlength$ of $\Sintegersnn$
  \begin{IEEEeqnarray*}{rCl}
    \GmultXX{\leftlength}{\rightlength}\Scomposition (\TenlargerOCXD{\themod}{\context}{\Galias}{\leftlength}\Smonoidalproduct\TenlargerOCXD{\themod}{\context}{\Galias}{\rightlength})=\TenlargerOCXD{\themod}{\context}{\Galias}{\leftlength+\rightlength}\Scomposition \newmultXX{\leftlength}{\rightlength}.\IEEEyesnumber\label{eq:classical_enlarger-welldefined-1}
  \end{IEEEeqnarray*}
  \par 
On the one hand, since $\sum_{\Gcounter=1}^{\themod}\TllX{\themod}{\leftlength}{\Glayer}=\leftlength$ and $\sum_{\Gcounter=1}^{\themod}\TllX{\themod}{\rightlength}{\Glayer}=\rightlength$ by Lem\-ma~\ref{result:sum_of_magic_numbers}, applying Re\-mark~\hyperref[result:iterated_multiplication-properties-1]{\ref*{result:iterated_multiplication-properties}~\ref*{result:iterated_multiplication-properties-1}} yields
  \begin{IEEEeqnarray*}{rCl}
    \GmultXX{\leftlength}{\rightlength}\Scomposition (\TenlargerOCXD{\themod}{\context}{\Galias}{\leftlength}\Smonoidalproduct\TenlargerOCXD{\themod}{\context}{\Galias}{\rightlength})&=&\GmultXX{\leftlength}{\rightlength}\Scomposition(\GmultXZ{\themod}{\TllF{\themod}{\leftlength}}\Smonoidalproduct\GmultXZ{\themod}{\TllF{\themod}{\rightlength}})\\
    &=& \GmultXZ{2\themod}{\helperprenumberI{1},\ldots,\helperprenumberI{2\themod}},\IEEEyesnumber\label{eq:classical_enlarger-welldefined-2}
  \end{IEEEeqnarray*}
  where for any $\Gpos\in\SYnumbers{2\themod}$ the number $\helperprenumberI{\Gpos}$ is $\TllX{\themod}{\leftlength}{\TlayerX{\Gpos}}$ if $\TsliceX{\Gpos}=1$ and $\TllX{\themod}{\rightlength}{\TlayerX{\Gpos}}$ if $\TsliceX{\Gpos}=2$.
  \par
  Similarly, the combination of Lem\-ma~\ref{result:layer-length-addition-formula} and Re\-mark~\hyperref[result:iterated_multiplication-properties-1]{\ref*{result:iterated_multiplication-properties}~\ref*{result:iterated_multiplication-properties-1}} shows that
  \begin{IEEEeqnarray*}{rCl}
\textstyle    \GmultXZ{\themod}{\TllF{\themod}{\leftlength+\rightlength}}\Scomposition\left( \bigotimes_{\Glayer=1}^{\themod} \GmultXX{\TllX{\themod}{\leftlength}{\Glayer}}{\TllX{\themod}{\rightlength}{\TlayerX{\Glayer-\leftlength}}}\right)&=&\GmultXZ{2\themod}{\helpernumberI{1},\ldots\helpernumberI{2\themod}},
\end{IEEEeqnarray*}
where for any $\Gpos\in\SYnumbers{2\themod}$ the number $\helpernumberI{\Gpos}\in\Sintegersnn$ is $\TllX{\themod}{\leftlength}{\TsliceOX{\Gpos}{2}}$ if $\TlayerOX{\Gpos}{2}=1$ and $\TllX{\themod}{\rightlength}{\TlayerX{\TsliceOX{\Gpos}{2}-\leftlength}}$ if $\TlayerOX{\Gpos}{2}=1$. According to the definition of $\newmult$ it follows that
\begin{IEEEeqnarray*}{rCl}
  \TenlargerOCXD{\themod}{\context}{\Galias}{\leftlength+\rightlength}\Scomposition \newmultXX{\leftlength}{\rightlength}&=&\GmultXZ{2\themod}{\helpernumberI{1},\ldots,\helpernumberI{2\themod}}\Scomposition \SbraidingM{\GobjX{\helperprenumberI{1}},\ldots,\GobjX{\helperprenumberI{2\themod}}}{\Twrperm{\themod}{\leftlength}}\\
  &=&\GmultXZ{2\themod}{\helperprenumberI{1},\ldots,\helperprenumberI{2\themod}},\IEEEyesnumber\label{eq:classical_enlarger-welldefined-3}
\end{IEEEeqnarray*}
where the last equality holds by Re\-mark~\hyperref[result:iterated_multiplication-properties-2]{\ref*{result:iterated_multiplication-properties}~\ref*{result:iterated_multiplication-properties-2}}  since
   $\helpernumberI{\Gpos}=\helperprenumberI{(\Twrperm{\themod}{\leftlength})\SinverseP(\Gpos)}$ for any $\Gpos\in\SYnumbers{2\themod}$. Comparing \eqref{eq:classical_enlarger-welldefined-2} and \eqref{eq:classical_enlarger-welldefined-3} proves \eqref{eq:classical_enlarger-welldefined-1}.
  \par 
  \emph{Unitality.} Since $\newunitX{0}=(\GunitX{0})^{\Smonoidalproduct\themod}=(\GmultXZ{0}{})^{\Smonoidalproduct \themod}$ by Lem\-ma~\hyperref[result:monoid_version-welldefinedness-object_level]{\ref{result:monoid_version-welldefinedness}~\ref{result:monoid_version-welldefinedness-object_level}} and $\TenlargerOCXD{\themod}{\context}{\Galias}{0}=\GmultXZ{\themod}{\TllF{\themod}{0}}=\GmultXZ{\themod}{0,\ldots,0}$ by Lem\-ma~\ref{result:magic_numbers-zero}, moreover, $\TenlargerOCXD{\themod}{\context}{\Galias}{0}\Scomposition\newunitX{0}=\GmultXZ{\themod}{0,\ldots,0}\Scomposition(\GmultXZ{0}{})^{\Smonoidalproduct \themod}=\GmultXZ{0}{}=\GunitX{0}$ by Re\-mark~\hyperref[result:iterated_multiplication-properties-1]{\ref*{result:iterated_multiplication-properties}~\ref*{result:iterated_multiplication-properties-1}}.
\end{proof}

\begin{proposition}
For any $\themod\in\Sintegersp$ the family  $\TenlargerOC{\themod}{\context}$ is a natural transformation from the restriction of $\ThlfunctorOC{\themod}{\context}$ to $\SsymmonfunctorcatX{\Sintegersnn}{\context}$ to the inclusion of $\SsymmonfunctorcatX{\Sintegersnn}{\context}$ in $\SmonfunctorcatX{\Sintegersnn}{\context}$.
\end{proposition}
\begin{proof}
  For any morphism $\Sxfromto{\Gmorph}{\Gdomalias}{\Gcodalias}$ between two commutative $\Sintegersnn$\-/graded monoid objects $\Gdomalias=(\Gdomobj,\Gdommult)$ and $\Gcodalias=(\Gcodobj,\Gcodmult)$ in $\context$ and any $\Glength\in\Sintegersnn$, if $\newmorph\Seqpd \ThlfunctorOC{\themod}{\context}(\Gmorph)$, then 
  \begin{IEEEeqnarray*}{rCl}
    \TenlargerOCXD{\themod}{\context}{\Gcodalias}{\Glength}\Scomposition \newmorphX{\Glength}&=&\textstyle\GcodmultXZ{\themod}{\TllX{\themod}{\Glength}{1},\ldots,\TllX{\themod}{\Glength}{\themod}}\Scomposition \left(\bigotimes_{\Glayer=1}^{\themod}\GmorphX{\TllX{\themod}{\Glength}{\Glayer}}\right)\\
    &=&\GmorphX{\sum_{\Glayer=1}^{\themod}\TllX{\themod}{\Glength}{\Glayer}}\Scomposition \GdommultXZ{\themod}{\TllX{\themod}{\Glength}{1},\ldots,\TllX{\themod}{\Glength}{\themod}}\\
    &=&\GmorphX{\Glength}\Scomposition \TenlargerOCXD{\themod}{\context}{\Gdomalias}{\Glength}.
  \end{IEEEeqnarray*}
  by Re\-mark~\hyperref[result:iterated_multiplication-properties-2]{\ref*{result:iterated_multiplication-properties}~\ref*{result:iterated_multiplication-properties-2}}.
  Thus, $\TenlargerOCX{\themod}{\context}{\Gcodalias}\Scomposition \ThlfunctorOC{\themod}{\context}(\Gmorph)=\Gmorph\Scomposition \TenlargerOCX{\themod}{\context}{\Gdomalias}$, which proves the claim. 
\end{proof}

\begin{lemma}
  \label{result:commutative_monoids-lax_fixed_points_helper}
  For any commutative $\Sintegersnn$\-/graded monoid object $\Galias$ in $\context$ the following are true.
  \begin{enumerate}
  \item For any elements $\firstmod,\secondmod$ of $\Sintegersp$
    \begin{IEEEeqnarray*}{rCl}
      \TenlargerOCX{\firstmod\secondmod}{\context}{\Galias}\Scomposition \TmodassocCOX{\firstmod}{\secondmod}{\context}{\Galias}&=&\TenlargerOCX{\firstmod}{\context}{\Galias}\Scomposition \ThlfunctorOC{\firstmod}{\context}(\TenlargerOCX{\secondmod}{\context}{\Galias})
    \end{IEEEeqnarray*}
  \item $\TenlargerOCX{1}{\context}{\Galias}=\SidentityO{\Galias}$.
  \end{enumerate}
\end{lemma}
\begin{proof} Let $(\Gobj,\Gmult)\Seqpd \Galias$, and let $\Glength\in\Sintegersnn$ be arbitrary.
  \begin{enumerate}[wide]
  \item
    \newcommand{\shuffledtuple}{d}
    \newcommand{\shuffledtupleX}[1]{\shuffledtuple_{#1}}
For any $\Glayer\in \SYnumbers{\firstmod\secondmod}$ let  $\shuffledtupleX{\Glayer}\Seqpd\TllX{\secondmod}{\TllX{\firstmod}{\Glength}{\TsliceOX{\Glayer}{\secondmod}}}{\TlayerOX{\Glayer}{\firstmod}}$, which is to say   $\shuffledtupleX{\Glayer}=\TllX{\firstmod\secondmod}{\Glength}{\PunshuffleX{\firstmod}{\secondmod}{\Glayer}}$ by Lem\-ma~\ref{result:main-lemma-layer-lengths-composition-formula}. Then, both
    \begin{IEEEeqnarray*}{rCl}
      \IEEEeqnarraymulticol{3}{l}{
        \left(\TenlargerOCX{\firstmod}{\context}{\Galias}\Scomposition \ThlfunctorOC{\firstmod}{\context}(\TenlargerOCX{\secondmod}{\context}{\Galias})\right)_{\Glength}
      }\\
      \hspace{.5em}&=&\textstyle\GmultXZ{\firstmod}{\TllX{\firstmod}{\Glength}{1},\ldots,\TllX{\firstmod}{\Glength}{\firstmod}}\Scomposition \left(\bigotimes_{\firstlayer=1}^{\firstmod}\GmultXZ{\secondmod}{\TllX{\secondmod}{\TllX{\firstmod}{\Glength}{\firstlayer}}{1},\ldots,\TllX{\secondmod}{\TllX{\firstmod}{\Glength}{\firstlayer}}{\secondmod}}\right)
    \end{IEEEeqnarray*}
    and
    \begin{IEEEeqnarray*}{rCl}
      \IEEEeqnarraymulticol{3}{l}{
        \left(\TenlargerOCX{\firstmod\secondmod}{\context}{\Galias}\Scomposition \TmodassocCOX{\firstmod}{\secondmod}{\context}{\Galias}\right)_{\Glength}
      }\\
      \hspace{5em}&=&\GmultXZ{\firstmod\secondmod}{\TllX{\firstmod\secondmod}{\Glength}{1},\ldots,\TllX{\firstmod\secondmod}{\Glength}{\firstmod\secondmod}}\Scomposition \SbraidingM{\GobjX{\shuffledtupleX{1}},\ldots,\GobjX{\shuffledtupleX{\firstmod\secondmod}}}{\Punshuffle{\firstmod}{\secondmod}}
    \end{IEEEeqnarray*}
are equal to $\GmultXZ{\firstmod\secondmod}{\shuffledtupleX{1},\ldots,\shuffledtupleX{\firstmod\secondmod}}$ by Parts~\ref{result:iterated_multiplication-properties-1} and \ref{result:iterated_multiplication-properties-2}, respectively, of Re\-mark~\ref{result:iterated_multiplication-properties}.
  \item Of course, $\TenlargerOCXD{1}{\context}{\Galias}{\Glength}=\GmultXZ{1}{\TllX{1}{\Glength}{1}}=\SidentityO{\GobjX{\Glength}}$ by Re\-mark~\ref{result:magic_numbers_modulus_one}. \qedhere
  \end{enumerate}
\end{proof}

\begin{proposition}
  \label{result:commutative_monoids-subcategory-lax_fixed_points}
  The rule $\Galias\mapsto(\Galias,(\TenlargerOCX{\themod}{\context}{\Galias})_{\themod\in\Sintegersp})$ for commutative $\Sintegersnn$\-/graded monoid objects $\Galias$ in $\context$ defines an injective\-/on\-/objects full and faithful functor from $\SsymmonfunctorcatX{\Sintegersnn}{\context}$ to the category of lax equivariant objects of the action $(\ThlfunctorC{\context},\TmodassocC{\context})$ of $\Sintegersp$ on $\SmonfunctorcatX{\Sintegersnn}{\context}$.
\end{proposition}
\begin{proof}
For any objects $\Gdomalias=(\Gdomobj,\Gdommult)$ and $\Gcodalias=(\Gcodobj,\Gcodmult)$ and any morphism $\Sxfromto{\Gmorph}{\Gdomalias}{\Gcodalias}$ of $\SsymmonfunctorcatX{\Sintegersnn}{\context}$ and for any $\themod\in\Sintegersp$  the diagram
  \begin{IEEEeqnarray*}{rCl}
    \begin{tikzpicture}
      \def\dx{1cm}
      \def\dy{1cm}
      \node (1-1) at ({.*\dx},{1.5*\dy}) {$\ThlfunctorOC{\themod}{\context}(\Gdomalias)$};
      \node (1-2) at ({3.*\dx},{1.5*\dy}) {$\ThlfunctorOC{\themod}{\context}(\Gcodalias)$};
      \node (2-1) at ({.*\dx},{.*\dy}) {$\Gdomalias$};
      \node (2-2) at ({3.*\dx},{.*\dy}) {$\Gcodalias$};
      \draw[commutative diagrams/to head] (1-1) to node [above] {$\ThlfunctorOC{\themod}{\context}(\Gmorph)$} (1-2);
      \draw[commutative diagrams/to head] (2-1) to node [below] {$\Gmorph$} (2-2);
      \draw[commutative diagrams/to head] (1-1) to node [left] {$\TenlargerOCX{\themod}{\context}{\Gdomalias}$} (2-1);
      \draw[commutative diagrams/to head] (1-2) to node [right] {$\TenlargerOCX{\themod}{\context}{\Gcodalias}$} (2-2);            
    \end{tikzpicture}
  \end{IEEEeqnarray*}
  commutes. Indeed, for any $\Glength\in\Sintegersnn$ by Re\-mark~\hyperref[result:iterated_multiplication-properties-3]{\ref*{result:iterated_multiplication-properties}~\ref*{result:iterated_multiplication-properties-3}}
  \begin{IEEEeqnarray*}{rCl}
    \left(\TenlargerOCX{\themod}{\context}{\Gcodalias}\Scomposition\ThlfunctorOC{\themod}{\context}(\Gmorph)\right)_\Glength
    &=&\textstyle\GcodmultXZ{\themod}{\TllX{\themod}{\Glength}{1},\ldots,\TllX{\themod}{\Glength}{\themod}}\Scomposition \left(\bigotimes_{\Glayer=1}^{\themod}\GmorphX{\TllX{\themod}{\Glength}{\Glayer}}\right)\\
    &=&\GmorphX{\Glength}\Scomposition \GdommultXZ{\themod}{\TllX{\themod}{\Glength}{1},\ldots,\TllX{\themod}{\Glength}{\themod}}\\
    &=&\left(\Gmorph\Scomposition \TenlargerOCX{\themod}{\context}{\Galias}\right)_{\Glength}.
  \end{IEEEeqnarray*}
Taking Lem\-ma~\ref{result:commutative_monoids-lax_fixed_points_helper} into account, this is already all that needed proving.
\end{proof}

\subsection{Effect on connected graded monoid objects}
\label{division:effect_on_connected_graded_monoid_objects}
While connectedness is not a focus in the present article it deserves mentioning that, unlike the graded wreath product, $\Thlfunctor$ preserves connectedness.
\begin{proposition}
  \label{result:preservation_of_connectedness}
  $\ThlfunctorOC{\themod}{\context}(\Galias)$ is connected for any connected $\Sintegersnn$\-/graded monoid object $\Galias$ in $\context$ and any $\themod\in\Sintegersp$.
\end{proposition}
\begin{proof}
The argument is the same as for Lem\-ma~\ref{result:fixation_of_free_monoids-preservation_of_free_generation_in_degree_one}:  If the $0$\-/component $\GunitX{0}$ of the unit of $\Galias$ is invertible, then the $0$\-/component  $(\GunitX{0})^{\Smonoidalproduct\themod}$ of the unit of $\ThlfunctorOC{\themod}{\context}(\Galias)$, being a monoidal product of invertible morphisms, is invertible as well.
\end{proof}
}

}

  \section{Further properties}
  \label{division:further_properties}
In this section, a number of further properties of the construction will be investigated. Sec\-tion~\ref{division:monoidality_properties_of_the_endofunctors} discusses in how far the endofunctors are monoidal. The answer has implications for Segre bimonoids, emphasized in Sec\-tion~\ref{division:monoidality_properties_of_the_endofunctors-segre_product-effect_on_segre_comonoids}. An extension of the endofunctors to generalized chain complexes of graded module objects is constructed in Sec\-tion~\ref{division:effect_on_ncomplexes_of_graded_module_objects}. And, Sec\-tion~\ref{division:further_properties-projecive_geometry_aspect} looks at the endofunctors from the viewpoint of projective nc geometry.
  {
    \newcommand{\Galias}{\mathcal{A}}
    \newcommand{\Gobj}{A}
    \newcommand{\GobjX}[1]{\Gobj_{#1}}
    \newcommand{\Gmult}{m}
    \newcommand{\GmultXX}[2]{\Gmult_{#1,#2}}
    \newcommand{\Gunit}{e}
    \newcommand{\GunitX}[1]{\Gunit_{#1}}
    \newcommand{\newalias}{\Galias'}
    \newcommand{\newobj}{\Gobj'}
    \newcommand{\newobjX}[1]{\newobj_{#1}}
    \newcommand{\newmult}{\Gmult'}
    \newcommand{\newmultXX}[2]{\newmult_{#1,#2}}
    \newcommand{\Gmorph}{\mathcal{j}}
    \newcommand{\GmorphX}[1]{\Gmorph_{#1}}
    \subsection{Monoidality properties of the endofunctors}
    \label{division:monoidality_properties_of_the_endofunctors}
    The endofunctors introduced in Section~\ref{division:the_construction} behave very differently with respect to the two monoidal structures of the category of $\Sintegersnn$\-/graded monoid objects discussed  in Section~\ref{division:monoidal_products_of_graded_monoid_objects}.
    \subsubsection{Graded tensor product}
    \label{division:monoidality_properties_of_the_endofunctors-graded_tensor_product}
    For any strict symmetric monoidal category $\context$ with finite coproducts whose monoidal product $\Smonoidalproduct$ distributes over them,  $\ThlfunctorOC{\themod}{\context}$ for $\themod\in\Sintegersp$ will generally not respect the graded tensor product on $\SmonfunctorcatX{\Sintegersnn}{\context}$  if $2\leq \themod$. However, it will always preserve the monoidal unit of the graded tensor product. 
    \par
    Note that the monoidal unit $\dayunitmonoid$ of $\SmonfunctorcatX{\Sintegersnn}{\context}$ with respect to the graded tensor product is both commutative and freely generated in degree $1$ by an initial object of $\context$.
    \begin{proposition}
      \label{result:preservation_of_day_unit_monoid}
      $\TenlargerOCX{\themod}{\context}{\dayunitmonoid}$ is an isomorphism $\Sfromto{\ThlfunctorOC{\themod}{\context}(\dayunitmonoid)}{\dayunitmonoid}$ of $\Sintegersnn$\-/graded monoid objects in $\context$. It is inverse to $\TuncollatorXX{\themod}{\context}{\dayunitmonoid}$.
    \end{proposition}
    \begin{proof}
      \renewcommand{\Gnumber}{p}
Let $(\Gobj,\Gmult)\Seqpd \dayunitmonoid$ and $(\newobj,\newmult)\Seqpd \ThlfunctorOC{\themod}{\context}(\dayunitmonoid)$.
      Since $\GobjX{\Gnumber}=\dayunitX{\Gnumber}$  is an initial object of $\context$ for any $\Gnumber\in\Sintegersnn$ with $0<\Gnumber$ and since $\Smonoidalproduct$ is assumed to preserve initial objects in each argument, for any $\Glength\in\Sintegersnn$ the homogeneous component $\newobjX{\Glength}=\bigotimes_{\Glayer=1}^{\themod}\GobjX{\TllX{\themod}{\Glength}{\Glayer}}$ is an initial object in $\context$ as soon as there is $\Glayer\in \Tcg$ with $0<\TllX{\themod}{\Glength}{\Glayer}$. The only $\Glength\in\Sintegersnn$ for which such $\Glayer$ do not exist is $\Glength=0$. Hence, all homogeneous components of $\ThlfunctorOC{\themod}{\context}(\dayunitmonoid)$ are initial objects except for the $0$\-/component, which is $\newobjX{0}=(\dayunitX{0})^{\Smonoidalproduct\themod}=\Smonoidalunit$ by $\GobjX{0}=\dayunitX{0}=\Smonoidalunit$. For any $\Glength\in\Sintegersnn$ this ensures that the morphism $\TenlargerOCXD{\themod}{\context}{\dayunitmonoid}{\Glength}$ is invertible: If $0<\Glength$, then both its domain $\newobjX{\Glength}$ and its codomain $\GobjX{\Glength}$ are initial objects. If $\Glength=0$, then by definition $\TenlargerOCXD{\themod}{\context}{\dayunitmonoid}{0}$ is the $0$\-/component of the unit of $\dayunitmonoid$, which is $\SidentityO{\Smonoidalunit}$. And, $\SidentityO{\Smonoidalunit}$ is also the $0$\-/component of $\TuncollatorXX{\themod}{\context}{\dayunitmonoid}$, while all other components are initial morphisms. 
    \end{proof}
    In particular, $\ThlfunctorOC{\themod}{\context}$ preserves graded augmentations if initial objects of $\context$ are identified.
    \subsubsection{Segre product}
    \label{division:monoidality_properties_of_the_endofunctors-segre_product}
    \newcommand{\Tfakesegrecoh}{\widehat{\mathfrak{x}}}
    \newcommand{\TfakesegrecohOC}[2]{\Tfakesegrecoh_{#1,#2}}    
    \newcommand{\TfakesegrecohOCM}[3]{\Tfakesegrecoh_{#1,#2,#3}}
    \newcommand{\TfakesegrecohOCMD}[4]{(\Tfakesegrecoh_{#1,#2,#3})_{#4}}
    \newcommand{\Tsegrecoh}{\mathfrak{x}}
    \newcommand{\TsegrecohOC}[2]{\Tsegrecoh_{#1,#2}}    
    \newcommand{\TsegrecohOCM}[3]{\Tsegrecoh_{#1,#2,#3}}
    \newcommand{\TsegrecohOCMD}[4]{(\Tsegrecoh_{#1,#2,#3})_{#4}}
      \newcommand{\auxtuple}{T}
      \newcommand{\auxtupleX}[1]{T_{#1}}
      \newcommand{\auxmorph}{f}
      \newcommand{\auxmorphX}[1]{\auxmorph_{#1}}
      \newcommand{\Ganyobj}{X}
      \newcommand{\GanyobjI}[1]{\Ganyobj_{#1}}
      \newcommand{\GanyobjIup}[1]{\Ganyobj^{#1}}
      \newcommand{\GanyobjIupX}[2]{\Ganyobj^{#1}_{#2}}            
      \newcommand{\GanyobjII}[2]{\Ganyobj^{#1,#2}}
      \newcommand{\GanyobjIIX}[3]{\Ganyobj^{#1,#2}_{#3}}
      \newcommand{\Gdomanyobj}{\Ganyobj}
      \newcommand{\GdomanyobjI}[1]{\Gdomanyobj_{#1}}
      \newcommand{\GdomanyobjII}[2]{\Gdomanyobj^{#1,#2}}
      \newcommand{\GdomanyobjIIX}[3]{\Gdomanyobj^{#1,#2}_{#3}}
      \newcommand{\Gcodanyobj}{Y}
      \newcommand{\GcodanyobjI}[1]{\Gcodanyobj_{#1}}
      \newcommand{\GcodanyobjII}[2]{\Gcodanyobj^{#1,#2}}
      \newcommand{\GcodanyobjIIX}[3]{\Gcodanyobj^{#1,#2}_{#3}}
      \newcommand{\Ganymorph}{f}
      \newcommand{\GanymorphI}[1]{\Ganymorph_{#1}}
      \newcommand{\GanymorphII}[2]{\Ganymorph^{#1,#2}}
      \newcommand{\GanymorphIIX}[3]{\Ganymorph^{#1,#2}_{#3}}
      \newcommand{\GleftobjI}[1]{\GanyobjII{1}{#1}}
      \newcommand{\GrightobjI}[1]{\GanyobjII{2}{#1}}
      \newcommand{\Gleftalias}{\Galias^{1}}
      \newcommand{\Grightalias}{\Galias^{2}}
      \newcommand{\Gleftobj}{\Gobj^{1}}
      \newcommand{\Grightobj}{\Gobj^{2}}
      \newcommand{\GleftobjX}[1]{\Gleftobj_{#1}}
      \newcommand{\GrightobjX}[1]{\Grightobj_{#1}}
      \newcommand{\Gleftmult}{\Gmult^{1}}
      \newcommand{\Grightmult}{\Gmult^{2}}
      \newcommand{\GleftmultXX}[2]{\Gleftmult_{#1,#2}}
      \newcommand{\GrightmultXX}[2]{\Grightmult_{#1,#2}}
      \newcommand{\Gleftunit}{\Gunit^{1}}
      \newcommand{\Grightunit}{\Gunit^{2}}
      \newcommand{\GleftunitX}[1]{\Gleftunit_{#1}}
      \newcommand{\GrightunitX}[1]{\Grightunit_{#1}}
      In contrast to the graded tensor product, the Segre product is always preserved by $\ThlfunctorOC{\themod}{\context}$ for any symmetric monoidal category $\context$ and any $\themod\in\Sintegersp$. In fact, already the barebones version $\Sfromto{(\SfunctorcatX{\Sintegersnn}{\context})^{\Ssetmonoidalproduct  \themod}}{\SfunctorcatX{\Sintegersnn}{\context}}$ of $\ThlfunctorOC{\themod}{\context}$ respects the pointwise\-/defined monoidal product of $\SfunctorcatX{\Sintegersnn}{\context}$. Since $\context$ is strict monoidal the unit coherence  is even an identity.
      \begin{lemma}
        \label{result:monoidality_with_respect_to_pointwise_tensor_product-zeroth_helper}
        $\ThlfunctorOC{\themod}{\context}(\segreunit,\ldots,\segreunit)=\segreunitmonoid$.
      \end{lemma}
      \begin{proof}
        \newcommand{\newanyobj}{X}
        \newcommand{\newanyobjX}[1]{\newanyobj_{#1}}
        By definition,  $(\ThlfunctorOC{\themod}{\context}(\segreunit,\ldots,\segreunit))_{\Glength}=\bigotimes_{\Glayer=1}^{\themod}\segreunitX{\TllX{\themod}{\Glength}{\Glayer}}=\Smonoidalunit^{\Smonoidalproduct\themod}=\Smonoidalunit=\segreunitX{\Glength}$ for any $\Glength\in\Sintegersnn$. 
      \end{proof}
The product coherence involves a symmetry, though.
    \begin{definition}
      For any two families $(\GleftobjI{\Glayer})_{\Glayer\in\Tcg}$ and $(\GrightobjI{\Glayer})_{\Glayer\in\Tcg}$ of objects of $\SfunctorcatX{\Sintegersnn}{\context}$ let $\TfakesegrecohOCM{\themod}{\context}{(\GleftobjI{\Glayer})_{\Glayer\in\Tcg},(\GrightobjI{\Glayer})_{\Glayer\in\Tcg}}$ be the morphism $\auxmorph$ of $\SfunctorcatX{\Sintegersnn}{\context}$ with $\auxmorphX{\Glength}= \SbraidingM{\auxtupleX{1},\ldots,\auxtupleX{2\themod}}{\Punshuffle{2}{\themod}}$ for any $\Glength\in\Sintegersnn$, where $\auxtupleX{\Gpos}=\GanyobjIIX{\TsliceOX{\Gpos}{\themod}}{\TlayerOX{\Gpos}{\themod}}{\TllX{\themod}{\Glength}{\TlayerOX{\Gpos}{w}}}$ for any $\Gpos\in\SYnumbers{2\themod}$.
    \end{definition}
    In the below lemma and the two following it, $\ThlfunctorOC{\themod}{\context}$ is used in the sense of De\-fi\-ni\-tion~\ref{definition:main_functor-plain_object_version}, and the symbols $(\segreprod,\segrebraiding)$ also denote  the product symmetric monoidal category structure on $(\SfunctorcatX{\Sintegersnn}{\context})^{\Ssetmonoidalproduct \themod}$ induced by $(\segreprod,\segrebraiding)$.
    \begin{lemma}
      \label{result:monoidality_with_respect_to_pointwise_tensor_product-first_helper}
The family      $\TfakesegrecohOC{\themod}{\context}$ is a natural isomorphism $\Stwofromto{\ThlfunctorOC{\themod}{\context}\Scomposition \segreprod}{\segreprodX\Scomposition(\ThlfunctorOC{\themod}{\context}\Ssetmonoidalproduct\ThlfunctorOC{\themod}{\context})}$.
\end{lemma}
\begin{proof}
      \newcommand{\domtuple}{T}
      \newcommand{\domtupleX}[1]{\domtuple_{#1}}
      \newcommand{\codtuple}{U}
      \newcommand{\codtupleX}[1]{\codtuple_{#1}}
      It is clear that $\TfakesegrecohOC{\themod}{\context}$ consists of isomorphisms exclusively. For each $\Glayer\in \Tcg$ let $\Sxfromto{\GanymorphII{1}{\Glayer}}{\GdomanyobjII{1}{\Glayer}}{\GcodanyobjII{1}{\Glayer}}$ and $\Sxfromto{\GanymorphII{2}{\Glayer}}{\GdomanyobjII{2}{\Glayer}}{\GcodanyobjII{2}{\Glayer}}$ be any morphisms of $\SfunctorcatX{\Sintegersnn}{\context}$. Moreover, let $\Glength\in\Sintegersnn$ be arbitrary. Then,  on the one hand, by definition,
      \begin{IEEEeqnarray*}{rCl}
        \IEEEeqnarraymulticol{3}{l}{ \left(\ThlfunctorOC{\themod}{\context}((\GanymorphII{1}{\Glayer})_{\Glayer\in\Tcg})\segreprodX\ThlfunctorOC{\themod}{\context}((\GanymorphII{2}{\Glayer})_{\Glayer\in\Tcg})\right)_{\Glength}
        }\\
        \hspace{6em}&=&\left(\ThlfunctorOC{\themod}{\context}((\GanymorphII{1}{\Glayer})_{\Glayer\in\Tcg})\right)_{\Glength}\Smonoidalproduct\left(\ThlfunctorOC{\themod}{\context}((\GanymorphII{2}{\Glayer})_{\Glayer\in\Tcg})\right)_{\Glength}\\
        &=&\textstyle\left(\bigotimes_{\Glayer=1}^{\themod}\GanymorphIIX{1}{\Glayer}{\TllX{\themod}{\Glength}{\Glayer}}\right)\Smonoidalproduct\left(\bigotimes_{\Glayer=1}^{\themod}\GanymorphIIX{2}{\Glayer}{\TllX{\themod}{\Glength}{\Glayer}}\right)\\
        &=&\textstyle \bigotimes_{\Gpos=1}^{2\themod}\GanymorphIIX{\TsliceX{\Gpos}}{\TlayerX{\Gpos}}{\TllX{\themod}{\Glength}{\TlayerX{\Gpos}}}, \IEEEyesnumber\label{eq:monoidality_with_respect_to_pointwise_tensor_product-1}
      \end{IEEEeqnarray*}
      where for any $\Gpos\in\SYnumbers{2\themod}$ the domain of $\GanymorphIIX{\TsliceX{\Gpos}}{\TlayerX{\Gpos}}{\TllX{\themod}{\Glength}{\TlayerX{\Gpos}}}$ is 
      $\domtupleX{\Gpos}\Seqpd \GdomanyobjIIX{\TsliceX{\Gpos}}{\TlayerX{\Gpos}}{\TllX{\themod}{\Glength}{\TlayerX{\Gpos}}}$ and the codomain $\codtupleX{\Gpos}\Seqpd \GcodanyobjIIX{\TsliceX{\Gpos}}{\TlayerX{\Gpos}}{\TllX{\themod}{\Glength}{\TlayerX{\Gpos}}}$.
On the other hand, 
      \begin{IEEEeqnarray*}{rCl}
\left(\ThlfunctorOC{\themod}{\context}((\GanymorphII{1}{\Glayer})_{\Glayer\in\Tcg}\segreprodX(\GanymorphII{2}{\Glayer})_{\Glayer\in\Tcg})\right)_{\Glength}
&=&\left(\ThlfunctorOC{\themod}{\context}((\GanymorphII{1}{\Glayer}\segreprodX\GanymorphII{2}{\Glayer})_{\Glayer\in\Tcg})\right)_{\Glength}\\
        &=&\textstyle\bigotimes_{\Glayer=1}^{\themod}(\GanymorphII{1}{\Glayer}\segreprodX\GanymorphII{2}{\Glayer})_{\TllX{\themod}{\Glength}{\Glayer}}\\
        &=&\textstyle\bigotimes_{\Glayer=1}^{\themod}(\GanymorphIIX{1}{\Glayer}{\TllX{\themod}{\Glength}{\Glayer}}\Smonoidalproduct\GanymorphIIX{2}{\Glayer}{\TllX{\themod}{\Glength}{\Glayer}})\\
        &=&\textstyle\bigotimes_{\Gpos=1}^{2\themod}\GanymorphIIX{\TlayerOX{\Gpos}{2}}{\TsliceOX{\Gpos}{2}}{\TllX{\themod}{\Glength}{\TsliceOX{\Gpos}{2}}},\IEEEyesnumber\label{eq:monoidality_with_respect_to_pointwise_tensor_product-2}
      \end{IEEEeqnarray*}
      where $\domtupleX{\Punshuffle{2}{\themod}\SinverseP(\Gpos)}=\GdomanyobjIIX{\TlayerOX{\Gpos}{2}}{\TsliceOX{\Gpos}{2}}{\TllX{\themod}{\Glength}{\TsliceOX{\Gpos}{2}}}$ is the domain and $\codtupleX{\Punshuffle{2}{\themod}\SinverseP(\Gpos)}=\GcodanyobjIIX{\TlayerOX{\Gpos}{2}}{\TsliceOX{\Gpos}{2}}{\TllX{\themod}{\Glength}{\TsliceOX{\Gpos}{2}}}$ the codomain of $\GanymorphIIX{\TlayerOX{\Gpos}{2}}{\TsliceOX{\Gpos}{2}}{\TllX{\themod}{\Glength}{\TsliceOX{\Gpos}{2}}}$ for any $\Gpos\in\SYnumbers{2\themod}$.
      \par 
      By the definition of $\TfakesegrecohOC{\themod}{\context}$, furthermore, $\TfakesegrecohOCMD{\themod}{\context}{(\GdomanyobjII{1}{\Glayer})_{\Glayer\in\Tcg},(\GdomanyobjII{2}{\Glayer})_{\Glayer\in\Tcg}}{\Glength}=\SbraidingM{\domtupleX{1},\ldots,\domtupleX{2\themod}}{\Punshuffle{2}{\themod}}$ and $\TfakesegrecohOCMD{\themod}{\context}{(\GcodanyobjII{1}{\Glayer})_{\Glayer\in\Tcg},(\GcodanyobjII{2}{\Glayer})_{\Glayer\in\Tcg}}{\Glength}=\SbraidingM{\codtupleX{1},\ldots,\codtupleX{2\themod}}{\Punshuffle{2}{\themod}}$. Hence, by \eqref{eq:monoidality_with_respect_to_pointwise_tensor_product-1} and \eqref{eq:monoidality_with_respect_to_pointwise_tensor_product-2},
      \begin{IEEEeqnarray*}{rCl}
        \IEEEeqnarraymulticol{3}{l}{ \TfakesegrecohOCMD{\themod}{\context}{(\GcodanyobjII{1}{\Glayer})_{\Glayer\in\Tcg},(\GcodanyobjII{2}{\Glayer})_{\Glayer\in\Tcg}}{\Glength}\Scomposition \left(\ThlfunctorOC{\themod}{\context}((\GanymorphII{1}{\Glayer})_{\Glayer\in\Tcg})\segreprodX\ThlfunctorOC{\themod}{\context}((\GanymorphII{2}{\Glayer})_{\Glayer\in\Tcg})\right)_{\Glength}
        }\\
        &=& \SbraidingM{\codtupleX{1},\ldots,\codtupleX{2\themod}}{\Punshuffle{2}{\themod}}\Scomposition \textstyle \left(\bigotimes_{\Gpos=1}^{2\themod}\GanymorphIIX{\TsliceX{\Gpos}}{\TlayerX{\Gpos}}{\TllX{\themod}{\Glength}{\TlayerX{\Gpos}}}\right)\\
        &=&\textstyle\left(\bigotimes_{\Gpos=1}^{2\themod}\GanymorphIIX{\TlayerOX{\Gpos}{2}}{\TsliceOX{\Gpos}{2}}{\TllX{\themod}{\Glength}{\TsliceOX{\Gpos}{2}}}\right)\Scomposition\SbraidingM{\domtupleX{1},\ldots,\domtupleX{2\themod}}{\Punshuffle{2}{\themod}}\\
        &=&\ThlfunctorOC{\themod}{\context}((\GanymorphII{1}{\Glayer})_{\Glayer\in\Tcg}\segreprodX(\GanymorphII{2}{\Glayer})_{\Glayer\in\Tcg})_{\Glength}\Scomposition \TfakesegrecohOCMD{\themod}{\context}{(\GdomanyobjII{1}{\Glayer})_{\Glayer\in\Tcg},(\GdomanyobjII{2}{\Glayer})_{\Glayer\in\Tcg}}{\Glength}
      \end{IEEEeqnarray*}
      where the second identity holds by Re\-mark~\hyperref[result:main-lemma-symmetry-properties-naturality]{\ref*{result:main-lemma-symmetry-properties}~\ref*{result:main-lemma-symmetry-properties-naturality}}. 
    \end{proof}

    \begin{lemma}
      \label{result:monoidality_with_respect_to_pointwise_tensor_product-second_helper}
  \begin{enumerate}
  \item\label{result:monoidality_with_respect_to_pointwise_tensor_product-second_helper-1} For any three objects $\GanyobjIup{1},\GanyobjIup{2},\GanyobjIup{3}$ of $(\SfunctorcatX{\Sintegersnn}{\context})^{\Ssetmonoidalproduct\themod}$
    \begin{IEEEeqnarray*}{rCl}
      \IEEEeqnarraymulticol{3}{l}{
        \TfakesegrecohOCM{\themod}{\context}{\GanyobjIup{1},\GanyobjIup{2}\segreprodX\GanyobjIup{3}}\Scomposition \left(\SidentityO{\ThlfunctorOC{\themod}{\context}(\GanyobjIup{1})}\segreprodX\TfakesegrecohOCM{\themod}{\context}{\GanyobjIup{2},\GanyobjIup{3}}\right)
        }\\
      \hspace{3em}&=&\TfakesegrecohOCM{\themod}{\context}{\GanyobjIup{1}\segreprodX\GanyobjIup{2},\GanyobjIup{3}}\Scomposition \left(\TfakesegrecohOCM{\themod}{\context}{\GanyobjIup{1},\GanyobjIup{2}}\segreprodX\SidentityO{\ThlfunctorOC{\themod}{\context}(\GanyobjIup{3})}\right).
    \end{IEEEeqnarray*}
  \item\label{result:monoidality_with_respect_to_pointwise_tensor_product-second_helper-2} For any object $\Ganyobj$ of $(\SfunctorcatX{\Sintegersnn}{\context})^{\Ssetmonoidalproduct\themod}$
    \begin{IEEEeqnarray*}{rCl}
      \TfakesegrecohOCM{\themod}{\context}{\Ganyobj,\segreunit}=\SidentityO{\segreunit}=\TfakesegrecohOCM{\themod}{\context}{\segreunit,\Ganyobj}
    \end{IEEEeqnarray*}
    where, except in the middle, $\segreunit$ is used to denote the object $(\segreunit,\ldots,\segreunit)$ of $(\SfunctorcatX{\Sintegersnn}{\context})^{\Ssetmonoidalproduct\themod}$.
  \end{enumerate}
\end{lemma}
\begin{proof}
  \begin{enumerate}[wide]
  \item
    {
      \newcommand{\righttuple}{U^{\Sright}}
      \newcommand{\righttupleX}[1]{\righttuple_{#1}}
      \newcommand{\lefttuple}{U^{\Sleft}}
      \newcommand{\lefttupleX}[1]{\lefttuple_{#1}}
      \newcommand{\rightauxtuple}{T^{\Sright}}
      \newcommand{\rightauxtupleX}[1]{\rightauxtuple_{#1}}
      \newcommand{\leftauxtuple}{T^{\Sleft}}
      \newcommand{\leftauxtupleX}[1]{\leftauxtuple_{#1}}
      \newcommand{\twothreeauxtuple}{P^{\Sright}}
      \newcommand{\twothreeauxtupleX}[1]{\twothreeauxtuple_{#1}}
      \newcommand{\onetwoauxtuple}{P^{\Sleft}}
      \newcommand{\onetwoauxtupleX}[1]{\onetwoauxtuple_{#1}}
      \newcommand{\domtuple}{D}
      \newcommand{\domtupleX}[1]{\domtuple_{#1}}
      Let $(\GanyobjII{\Gcounter}{\Glayer})_{\Glayer\in\Tcg}\Seqpd \GanyobjIup{\Gcounter}$ for each $\Gcounter\in\SYnumbers{3}$, and let $\Glength\in\Sintegersnn$. 
      \par 
      \emph{Left-hand side.}
      If for each $\Gpos\in \SYnumbers{2\themod}$ the object $\twothreeauxtupleX{\Gpos}$ is given by $\GanyobjIIX{2}{\TlayerX{\Gpos}}{\TllX{\themod}{\Glength}{\TlayerX{\Gpos}}}$ if $\TsliceX{\Gpos}=1$ and by $\GanyobjIIX{3}{\TlayerX{\Gpos}}{\TllX{\themod}{\Glength}{\TlayerX{\Gpos}}}$ if $\TsliceX{\Gpos}=2$, then, on the one hand, by Re\-mark~\hyperref[result:main-lemma-symmetry-properties-monoidality]{\ref*{result:main-lemma-symmetry-properties}~\ref*{result:main-lemma-symmetry-properties-monoidality}}
    \begin{IEEEeqnarray*}{rCl}
\left(\SidentityO{\ThlfunctorOC{\themod}{\context}(\GanyobjIup{1})}\segreprodX\TfakesegrecohOCM{\themod}{\context}{\GanyobjIup{2},\GanyobjIup{3}}\right)_{\Glength}  &=&\left(\SidentityO{\ThlfunctorOC{\themod}{\context}(\GanyobjIup{1})}\right)_{\Glength}\Smonoidalproduct\left(\TfakesegrecohOCM{\themod}{\context}{\GanyobjIup{2},\GanyobjIup{3}}\right)_{\Glength}\\
      &=&\textstyle\left(\bigotimes_{\Glayer=1}^{\themod}\SidentityO{\GanyobjIIX{1}{\Glayer}{\TllX{\themod}{\Glength}{\Glayer}}}\right)\Smonoidalproduct\SbraidingM{\twothreeauxtupleX{1},\ldots,\twothreeauxtupleX{2\themod}}{\Punshuffle{2}{\themod}}\\
      &=&\SbraidingM{\domtupleX{1},\ldots,\domtupleX{3\themod}}{\SidentityO{\themod}\Smonoidalproduct\Punshuffle{2}{\themod}},\IEEEyesnumber\label{eq:monoidality_with_respect_to_pointwise_tensor_product-second_helper-1-1}
    \end{IEEEeqnarray*}
    where $\domtupleX{\Gpos}\Seqpd \GanyobjIIX{\TsliceX{\Gpos}}{\TlayerX{\Gpos}}{\TllX{\themod}{\Glength}{\TlayerX{\Gpos}}}$ for any $\Gpos\in\SYnumbers{3\themod}$.
    \par
    Moreover, for each $\Gpos\in\SYnumbers{2\themod}$ let   $\rightauxtupleX{\Gpos}$ be $\GanyobjIIX{1}{\TlayerX{\Gpos}}{\TllX{\themod}{\Glength}{\TlayerX{\Gpos}}}$ if $\TsliceX{\Gpos}=1$ and  $\GanyobjIIX{2}{\TlayerX{\Gpos}}{\TllX{\themod}{\Glength}{\TlayerX{\Gpos}}}\Smonoidalproduct\GanyobjIIX{3}{\TlayerX{\Gpos}}{\TllX{\themod}{\Glength}{\TlayerX{\Gpos}}}$ if $\TsliceX{\Gpos}=2$. If $(1,\ldots,1)$ and $(2,\ldots,2)$ each have $\themod$ entries, then according to Re\-mark~\hyperref[result:main-lemma-symmetry-properties-operadicity]{\ref*{result:main-lemma-symmetry-properties}~\ref*{result:main-lemma-symmetry-properties-operadicity}}
    \begin{IEEEeqnarray*}{rCl}
      \TfakesegrecohOCM{\themod}{\context}{\GanyobjIup{1},\GanyobjIup{2}\segreprodX\GanyobjIup{3}}&=&\SbraidingM{\rightauxtupleX{1},\ldots,\rightauxtupleX{2\themod}}{\Punshuffle{2}{\themod}}
      \\
      &=&\SbraidingM{\righttupleX{1},\ldots,\righttupleX{3\themod}}{\SpermblockingX{(1,\ldots,1,2,\ldots,2)}{\Punshuffle{2}{\themod}}},\IEEEyesnumber\label{eq:monoidality_with_respect_to_pointwise_tensor_product-second_helper-1-2}
    \end{IEEEeqnarray*}
 where for $\Gpos\in\SYnumbers{3\themod}$ the object $\righttupleX{\Gpos}$ is defined as $\GanyobjIIX{1}{\TlayerX{\TblockOX{(1,\ldots,1,2,\ldots,2)}{\Gpos}}}{\TllX{\themod}{\Glength}{\TlayerX{\TblockOX{(1,\ldots,1,2,\ldots,2)}{\Gpos}}}}$ if $\TsliceX{\TblockOX{(1,\ldots,1,2\ldots,2)}{\Gpos}}=1$, as $\GanyobjIIX{2}{\TlayerX{\TblockOX{(1,\ldots,1,2,\ldots,2)}{\Gpos}}}{\TllX{\themod}{\Glength}{\TlayerX{\TblockOX{(1,\ldots,1,2,\ldots,2)}{\Gpos}}}}$ whenever both $\TsliceX{\TblockOX{(1,\ldots,1,2\ldots,2)}{\Gpos}}=2$ and $\TplaceOX{(1,\ldots,1,2,\ldots,2)}{\Gpos}=1$, and, finally,  as $\GanyobjIIX{3}{\TlayerX{\TblockOX{(1,\ldots,1,2,\ldots,2)}{\Gpos}}}{\TllX{\themod}{\Glength}{\TlayerX{\TblockOX{(1,\ldots,1,2,\ldots,2)}{\Gpos}}}}$ if    $\TsliceX{\TblockOX{(1,\ldots,1,2\ldots,2)}{\Gpos}}=\TplaceOX{(1,\ldots,1,2,\ldots,2)}{\Gpos}=2$.
 \par
 Since $\domtupleX{(\SidentityO{\themod}\Smonoidalproduct\Punshuffle{2}{\themod})\SinverseP(\Gpos)}=\righttupleX{\Gpos}$ for any $\Gpos\in\SYnumbers{3\themod}$ combining \eqref{eq:monoidality_with_respect_to_pointwise_tensor_product-second_helper-1-1} and \eqref{eq:monoidality_with_respect_to_pointwise_tensor_product-second_helper-1-2} and applying Re\-mark~\hyperref[result:main-lemma-symmetry-properties-functoriality]{\ref*{result:main-lemma-symmetry-properties}~\ref*{result:main-lemma-symmetry-properties-functoriality}} shows
 \begin{IEEEeqnarray*}{rCl}
   \IEEEeqnarraymulticol{3}{l}{
     \left(\TfakesegrecohOCM{\themod}{\context}{\GanyobjIup{1},\GanyobjIup{2}\segreprodX\GanyobjIup{3}}\Scomposition \left(\SidentityO{\ThlfunctorOC{\themod}{\context}(\GanyobjIup{1})}\segreprodX\TfakesegrecohOCM{\themod}{\context}{\GanyobjIup{2},\GanyobjIup{3}}\right)\right)_{\Glength}
   }\\
   \hspace{3em}&=&\SbraidingM{\righttupleX{1},\ldots,\righttupleX{3\themod}}{\SpermblockingX{(1,\ldots,1,2,\ldots,2)}{\Punshuffle{2}{\themod}}}\Scomposition\SbraidingM{\domtupleX{1},\ldots,\domtupleX{3\themod}}{\SidentityO{\themod}\Smonoidalproduct\Punshuffle{2}{\themod}}\\
   &=&\SbraidingM{\domtupleX{1},\ldots,\domtupleX{3\themod}}{\SpermblockingX{(1,\ldots,1,2,\ldots,2)}{\Punshuffle{2}{\themod}}\Scomposition(\SidentityO{\themod}\Smonoidalproduct\Punshuffle{2}{\themod})}.\IEEEyesnumber\label{eq:monoidality_with_respect_to_pointwise_tensor_product-second_helper-1-3}
 \end{IEEEeqnarray*}
\emph{Right-hand side.}
 Similarly, if  $\onetwoauxtupleX{\Gpos}\Seqpd\GanyobjIIX{\TsliceX{\Gpos}}{\TlayerX{\Gpos}}{\TllX{\themod}{\Glength}{\TlayerX{\Gpos}}}$ for any $\Gpos\in\SYnumbers{2\themod}$, then
    \begin{IEEEeqnarray*}{rCl}
\left(\TfakesegrecohOCM{\themod}{\context}{\GanyobjIup{1},\GanyobjIup{2}}\segreprodX\SidentityO{\ThlfunctorOC{\themod}{\context}(\GanyobjIup{3})}\right)_{\Glength} &=&\left(\TfakesegrecohOCM{\themod}{\context}{\GanyobjIup{1},\GanyobjIup{2}}\right)_{\Glength}\Smonoidalproduct\left(\SidentityO{\ThlfunctorOC{\themod}{\context}(\GanyobjIup{3})}\right)_{\Glength}\\
      &=&\textstyle\SbraidingM{\onetwoauxtupleX{1},\ldots,\onetwoauxtupleX{2\themod}}{\Punshuffle{2}{\themod}}\Smonoidalproduct\left(\bigotimes_{\Glayer=1}^{\themod}\SidentityO{\GanyobjIIX{3}{\Glayer}{\TllX{\themod}{\Glength}{\Glayer}}}\right)\\
      &=&\SbraidingM{\domtupleX{1},\ldots,\domtupleX{3\themod}}{\Punshuffle{2}{\themod}\Smonoidalproduct\SidentityO{\themod}}\IEEEyesnumber\label{eq:monoidality_with_respect_to_pointwise_tensor_product-second_helper-1-4}
    \end{IEEEeqnarray*}
    by Re\-mark~\hyperref[result:main-lemma-symmetry-properties-monoidality]{\ref*{result:main-lemma-symmetry-properties}~\ref*{result:main-lemma-symmetry-properties-monoidality}}.
    \par 
For any $\Gpos\in\SYnumbers{2\themod}$ let   $\leftauxtupleX{\Gpos}$ be $\GanyobjIIX{1}{\TlayerX{\Gpos}}{\TllX{\themod}{\Glength}{\TlayerX{\Gpos}}}\Smonoidalproduct\GanyobjIIX{2}{\TlayerX{\Gpos}}{\TllX{\themod}{\Glength}{\TlayerX{\Gpos}}}$ if $\TsliceX{\Gpos}=1$ and  $\GanyobjIIX{3}{\TlayerX{\Gpos}}{\TllX{\themod}{\Glength}{\TlayerX{\Gpos}}}$ if $\TsliceX{\Gpos}=2$. By Re\-mark~\hyperref[result:main-lemma-symmetry-properties-operadicity]{\ref*{result:main-lemma-symmetry-properties}~\ref*{result:main-lemma-symmetry-properties-operadicity}} then
    \begin{IEEEeqnarray*}{rCl}
      \TfakesegrecohOCM{\themod}{\context}{\GanyobjIup{1}\segreprodX\GanyobjIup{2},\GanyobjIup{3}}&=&\SbraidingM{\leftauxtupleX{1},\ldots,\leftauxtupleX{2\themod}}{\Punshuffle{2}{\themod}}
      \\      &=&\SbraidingM{\lefttupleX{1},\ldots,\lefttupleX{3\themod}}{\SpermblockingX{(2,\ldots,2,1,\ldots,1)}{\Punshuffle{2}{\themod}}},\IEEEyesnumber\label{eq:monoidality_with_respect_to_pointwise_tensor_product-second_helper-1-5}
    \end{IEEEeqnarray*}
    where, as one can check, $\lefttupleX{\Gpos}$ is given by $\domtupleX{(\Punshuffle{2}{\themod}\Smonoidalproduct\SidentityO{\themod})\SinverseP(\Gpos)}$ for any $\Gpos\in\SYnumbers{3\themod}$. In consequence, composing \eqref{eq:monoidality_with_respect_to_pointwise_tensor_product-second_helper-1-4} and \eqref{eq:monoidality_with_respect_to_pointwise_tensor_product-second_helper-1-5} and using Re\-mark~\hyperref[result:main-lemma-symmetry-properties-functoriality]{\ref*{result:main-lemma-symmetry-properties}~\ref*{result:main-lemma-symmetry-properties-functoriality}} gives
    \begin{IEEEeqnarray*}{rCl}
      \IEEEeqnarraymulticol{3}{l}{
        \left(\TfakesegrecohOCM{\themod}{\context}{\GanyobjIup{1}\segreprodX\GanyobjIup{2},\GanyobjIup{3}}\Scomposition \left(\TfakesegrecohOCM{\themod}{\context}{\GanyobjIup{1},\GanyobjIup{2}}\segreprodX\SidentityO{\ThlfunctorOC{\themod}{\context}(\GanyobjIup{3})}\right)\right)_{\Glength}
      }\\
      \hspace{3em}&=&\SbraidingM{\lefttupleX{1},\ldots,\lefttupleX{3\themod}}{\SpermblockingX{(2,\ldots,2,1,\ldots,1)}{\Punshuffle{2}{\themod}}}\Scomposition \SbraidingM{\domtupleX{1},\ldots,\domtupleX{3\themod}}{\Punshuffle{2}{\themod}\Smonoidalproduct\SidentityO{\themod}}\\
      &=&\SbraidingM{\domtupleX{1},\ldots,\domtupleX{3\themod}}{\SpermblockingX{(2,\ldots,2,1,\ldots,1)}{\Punshuffle{2}{\themod}}\Scomposition(\Punshuffle{2}{\themod}\Smonoidalproduct\SidentityO{\themod})}.\IEEEyesnumber\label{eq:monoidality_with_respect_to_pointwise_tensor_product-second_helper-1-6}
    \end{IEEEeqnarray*}
    \par 
    \emph{Comparing the two sides.} Since $\SpermblockingX{(1,\ldots,1,2,\ldots,2)}{\Punshuffle{2}{\themod}}\Scomposition(\SidentityO{\themod}\Smonoidalproduct\Punshuffle{2}{\themod})=\SpermblockingX{(2,\ldots,2,1,\ldots,1)}{\Punshuffle{2}{\themod}}\Scomposition(\Punshuffle{2}{\themod}\Smonoidalproduct\SidentityO{\themod})$ by Lem\-ma~\hyperref[result:main-lemma-shuffle-identities-1]{\ref*{result:main-lemma-shuffle-identities}~\ref*{result:main-lemma-shuffle-identities-1}} the two identities  \eqref{eq:monoidality_with_respect_to_pointwise_tensor_product-second_helper-1-3} and \eqref{eq:monoidality_with_respect_to_pointwise_tensor_product-second_helper-1-6} prove Part~\ref{result:monoidality_with_respect_to_pointwise_tensor_product-second_helper-1} of the claim.
      }
  \item
    {
      \newcommand{\leftauxtuple}{T}
      \newcommand{\leftauxtupleX}[1]{\leftauxtuple_{#1}}
      \newcommand{\rightauxtuple}{T}
      \newcommand{\rightauxtupleX}[1]{\rightauxtuple_{#1}}
      Let  $(\GanyobjIup{\Glayer})_{\Glayer\in\Tcg}\Seqpd \Ganyobj$ and let $\Glength\in\Sintegersnn$  be arbitrary. 
      For any $\Gpos\in\SYnumbers{2\themod}$ let $\leftauxtupleX{\Gpos}$ be given by $\GanyobjIupX{\TlayerX{\Gpos}}{\TllX{\themod}{\Glength}{\TlayerX{\Gpos}}}$ if $\TsliceX{\Gpos}=1$ and by $\segreunitX{\TllX{\themod}{\Glength}{\TlayerX{\Gpos}}}$ if $\TsliceX{\Gpos}=2$. 
      Then, applying Re\-mark~\hyperref[result:main-lemma-symmetry-properties-operadicity]{\ref*{result:main-lemma-symmetry-properties}~\ref*{result:main-lemma-symmetry-properties-operadicity}} yields
      \begin{IEEEeqnarray*}{rCl}
        \TfakesegrecohOCMD{\themod}{\context}{\Ganyobj,\segreunit}{\Glength}&=&\SbraidingM{\leftauxtupleX{1},\ldots,\leftauxtupleX{2\themod}}{\Punshuffle{2}{\themod}}\\
        &=&\SbraidingM{\GanyobjIupX{1}{\TllX{\themod}{\Glength}{1}},\ldots,\GanyobjIupX{\themod}{\TllX{\themod}{\Glength}{\themod}}}{\SpermblockingX{(1,\ldots,1,0,\ldots,0)}{\Punshuffle{2}{\themod}}}\\
        &=&\SbraidingM{\GanyobjIupX{1}{\TllX{\themod}{\Glength}{1}},\ldots,\GanyobjIupX{\themod}{\TllX{\themod}{\Glength}{\themod}}}{\SidentityO{\themod}}\\
        &=&\left(\SidentityO{\ThlfunctorOC{\themod}{\context}(\Ganyobj)}\right)_{\Glength}
      \end{IEEEeqnarray*}
since $\SpermblockingX{(1,\ldots,1,0,\ldots,0)}{\Punshuffle{2}{\themod}}=\SidentityO{\themod}$ by Lem\-ma~\hyperref[result:main-lemma-shuffle-identities-3]{\ref*{result:main-lemma-shuffle-identities}~\ref*{result:main-lemma-shuffle-identities-3}}.
The proof that also $\TfakesegrecohOCM{\themod}{\context}{\segreunit,\Ganyobj}=\SidentityO{\ThlfunctorOC{\themod}{\context}(\Ganyobj)}$ is analogous, using $\SpermblockingX{(0,\ldots,0,1,\ldots,1)}{\Punshuffle{2}{\themod}}=\SidentityO{\themod}$ instead.
      }\qedhere
  \end{enumerate}
\end{proof}
\begin{lemma}
  \label{result:monoidality_with_respect_to_pointwise_tensor_product-third_helper}
  For any two objects $\GanyobjIup{1},\GanyobjIup{2}$ of $(\SfunctorcatX{\Sintegersnn}{\context})^{\Ssetmonoidalproduct\themod}$
  \begin{IEEEeqnarray*}{rCl}
    \ThlfunctorOC{\themod}{\context}(\segrebraidingO{\GanyobjIup{1}}{\GanyobjIup{2}})\Scomposition\TfakesegrecohOCM{\themod}{\context}{\GanyobjIup{1},\GanyobjIup{2}}=  \TfakesegrecohOCM{\themod}{\context}{\GanyobjIup{2},\GanyobjIup{1}}\Scomposition \segrebraidingO{\ThlfunctorOC{\themod}{\context}(\GanyobjIup{1})}{\ThlfunctorOC{\themod}{\context}(\GanyobjIup{2})}.
  \end{IEEEeqnarray*}
\end{lemma}
\begin{proof}
  \newcommand{\anynumber}{d}
  \newcommand{\flipperm}{\sigma}
  \newcommand{\helpertuple}{Z}
  \newcommand{\helpertupleX}[1]{\helpertuple_{#1}}
  \newcommand{\flippedauxtuple}{U}
  \newcommand{\flippedauxtupleX}[1]{\flippedauxtuple_{#1}}
  Let $(\GanyobjII{\Gcounter}{\Glayer})  _{\Glayer\in\Tcg}\Seqpd \GanyobjIup{\Gcounter}$ for each $\Gcounter\in\SYnumbers{2}$, let $\Glength\in\Sintegersnn$ be arbitrary and let $\flipperm$ be the non-neutral element of $\Ssymgrp{2}$.
  \par 
\emph{Left-hand side.}
On the one hand, if $\helpertupleX{\Gpos}\Seqpd \GanyobjIIX{\TlayerOX{\Gpos}{2}}{\TsliceOX{\Gpos}{2}}{\TllX{\themod}{\Glength}{\TsliceOX{\Gpos}{2}}}$ for each $\Gpos\in\SYnumbers{2\themod}$, then
\begin{IEEEeqnarray*}{rCl}
    \left(\ThlfunctorOC{\themod}{\context}(\segrebraidingO{\GanyobjIup{1}}{\GanyobjIup{2}})\right)_{\Glength}
&=&\textstyle\bigotimes_{\Glayer=1}^{\themod}\left(\segrebraidingO{\GanyobjII{1}{\Glayer}}{\GanyobjII{2}{\Glayer}}\right)_{\TllX{\themod}{\Glength}{\Glayer}}\\
    &=&\textstyle\bigotimes_{\Glayer=1}^{\themod}\SbraidingO{\GanyobjIIX{1}{\Glayer}{\TllX{\themod}{\Glength}{\Glayer}}}{\GanyobjIIX{2}{\Glayer}{\TllX{\themod}{\Glength}{\Glayer}}}\\
    &=&\textstyle\bigotimes_{\Glayer=1}^{\themod}\left(\SbraidingM{\GanyobjIIX{1}{\Glayer}{\TllX{\themod}{\Glength}{\Glayer}},\GanyobjIIX{2}{\Glayer}{\TllX{\themod}{\Glength}{\Glayer}}}{\flipperm}\right)\\   &=&\textstyle\SbraidingM{\helpertupleX{1},\ldots,\helpertupleX{2\themod}}{\flipperm^{\Smonoidalproduct\themod}},\IEEEyesnumber\label{eq:monoidality_with_respect_to_pointwise_tensor_product-third_helper-1}
  \end{IEEEeqnarray*}
  where the last step is justified by Re\-mark~\hyperref[result:main-lemma-symmetry-properties-monoidality]{\ref*{result:main-lemma-symmetry-properties}~\ref*{result:main-lemma-symmetry-properties-monoidality}}. If, furthermore, $\auxtupleX{\Gpos}\Seqpd \GanyobjIIX{\TsliceX{\Gpos}}{\TlayerX{\Gpos}}{\TllX{\themod}{\Glength}{\TlayerX{\Gpos}}}$   for each $\Gpos\in \SYnumbers{2\themod}$, then $\left(\TfakesegrecohOCM{\themod}{\context}{\GanyobjIup{1},\GanyobjIup{2}}\right)_{\Glength}=\SbraidingM{\auxtupleX{1},\ldots\auxtupleX{2\themod}}{\Punshuffle{2}{\themod}}$ by definition. By Re\-mark~\hyperref[result:main-lemma-symmetry-properties-functoriality]{\ref*{result:main-lemma-symmetry-properties}~\ref*{result:main-lemma-symmetry-properties-functoriality}}, combining this with \eqref{eq:monoidality_with_respect_to_pointwise_tensor_product-third_helper-1} yields  
  \begin{IEEEeqnarray*}{rCl}
\left(\ThlfunctorOC{\themod}{\context}(\segrebraidingO{\GanyobjIup{1}}{\GanyobjIup{2}})\Scomposition\TfakesegrecohOCM{\themod}{\context}{\GanyobjIup{1},\GanyobjIup{2}}\right)_{\Glength}
    &=&\SbraidingM{\helpertupleX{1},\ldots,\helpertupleX{2\themod}}{\flipperm^{\Smonoidalproduct\themod}}\Scomposition \SbraidingM{\auxtupleX{1},\ldots\auxtupleX{2\themod}}{\Punshuffle{2}{\themod}}\\
    &=& \SbraidingM{\auxtupleX{1},\ldots\auxtupleX{2\themod}}{\flipperm^{\Smonoidalproduct\themod}\Scomposition\Punshuffle{2}{\themod}}\IEEEyesnumber\label{eq:monoidality_with_respect_to_pointwise_tensor_product-third_helper-2}
  \end{IEEEeqnarray*}
  since $\auxtupleX{(\Punshuffle{2}{\themod})\SinverseP(\Gpos)}=\helpertupleX{\Gpos}$ for any $\Gpos\in\SYnumbers{2\themod}$.
  \par
  \emph{Right-hand side.} On the other hand, by Re\-mark~\hyperref[result:main-lemma-symmetry-properties-operadicity]{\ref*{result:main-lemma-symmetry-properties}~\ref*{result:main-lemma-symmetry-properties-operadicity}}
  \begin{IEEEeqnarray*}{rCl}
    \textstyle \left(\segrebraidingO{\ThlfunctorOC{\themod}{\context}(\GanyobjIup{1})}{\ThlfunctorOC{\themod}{\context}(\GanyobjIup{2})}\right)_{\Glength}&=&\SbraidingO{\left(\ThlfunctorOC{\themod}{\context}(\GanyobjIup{1})\right)_{\Glength}}{\left(\ThlfunctorOC{\themod}{\context}(\GanyobjIup{2})\right)_{\Glength}}\\
    &=&\textstyle\SbraidingM{\bigotimes_{\Glayer=1}^{\themod}\GanyobjIIX{1}{\Glayer}{\TllX{\themod}{\Glength}{\Glayer}},\bigotimes_{\Glayer=1}^{\themod}\GanyobjIIX{2}{\Glayer}{\TllX{\themod}{\Glength}{\Glayer}}}{\flipperm}\\
    &=&\SbraidingM{\auxtupleX{1},\ldots,\auxtupleX{2\themod}}{\SpermblockingX{(\themod,\themod)}{\flipperm}}.\IEEEyesnumber\label{eq:monoidality_with_respect_to_pointwise_tensor_product-third_helper-3}
  \end{IEEEeqnarray*}
  By definition, moreover, $\left(\TfakesegrecohOCM{\themod}{\context}{\GanyobjIup{2},\GanyobjIup{1}}\right)_{\Glength}=\SbraidingM{\flippedauxtupleX{1},\ldots,\flippedauxtupleX{2\themod}}{\Punshuffle{2}{\themod}}$, where $\flippedauxtupleX{\Gpos}$ is $\GanyobjIIX{2}{\TlayerX{\Gpos}}{\TllX{\themod}{\Glength}{\TlayerX{\Gpos}}}$ if $\TsliceX{\Gpos}=1$ and $\GanyobjIIX{1}{\TlayerX{\Gpos}}{\TllX{\themod}{\Glength}{\TlayerX{\Gpos}}}$ if $\TsliceX{\Gpos}=2$.
By combining this fact with \eqref{eq:monoidality_with_respect_to_pointwise_tensor_product-third_helper-3} and using 
Re\-mark~\hyperref[result:main-lemma-symmetry-properties-functoriality]{\ref*{result:main-lemma-symmetry-properties}~\ref*{result:main-lemma-symmetry-properties-functoriality}} it follows
\begin{IEEEeqnarray*}{rCl}
  \IEEEeqnarraymulticol{3}{l}{
    \textstyle\left(\TfakesegrecohOCM{\themod}{\context}{\GanyobjIup{2},\GanyobjIup{1}}\Scomposition \segrebraidingO{\ThlfunctorOC{\themod}{\context}(\GanyobjIup{1})}{\ThlfunctorOC{\themod}{\context}(\GanyobjIup{2})}\right)_{\Glength}
    }\\
\hspace{4em}    &=&\SbraidingM{\flippedauxtupleX{1},\ldots,\flippedauxtupleX{2\themod}}{\Punshuffle{2}{\themod}}\Scomposition \SbraidingM{\auxtupleX{1},\ldots,\auxtupleX{2\themod}}{\SpermblockingX{(\themod,\themod)}{\flipperm}}\\
    &=&\SbraidingM{\auxtupleX{1},\ldots,\auxtupleX{2\themod}}{\Punshuffle{2}{\themod}\Scomposition\SpermblockingX{(\themod,\themod)}{\flipperm}} \IEEEyesnumber\label{eq:monoidality_with_respect_to_pointwise_tensor_product-third_helper-4}
\end{IEEEeqnarray*}
since  $\auxtupleX{(\SpermblockingX{(\themod,\themod)}{\flipperm})\SinverseP(\Gpos)}=\flippedauxtupleX{\Gpos}$ for any $\Gpos\in\SYnumbers{2\themod}$, as one can prove.
\par
\emph{Comparing the two sides.} Applying Lem\-ma~\hyperref[result:main-lemma-shuffle-identities-2]{\ref*{result:main-lemma-shuffle-identities}~\ref*{result:main-lemma-shuffle-identities-2}} with $(\themod,2)$ in the role of $(\anynumber,\themod)$ there gives $\SpermblockingX{(\themod,\themod)}{\flipperm}\Scomposition\Punshuffle{\themod}{2}=\Punshuffle{\themod}{2}\Scomposition\flipperm^{\Smonoidalproduct\themod}$. By multiplying this identity with $\Punshuffle{2}{\themod}$ both from the left and from the right, one sees that $\Punshuffle{2}{\themod}\Scomposition\SpermblockingX{(\themod,\themod)}{\flipperm}=\flipperm^{\Smonoidalproduct\themod}\Scomposition\Punshuffle{2}{\themod}$. Hence, comparing  \eqref{eq:monoidality_with_respect_to_pointwise_tensor_product-third_helper-2} and \eqref{eq:monoidality_with_respect_to_pointwise_tensor_product-third_helper-4} proves the claim.
\end{proof}

    \begin{proposition}
      \label{result:monoidality_with_respect_to_pointwise_tensor_product}
      With $\TfakesegrecohOC{\themod}{\context}$ as product coherence and with $\SidentityO{\segreunit}$ as unit coherence, the version of $\ThlfunctorOC{\themod}{\context}$ from Definition~\ref{definition:main_functor-plain_object_version} is a symmetric strong monoidal functor $\Sfromto{(\SfunctorcatX{\Sintegersnn}{\context})^{\Ssetmonoidalproduct  \themod}}{\SfunctorcatX{\Sintegersnn}{\context}}$ with respect to the pointwise\-/defined monoidal product $(\segreprod,\segrebraiding)$ of $(\Smonoidalproduct,\Sbraiding)$.
    \end{proposition}
    \begin{proof}
      This is the combined implication of Lem\-ma\-ta~\ref{result:monoidality_with_respect_to_pointwise_tensor_product-zeroth_helper}, \ref{result:monoidality_with_respect_to_pointwise_tensor_product-first_helper}, \ref{result:monoidality_with_respect_to_pointwise_tensor_product-second_helper}, and \ref{result:monoidality_with_respect_to_pointwise_tensor_product-third_helper}.
    \end{proof}
    Note that the monoidal unit $\segreunitmonoid$ of $\SmonfunctorcatX{\Sintegersnn}{\context}$ with respect to the Segre product is both commutative and freely generated in degree $1$ by the monoidal unit $\Smonoidalunit$ of $\context$.
    \begin{lemma}
      \label{result:strict_preservation_of_segre_unit_monoid}
        $\ThlfunctorOC{\themod}{\context}(\segreunitmonoid)=\segreunitmonoid$ and $\TenlargerOCX{\themod}{\context}{\segreunitmonoid}=\SidentityO{\segreunitmonoid}=\TuncollatorXX{\themod}{\context}{\segreunitmonoid}$.
      \end{lemma}
      \begin{proof}
        \newcommand{\GmultXZ}[2]{\Gmult^{(#1)}_{#2}}
        \renewcommand{\Gnumber}{p}
        If $(\Gobj,\Gmult)\Seqpd \segreunitmonoid$ and $(\newobj,\newmult)\Seqpd \ThlfunctorOC{\themod}{\context}(\segreunitmonoid)$, then $\newobj=\segreunit$ by Lem\-ma~\ref{result:monoidality_with_respect_to_pointwise_tensor_product-zeroth_helper} since $\Gobj=\segreunit$. By definition,  $\GmultXX{\GlengthI{1}}{\GlengthI{2}}=\SidentityO{\Smonoidalunit}$ for any elements $\GlengthI{1},\GlengthI{2}$  of $\Sintegersnn$. Thus,  $\bigotimes_{\Glayer=1}^{\themod}\GmultXX{\TllX{\themod}{\GlengthI{1}}{\Glayer}}{\TllX{\themod}{\GlengthI{2}}{\TlayerX{\Glayer-\GlengthI{1}}}}=(\SidentityO{\Smonoidalunit})^{\Smonoidalproduct\themod}=\SidentityO{\Smonoidalunit}$. Likewise, if $\auxtupleX{\Gpos}\Seqpd \GobjX{\TllX{\themod}{\GlengthI{\TsliceX{\Gpos}}}{\TlayerX{\Gpos}}}=\Smonoidalunit$ for any $\Gpos\in\SYnumbers{2\themod}$ then, $\SbraidingM{\auxtupleX{1},\ldots,\auxtupleX{\themod}}{\Twrperm{\themod}{\GlengthI{1}}}=\SbraidingM{\emptyset}{\SpermblockingX{(0,\ldots,0)}{\Twrperm{\themod}{\GlengthI{1}}}}=\SbraidingM{\emptyset}{\SidentityO{0}}=\SidentityO{\Smonoidalunit}$ by Re\-mark~\hyperref[result:main-lemma-symmetry-properties-operadicity]{\ref*{result:main-lemma-symmetry-properties}~\ref*{result:main-lemma-symmetry-properties-operadicity}}  since         $\SpermblockingX{(0,\ldots,0)}{\Twrperm{\themod}{\GlengthI{1}}}=\SidentityO{0}$. Hence,  $\newmultXX{\GlengthI{1}}{\GlengthI{2}}=\SidentityO{\Smonoidalunit}$. This proves in particular $\newmult=\Gmult$ and thus         $\ThlfunctorOC{\themod}{\context}(\segreunitmonoid)=\segreunitmonoid$. By induction it also shows that $\GmultXZ{\Gnumber}{\GlengthI{1},\ldots,\GlengthI{\Gnumber}}=\SidentityO{\Smonoidalunit}$ for any $\Gnumber\in\Sintegersnn$ and any elements $\GlengthI{1},\ldots,\GlengthI{\Gnumber}$ of $\Sintegersnn$. This recognition has two consequences. First,  it implies that $\TenlargerOCXD{\themod}{\context}{\segreunitmonoid}{\Glength}=\GmultXZ{\themod}{\TllX{\themod}{\Glength}{1},\ldots,\TllX{\themod}{\Glength}{\themod}}=\SidentityO{\Smonoidalunit}$ for any $\Glength\in\Sintegersnn$, which confirms $\TenlargerOCX{\themod}{\context}{\segreunitmonoid}=\SidentityO{\segreunitmonoid}$. Second, for any $\Glength\in\Sintegersnn$ it proves  that $\bigotimes_{\Glayer=1}^{\themod}\GmultXZ{\TllX{\themod}{\Glength}{\Glayer}}{1,\ldots,1}=\SidentityO{\Smonoidalunit}$ and $(\GmultXZ{\Glength}{1,\ldots,1})\SinverseP=\SidentityO{\Smonoidalunit}$. This allows the conclusion that $\TuncollatorXXX{\themod}{\context}{\segreunitmonoid}{\Glength}=\SbraidingM{\Smonoidalunit,\ldots,\Smonoidalunit}{\Ppseudounshuffle{\Glength}{\themod}}=\SbraidingM{\emptyset}{\SpermblockingX{0,\ldots,0}{\Ppseudounshuffle{\Glength}{\themod}}}=\SbraidingM{\emptyset}{\SidentityO{0}}=\SidentityO{\Smonoidalunit}$, by the same reasoning as before. Hence, also $\TuncollatorXX{\themod}{\context}{\segreunitmonoid}=\SidentityO{\segreunitmonoid}$.
      \end{proof}
The preceding lemma shows in particular that $\ThlfunctorOC{\themod}{\context}$ preserves ungraded augmentations.
    \begin{definition}

      For any two $\Sintegersnn$\-/graded monoid objects $\Gleftalias$ and $\Grightalias$ in $\context$ with underlying $\Sintegersnn$\-/graded $\context$\-/objects $\Gleftobj$ respectively $\Grightobj$ let $\TsegrecohOCM{\themod}{\context}{\Gleftalias,\Grightalias}$ be defined as $\TfakesegrecohOCM{\themod}{\context}{(\GleftobjI{\Glayer})_{\Glayer\in\Tcg},(\GrightobjI{\Glayer})_{\Glayer\in\Tcg}}$ where $\GleftobjI{\Glayer}=\Gleftobj$ and $\GrightobjI{\Glayer}=\Grightobj$ for any $\Glayer\in \Tcg$. 
    \end{definition}
    \begin{lemma}
      \label{result:wreath_permutations-segre_property}
      If $(2,\ldots,2)$ has $2\themod$ entries, then for any $\Glength\in\Sintegers$
      \begin{IEEEeqnarray*}{rCl}
        \IEEEeqnarraymulticol{3}{l}{
          (\Punshuffle{2}{2})^{\Smonoidalproduct \themod}\Scomposition \SpermblockingX{(2,\ldots,2)}{\Twrperm{\themod}{\Glength}}\Scomposition (\Punshuffle{2}{\themod})^{\Smonoidalproduct 2}
          }\\
\hspace{7em}          &=&\SpermblockingX{(2,\ldots,2)}{\Punshuffle{2}{\themod}}\Scomposition (\Twrperm{\themod}{\Glength})^{\Smonoidalproduct 2}\Scomposition\SpermblockingX{(\themod,\themod,\themod,\themod)}{\Punshuffle{2}{2}}.
      \end{IEEEeqnarray*}
    \end{lemma}
    \begin{proof}
      \newcommand{\myperm}{\sigma}
      \newcommand{\firstleft}{\GposI{1}^{\Sleft}}
      \newcommand{\secondleft}{\GposI{2}^{\Sleft}}
      \newcommand{\firstright}{\GposI{1}^{\Sright}}
      \newcommand{\secondright}{\GposI{2}^{\Sright}}
      \newcommand{\firstleftaux}{j_1^{\Sleft}}
      \newcommand{\secondleftaux}{j_2^{\Sleft}}
      \newcommand{\firstrightaux}{j_1^{\Sright}}
      \newcommand{\secondrightaux}{j_2^{\Sright}}
      It will be proved that both permutations map any  $\Gpos\in \SYnumbers{4\themod}$
      to
      \begin{IEEEeqnarray*}{rCl}
        \left(\TlayerX{\Glayer-\Skronecker{\Gslice}{2}\Glength}-1\right)4+(\TsliceX{\Glayer}-1)2+\Gslice,
      \end{IEEEeqnarray*}
      where $\Gslice\Seqpd \TsliceOX{\Gpos}{2\themod}$ and $\Glayer\Seqpd \TlayerOX{\Gpos}{2\themod}$.
      \par
      \emph{Step~1: Left-hand side.} First, it will be shown that the number $((\Punshuffle{2}{2})^{\Smonoidalproduct \themod}\Scomposition \SpermblockingX{(2,\ldots,2)}{\Twrperm{\themod}{\Glength}}\Scomposition (\Punshuffle{2}{\themod})^{\Smonoidalproduct 2})(\Gpos)$  is as asserted.
      \par 
      \emph{Step~1.1.}
      By Re\-marks~\ref{result:monoidal_product_of_permutations} and \ref{result:main-lemma-operad-helper-functions-constant-lengths}
      \begin{IEEEeqnarray*}{rCl}
        \firstleft\Seqpd (\Punshuffle{2}{\themod})^{\Smonoidalproduct 2}(\Gpos)
        &=&(\Gslice-1)2\themod+\PunshuffleX{2}{\themod}{\Glayer}\\
        &=&(\Gslice-1)2\themod+(\TlayerX{\Glayer}-1)2+ \TsliceX{\Glayer}\\
        &=&\left((\Gslice-1)\themod+\TlayerX{\Glayer}-1\right)2+\TsliceX{\Glayer}.
      \end{IEEEeqnarray*}
      Equivalently, $\TsliceOX{\firstleft}{2}=(\Gslice-1)\themod+\TlayerX{\Glayer}$ and $\TlayerOX{\firstleft}{2}=\TsliceX{\Glayer}$. Thus, if $\firstleftaux\Seqpd \TsliceOX{\firstleft}{2}$, then  $\TsliceX{\firstleftaux}=\Gslice$ and $\TlayerX{\firstleftaux}=\TlayerX{\Glayer}$.
      \par
      \emph{Step~1.2.} In particular, it follows from Step~1.1 that
      \begin{IEEEeqnarray*}{rCl}
        \Twrperm{\themod}{\Glength}(\firstleftaux)&=&\left(\TlayerX{\firstleftaux-\Skronecker{\TsliceX{\firstleftaux}}{2}\Glength}-1\right)2+\TsliceX{\firstleftaux}\\
        &=&\left(\TlayerX{\Glayer-\Skronecker{\Gslice}{2}\Glength}-1\right)2+\Gslice.
      \end{IEEEeqnarray*}
      Consequently, by another application of Re\-mark~\ref{result:main-lemma-operad-helper-functions-constant-lengths}
      \begin{IEEEeqnarray*}{rCl}
        \secondleft \Seqpd \SpermblockingXX{(2,\ldots,2)}{\Twrperm{\themod}{\Glength}}{\firstleft}
        &=&\left(\Twrperm{\themod}{\Glength}(\firstleftaux)-1\right)2+\TlayerOX{\firstleft}{2}\\
        &=&\left(\left(\TlayerX{\Glayer-\Skronecker{\Gslice}{2}\Glength}-1\right)2+\Gslice-1\right)2+\TsliceX{\Glayer}\\
      &=&\left(\TlayerX{\Glayer-\Skronecker{\Gslice}{2}\Glength}-1\right)4+\left(\Gslice-1\right)2+\TsliceX{\Glayer},  
    \end{IEEEeqnarray*}
    which is to say $\TsliceOX{\secondleft}{4}=\TlayerX{\Glayer-\Skronecker{\Gslice}{2}\Glength}$ and $\TlayerOX{\secondleft}{4}=\left(\Gslice-1\right)2+\TsliceX{\Glayer}$. Therefore, if $\secondleftaux\Seqpd \TlayerOX{\secondleft}{4}$, then $\TsliceOX{\secondleftaux}{2}=\Gslice$ and $\TlayerOX{\secondleftaux}{2}=\TsliceX{\Glayer}$.
    \par
    \emph{Step~1.3.} Applying the results of Step~1.2 yields
    \begin{IEEEeqnarray*}{rCl}
      \PunshuffleX{2}{2}{\secondleftaux}&=&(\TlayerOX{\secondleftaux}{2}-1)2+\TsliceOX{\secondleftaux}{2}\\
      &=&(\TsliceX{\Glayer}-1)2+\Gslice.
    \end{IEEEeqnarray*}
    Using Re\-mark~\ref{result:monoidal_product_of_permutations},    one concludes that 
    \begin{IEEEeqnarray*}{rCl}      (\Punshuffle{2}{2})^{\Smonoidalproduct\themod}(\secondleft)&=&(\TsliceOX{\secondleft}{4}-1)4+\PunshuffleX{2}{2}{\secondleftaux}\\
      &=&\left(\TlayerX{\Glayer-\Skronecker{\Gslice}{2}\Glength}-1\right)4+(\TsliceX{\Glayer}-1)2+\Gslice.
    \end{IEEEeqnarray*}
    This confirms the first half of the claim.
    \par
    \emph{Step~2: Right-hand side.} It remains to check that  $(\SpermblockingX{(2,\ldots,2)}{\Punshuffle{2}{\themod}}\Scomposition (\Twrperm{\themod}{\Glength})^{\Smonoidalproduct 2}\Scomposition\SpermblockingX{(\themod,\themod,\themod,\themod)}{\Punshuffle{2}{2}})(\Gpos)$ also has this value.
    \par
    \emph{Step~2.1.}  Re\-mark~\ref{result:main-lemma-quotient-remainder-functions-composition-rules} implies not just $\TsliceOX{\TsliceOX{\Gpos}{\themod}}{2}=\TsliceOX{\Gpos}{2\themod}=\Gslice$ but also $\TlayerOX{\TsliceOX{\Gpos}{\themod}}{2}=\TsliceOX{\TlayerOX{\Gpos}{2\themod}}{\themod}=\TsliceX{\Glayer}$. In particular,
    \begin{IEEEeqnarray*}{rCl}      \PunshuffleX{2}{2}{\TsliceX{\Gpos}}&=&\left(\TlayerOX{\TsliceX{\Gpos}}{2}-1\right)2+\TsliceOX{\TsliceX{\Gpos}}{2}\\
      &=&\left(\TsliceX{\Glayer}-1\right)2+\Gslice.
    \end{IEEEeqnarray*}
    Since also   $\TlayerOX{\Gpos}{\themod}=\TlayerX{\Glayer}$  by the same remark it follows
    \begin{IEEEeqnarray*}{rCl}
      \firstright\Seqpd \SpermblockingXX{(\themod,\themod,\themod,\themod)}{\Punshuffle{2}{2}}{\Gpos}&=&\left(\PunshuffleX{2}{2}{\TsliceX{\Gpos}}-1\right)\themod+\TlayerX{\Gpos}\\
      &=&\left(\left(\TsliceX{\Glayer}-1\right)2+\Gslice-1\right)\themod+\TlayerX{\Glayer}\\
      &=&\left(\TsliceX{\Glayer}-1\right)2\themod+\left(\Gslice-1\right)\themod+\TlayerX{\Glayer}.
    \end{IEEEeqnarray*}
    That is the same as saying $\TsliceOX{\firstright}{2\themod}=\TsliceX{\Glayer}$ and $\TlayerOX{\firstright}{2\themod}=(\Gslice-1)\themod+\TlayerX{\Glayer}$. Thus, if $\firstrightaux\Seqpd \TlayerOX{\firstright}{2\themod}$, then $\TsliceX{\firstrightaux}=\Gslice$ and  $\TlayerX{\firstrightaux}=\TlayerX{\Glayer}$.
    \par
    \emph{Step~2.2.} The results of Step~2.1 imply
    \begin{IEEEeqnarray*}{rCl}
      \Twrperm{\themod}{\Glength}(\firstrightaux)&=&\left(\TlayerX{\firstrightaux-\Skronecker{\TsliceX{\firstrightaux}}{2}\Glength}-1\right)2+\TsliceX{\firstrightaux}\\
      &=&\left(\TlayerX{\Glayer-\Skronecker{\Gslice}{2}\Glength}-1\right)2+\Gslice
    \end{IEEEeqnarray*}
    and thus
    \begin{IEEEeqnarray*}{rCl}
      \secondright\Seqpd (\Twrperm{\themod}{\Glength})^{\Smonoidalproduct 2}(\firstright)
      &=&(\TsliceOX{\firstright}{2\themod}-1)2\themod+\Twrperm{\themod}{\Glength}(\firstrightaux)\\
      &=&(\TsliceX{\Glayer}-1)2\themod+\left(\TlayerX{\Glayer-\Skronecker{\Gslice}{2}\Glength}-1\right)2+\Gslice\\
      &=&\left((\TsliceX{\Glayer}-1)\themod+\TlayerX{\Glayer-\Skronecker{\Gslice}{2}\Glength}-1\right)2+\Gslice.
    \end{IEEEeqnarray*}
    Equivalently, $\TsliceOX{\secondright}{2}=(\TsliceX{\Glayer}-1)\themod+\TlayerX{\Glayer-\Skronecker{\Gslice}{2}\Glength}$ and $\TlayerOX{\secondright}{2}=\Gslice$. If $\secondrightaux\Seqpd \TsliceOX{\secondright}{2}$, then $\TsliceX{\secondrightaux}=\TsliceX{\Glayer}$ and $\TlayerX{\secondrightaux}=\TlayerX{\Glayer-\Skronecker{\Gslice}{2}\Glength}$.
    \par
    \emph{Step~2.3.} It follows from Step~2.2 that in particular
    \begin{IEEEeqnarray*}{rCl}
      \PunshuffleX{2}{\themod}{\secondrightaux}&=&\left(\TlayerX{\secondrightaux}-1\right)2+\TsliceX{\secondrightaux}\\
      &=&\left(\TlayerX{\Glayer-\Skronecker{\Gslice}{2}\Glength}-1\right)2+\TsliceX{\Glayer}.
    \end{IEEEeqnarray*}
    In consequence,
    \begin{IEEEeqnarray*}{rCl}
      \SpermblockingXX{(2,\ldots,2)}{\Punshuffle{2}{\themod}}{\secondright}
      &=&\left(\PunshuffleX{2}{\themod}{\secondrightaux}-1\right)2+\TlayerOX{\secondright}{2}\\
      &=&\left(\left(\TlayerX{\Glayer-\Skronecker{\Gslice}{2}\Glength}-1\right)2+\TsliceX{\Glayer}-1\right)2+\Gslice\\
      &=&\left(\TlayerX{\Glayer-\Skronecker{\Gslice}{2}\Glength}-1\right)4+(\TsliceX{\Glayer}-1)2+\Gslice,
    \end{IEEEeqnarray*}
    which is what needed to be proved.
    \end{proof}
    \begin{proposition}
      \label{result:segre_monoidality}
      With   $\TsegrecohOC{\themod}{\context}$ as product coherence and the identity as unit coherence, $\ThlfunctorOC{\themod}{\context}$ is a symmetric strong monoidal endofunctor of $\SmonfunctorcatX{\Sintegersnn}{\context}$ with respect to the Segre product  $(\segreprod,\segrebraiding)$ of $(\Smonoidalproduct,\Sbraiding)$.
    \end{proposition}
    \begin{proof}
      \newcommand{\prodnewsymbol}{\bullet\hspace{-.5pt}\mybar}
      \newcommand{\prodnewalg}{\Galias^{\prodnewsymbol}}
      \newcommand{\prodnewobj}{\Gobj^{\prodnewsymbol}}
      \newcommand{\prodnewobjX}[1]{\prodnewobj_{#1}}
      \newcommand{\prodnewmult}{\Gmult^{\prodnewsymbol}}
      \newcommand{\prodnewmultXX}[2]{\prodnewmult_{#1,#2}}
      \newcommand{\prodnewunit}{\Gunit^{\prodnewsymbol}}
      \newcommand{\prodnewunitX}[1]{\prodnewunit_{#1}}
      \newcommand{\newprodsymbol}{\mybar\hspace{-.5pt}\bullet}
      \newcommand{\newprodalg}{\Galias^{\newprodsymbol}}
      \newcommand{\newprodobj}{\Gobj^{\newprodsymbol}}
      \newcommand{\newprodobjX}[1]{\newprodobj_{#1}}
      \newcommand{\newprodmult}{\Gmult^{\newprodsymbol}}
      \newcommand{\newprodmultXX}[2]{\newprodmult_{#1,#2}}
      \newcommand{\newprodunit}{\Gunit^{\newprodsymbol}}
      \newcommand{\newprodunitX}[1]{\newprodunit_{#1}}
      \newcommand{\leftlength}{\GlengthI{1}}
      \newcommand{\rightlength}{\GlengthI{2}}
      \newcommand{\prodsymbol}{\bullet}
      \newcommand{\prodalg}{\Galias^{\prodsymbol}}
      \newcommand{\prodobj}{\Gobj^{\prodsymbol}}
      \newcommand{\prodobjX}[1]{\prodobj_{#1}}
      \newcommand{\prodmult}{\Gmult^{\prodsymbol}}
      \newcommand{\prodmultXX}[2]{\prodmult_{#1,#2}}
      \newcommand{\produnit}{\Gunit^{\prodsymbol}}
      \newcommand{\produnitX}[1]{\produnit_{#1}}
      \newcommand{\newleftalias}{\Galias^{\mybar 1}}
      \newcommand{\newleftobj}{\Gobj^{\mybar 1}}
      \newcommand{\newleftobjX}[1]{\newleftobj_{#1}}
      \newcommand{\newleftmult}{\Gmult^{\mybar 1}}
      \newcommand{\newleftmultXX}[2]{\newleftmult_{#1,#2}}
      \newcommand{\newleftunit}{\Gunit^{\mybar 1}}
      \newcommand{\newleftunitX}[1]{\newleftunit_{#1}}
      \newcommand{\newrightalias}{\Galias^{\mybar 2}}
      \newcommand{\newrightobj}{\Gobj^{\mybar 2}}
      \newcommand{\newrightobjX}[1]{\newrightobj_{#1}}
      \newcommand{\newrightmult}{\Gmult^{\mybar 2}}
      \newcommand{\newrightmultXX}[2]{\newrightmult_{#1,#2}}
      \newcommand{\newrightunit}{\Gunit^{\mybar 2}}
      \newcommand{\newrightunitX}[1]{\newrightunit_{#1}}
      \newcommand{\GaliasI}[1]{\Galias^{#1}}
      \newcommand{\GobjI}[1]{\Gobj^{#1}}
      \newcommand{\GobjIX}[2]{\GobjI{#1}_{#2}}
      \newcommand{\GmultI}[1]{\Gmult^{#1}}
      \newcommand{\GmultIXX}[3]{\GmultI{#1}_{#2,#3}}
      \newcommand{\GunitI}[1]{\Gunit^{#1}}
      \newcommand{\GunitIX}[2]{\GunitI{#1}_{#2}}      
      \newcommand{\newaliasI}[1]{\Galias^{\mybar #1}}
      \newcommand{\newobjI}[1]{\Gobj^{\mybar #1}}
      \newcommand{\newobjIX}[2]{\newobjI{#1}_{#2}}
      \newcommand{\newmultI}[1]{\Gmult^{\mybar #1}}
      \newcommand{\newmultIXX}[3]{\newmultI{#1}_{#2,#3}}
      \newcommand{\newunitI}[1]{\Gunit^{\mybar #1}}
      \newcommand{\newunitIX}[2]{\newunitI{#1}_{#1}}      
      \newcommand{\helpertuplezero}{H}
      \newcommand{\helpertuplezeroX}[1]{\helpertuplezero_{#1}}
      \newcommand{\helpertupleone}{J}
      \newcommand{\helpertupleoneX}[1]{\helpertupleone_{#1}}
      \newcommand{\helpertupletwoI}[1]{X^{#1}}
      \newcommand{\helpertupletwoIX}[2]{\helpertupletwoI{#1}_{#2}}
      \newcommand{\helpertupletwo}{X}
      \newcommand{\helpertupletwoX}[1]{\helpertupletwo_{#1}}
      \newcommand{\helpertuplethree}{G}
      \newcommand{\helpertuplethreeX}[1]{\helpertuplethree_{#1}}
      \newcommand{\helpertuplefour}{F}
      \newcommand{\helpertuplefourX}[1]{\helpertuplefour_{#1}}
      \newcommand{\helpertuplefiveI}[1]{P^{#1}}
      \newcommand{\helpertuplefiveIX}[2]{\helpertuplefiveI{#1}_{#2}}
      \newcommand{\helpertuplefive}{P}
      \newcommand{\helpertuplefiveX}[1]{\helpertuplefive_{#1}}
      \newcommand{\helpertuplesix}{T}
      \newcommand{\helpertuplesixX}[1]{\helpertuplesix_{#1}}
      \newcommand{\helpertupleseven}{Q}
      \newcommand{\helpertuplesevenX}[1]{\helpertupleseven_{#1}}
      \newcommand{\helpertupleeight}{R}
      \newcommand{\helpertupleeightX}[1]{\helpertupleeight_{#1}}
      \newcommand{\helpertuplenineI}[1]{U^{#1}}
      \newcommand{\helpertuplenineIX}[2]{\helpertuplenineI{#1}_{#2}}
      \newcommand{\helpertuplenine}{U}
      \newcommand{\helpertuplenineX}[1]{\helpertuplenine_{#1}}
      By Pro\-po\-si\-tion~\ref{result:monoidality_with_respect_to_pointwise_tensor_product} the only
      claim that
      still needs proving is
      that the com\-po\-nents of
      $\TsegrecohOC{\themod}{\context}$ are morphisms of $\SmonfunctorcatX{\Sintegersnn}{\context}$. Let  $\Gleftalias=(\Gleftobj,\Gleftmult)$ and $\Grightalias=(\Grightobj,\Grightmult)$ be any  $\Sintegersnn$\-/graded monoid objects in $\context$, and let  $\GleftunitX{0}$,
      and $\GrightunitX{0}$ be the $0$\-/components of the units of $\Gleftalias$ and $\Grightalias$, respectively. Furthermore, let $\prodalg\Seqpd (\prodobj,\prodmult)\Seqpd \Gleftalias\segreprodX\Grightalias$ and let $\produnitX{0}$ be the $0$\-/component of the unit of $\prodalg$. Moreover, let $\newleftalias\Seqpd (\newleftobj,\newleftmult) \Seqpd\ThlfunctorOC{\themod}{\context}(\Gleftalias)$ and $\newrightalias\Seqpd(\newrightobj,\newrightmult)\Seqpd \ThlfunctorOC{\themod}{\context}(\Grightalias)$, and let $\newleftunitX{0}$ and $\newrightunitX{0}$ be the $0$\-/components of the units of $\newleftalias$ and $\newrightalias$, respectively. 
      In addition, let $\prodnewalg\Seqpd(\prodnewobj,\prodnewmult)\Seqpd \newleftalias\segreprodX\newrightalias$ and $\newprodalg\Seqpd(\newprodobj,\newprodmult)\Seqpd \ThlfunctorOC{\themod}{\context}(\prodalg)$, with $0$\-/components of the units given by $\prodnewunitX{0}$ and $\newprodunitX{0}$,   respectively. It will be shown that $\Gmorph\Seqpd\TsegrecohOCM{\themod}{\context}{\Gleftalias,\Grightalias}$ is a morphism $\Sfromto{\prodnewalg}{\newprodalg}$ of $\Sintegersnn$\-/graded monoid objects in $\context$. 
      \par
      \emph{Part~1: Multiplicativity.} First, it needs to be checked that for any elements $\leftlength,\rightlength$ of $\Sintegersnn$
      \begin{IEEEeqnarray*}{rCl}
        \newprodmultXX{\leftlength}{\rightlength}\Scomposition (\GmorphX{\leftlength}\Smonoidalproduct\GmorphX{\rightlength})=\GmorphX{\leftlength+\rightlength}\Scomposition \prodnewmultXX{\leftlength}{\rightlength}.\IEEEyesnumber\label{eq:segre-monoidality-0}
      \end{IEEEeqnarray*}
      \par
      \emph{Step~1.1: Formula for $\prodnewmultXX{\leftlength}{\rightlength}$.} The first auxiliary step consists in deriving a useful expression for $\prodnewmultXX{\leftlength}{\rightlength}$. If $\helpertuplezeroX{\Gcounter}\Seqpd \newobjIX{\TlayerOX{\Gcounter}{2}}{\GlengthI{\TsliceOX{\Gcounter}{2}}}=\bigotimes_{\Glayer=1}^{\themod}\GobjIX{\TlayerOX{\Gcounter}{2}}{\TllX{\themod}{\GlengthI{\TsliceOX{\Gcounter}{2}}}{\Glayer}}$ for any $\Gcounter\in\SYnumbers{4}$, then by Re\-mark~\hyperref[result:main-lemma-symmetry-properties-operadicity]{\ref*{result:main-lemma-symmetry-properties}~\ref*{result:main-lemma-symmetry-properties-operadicity}} 
      \begin{IEEEeqnarray*}{rCl}
        \SbraidingM{\helpertuplezero}{\Punshuffle{2}{2}}&=& \SbraidingM{\helpertupleone}{\SpermblockingX{(\themod,\themod,\themod,\themod)}{\Punshuffle{2}{2}}}, \IEEEyesnumber\label{eq:segre_monoidality-1}
      \end{IEEEeqnarray*}
      where $\helpertupleoneX{\Gpos}\Seqpd \GobjIX{\TlayerOX{\TsliceX{\Gpos}}{2}}{\TllX{\themod}{\GlengthI{\TsliceOX{\TsliceX{\Gpos}}{2}}}{\TlayerX{\Gpos}}}$ for any $\Gpos\in \SYnumbers{4\themod}$. Moreover, for any $\Gcounter\in\SYnumbers{2}$, if $\helpertupletwoIX{\Gcounter}{\Gpos}\Seqpd\GobjIX{\Gcounter}{\TllX{\themod}{\GlengthI{\TsliceX{\Gpos}}}{\TlayerX{\Gpos}}} $ for any $\Gpos\in \SYnumbers{2\themod}$, then for any $\Gcounter\in\SYnumbers{2}$ 
      \begin{IEEEeqnarray*}{rCl}
 \newmultIXX{\Gcounter}{\leftlength}{\rightlength}&=&\textstyle\left(\bigotimes_{\Glayer=1}^{\themod}\GmultIXX{\Gcounter}{\TllX{\themod}{\leftlength}{\Glayer}}{\TllX{\themod}{\rightlength}{\TlayerX{\Glayer-\leftlength}}}\right) \Scomposition \SbraidingM{\helpertupletwoI{\Gcounter}}{\Twrperm{\themod}{\leftlength}}       
\end{IEEEeqnarray*}
by the definition of $\newmultIXX{\Gcounter}{\leftlength}{\rightlength}$.
It follows that, if $\helpertupletwo$ is the concatenation of $\helpertupletwoI{1}$ and  $\helpertupletwoI{2}$, i.e., if $\helpertupletwoX{\Gpos}=\helpertupletwoIX{\TsliceOX{\Gpos}{2\themod}}{\TlayerOX{\Gpos}{2\themod}}=\GobjIX{\TsliceOX{\Gpos}{2\themod}}{\TllX{\themod}{\GlengthI{\TsliceX{\TlayerOX{\Gpos}{2\themod}}}}{\TlayerX{\TlayerOX{\Gpos}{2\themod}}}}$ for any $\Gpos\in\SYnumbers{4\themod}$, then 
\begin{IEEEeqnarray*}{rCl}
  \IEEEeqnarraymulticol{3}{l}{
    \textstyle  \bigotimes_{\Gcounter=1}^2 \newmultIXX{\Gcounter}{\leftlength}{\rightlength}
  }\\
  \hspace{2em}&=&\textstyle\bigotimes_{\Gcounter=1}^2\left(\left(\bigotimes_{\Glayer=1}^{\themod}\GmultIXX{\Gcounter}{\TllX{\themod}{\leftlength}{\Glayer}}{\TllX{\themod}{\rightlength}{\TlayerX{\Glayer-\leftlength}}}\right) \Scomposition \SbraidingM{\helpertupletwoI{\Gcounter}}{\Twrperm{\themod}{\leftlength}}       \right)\\
  &=&\textstyle\left(\bigotimes_{\Gpos=1}^{2\themod}\GmultIXX{\TsliceX{\Gpos}}{\TllX{\themod}{\leftlength}{\TlayerX{\Gpos}}}{\TllX{\themod}{\rightlength}{\TlayerX{\Gpos-\leftlength}}}\right)\Scomposition \SbraidingM{\helpertupletwo}{(\Twrperm{\themod}{\leftlength})^{\Smonoidalproduct 2}}\IEEEeqnarraynumspace\IEEEyesnumber\label{eq:segre_monoidality-2}
\end{IEEEeqnarray*}
by Re\-mark~\hyperref[result:main-lemma-symmetry-properties-monoidality]{\ref*{result:main-lemma-symmetry-properties}~\ref*{result:main-lemma-symmetry-properties-monoidality}}.
Furthermore, since $\helpertupletwoX{\Gpos}=\helpertupleoneX{(\SpermblockingX{(\themod,\themod,\themod,\themod)}{\Punshuffle{2}{2}})\SinverseP(\Gpos)}$ for any $\Gpos\in\SYnumbers{4\themod}$
\begin{IEEEeqnarray*}{rCl}
  \IEEEeqnarraymulticol{3}{l}{
    \SbraidingM{\helpertupletwo}{(\Twrperm{\themod}{\leftlength})^{\Smonoidalproduct 2}}\Scomposition\SbraidingM{\helpertupleone}{\SpermblockingX{(\themod,\themod,\themod,\themod)}{\Punshuffle{2}{2}}}
  }\\
  \hspace{9em}&=&\SbraidingM{\helpertupleone}{(\Twrperm{\themod}{\leftlength})^{\Smonoidalproduct 2}\Scomposition\SpermblockingX{(\themod,\themod,\themod,\themod)}{\Punshuffle{2}{2}}}\IEEEeqnarraynumspace\IEEEyesnumber\label{eq:segre_monoidality-3}
\end{IEEEeqnarray*}
according to Re\-mark~\hyperref[result:main-lemma-symmetry-properties-functoriality]{\ref*{result:main-lemma-symmetry-properties}~\ref*{result:main-lemma-symmetry-properties-functoriality}}.
      Inserting \eqref{eq:segre_monoidality-1} and \eqref{eq:segre_monoidality-2} into the definition of $\prodnewmultXX{\leftlength}{\rightlength}$ and using \eqref{eq:segre_monoidality-3} yields
      \begin{IEEEeqnarray*}{rCl}
        \prodnewmultXX{\leftlength}{\rightlength}&=&\textstyle\left(\bigotimes_{\Gcounter=1}^2 \newmultIXX{\Gcounter}{\leftlength}{\rightlength}\right)\Scomposition \SbraidingM{\helpertuplezero}{\Punshuffle{2}{2}}\\
        &=&\textstyle\left(\bigotimes_{\Gpos=1}^{2\themod}\GmultIXX{\TsliceX{\Gpos}}{\TllX{\themod}{\leftlength}{\TlayerX{\Gpos}}}{\TllX{\themod}{\rightlength}{\TlayerX{\Gpos-\leftlength}}}\right)\\
        &&\hspace{8em}{}\Scomposition \SbraidingM{\helpertupleone}{(\Twrperm{\themod}{\leftlength})^{\Smonoidalproduct 2}\Scomposition\SpermblockingX{(\themod,\themod,\themod,\themod)}{\Punshuffle{2}{2}}}.\IEEEeqnarraynumspace\IEEEyesnumber\label{eq:segre-monoidality-4}
      \end{IEEEeqnarray*}
      \par
      \emph{Step~1.2: Transforming the right-hand side.} With the expression for $\prodnewmultXX{\leftlength}{\rightlength}$ obtained in the  preceding step, it is now possible to rewrite the left-hand side of \eqref{eq:segre-monoidality-0}. If $\helpertuplesixX{\Gpos}\Seqpd \GobjIX{\TsliceX{\Gpos}}{\TllX{\themod}{\leftlength+\rightlength}{\TlayerX{\Gpos}}}$ for any $\Gpos\in\SYnumbers{2\themod}$, then $\GmorphX{\leftlength+\rightlength}=\SbraidingM{\helpertuplesix}{\Punshuffle{2}{\themod}}$ by definition. Since $\helpertuplesixX{\Gpos}$ is precisely the codomain of  $\GmultIXX{\TsliceX{\Gpos}}{\TllX{\themod}{\leftlength}{\TlayerX{\Gpos}}}{\TllX{\themod}{\rightlength}{\TlayerX{\Gpos-\leftlength}}}$ for any $\Gpos\in\SYnumbers{2\themod}$ Re\-mark~\hyperref[result:main-lemma-symmetry-properties-naturality]{\ref*{result:main-lemma-symmetry-properties}~\ref*{result:main-lemma-symmetry-properties-naturality}} implies
      \begin{IEEEeqnarray*}{rCl}
        \IEEEeqnarraymulticol{3}{l}{
          \textstyle        \SbraidingM{\helpertuplesix}{\Punshuffle{2}{\themod}}\Scomposition \left(\bigotimes_{\Gpos=1}^{2\themod}\GmultIXX{\TsliceX{\Gpos}}{\TllX{\themod}{\leftlength}{\TlayerX{\Gpos}}}{\TllX{\themod}{\rightlength}{\TlayerX{\Gpos-\leftlength}}}\right)
        }\\
        \hspace{3em}&=&\textstyle \left(\bigotimes_{\Gpos=1}^{2\themod}\GmultIXX{\TlayerOX{\Gpos}{2}}{\TllX{\themod}{\leftlength}{\TsliceOX{\Gpos}{2}}}{\TllX{\themod}{\rightlength}{\TlayerX{\TsliceOX{\Gpos}{2}-\leftlength}}}\right)\Scomposition \SbraidingM{\helpertupleseven}{\Punshuffle{2}{\themod}},\IEEEeqnarraynumspace\IEEEyesnumber\label{eq:segre-monoidality-9}
      \end{IEEEeqnarray*}
      where $\helpertuplesevenX{\Gpos}\Seqpd \bigotimes_{\Gcounter=1}^2\GobjIX{\TsliceX{\Gpos}}{\TllX{\themod}{\GlengthI{\Gcounter}}{\TlayerX{\Gpos}}}$ for any $\Gpos\in\SYnumbers{2\themod}$.
      \par
      Furthermore, if $\helpertupleeightX{\Gpos}\Seqpd \GobjIX{\TsliceX{\TsliceOX{\Gpos}{2}}}{\TllX{\themod}{\GlengthI{\TlayerOX{\Gpos}{2}}}{\TlayerX{\TsliceOX{\Gpos}{2}}}}$ for any $\Gpos\in\SYnumbers{4\themod}$, then
      \begin{IEEEeqnarray*}{rCl}
        \SbraidingM{\helpertupleseven}{\Punshuffle{2}{\themod}}=\SbraidingM{\helpertupleeight}{\SpermblockingX{(2,\ldots,2)}{\Punshuffle{2}{\themod}}}\IEEEyesnumber\label{eq:segre-monoidality-10}
      \end{IEEEeqnarray*}
      by Re\-mark~\hyperref[result:main-lemma-symmetry-properties-operadicity]{\ref*{result:main-lemma-symmetry-properties}~\ref*{result:main-lemma-symmetry-properties-operadicity}}.
      \par
      Moreover, since  $\helpertupleeightX{\Gpos}=\helpertupleoneX{((\Twrperm{\themod}{\leftlength})^{\Smonoidalproduct 2}\Scomposition\SpermblockingX{(\themod,\themod,\themod,\themod)}{\Punshuffle{2}{2}})\SinverseP(\Gpos)}$ for any $\Gpos\in\SYnumbers{4\themod}$ Re\-mark~\hyperref[result:main-lemma-symmetry-properties-functoriality]{\ref*{result:main-lemma-symmetry-properties}~\ref*{result:main-lemma-symmetry-properties-functoriality}} shows that
      \begin{IEEEeqnarray*}{rCl}
        \IEEEeqnarraymulticol{3}{l}{ \SbraidingM{\helpertupleeight}{\SpermblockingX{(2,\ldots,2)}{\Punshuffle{2}{\themod}}}\Scomposition \SbraidingM{\helpertupleone}{(\Twrperm{\themod}{\leftlength})^{\Smonoidalproduct 2}\Scomposition\SpermblockingX{(\themod,\themod,\themod,\themod)}{\Punshuffle{2}{2}}}
        }\\
\hspace{4em}        &=& \SbraidingM{\helpertupleone}{\SpermblockingX{(2,\ldots,2)}{\Punshuffle{2}{\themod}}\Scomposition(\Twrperm{\themod}{\leftlength})^{\Smonoidalproduct 2}\Scomposition\SpermblockingX{(\themod,\themod,\themod,\themod)}{\Punshuffle{2}{2}}}.\IEEEeqnarraynumspace\IEEEyesnumber\label{eq:segre-monoidality-11}
      \end{IEEEeqnarray*}
      \par
      By using \eqref{eq:segre-monoidality-9}, \eqref{eq:segre-monoidality-10},  and \eqref{eq:segre-monoidality-11}, it follows from \eqref{eq:segre-monoidality-4} that the right-hand side of \eqref{eq:segre-monoidality-0} can be written as
      \begin{IEEEeqnarray*}{rCl}
         \IEEEeqnarraymulticol{3}{l}{
           \GmorphX{\leftlength+\rightlength}\Scomposition \prodnewmultXX{\leftlength}{\rightlength}
         }\\
         \hspace{1em}&=&\textstyle\SbraidingM{\helpertuplesix}{\Punshuffle{2}{\themod}}\Scomposition\left(\bigotimes_{\Gpos=1}^{2\themod}\GmultIXX{\TsliceX{\Gpos}}{\TllX{\themod}{\leftlength}{\TlayerX{\Gpos}}}{\TllX{\themod}{\rightlength}{\TlayerX{\Gpos-\leftlength}}}\right)\\
         &&\hspace{8em}{}\Scomposition \SbraidingM{\helpertupleone}{(\Twrperm{\themod}{\leftlength})^{\Smonoidalproduct 2}\Scomposition\SpermblockingX{(\themod,\themod,\themod,\themod)}{\Punshuffle{2}{2}}}\\
         &=&\textstyle \left(\bigotimes_{\Gpos=1}^{2\themod}\GmultIXX{\TlayerOX{\Gpos}{2}}{\TllX{\themod}{\leftlength}{\TsliceOX{\Gpos}{2}}}{\TllX{\themod}{\rightlength}{\TlayerX{\TsliceOX{\Gpos}{2}-\leftlength}}}\right)\\
         &&\hspace{2em}{}\Scomposition \SbraidingM{\helpertupleone}{\SpermblockingX{(2,\ldots,2)}{\Punshuffle{2}{\themod}}\Scomposition(\Twrperm{\themod}{\leftlength})^{\Smonoidalproduct 2}\Scomposition\SpermblockingX{(\themod,\themod,\themod,\themod)}{\Punshuffle{2}{2}}}. \IEEEeqnarraynumspace\IEEEyesnumber\label{eq:segre-monoidality-12}
       \end{IEEEeqnarray*}
       \par
      \emph{Step~1.3: Formula for $\newprodmultXX{\leftlength}{\rightlength}$.} In order to repeat for the left\-/hand side of \eqref{eq:segre-monoidality-0} what has just been done for the right\-/hand one, the objective of the third step is to find a more helpful expression for $\newprodmultXX{\leftlength}{\rightlength}$. In the following, let $\helpertuplethreeX{\Gpos}\Seqpd \prodobjX{\TllX{\themod}{\GlengthI{\TsliceX{\Gpos}}}{\TlayerX{\Gpos}}}=\bigotimes_{\Gcounter=1}^2 \GobjIX{\Gcounter}{\TllX{\themod}{\GlengthI{\TsliceX{\Gpos}}}{\TlayerX{\Gpos}}}$ for any $\Gpos\in \SYnumbers{2\themod}$. If, moreover, $\helpertuplefourX{\Gpos}\Seqpd \GobjIX{\TlayerOX{\Gpos}{2}}{\TllX{\themod}{\GlengthI{\TsliceX{\TsliceOX{\Gpos}{2}}}}{\TlayerX{\TsliceOX{\Gpos}{2}}}}$ for any $\Gpos\in\SYnumbers{4\themod}$, then
      \begin{IEEEeqnarray*}{rCl}
        \SbraidingM{\helpertuplethree}{\Twrperm{\themod}{\leftlength}}=\SbraidingM{\helpertuplefour}{\SpermblockingX{(2,\ldots,2)}{\Twrperm{\themod}{\leftlength}}}\IEEEyesnumber\label{eq:segre-monoidality-5}
      \end{IEEEeqnarray*}
      by Re\-mark~\hyperref[result:main-lemma-symmetry-properties-operadicity]{\ref*{result:main-lemma-symmetry-properties}~\ref*{result:main-lemma-symmetry-properties-operadicity}}.
      \par
      For each $\Glayer\in \Tcg$, if $\helpertuplefiveIX{\Glayer}{\Gcounter}\Seqpd \GobjIX{\TlayerOX{\Gcounter}{2}}{\TllX{\themod}{\GlengthI{\TsliceOX{\Gcounter}{2}}}{\TlayerX{\Glayer-\Skronecker{\TsliceOX{\Gcounter}{2}}{2}\leftlength}}}$ for any $\Gcounter\in\SYnumbers{4}$, then      by definition 
      \begin{IEEEeqnarray*}{rCl}
        \IEEEeqnarraymulticol{3}{l}{ \prodmultXX{\TllX{\themod}{\leftlength}{\Glayer}}{\TllX{\themod}{\rightlength}{\TlayerX{\Glayer-\leftlength}}}
        }\\
        \hspace{5em}&=& \textstyle\left(\bigotimes_{\Gcounter=1}^{2}\GmultIXX{\Gcounter}{\TllX{\themod}{\leftlength}{\Glayer}}{\TllX{\themod}{\rightlength}{\TlayerX{\Glayer-\leftlength}}}\right)\Scomposition \SbraidingM{\helpertuplefiveI{\Glayer}}{\Punshuffle{2}{2}}.
      \end{IEEEeqnarray*}
      Consequently, if  $\helpertuplefive$ is the concatenation of $\helpertuplefiveI{1},\ldots,\helpertuplefiveI{\themod}$, meaning that $\helpertuplefiveX{\Gpos}\Seqpd \helpertuplefiveIX{\TsliceOX{\Gpos}{4}}{\TlayerOX{\Gpos}{4}}=\GobjIX{\TlayerOX{\TlayerOX{\Gpos}{4}}{2}}{\TllX{\themod}{\GlengthI{\TsliceOX{\TlayerOX{\Gpos}{4}}{2}}}{\TlayerX{\TsliceOX{\Gpos}{4}-\Skronecker{\TsliceOX{\TlayerOX{\Gpos}{4}}{2}}{2}\leftlength}}}$ for any $\Gpos\in\SYnumbers{4\themod}$, then Re\-mark~\hyperref[result:main-lemma-symmetry-properties-monoidality]{\ref*{result:main-lemma-symmetry-properties}~\ref*{result:main-lemma-symmetry-properties-monoidality}} implies
      \begin{IEEEeqnarray*}{rCl}
        \IEEEeqnarraymulticol{3}{l}{
          \textstyle\bigotimes_{\Glayer=1}^{\themod}\prodmultXX{\TllX{\themod}{\leftlength}{\Glayer}}{\TllX{\themod}{\rightlength}{\TlayerX{\Glayer-\leftlength}}}
        }\\
        \hspace{1em}        &=&\textstyle\bigotimes_{\Glayer=1}^{\themod}\left(\left(\bigotimes_{\Gcounter=1}^{2}\GmultIXX{\Gcounter}{\TllX{\themod}{\leftlength}{\Glayer}}{\TllX{\themod}{\rightlength}{\TlayerX{\Glayer-\leftlength}}}\right)\Scomposition \SbraidingM{\helpertuplefiveI{\Glayer}}{\Punshuffle{2}{2}}\right)\\
        &=&\textstyle \left(\bigotimes_{\Gpos=1}^{2\themod}\GmultIXX{\TlayerOX{\Gpos}{2}}{\TllX{\themod}{\leftlength}{\TsliceOX{\Gpos}{2}}}{\TllX{\themod}{\rightlength}{\TlayerX{\TsliceOX{\Gpos}{2}-\leftlength}}}\right)\Scomposition \SbraidingM{\helpertuplefive}{(\Punshuffle{2}{2})^{\Smonoidalproduct\themod}}. \IEEEeqnarraynumspace\IEEEyesnumber\label{eq:segre-monoidality-6}
      \end{IEEEeqnarray*}
      \par 
      Since, moreover, $\helpertuplefiveX{\Gpos}=\helpertuplefourX{(\SpermblockingX{(2,\ldots,2)}{\Twrperm{\themod}{\leftlength}})\SinverseP(\Gpos)}$ for any $\Gpos\in\SYnumbers{4\themod}$ Re\-mark~\hyperref[result:main-lemma-symmetry-properties-functoriality]{\ref*{result:main-lemma-symmetry-properties}~\ref*{result:main-lemma-symmetry-properties-functoriality}} gives
      \begin{IEEEeqnarray*}{rCl}
        \IEEEeqnarraymulticol{3}{l}{
          \SbraidingM{\helpertuplefive}{(\Punshuffle{2}{2})^{\Smonoidalproduct\themod}}\Scomposition \SbraidingM{\helpertuplefour}{\SpermblockingX{(2,\ldots,2)}{\Twrperm{\themod}{\leftlength}}}
        }\\
        \hspace{11em}&=&        \SbraidingM{\helpertuplefour}{(\Punshuffle{2}{2})^{\Smonoidalproduct\themod}\Scomposition
        \SpermblockingX{(2,\ldots,2)}{\Twrperm{\themod}{\leftlength}}}.\IEEEeqnarraynumspace\IEEEyesnumber\label{eq:segre-monoidality-7}
    \end{IEEEeqnarray*}
    \par 
    If \eqref{eq:segre-monoidality-5} and \eqref{eq:segre-monoidality-6}  are inserted into the definition of $\newprodmultXX{\leftlength}{\rightlength}$ and if \eqref{eq:segre-monoidality-7} is exploited, the result is that
    \begin{IEEEeqnarray*}{rCl}
      \newprodmultXX{\leftlength}{\rightlength}&=&\textstyle\left(\bigotimes_{\Glayer=1}^{\themod}\prodmultXX{\TllX{\themod}{\leftlength}{\Glayer}}{\TllX{\themod}{\rightlength}{\TlayerX{\Glayer-\leftlength}}}\right)\Scomposition\SbraidingM{\helpertuplethree}{\Twrperm{\themod}{\leftlength}}\\
      &=&\textstyle \left(\bigotimes_{\Gpos=1}^{2\themod}\GmultIXX{\TlayerOX{\Gpos}{2}}{\TllX{\themod}{\leftlength}{\TsliceOX{\Gpos}{2}}}{\TllX{\themod}{\rightlength}{\TlayerX{\TsliceOX{\Gpos}{2}-\leftlength}}}\right)\\
      &&\hspace{8em}{}\Scomposition\SbraidingM{\helpertuplefour}{(\Punshuffle{2}{2})^{\Smonoidalproduct\themod}\Scomposition
        \SpermblockingX{(2,\ldots,2)}{\Twrperm{\themod}{\leftlength}}}.\IEEEeqnarraynumspace\IEEEyesnumber\label{eq:segre-monoidality-8}
    \end{IEEEeqnarray*}
    \par
    \emph{Step~1.4: Transforming the left-hand side.} With the new expression for $\newprodmultXX{\leftlength}{\rightlength}$ at hand, the left\-/hand side of \eqref{eq:segre-monoidality-0} can be rewritten, similarly to how the right\-/hand side was before. For any $\Gcounter\in\SYnumbers{2}$, if $\helpertuplenineIX{\Gcounter}{\Gpos}\Seqpd \GobjIX{\TsliceX{\Gpos}}{\TllX{\themod}{\GlengthI{\Gcounter}}{\TlayerX{\Gpos}}}$ for any $\Gpos\in\SYnumbers{2\themod}$, then $\GmorphX{\GlengthI{\Gcounter}}=\SbraidingM{\helpertuplenineI{\Gcounter}}{\Punshuffle{2}{\themod}}$ by definition. Hence, if $\helpertuplenine$ is the concatenation of $\helpertuplenineI{1}$ and $\helpertuplenineI{2}$, i.e., if $\helpertuplenineX{\Gpos}\Seqpd \helpertuplenineIX{\TsliceOX{\Gpos}{2\themod}}{\TlayerOX{\Gpos}{2\themod}}=\GobjIX{\TsliceX{\TlayerOX{\Gpos}{2\themod}}}{\TllX{\themod}{\GlengthI{\TsliceOX{\Gpos}{2\themod}}}{\TlayerX{\TlayerOX{\Gpos}{2\themod}}}}$ for any $\Gpos\in\SYnumbers{4\themod}$, then by Re\-mark~\hyperref[result:main-lemma-symmetry-properties-monoidality]{\ref*{result:main-lemma-symmetry-properties}~\ref*{result:main-lemma-symmetry-properties-monoidality}}
    \begin{IEEEeqnarray*}{rCl}
      \GmorphX{\GlengthI{1}}\Smonoidalproduct\GmorphX{\GlengthI{2}}&=&\textstyle\bigotimes_{\Gcounter=1}^2\SbraidingM{\helpertuplenineI{\Gcounter}}{\Punshuffle{2}{\themod}}
      =\SbraidingM{\helpertuplenine}{(\Punshuffle{2}{\themod})^{\Smonoidalproduct 2}}. \IEEEyesnumber\label{eq:segre-monoidality-13}
    \end{IEEEeqnarray*}
    \par 
    Furthermore, since $\helpertuplefourX{\Gpos}=\helpertuplenineX{((\Punshuffle{2}{\themod})^{\Smonoidalproduct 2})\SinverseP(\Gpos)}$ for any $\Gpos\in \SYnumbers{4\themod}$ one infers, using  Re\-mark~\hyperref[result:main-lemma-symmetry-properties-functoriality]{\ref*{result:main-lemma-symmetry-properties}~\ref*{result:main-lemma-symmetry-properties-functoriality}}, that
    \begin{IEEEeqnarray*}{rCl}
      \IEEEeqnarraymulticol{3}{l}{
\SbraidingM{\helpertuplefour}{(\Punshuffle{2}{2})^{\Smonoidalproduct\themod}\Scomposition
  \SpermblockingX{(2,\ldots,2)}{\Twrperm{\themod}{\leftlength}}}\Scomposition       \SbraidingM{\helpertuplenine}{(\Punshuffle{2}{\themod})^{\Smonoidalproduct 2}}
}\\
\hspace{8em}&=&\SbraidingM{\helpertuplenine}{(\Punshuffle{2}{2})^{\Smonoidalproduct\themod}\Scomposition
  \SpermblockingX{(2,\ldots,2)}{\Twrperm{\themod}{\leftlength}}\Scomposition      (\Punshuffle{2}{\themod})^{\Smonoidalproduct 2}}. \IEEEeqnarraynumspace\IEEEyesnumber\label{eq:segre-monoidality-14}
\end{IEEEeqnarray*}
It follows from \eqref{eq:segre-monoidality-8}, \eqref{eq:segre-monoidality-13}, and \eqref{eq:segre-monoidality-14} that the left\-/hand side of \eqref{eq:segre-monoidality-0} is given by
\begin{IEEEeqnarray*}{rCl}
  \IEEEeqnarraymulticol{3}{l}{
    \newprodmultXX{\leftlength}{\rightlength}\Scomposition (\GmorphX{\GlengthI{1}}\Smonoidalproduct\GmorphX{\GlengthI{2}})
  }\\
  \hspace{1em}
      &=&\textstyle \left(\bigotimes_{\Gpos=1}^{2\themod}\GmultIXX{\TlayerOX{\Gpos}{2}}{\TllX{\themod}{\leftlength}{\TsliceOX{\Gpos}{2}}}{\TllX{\themod}{\rightlength}{\TlayerX{\TsliceOX{\Gpos}{2}-\leftlength}}}\right)\\
      &&\hspace{5em}{}\Scomposition\SbraidingM{\helpertuplenine}{(\Punshuffle{2}{2})^{\Smonoidalproduct\themod}\Scomposition
  \SpermblockingX{(2,\ldots,2)}{\Twrperm{\themod}{\leftlength}}\Scomposition      (\Punshuffle{2}{\themod})^{\Smonoidalproduct 2}}.\IEEEeqnarraynumspace\IEEEyesnumber\label{eq:segre-monoidality-15}
\end{IEEEeqnarray*}
    \par
    \emph{Step~1.5: Comparing both sides.} One can prove that $\helpertuplenine=\helpertupleone$. Moreover, $\SpermblockingX{(2,\ldots,2)}{\Punshuffle{2}{\themod}}\Scomposition(\Twrperm{\themod}{\leftlength})^{\Smonoidalproduct 2}\Scomposition\SpermblockingX{(\themod,\themod,\themod,\themod)}{\Punshuffle{2}{2}}=(\Punshuffle{2}{2})^{\Smonoidalproduct\themod}\Scomposition
  \SpermblockingX{(2,\ldots,2)}{\Twrperm{\themod}{\leftlength}}\Scomposition      (\Punshuffle{2}{\themod})^{\Smonoidalproduct 2}$ by Lem\-ma~\ref{result:wreath_permutations-segre_property}. Hence, \eqref{eq:segre-monoidality-0} follows by comparing \eqref{eq:segre-monoidality-12} and \eqref{eq:segre-monoidality-15}.
      \par
      \emph{Part~2: Unitality.} It also needs to be proved that $\newprodunitX{0}=\GmorphX{0}\Scomposition\prodnewunitX{0}$. On the one hand,
      \begin{IEEEeqnarray*}{rCl}
\textstyle       \newprodunitX{0}=(\produnitX{0})^{\Smonoidalproduct\themod}=(\GunitIX{1}{0}\Smonoidalproduct\GunitIX{2}{0})^{\Smonoidalproduct\themod}=\bigotimes_{\Gpos=1}^{2\themod} \GunitIX{\TlayerOX{\Gpos}{2}}{0} 
      \end{IEEEeqnarray*}
      by Lem\-ma~\hyperref[result:monoid_version-welldefinedness-object_level]{\ref*{result:monoid_version-welldefinedness}~\ref*{result:monoid_version-welldefinedness-object_level}}. On the other hand, by the same lemma,
      \begin{IEEEeqnarray*}{rCl}
\textstyle       \prodnewunitX{0}=\newunitIX{1}{0}\Smonoidalproduct\newunitIX{2}{0}=((\GunitIX{1}{0})^{\Smonoidalproduct\themod})\Smonoidalproduct((\GunitIX{2}{0})^{\Smonoidalproduct\themod})=\bigotimes_{\Gpos=1}^{2\themod} \GunitIX{\TsliceX{\Gpos}}{0}.
      \end{IEEEeqnarray*}
      Since $ \GobjIX{\TsliceX{\Gpos}}{\TllX{\themod}{0}{\TlayerX{\Gpos}}}=\GobjIX{\TsliceX{\Gpos}}{0}$ for any $\Gpos\in\SYnumbers{2\themod}$, the definition implies $\GmorphX{0}=\SbraidingM{\GobjIX{1}{0},\ldots,\GobjIX{1}{0},\GobjIX{2}{0},\ldots,\GobjIX{2}{0}}{\Punshuffle{2}{\themod}}$ by definition. Hence, by Re\-mark~\hyperref[result:main-lemma-symmetry-properties-naturality]{\ref*{result:main-lemma-symmetry-properties}~\ref*{result:main-lemma-symmetry-properties-naturality}}
      \begin{IEEEeqnarray*}{rCl}
        \GmorphX{0}\Scomposition\prodnewunitX{0}&=&\textstyle\SbraidingM{\GobjIX{1}{0},\ldots,\GobjIX{1}{0},\GobjIX{2}{0},\ldots,\GobjIX{2}{0}}{\Punshuffle{2}{\themod}}\Scomposition\left(\bigotimes_{\Gpos=1}^{2\themod} \GunitIX{\TsliceX{\Gpos}}{0}\right) 
        \\
        &=&\textstyle\left(\bigotimes_{\Gpos=1}^{2\themod} \GunitIX{\TlayerOX{\Gpos}{2}}{0}\right)\Scomposition \SbraidingM{\Smonoidalunit,\ldots,\Smonoidalunit}{\Punshuffle{2}{\themod}}\\
        &=&\newprodunitX{0},
      \end{IEEEeqnarray*}
      where the last step is justified since $\SbraidingM{\Smonoidalunit,\ldots,\Smonoidalunit}{\Punshuffle{2}{\themod}}=\SbraidingM{\emptyset}{\SpermblockingX{(0,\ldots,0)}{\Punshuffle{2}{\themod}}}=\SidentityO{\Smonoidalunit}$ by  Re\-mark~\hyperref[result:main-lemma-symmetry-properties-operadicity]{\ref*{result:main-lemma-symmetry-properties}~\ref*{result:main-lemma-symmetry-properties-operadicity}}. In conclusion, $\Gmorph$ is a morphism $\Sfromto{\prodnewalg}{\newprodalg}$. And, that is all that needed to be seen.
    \end{proof}
    \subsection{Effect on Segre bimonoid object}
    \label{division:monoidality_properties_of_the_endofunctors-segre_product-effect_on_segre_comonoids}
    \newcommand{\Gcomult}{\Delta}
    \newcommand{\GcomultX}[1]{\Gcomult_{#1}}
    \newcommand{\Gcounit}{\varepsilon}
    \newcommand{\GcounitX}[1]{\Gcounit_{#1}}    
    The results of the preceding section make it possible to extend $\ThlfunctorOC{\themod}{\context}$ to an endofunctor of the category of Segre bimonoid objects in any symmetric monoidal category $\context$ for each $\themod\in\Sintegersp$. 
    \subsubsection{Segre bimonoid objects}
    In this article, comonoid objects in the monoidal category formed by $\SmonfunctorcatX{\Sintegersnn}{\context}$ under the Segre product $\segreprod$ are called \emph{Segre bimonoid objects} in $\context$. Explicitly, a Segre bimonoid object in $\context$ is an $\Sintegersnn$\-/graded monoid object $\Galias=(\Gobj,\Gmult)$ in $\context$ additionally equipped with a family of morphisms $\Sxfromto{\GcomultX{\Glength}}{\GobjX{\Glength}}{\GobjX{\Glength}\Smonoidalproduct\GobjX{\Glength}}$ of $\context$ indexed by the elements $\Glength$ of $\Sintegersnn$ with the following properties.
    \begin{itemize}
    \item $\GcomultX{\Glength}\Scomposition (\GcomultX{\Glength}\Smonoidalproduct\SidentityO{\GobjX{\Glength}})=\GcomultX{\Glength}\Scomposition (\SidentityO{\GobjX{\Glength}}\Smonoidalproduct\GcomultX{\Glength})$ for any $\Glength\in\Sintegersnn$.
    \item There is a (necessarily unique) family of morphisms $\Sxfromto{\GcounitX{\Glength}}{\GobjX{\Glength}}{\Smonoidalunit}$ of $\context$ indexed by $\Glength\in\Sintegersnn$ such that $\GcomultX{\Glength}\Scomposition (\GcounitX{\Glength}\Smonoidalproduct\SidentityO{\GobjX{\Glength}})=\SidentityO{\GobjX{\Glength}}=\GcomultX{\Glength}\Scomposition (\SidentityO{\GobjX{\Glength}}\Smonoidalproduct\GcounitX{\Glength})$ for all $\Glength\in\Sintegersnn$.
    \item $(\GmultXX{\GlengthI{1}}{\GlengthI{2}}\Smonoidalproduct\GmultXX{\GlengthI{1}}{\GlengthI{2}})\Scomposition(\SidentityO{\GobjX{\GlengthI{1}}}\Smonoidalproduct\SbraidingO{\GobjX{\GlengthI{1}}}{\GobjX{\GlengthI{2}}}\Smonoidalproduct\SidentityO{\GobjX{\GlengthI{2}}}) \Scomposition(\GcomultX{\GlengthI{1}}\Smonoidalproduct\GcomultX{\GlengthI{2}})=\GcomultX{\GlengthI{1}+\GlengthI{2}}\Scomposition \GmultXX{\GlengthI{1}}{\GlengthI{2}}$ for any elements $\GlengthI{1},\GlengthI{2}$ of $\Sintegersnn$.
    \item $\GcomultX{0}\Scomposition\GunitX{0}=\GunitX{0}\Smonoidalproduct\GunitX{0}$, where $\GunitX{0}$ is the $0$\-/component of the unit of $\Galias$.
    \item $\GcounitX{\GlengthI{1}+\GlengthI{2}}\Scomposition\GmultXX{\GlengthI{1}}{\GlengthI{2}}=\GcounitX{\GlengthI{1}}\Smonoidalproduct\GcounitX{\GlengthI{2}}$ for any elements $\GlengthI{1},\GlengthI{2}$ of $\Sintegersnn$.
    \item $\GcounitX{0}\Scomposition \GunitX{0}=\SidentityO{\Smonoidalunit}$.
    \end{itemize}
    In particular, $(\GobjX{\Glength},\GcomultX{\Glength})$ is a comonoid object in $\context$  with counit $\GcounitX{\Glength}$ for each $\Glength\in\Sintegersnn$. In  fact, a comonoid with respect to the Segre product is equivalently an $\Sintegersnn$\-/graded monoid object in the monoidal category of comonoid objects in $\context$.
    \par
    If $\context$ admits countable coproducts distributed over by $\Smonoidalproduct$, then the base change $(\coprodmakerC{\context}(\Gobj),\coprodmakerC{\context}(\Gmult)\Scomposition \SmonoidalfunctorcoherenceCO{(\coprodmakerC{\context})}{\Gobj,\Gobj})$ of $\Galias$ by $\coprodmakerC{\context}$ can be turned into a bimonoid object in $\context$. That is because $\coprodmakerC{\context}$ is an oplax monoidal functor $\Sfromto{\SfunctorcatX{\Sintegersnn}{\context}}{\context}$ with respect to the pointwise\-/defined monoidal product $\segreprod$  of $\Smonoidalproduct$. The comultiplication is the unique morphism $\Sxfromto{\Gcomult}{\coprodmakerC{\context}(\Gobj)}{\coprodmakerC{\context}(\Gobj)\Smonoidalproduct\coprodmakerC{\context}(\Gobj)}$ with $\Gcomult\Scomposition\coprodmakercoprojX{\Gobj}{\Glength}=(\coprodmakercoprojX{\Gobj}{\Glength}\Smonoidalproduct\coprodmakercoprojX{\Gobj}{\Glength})\Scomposition\GcomultX{\Glength}$ for any $\Glength\in \Sintegersnn$. The counit is then $\Sxfromto{\Gcounit}{\coprodmakerC{\context}(\Gobj)}{\Smonoidalunit}$ with $\Gcounit\Scomposition\coprodmakercoprojX{\Gobj}{\Glength}=\GcounitX{\Glength}$ for any $\Glength\in \Sintegersnn$.
    \subsubsection{Extending the endofunctors}
    For any $\themod\in\Sintegersp$ the fact that $\ThlfunctorOC{\themod}{\context}$ is a strong monoidal endofunctor of $\SmonfunctorcatX{\Sintegersnn}{\context}$ with respect to $\segreprod$ means that it can be extended to an endofunctor of the category of Segre bimonoid objects in $\context$. For a Segre bimonoid object $(\Galias,\Gcomult)$ in $\context$ the $\Sintegersnn$\-/graded monoid object $\ThlfunctorOC{\themod}{\context}(\Galias)$ in $\context$ is a Segre bimonoid object in $\context$ if equipped with $\TsegrecohOCM{\themod}{\context}{\Galias,\Galias}\SinverseP\Scomposition\ThlfunctorOC{\themod}{\context}(\Gcomult)$ as comultiplication. Consequently, if $\coprodmakerC{\context}$ exists as a strong monoidal functor, $\ThlfunctorOC{\themod}{\context}$ effectively becomes an operation on the  bimonoid objects in $\context$ which are  images of Segre bimonoid objects in $\context$ under the push\-/forward by $\coprodmakerC{\context}$.
  }

\subsection{Effect on N-complexes of graded module objects}
    \label{division:effect_on_ncomplexes_of_graded_module_objects}  
  {
    \newcommand{\nullity}{L}    
    \newcommand{\Galias}{\mathcal{A}}
    \newcommand{\newalias}{\Galias'}    
    \newcommand{\Gobj}{A}        
    \newcommand{\GobjX}[1]{\Gobj_{#1}}        
      \newcommand{\newobj}{\Gobj'}
      \newcommand{\newobjX}[1]{\newobj_{#1}}
      \newcommand{\Gmult}{m}
      \newcommand{\GmultX}[1]{\Gmult_{#1}}
      \newcommand{\GmultXX}[2]{\Gmult_{#1,#2}}
      \newcommand{\newmult}{\Gmult'}
      \newcommand{\newmultX}[1]{\newmult_{#1}}
      \newcommand{\newmultXX}[2]{\newmult_{#1,#2}}
      \newcommand{\Gunit}{e}
      \newcommand{\GunitX}[1]{\Gunit_{#1}}
      \newcommand{\newunit}{\Gunit'}
      \newcommand{\newunitX}[1]{\newunit_{#1}}
    \newcommand{\Gdiff}{d}
    \newcommand{\GdiffO}[1]{\Gdiff_{#1}}
    \newcommand{\GdiffOX}[2]{(\Gdiff_{#1})_{#2}}
    \newcommand{\Gmod}{\mathcal{P}}
    \newcommand{\GmodO}[1]{\Gmod_{#1}}
    \newcommand{\GmodOX}[2]{(\Gmod_{#1})_{#2}}
    \newcommand{\Gmodobj}{P}
    \newcommand{\GmodobjX}[1]{\Gmodobj_{#1}}    
    \newcommand{\GmodobjO}[1]{\Gmodobj_{#1}}
    \newcommand{\GmodobjOX}[2]{(\Gmodobj_{#1})_{#2}}
    \newcommand{\newdiff}{\Gdiff'}
    \newcommand{\newdiffO}[1]{\newdiff_{#1}}
    \newcommand{\newdiffOX}[2]{(\newdiff_{#1})_{#2}}
    \newcommand{\newmod}{\Gmod'}
    \newcommand{\newmodO}[1]{\newmod_{#1}}
    \newcommand{\newmodOX}[2]{(\newmod_{#1})_{#2}}
    \newcommand{\newmodobj}{\Gmodobj'}
    \newcommand{\newmodobjO}[1]{\newmodobj_{#1}}
    \newcommand{\newmodobjOX}[2]{(\newmodobj_{#1})_{#2}}
    \newcommand{\Gaction}{g}
    \newcommand{\GactionX}[1]{\Gaction_{#1}}
    \newcommand{\GactionXX}[2]{\Gaction_{#1,#2}}
    \newcommand{\GactionO}[1]{\Gaction_{#1}}
    \newcommand{\GactionOX}[2]{(\Gaction_{#1})_{#2}}
    \newcommand{\GactionOXX}[3]{(\Gaction_{#1})_{#2,#3}}
    \newcommand{\newaction}{\Gaction'}
    \newcommand{\newactionO}[1]{\newaction_{#1}}
    \newcommand{\newactionOX}[2]{(\newaction_{#1})_{#2}}
    \newcommand{\newactionOXX}[3]{(\newaction_{#1})_{#2,#3}}
    \newcommand{\Gorder}{p}
    \newcommand{\leftlength}{\GlengthI{1}}
    \newcommand{\rightlength}{\GlengthI{2}}
    \newcommand{\dummytuple}{X}
    \newcommand{\dummytupleX}[1]{\dummytuple_{#1}}
    \newcommand{\Gaugmentation}{\varepsilon}
    \newcommand{\Gtrivialmonoid}{\dayunitmonoid_{\Gaugmentation}}    
    \newcommand{\newaugmentation}{\Gaugmentation'}
    \newcommand{\newtrivialmonoid}{\dayunitmonoid_{\newaugmentation}}
    \newcommand{\Ganyobj}{X}
    If a symmetric monoidal category $\context$ has a zero object which is preserved by $(\Sargph)\Smonoidalproduct\Ganyobj$ for any object $\Ganyobj$ of $\context$, then for any $\Sintegersnn$\-/graded monoid object $\Galias$ in $\context$ the category $\SmodulefunctorcatX{\Sintegersnn}{\Galias}{\Sintegersnn}$ of $\Sintegersnn$\-/graded right $\Galias$\-/module objects in $\context$ also has a zero object. Thus, it makes sense to speak about chain complexes or, more generally, N-complexes in $\SmodulefunctorcatX{\Sintegersnn}{\Galias}{\Sintegersnn}$.
Moreover, it can be seen that the module version $\ThlfunctorOCO{\themod}{\context}{\Galias}$ of the construction  discussed in Section~\ref{division:the_construction-definition} then preserves zero objects.  Thus, the diagonal restriction of $\ThlfunctorOCO{\themod}{\context}{\Galias}$ can be applied to a chain complex in $\SmodulefunctorcatX{\Sintegersnn}{\Galias}{\Sintegersnn}$ in order to produce a chain complex in $\SmodulefunctorcatX{\Sintegersnn}{\ThlfunctorOC{\themod}{\context}(\Galias)}{\Sintegersnn}$. If, however, one is willing to accept a generalized chain complex as a result (or in fact as input) there is a more subtle construction.
    \subsubsection{Motivation}
    {
  \newcommand{\goodset}[1]{C^{(#1)}}
  \newcommand{\goodlayer}[2]{C^{(#1)}_{#2}}
  \newcommand{\anynumber}{p}
  \newcommand{\algset}{I_{\GlengthI{2}}}    
  \newcommand{\smallset}{I_{\anynumber}}
      \newcommand{\postsmallset}{I_{\anynumber-1}}  
      \newcommand{\largeset}{I_{\Glength}}
      \newcommand{\leftset}{I_{\GlengthI{1}}}
      \newcommand{\sumset}{I_{\GlengthI{1}+\GlengthI{2}}}            
  The analogy with the relationship between intervals in $\Sintegers$ and $\Sintegers\Ssetmonoidalproduct\Tcg$  from Sec\-tion~\ref{division:the_construction-the_modular_arithmetic_in_the_definition} can be extended to motivate the construction.
  Once more, in a discrete totally ordered set without endpoints a family of finite intervals with common minimal elements is considered. For each $\Glength\in\Sintegersnn$ let $\largeset$ be the interval with $\Glength$ elements. For any $\Gorder\in\Sintegersnn$ and $\Glength\in\Sintegersnn$ then the inclusion    $\smallset\subseteq\largeset$ holds. Concretely, if $\Sintegers$ is the totally ordered set in question and the common minimum is $1$, then $\SYnumbers{\Gorder}\subseteq \SYnumbers{\Glength}$.
\begin{IEEEeqnarray*}{rCl}
       \begin{tikzpicture}
        \def\YTboxsize{0.6cm}
        \tikzset{YTbox/.style={fill=white, draw=black}}
        \tikzset{YTentry/.style={text width=\YTboxsize, align=center, inner sep=0pt, minimum height=\YTboxsize, anchor=south west}}
        \tikzset{YTnumber/.style={text width={.5*\YTboxsize}, align=center, inner sep=0pt, minimum height={.5*\YTboxsize}, anchor=south west, gray}}
        \tikzset{hom/.style={pattern = north east lines, pattern color = black}}
        \draw [YTbox, hom] ({0.0*\YTboxsize},{0.0*\YTboxsize}) rectangle +({1.0*\YTboxsize},{1.0*\YTboxsize});
        \draw [thick, loosely dotted] ({1.375*\YTboxsize},{0.5*\YTboxsize}) to ({2.625*\YTboxsize},{0.5*\YTboxsize});
        \draw [YTbox, hom] ({3.0*\YTboxsize},{0.0*\YTboxsize}) rectangle +({1.0*\YTboxsize},{1.0*\YTboxsize});
        \draw [YTbox] ({4.0*\YTboxsize},{0.0*\YTboxsize}) rectangle +({1.0*\YTboxsize},{1.0*\YTboxsize});
        \draw [thick, loosely dotted] ({5.375*\YTboxsize},{0.5*\YTboxsize}) to ({6.625*\YTboxsize},{0.5*\YTboxsize});
        \draw [YTbox] ({7.0*\YTboxsize},{0.0*\YTboxsize}) rectangle +({1.0*\YTboxsize},{1.0*\YTboxsize});        
        \node at ({0.5*\YTboxsize},{-0.3*\YTboxsize}) {$\scriptscriptstyle 1$};
        \node at ({3.5*\YTboxsize},{-0.3*\YTboxsize}) {$\scriptscriptstyle \Gorder$};
        \node at ({7.5*\YTboxsize},{-0.3*\YTboxsize}) {$\scriptscriptstyle \Glength$};
\end{tikzpicture}
\end{IEEEeqnarray*}
If the interval in $\Sintegers\Ssetmonoidalproduct\Tcg$ of size $\anynumber$ with minimum $(1,1)$ is denoted by $\goodset{\anynumber}$, as in Section~\ref{division:the_construction-the_modular_arithmetic_in_the_definition}, then likewise $\goodset{\Gorder}\subseteq\goodset{\Glength}$. 
    \begin{IEEEeqnarray*}{rCl}
        \begin{tikzpicture}[baseline=.3cm-\MathAxis]
        \def\YTboxsize{0.6cm}
        \tikzset{YTbox/.style={fill=white, draw=black}}
        \tikzset{YTentry/.style={text width=\YTboxsize, align=center, inner sep=0pt, minimum height=\YTboxsize, anchor=south west}}
        \tikzset{hom/.style={pattern = north east lines, pattern color = black}}        
        \draw [YTbox, hom] ({0.0*\YTboxsize},{0.0*\YTboxsize}) rectangle +({1.0*\YTboxsize},{1.0*\YTboxsize});
        \draw [YTbox, hom] ({0.0*\YTboxsize},{3.0*\YTboxsize}) rectangle +({1.0*\YTboxsize},{1.0*\YTboxsize});
        \draw [YTbox, hom] ({0.0*\YTboxsize},{4.0*\YTboxsize}) rectangle +({1.0*\YTboxsize},{1.0*\YTboxsize});
        \draw [YTbox, hom] ({0.0*\YTboxsize},{7.0*\YTboxsize}) rectangle +({1.0*\YTboxsize},{1.0*\YTboxsize});
        \draw [YTbox, hom] ({0.0*\YTboxsize},{8.0*\YTboxsize}) rectangle +({1.0*\YTboxsize},{1.0*\YTboxsize});
        \draw [YTbox, hom] ({0.0*\YTboxsize},{11.0*\YTboxsize}) rectangle +({1.0*\YTboxsize},{1.0*\YTboxsize});        
        \draw [YTbox, hom] ({3.0*\YTboxsize},{0.0*\YTboxsize}) rectangle +({1.0*\YTboxsize},{1.0*\YTboxsize});
        \draw [YTbox, hom] ({3.0*\YTboxsize},{3.0*\YTboxsize}) rectangle +({1.0*\YTboxsize},{1.0*\YTboxsize});
        \draw [YTbox, hom] ({3.0*\YTboxsize},{4.0*\YTboxsize}) rectangle +({1.0*\YTboxsize},{1.0*\YTboxsize});
        \draw [YTbox, hom] ({3.0*\YTboxsize},{7.0*\YTboxsize}) rectangle +({1.0*\YTboxsize},{1.0*\YTboxsize});
        \draw [YTbox, hom] ({3.0*\YTboxsize},{8.0*\YTboxsize}) rectangle +({1.0*\YTboxsize},{1.0*\YTboxsize});
        \draw [YTbox, hom] ({3.0*\YTboxsize},{11.0*\YTboxsize}) rectangle +({1.0*\YTboxsize},{1.0*\YTboxsize});                
        \draw [YTbox, hom] ({4.0*\YTboxsize},{0.0*\YTboxsize}) rectangle +({1.0*\YTboxsize},{1.0*\YTboxsize});
        \draw [YTbox, hom] ({4.0*\YTboxsize},{3.0*\YTboxsize}) rectangle +({1.0*\YTboxsize},{1.0*\YTboxsize});
        \draw [YTbox] ({4.0*\YTboxsize},{4.0*\YTboxsize}) rectangle +({1.0*\YTboxsize},{1.0*\YTboxsize});
        \draw [YTbox] ({4.0*\YTboxsize},{7.0*\YTboxsize}) rectangle +({1.0*\YTboxsize},{1.0*\YTboxsize});
        \draw [YTbox] ({4.0*\YTboxsize},{8.0*\YTboxsize}) rectangle +({1.0*\YTboxsize},{1.0*\YTboxsize});
        \draw [YTbox] ({4.0*\YTboxsize},{11.0*\YTboxsize}) rectangle +({1.0*\YTboxsize},{1.0*\YTboxsize});
        \draw [YTbox] ({5.0*\YTboxsize},{0.0*\YTboxsize}) rectangle +({1.0*\YTboxsize},{1.0*\YTboxsize});
        \draw [YTbox] ({5.0*\YTboxsize},{3.0*\YTboxsize}) rectangle +({1.0*\YTboxsize},{1.0*\YTboxsize});
        \draw [YTbox] ({5.0*\YTboxsize},{4.0*\YTboxsize}) rectangle +({1.0*\YTboxsize},{1.0*\YTboxsize});
        \draw [YTbox] ({5.0*\YTboxsize},{7.0*\YTboxsize}) rectangle +({1.0*\YTboxsize},{1.0*\YTboxsize});
        \draw [YTbox] ({5.0*\YTboxsize},{8.0*\YTboxsize}) rectangle +({1.0*\YTboxsize},{1.0*\YTboxsize});
        \draw [YTbox] ({5.0*\YTboxsize},{11.0*\YTboxsize}) rectangle +({1.0*\YTboxsize},{1.0*\YTboxsize});
        \draw [YTbox] ({8.0*\YTboxsize},{0.0*\YTboxsize}) rectangle +({1.0*\YTboxsize},{1.0*\YTboxsize});
        \draw [YTbox] ({8.0*\YTboxsize},{3.0*\YTboxsize}) rectangle +({1.0*\YTboxsize},{1.0*\YTboxsize});
        \draw [YTbox] ({8.0*\YTboxsize},{4.0*\YTboxsize}) rectangle +({1.0*\YTboxsize},{1.0*\YTboxsize});
        \draw [YTbox] ({8.0*\YTboxsize},{7.0*\YTboxsize}) rectangle +({1.0*\YTboxsize},{1.0*\YTboxsize});
        \draw [YTbox] ({8.0*\YTboxsize},{8.0*\YTboxsize}) rectangle +({1.0*\YTboxsize},{1.0*\YTboxsize});
        \draw [YTbox] ({8.0*\YTboxsize},{11.0*\YTboxsize}) rectangle +({1.0*\YTboxsize},{1.0*\YTboxsize});
        \draw [YTbox] ({9.0*\YTboxsize},{0.0*\YTboxsize}) rectangle +({1.0*\YTboxsize},{1.0*\YTboxsize});
        \draw [YTbox] ({9.0*\YTboxsize},{3.0*\YTboxsize}) rectangle +({1.0*\YTboxsize},{1.0*\YTboxsize});
        \draw [YTbox] ({9.0*\YTboxsize},{4.0*\YTboxsize}) rectangle +({1.0*\YTboxsize},{1.0*\YTboxsize});
        \draw [YTbox] ({9.0*\YTboxsize},{7.0*\YTboxsize}) rectangle +({1.0*\YTboxsize},{1.0*\YTboxsize});
        \draw[loosely dotted, thick] ({1.25*\YTboxsize},{.5*\YTboxsize}) to ({2.75*\YTboxsize},{.5*\YTboxsize});
        \draw[loosely dotted, thick] ({1.25*\YTboxsize},{3.5*\YTboxsize}) to ({2.75*\YTboxsize},{3.5*\YTboxsize});
        \draw[loosely dotted, thick] ({1.25*\YTboxsize},{4.5*\YTboxsize}) to ({2.75*\YTboxsize},{4.5*\YTboxsize});
        \draw[loosely dotted, thick] ({1.25*\YTboxsize},{7.5*\YTboxsize}) to ({2.75*\YTboxsize},{7.5*\YTboxsize});
        \draw[loosely dotted, thick] ({1.25*\YTboxsize},{8.5*\YTboxsize}) to ({2.75*\YTboxsize},{8.5*\YTboxsize});
        \draw[loosely dotted, thick] ({1.25*\YTboxsize},{11.5*\YTboxsize}) to ({2.75*\YTboxsize},{11.5*\YTboxsize});
        \draw[loosely dotted, thick] ({6.25*\YTboxsize},{.5*\YTboxsize}) to ({7.75*\YTboxsize},{.5*\YTboxsize});
        \draw[loosely dotted, thick] ({6.25*\YTboxsize},{3.5*\YTboxsize}) to ({7.75*\YTboxsize},{3.5*\YTboxsize});
        \draw[loosely dotted, thick] ({6.25*\YTboxsize},{4.5*\YTboxsize}) to ({7.75*\YTboxsize},{4.5*\YTboxsize});
        \draw[loosely dotted, thick] ({6.25*\YTboxsize},{7.5*\YTboxsize}) to ({7.75*\YTboxsize},{7.5*\YTboxsize});
        \draw[loosely dotted, thick] ({6.25*\YTboxsize},{8.5*\YTboxsize}) to ({7.75*\YTboxsize},{8.5*\YTboxsize});
        \draw[loosely dotted, thick] ({6.25*\YTboxsize},{11.5*\YTboxsize}) to ({7.75*\YTboxsize},{11.5*\YTboxsize});
        \draw[loosely dotted, thick] ({.5*\YTboxsize},{1.25*\YTboxsize}) to ({.5*\YTboxsize},{2.75*\YTboxsize});
        \draw[loosely dotted, thick] ({3.5*\YTboxsize},{1.25*\YTboxsize}) to ({3.5*\YTboxsize},{2.75*\YTboxsize});
        \draw[loosely dotted, thick] ({4.5*\YTboxsize},{1.25*\YTboxsize}) to ({4.5*\YTboxsize},{2.75*\YTboxsize});
        \draw[loosely dotted, thick] ({5.5*\YTboxsize},{1.25*\YTboxsize}) to ({5.5*\YTboxsize},{2.75*\YTboxsize});
        \draw[loosely dotted, thick] ({8.5*\YTboxsize},{1.25*\YTboxsize}) to ({8.5*\YTboxsize},{2.75*\YTboxsize});
        \draw[loosely dotted, thick] ({9.5*\YTboxsize},{1.25*\YTboxsize}) to ({9.5*\YTboxsize},{2.75*\YTboxsize});        
        \draw[loosely dotted, thick] ({.5*\YTboxsize},{5.25*\YTboxsize}) to ({.5*\YTboxsize},{6.75*\YTboxsize});
        \draw[loosely dotted, thick] ({3.5*\YTboxsize},{5.25*\YTboxsize}) to ({3.5*\YTboxsize},{6.75*\YTboxsize});
        \draw[loosely dotted, thick] ({4.5*\YTboxsize},{5.25*\YTboxsize}) to ({4.5*\YTboxsize},{6.75*\YTboxsize});
        \draw[loosely dotted, thick] ({5.5*\YTboxsize},{5.25*\YTboxsize}) to ({5.5*\YTboxsize},{6.75*\YTboxsize});
        \draw[loosely dotted, thick] ({8.5*\YTboxsize},{5.25*\YTboxsize}) to ({8.5*\YTboxsize},{6.75*\YTboxsize});
        \draw[loosely dotted, thick] ({9.5*\YTboxsize},{5.25*\YTboxsize}) to ({9.5*\YTboxsize},{6.75*\YTboxsize});                
        \draw[loosely dotted, thick] ({.5*\YTboxsize},{9.25*\YTboxsize}) to ({.5*\YTboxsize},{10.75*\YTboxsize});
        \draw[loosely dotted, thick] ({3.5*\YTboxsize},{9.25*\YTboxsize}) to ({3.5*\YTboxsize},{10.75*\YTboxsize});
        \draw[loosely dotted, thick] ({4.5*\YTboxsize},{9.25*\YTboxsize}) to ({4.5*\YTboxsize},{10.75*\YTboxsize});
        \draw[loosely dotted, thick] ({5.5*\YTboxsize},{9.25*\YTboxsize}) to ({5.5*\YTboxsize},{10.75*\YTboxsize});
        \draw[loosely dotted, thick] ({8.5*\YTboxsize},{9.25*\YTboxsize}) to ({8.5*\YTboxsize},{10.75*\YTboxsize});           
        \draw[decoration=brace, decorate] ({5.0*\YTboxsize},{-.25*\YTboxsize}) to node[below = {.25*\YTboxsize}] {$\TsliceX{\Gorder}$} ({0.0*\YTboxsize},{-.25*\YTboxsize});
        \draw[decoration=brace, decorate] ({10.0*\YTboxsize},{-.25*\YTboxsize}) to node[below = {.25*\YTboxsize}] {$\TsliceX{\Glength}-\TsliceX{\Gorder}$} ({5.0*\YTboxsize},{-.25*\YTboxsize});
        \draw[decoration=brace, decorate] ({-.25*\YTboxsize},{4.*\YTboxsize}) to node[anchor=east, align=right,left = {.*\YTboxsize}] {$\TlayerX{\Glength}-\TlayerX{\Gorder}$} ({-.25*\YTboxsize},{8.*\YTboxsize});
        \draw[decoration=brace, decorate] ({-.25*\YTboxsize},{8.*\YTboxsize}) to node[anchor=east, align=right,left = {.*\YTboxsize}] {$\themod-\TlayerX{\Glength}$} ({-.25*\YTboxsize},{12.*\YTboxsize});
        \draw[decoration=brace, decorate] ({-.25*\YTboxsize},{0.*\YTboxsize}) to node[anchor=east, align=right,left = {.*\YTboxsize}] {$\TlayerX{\Gorder}$} ({-.25*\YTboxsize},{4.*\YTboxsize});
        \node at ({5*\YTboxsize},{-2.5*\YTboxsize}) {Case $\TlayerX{\Gorder}\leq\TlayerX{\Glength}$};
\end{tikzpicture}  \hspace{5.375em}
\end{IEEEeqnarray*}
Crucially, when it comes to the horizontal sections there is a similar relationship to \eqref{eq:motivation-degree_archetype}:  For any $\Glayer\in \SYnumbers{\themod}$
\begin{IEEEeqnarray*}{rCl}
  (\goodset{\Gorder} \subseteq \goodset{\Glength})_{\Glayer}=\left(\SYnumbers{\TllX{\themod}{\Gorder}{\Glayer}}\subseteq  \SYnumbers{\TllX{\themod}{\Glength}{\Glayer}}\right).
\end{IEEEeqnarray*}
 \par 
 On inclusions of intervals one may now define a (partial) operation.
 For any $\Gorder\in\Sintegersnn$ and  $\Glength\in\Sintegersnn$ with $0< \Gorder\leq \Glength$ it accepts the inclusion $\smallset\subseteq\largeset$ as input, and it outputs $\postsmallset\subseteq\largeset$.
 Put another way, it takes in an ordered arrangement of two sorts of elements, $\Glength$ in total, the first $\Gorder$ of them of the first sort, the remaining $\Glength-\Gorder$ of the other. It then flips the sort of the $\Gorder$\-/th element. The total number $\Glength$ of elements has not changed, but now there are $\Gorder-1$ of the first sort and $\Glength-\Gorder+1$ of the second. 
For example, if the totally ordered set in question is $\Sintegers$, then the differential sends $\SYnumbers{\Gorder}\subseteq \SYnumbers{\Glength}$ to $\SYnumbers{\Gorder-1}\subseteq \SYnumbers{\Glength}$.
\begin{IEEEeqnarray*}{rCl}
       \begin{tikzpicture}
        \def\YTboxsize{0.6cm}
        \tikzset{YTbox/.style={fill=white, draw=black}}
        \tikzset{YTentry/.style={text width=\YTboxsize, align=center, inner sep=0pt, minimum height=\YTboxsize, anchor=south west}}
        \tikzset{YTnumber/.style={text width={.5*\YTboxsize}, align=center, inner sep=0pt, minimum height={.5*\YTboxsize}, anchor=south west, gray}}
        \tikzset{hom/.style={pattern = north east lines, pattern color = black}}
        \draw [YTbox, hom] ({0.0*\YTboxsize},{0.0*\YTboxsize}) rectangle +({1.0*\YTboxsize},{1.0*\YTboxsize});
        \draw [thick, dotted] ({1.375*\YTboxsize},{0.5*\YTboxsize}) to ({2.625*\YTboxsize},{0.5*\YTboxsize});
        \draw [YTbox, hom] ({3.0*\YTboxsize},{0.0*\YTboxsize}) rectangle +({1.0*\YTboxsize},{1.0*\YTboxsize});
        \draw [YTbox, hom] ({4.0*\YTboxsize},{0.0*\YTboxsize}) rectangle +({1.0*\YTboxsize},{1.0*\YTboxsize});
        \draw [YTbox] ({5.0*\YTboxsize},{0.0*\YTboxsize}) rectangle +({1.0*\YTboxsize},{1.0*\YTboxsize});
        \draw [thick, dotted] ({6.375*\YTboxsize},{0.5*\YTboxsize}) to ({7.625*\YTboxsize},{0.5*\YTboxsize});
        \draw [YTbox] ({8.0*\YTboxsize},{0.0*\YTboxsize}) rectangle +({1.0*\YTboxsize},{1.0*\YTboxsize});        
        \node at ({0.5*\YTboxsize},{-0.3*\YTboxsize}) {$\scriptscriptstyle 1$};
        \node at ({3.5*\YTboxsize},{-0.3*\YTboxsize}) {$\scriptscriptstyle \Gorder-1$};
        \node at ({4.5*\YTboxsize},{-0.3*\YTboxsize}) {$\scriptscriptstyle \Gorder$};
        \node at ({8.5*\YTboxsize},{-0.3*\YTboxsize}) {$\scriptscriptstyle \Glength$};
        \draw [|->] ({9.75*\YTboxsize},{0.5*\YTboxsize}) to ({10.75*\YTboxsize},{0.5*\YTboxsize});
        \begin{scope}[xshift={11.5*\YTboxsize}]
        \draw [YTbox, hom] ({0.0*\YTboxsize},{0.0*\YTboxsize}) rectangle +({1.0*\YTboxsize},{1.0*\YTboxsize});
        \draw [thick, dotted] ({1.375*\YTboxsize},{0.5*\YTboxsize}) to ({2.625*\YTboxsize},{0.5*\YTboxsize});
        \draw [YTbox, hom] ({3.0*\YTboxsize},{0.0*\YTboxsize}) rectangle +({1.0*\YTboxsize},{1.0*\YTboxsize});
        \draw [YTbox] ({4.0*\YTboxsize},{0.0*\YTboxsize}) rectangle +({1.0*\YTboxsize},{1.0*\YTboxsize});
        \draw [YTbox] ({5.0*\YTboxsize},{0.0*\YTboxsize}) rectangle +({1.0*\YTboxsize},{1.0*\YTboxsize});
        \draw [thick, dotted] ({6.375*\YTboxsize},{0.5*\YTboxsize}) to ({7.625*\YTboxsize},{0.5*\YTboxsize});
        \draw [YTbox] ({8.0*\YTboxsize},{0.0*\YTboxsize}) rectangle +({1.0*\YTboxsize},{1.0*\YTboxsize});        
        \node at ({0.5*\YTboxsize},{-0.3*\YTboxsize}) {$\scriptscriptstyle 1$};
        \node at ({3.5*\YTboxsize},{-0.3*\YTboxsize}) {$\scriptscriptstyle \Gorder-1$};
        \node at ({4.5*\YTboxsize},{-0.3*\YTboxsize}) {$\scriptscriptstyle \Gorder$};
        \node at ({8.5*\YTboxsize},{-0.3*\YTboxsize}) {$\scriptscriptstyle \Glength$};          
        \end{scope}
\end{tikzpicture}
\end{IEEEeqnarray*}
Likewise, if $\Sintegers\Ssetmonoidalproduct\Tcg$ is the totally ordered set, the differential sends $\goodset{\Gorder}\subseteq \goodset{\Glength}$ to $\goodset{\Gorder-1}\subseteq \goodset{\Glength}$. Crucially, in terms of horizontal sections, there is only one \enquote{layer} where anything changes during this operation. The single tile whose sort is flipped is the  $\TllX{\themod}{\Gorder}{\TlayerX{\Gorder}}$\-/th one in \enquote{layer} $\TlayerX{\Gorder}$. In other words, the horizontal $\TlayerX{\Gorder}$\-/section of this  operation is the operation which replaces $\SYnumbers{\TllX{\themod}{\Gorder}{\TlayerX{\Gorder}}}\subseteq \SYnumbers{\TllX{\themod}{\Glength}{\TlayerX{\Gorder}}}$ with $\SYnumbers{\TllX{\themod}{\Gorder}{\TlayerX{\Gorder}}-1}\subseteq \SYnumbers{\TllX{\themod}{\Glength}{\TlayerX{\Gorder}}}$. For any $\Glayer\in \Tcg$ with $\Glayer\neq \TlayerX{\Gorder}$ the horizontal $\Glayer$\-/section of the operation leaves  $\SYnumbers{\TllX{\themod}{\Gorder}{\Glayer}}\subseteq \SYnumbers{\TllX{\themod}{\Glength}{\Glayer}}$ as it is.
    \begin{IEEEeqnarray*}{rCl}
        \begin{tikzpicture}[baseline=.3cm-\MathAxis]
        \def\YTboxsize{0.5cm}
        \tikzset{YTbox/.style={fill=white, draw=black}}
        \tikzset{YTentry/.style={text width=\YTboxsize, align=center, inner sep=0pt, minimum height=\YTboxsize, anchor=south west}}
        \tikzset{hom/.style={pattern = north east lines, pattern color = black}}        
        \draw [YTbox, hom] ({0.0*\YTboxsize},{0.0*\YTboxsize}) rectangle +({1.0*\YTboxsize},{1.0*\YTboxsize});
        \draw [YTbox, hom] ({0.0*\YTboxsize},{3.0*\YTboxsize}) rectangle +({1.0*\YTboxsize},{1.0*\YTboxsize});
        \draw [YTbox, hom] ({0.0*\YTboxsize},{4.0*\YTboxsize}) rectangle +({1.0*\YTboxsize},{1.0*\YTboxsize});        
        \draw [YTbox, hom] ({0.0*\YTboxsize},{5.0*\YTboxsize}) rectangle +({1.0*\YTboxsize},{1.0*\YTboxsize});
        \draw [YTbox, hom] ({0.0*\YTboxsize},{8.0*\YTboxsize}) rectangle +({1.0*\YTboxsize},{1.0*\YTboxsize});
        \draw [YTbox, hom] ({0.0*\YTboxsize},{9.0*\YTboxsize}) rectangle +({1.0*\YTboxsize},{1.0*\YTboxsize});
        \draw [YTbox, hom] ({0.0*\YTboxsize},{12.0*\YTboxsize}) rectangle +({1.0*\YTboxsize},{1.0*\YTboxsize});        
        \draw [YTbox, hom] ({3.0*\YTboxsize},{0.0*\YTboxsize}) rectangle +({1.0*\YTboxsize},{1.0*\YTboxsize});
        \draw [YTbox, hom] ({3.0*\YTboxsize},{3.0*\YTboxsize}) rectangle +({1.0*\YTboxsize},{1.0*\YTboxsize});
        \draw [YTbox, hom] ({3.0*\YTboxsize},{4.0*\YTboxsize}) rectangle +({1.0*\YTboxsize},{1.0*\YTboxsize});
        \draw [YTbox, hom] ({3.0*\YTboxsize},{5.0*\YTboxsize}) rectangle +({1.0*\YTboxsize},{1.0*\YTboxsize});
        \draw [YTbox, hom] ({3.0*\YTboxsize},{8.0*\YTboxsize}) rectangle +({1.0*\YTboxsize},{1.0*\YTboxsize});
        \draw [YTbox, hom] ({3.0*\YTboxsize},{9.0*\YTboxsize}) rectangle +({1.0*\YTboxsize},{1.0*\YTboxsize});
        \draw [YTbox, hom] ({3.0*\YTboxsize},{12.0*\YTboxsize}) rectangle +({1.0*\YTboxsize},{1.0*\YTboxsize});                
        \draw [YTbox, hom] ({4.0*\YTboxsize},{0.0*\YTboxsize}) rectangle +({1.0*\YTboxsize},{1.0*\YTboxsize});
        \draw [YTbox, hom] ({4.0*\YTboxsize},{3.0*\YTboxsize}) rectangle +({1.0*\YTboxsize},{1.0*\YTboxsize});
        \draw [YTbox, hom] ({4.0*\YTboxsize},{4.0*\YTboxsize}) rectangle +({1.0*\YTboxsize},{1.0*\YTboxsize});
        \draw [YTbox] ({4.0*\YTboxsize},{5.0*\YTboxsize}) rectangle +({1.0*\YTboxsize},{1.0*\YTboxsize});
        \draw [YTbox] ({4.0*\YTboxsize},{8.0*\YTboxsize}) rectangle +({1.0*\YTboxsize},{1.0*\YTboxsize});
        \draw [YTbox] ({4.0*\YTboxsize},{9.0*\YTboxsize}) rectangle +({1.0*\YTboxsize},{1.0*\YTboxsize});
        \draw [YTbox] ({4.0*\YTboxsize},{12.0*\YTboxsize}) rectangle +({1.0*\YTboxsize},{1.0*\YTboxsize});
        \draw [YTbox] ({5.0*\YTboxsize},{0.0*\YTboxsize}) rectangle +({1.0*\YTboxsize},{1.0*\YTboxsize});
        \draw [YTbox] ({5.0*\YTboxsize},{3.0*\YTboxsize}) rectangle +({1.0*\YTboxsize},{1.0*\YTboxsize});
        \draw [YTbox] ({5.0*\YTboxsize},{4.0*\YTboxsize}) rectangle +({1.0*\YTboxsize},{1.0*\YTboxsize});
        \draw [YTbox] ({5.0*\YTboxsize},{5.0*\YTboxsize}) rectangle +({1.0*\YTboxsize},{1.0*\YTboxsize});
        \draw [YTbox] ({5.0*\YTboxsize},{8.0*\YTboxsize}) rectangle +({1.0*\YTboxsize},{1.0*\YTboxsize});
        \draw [YTbox] ({5.0*\YTboxsize},{9.0*\YTboxsize}) rectangle +({1.0*\YTboxsize},{1.0*\YTboxsize});
        \draw [YTbox] ({5.0*\YTboxsize},{12.0*\YTboxsize}) rectangle +({1.0*\YTboxsize},{1.0*\YTboxsize});
        \draw [YTbox] ({8.0*\YTboxsize},{0.0*\YTboxsize}) rectangle +({1.0*\YTboxsize},{1.0*\YTboxsize});
        \draw [YTbox] ({8.0*\YTboxsize},{3.0*\YTboxsize}) rectangle +({1.0*\YTboxsize},{1.0*\YTboxsize});
        \draw [YTbox] ({8.0*\YTboxsize},{4.0*\YTboxsize}) rectangle +({1.0*\YTboxsize},{1.0*\YTboxsize});        
        \draw [YTbox] ({8.0*\YTboxsize},{5.0*\YTboxsize}) rectangle +({1.0*\YTboxsize},{1.0*\YTboxsize});
        \draw [YTbox] ({8.0*\YTboxsize},{8.0*\YTboxsize}) rectangle +({1.0*\YTboxsize},{1.0*\YTboxsize});
        \draw [YTbox] ({8.0*\YTboxsize},{9.0*\YTboxsize}) rectangle +({1.0*\YTboxsize},{1.0*\YTboxsize});
        \draw [YTbox] ({8.0*\YTboxsize},{12.0*\YTboxsize}) rectangle +({1.0*\YTboxsize},{1.0*\YTboxsize});
        \draw [YTbox] ({9.0*\YTboxsize},{0.0*\YTboxsize}) rectangle +({1.0*\YTboxsize},{1.0*\YTboxsize});
        \draw [YTbox] ({9.0*\YTboxsize},{3.0*\YTboxsize}) rectangle +({1.0*\YTboxsize},{1.0*\YTboxsize});
        \draw [YTbox] ({9.0*\YTboxsize},{4.0*\YTboxsize}) rectangle +({1.0*\YTboxsize},{1.0*\YTboxsize});
        \draw [YTbox] ({9.0*\YTboxsize},{5.0*\YTboxsize}) rectangle +({1.0*\YTboxsize},{1.0*\YTboxsize});
        \draw [YTbox] ({9.0*\YTboxsize},{8.0*\YTboxsize}) rectangle +({1.0*\YTboxsize},{1.0*\YTboxsize});
        \draw[loosely dotted, thick] ({1.25*\YTboxsize},{.5*\YTboxsize}) to ({2.75*\YTboxsize},{.5*\YTboxsize});
        \draw[loosely dotted, thick] ({1.25*\YTboxsize},{3.5*\YTboxsize}) to ({2.75*\YTboxsize},{3.5*\YTboxsize});
        \draw[loosely dotted, thick] ({1.25*\YTboxsize},{4.5*\YTboxsize}) to ({2.75*\YTboxsize},{4.5*\YTboxsize});        
        \draw[loosely dotted, thick] ({1.25*\YTboxsize},{5.5*\YTboxsize}) to ({2.75*\YTboxsize},{5.5*\YTboxsize});
        \draw[loosely dotted, thick] ({1.25*\YTboxsize},{8.5*\YTboxsize}) to ({2.75*\YTboxsize},{8.5*\YTboxsize});
        \draw[loosely dotted, thick] ({1.25*\YTboxsize},{9.5*\YTboxsize}) to ({2.75*\YTboxsize},{9.5*\YTboxsize});
        \draw[loosely dotted, thick] ({1.25*\YTboxsize},{12.5*\YTboxsize}) to ({2.75*\YTboxsize},{12.5*\YTboxsize});
        \draw[loosely dotted, thick] ({6.25*\YTboxsize},{.5*\YTboxsize}) to ({7.75*\YTboxsize},{.5*\YTboxsize});
        \draw[loosely dotted, thick] ({6.25*\YTboxsize},{3.5*\YTboxsize}) to ({7.75*\YTboxsize},{3.5*\YTboxsize});
        \draw[loosely dotted, thick] ({6.25*\YTboxsize},{4.5*\YTboxsize}) to ({7.75*\YTboxsize},{4.5*\YTboxsize});
        \draw[loosely dotted, thick] ({6.25*\YTboxsize},{5.5*\YTboxsize}) to ({7.75*\YTboxsize},{5.5*\YTboxsize});        
        \draw[loosely dotted, thick] ({6.25*\YTboxsize},{8.5*\YTboxsize}) to ({7.75*\YTboxsize},{8.5*\YTboxsize});
        \draw[loosely dotted, thick] ({6.25*\YTboxsize},{9.5*\YTboxsize}) to ({7.75*\YTboxsize},{9.5*\YTboxsize});
        \draw[loosely dotted, thick] ({6.25*\YTboxsize},{12.5*\YTboxsize}) to ({7.75*\YTboxsize},{12.5*\YTboxsize});
        \draw[loosely dotted, thick] ({.5*\YTboxsize},{1.25*\YTboxsize}) to ({.5*\YTboxsize},{2.75*\YTboxsize});
        \draw[loosely dotted, thick] ({3.5*\YTboxsize},{1.25*\YTboxsize}) to ({3.5*\YTboxsize},{2.75*\YTboxsize});
        \draw[loosely dotted, thick] ({4.5*\YTboxsize},{1.25*\YTboxsize}) to ({4.5*\YTboxsize},{2.75*\YTboxsize});
        \draw[loosely dotted, thick] ({5.5*\YTboxsize},{1.25*\YTboxsize}) to ({5.5*\YTboxsize},{2.75*\YTboxsize});
        \draw[loosely dotted, thick] ({8.5*\YTboxsize},{1.25*\YTboxsize}) to ({8.5*\YTboxsize},{2.75*\YTboxsize});
        \draw[loosely dotted, thick] ({9.5*\YTboxsize},{1.25*\YTboxsize}) to ({9.5*\YTboxsize},{2.75*\YTboxsize});        
        \draw[loosely dotted, thick] ({.5*\YTboxsize},{6.25*\YTboxsize}) to ({.5*\YTboxsize},{7.75*\YTboxsize});
        \draw[loosely dotted, thick] ({3.5*\YTboxsize},{6.25*\YTboxsize}) to ({3.5*\YTboxsize},{7.75*\YTboxsize});
        \draw[loosely dotted, thick] ({4.5*\YTboxsize},{6.25*\YTboxsize}) to ({4.5*\YTboxsize},{7.75*\YTboxsize});
        \draw[loosely dotted, thick] ({5.5*\YTboxsize},{6.25*\YTboxsize}) to ({5.5*\YTboxsize},{7.75*\YTboxsize});
        \draw[loosely dotted, thick] ({8.5*\YTboxsize},{6.25*\YTboxsize}) to ({8.5*\YTboxsize},{7.75*\YTboxsize});
        \draw[loosely dotted, thick] ({9.5*\YTboxsize},{6.25*\YTboxsize}) to ({9.5*\YTboxsize},{7.75*\YTboxsize});                
        \draw[loosely dotted, thick] ({.5*\YTboxsize},{10.25*\YTboxsize}) to ({.5*\YTboxsize},{11.75*\YTboxsize});
        \draw[loosely dotted, thick] ({3.5*\YTboxsize},{10.25*\YTboxsize}) to ({3.5*\YTboxsize},{11.75*\YTboxsize});
        \draw[loosely dotted, thick] ({4.5*\YTboxsize},{10.25*\YTboxsize}) to ({4.5*\YTboxsize},{11.75*\YTboxsize});
        \draw[loosely dotted, thick] ({5.5*\YTboxsize},{10.25*\YTboxsize}) to ({5.5*\YTboxsize},{11.75*\YTboxsize});
        \draw[loosely dotted, thick] ({8.5*\YTboxsize},{10.25*\YTboxsize}) to ({8.5*\YTboxsize},{11.75*\YTboxsize});           
        \node at ({11.0*\YTboxsize},{6.5*\YTboxsize}) {$\mapsto$};
        \begin{scope}[xshift={12*\YTboxsize}]
        \draw [YTbox, hom] ({0.0*\YTboxsize},{0.0*\YTboxsize}) rectangle +({1.0*\YTboxsize},{1.0*\YTboxsize});
        \draw [YTbox, hom] ({0.0*\YTboxsize},{3.0*\YTboxsize}) rectangle +({1.0*\YTboxsize},{1.0*\YTboxsize});
        \draw [YTbox, hom] ({0.0*\YTboxsize},{4.0*\YTboxsize}) rectangle +({1.0*\YTboxsize},{1.0*\YTboxsize});        
        \draw [YTbox, hom] ({0.0*\YTboxsize},{5.0*\YTboxsize}) rectangle +({1.0*\YTboxsize},{1.0*\YTboxsize});
        \draw [YTbox, hom] ({0.0*\YTboxsize},{8.0*\YTboxsize}) rectangle +({1.0*\YTboxsize},{1.0*\YTboxsize});
        \draw [YTbox, hom] ({0.0*\YTboxsize},{9.0*\YTboxsize}) rectangle +({1.0*\YTboxsize},{1.0*\YTboxsize});
        \draw [YTbox, hom] ({0.0*\YTboxsize},{12.0*\YTboxsize}) rectangle +({1.0*\YTboxsize},{1.0*\YTboxsize});        
        \draw [YTbox, hom] ({3.0*\YTboxsize},{0.0*\YTboxsize}) rectangle +({1.0*\YTboxsize},{1.0*\YTboxsize});
        \draw [YTbox, hom] ({3.0*\YTboxsize},{3.0*\YTboxsize}) rectangle +({1.0*\YTboxsize},{1.0*\YTboxsize});
        \draw [YTbox, hom] ({3.0*\YTboxsize},{4.0*\YTboxsize}) rectangle +({1.0*\YTboxsize},{1.0*\YTboxsize});
        \draw [YTbox, hom] ({3.0*\YTboxsize},{5.0*\YTboxsize}) rectangle +({1.0*\YTboxsize},{1.0*\YTboxsize});
        \draw [YTbox, hom] ({3.0*\YTboxsize},{8.0*\YTboxsize}) rectangle +({1.0*\YTboxsize},{1.0*\YTboxsize});
        \draw [YTbox, hom] ({3.0*\YTboxsize},{9.0*\YTboxsize}) rectangle +({1.0*\YTboxsize},{1.0*\YTboxsize});
        \draw [YTbox, hom] ({3.0*\YTboxsize},{12.0*\YTboxsize}) rectangle +({1.0*\YTboxsize},{1.0*\YTboxsize});                
        \draw [YTbox, hom] ({4.0*\YTboxsize},{0.0*\YTboxsize}) rectangle +({1.0*\YTboxsize},{1.0*\YTboxsize});
        \draw [YTbox, hom] ({4.0*\YTboxsize},{3.0*\YTboxsize}) rectangle +({1.0*\YTboxsize},{1.0*\YTboxsize});
        \draw [YTbox] ({4.0*\YTboxsize},{4.0*\YTboxsize}) rectangle +({1.0*\YTboxsize},{1.0*\YTboxsize});
        \draw [YTbox] ({4.0*\YTboxsize},{5.0*\YTboxsize}) rectangle +({1.0*\YTboxsize},{1.0*\YTboxsize});
        \draw [YTbox] ({4.0*\YTboxsize},{8.0*\YTboxsize}) rectangle +({1.0*\YTboxsize},{1.0*\YTboxsize});
        \draw [YTbox] ({4.0*\YTboxsize},{9.0*\YTboxsize}) rectangle +({1.0*\YTboxsize},{1.0*\YTboxsize});
        \draw [YTbox] ({4.0*\YTboxsize},{12.0*\YTboxsize}) rectangle +({1.0*\YTboxsize},{1.0*\YTboxsize});
        \draw [YTbox] ({5.0*\YTboxsize},{0.0*\YTboxsize}) rectangle +({1.0*\YTboxsize},{1.0*\YTboxsize});
        \draw [YTbox] ({5.0*\YTboxsize},{3.0*\YTboxsize}) rectangle +({1.0*\YTboxsize},{1.0*\YTboxsize});
        \draw [YTbox] ({5.0*\YTboxsize},{4.0*\YTboxsize}) rectangle +({1.0*\YTboxsize},{1.0*\YTboxsize});
        \draw [YTbox] ({5.0*\YTboxsize},{5.0*\YTboxsize}) rectangle +({1.0*\YTboxsize},{1.0*\YTboxsize});
        \draw [YTbox] ({5.0*\YTboxsize},{8.0*\YTboxsize}) rectangle +({1.0*\YTboxsize},{1.0*\YTboxsize});
        \draw [YTbox] ({5.0*\YTboxsize},{9.0*\YTboxsize}) rectangle +({1.0*\YTboxsize},{1.0*\YTboxsize});
        \draw [YTbox] ({5.0*\YTboxsize},{12.0*\YTboxsize}) rectangle +({1.0*\YTboxsize},{1.0*\YTboxsize});
        \draw [YTbox] ({8.0*\YTboxsize},{0.0*\YTboxsize}) rectangle +({1.0*\YTboxsize},{1.0*\YTboxsize});
        \draw [YTbox] ({8.0*\YTboxsize},{3.0*\YTboxsize}) rectangle +({1.0*\YTboxsize},{1.0*\YTboxsize});
        \draw [YTbox] ({8.0*\YTboxsize},{4.0*\YTboxsize}) rectangle +({1.0*\YTboxsize},{1.0*\YTboxsize});        
        \draw [YTbox] ({8.0*\YTboxsize},{5.0*\YTboxsize}) rectangle +({1.0*\YTboxsize},{1.0*\YTboxsize});
        \draw [YTbox] ({8.0*\YTboxsize},{8.0*\YTboxsize}) rectangle +({1.0*\YTboxsize},{1.0*\YTboxsize});
        \draw [YTbox] ({8.0*\YTboxsize},{9.0*\YTboxsize}) rectangle +({1.0*\YTboxsize},{1.0*\YTboxsize});
        \draw [YTbox] ({8.0*\YTboxsize},{12.0*\YTboxsize}) rectangle +({1.0*\YTboxsize},{1.0*\YTboxsize});
        \draw [YTbox] ({9.0*\YTboxsize},{0.0*\YTboxsize}) rectangle +({1.0*\YTboxsize},{1.0*\YTboxsize});
        \draw [YTbox] ({9.0*\YTboxsize},{3.0*\YTboxsize}) rectangle +({1.0*\YTboxsize},{1.0*\YTboxsize});
        \draw [YTbox] ({9.0*\YTboxsize},{4.0*\YTboxsize}) rectangle +({1.0*\YTboxsize},{1.0*\YTboxsize});
        \draw [YTbox] ({9.0*\YTboxsize},{5.0*\YTboxsize}) rectangle +({1.0*\YTboxsize},{1.0*\YTboxsize});
        \draw [YTbox] ({9.0*\YTboxsize},{8.0*\YTboxsize}) rectangle +({1.0*\YTboxsize},{1.0*\YTboxsize});
        \draw[loosely dotted, thick] ({1.25*\YTboxsize},{.5*\YTboxsize}) to ({2.75*\YTboxsize},{.5*\YTboxsize});
        \draw[loosely dotted, thick] ({1.25*\YTboxsize},{3.5*\YTboxsize}) to ({2.75*\YTboxsize},{3.5*\YTboxsize});
        \draw[loosely dotted, thick] ({1.25*\YTboxsize},{4.5*\YTboxsize}) to ({2.75*\YTboxsize},{4.5*\YTboxsize});        
        \draw[loosely dotted, thick] ({1.25*\YTboxsize},{5.5*\YTboxsize}) to ({2.75*\YTboxsize},{5.5*\YTboxsize});
        \draw[loosely dotted, thick] ({1.25*\YTboxsize},{8.5*\YTboxsize}) to ({2.75*\YTboxsize},{8.5*\YTboxsize});
        \draw[loosely dotted, thick] ({1.25*\YTboxsize},{9.5*\YTboxsize}) to ({2.75*\YTboxsize},{9.5*\YTboxsize});
        \draw[loosely dotted, thick] ({1.25*\YTboxsize},{12.5*\YTboxsize}) to ({2.75*\YTboxsize},{12.5*\YTboxsize});
        \draw[loosely dotted, thick] ({6.25*\YTboxsize},{.5*\YTboxsize}) to ({7.75*\YTboxsize},{.5*\YTboxsize});
        \draw[loosely dotted, thick] ({6.25*\YTboxsize},{3.5*\YTboxsize}) to ({7.75*\YTboxsize},{3.5*\YTboxsize});
        \draw[loosely dotted, thick] ({6.25*\YTboxsize},{4.5*\YTboxsize}) to ({7.75*\YTboxsize},{4.5*\YTboxsize});
        \draw[loosely dotted, thick] ({6.25*\YTboxsize},{5.5*\YTboxsize}) to ({7.75*\YTboxsize},{5.5*\YTboxsize});        
        \draw[loosely dotted, thick] ({6.25*\YTboxsize},{8.5*\YTboxsize}) to ({7.75*\YTboxsize},{8.5*\YTboxsize});
        \draw[loosely dotted, thick] ({6.25*\YTboxsize},{9.5*\YTboxsize}) to ({7.75*\YTboxsize},{9.5*\YTboxsize});
        \draw[loosely dotted, thick] ({6.25*\YTboxsize},{12.5*\YTboxsize}) to ({7.75*\YTboxsize},{12.5*\YTboxsize});
        \draw[loosely dotted, thick] ({.5*\YTboxsize},{1.25*\YTboxsize}) to ({.5*\YTboxsize},{2.75*\YTboxsize});
        \draw[loosely dotted, thick] ({3.5*\YTboxsize},{1.25*\YTboxsize}) to ({3.5*\YTboxsize},{2.75*\YTboxsize});
        \draw[loosely dotted, thick] ({4.5*\YTboxsize},{1.25*\YTboxsize}) to ({4.5*\YTboxsize},{2.75*\YTboxsize});
        \draw[loosely dotted, thick] ({5.5*\YTboxsize},{1.25*\YTboxsize}) to ({5.5*\YTboxsize},{2.75*\YTboxsize});
        \draw[loosely dotted, thick] ({8.5*\YTboxsize},{1.25*\YTboxsize}) to ({8.5*\YTboxsize},{2.75*\YTboxsize});
        \draw[loosely dotted, thick] ({9.5*\YTboxsize},{1.25*\YTboxsize}) to ({9.5*\YTboxsize},{2.75*\YTboxsize});        
        \draw[loosely dotted, thick] ({.5*\YTboxsize},{6.25*\YTboxsize}) to ({.5*\YTboxsize},{7.75*\YTboxsize});
        \draw[loosely dotted, thick] ({3.5*\YTboxsize},{6.25*\YTboxsize}) to ({3.5*\YTboxsize},{7.75*\YTboxsize});
        \draw[loosely dotted, thick] ({4.5*\YTboxsize},{6.25*\YTboxsize}) to ({4.5*\YTboxsize},{7.75*\YTboxsize});
        \draw[loosely dotted, thick] ({5.5*\YTboxsize},{6.25*\YTboxsize}) to ({5.5*\YTboxsize},{7.75*\YTboxsize});
        \draw[loosely dotted, thick] ({8.5*\YTboxsize},{6.25*\YTboxsize}) to ({8.5*\YTboxsize},{7.75*\YTboxsize});
        \draw[loosely dotted, thick] ({9.5*\YTboxsize},{6.25*\YTboxsize}) to ({9.5*\YTboxsize},{7.75*\YTboxsize});                
        \draw[loosely dotted, thick] ({.5*\YTboxsize},{10.25*\YTboxsize}) to ({.5*\YTboxsize},{11.75*\YTboxsize});
        \draw[loosely dotted, thick] ({3.5*\YTboxsize},{10.25*\YTboxsize}) to ({3.5*\YTboxsize},{11.75*\YTboxsize});
        \draw[loosely dotted, thick] ({4.5*\YTboxsize},{10.25*\YTboxsize}) to ({4.5*\YTboxsize},{11.75*\YTboxsize});
        \draw[loosely dotted, thick] ({5.5*\YTboxsize},{10.25*\YTboxsize}) to ({5.5*\YTboxsize},{11.75*\YTboxsize});
        \draw[loosely dotted, thick] ({8.5*\YTboxsize},{10.25*\YTboxsize}) to ({8.5*\YTboxsize},{11.75*\YTboxsize});
              \draw [densely dotted]  ({4.*\YTboxsize},{13.5*\YTboxsize}) -- ({4.*\YTboxsize},{14.5*\YTboxsize});
              \draw [densely dotted]  ({5.*\YTboxsize},{13.5*\YTboxsize}) -- ({5.*\YTboxsize},{14.5*\YTboxsize});
                    \node at ({4.5*\YTboxsize},{15.*\YTboxsize}) {$\scriptstyle\TllX{\themod}{\Gorder}{\TlayerX{\Gorder}}$};      
      \end{scope}
      \draw [densely dotted]  ({4.*\YTboxsize},{13.5*\YTboxsize}) -- ({4.*\YTboxsize},{14.5*\YTboxsize});
      \draw [densely dotted]  ({5.*\YTboxsize},{13.5*\YTboxsize}) -- ({5.*\YTboxsize},{14.5*\YTboxsize});
      \node at ({4.5*\YTboxsize},{15.*\YTboxsize}) {$\scriptstyle\TllX{\themod}{\Gorder}{\TlayerX{\Gorder}}$};      
      \node (layerindicator) at ({23.5*\YTboxsize},{4.5*\YTboxsize}) {$\scriptstyle\TlayerX{\Gorder}$};
      \draw [densely dotted]  ({22.5*\YTboxsize},{5.*\YTboxsize}) -- ({24.5*\YTboxsize},{5.*\YTboxsize});
      \draw [densely dotted]  ({22.5*\YTboxsize},{4.*\YTboxsize}) -- ({24.5*\YTboxsize},{4.*\YTboxsize});
      \node at ({12.25*\YTboxsize},{-1.5*\YTboxsize}) {Case $\TlayerX{\Gorder}\leq\TlayerX{\Glength}$};
\end{tikzpicture}
\end{IEEEeqnarray*}
}

\subsubsection{The induced N-complex}
For each $\Gorder\in\Sintegers$ let $\GmodO{\Gorder}=(\GmodobjO{\Gorder},\GactionO{\Gorder})$ be any $\Sintegersnn$\-/grad\-ed right $\Galias$\-/mo\-du\-le ob\-ject in $\context$. More\-o\-ver, let   $\GdiffO{\Gorder}$ be any mor\-phism $\Sfromto{\GmodO{\Gorder}}{\GmodO{\Gorder-1}}$ of $\Sintegersnn$\-/grad\-ed right $\Galias$\-/mo\-du\-le ob\-jects in $\context$ for any $\Gorder\in\Sintegers$.
    \par
    \begin{definition}
      For any $\Gorder\in\Sintegers$ and  $\Glength\in \Sintegersnn$ let
    \begin{IEEEeqnarray*}{rCl}
            \newmodobjOX{\Gorder}{\Glength}&\Seqpd & \textstyle\bigotimes_{\Glayer=1}^{\themod}\GmodobjOX{\TllX{\themod}{\Gorder}{\Glayer}}{\TllX{\themod}{\Glength}{\Glayer}},
          \end{IEEEeqnarray*}
          let for any elements $\leftlength,\rightlength$ of $ \Sintegersnn$
          \begin{IEEEeqnarray*}{rCl}            \newactionOXX{\Gorder}{\leftlength}{\rightlength}& \Seqpd &\textstyle\bigotimes_{\Glayer=1}^{\themod}\GactionOXX{\TllX{\themod}{\Gorder}{\Glayer}}{\TllX{\themod}{\leftlength}{\Glayer}}{\TllX{\themod}{\rightlength}{\TlayerX{\Glayer-\leftlength}}}\Scomposition\SbraidingM{\dummytuple}{\Twrperm{\themod}{\leftlength}},
          \end{IEEEeqnarray*}
          where $\dummytuple$ is the tuple where for any $\Gpos\in\SYnumbers{2\themod}$ the entry  $\dummytupleX{\Gpos}$ is given by $\GmodobjOX{\TllX{\themod}{\Gorder}{\TlayerX{\Gpos}}}{\TllX{\themod}{\leftlength}{\TlayerX{\Gpos}}}$ if $\TsliceX{\Gpos}=1$ and $\GobjX{\TllX{\themod}{\rightlength}{\TlayerX{\Gpos}}}$ if $\TsliceX{\Gpos}=2$, and,  finally, let
\begin{IEEEeqnarray*}{rCl}            \newdiffOX{\Gorder}{\Glength}&\Seqpd &\bigotimes_{\Glayer=1}^{\themod}\textstyle
  \begin{dcases}
    \begin{rcases}
\GdiffOX{\TllX{\themod}{\Gorder}{\TlayerX{\Gorder}}}{\TllX{\themod}{\Glength}{\TlayerX{\Gorder}}}      & \text{if }\Glayer=\TlayerX{\Gorder}\\
\SidentityO{\GmodobjOX{\TllX{\themod}{\Gorder}{\Glayer}}{\TllX{\themod}{\Glength}{\Glayer}}} &\text{otherwise }
    \end{rcases}
  \end{dcases}.
          \end{IEEEeqnarray*}
          Then, one may define $\newmodO{\Gorder}\Seqpd (\newmodobjO{\Gorder},\newactionO{\Gorder})$ for any $\Gorder\in \Sintegers$.
    \end{definition}
On closer  inspection one sees that, in terms of the $\Sintegersnn$\-/graded module objects, this definition is simply $\ThlfunctorOCO{\themod}{\context}{\Galias}$ applied to a shifting window of degrees.
\begin{lemma}
  $\newmodO{\Gorder}$ is an $\Sintegersnn$\-/graded right $\ThlfunctorOC{\themod}{\context}(\Galias)$\-/module object in $\context$ for any $\Gorder\in\Sintegers$.
\end{lemma}
\begin{proof}
Since  $\newmodO{\Gorder}=\ThlfunctorOCO{\themod}{\context}{\Galias}((\GmodO{\TllX{\themod}{\Gorder}{\Glayer}})_{\Glayer\in \Tcg})$ the claim follows immediately from  Lem\-ma~\hyperref[result:module_version-welldefinedness-object_level]{\ref*{result:module_version-welldefinedness}~\ref*{result:module_version-welldefinedness-object_level}}.
\end{proof}
In contrast, the differential cannot be obtained by any application of $\ThlfunctorOCO{\themod}{\context}{\Galias}$. Consequently, it needs to be checked that the definition makes sense and yields a morphism of $\Sintegersnn$\-/graded right $\ThlfunctorOC{\themod}{\context}(\Galias)$\-/module objects. 
\begin{lemma}
  \label{result:effect_on_ncomplexes-first_helper}
  For any $\Gorder\in \Sintegers$ and $\Glayer\in \Tcg$
\begin{IEEEeqnarray*}{rCl}
\TllX{\themod}{\Gorder-1}{\Glayer}&=&  \TllX{\themod}{\Gorder}{\Glayer}-\Skronecker{\Glayer}{\TlayerX{\Gorder}}.
\end{IEEEeqnarray*}
\end{lemma}
\begin{proof}
Since   $\TllX{\themod}{1}{\TlayerX{\Glayer-(\Gorder-1)}}=\TsliceX{1}-1+\Szeta{\TlayerX{\Glayer-(\Gorder-1)}}{\TlayerX{1}}=\Szeta{\TlayerX{\Glayer-\Gorder+1}}{1}=\Skronecker{\Glayer}{\TlayerX{\Gorder}}$ by  $\TsliceX{1}=1$ and $\TlayerX{1}=1$  the claim follows by  applying Lem\-ma~\ref{result:layer-length-addition-formula} with $(\Gorder-1,1)$ in the role of $(\GlengthI{1},\GlengthI{2})$.       
\end{proof}

\begin{lemma}
  \label{result:main-lemma-graded-resolutions-differentials}
  $\newdiffO{\Gorder}$ is a well\-/defined morphism $\Sfromto{\newmodO{\Gorder}}{\newmodO{\Gorder-1}}$ of $\Sintegersnn$\-/graded right $\ThlfunctorOC{\themod}{\context}(\Galias)$\-/module objects in $\context$ for any $\Gorder\in\Sintegers$.
\end{lemma}
\begin{proof}
\newcommand{\helpertuple}[1]{X_{#1}}
\newcommand{\helpertupleX}[2]{(\helpertuple{#1})_{#2}}
\newcommand{\dummyvariable}{q}
\newcommand{\helperperm}{\rho}
\newcommand{\firsthelpermorphX}[1]{f_{#1}}
\newcommand{\secondhelpermorphX}[2]{h_{#1,#2}}
  \emph{Well\-/definedness.} At first sight it might not be clear that for any $\Glength\in\Sintegersnn$ the definition of $\newdiffOX{\Gorder}{\Glength}$ yields a morphism $\Sfromto{\newmodobjOX{\Gorder}{\Glength}}{\newmodobjOX{\Gorder-1}{\Glength}}$. As 
  $\GdiffOX{\TllX{\themod}{\Gorder}{\TlayerX{\Gorder}}}{\TllX{\themod}{\Glength}{\TlayerX{\Gorder}}}$ is a morphism from $\GmodobjOX{\TllX{\themod}{\Gorder}{\TlayerX{\Gorder}}}{\TllX{\themod}{\Glength}{\TlayerX{\Gorder}}}$  to $\GmodobjOX{\TllX{\themod}{\Gorder}{\TlayerX{\Gorder}}-1}{\TllX{\themod}{\Glength}{\TlayerX{\Gorder}}}$  the definition shows that the domain of $\newdiffOX{\Gorder}{\Glength}$   is indeed $\newmodobjOX{\Gorder}{\Glength}=\bigotimes_{\Glayer=1}^{\themod}\GmodobjOX{\TllX{\themod}{\Gorder}{\Glayer}}{\TllX{\themod}{\Glength}{\Glayer}}$. However, it only betrays that the codomain of  $\newdiffOX{\Gorder}{\Glength}$ is given by
  \begin{IEEEeqnarray*}{rCl}
\bigotimes_{\Glayer=1}^{\themod}\textstyle  \begin{dcases}
    \begin{rcases}
\GmodobjOX{\TllX{\themod}{\Gorder}{\TlayerX{\Gorder}}-1}{\TllX{\themod}{\Glength}{\TlayerX{\Gorder}}} & \text{if }\Glayer=\TlayerX{\Gorder}\\
\GmodobjOX{\TllX{\themod}{\Gorder}{\Glayer}}{\TllX{\themod}{\Glength}{\Glayer}} &\text{otherwise }
    \end{rcases}
\end{dcases},
\end{IEEEeqnarray*}
whereas the supposed codomain is  $\newmodobjOX{\Gorder-1}{\Glength}=\bigotimes_{\Glayer=1}^{\themod}\GmodobjOX{\TllX{\themod}{\Gorder-1}{\Glayer}}{\TllX{\themod}{\Glength}{\Glayer}}$ by definition. However, Lem\-ma~\ref{result:effect_on_ncomplexes-first_helper} guarantees that those two objects are in fact one and the same.
  \par
  \emph{Equivariance.} Given any elements $\leftlength,\rightlength$ of $\Sintegersnn$, it needs to be proved that $\newactionOXX{\Gorder-1}{\leftlength}{\rightlength}\Scomposition (\newdiffOX{\Gorder}{\leftlength}\Smonoidalproduct \SidentityO{\newobjX{\rightlength}})=\newdiffOX{\Gorder}{\leftlength+\rightlength}\Scomposition \newactionOXX{\Gorder}{\leftlength}{\rightlength}$.
  \par
  \emph{Step~1.} 
  For any $\dummyvariable\in\Sintegersnn$ let the tuple  $\helpertuple{\dummyvariable}$ be such that for any $\Gpos\in\SYnumbers{2\themod}$ the entry $\helpertupleX{\dummyvariable}{\Gpos}$ is given by $\GmodobjOX{\TllX{\themod}{\dummyvariable}{\TlayerX{\Gpos}}}{\TllX{\themod}{\leftlength}{\TlayerX{\Gpos}}}$ if $\TsliceX{\Gpos}=1$ and by $\GobjX{\TllX{\themod}{\rightlength}{\TlayerX{\Gpos}}}$ if $\TsliceX{\Gpos}=2$.  Since by definition
  \begin{IEEEeqnarray*}{rCl}
    \IEEEeqnarraymulticol{3}{l}{
      \newdiffOX{\Gorder}{\leftlength}\Smonoidalproduct \SidentityO{\newobjX{\rightlength}}
    }\\
\hspace{.25em}    &=&\bigotimes_{\Glayer=1}^{\themod}
  \begin{dcases}
    \begin{rcases}
\GdiffOX{\TllX{\themod}{\Gorder}{\TlayerX{\Gorder}}}{\TllX{\themod}{\leftlength}{\TlayerX{\Gorder}}}      & \Scase\Glayer=\TlayerX{\Gorder}\\
\SidentityO{\GmodobjOX{\TllX{\themod}{\Gorder}{\Glayer}}{\TllX{\themod}{\leftlength}{\Glayer}}} &\Scase\Glayer\neq\TlayerX{\Gorder}
    \end{rcases}
  \end{dcases}\Smonoidalproduct \bigotimes_{\Glayer=1}^{\themod} \SidentityO{\GobjX{\TllX{\themod}{\rightlength}{\Glayer}}}
\end{IEEEeqnarray*}
Remark~\hyperref[result:main-lemma-symmetry-properties-naturality]{\ref*{result:main-lemma-symmetry-properties}~\ref*{result:main-lemma-symmetry-properties-naturality}} implies that
\begin{IEEEeqnarray*}{rCl}
  \textstyle\SbraidingM{\helpertuple{\Gorder-1}}{\helperperm}\Scomposition (\newdiffOX{\Gorder}{\leftlength}\Smonoidalproduct \SidentityO{\newobjX{\rightlength}})
&=&  \textstyle \left(\bigotimes_{\Glayer=1}^{\themod}\firsthelpermorphX{\Glayer}\right)\Scomposition\SbraidingM{\helpertuple{\Gorder}}{\helperperm},\IEEEyesnumber\label{eq:main-lemma-graded-resolutions-differentials-1}
\end{IEEEeqnarray*}
where for any $\Glayer\in\Tcg$
\begin{IEEEeqnarray*}{rCl}
\firsthelpermorphX{\Glayer}\Seqpd
  \begin{dcases}
    \begin{rcases}
\GdiffOX{\TllX{\themod}{\Gorder}{\TlayerX{\Gorder}}}{\TllX{\themod}{\leftlength}{\TlayerX{\Gorder}}}     \Smonoidalproduct\SidentityO{\GobjX{\TllX{\themod}{\rightlength}{\TlayerX{\Gorder-\leftlength}}}} & \Scase\Glayer=\TlayerX{\Gorder}\\
\SidentityO{\GmodobjOX{\TllX{\themod}{\Gorder}{\Glayer}}{\TllX{\themod}{\leftlength}{\Glayer}}}\Smonoidalproduct\SidentityO{\GobjX{\TllX{\themod}{\rightlength}{\TlayerX{\Glayer-\leftlength}}}} &\Scase \Glayer\neq\TlayerX{\Gorder}
    \end{rcases}
  \end{dcases}.
\end{IEEEeqnarray*}
\par
\emph{Step~2.} For any $\dummyvariable\in\Sintegersnn$ and $\Glayer\in \Tcg$ abbreviate
\begin{IEEEeqnarray*}{rCl}
 \secondhelpermorphX{\dummyvariable}{\Glayer}\Seqpd \GactionOXX{\TllX{\themod}{\dummyvariable}{\Glayer}}{\TllX{\themod}{\leftlength}{\Glayer}}{\TllX{\themod}{\rightlength}{\TlayerX{\Glayer-\leftlength}}} .
\end{IEEEeqnarray*}
Then,  for any $\Glayer\in\Tcg$ with $\Glayer\neq \TlayerX{\Gorder}$, since $\TllX{\themod}{\leftlength}{\Glayer}+\TllX{\themod}{\rightlength}{\TlayerX{\Glayer-\leftlength}}=\TllX{\themod}{\leftlength+\rightlength}{\Glayer}$ by Lem\-ma~\ref{result:layer-length-addition-formula},  it follows from  Lem\-ma~\ref{result:effect_on_ncomplexes-first_helper} that 
\begin{IEEEeqnarray*}{rCl}
 \secondhelpermorphX{\Gorder-1}{\Glayer}\Scomposition \firsthelpermorphX{\Glayer}=\SidentityO{\GmodobjOX{\TllX{\themod}{\Gorder}{\Glayer}}{\TllX{\themod}{\leftlength+\rightlength}{\Glayer}}}\Scomposition \secondhelpermorphX{\Gorder}{\Glayer}. \IEEEyesnumber\label{eq:main-lemma-graded-resolutions-differentials-2}
\end{IEEEeqnarray*}
By assumption $\GdiffO{\TllX{\themod}{\Gorder}{\TlayerX{\Gorder}}}$ is a
 $\SmodulefunctorcatX{\Sintegersnn}{\Galias}{\Sintegersnn}$\-/morphism from $\GmodO{\TllX{\themod}{\Gorder}{\TlayerX{\Gorder}}}$ to $\GmodO{\TllX{\themod}{\Gorder}{\TlayerX{\Gorder}}-1}=\GmodO{\TllX{\themod}{\Gorder-1}{\TlayerX{\Gorder}}}$, where the equality holds by Lem\-ma~\ref{result:effect_on_ncomplexes-first_helper}.
Since also $\TllX{\themod}{\leftlength}{\TlayerX{\Gorder}}+\TllX{\themod}{\rightlength}{\TlayerX{\Gorder-\leftlength}}=\TllX{\themod}{\leftlength+\rightlength}{\TlayerX{\Gorder}}$  by Lem\-ma~\ref{result:layer-length-addition-formula}
this implies in particular
\begin{IEEEeqnarray*}{rCl}
  \secondhelpermorphX{\Gorder-1}{\TlayerX{\Gorder}}   \Scomposition \firsthelpermorphX{\TlayerX{\Gorder}}= \GdiffOX{\TllX{\themod}{\Gorder}{\TlayerX{\Gorder}}}{\TllX{\themod}{\leftlength+\rightlength}{\TlayerX{\Gorder}}}\Scomposition\secondhelpermorphX{\Gorder}{\TlayerX{\Gorder}}  . \IEEEyesnumber\IEEEeqnarraynumspace\label{eq:main-lemma-graded-resolutions-differentials-3}
\end{IEEEeqnarray*}
Hence, by \eqref{eq:main-lemma-graded-resolutions-differentials-2} and \eqref{eq:main-lemma-graded-resolutions-differentials-3} together,
\begin{IEEEeqnarray*}{rCl}
\textstyle  \left(\bigotimes_{\Glayer=1}^{\themod} \secondhelpermorphX{\Gorder-1}{\Glayer}\right)\Scomposition\left(\bigotimes_{\Glayer=1}^{\themod} \firsthelpermorphX{\Glayer}\right)&=& \textstyle\newdiffOX{\Gorder}{\leftlength+\rightlength}\Scomposition\left( \bigotimes_{\Glayer=1}^{\themod}\secondhelpermorphX{\Gorder}{\Glayer}\right). \IEEEyesnumber \label{eq:main-lemma-graded-resolutions-differentials-4}
\end{IEEEeqnarray*}
\par
\emph{Step~3.} By definition,  $\newactionOXX{\dummyvariable}{\leftlength}{\rightlength}=(\bigotimes_{\Glayer=1}^{\themod} \secondhelpermorphX{\dummyvariable}{\Glayer})\Scomposition \SbraidingM{\helpertuple{\dummyvariable}}{\helperperm}$ for any $\dummyvariable\in\Sintegersnn$. Therefore, composing \eqref{eq:main-lemma-graded-resolutions-differentials-1} with $\bigotimes_{\Glayer=1}^{\themod} \secondhelpermorphX{\Gorder-1}{\Glayer}$ from the left and using \eqref{eq:main-lemma-graded-resolutions-differentials-4} shows $\newactionOXX{\Gorder-1}{\leftlength}{\rightlength}\Scomposition (\newdiffOX{\Gorder}{\leftlength}\Smonoidalproduct \SidentityO{\newobjX{\rightlength}})=\newdiffOX{\Gorder}{\leftlength+\rightlength}\Scomposition \newactionOXX{\Gorder}{\leftlength}{\rightlength}$ and thus concludes the proof.
\end{proof}
Because the new differential \enquote{spaces out} the original ones with identities, the construction does not take chain complex to chain complexes. Rather, the transmission of zeros is  \enquote{delayed} by a factor of $\themod$.
\begin{lemma}
  \label{result:layer_lengths-ncomplexes_second_helper}
  For any elements $\Gorder,\Gpos$ of $\Sintegers$
  \begin{IEEEeqnarray*}{rCl}
    \TllX{\themod}{\Gorder-\Gpos}{\TlayerX{\Gorder}}=\TllX{\themod}{\Gorder}{\TlayerX{\Gorder}}-\TsliceX{\Gpos}.
  \end{IEEEeqnarray*}
\end{lemma}
\begin{proof}
  Applying Lem\-ma~\hyperref[result:main-lemma-layer-lengths-further-properties-3]{\ref*{result:main-lemma-layer-lengths-further-properties}~\ref*{result:main-lemma-layer-lengths-further-properties-3}} with $(\Gorder-\Gpos,\Gorder)$ in the role of $(\Glength,\Gpos)$ there yields $\TsliceX{\Gorder-(\Gorder-\Gpos)}=\TsliceX{\Gorder}-\TllX{\themod}{\Gorder-\Gpos}{\TlayerX{\Gorder}}$. Since $\TllX{\themod}{\Gorder}{\TlayerX{\Gorder}}=\TsliceX{\Gorder}-1+\Szeta{\TlayerX{\Gorder}}{\TlayerX{\Gorder}}=\TsliceX{\Gorder}$ by definition, this proves the claim.
\end{proof}

\begin{proposition}
  \label{result:effect_on_generalized_complexes}
  For any $\nullity\in\Sintegersnn$ with $2\leq \nullity$, if $(\GmodO{\Gorder},\GdiffO{\Gorder})_{\Gorder\in\Sintegers}$ is an $\nullity$\-/complex in $\SmodulefunctorcatX{\Sintegersnn}{\Galias}{\Sintegersnn}$, then 
  $(\newmodO{\Gorder},\newdiffO{\Gorder})_{\Gorder\in\Sintegers}$ is a $((\nullity-1)\themod+1)$\-/complex in $\SmodulefunctorcatX{\Sintegersnn}{\ThlfunctorOC{\themod}{\context}(\Galias)}{\Sintegersnn}$.
\end{proposition}
\begin{proof}
  \newcommand{\firsthelper}[2]{g_{#1,#2}}
  \newcommand{\firsthelperX}[3]{(g_{#1,#2})_{#3}}
  \newcommand{\secondhelper}[1]{f_{#1}}
  In the following, while large  monoidal products $\bigotimes$ continue to be meant left-to-right, it will be more convenient to read large compositions $\bigcirc$ right-to-left. In this notation the assumption means that $\bigcirc_{\Gpos=0}^{\nullity-1}\GdiffO{\Gorder-\Gpos}=0$ for any $\Gorder\in \Sintegers$, and what needs to be proved is that $\bigcirc_{\Gpos=0}^{(\nullity-1)\themod}\newdiffO{\Gorder-\Gpos}=0$ for any $\Gorder\in \Sintegers$.
  \par
  \emph{Step~1: Finding a sufficient condition.}
  For any $\Gpos\in\Sintegers$ and $\Glayer\in \Tcg$ let $\firsthelper{\Gpos}{\Glayer}$ be $\GdiffO{\TllX{\themod}{\Gpos}{\Glayer}}$ if $\Glayer=\TlayerX{\Gpos}$ and $\SidentityO{\GmodobjO{\TllX{\themod}{\Gpos}{\Glayer}}}$ if $\Glayer\neq \TlayerX{\Gpos}$. For fixed  $\Gorder\in \Sintegers$ and $\Glength\in\Sintegersnn$ the definitions and the interchange law of $\context$ imply
  \begin{IEEEeqnarray*}{rCl}
    \textstyle\bigcirc_{\Gpos=0}^{(\nullity-1)\themod}\newdiffOX{\Gorder-\Gpos}{\Glength}&=&\textstyle \bigcirc_{\Gpos=0}^{(\nullity-1)\themod}\left(\bigotimes_{\Glayer=1}^{\themod}\firsthelperX{\Gorder-\Gpos}{\Glayer}{\TllX{\themod}{\Glength}{\Glayer}}\right)\\
    &=&\textstyle \bigotimes_{\Glayer=1}^{\themod}\left(\bigcirc_{\Gpos=0}^{(\nullity-1)\themod}\firsthelperX{\Gorder-\Gpos}{\Glayer}{\TllX{\themod}{\Glength}{\Glayer}}\right).
  \end{IEEEeqnarray*}
  Since $\Smonoidalproduct$ distributes over zero objects it follows that, in order to prove $\bigcirc_{\Gpos=0}^{(\nullity-1)\themod}\newdiffOX{\Gorder-\Gpos}{\Glength}=0$, it is sufficient to exhibit some $\Glayer\in \Tcg$ such that $\bigcirc_{\Gpos=0}^{(\nullity-1)\themod}\firsthelperX{\Gorder-\Gpos}{\Glayer}{\TllX{\themod}{\Glength}{\Glayer}}=0$. In particular, showing that $\Glayer=\TlayerX{\Gorder}$ has this property would be enough. In fact, rather than proving that just $\bigcirc_{\Gpos=0}^{(\nullity-1)\themod}\firsthelperX{\Gorder-\Gpos}{\TlayerX{\Gorder}}{\TllX{\themod}{\Glength}{\TlayerX{\Gorder}}}=0$ it will be shown that, if $\secondhelper{\Gpos}\Seqpd \firsthelper{\Gpos}{\TlayerX{\Gorder}}$ for any $\Gpos\in\Sintegers$, then 
  \begin{IEEEeqnarray*}{rCl}
    \bigcirc_{\Gpos=0}^{(\nullity-1)\themod}\secondhelper{\Gorder-\Gpos}=0\IEEEyesnumber\label{eq:effect_on_ncomplexes-0}
  \end{IEEEeqnarray*}
  outright.
  \par
  \emph{Step~2: Checking the sufficient condition.} By reassociating in  $\bigcirc$  and reindexing,  one finds
  \begin{IEEEeqnarray*}{rCl}
    \IEEEeqnarraymulticol{3}{l}{    \bigcirc_{\Gpos=0}^{(\nullity-1)\themod}\secondhelper{\Gorder-\Gpos}
    }\\
    \hspace{3em}&=&\left(\bigcirc_{\Gslice=1}^{\nullity-1}\left(\bigcirc_{\Glayer=1}^{\themod}\secondhelper{\Gorder-((\Gslice-1)\themod+\Glayer)}\right)\right)\circ \secondhelper{\Gorder}\\
    &=&\left(\bigcirc_{\Gslice=1}^{\nullity-1}\left(\secondhelper{\Gorder-((\Gslice-1)\themod+\themod)}\circ\left(\bigcirc_{\Glayer=1}^{\themod-1}\secondhelper{\Gorder-((\Gslice-1)\themod+\Glayer)}\right)\right)\right)\circ \secondhelper{\Gorder}.\IEEEeqnarraynumspace\IEEEyesnumber\label{eq:effect_on_ncomplexes-1}
  \end{IEEEeqnarray*}
  \par
  For any $\Gslice\in \SYnumbers{\nullity-1}$ and $\Glayer\in \Tcg$ the definitions and Lem\-ma~\ref{result:layer_lengths-ncomplexes_second_helper} have the following implications for $\secondhelper{\Gorder-((\Gslice-1)\themod+\Glayer)}$.
  \begin{itemize}
  \item   If $\Glayer=\themod$, then $\TlayerX{\Gorder-((\Gslice-1)\themod+\Glayer)}=\TlayerX{\Gorder}$, which is why $\secondhelper{\Gorder-((\Gslice-1)\themod+\themod)}=\firsthelper{\Gorder-((\Gslice-1)\themod+\themod)}{\TlayerX{\Gorder}}=\GdiffO{\TllX{\themod}{\Gorder-((\Gslice-1)\themod+\themod)}{\TlayerX{\Gorder}}}$. Be\-cause $\Gpos=(\Gslice-1)\themod+\themod$ satisfies $\TsliceX{\Gpos}=\Gslice$ it follows that $\TllX{\themod}{\Gorder-\Gpos}{\TlayerX{\Gorder}}=\TllX{\themod}{\Gorder}{\TlayerX{\Gorder}}-\Gslice$. Consequently,
    \begin{IEEEeqnarray*}{rCl}
      \secondhelper{\Gorder-((\Gslice-1)\themod+\themod)}=\GdiffO{\TllX{\themod}{\Gorder}{\TlayerX{\Gorder}}-\Gslice}.\IEEEyesnumber\label{eq:effect_on_ncomplexes-2}
    \end{IEEEeqnarray*}
  \item If, alternatively, $\Glayer\neq \themod$, then $\TlayerX{\Gorder-((\Gslice-1)\themod+\Glayer)}=\TlayerX{\Gorder+\Glayer}\neq \TlayerX{\Gorder}$. Hence, $\secondhelper{\Gorder-((\Gslice-1)\themod+\Glayer)}=\firsthelper{\Gorder-((\Gslice-1)\themod+\Glayer)}{\TlayerX{\Gorder}}=\SidentityO{\GmodobjO{\TllX{\themod}{\Gorder-((\Gslice-1)\themod+\Glayer)}{\TlayerX{\Gorder}}}}$. For $\Gpos=(\Gslice-1)\themod+\Glayer$ it is still true that $\TsliceX{\Gpos}=\Gslice$, which is why $\TllX{\themod}{\Gorder-\Gpos}{\TlayerX{\Gpos}}=\TllX{\themod}{\Gorder}{\TlayerX{\Gorder}}-\Gslice$. In particular, the morphism
    \begin{IEEEeqnarray*}{rCl}
      \secondhelper{\Gorder-((\Gslice-1)\themod+\Glayer)}=\SidentityO{\GmodobjO{\TllX{\themod}{\Gorder}{\TlayerX{\Gorder}}-\Gslice}}\IEEEyesnumber\label{eq:effect_on_ncomplexes-3}
    \end{IEEEeqnarray*}
is independent  of $\Glayer$.
\end{itemize}
\par 
Because also $\secondhelper{\Gorder}=\firsthelper{\Gorder}{\TlayerX{\Gorder}}=\GdiffO{\TllX{\themod}{\Gorder}{\TlayerX{\Gorder}}}$ by definition, inserting \eqref{eq:effect_on_ncomplexes-2} and \eqref{eq:effect_on_ncomplexes-3} into \eqref{eq:effect_on_ncomplexes-1} yields
  \begin{IEEEeqnarray*}{rCl}
\bigcirc_{\Gpos=0}^{(\nullity-1)\themod}\secondhelper{\Gorder-\Gpos}
&=&\left(\bigcirc_{\Gslice=1}^{\nullity-1}\GdiffO{\TllX{\themod}{\Gorder}{\TlayerX{\Gorder}}-\Gslice}\right)\circ \GdiffO{\TllX{\themod}{\Gorder}{\TlayerX{\Gorder}}}\\
&=&\bigcirc_{\Gpos=0}^{\nullity-1}\GdiffO{\TllX{\themod}{\Gorder}{\TlayerX{\Gorder}}-\Gpos}.
  \end{IEEEeqnarray*}
Since this is zero by assumption, \eqref{eq:effect_on_ncomplexes-0} holds, which proves  the overall claim  by Step~1.
\end{proof}

}
{
      \newcommand{\Galias}{\mathcal{A}}  
      \newcommand{\Gobj}{A}
    \newcommand{\GobjX}[1]{\Gobj_{#1}}
  \newcommand{\newobj}{\Gobj'}
  \newcommand{\newobjX}[1]{\newobj_{#1}}
  \newcommand{\Gmult}{m}
  \newcommand{\GmultXX}[2]{\Gmult_{#1,#2}}
  \newcommand{\newalias}{\Galias'}  
  \newcommand{\newmult}{\Gmult'}
  \newcommand{\newmultXX}[2]{\newmult_{#1,#2}}  
    \newcommand{\Gmorph}{\mathcal{j}}
    \newcommand{\GmorphX}[1]{\Gmorph_{#1}}
    \newcommand{\versymbol}{{\scriptscriptstyle \square}}
    \newcommand{\verobj}{\Gobj^{\versymbol}}
    \newcommand{\verobjX}[1]{\verobj_{#1}}
    \newcommand{\vermult}{\Gmult^{\versymbol}}
    \newcommand{\vermultXX}[2]{\vermult_{#1,#2}}
    
    \subsection{Projective geometry aspect}
    \label{division:further_properties-projecive_geometry_aspect}
\newcommand{\Tveronese}[1]{\mathfrak{V}_{#1}}
\newcommand{\TveroneseOC}[2]{\mathfrak{V}_{#1,#2}}
\newcommand{\anynumber}{d}
It deserves pointing out that from the viewpoint of nc projective geometry (but not nc affine geometry) the construction $\Thlfunctor$ is uninteresting.
\subsubsection{Veronese functors}
There is a certain family of operations one can carry out on $\Sintegersnn$\-/graded monoid objects in absolutely any monoidal category $\context$. For any $\anynumber\in\Sintegersp$ the $\anynumber$\-/th \emph{Veronese} is the endofunctor  $\TveroneseOC{\anynumber}{\context}$  of $\SmonfunctorcatX{\Sintegersnn}{\context}$ defined as follows.
\begin{itemize}
\item For any $\Sintegersnn$\-/graded monoid object $\Galias=(\Gobj,\Gmult)$ in $\context$ the image $\TveroneseOC{\anynumber}{\context}(\Galias)$ is the pair $(\verobj,\vermult)$ where $\verobjX{\Glength}=\GobjX{\Glength\anynumber}$ for any $\Glength\in\Sintegersnn$ and $\vermultXX{\GlengthI{1}}{\GlengthI{2}}=\GmultXX{\GlengthI{1}\anynumber}{\GlengthI{2}\anynumber}$ for any elements $\GlengthI{1},\GlengthI{2}$ of $\Sintegersnn$.
\item $(\TveroneseOC{\anynumber}{\context}(\Gmorph))_{\Glength}\Seqpd \GmorphX{\Glength\anynumber}$ for any morphism $\Gmorph$ of $\Sintegersnn$\-/graded monoid objects in $\context$.
\end{itemize}
\subsubsection{Composition of the endofunctors with Veronese functors}
For any $\themod\in\Sintegersp$ the  $\themod$\-/th Veronese of $\ThlfunctorOC{\themod}{\context}$ is   the $\themod$\-/th Segre power.
\begin{lemma}
  \label{result:magic_numbers-multiples}
$\TllX{\themod}{\Glength\themod}{\Glayer}=\Glength$ for any $\Glength\in\Sintegers$ and $\Glayer\in \Tcg$.
\end{lemma}
\begin{proof}
  Since $\Glength\themod=(\Glength-1)\themod+\themod$ and thus $\TsliceX{\Glength\themod}=\Glength$ and $\TlayerX{\Glength\themod}=\themod$, by definition, $\TllX{\themod}{\Glength\themod}{\Glayer}=\TsliceX{\Glength\themod}-1+\Szeta{\Glayer}{\TlayerX{\Glength\themod}}=\Glength-1+\Szeta{\Glayer}{\themod}=\Glength$ because $\Glayer\leq \themod$.
\end{proof}
\begin{proposition}
  \label{result:veronese-is-segre_power}
$\TveroneseOC{\themod}{\context}\Scomposition\ThlfunctorOC{\themod}{\context}=(\Sargph)^{\segreprodX\themod}$.
\end{proposition}
\begin{proof}
  \newcommand{\vernewsymbol}{\scalebox{.45}{$\square$} \hspace{-.5pt}\mybar}
  \newcommand{\vernewalias}{\Galias^{\vernewsymbol}}
  \newcommand{\vernewobj}{\Gobj^{\vernewsymbol}}
  \newcommand{\vernewobjX}[1]{\vernewobj_{#1}}
  \newcommand{\vernewmult}{\Gmult^{\vernewsymbol}}
  \newcommand{\vernewmultXX}[2]{\vernewmult_{#1,#2}}
  \newcommand{\prodsymbol}{\bullet}  
  \newcommand{\prodalias}{\Galias^{\prodsymbol}}
  \newcommand{\prodobj}{\Gobj^{\prodsymbol}}
  \newcommand{\prodobjX}[1]{\prodobj_{#1}}
  \newcommand{\prodmult}{\Gmult^{\prodsymbol}}
  \newcommand{\prodmultXX}[2]{\prodmult_{#1,#2}}
  \newcommand{\atuple}{X}
  \newcommand{\atupleX}[1]{\atuple_{#1}}
  \newcommand{\leftlength}{\GlengthI{1}}
  \newcommand{\rightlength}{\GlengthI{2}}
  Let   $\Galias=(\Gobj,\Gmult)$  be any $\Sintegersnn$\-/graded monoid object in $\context$, and let $\newalias\Seqpd (\newobj,\newmult) \Seqpd \ThlfunctorOC{\themod}{\context}(\Galias)$, and $\vernewalias\Seqpd (\vernewobj,\vernewmult)\Seqpd \TveroneseOC{\themod}{\context}(\newalias)$, as well as $\prodalias\Seqpd (\prodobj,\prodmult)\Seqpd \Galias^{\segreprodX\themod}$. Then,
  $\vernewobjX{\Glength}=\newobjX{\Glength\themod}=\bigotimes_{\Glayer=1}^{\themod}\GobjX{\TllX{\themod}{\Glength\themod}{\Glayer}}=(\GobjX{\Glength})^{\Smonoidalproduct\themod}=\prodobjX{\Glength}$ by Lem\-ma~\ref{result:magic_numbers-multiples}. By the same lemma, for any elements $\leftlength,\rightlength$ of $\Sintegersnn$, if $\atupleX{\Gpos}\Seqpd \GobjX{\TllX{\themod}{\GlengthI{\TsliceX{\Gpos}}\themod}{\TlayerX{\Gpos}}}=\GobjX{\GlengthI{\TsliceX{\Gpos}}}$ for any $\Gpos\in\SYnumbers{2\themod}$, then $\Pcycle{\themod}{\leftlength\themod}=\SidentityO{\themod}$, and thus $\Twrperm{\themod}{\leftlength\themod}=\Punshuffle{2}{\themod}\Scomposition (\SidentityO{\themod}\Smonoidalproduct\Pcycle{\themod}{\leftlength\themod})=\Punshuffle{2}{\themod}$, and hence $\vernewmultXX{\leftlength}{\rightlength}=\newmultXX{\leftlength\themod}{\rightlength\themod}=\left(\bigotimes_{\Glayer=1}^{\themod}\GmultXX{\TllX{\themod}{\leftlength\themod}{\Glayer}}{\TllX{\themod}{\rightlength\themod}{\TlayerX{\Glayer-\leftlength\themod}}}\right)\Scomposition\SbraidingM{\atuple}{\Twrperm{\themod}{\leftlength\themod}}=(\GmultXX{\leftlength}{\rightlength})^{\Smonoidalproduct\themod}\Scomposition \SbraidingM{\GobjX{\leftlength},\ldots,\GobjX{\leftlength},\GobjX{\rightlength},\ldots,\GobjX{\rightlength}}{\Punshuffle{2}{\themod}}=\prodmultXX{\leftlength}{\rightlength}$. In conclusion, $\vernewalias=\prodalias$. The proof that $\TveroneseOC{\themod}{\context}\Scomposition\ThlfunctorOC{\themod}{\context}=(\Sargph)^{\segreprodX\themod}$ also holds on morphisms is similar.
\end{proof}
}

{
  \newcommand{\dummycat}{\mathbf{V}}
  \newcommand{\dummymoncat}{\mathbf{V}}
  \newcommand{\Scomposite}[2]{\langle #1,#2\rangle}
  \newcommand{\Sproducttwo}[2]{#1\times #2}
    \newcommand{\Srefines}{\mathnormal{\subseteq}}
    \newcommand{\SrefinesX}{\mathbin{\subseteq}}
    \newcommand{\SprojectionX}[3]{\pi^{#1}_{#2, #3}}
    \newcommand{\Sconverse}[1]{#1^{\dagger}}
    \newcommand{\Sspancomposition}{\mathnormal{\circ}_{\mathrm{sp}}}
    \newcommand{\SspancompositionX}{\mathbin{\circ_{\mathrm{sp}}}}
  \newcommand{\Sinducedrel}{\mathrm{rel}}
  \newcommand{\SinducedrelX}[1]{\Sinducedrel(#1)}  
  \newcommand{\Sdirimg}{\to}
  \newcommand{\SdirimgXX}[2]{#1(#2)}
  
  \section{Via generators and relations}
  \label{division:via_generators_and_relations}
  In certain symmetric monoidal categories $\context$ monoid objects admit presentations by generators and relations. Under additional assumptions on $\context$ and with  the help of $\TuncollatorX{\themod}{\context}$ the operation $\ThlfunctorOC{\themod}{\context}$ can be extended to presentations of $\Sintegersnn$\-/graded monoid objects generated in degree $1$ for any $\themod\in\Sintegersp$.

  \subsection{Regular categories}
  \label{division:via_generators_and_relations-regular_categories}
  This section recalls the definitions and results about regular and Barr\-/exact categories (as developed in \cite{Barr1971}) relevant to this article.
  \subsubsection{Spans}
  \label{division:via_generators_and_relations-regular_categories-spans}
  {
    \newcommand{\asomeobj}{X}
    \newcommand{\adomobj}{X}
    \newcommand{\acodobj}{Y}
    \newcommand{\spobj}{S}
    \newcommand{\aleft}{s_1}
    \newcommand{\aright}{s_2}
    \newcommand{\spobjalt}{S'}
    \newcommand{\aleftalt}{s_1'}
    \newcommand{\arightalt}{s_2'}
    \newcommand{\aiso}{u}
  \newcommand{\firstobj}{X}
  \newcommand{\secondobj}{Y}
  \newcommand{\thirdobj}{Z}
  \newcommand{\prerel}{\mathsf{R}}
  \newcommand{\postrel}{\mathsf{S}}
  \newcommand{\prerelrep}{r}
  \newcommand{\prerelrepobj}{R}
  \newcommand{\prerelrepleft}{\prerelrep_{1}}
  \newcommand{\prerelrepright}{\prerelrep_{2}}
  \newcommand{\postrelrep}{s}
  \newcommand{\postrelrepobj}{S}
  \newcommand{\postrelrepleft}{\postrelrep_{1}}
  \newcommand{\postrelrepright}{\postrelrep_{2}}
  \newcommand{\pbpostrelrepleft}{p_1}
  \newcommand{\pbprerelrepright}{p_2}
  \newcommand{\pbobj}{P}
    In any category, for any two objects $\adomobj$ and $\acodobj$ a \emph{span} $\Sfromto{\adomobj}{\acodobj}$ is any pair $(\aleft,\aright)$ of morphisms $\Sxfromto{\aleft}{\spobj}{\adomobj}$ and $\Sxfromto{\aright}{\spobj}{\acodobj}$ with any common domain $\spobj$. Such a pair is called \emph{equivalent} to a parallel span  $(\aleftalt,\arightalt)$ consisting of morphisms $\Sxfromto{\aleftalt}{\spobjalt}{\adomobj}$ and $\Sxfromto{\arightalt}{\spobjalt}{\acodobj}$ if there exists an isomorphism  $\Sxfromto{\aiso}{\spobjalt}{\spobj}$ with $\aleftalt=\aleft\Scomposition \aiso$ and $\arightalt=\aright\Scomposition \aiso$. The equivalence classes of spans $\Sfromto{\adomobj}{\acodobj}$ will be referred to as \emph{span classes} $\Sfromto{\adomobj}{\acodobj}$. In general, they do not form a set but a proper class.
    \par
    For each object $\asomeobj$  the \emph{identity span class} is the span class $\Sfromto{\asomeobj}{\asomeobj}$ containing the \emph{diagonal span} $(\SidentityO{\asomeobj},\SidentityO{\asomeobj})$ of $\asomeobj$.
    \par
    For any two objects $\adomobj$ and $\acodobj$ an involutive  mapping $\Sdagger$ from the span classes $\Sfromto{\adomobj}{\acodobj}$ to the span classes $\Sfromto{\acodobj}{\adomobj}$ is well\-/defined by sending the span class of any span $(\aleft,\aright)$ to the span class of $(\aright,\aleft)$, its \emph{converse} span class.
    \par
    If the category admits pullbacks, span classes can be composed: Given any span classes $\Sxfromto{\prerel}{\firstobj}{\secondobj}$ and $\Sxfromto{\postrel}{\secondobj}{\thirdobj}$, the composition $\postrel\SspancompositionX\prerel$ is defined as the span class of $(\prerelrepleft\Scomposition\pbpostrelrepleft,\postrelrepright\Scomposition\pbprerelrepright)$, where $(\prerelrepleft,\prerelrepright)$ is any representative of  $\prerel$, where $(\postrelrepleft,\postrelrepright)$ is any representative of $\postrel$, and where $(\pbpostrelrepleft,\pbprerelrepright)$ is any pullback of $(\prerelrepright,\postrelrepleft)$.
      \begin{IEEEeqnarray*}{rCl}
    \begin{tikzpicture}
      \def\dx{1cm}
      \def\dy{1cm}
      \node (ul) at ({0*\dx},{2.5*\dy}) {$\firstobj$};
      \node (um) at ({2.5*\dx},{2.5*\dy}) {$\secondobj$};
      \node (ur) at ({5*\dx},{2.5*\dy}) {$\thirdobj$};
      \node (ml) at ({1.25*\dx},{1.25*\dy}) {$\prerelrepobj$};
      \node (mr) at ({3.75*\dx},{1.25*\dy}) {$\postrelrepobj$};
      \node (l) at ({2.5*\dx},{0*\dy}) {$\pbobj$};
      \draw[commutative diagrams/to head] (l) to node[below left = {-.1 cm}] {$\pbpostrelrepleft$} (ml);
      \draw[commutative diagrams/to head] (l) to node[below right = {-.1 cm}] {$\pbprerelrepright$} (mr);
      \draw[commutative diagrams/to head] (ml) to node[below left = {-.1 cm}] {$\prerelrepleft$} (ul);
      \draw[commutative diagrams/to head] (ml) to node[below right = {-.1 cm}] {$\prerelrepright$} (um);
      \draw[commutative diagrams/to head] (mr) to node[below left = {-.1 cm}] {$\postrelrepleft$} (um);
      \draw[commutative diagrams/to head] (mr) to node[below right = {-.1 cm}] {$\postrelrepright$} (ur);
    \end{tikzpicture}
  \end{IEEEeqnarray*}
This composition turns the span classes into a (in general, locally large) $\Sdagger$\-/category, with the identity span classes as local neutral elements.
\par 
  \newcommand{\relcounter}{j}
  \newcommand{\numberofrels}{k}
  \newcommand{\ioI}[1]{X_{#1}}
  \newcommand{\ibI}[1]{S_{#1}}
  \newcommand{\imI}[2]{s_{#1,#2}}
  \newcommand{\ipbobj}{P}
  \newcommand{\ipbI}[1]{t_{#1}}
  \newcommand{\ipbobjalt}{P'}
  \newcommand{\ipbaltI}[1]{t'_{#1}}
  \newcommand{\imediator}{h}
  \newcommand{\morphcounter}{i}
  \newcommand{\itrelI}[1]{\mathsf{S}_{#1}}
  \newcommand{\itrelrepI}[2]{s_{#1,#2}}  
  \newcommand{\itrelrepleftI}[1]{\itrelrepI{#1}{1}}
  \newcommand{\itrelreprightI}[1]{\itrelrepI{#1}{2}}
  \newcommand{\itobjI}[1]{X_{#1}}
  \newcommand{\limorphI}[1]{p_{#1}}
 
  Composing three or more span classes iteratively effectively uses a limit which involves all components of all the spans except the left component of the first and the right component of the last.
    \begin{IEEEeqnarray*}{rCl}
    \begin{tikzpicture}
      \def\dx{.95cm}
      \def\dy{1cm}
      \node (b1) at ({4*\dx},{-1.*\dy}) {$\scriptstyle\ipbobj$};
      \node[lightgray] (u0) at ({-2*\dx},{1.*\dy}) {$\scriptstyle\ioI{1}$};
      \node (u1) at ({0*\dx},{1.*\dy}) {$\scriptstyle\ioI{2}$};
      \node (u2) at ({2*\dx},{1.*\dy}) {$\scriptstyle\ioI{3}$};
      \node (u3) at ({4*\dx},{1.*\dy}) {};
      \node (u4) at ({6*\dx},{1.*\dy}) {$\scriptstyle\ioI{\numberofrels-1}$};
      \node (u5) at ({8*\dx},{1.*\dy}) {$\scriptstyle\ioI{\numberofrels}$};
      \node[lightgray] (u6) at ({10*\dx},{1*\dy}) {$\scriptstyle\ioI{\numberofrels+1}$};
      \node (l1) at ({-1*\dx},{0*\dy}) {$\scriptstyle\ibI{1}$};
      \node (l2) at ({1*\dx},{0*\dy}) {$\scriptstyle\ibI{2}$};
      \node (l3) at ({3*\dx},{0*\dy}) {$\scriptstyle\ibI{3}$};
      \node (l4) at ({5*\dx},{0*\dy}) {};
      \node (l5) at ({7*\dx},{0*\dy}) {$\scriptstyle\ibI{\numberofrels-1}$};
      \node (l6) at ({9*\dx},{0*\dy}) {$\scriptstyle\ibI{\numberofrels}$};
      \draw[lightgray, commutative diagrams/to head] (l1) to (u0);      
      \draw[commutative diagrams/to head] (l1) to node[below right = {-.15cm}] {\scalebox{.5}{$\imI{1}{2}$}} (u1);
      \draw[commutative diagrams/to head] (l2) to node[below left = {-.15cm}] {\scalebox{.5}{$\imI{2}{1}$}} (u1);
      \draw[commutative diagrams/to head] (l2) to node[below right = {-.15cm}] {\scalebox{.5}{$\imI{2}{2}$}} (u2);
      \draw[commutative diagrams/to head] (l3) to node[below left = {-.15cm}] {\scalebox{.5}{$\imI{3}{1}$}} (u2);
      \draw[commutative diagrams/to head] (l3) to node[below right = {-.15cm}] {\scalebox{.5}{$\imI{3}{2}$}} (u3);
      \draw [very thick, loosely dotted] ({4.5*\dx},{0.5*\dy}) -- ({5.5*\dx},{0.5*\dy});
      \draw[commutative diagrams/to head] (l5) to node[below left = {-.15cm}] {\scalebox{.5}{$\imI{\numberofrels-1}{1}$}} (u4);
      \draw[commutative diagrams/to head] (l5) to node[below right = {-.15cm}] {\scalebox{.5}{$\imI{\numberofrels-1}{2}$}} (u5);
      \draw[commutative diagrams/to head] (l6) to node[below left = {-.15cm}] {\scalebox{.5}{$\imI{\numberofrels}{1}$}} (u5);
      \draw[lightgray, commutative diagrams/to head] (l6) to (u6);
      \draw[commutative diagrams/to head] (b1) to node[below left = {-.15cm}] {\scalebox{.5}{$\ipbI{1}$}} (l1);
      \draw[commutative diagrams/to head] (b1) to node[above right = {-.15cm}] {\scalebox{.5}{$\ipbI{2}$}} (l2);
      \draw[commutative diagrams/to head] (b1) to node[above right = {-.15cm}] {\scalebox{.5}{$\ipbI{3}$}} (l3);
      \draw[commutative diagrams/to head] (b1) to node[above left = {-.15cm}] {\scalebox{.5}{$\ipbI{\numberofrels-1}$}} (l5);
      \draw[commutative diagrams/to head] (b1) to node[below right = {-.15cm}] {\scalebox{.5}{$\ipbI{\numberofrels}$}} (l6);
    \end{tikzpicture}
  \end{IEEEeqnarray*}
  For any $\numberofrels\in\Sintegersnn$ with $2\leq \numberofrels$, any $2\numberofrels-1$ objects $\ioI{2},\ldots,\ioI{\numberofrels},\ibI{1},\ldots,\ibI{\numberofrels}$ and any $(2\numberofrels-2)$\-/tuple of morphisms  $(\imI{\TsliceOX{\morphcounter+1}{2}}{\TlayerOX{\morphcounter+1}{2}})_{\morphcounter\in\SYnumbers{2\numberofrels-2}}$ such that   both $\Sxfromto{\imI{\relcounter}{1}}{\ibI{\relcounter}}{\ioI{\relcounter}}$ if $\relcounter\neq 1$ and $\Sxfromto{\imI{\relcounter}{2}}{\ibI{\relcounter}}{\ioI{\relcounter+1}}$ if $\relcounter\neq \numberofrels$ for any $\relcounter\in\SYnumbers{\numberofrels}$, the following shorthand will be used. Any $\numberofrels$\-/tuple $(\ipbI{1},\ldots,\ipbI{\numberofrels})$ of morphisms with any common domain $\ipbobj$ such that $\Sxfromto{\ipbI{\relcounter}}{\ipbobj}{\ibI{\relcounter}}$ for any $\relcounter\in\SYnumbers{\numberofrels}$ is called a \emph{$\numberofrels$\-/pullback} of $(\imI{\TsliceOX{\morphcounter+1}{2}}{\TlayerOX{\morphcounter+1}{2}})_{\morphcounter\in\SYnumbers{2\numberofrels-2}}$ if and only if two conditions are met. First, $\imI{\relcounter}{2}\Scomposition \ipbI{\relcounter}=\imI{\relcounter+1}{1}\Scomposition\ipbI{\relcounter+1}$ for any $\relcounter\in\SYnumbers{\numberofrels}$ with $\relcounter\neq \numberofrels$. Second, for any second tuple $(\ipbaltI{1},\ldots,\ipbaltI{\numberofrels})$ of morphisms with any common domain $\ipbobjalt$ such that $\Sxfromto{\ipbaltI{\relcounter}}{\ipbobjalt}{\ibI{\relcounter}}$ for any $\relcounter\in\SYnumbers{\numberofrels}$ and with $\imI{\relcounter}{2}\Scomposition \ipbI{\relcounter}=\imI{\relcounter+1}{1}\Scomposition\ipbI{\relcounter+1}$ for any $\relcounter\in\SYnumbers{\numberofrels}$ with $\relcounter\neq \numberofrels$ there exists a unique morphism $\Sxfromto{\imediator}{\ipbobjalt}{\ipbobj}$ with $\ipbaltI{\relcounter}=\ipbI{\relcounter}\Scomposition \imediator$ for any $\relcounter\in\SYnumbers{\numberofrels}$. Any category with ordinary pullbacks has $\numberofrels$\-/pullbacks for any $\numberofrels\in\Sintegersnn$ with $2\leq \numberofrels$.
  \par
  Given any span $(\itrelrepleftI{\relcounter},\itrelreprightI{\relcounter})$ representing any span class $\Sxfromto{\itrelI{\relcounter}}{\itobjI{\relcounter}}{\itobjI{\relcounter+1}}$ between any objects $\itobjI{\relcounter}$ and $\itobjI{\relcounter+1}$ for each $\relcounter\in\SYnumbers{\numberofrels}$, the composition $\itrelI{\numberofrels}\SspancompositionX \cdots\SspancompositionX\itrelI{1}$ is exactly the span class of $(\itrelrepleftI{1}\ScompositionX\limorphI{1},\itrelreprightI{\numberofrels}\ScompositionX\limorphI{\numberofrels})$, where $(\limorphI{1},\ldots,\limorphI{\numberofrels})$ is any $\numberofrels$\-/pullback of $(\itrelrepI{\TsliceOX{\morphcounter+1}{2}}{\TlayerOX{\morphcounter+1}{2}})_{\morphcounter\in\SYnumbers{2\numberofrels-2}}$.
  \par
  \newcommand{\afunctor}{\mathbf{g}}
    \newcommand{\aspan}{\mathsf{S}}
    \newcommand{\aspanleft}{s_1}
    \newcommand{\aspanright}{s_2}
Any functor $\afunctor$ between any categories descends to a mapping between span classes: For any objects $\adomobj$ and $\acodobj$ and any span class $\Sxfromto{\aspan}{\adomobj}{\acodobj}$ in the domain of $\afunctor$ the span class $\SdirimgXX{\afunctor}{\aspan}$ of $(\afunctor(\aspanleft),\afunctor(\aspanright))$ in the codomain of $\afunctor$ is independent of the choice of the  span $(\aspanleft,\aspanright)$ representing $\aspan$.  If both categories have pullbacks and if  $\afunctor$ preserves them, then the assignment $\aspan\mapsto\SdirimgXX{\afunctor}{\aspan}$ defines a $\Sdagger$\-/functor between the span class categories. Moreover, any pullback\-/preserving functor   preserves $\numberofrels$\-/pull\-backs for any $\numberofrels\in\Sintegersnn$ with $2\leq \numberofrels$.
 }

 \subsubsection{Relations}
 \label{division:via_generators_and_relations-regular_categories-relations}
 {
    \newcommand{\arel}{\mathsf{R}}
    \newcommand{\arelalt}{\mathsf{S}}
    \newcommand{\arelleft}{r_1}
    \newcommand{\arelright}{r_2}
    \newcommand{\arelleftalt}{s_1}
    \newcommand{\arelrightalt}{s_2}
    \newcommand{\amed}{d}
    \newcommand{\arelobj}{R}
    \newcommand{\arelobjalt}{S}
    \newcommand{\asomeobj}{X}
    \newcommand{\adomobj}{X}
    \newcommand{\acodobj}{Y}
    \newcommand{\spobj}{S}
    \newcommand{\aleft}{s_1}
    \newcommand{\aright}{s_2}
    \newcommand{\spobjalt}{S'}
    \newcommand{\aleftalt}{s_1'}
    \newcommand{\arightalt}{s_2'}
    \newcommand{\aiso}{u}
    In any category, a \emph{relation} $\Sfromto{\adomobj}{\acodobj}$ between any objects $\adomobj$ and $\acodobj$ is any  span class $\Sfromto{\adomobj}{\acodobj}$ which contains a span $(\aleft,\aright)$ which is jointly monic. In fact, all spans representing a relation are jointly monic. For any object $\asomeobj$ relations $\Sfromto{\asomeobj}{\asomeobj}$ are more simply called relations \emph{on} $\asomeobj$.
    \par
    Moreover, the (generally proper) class of relations $\Sfromto{\adomobj}{\acodobj}$ can be partially ordered: A relation $\arel$ is said to be \emph{contained} in a second relation $\arelalt$, in symbols: $\arel\SrefinesX\arelalt$, if there exist a span $(\arelleft,\arelright)$ with any  domain $\arelobj$ representing $\arel$ and a span $(\arelleftalt,\arelrightalt)$ with any domain $\arelobjalt$ representing $\arelalt$ and a (necessarily unique and monic) morphism $\Sxfromto{\amed}{\arelobj}{\arelobjalt}$  with $\arelleft=\arelleftalt\Scomposition\amed$ and $\arelright=\arelrightalt\Scomposition\amed$. If so, then such a morphism $\amed$ can in fact be found between any representatives $(\arelleft,\arelright)$ of $\arel$ and $(\arelleftalt,\arelrightalt)$ of $\arelalt$.
    \par
    The identity span class of any object $\asomeobj$ is a relation on $\asomeobj$. And, for any objects $\adomobj$ and $\acodobj$ the converse $\arel\SdaggerP$ of any relation $\Sxfromto{\arel}{\adomobj}{\acodobj}$ is a relation $\Sfromto{\acodobj}{\adomobj}$. However, even if the category in question has pullbacks, the composition of two span classes  which are relations need not be a relation. 
 }

 \subsubsection{Regular categories}
 \label{division:via_generators_and_relations-regular_categories-regular_categories}
    {
      \newcommand{\anydomobj}{X}
      \newcommand{\anycodobj}{Y}
  \newcommand{\anymorph}{f}
  \newcommand{\anyimage}{I}
  \newcommand{\anyepi}{e}
  \newcommand{\anymono}{m}
  \newcommand{\anyimagealt}{\tilde{I}}
  \newcommand{\anyepialt}{\tilde{e}}
  \newcommand{\anymonoalt}{\tilde{m}}
  \newcommand{\anyiso}{u}
  \newcommand{\anyleftmorph}{f}
  \newcommand{\anyrightmorph}{g}
  \newcommand{\anydiagonal}{d}
  \newcommand{\anyupperleftobj}{X}
  \newcommand{\anyupperrightobj}{I_1}
  \newcommand{\anylowerleftobj}{I_2}
  \newcommand{\anylowerrightobj}{Y}
  In any category,  a \emph{regular epimorphism} is any morphism that is the coequalizer of an endospan, i.e., of a pair of parallel morphisms. A \emph{kernel pair} is any pullback of two copies of the same morphism. 
  \par 
  Any category is called \emph{regular} if
  \begin{itemize}
  \item it has all finite limits,
  \item any kernel pair has a coequalizer, and
  \item any pullback of a regular epimorphism is a regular epimorphism.
  \end{itemize}
  In a regular category, the subcategories of regular epimorphisms and of monomorphisms together form an orthogonal factorization system.
  \par
  In particular, those subcategories exhibit the \emph{lifting property}: For any four objects $\anyupperleftobj,\anylowerrightobj,\anyupperrightobj,\anylowerleftobj$, any regular epimorphism $\Sxfromto{\anyepi}{\anyupperleftobj}{\anyupperrightobj}$, any monomorphism $\Sxfromto{\anymono}{\anylowerleftobj}{\anylowerrightobj}$ and any two arbitrary morphisms $\Sxfromto{\anyleftmorph}{\anyupperleftobj}{\anylowerleftobj}$ and $\Sxfromto{\anyrightmorph}{\anyupperrightobj}{\anylowerrightobj}$ with $\anyrightmorph\Scomposition\anyepi=\anymono\Scomposition\anyleftmorph$ there exists a unique \emph{diagonal} morphism $\Sxfromto{\anydiagonal}{\anyupperrightobj}{\anylowerleftobj}$ such that $\anydiagonal\Scomposition \anyepi=\anyleftmorph$ and $\anymono\Scomposition \anydiagonal=\anyrightmorph$.
  \begin{IEEEeqnarray*}{rCl}
    \begin{tikzpicture}
      \def\dx{1cm}
      \def\dy{1cm}
      \node (ul) at ({0*\dx},{2*\dy}) {$\anyupperleftobj$};
      \node (ur) at ({2*\dx},{2*\dy}) {$\anyupperrightobj$};
      \node (ll) at ({0*\dx},{0*\dy}) {$\anylowerleftobj$};
      \node (lr) at ({2*\dx},{0*\dy}) {$\anylowerrightobj$};
      \draw[commutative diagrams/two heads] (ul) to node[above] {$\anyepi$} (ur);
      \draw[commutative diagrams/to head] (ul) to node[left] {$\anyleftmorph$} (ll);
      \draw[commutative diagrams/to head] (ur) to node[right] {$\anyrightmorph$} (lr);
      \draw[commutative diagrams/to head, commutative diagrams/hook] (ll) to node[below] {$\anymono$} (lr);
      \draw[commutative diagrams/to head, densely dotted] (ur) to node[above left] {$\exists!\anydiagonal$} (ll);
    \end{tikzpicture}
  \end{IEEEeqnarray*}
\par 
  Furthermore, for any objects $\anydomobj$ and $\anycodobj$ and any morphism $\Sxfromto{\anymorph}{\anydomobj}{\anycodobj}$ there exists a pair  $(\anyepi,\anymono)$, an \emph{(epi-mono-)factorization} of $\anymorph$, and an object $\anyimage$, the \emph{image object} of $(\anyepi,\anymono)$, such that $\Sxfromto{\anyepi}{\anydomobj}{\anyimage}$ is a regular epimorphism, such that  $\Sxfromto{\anymono}{\anyimage}{\anycodobj}$ is a monomorphism, and such that $\anymorph=\anymono\Scomposition\anyepi$. By the lifting property, for any second factorization $(\anyepialt,\anymonoalt)$ of $\anymorph$ with any image object $\anyimagealt$ there is a unique isomorphism $\Sxfromto{\anyiso}{\anyimage}{\anyimagealt}$ with $\anymono=\anymonoalt\Scomposition\anyiso$ and $\anyepi=\anyiso\Scomposition\anyepialt$. 
}
\subsubsection{Calculus of relations}
\label{division:via_generators_and_relations-regular_categories-calculus_of_relations}
{
  \newcommand{\Rdomobj}{X}
  \newcommand{\Rcodobj}{Y}
  \newcommand{\Rspan}{\mathsf{S}}
  \newcommand{\Rspanobj}{S}
  \newcommand{\RspanI}[1]{s_{#1}}  
  \newcommand{\Rrel}{\mathsf{R}}
  \newcommand{\Rrelobj}{R}
  \newcommand{\RrelI}[1]{r_{#1}}
  \newcommand{\Repi}{e}
  \newcommand{\Rmono}{m}
  \newcommand{\Rimg}{I}
  \newcommand{\Rprojleft}{\SprojectionX{1}{\Rdomobj}{\Rcodobj}}
  \newcommand{\Rprojright}{\SprojectionX{2}{\Rdomobj}{\Rcodobj}}
  \newcommand{\Rcomposite}{\Scomposite{\RspanI{1}}{\RspanI{2}}}
  \newcommand{\Rprod}{\Sproducttwo{\Rdomobj}{\Rcodobj}}
  \newcommand{\firstobj}{X}
  \newcommand{\secondobj}{Y}
  \newcommand{\thirdobj}{Z}
  \newcommand{\prespan}{\mathsf{S}_1}
  \newcommand{\postspan}{\mathsf{S}_2}
  \newcommand{\prerel}{\mathsf{R}_1}
  \newcommand{\postrel}{\mathsf{R}_2}  
  \newcommand{\prerelrep}{r}
  \newcommand{\prerelrepobj}{R}
  \newcommand{\prerelrepleft}{\prerelrep_{1}}
  \newcommand{\prerelrepright}{\prerelrep_{2}}
  \newcommand{\postrelrep}{s}
  \newcommand{\postrelrepobj}{S}
  \newcommand{\postrelrepleft}{\postrelrep_{1}}
  \newcommand{\postrelrepright}{\postrelrep_{2}}

  In any regular category, there is a canonical way of turning  span classes into relations. If $\Sxfromto{\Rspan}{\Rdomobj}{\Rcodobj}$ is any span class between any objects $\Rdomobj$ and $\Rcodobj$, then the \emph{induced relation} $\SinducedrelX{\Rspan}$ of $\Rspan$ is well\-/defined as the span class of any span $(\RrelI{1},\RrelI{2})$ for which there exist a representative $(\RspanI{1},\RspanI{2})$ of $\Rspan$ with any domain $\Rspanobj$, a product $\Rprod$ of $(\Rdomobj,\Rcodobj)$ with projections $\Sxfromto{\Rprojleft}{\Rprod}{\Rdomobj}$ and $\Sxfromto{\Rprojright}{\Rprod}{\Rcodobj}$, and an e\-pi\-/mo\-no\-/fac\-to\-ri\-za\-tion $(\Repi,\Rmono)$  of the unique morphism $\Sxfromto{\Rcomposite}{\Rrelobj}{\Rprod}$ with $\Rprojleft\Scomposition\Rcomposite=\RspanI{1}$ and $\Rprojright\Scomposition\Rcomposite=\RspanI{2}$ such that $\RrelI{1}=\Rprojleft\Scomposition \Rmono$ and $\RrelI{2}=\Rprojright\Scomposition \Rmono$. The span class $\Rspan$ is a relation if and only if  $\SinducedrelX{\Rspan}=\Rspan$. In particular, $\SinducedrelX{\Sargph}$ is an idempotent operation.
  \par
  With the help of this operation, the class of relations can be turned into a (in general, locally large) $\Sdagger$\-/category. To that end, the composition $\postrel\Scomposition\prerel$ of two relations $\Sxfromto{\prerel}{\firstobj}{\secondobj}$ and $\Sxfromto{\postrel}{\secondobj}{\thirdobj}$ is defined as the relation $\SinducedrelX{\postrel\SspancompositionX\prerel}$ induced by the span class composition $\postrel\SspancompositionX\prerel$. Thus,  $\SinducedrelX{\Sargph}$ becomes a  $\Sdagger$\-/functor from the category of span classes (with $\Sspancomposition$) to the category of relations (with  $\Scomposition$). Furthermore, if $\Sxfromto{\prespan}{\firstobj}{\secondobj}$ and $\Sxfromto{\postspan}{\secondobj}{\thirdobj}$ are any span classes with $\SinducedrelX{\prespan}=\prerel$ and $\SinducedrelX{\postspan}=\postrel$, then $\postrel\Scomposition\prerel=\SinducedrelX{\postspan\SspancompositionX\prespan}$.
  \par
Both the composition $\Scomposition$ and the operation $\Sdagger$ of forming the converse relation preserve the partial order $\Srefines$ of relations.
  }

  \subsubsection{Kernels}
  \label{division:via_generators_and_relations-regular_categories-kernels}
  {
        \newcommand{\anyobj}{X}
  \newcommand{\anymorph}{f}
  \newcommand{\anytarget}{Y}
  \newcommand{\anyrel}{\mathsf{R}}
  \newcommand{\anyrelrepI}[1]{r_{#1}}
  \newcommand{\anyleftobj}{X}
  \newcommand{\anyrightobj}{Y}
  \newcommand{\anyleftarm}{r_1}
  \newcommand{\anyrightarm}{r_2}
  \newcommand{\anyrelobj}{R}
  \newcommand{\firstleftarm}{r^1_1}
  \newcommand{\firstrightarm}{r^1_2}
  \newcommand{\firstrelobj}{R^1}
  \newcommand{\secondleftarm}{r^2_1}
  \newcommand{\secondrightarm}{r^2_2}
  \newcommand{\secondrelobj}{R^2}
  \newcommand{\anyiso}{u}
  \newcommand{\anydomobj}{X}
  \newcommand{\anycodobj}{Y}
  \newcommand{\firstobj}{X}
  \newcommand{\secondobj}{Y}
  \newcommand{\thirdobj}{Z}
  \newcommand{\prerel}{\mathsf{R}}
  \newcommand{\postrel}{\mathsf{S}}
  \newcommand{\prerelrep}{r}
  \newcommand{\prerelrepobj}{R}
  \newcommand{\prerelrepleft}{\prerelrep_{1}}
  \newcommand{\prerelrepright}{\prerelrep_{2}}
  \newcommand{\postrelrep}{s}
  \newcommand{\postrelrepobj}{S}
  \newcommand{\postrelrepleft}{\postrelrep_{1}}
  \newcommand{\postrelrepright}{\postrelrep_{2}}
  \newcommand{\pbpostrelrepleft}{t_1}
  \newcommand{\pbprerelrepright}{t_2}
  \newcommand{\pbobj}{P}
  For any  relation $\anyrel$ on any object $\anyobj$
  any morphism $\Sxfromto{\anymorph}{\anyobj}{\anytarget}$
  into any object $\anytarget$
  will be said to \emph{respect $\anyrel$} if $\anymorph\Scomposition \anyrelrepI{1}=\anymorph\Scomposition \anyrelrepI{2}$ for some (or, equivalently, any) representative $(\anyrelrepI{1},\anyrelrepI{2})$ of $\anyrel$.
\par
  The span class of any kernel pair of any morphism  $\Sxfromto{\anymorph}{\anyobj}{\anytarget}$ is a relation on $\anyobj$, the \emph{kernel relation} of $\anymorph$. In a regular category, any relation $\anyrel$ on $\anyobj$ is respected by $\anymorph$ if and only if it is contained in the kernel relation of $\anymorph$.
  In fact, this is already the case if and only if $\anymorph\Scomposition s_1=\anymorph\Scomposition s_2$ for some span class $\Sxfromto{\mathsf{S}}{\anyobj}{\anyobj}$  with $\SinducedrelX{\mathsf{S}}=\anyrel$ and some representative $(s_1,s_2)$ of $\mathsf{S}$. 
  }
  
  \subsubsection{Equivalences}
  \label{division:via_generators_and_relations-regular_categories-equivalences}
  {
    \newcommand{\anyobj}{X}
  \newcommand{\anymorph}{f}
  \newcommand{\anytarget}{Y}
  \newcommand{\anyrel}{\mathsf{R}}
  \newcommand{\anyrelrepI}[1]{r_{#1}}
  \newcommand{\anyleftobj}{X}
  \newcommand{\anyrightobj}{Y}
  \newcommand{\anyleftarm}{r_1}
  \newcommand{\anyrightarm}{r_2}
  \newcommand{\anyrelobj}{R}
  \newcommand{\firstleftarm}{r^1_1}
  \newcommand{\firstrightarm}{r^1_2}
  \newcommand{\firstrelobj}{R^1}
  \newcommand{\secondleftarm}{r^2_1}
  \newcommand{\secondrightarm}{r^2_2}
  \newcommand{\secondrelobj}{R^2}
  \newcommand{\anyiso}{u}
  \newcommand{\anydomobj}{X}
  \newcommand{\anycodobj}{Y}
  \newcommand{\firstobj}{X}
  \newcommand{\secondobj}{Y}
  \newcommand{\thirdobj}{Z}
  \newcommand{\prerel}{\mathsf{R}}
  \newcommand{\postrel}{\mathsf{S}}
  \newcommand{\prerelrep}{r}
  \newcommand{\prerelrepobj}{R}
  \newcommand{\prerelrepleft}{\prerelrep_{1}}
  \newcommand{\prerelrepright}{\prerelrep_{2}}
  \newcommand{\postrelrep}{s}
  \newcommand{\postrelrepobj}{S}
  \newcommand{\postrelrepleft}{\postrelrep_{1}}
  \newcommand{\postrelrepright}{\postrelrep_{2}}
  \newcommand{\pbpostrelrepleft}{t_1}
  \newcommand{\pbprerelrepright}{t_2}
  \newcommand{\pbobj}{P}
    In any regular category, any relation $\anyrel$ on any object $\anyobj$ is called \emph{reflexive} if it contains the identity relation of $\anyobj$. It is called \emph{symmetric} if $\Sconverse{\anyrel}=\anyrel$. And, it is called \emph{transitive} if  $\anyrel\Scomposition\anyrel\SrefinesX\anyrel$ (and thus in fact $\anyrel^{\Scomposition p}\SrefinesX\anyrel$ for any $p\in\Sintegersp$). Relations with all three properties are named \emph{equivalences}. The span class of any kernel pair is an equivalence. Any equivalence which is represented by a kernel pair of a regular epimorphism is called \emph{effective}. A regular category is said to be \emph{Barr-exact} if every equivalence relation is effective.
  }
  \subsubsection{Regular functors}
  \label{division:via_generators_and_relations-regular_categories-regular_functors}
  {
        \newcommand{\anyobj}{X}
  \newcommand{\anymorph}{f}
  \newcommand{\anytarget}{Y}
  \newcommand{\anyrel}{\mathsf{R}}
  \newcommand{\anyrelrepI}[1]{r_{#1}}
  \newcommand{\anyleftobj}{X}
  \newcommand{\anyrightobj}{Y}
  \newcommand{\anyleftarm}{r_1}
  \newcommand{\anyrightarm}{r_2}
  \newcommand{\anyrelobj}{R}
  \newcommand{\firstleftarm}{r^1_1}
  \newcommand{\firstrightarm}{r^1_2}
  \newcommand{\firstrelobj}{R^1}
  \newcommand{\secondleftarm}{r^2_1}
  \newcommand{\secondrightarm}{r^2_2}
  \newcommand{\secondrelobj}{R^2}
  \newcommand{\anyiso}{u}
  \newcommand{\anydomobj}{X}
  \newcommand{\anycodobj}{Y}
  \newcommand{\firstobj}{X}
  \newcommand{\secondobj}{Y}
  \newcommand{\thirdobj}{Z}
  \newcommand{\prerel}{\mathsf{R}}
  \newcommand{\postrel}{\mathsf{S}}
  \newcommand{\prerelrep}{r}
  \newcommand{\prerelrepobj}{R}
  \newcommand{\prerelrepleft}{\prerelrep_{1}}
  \newcommand{\prerelrepright}{\prerelrep_{2}}
  \newcommand{\postrelrep}{s}
  \newcommand{\postrelrepobj}{S}
  \newcommand{\postrelrepleft}{\postrelrep_{1}}
  \newcommand{\postrelrepright}{\postrelrep_{2}}
  \newcommand{\pbpostrelrepleft}{t_1}
  \newcommand{\pbprerelrepright}{t_2}
  \newcommand{\pbobj}{P}

  \newcommand{\anyfunc}{\mathbf{g}}
  A functor between regular categories is called \emph{regular} if it is finitely continuous and preserves coequalizers of kernel pairs. Regular functors need not preserve arbitrary coequalizers. Any regular functor preserves both monomorphisms and regular epimorphisms, and thus epi\-/mono\-/factorizations. Given any relation $\Sxfromto{\anyrel}{\anydomobj}{\anycodobj}$ in the domain of a regular functor $\anyfunc$, the span class $\anyfunc(\anyrel)$ is a relation in the codomain. Moreover,  
  the rule $\anyrel\mapsto \SdirimgXX{\anyfunc}{\anyrel}$ defines a $\Sdagger$\-/functor between the  relation categories of the domain and the codomain of $\anyfunc$. This functor preserves each of the properties of being reflexive, symmetric and transitive.
}

  \subsection{Generators and relations for abstract monoids}
  \label{division:generators_and_relations_for_abstract_monoids}
  Sec\-tion~\ref{division:generators_and_relations_for_abstract_monoids} recalls how presentations by generators and relations can be defined in certain abstract monoidal categories.
  
  \subsubsection{Standard assumptions}
  \label{division:generators_and_relations_for_abstract_monoids-standard_assumptions}
  {
    \newcommand{\anyobj}{X}
    It strongly depends on the monoidal category in question whether presentations of monoid objects by generators and relations even make sense and how similarly they behave to, say, presentations of monoids in $\Ssetcat$. 
    \par 
  Any pair of parallel morphisms, i.e., any endospan, is called \emph{reflexive} if it admits a common section.
  \begin{notation}
    Any monoidal category $\dummymoncat$ is said to satisfy the assumptions $\genrelsass$ if it has the following properties in conjunction.
    \begin{itemize}
    \item $\dummymoncat$ is regular and Barr-exact.
    \item In $\dummymoncat$ any countable family of objects has a coproduct (including the empty one) and any reflexive pair of parallel morphisms has a coequalizer.
    \item For any object $\anyobj$ of $\dummymoncat$ the functors $(\Sargph)\Smonoidalproduct\anyobj$ and $\anyobj\Smonoidalproduct(\Sargph)$ each preserve both countable coproducts (including initial objects) and coequalizers of reflexive pairs.
    \end{itemize}
  \end{notation}
  \begin{examples}
Out of the examples from Sec\-tion~\ref{division:examples} the monoidal categories $\Ssetcat$ and $\SvectcatX{\thefield}$ satisfy the assumptions $\genrelsass$. The category  $\Scatcat$ already fails to be regular. The monoidal product of $(\SvectcatX{\thefield})\SoppositeP$ does not distribute over infinite coproducts. Thus both do not satisfy the assumptions $\genrelsass$.
  \end{examples}
  For the remainder of Sec\-tion~\ref{division:generators_and_relations_for_abstract_monoids} let $\dummymoncat$ be any monoidal category satisfying the assumptions $\genrelsass$. Recall that $\SmonfunctorcatX{\Sterminalmoncat}{\dummymoncat}$ denotes the category of monoid objects in $\dummymoncat$. Until now, the  forgetful functor $\Sfromto{\SmonfunctorcatX{\Sterminalmoncat}{\dummymoncat}}{\dummymoncat}$ has been suppressed in the notation when it comes to morphisms. Since the distinction between  $\SmonfunctorcatX{\Sterminalmoncat}{\dummymoncat}$ and $\dummymoncat$ will be of great importance from now on, the symbol $\forgetterC{\dummymoncat}$ will henceforth be used for the functor $\Sfromto{\SmonfunctorcatX{\Sterminalmoncat}{\dummymoncat}}{\dummymoncat}$ which forgets the multiplication.
}
\subsubsection{Free monoid adjunction}
\label{division:generators_and_relations_for_abstract_monoids-free_monoid_adjunction}
  {
  \newcommand{\expo}{p}
  \newcommand{\expoI}[1]{\expo_{#1}}
  \newcommand{\anyobj}{X}
  \newcommand{\anydomobj}{X}
  \newcommand{\anycodobj}{Y}
  \newcommand{\anymorph}{f}
  \newcommand{\freepar}[1]{P_{#1}}
  A crucial consequence of the assumptions $\genrelsass$ is that  $\Sxfromto{\forgetterC{\dummymoncat}}{\SmonfunctorcatX{\Sterminalmoncat}{\dummymoncat}}{\dummymoncat}$ has a left adjoint $\freemonoidfunctorC{\dummymoncat}$. More precisely, it is the premises that
  $\dummymoncat$ admits countable coproducts and that $\Smonoidalproduct$ distributes over them, which guarantees the existence of $\freemonoidfunctorC{\dummymoncat}$. Namely, by \cite[VII.3, Theorem~2]{MacLane1978} this permits one to find a family of morphisms $\freemonoidcoprojXI{\anyobj}{\expo}$ of $\dummymoncat$ indexed by all pairs of objects $\anyobj$ of $\dummymoncat$ and elements $\expo$ of $\Sintegersnn$ as well as  parenthesizations $\freepar{\expo}\in\trees{\expo}$ for any $\expo\in\Sintegersnn$ such that  the following are true.
  \begin{itemize}
  \item {
      \newcommand{\Gobj}{A}
      \newcommand{\Gmult}{m}
      For any object $\anyobj$ of $\dummymoncat$ the monoid object $\freemonoidfunctorCX{\dummymoncat}{\anyobj}$ is the unique pair $(\Gobj,\Gmult)$ with the following two properties. First, the family $(\freemonoidcoprojXI{\anyobj}{\expo})_{\expo\in\Sintegersnn}$, acting as coprojections, exhibit their common codomain $\forgetterCX{\dummymoncat}{\freemonoidfunctorCX{\dummymoncat}{\anyobj}}=\Gobj$ as a coproduct of $(\anyobj^{\Smonoidalproduct \expo})_{\expo\in\Sintegersnn}$ in $\dummymoncat$, where $\anyobj^{\Smonoidalproduct \expo}$ is parenthesized $\freepar{\expo}$. Second, $\Gmult$ is the unique morphism $\Sfromto{\Gobj\Smonoidalproduct\Gobj}{\Gobj}$ of $\dummymoncat$ such that for any two elements $\expoI{1},\expoI{2}$ of $\Sintegersnn$, if  $\SmonoidalassociatorM{\anyobj,\ldots,\anyobj,(\freepar{\expoI{1}},\freepar{\expoI{2}}), \freepar{\expoI{1}+\expoI{2}}}$
      is the reassociation isomorphism $\Sfromto{(\freepar{\expoI{1}},\freepar{\expoI{2}})}{\freepar{\expoI{1}+\expoI{2}}}$ of $\anyobj^{\Smonoidalproduct (\expoI{1}+\expoI{2})}$, then  $\Gmult\Scomposition(\freemonoidcoprojXI{\anyobj}{\expoI{1}}\Smonoidalproduct \freemonoidcoprojXI{\anyobj}{\expoI{2}})= \freemonoidcoprojXI{\anyobj}{\expoI{1}+\expoI{2}}\Scomposition \SmonoidalassociatorM{\anyobj,\ldots,\anyobj,(\freepar{\expoI{1}},\freepar{\expoI{2}}), \freepar{\expoI{1}+\expoI{2}}}$.
      }
    \item
      {
        For any objects $\anydomobj$ and $\anycodobj$ and any morphism $\Sxfromto{\anymorph}{\anydomobj}{\anycodobj}$ of $\dummymoncat$  the image $\freemonoidfunctorCX{\dummymoncat}{\anymorph}$ is the unique morphism with $\forgetterCX{\dummymoncat}{\freemonoidfunctorCX{\dummymoncat}{\anymorph}}\Scomposition \freemonoidcoprojXI{\anydomobj}{\expo}=\freemonoidcoprojXI{\anycodobj}{\expo}\Scomposition \anymorph^{\Smonoidalproduct \expo}$ for any $\expo\in\Sintegersnn$, where $\anymorph^{\Smonoidalproduct \expo}$ is parenthesized $\freepar{\expo}$.
        }
        \item The unit $\freemonoidunitC{\dummymoncat}$ of the adjunction $\freemonoidfunctorC{\dummymoncat}\dashv \forgetterC{\dummymoncat}$      satisfies $\freemonoidunitCX{\dummymoncat}{\anyobj}=\freemonoidcoprojXI{\anyobj}{1}$ for any object $\anyobj$ of $\dummymoncat$.
      \item
        {
      \newcommand{\Gobj}{A}
      \newcommand{\Gmult}{m}
      \newcommand{\GmultZ}[1]{\Gmult^{(#1)}}
      \newcommand{\Galias}{\mathcal{A}}
      For any monoid object $\Galias=(\Gobj,\Gmult)$ in $\dummymoncat$ the component  $\freemonoidcounitCX{\dummymoncat}{\Galias}$ of           the counit $\freemonoidcounitC{\dummymoncat}$  of $\freemonoidfunctorC{\dummymoncat}\dashv \forgetterC{\dummymoncat}$  is the unique morphism  with $\forgetterCX{\dummymoncat}{\freemonoidcounitCX{\dummymoncat}{\Galias}}\Scomposition \freemonoidcoprojXI{\Gobj}{\expo}=\GmultZ{\expo}$ for any $\expo\in\Sintegersnn$, where the domain of the iterated multiplication $\GmultZ{\expo}$ is parenthesized $\freepar{\expo}$.
          }
        \end{itemize}
        \par
        Moreover, as remarked in \cite[Fact~3.1]{Porst2019} the functor $\forgetterC{\dummymoncat}$ is monadic, meaning that the comparison functor from $ \SmonfunctorcatX{\Sterminalmoncat}{\dummymoncat}$ to the Eilenberg\-/Moore category of the monad $(\forgetterC{\dummymoncat}\Scomposition\freemonoidfunctorC{\dummymoncat}, \forgetterC{\dummymoncat}\Scomposition \freemonoidcounitC{\dummymoncat}\Scomposition\freemonoidfunctorC{\dummymoncat})$ on $\dummymoncat$ induced by $\freemonoidfunctorC{\dummymoncat}\dashv\forgetterC{\dummymoncat}$ is an equivalence.
}
  \subsubsection{Colimits}
\label{division:generators_and_relations_for_abstract_monoids-colimits}
  {
      \newcommand{\anyobj}{X}
    When it comes to colimits, the assumptions $\genrelsass$ are actually stronger than the wording would suggest. It can be seen (but will not be used) that     $\dummymoncat$ is countably cocomplete and for any object $\anyobj$ of $\dummymoncat$ the functors $(\Sargph)\Smonoidalproduct\anyobj$ and $\anyobj\Smonoidalproduct(\Sargph)$ each preserve arbitrary countable colimits.     Critically important, though, will be the following statement about joint coequalizers.
  {
    \newcommand{\leftmorphI}[1]{f^{#1}_1}
    \newcommand{\rightmorphI}[1]{f^{#1}_2}
    \newcommand{\coeqI}[1]{q^{#1}}
    \newcommand{\numofpairs}{\Glength}
    \newcommand{\paircounter}{\Gcounter}
    \begin{remark}
      \label{result:joint_preservation_of_reflexive_coequalizers}
In $\dummymoncat$,   for any $\numofpairs\in\Sintegersp$, if $\coeqI{\paircounter}$ is any coequalizer of any reflexive pair $(\leftmorphI{\paircounter},\rightmorphI{\paircounter})$ for each $\paircounter\in\SYnumbers{\numofpairs}$, then $\bigotimes_{\paircounter=1}^{\numofpairs}\coeqI{\paircounter}$ is a coequalizer of the reflexive pair $(\bigotimes_{\paircounter=1}^{\numofpairs}\leftmorphI{\paircounter},\bigotimes_{\paircounter=1}^{\numofpairs}\rightmorphI{\paircounter})$, where the parenthesization can be arbitrary.
\end{remark}
\begin{proof}
  The case $\numofpairs=2$ is \cite[Lemma~A.8]{ArdizzoniMenini2016}, which recognizes that the assumption of abelianity in \cite[Proposition~2]{Vallette2009} is unnecessary since the proof uses \cite[Lemma~0.17]{Johnstone2013}, which does not require abelianity. From the case $\numofpairs=2$, the claim for general $\numofpairs$ follows inductively.
\end{proof}
  }
}

  \subsubsection{Category of monoid objects}
  \label{division:generators_and_relations_for_abstract_monoids-category_of_monoid_objects}
{
  \newcommand{\Gdomalias}{\mathcal{A}}
  \newcommand{\Gdomobj}{A}
  \newcommand{\Gdommult}{m}
  \newcommand{\Gdomunit}{e}
  \newcommand{\Gcodalias}{\mathcal{B}}
  \newcommand{\Gcodobj}{B}
  \newcommand{\Gcodmult}{n}
  \newcommand{\GcodmultZ}[1]{\Gcodmult^{(#1)}}
  \newcommand{\Gcodunit}{f}
  \newcommand{\Gmonmorph}{\mathcal{j}}
  \newcommand{\Gmonmorphforgot}{j}
  \newcommand{\GmonmorphI}[1]{\Gmonmorph_{#1}}
  \newcommand{\GmonmorphforgotI}[1]{\Gmonmorphforgot_{#1}}  
  \newcommand{\Gcoeq}{p}
  \newcommand{\Gmoncoeq}{\mathcal{p}}
  \newcommand{\anyobj}{X}
  Under the assumptions $\genrelsass$ the category $\SmonfunctorcatX{\Sterminalmoncat}{\dummymoncat}$ inherits many of the properties of $\dummymoncat$ and there is a close connection between (co)limits in the two categories.
  \begin{remark}
    \label{result:category_of_monoid_objects-properties}
    \begin{enumerate}
    \item\label{result:category_of_monoid_objects-properties-forgetter_creates_limits} $\forgetterC{\dummymoncat}$ creates all the limits that exist in $\dummymoncat$. 
    \item\label{result:category_of_monoid_objects-properties-forgetter_creates_reflexive_coequalizers} $\forgetterC{\dummymoncat}$ creates coequalizers of reflexive pairs of parallel morphisms.
    \item\label{result:category_of_monoid_objects-properties-free_monoid_monad_preserves_reflexive_coequalizers} $\forgetterC{\dummymoncat}\Scomposition\freemonoidfunctorC{\dummymoncat}$ preserves coequalizers of reflexive pairs of parallel morphisms.
    \item\label{result:category_of_monoid_objects-properties-existence_of_coequalizers} $\SmonfunctorcatX{\Sterminalmoncat}{\dummymoncat}$ has coequalizers  of arbitrary pairs of parallel morphisms.
\item\label{result:category_of_monoid_objects-properties-regularity_and_barrexactness} $\SmonfunctorcatX{\Sterminalmoncat}{\dummymoncat}$ is regular and Barr\-/exact.
\item\label{result:category_of_monoid_objects-properties-forgetter_regular_functor}  $\forgetterC{\dummymoncat}$ is a regular functor.
\item\label{result:category_of_monoid_objects-properties-forgetter_creates_regepis} Any morphism $\Gmonmorph$ of monoid objects in $\dummymoncat$ is a regular epimorphism of $\SmonfunctorcatX{\Sterminalmoncat}{\dummymoncat}$  if and only if $\forgetterCX{\dummymoncat}{\Gmonmorph}$ is a regular epimorphism in $\dummymoncat$.
\item \label{result:category_of_monoid_objects-properties-forgetter_creates_monos} Any morphism $\Gmonmorph$ of monoid objects in $\dummymoncat$ is a monomorphism of $\SmonfunctorcatX{\Sterminalmoncat}{\dummymoncat}$  if and only if $\forgetterCX{\dummymoncat}{\Gmonmorph}$ is a monomorphism in $\dummymoncat$.
    \end{enumerate}
  \end{remark}
  \begin{proof}
    \begin{enumerate}[wide]
    \item This holds by \cite[Proposition~4.3.1]{Borceux1994} since the comparison functor from  $\SmonfunctorcatX{\Sterminalmoncat}{\dummymoncat}$ to the Eilenberg\-/Moore category of the free monoid object monad $(\forgetterC{\dummymoncat}\Scomposition\freemonoidfunctorC{\dummymoncat}, \forgetterC{\dummymoncat}\Scomposition \freemonoidcounitC{\dummymoncat}\Scomposition\freemonoidfunctorC{\dummymoncat})$ is an equivalence.
    \item It was shown in  \cite[Proposition~A.9]{ArdizzoniMenini2016} that  $\forgetterC{\dummymoncat}$ preserves coequalizers of reflexive parallel pairs as soon as $(\Sargph)\Smonoidalproduct \anyobj$ and  $ \anyobj\Smonoidalproduct(\Sargph)$ do for any object $\anyobj$ of $\dummymoncat$. Re\-mark~\ref{result:joint_preservation_of_reflexive_coequalizers} is the main reason.
    \item Since $\freemonoidfunctorC{\dummymoncat}$, being left\-/adjoint, preserves coequalizers the fact that $\forgetterC{\dummymoncat}$ creates and thus also preserves coequalizers of reflexive parallel pairs implies that also the monad $\forgetterC{\dummymoncat}\Scomposition\freemonoidfunctorC{\dummymoncat}$ on $\dummymoncat$ preserves coequalizers of reflexive parallel pairs.
    \item Because $(\Sargph)\Smonoidalproduct \anyobj$ and  $ \anyobj\Smonoidalproduct(\Sargph)$ preserve reflexive coequalizers for any object $\anyobj$ of $\dummymoncat$ the claim holds by \cite[Theorem~2.3]{Porst2019}. Specifically,  for any parallel pair $(\GmonmorphI{1},\GmonmorphI{2})$ of morphisms $\Sfromto{\Gdomalias}{\Gcodalias}$ of monoid objects in $\dummymoncat$ between any two monoid objects $\Gdomalias,\Gcodalias$ in $\dummymoncat$ a coequalizer can be obtained as follows.  If $\Gcodalias=(\Gcodobj,\Gcodmult)$ and if $\GmonmorphforgotI{1}=\forgetterCX{\dummymoncat}{\GmonmorphI{1}}$ and $\GmonmorphforgotI{2}=\forgetterCX{\dummymoncat}{\GmonmorphI{2}}$, then the pair $(\GcodmultZ{3}\Scomposition (\SidentityO{\Gcodobj}\Smonoidalproduct \GmonmorphforgotI{1}\Smonoidalproduct \SidentityO{\Gcodobj}),\GcodmultZ{3}\Scomposition (\SidentityO{\Gcodobj}\Smonoidalproduct \GmonmorphforgotI{2}\Smonoidalproduct \SidentityO{\Gcodobj}))$ of parallel morphisms of  $\dummymoncat$ is reflexive   since it has the common section $\Gcodunit\Smonoidalproduct\Gdomunit\Smonoidalproduct\SidentityO{\Gcodobj}$, where $\Gdomunit$ and  $\Gcodunit$ are the respective units of $\Gdomalias$ and $\Gcodalias$. Since $\dummymoncat$ has coequalizers of reflexive pairs, the pair $(\GcodmultZ{3}\Scomposition (\SidentityO{\Gcodobj}\Smonoidalproduct \GmonmorphforgotI{1}\Smonoidalproduct \SidentityO{\Gcodobj}),\GcodmultZ{3}\Scomposition (\SidentityO{\Gcodobj}\Smonoidalproduct \GmonmorphforgotI{2}\Smonoidalproduct \SidentityO{\Gcodobj}))$ has a coequalizer $\Gcoeq$. Any such $\Gcoeq$ is necessarily also a coqualizer of $(\GmonmorphforgotI{1},\GmonmorphforgotI{2})$. Since $\forgetterC{\dummymoncat}$ creates coequalizers, this is already enough to find a coequalizer of $(\GmonmorphI{1},\GmonmorphI{2})$.
    \item The assertion follows from \cite[Theorem~2.1]{Barr1974} according to which the Eilenberg\-/Moore category of a right-exact monad on a regular and Barr\-/exact category inherits these properties. There, a functor is called right\-/exact if it preserves coequalizers of kernel pairs. Since kernel pairs are reflexive and since $\forgetterC{\dummymoncat}\Scomposition\freemonoidfunctorC{\dummymoncat}$ preserves coequalizers of reflexive pairs it is right\-/exact. The equivalence between the Eilenberg-Moore category of $(\forgetterC{\dummymoncat}\Scomposition\freemonoidfunctorC{\dummymoncat}, \forgetterC{\dummymoncat}\Scomposition \freemonoidcounitC{\dummymoncat}\Scomposition\freemonoidfunctorC{\dummymoncat})$ and $\SmonfunctorcatX{\Sterminalmoncat}{\dummymoncat}$ then implies that  $\SmonfunctorcatX{\Sterminalmoncat}{\dummymoncat}$ is regular and Barr\-/exact.
    \item The functor  $\forgetterC{\dummymoncat}$ creates all limits by \ref{result:category_of_monoid_objects-properties-forgetter_creates_limits} and thus in particular preserves finite ones. And,  it creates and thus preserves coequalizers of reflexive parallel pairs by \ref{result:category_of_monoid_objects-properties-forgetter_creates_reflexive_coequalizers}.
    \item Clear by \ref{result:category_of_monoid_objects-properties-forgetter_creates_limits} and \ref{result:category_of_monoid_objects-properties-forgetter_creates_reflexive_coequalizers}. 
    \item Since $\forgetterC{\dummymoncat}$ is faithful it reflects monomorphisms. Since it is right-adjoint it also preserves them. \qedhere
    \end{enumerate}
  \end{proof}
}

\subsubsection{Invariant relations}
  \label{division:generators_and_relations_for_abstract_monoids-invariant_relations}
{
  \newcommand{\anyrel}{\mathsf{R}}
  \newcommand{\anyrelrepI}[1]{r_{#1}}
  \newcommand{\anyrelrepleft}{\anyrelrepI{1}}
  \newcommand{\anyrelrepright}{\anyrelrepI{2}}
  \newcommand{\leftmediator}{d}
\newcommand{\rightmediator}{d}
\newcommand{\Gobj}{A}
\newcommand{\Galias}{\mathcal{A}}
\newcommand{\Gmult}{m}
\newcommand{\GmultZ}[1]{\Gmult^{(#1)}}
\newcommand{\Gunit}{e}
\newcommand{\anyequiv}{\mathsf{E}}
\newcommand{\otherequiv}{\mathsf{E}'}
For any monoid object $\Galias=(\Gobj,\Gmult)$ in $\dummymoncat$ any relation $\anyrel$ on $\Gobj$ in $\dummymoncat$ is called  \emph{$\Galias$\-/invariant}  if for some (or, equivalently, any) representative $(\anyrelrepI{1},\anyrelrepI{2})$
of $\anyrel$ the relation $\anyrel$ contains the relation induced by the span class of $\Scomposite{\GmultZ{3}\Scomposition ( \SidentityO{\Gobj}\Smonoidalproduct\anyrelrepI{1}\Smonoidalproduct\SidentityO{\Gobj})}{\GmultZ{3}\Scomposition (\SidentityO{\Gobj}\Smonoidalproduct \anyrelrepI{2}\Smonoidalproduct\SidentityO{\Gobj})}$ for some (or, equivalently, any) parenthesization. 
\par
While I was unable to find a reference for it the following characterization is almost surely well\-/known. It makes sense by Re\-mark~\hyperref[result:category_of_monoid_objects-properties-forgetter_regular_functor]{\ref*{result:category_of_monoid_objects-properties}~\ref*{result:category_of_monoid_objects-properties-forgetter_regular_functor}}.
{
  \newcommand{\theequiv}{\mathsf{R}}
  \newcommand{\themonequiv}{\theequiv_{\mathrm{m}}}
  \begin{remark}
    \label{result:equivalences_in_category_of_monoid_objects}
    For any monoid object $\Galias$  any equivalence $\theequiv$ on $\forgetterCX{\dummymoncat}{\Galias}$ in $\dummymoncat$ is  $\Galias$\-/invariant if and only if there exists a (then uniquely determined) equivalence $\themonequiv$ on $\Galias$ in $\SmonfunctorcatX{\Sterminalmoncat}{\dummymoncat}$ with $\SdirimgXX{\forgetterC{\dummymoncat}}{\themonequiv}=\theequiv$.
  \end{remark}
  \begin{proof}
    \newcommand{\theequivrep}{r}
    \newcommand{\theequivrepI}[1]{\theequivrep_{#1}}
    \newcommand{\theequivrepobj}{R}
    \newcommand{\themonequivrep}{\mathcal{r}}
    \newcommand{\themonequivrepI}[1]{\themonequivrep_{#1}}
    \newcommand{\themonequivrepobj}{\mathcal{R}}
    \newcommand{\theequivmult}{\tilde{m}}
    \newcommand{\theequivmultZ}[1]{\tilde{m}^{(#1)}}
    \newcommand{\theequivunit}{\tilde{e}}
    \newcommand{\reflwitn}{d}
    \newcommand{\symwitn}{s}
    \newcommand{\transwitn}{g}
    \newcommand{\invwitn}{x}
    \newcommand{\pbobj}{P}
    \newcommand{\pbmorph}{p}
    \newcommand{\pbmorphI}[1]{\pbmorph_{#1}}
    \newcommand{\pbmult}{n}
    \newcommand{\pbunit}{f}
    \newcommand{\monreflwitn}{\mathcal{d}}
    \newcommand{\monsymwitn}{\mathcal{s}}
    \newcommand{\montranswitn}{\mathcal{g}}
    \newcommand{\auxmorph}{a}
    \newcommand{\auxmorphI}[1]{\auxmorph_{#1}}
    \newcommand{\mediator}{h}
    \newcommand{\monpbobj}{\mathcal{P}}
    \newcommand{\monpbmorph}{\mathcal{p}}
    \newcommand{\monpbmorphI}[1]{\monpbmorph_{#1}}
    The two inclusions will be proved separately. For both proofs, let  $\Gunit$ be the unit of $\Galias=(\Gobj,\Gmult)$.
    \par
    \emph{Part~1: Necessity of $\Galias$\-/invariance.} If there exists an equivalence  $\themonequiv$ on $\Galias$ with  $\SdirimgXX{\forgetterC{\dummymoncat}}{\themonequiv}=\theequiv$, then $\theequiv$ is $\Galias$\-/invariant for the following reasons. If  $(\themonequivrepI{1},\themonequivrepI{2})$ is  any  representative of $\themonequiv$ with any common domain $\themonequivrepobj$, then there exists a morphism $\Sxfromto{\monreflwitn}{\Galias}{\themonequivrepobj}$ with $\SidentityO{\Galias}=\themonequivrepI{\Gcounter}\Scomposition \monreflwitn$ for any $\Gcounter\in\SYnumbers{2}$ since $\themonequiv$, being an equivalence, is reflexive in particular. If $\themonequivrepobj=(\theequivrepobj,\theequivmult)$, if $\reflwitn\Seqpd \forgetterCX{\dummymoncat}{\monreflwitn}$, and if $\theequivrepI{\Gcounter}\Seqpd \forgetterCX{\dummymoncat}{\themonequivrepI{\Gcounter}}$ for any $\Gcounter\in\SYnumbers{2}$, then $\invwitn\Seqpd \theequivmultZ{3}\Scomposition (\reflwitn\Smonoidalproduct\SidentityO{\theequivrepobj}\Smonoidalproduct \reflwitn)$ is a morphism $\Sfromto{\Gobj\Smonoidalproduct \theequivrepobj\Smonoidalproduct\Gobj}{\theequivrepobj}$ of $\dummymoncat$.     For any $\Gcounter\in\SYnumbers{2}$, moreover, 
    $\theequivrepI{\Gcounter}\Scomposition \invwitn
    =\theequivrepI{\Gcounter}\Scomposition \theequivmultZ{3}\Scomposition (\reflwitn\Smonoidalproduct\SidentityO{\theequivrepobj}\Smonoidalproduct \reflwitn)
    = \GmultZ{3}\Scomposition (\theequivrepI{\Gcounter}\Smonoidalproduct \theequivrepI{\Gcounter}\Smonoidalproduct\theequivrepI{\Gcounter})\Scomposition (\reflwitn\Smonoidalproduct\SidentityO{\theequivrepobj}\Smonoidalproduct \reflwitn)
    = \GmultZ{3}\Scomposition (\SidentityO{\Gobj}\Smonoidalproduct \theequivrepI{\Gcounter}\Smonoidalproduct\SidentityO{\Gobj})$
since $\themonequivrepI{\Gcounter}$ is a morphism $\Sfromto{(\theequivrepobj,\theequivmult)}{(\Gobj,\Gmult)}$ of monoid objects in $\dummymoncat$ and since  since $\theequivrepI{\Gcounter}\Scomposition\reflwitn=\SidentityO{\Gobj}$. 
    Since  the assumption that $\SdirimgXX{\forgetterC{\dummymoncat}}{\themonequiv}=\theequiv$ implies that $(\theequivrepI{1},\theequivrepI{2})$ is a representative of $\theequiv$ this proves that $\theequiv$ is $\Galias$\-/invariant.
    \par
    \emph{Part~2: Sufficiency of $\Galias$\-/invariance.} Conversely, if $\theequiv$ is $\Galias$\-/equivariant, then $\themonequiv$ is obtained as follows. Let   $(\theequivrepI{1},\theequivrepI{2})$ be any representative of $\theequiv$, and let $\theequivrepobj$ be the common domain of $\theequivrepI{1}$ and $\theequivrepI{2}$. Since $\dummymoncat$ is regular and thus in particular finitely complete there exists a pullback $(\pbmorphI{1},\pbmorphI{2})$ of $(\theequivrepI{1},\theequivrepI{2})$, whose common domain will be denoted by $\pbobj$. Since $\theequiv$ is assumed to be an equivalence on $\Gobj$ in $\dummymoncat$ there exist morphisms $\Sxfromto{\reflwitn}{\Gobj}{\theequivrepobj}$ and $\Sxfromto{\symwitn}{\theequivrepobj}{\theequivrepobj}$ and $\Sxfromto{\transwitn}{\pbobj}{\theequivrepobj}$ of $\dummymoncat$ with $\SidentityO{\Gobj}=\theequivrepI{\Gcounter}\Scomposition\reflwitn$ and $\theequivrepI{3-\Gcounter}=\theequivrepI{\Gcounter}\Scomposition\reflwitn$ and $\theequivrepI{\Gcounter}\Scomposition \pbmorphI{\Gcounter}=\theequivrepI{\Gcounter}\Scomposition\transwitn$ for any $\Gcounter\in\SYnumbers{2}$. Finally, the assumed $\Galias$\-/invariance of $\theequiv$ guarantees a morphism $\Sxfromto{\invwitn}{\Gobj\Smonoidalproduct\theequivrepobj\Smonoidalproduct \Gobj}{\theequivrepobj}$ with $\GmultZ{3}\Scomposition (\SidentityO{\Gobj}\Smonoidalproduct \theequivrepI{\Gcounter}\Smonoidalproduct \SidentityO{\Gobj})=\theequivrepI{\Gcounter}\Scomposition\invwitn$ for any $\Gcounter\in\SYnumbers{2}$.
    \par
    \emph{Step~2.1: Multiplication.} First, it will be proved that there is a unique  $\Sxfromto{\theequivmult}{\theequivrepobj\Smonoidalproduct\theequivrepobj}{\theequivrepobj}$ with $\theequivrepI{\Gcounter}\Scomposition \theequivmult=\Gmult\Scomposition(\theequivrepI{\Gcounter}\Smonoidalproduct\theequivrepI{\Gcounter})$ for any $\Gcounter\in\SYnumbers{2}$. In fact, the uniqueness is immediately clear because $(\theequivrepI{1},\theequivrepI{2})$ are jointly monic since their span class is the relation $\theequiv$. If $\auxmorphI{1}\Seqpd \invwitn\Scomposition (\Gunit\Smonoidalproduct \SidentityO{\theequivrepobj}\Smonoidalproduct \theequivrepI{1})$ and $\auxmorphI{2}\Seqpd \invwitn\Scomposition (\theequivrepI{2}\Smonoidalproduct \SidentityO{\theequivrepobj}\Smonoidalproduct \Gunit)$, then $\auxmorphI{1}$ and $\auxmorphI{2}$ are morphisms $\Sfromto{\theequivrepobj\Smonoidalproduct\theequivrepobj}{\theequivrepobj}$ with
    $\theequivrepI{2}\Scomposition\auxmorphI{1}
    =\theequivrepI{2}\Scomposition\invwitn\Scomposition (\Gunit\Smonoidalproduct \SidentityO{\theequivrepobj}\Smonoidalproduct \theequivrepI{1})
    =\GmultZ{3}\Scomposition (\SidentityO{\Gobj}\Smonoidalproduct \theequivrepI{2}\Smonoidalproduct \SidentityO{\Gobj})\Scomposition (\Gunit\Smonoidalproduct \SidentityO{\theequivrepobj}\Smonoidalproduct \theequivrepI{1})=\Gmult\Scomposition(\theequivrepI{2}\Smonoidalproduct\theequivrepI{1})$
    and, likewise,
        $\theequivrepI{1}\Scomposition\auxmorphI{2}
    =\theequivrepI{1}\Scomposition\invwitn\Scomposition ( \theequivrepI{2}\Smonoidalproduct \SidentityO{\theequivrepobj}\Smonoidalproduct\Gunit)
    =\GmultZ{3}\Scomposition (\SidentityO{\Gobj}\Smonoidalproduct \theequivrepI{1}\Smonoidalproduct \SidentityO{\Gobj})\Scomposition (\theequivrepI{2}\Smonoidalproduct \SidentityO{\theequivrepobj}\Smonoidalproduct \Gunit)
    =\Gmult\Scomposition(\theequivrepI{2}\Smonoidalproduct\theequivrepI{1})$.
    The identity $\theequivrepI{2}\Scomposition\auxmorphI{1}=\theequivrepI{1}\Scomposition\auxmorphI{2}$ requires the existence of a morphism $\Sxfromto{\mediator}{\theequivrepobj\Smonoidalproduct\theequivrepobj}{\pbobj}$ with $\auxmorphI{\Gcounter}=\pbmorphI{\Gcounter}\Scomposition \mediator$ for any $\Gcounter\in\SYnumbers{2}$ since $(\pbmorphI{1},\pbmorphI{2})$ is a pullback of $(\theequivrepI{2},\theequivrepI{1})$. Then, $\theequivmult\Seqpd \transwitn\Scomposition\mediator$  is a morphism $\Sfromto{\theequivrepobj\Smonoidalproduct\theequivrepobj}{\theequivrepobj}$  with $\theequivrepI{\Gcounter}\Scomposition \theequivmult=\theequivrepI{\Gcounter}\Scomposition \transwitn\Scomposition\mediator=\theequivrepI{\Gcounter}\Scomposition\pbmorphI{\Gcounter}\Scomposition\mediator=\theequivrepI{\Gcounter}\Scomposition\auxmorphI{\Gcounter}$ for any $\Gcounter\in\SYnumbers{2}$. This implies the desired identities $\theequivrepI{1}\Scomposition \theequivmult=\theequivrepI{1}\Scomposition \auxmorphI{1}=\theequivrepI{1}\Scomposition \invwitn\Scomposition (\Gunit\Smonoidalproduct \SidentityO{\theequivrepobj}\Smonoidalproduct \theequivrepI{1})=\GmultZ{3}\Scomposition (\SidentityO{\Gobj}\Smonoidalproduct \theequivrepI{1}\Smonoidalproduct \SidentityO{\Gobj})\Scomposition (\Gunit\Smonoidalproduct \SidentityO{\theequivrepobj}\Smonoidalproduct \theequivrepI{1})=\Gmult\Scomposition (\theequivrepI{1}\Smonoidalproduct \theequivrepI{1})$ and $\theequivrepI{2}\Scomposition \theequivmult=\theequivrepI{2}\Scomposition \auxmorphI{2}=\theequivrepI{2}\Scomposition \invwitn\Scomposition (\theequivrepI{2}\Smonoidalproduct \SidentityO{\theequivrepobj}\Smonoidalproduct \Gunit)=\GmultZ{3}\Scomposition (\SidentityO{\Gobj}\Smonoidalproduct \theequivrepI{2}\Smonoidalproduct \SidentityO{\Gobj})\Scomposition (\theequivrepI{2}\Smonoidalproduct \SidentityO{\theequivrepobj}\Smonoidalproduct \Gunit)=\Gmult\Scomposition (\theequivrepI{2}\Smonoidalproduct \theequivrepI{2})$.
    \par
    \emph{Step~2.2: Monoid.} As shown in the following, $\themonequivrepobj\Seqpd (\theequivrepobj,\theequivmult)$  is a monoid object in $\dummymoncat$ with unit $\theequivunit\Seqpd \reflwitn\Scomposition \Gunit$, and for any $\Gcounter\in\SYnumbers{2}$ there is a unique morphism $\Sxfromto{\themonequivrepI{\Gcounter}}{\themonequivrepobj}{\Galias}$ of $\SmonfunctorcatX{\Sterminalmoncat}{\dummymoncat}$ with $\forgetterCX{\dummymoncat}{\themonequivrepI{\Gcounter}}=\theequivrepI{\Gcounter}$. For any $\Gcounter\in\SYnumbers{2}$ the defining property of $\theequivmult$ ensures that $\theequivrepI{\Gcounter}\Scomposition (\theequivmult\Scomposition (\theequivmult\Smonoidalproduct \SidentityO{\theequivrepobj}))=\Gmult\Scomposition(\theequivrepI{\Gcounter}\Smonoidalproduct\theequivrepI{\Gcounter})\Scomposition  (\theequivmult\Smonoidalproduct \SidentityO{\theequivrepobj})=\GmultZ{3}\Scomposition \theequivrepI{\Gcounter}^{\Smonoidalproduct 3}$ and, likewise, $\theequivrepI{\Gcounter}\Scomposition (\theequivmult\Scomposition (\SidentityO{\theequivrepobj}\Smonoidalproduct\theequivmult ))=\GmultZ{3}\Scomposition \theequivrepI{\Gcounter}^{\Smonoidalproduct 3}$. Since $(\theequivrepI{1},\theequivrepI{2})$ is jointly monic this proves $\theequivmult\Scomposition( \theequivmult\Smonoidalproduct \SidentityO{\theequivrepobj})=\theequivmult\Scomposition ( \SidentityO{\theequivrepobj}\Smonoidalproduct\theequivmult)$. Similarly,  $\theequivmult\Scomposition (\theequivunit\Smonoidalproduct \SidentityO{\theequivrepobj})=\SidentityO{\theequivrepobj}=\theequivmult\Scomposition ( \SidentityO{\theequivrepobj}\Smonoidalproduct\theequivunit)$ since $\theequivrepI{\Gcounter}\Scomposition \reflwitn=\SidentityO{\Gobj}$ and thus    $\theequivrepI{\Gcounter}\Scomposition \theequivmult\Scomposition (\theequivunit\Smonoidalproduct \SidentityO{\theequivrepobj})=\Gmult\Scomposition (\theequivrepI{\Gcounter}\Smonoidalproduct \theequivrepI{\Gcounter})\Scomposition ((\reflwitn\Scomposition \Gunit)\Smonoidalproduct \SidentityO{\theequivrepobj})=\theequivrepI{\Gcounter}$ and, analogously,  $\theequivrepI{\Gcounter}\Scomposition \theequivmult\Scomposition ( \SidentityO{\theequivrepobj}\Smonoidalproduct\theequivunit)=\theequivrepI{\Gcounter}$ for any $\Gcounter\in\SYnumbers{2}$. In conclusion, $\themonequivrepobj$ is an object of $\SmonfunctorcatX{\Sterminalmoncat}{\dummymoncat}$. Because also $\theequivrepI{\Gcounter}\Scomposition \theequivunit=\theequivrepI{\Gcounter}\Scomposition \reflwitn\Scomposition\Gunit=\Gunit$ for any $\Gcounter\in\SYnumbers{2}$ the existence of $\themonequivrepI{1}$ and $\themonequivrepI{2}$ is clear by the defining property of $\theequivmult$.
    \par
    \emph{Step~2.3: Equivalence.} It remains to prove that the span class $\themonequiv$ of $(\themonequivrepI{1},\themonequivrepI{2})$ is an equivlence on $\Galias$ in $\SmonfunctorcatX{\Sterminalmoncat}{\dummymoncat}$. Since $\forgetterC{\dummymoncat}$ creates both products and monomorphisms by Parts \ref{result:category_of_monoid_objects-properties-forgetter_creates_limits}  and \ref{result:category_of_monoid_objects-properties-forgetter_creates_monos}  of Re\-mark~\ref{result:category_of_monoid_objects-properties} it preserves and reflects joint monomorphisms. Therfore, the assumption that $(\theequivrepI{1},\theequivrepI{2})$ is jointly monic makes $(\themonequivrepI{1},\themonequivrepI{2})$ jointly monic as well. Thus, $\themonequiv$ is indeed a relation in $\SmonfunctorcatX{\Sterminalmoncat}{\dummymoncat}$. 
    \par
Moreover, $\theequivrepI{\Gcounter}\Scomposition \theequivmult\Scomposition (\reflwitn\Smonoidalproduct\reflwitn)=\Gmult\Scomposition (\theequivrepI{\Gcounter}\Smonoidalproduct \theequivrepI{\Gcounter})\Scomposition (\reflwitn\Smonoidalproduct\reflwitn)=\Gmult=\theequivrepI{\Gcounter}\Scomposition\reflwitn\Scomposition \Gmult$ for any $\Gcounter\in \SYnumbers{2}$ and thus $\theequivmult\Scomposition (\reflwitn\Smonoidalproduct\reflwitn)=\reflwitn\Scomposition\Gmult$. And,  $\theequivunit=\reflwitn\Scomposition \Gunit$ already holds by definition. Thus, there is a morphism $\Sxfromto{\monreflwitn}{\Galias}{\themonequivrepobj}$ of $\SmonfunctorcatX{\Sterminalmoncat}{\dummymoncat}$ with $\forgetterCX{\dummymoncat}{\monreflwitn}=\reflwitn$. Since $\SidentityO{\Galias}=\themonequivrepI{\Gcounter}\Scomposition \monreflwitn$ for any $\Gcounter\in\SYnumbers{2}$ this makes the relation $\themonequiv$  reflexive.
\par
Similarly, $\theequivmult\Scomposition (\symwitn\Smonoidalproduct\symwitn)=\symwitn\Scomposition\theequivmult$ since  $\theequivrepI{\Gcounter}\Scomposition \theequivmult\Scomposition (\symwitn\Smonoidalproduct\symwitn)=\Gmult\Scomposition (\theequivrepI{\Gcounter}\Smonoidalproduct \theequivrepI{\Gcounter})\Scomposition (\symwitn\Smonoidalproduct\symwitn)=\Gmult\Scomposition (\theequivrepI{3-\Gcounter}\Smonoidalproduct \theequivrepI{3-\Gcounter})=\theequivrepI{3-\Gcounter}\Scomposition \theequivmult=\theequivrepI{\Gcounter}\Scomposition \symwitn\Scomposition\theequivmult$ for any $\Gcounter\in \SYnumbers{2}$. Furthermore, $\theequivunit=\symwitn\Scomposition \theequivunit$ because $\theequivrepI{\Gcounter}\Scomposition\symwitn\Scomposition \theequivunit=\theequivrepI{3-\Gcounter}\Scomposition \reflwitn\Scomposition \Gunit=\Gunit=\theequivrepI{\Gcounter}\Scomposition\reflwitn\Scomposition \Gunit=\theequivrepI{\Gcounter}\Scomposition\theequivunit$ for any $\Gcounter\in \SYnumbers{2}$. Hence, there is also $\Sxfromto{\monsymwitn}{\themonequivrepobj}{\themonequivrepobj}$ with $\forgetterCX{\dummymoncat}{\monsymwitn}=\symwitn$ and  $\themonequivrepI{3-\Gcounter}=\themonequivrepI{\Gcounter}\Scomposition \monsymwitn$ for any $\Gcounter\in\SYnumbers{2}$, certifying that $\themonequiv$ is symmetric.
\par
Finally, since $\forgetterC{\dummymoncat}$ creates limits by Re\-mark~\hyperref[result:category_of_monoid_objects-properties-forgetter_creates_limits]{\ref*{result:category_of_monoid_objects-properties}~\ref*{result:category_of_monoid_objects-properties-forgetter_creates_limits}} there are unique morphisms $\Sxfromto{\pbmult}{\pbobj\Smonoidalproduct\pbobj}{\pbobj}$ and $\Sxfromto{\pbunit}{\Smonoidalunit}{\pbobj}$ of $\dummymoncat$ such that $\monpbobj\Seqpd (\pbobj,\pbmult)$ is a monoid object in $\dummymoncat$ with unit $\pbunit$ and morphisms $\Sxfromto{\monpbmorphI{1}}{\monpbobj}{\themonequivrepobj}$ and $\Sxfromto{\monpbmorphI{2}}{\monpbobj}{\themonequivrepobj}$ of $\SmonfunctorcatX{\Sterminalmoncat}{\dummymoncat}$ with $\forgetterCX{\dummymoncat}{\monpbmorphI{1}}=\pbmorphI{1}$ and $\forgetterCX{\dummymoncat}{\monpbmorphI{2}}=\pbmorphI{2}$ such that $(\monpbmorphI{1},\monpbmorphI{2})$ is a pullback of $(\themonequivrepI{2},\themonequivrepI{1})$ in $\SmonfunctorcatX{\Sterminalmoncat}{\dummymoncat}$. For any $\Gcounter\in\SYnumbers{2}$ then $\theequivrepI{\Gcounter}\Scomposition \theequivmult\Scomposition (\transwitn\Smonoidalproduct \transwitn)=\Gmult \Scomposition(\theequivrepI{\Gcounter}\Smonoidalproduct\theequivrepI{\Gcounter}) \Scomposition  (\transwitn\Smonoidalproduct \transwitn)=\Gmult\Scomposition (\theequivrepI{\Gcounter}\Smonoidalproduct\theequivrepI{\Gcounter})\Scomposition(\pbmorphI{\Gcounter}\Smonoidalproduct\pbmorphI{\Gcounter})=\theequivrepI{\Gcounter}\Scomposition \theequivmult\Scomposition(\pbmorphI{\Gcounter}\Smonoidalproduct\pbmorphI{\Gcounter})=\theequivrepI{\Gcounter}\Scomposition\pbmorphI{\Gcounter}\Scomposition\pbmult$ since $\theequivrepI{\Gcounter}\Scomposition\pbmorphI{\Gcounter}=\theequivrepI{\Gcounter}\Scomposition\transwitn$ and since  $\monpbmorphI{\Gcounter}$ is a morphism of monoid objects. For the same reasons, $\theequivrepI{\Gcounter}\Scomposition\transwitn\Scomposition \pbunit=\theequivrepI{\Gcounter}\Scomposition\pbmorphI{\Gcounter}\Scomposition \pbunit=\theequivrepI{\Gcounter}\Scomposition\theequivunit$ for any $\Gcounter\in\SYnumbers{2}$. The conclusions that $\theequivmult\Scomposition (\transwitn\Smonoidalproduct \transwitn)=\pbmorphI{\Gcounter}\Scomposition\pbmult$ and $\transwitn\Scomposition \pbunit=\theequivunit$ ensure the existence of $\Sxfromto{\montranswitn}{\monpbobj}{\themonequivrepobj}$ with $\forgetterCX{\dummymoncat}{\montranswitn}=\transwitn$ and, necessarily, $\themonequivrepI{\Gcounter}\Scomposition\monpbmorphI{\Gcounter}=\themonequivrepI{\Gcounter}\Scomposition\montranswitn$ for any $\Gcounter\in\SYnumbers{2}$. Thus, $\themonequiv$ is an equivalence in $\SmonfunctorcatX{\Sterminalmoncat}{\dummymoncat}$ with $\SdirimgXX{\forgetterC{\dummymoncat}}{\themonequiv}=\theequiv$. It is uniquely determined by this property since the faithful regular functor $\forgetterC{\dummymoncat}$ induces a faithful functor between the relation categories of $\SmonfunctorcatX{\Sterminalmoncat}{\dummymoncat}$ and $\dummymoncat$.
  \end{proof}
}
In $\dummymoncat$, given any $\Galias$\-/invariant  equivalence $\anyequiv$ for any  monoid object $\Galias$, any relation $\anyrel$ on $\forgetterCX{\dummymoncat}{\Galias}$  is said to \emph{generate} $\anyequiv$ as an $\Galias$\-/invariant equivalence if $\anyrel\SrefinesX \anyequiv$ and if $\anyequiv\SrefinesX \otherequiv$ for any $\Galias$\-/invariant equivalence $\otherequiv$ with $\anyrel\SrefinesX\otherequiv$.
}

\subsubsection{Presentations}
  \label{division:generators_and_relations_for_abstract_monoids-presentations}
{
  \newcommand{\Galias}{\mathcal{A}}
  \newcommand{\Gobj}{A}
  \newcommand{\Gmult}{m}
    \newcommand{\Gfreealias}{\mathcal{T}}
  \newcommand{\Gthirdalias}{\mathcal{B}}
  \newcommand{\Gpresentation}{\mathcal{p}}
  \newcommand{\Gothermorph}{\mathcal{g}}
  \newcommand{\Gsysrels}{\mathsf{R}}
  \newcommand{\Gpres}{p}  
  \newcommand{\Gsysrelrep}{r}
    \newcommand{\GsysrelrepI}[1]{\Gsysrelrep_{#1}}
  \newcommand{\Gsysrelrepobj}{R}
  \newcommand{\Gsysrelrepleft}{\Gsysrelrep_1}
  \newcommand{\Gsysrelrepright}{\Gsysrelrep_2}
  \newcommand{\Gmediator}{\mathcal{h}}
  \newcommand{\inputobj}{X}
   For any monoid object $\Galias$ in $\dummymoncat$ a \emph{presentation} of $\Galias$ is any pair $(\inputobj,\Gsysrels)$ of an object $\inputobj$ of $\dummymoncat$ and a  relation $\Gsysrels$ on $\forgetterCX{\dummymoncat}{\freemonoidfunctorCX{\dummymoncat}{\inputobj}}$ in $\dummymoncat$ for which there exists a morphism $\Sxfromto{\Gpresentation}{\freemonoidfunctorCX{\dummymoncat}{\inputobj}}{\Galias}$ of monoid objects in $\dummymoncat$ meeting one (and thus all) of \ref{result:equivalent_definitions_of_system_of_monoid_relations-1}--\ref{result:equivalent_definitions_of_system_of_monoid_relations-3} in the following remark.
\begin{remark}
  \label{result:equivalent_definitions_of_system_of_monoid_relations}
For any object $\inputobj$ of $\dummymoncat$, any relation $\Gsysrels$ on $\forgetterCX{\dummymoncat}{\freemonoidfunctorCX{\dummymoncat}{\inputobj}}$ in $\dummymoncat$,    any monoid object $\Galias$ in $\dummymoncat$, and any morphism $\Sxfromto{\Gpresentation}{\freemonoidfunctorCX{\dummymoncat}{\inputobj}}{\Galias}$ of monoid objects in $\dummymoncat$
  the following are equivalent.
    \begin{enumerate}[label=(\roman*)]
    \item  \label{result:equivalent_definitions_of_system_of_monoid_relations-1} 
      $\forgetterCX{\dummymoncat}{\Gpresentation}$ respects $\Gsysrels$, and  for any monoid object $\Gthirdalias$ in $\dummymoncat$ and any morphism $\Sxfromto{\Gothermorph}{\freemonoidfunctorCX{\dummymoncat}{\inputobj}}{\Gthirdalias}$ of monoid objects in $\dummymoncat$ with the property that $\forgetterCX{\dummymoncat}{\Gothermorph}$ respects $\Gsysrels$ there exists a unique morphism $\Sxfromto{\Gmediator}{\Galias}{\Gthirdalias}$ of monoid objects in $\dummymoncat$ with $\Gothermorph=\Gmediator\Scomposition\Gpresentation$.
\item  \label{result:equivalent_definitions_of_system_of_monoid_relations-2} 
 $\Gpresentation$ is a coequalizer of $(\freemonoidcounitCX{\dummymoncat}{\freemonoidfunctorCX{\dummymoncat}{\inputobj}}\Scomposition\freemonoidfunctorCX{\dummymoncat}{\Gsysrelrepleft},\freemonoidcounitCX{\dummymoncat}{\freemonoidfunctorCX{\dummymoncat}{\inputobj}}\Scomposition\freemonoidfunctorCX{\dummymoncat}{\Gsysrelrepright})$ in $\SmonfunctorcatX{\Sterminalmoncat}{\dummymoncat}$ for any endospan $(\Gsysrelrepleft,\Gsysrelrepright)$ on $\forgetterCX{\dummymoncat}{\freemonoidfunctorCX{\dummymoncat}{\inputobj}}$ in $\dummymoncat$ whose span class induces $\Gsysrels$.
\item  \label{result:equivalent_definitions_of_system_of_monoid_relations-3} 
  $\forgetterCX{\dummymoncat}{\Gpresentation}$ is   a regular epimorphism 
  and   $\Gsysrels$ generates the kernel relation of $\forgetterCX{\dummymoncat}{\Gpresentation}$ as an $\freemonoidfunctorCX{\dummymoncat}{\inputobj}$\-/invariant equivalence on $\forgetterCX{\dummymoncat}{\freemonoidfunctorCX{\dummymoncat}{\inputobj}}$ in $\dummymoncat$.
    \end{enumerate}
  \end{remark}
  \begin{proof}
    \emph{\ref{result:equivalent_definitions_of_system_of_monoid_relations-1} implies     \ref{result:equivalent_definitions_of_system_of_monoid_relations-2}.} If \ref{result:equivalent_definitions_of_system_of_monoid_relations-1} holds and if $(\Gsysrelrepleft,\Gsysrelrepright)$ is any endospan on $\forgetterCX{\dummymoncat}{\freemonoidfunctorCX{\dummymoncat}{\inputobj}}$, with any common domain $\Gsysrelrepobj$ and with the property that the span class of $(\Gsysrelrepleft,\Gsysrelrepright)$ induces $\Gsysrels$, then the assumption that $\Gpres\Seqpd\forgetterCX{\dummymoncat}{\Gpresentation}$ respects $\Gsysrels$ ensures that $\Gpres\Scomposition \Gsysrelrepleft=\Gpres\Scomposition \Gsysrelrepright$. From this it follows that $\Gpresentation\Scomposition\freemonoidcounitCX{\dummymoncat}{\freemonoidfunctorCX{\dummymoncat}{\inputobj}}\Scomposition\freemonoidfunctorCX{\dummymoncat}{\Gsysrelrepleft}=\freemonoidcounitCX{\dummymoncat}{\Galias}\Scomposition\freemonoidfunctorCX{\dummymoncat}{\Gpres\Scomposition \Gsysrelrepleft}=\freemonoidcounitCX{\dummymoncat}{\Galias}\Scomposition\freemonoidfunctorCX{\dummymoncat}{\Gpres\Scomposition \Gsysrelrepright}=\Gpresentation\Scomposition\freemonoidcounitCX{\dummymoncat}{\freemonoidfunctorCX{\dummymoncat}{\inputobj}}\Scomposition\freemonoidfunctorCX{\dummymoncat}{\Gsysrelrepright}$.
    \par
    For any monoid object $\Gthirdalias$ in $\dummymoncat$ and any morphism $\Sxfromto{\Gothermorph}{\freemonoidfunctorCX{\dummymoncat}{\inputobj}}{\Gthirdalias}$ of monoid objects in $\dummymoncat$ with $\Gothermorph\Scomposition\freemonoidcounitCX{\dummymoncat}{\freemonoidfunctorCX{\dummymoncat}{\inputobj}}\Scomposition\freemonoidfunctorCX{\dummymoncat}{\Gsysrelrepleft}=\Gothermorph\Scomposition\freemonoidcounitCX{\dummymoncat}{\freemonoidfunctorCX{\dummymoncat}{\inputobj}}\Scomposition\freemonoidfunctorCX{\dummymoncat}{\Gsysrelrepright}$ it is a consequence of the unit\-/counit equation of $\freemonoidfunctorC{\dummymoncat}\dashv\forgetterC{\dummymoncat}$ that
$\forgetterCX{\dummymoncat}{\Gothermorph}\Scomposition \Gsysrelrepleft=\forgetterCX{\dummymoncat}{\Gothermorph\Scomposition\freemonoidcounitCX{\dummymoncat}{\freemonoidfunctorCX{\dummymoncat}{\inputobj}}\Scomposition\freemonoidfunctorCX{\dummymoncat}{\Gsysrelrepleft}}\Scomposition \freemonoidunitCX{\dummymoncat}{\Gsysrelrepobj}=\forgetterCX{\dummymoncat}{\Gothermorph\Scomposition\freemonoidcounitCX{\dummymoncat}{\freemonoidfunctorCX{\dummymoncat}{\inputobj}}\Scomposition\freemonoidfunctorCX{\dummymoncat}{\Gsysrelrepright}}\Scomposition \freemonoidunitCX{\dummymoncat}{\Gsysrelrepobj}=\forgetterCX{\dummymoncat}{\Gothermorph}\Scomposition \Gsysrelrepright$. As this proves that $\forgetterCX{\dummymoncat}{\Gothermorph}$ respects $\Gsysrels$ there must then exist a unique morphism $\Sxfromto{\Gmediator}{\Galias}{\Gthirdalias}$ of monoid objects in $\dummymoncat$ with $\Gothermorph=\Gmediator\Scomposition\Gpresentation$ per the assumption on $\Gpresentation$. Hence, $\Gpresentation$ truly is a coequalizer of $(\freemonoidcounitCX{\dummymoncat}{\freemonoidfunctorCX{\dummymoncat}{\inputobj}}\Scomposition\freemonoidfunctorCX{\dummymoncat}{\GsysrelrepI{\Gcounter}})_{\Gcounter\in\SYnumbers{2}}$, as claimed in \ref{result:equivalent_definitions_of_system_of_monoid_relations-2}.
    \par
    \newcommand{\prfequiv}{\mathsf{E}}
    \newcommand{\prfequivmon}{\prfequiv_{\mathrm{m}}}
    \newcommand{\prfequivrep}{e}
    \newcommand{\prfequivrepI}[1]{\prfequivrep_{#1}}
    \newcommand{\prfequivrepobj}{E}
    \newcommand{\prfequivmonrep}{\mathcal{e}}
    \newcommand{\prfequivmonrepI}[1]{\prfequivmonrep_{#1}}
    \newcommand{\prfequivmonrepobj}{\mathcal{E}}
    \newcommand{\prfequivmonquo}{\mathcal{q}}
    \newcommand{\prfequivmonquoobj}{\mathcal{Q}}
    \newcommand{\prfequivquo}{q}
    \newcommand{\prfequivquoobj}{Q}
    \newcommand{\prfequivinclwitn}{i}    
    \newcommand{\prfmedmon}{\mathcal{h}}
    \newcommand{\prfkp}{j}
    \newcommand{\prfkpI}[1]{\prfkp_{#1}}
    \newcommand{\prfwitn}{f}
    \newcommand{\prfkpmon}{\mathcal{j}}
    \newcommand{\prfkpmonI}[1]{\prfkpmon_{#1}}
    \emph{\ref*{result:equivalent_definitions_of_system_of_monoid_relations-2} implies \ref*{result:equivalent_definitions_of_system_of_monoid_relations-3}.} If $\Gpresentation$ is as in   \ref*{result:equivalent_definitions_of_system_of_monoid_relations-2}, then $\Gpresentation$ is a regular epimorphism in  $\SmonfunctorcatX{\Sterminalmoncat}{\dummymoncat}$ since $\Gpresentation$ is a coequalizer. By Re\-mark~\hyperref[result:category_of_monoid_objects-properties-forgetter_creates_regepis]{\ref*{result:category_of_monoid_objects-properties}~\ref*{result:category_of_monoid_objects-properties-forgetter_creates_regepis}} this makes $\forgetterCX{\dummymoncat}{\Gpresentation}$ a regular epimorphism in $\dummymoncat$. It must be proved that any $\freemonoidfunctorCX{\dummymoncat}{\inputobj}$\-/invariant equivalence $\prfequiv$ which contains $\Gsysrels$ also contains the kernel relation of $\forgetterCX{\dummymoncat}{\Gpresentation}$.
    \par
    By Lem\-ma~\ref{result:equivalences_in_category_of_monoid_objects}, since the equivalence $\prfequiv$ is $\freemonoidfunctorCX{\dummymoncat}{\inputobj}$\-/invariant
 there exists an equivalence $\prfequivmon$ on $\freemonoidfunctorCX{\dummymoncat}{\inputobj}$ with $\SdirimgXX{\forgetterC{\dummymoncat}}{\prfequivmon}=\prfequiv$. In particular, if $(\prfequivmonrepI{1},\prfequivmonrepI{2})$ is any representative of $\prfequivmon$ and if $\prfequivrepI{1}\Seqpd \forgetterCX{\dummymoncat}{\prfequivmonrepI{1}}$ and $\prfequivrepI{2}\Seqpd \forgetterCX{\dummymoncat}{\prfequivmonrepI{2}}$, then $(\prfequivrepI{1},\prfequivrepI{2})$ represents $\prfequiv$. Consequently, if 
 $(\Gsysrelrepleft,\Gsysrelrepright)$ is any representative of $\Gsysrels$, then
 there exists per assumption a morphism $\prfequivinclwitn$ of $\dummymoncat$ with $\prfequivrepI{1}\Scomposition \prfequivinclwitn=\Gsysrelrepleft$ and $\prfequivrepI{2}\Scomposition \prfequivinclwitn=\Gsysrelrepright$. Since $\SmonfunctorcatX{\Sterminalmoncat}{\dummymoncat}$ is regular and Barr\-/exact by Re\-mark~\hyperref[result:category_of_monoid_objects-properties-regularity_and_barrexactness]{\ref*{result:category_of_monoid_objects-properties}~\ref*{result:category_of_monoid_objects-properties-regularity_and_barrexactness}}, moreover, $(\prfequivmonrepI{1},\prfequivmonrepI{2})$ is the kernel pair of  some regular epimorphism $\Sxfromto{\prfequivmonquo}{\freemonoidfunctorCX{\dummymoncat}{\inputobj}}{\prfequivmonquoobj}$ for some monoid object $\prfequivmonquoobj$ in $\dummymoncat$.
 Since $\forgetterC{\dummymoncat}$ preserves limits by Re\-mark~\hyperref[result:category_of_monoid_objects-properties-forgetter_creates_limits]{\ref*{result:category_of_monoid_objects-properties}~\ref*{result:category_of_monoid_objects-properties-forgetter_creates_limits}} this makes $(\prfequivrepI{1},\prfequivrepI{2})$ the kernel pair of $\prfequivquo\Seqpd \forgetterCX{\dummymoncat}{\prfequivmonquo}$.
 \par
 It follows that $\prfequivquo\Scomposition \Gsysrelrepleft=\prfequivquo\Scomposition \prfequivrepI{1}\Scomposition \prfequivinclwitn=\prfequivquo\Scomposition \prfequivrepI{2}\Scomposition \prfequivinclwitn=\prfequivquo\Scomposition \Gsysrelrepright$, and thus $\prfequivmonquo\Scomposition \freemonoidcounitCX{\dummymoncat}{\freemonoidfunctorCX{\dummymoncat}{\inputobj}}\Scomposition\freemonoidfunctorCX{\dummymoncat}{\Gsysrelrepleft}=\freemonoidcounitCX{\dummymoncat}{\prfequivmonquoobj}\Scomposition\freemonoidfunctorCX{\dummymoncat}{\prfequivquo\Scomposition\Gsysrelrepleft}=\freemonoidcounitCX{\dummymoncat}{\prfequivmonquoobj}\Scomposition\freemonoidfunctorCX{\dummymoncat}{\prfequivquo\Scomposition\Gsysrelrepright}=\prfequivmonquo\Scomposition\freemonoidcounitCX{\dummymoncat}{\freemonoidfunctorCX{\dummymoncat}{\inputobj}}\Scomposition\freemonoidfunctorCX{\dummymoncat}{\Gsysrelrepright}$.
Since $\Gpresentation$ is a coqualizer of $(\freemonoidcounitCX{\dummymoncat}{\freemonoidfunctorCX{\dummymoncat}{\inputobj}}\Scomposition\freemonoidfunctorCX{\dummymoncat}{\GsysrelrepI{\Gcounter}})_{\Gcounter\in\SYnumbers{2}}$ this requires the existence of  a unique morphism $\prfmedmon$ of $\SmonfunctorcatX{\Sterminalmoncat}{\dummymoncat}$ with $\prfequivmonquo=\prfmedmon\Scomposition \Gpresentation$. For any kernel pair $(\prfkpI{1},\prfkpI{2})$ of $\forgetterCX{\dummymoncat}{\Gpresentation}$ this implies $\prfequivquo\Scomposition\prfkpI{1}=\forgetterCX{\dummymoncat}{\prfmedmon}\Scomposition \forgetterCX{\dummymoncat}{\Gpresentation}\Scomposition\prfkpI{1}=\forgetterCX{\dummymoncat}{\prfmedmon}\Scomposition \forgetterCX{\dummymoncat}{\Gpresentation}\Scomposition\prfkpI{2}=\prfequivquo\Scomposition\prfkpI{2}$. Since $(\prfequivrepI{1},\prfequivrepI{2})$ is a kernel pair of $\prfequivquo$ there must then exist a unique morphism $\prfwitn$ of $\dummymoncat$ with $\prfkpI{1}=\prfequivrepI{1}\Scomposition \prfwitn$ and $\prfkpI{2}=\prfequivrepI{2}\Scomposition \prfwitn$. In conclusion, $\prfequiv$ contains the kernel relation of $\forgetterCX{\dummymoncat}{\Gpresentation}$, meaning that \ref*{result:equivalent_definitions_of_system_of_monoid_relations-3} holds.
    \par 
    \emph{\ref*{result:equivalent_definitions_of_system_of_monoid_relations-3} implies \ref*{result:equivalent_definitions_of_system_of_monoid_relations-1}.}
    If     \ref{result:equivalent_definitions_of_system_of_monoid_relations-3} holds, then  the kernel relation of $\forgetterCX{\dummymoncat}{\Gpresentation}$ in particular contains $\Gsysrels$, which is to say that $\forgetterCX{\dummymoncat}{\Gpresentation}$ respects $\Gsysrels$. Let $\Gthirdalias$ be any monoid object in $\dummymoncat$,  and let $\Sxfromto{\Gothermorph}{\freemonoidfunctorCX{\dummymoncat}{\inputobj}}{\Gthirdalias}$ be any morphism   of $\SmonfunctorcatX{\Sterminalmoncat}{\dummymoncat}$ for which $\forgetterCX{\dummymoncat}{\Gothermorph}$ respects $\Gsysrels$. Since $\SmonfunctorcatX{\Sterminalmoncat}{\dummymoncat}$ is regular by Re\-mark~\hyperref[result:category_of_monoid_objects-properties-regularity_and_barrexactness]{\ref*{result:category_of_monoid_objects-properties}~\ref*{result:category_of_monoid_objects-properties-regularity_and_barrexactness}} the kernel relation $\prfequivmon$ of $\Gothermorph$ exists. And, because $\forgetterC{\dummymoncat}$ is a regular functor by Re\-mark~\hyperref[result:category_of_monoid_objects-properties-forgetter_regular_functor]{\ref*{result:category_of_monoid_objects-properties}~\ref*{result:category_of_monoid_objects-properties-forgetter_regular_functor}}  the relation $\prfequiv\Seqpd \SdirimgXX{\forgetterC{\dummymoncat}}{\prfequivmon}$ is the kernel relation of $\forgetterCX{\dummymoncat}{\Gothermorph}$.
    \par
    According to Re\-mark~\ref{result:equivalences_in_category_of_monoid_objects} the relation $\prfequiv$ is $\freemonoidfunctorCX{\dummymoncat}{\inputobj}$\-/invariant. Since $\forgetterCX{\dummymoncat}{\Gpresentation}$ respects $\Gsysrels$ its kernel $\prfequiv$ contains $\Gsysrels$. Because $\Gsysrels$ generates the kernel relation of $\forgetterCX{\dummymoncat}{\Gpresentation}$ as an $\freemonoidfunctorCX{\dummymoncat}{\inputobj}$\-/invariant equivalence, $\prfequiv$ must also contain the kernel relation of $\forgetterCX{\dummymoncat}{\Gpresentation}$.
    \par
    Let $(\prfequivmonrepI{1},\prfequivmonrepI{2})$ be any representative of $\prfequivmon$, i.e., a kernel pair of $\Gothermorph$, and let $(\prfkpmonI{1},\prfkpmonI{2})$ be any kernel pair of $\Gpresentation$, which exists by Re\-mark~\hyperref[result:category_of_monoid_objects-properties-regularity_and_barrexactness]{\ref*{result:category_of_monoid_objects-properties}~\ref*{result:category_of_monoid_objects-properties-regularity_and_barrexactness}}. Then, $(\forgetterCX{\dummymoncat}{\prfequivmonrepI{1}},\forgetterCX{\dummymoncat}{\prfequivmonrepI{2}})$ is a representative of the kernel relation $\prfequiv$ of $\forgetterCX{\dummymoncat}{\Gothermorph}$ and $(\forgetterCX{\dummymoncat}{\prfkpmonI{1}},\forgetterCX{\dummymoncat}{\prfkpmonI{2}})$ is a kernel pair of $\forgetterCX{\dummymoncat}{\Gpresentation}$. Since $\prfequiv$ contains the kernel pair of $\forgetterCX{\dummymoncat}{\Gpresentation}$, there exists a morphism $\prfwitn$ of $\dummymoncat$ with $\forgetterCX{\dummymoncat}{\prfkpmonI{\Gcounter}}=\forgetterCX{\dummymoncat}{\prfequivmonrepI{\Gcounter}}\Scomposition \prfwitn$ for any $\Gcounter\in\SYnumbers{2}$. Because $\Gothermorph\Scomposition\prfequivmonrepI{1}=\Gothermorph\Scomposition\prfequivmonrepI{2}$ this implies  $\forgetterCX{\dummymoncat}{\Gothermorph\Scomposition\prfkpmonI{1}}=\forgetterCX{\dummymoncat}{\Gothermorph\Scomposition\prfequivmonrepI{1}}\Scomposition \prfwitn=\forgetterCX{\dummymoncat}{\Gothermorph\Scomposition\prfequivmonrepI{2}}\Scomposition \prfwitn=\forgetterCX{\dummymoncat}{\Gothermorph\Scomposition\prfkpmonI{2}}$, and thus  $\Gothermorph\Scomposition\prfkpmonI{1}=\Gothermorph\Scomposition\prfkpmonI{2}$ since $\forgetterC{\dummymoncat}$ is faithful.
    \par
By Re\-mark~\hyperref[result:category_of_monoid_objects-properties-forgetter_creates_regepis]{\ref*{result:category_of_monoid_objects-properties}~\ref*{result:category_of_monoid_objects-properties-forgetter_creates_regepis}} the assumption that $\forgetterCX{\dummymoncat}{\Gpresentation}$ is a regular epimorphism in $\dummymoncat$ ensures that $\Gpresentation$ is a regular epimorphism  in $\SmonfunctorcatX{\Sterminalmoncat}{\dummymoncat}$. A regular epimorphism in a regular category is the coequalizer of its  kernel pair. Thus, $\Gpresentation$ is the coequalizer of $(\prfkpmonI{1},\prfkpmonI{2})$.  For that reason, the identity $\Gothermorph\Scomposition\prfkpmonI{1}=\Gothermorph\Scomposition\prfkpmonI{2}$ demands the existence of a unique morphism $\prfmedmon$ of $\SmonfunctorcatX{\Sterminalmoncat}{\dummymoncat}$ with $\Gothermorph=\prfmedmon\Scomposition \Gpresentation$, which proves \ref{result:equivalent_definitions_of_system_of_monoid_relations-1}.
  \end{proof}
  In order to use the preceding characterization of presentations later the following remark will be crucial.
  {    
    \newcommand{\orelrepobj}{R}
    \newcommand{\orelrepI}[1]{r_{#1}}
    \newcommand{\orelrepleft}{\orelrepI{1}}
    \newcommand{\orelrepright}{\orelrepI{2}}
    \newcommand{\exsymbol}{\scalebox{.666}{$\mathnormal{\sqcup}$}}
    \newcommand{\exrelrepobj}{R_{\exsymbol}}
    \newcommand{\exrelrepI}[1]{r_{\exsymbol,#1}}
    \newcommand{\exrelrepleft}{\exrelrepI{1}}
    \newcommand{\exrelrepright}{\exrelrepI{2}}
    \newcommand{\leftcoproj}{i_1}
    \newcommand{\rightcoproj}{i_2}
    \begin{remark}
      \label{result:genrels_computing_monoid_coequalizers_by_reflexive_closure}
      Let $\inputobj$ be any object of $\dummymoncat$, 
      let $(\orelrepleft,\orelrepright)$ be any endospan of $\forgetterCX{\dummymoncat}{\freemonoidfunctorCX{\dummymoncat}{\inputobj}}$ in $\dummymoncat$ with any domain $\orelrepobj$. Moreover, let $\exrelrepobj$ and $\Sxfromto{\leftcoproj}{\Gsysrelrepobj}{\exrelrepobj}$ and $\Sxfromto{\rightcoproj}{\inputobj}{\exrelrepobj}$ be any coproduct of $(\Gsysrelrepobj,\inputobj)$ in $\dummymoncat$. And, for each $\Gcounter\in\SYnumbers{2}$ let $\exrelrepI{\Gcounter}$ be the unique morphism $\Sfromto{\exrelrepobj}{\forgetterCX{\dummymoncat}{\freemonoidfunctorCX{\dummymoncat}{\inputobj}}}$ of $\dummymoncat$ with $\exrelrepI{\Gcounter}\Scomposition\leftcoproj=\orelrepI{\Gcounter}$ and $\exrelrepI{\Gcounter}\Scomposition\rightcoproj=\SidentityO{\forgetterCX{\dummymoncat}{\freemonoidfunctorCX{\dummymoncat}{\inputobj}}}$. Then, the  relations induced by the span classes of  $(\orelrepleft,\orelrepright)$ and $(\exrelrepleft,\exrelrepright)$ generate the same $\freemonoidfunctorCX{\dummymoncat}{\inputobj}$\-/invariant equivalence on $\forgetterCX{\dummymoncat}{\freemonoidfunctorCX{\dummymoncat}{\inputobj}}$ in $\dummymoncat$. Importantly, though, whereas $(\freemonoidcounitCX{\dummymoncat}{\freemonoidfunctorCX{\dummymoncat}{\inputobj}}\Scomposition\freemonoidfunctorCX{\dummymoncat}{\orelrepI{\Gcounter}})_{\Gcounter\in\SYnumbers{2}}$ need not be reflexive, $(\freemonoidcounitCX{\dummymoncat}{\freemonoidfunctorCX{\dummymoncat}{\inputobj}}\Scomposition\freemonoidfunctorCX{\dummymoncat}{\exrelrepI{\Gcounter}})_{\Gcounter\in\SYnumbers{2}}$ always is.
    \end{remark}
    \begin{proof}
      \emph{Reflexivity.}
A common section of $(\freemonoidcounitCX{\dummymoncat}{\freemonoidfunctorCX{\dummymoncat}{\inputobj}}\Scomposition\freemonoidfunctorCX{\dummymoncat}{\exrelrepI{\Gcounter}})_{\Gcounter\in\SYnumbers{2}}$ is given by $\freemonoidfunctorCX{\dummymoncat}{\rightcoproj\Scomposition\freemonoidunitCX{\dummymoncat}{\inputobj}}$. Indeed, for any $\Gcounter\in\SYnumbers{2}$ the unit\-/counit equation of $\freemonoidfunctorC{\dummymoncat}\dashv \forgetterC{\dummymoncat}$ implies $(\freemonoidcounitCX{\dummymoncat}{\freemonoidfunctorCX{\dummymoncat}{\inputobj}}\Scomposition\freemonoidfunctorCX{\dummymoncat}{\exrelrepI{\Gcounter}})\Scomposition \freemonoidfunctorCX{\dummymoncat}{\rightcoproj\Scomposition\freemonoidunitCX{\dummymoncat}{\inputobj}}=\freemonoidcounitCX{\dummymoncat}{\freemonoidfunctorCX{\dummymoncat}{\inputobj}}\Scomposition\freemonoidfunctorCX{\dummymoncat}{\freemonoidunitCX{\dummymoncat}{\inputobj}}=\SidentityO{\freemonoidfunctorCX{\dummymoncat}{\inputobj}}$.
      \par 
      \emph{Generation.} By Re\-mark~\ref{result:equivalent_definitions_of_system_of_monoid_relations} it is enough to show that the two endospans have the same coequalizers in $\SmonfunctorcatX{\Sterminalmoncat}{\dummymoncat}$. In other words, it is sufficient to show that for any morphism $\Sxfromto{\Gpresentation}{\freemonoidfunctorCX{\dummymoncat}{\inputobj}}{\Galias}$ of $\SmonfunctorcatX{\Sterminalmoncat}{\dummymoncat}$ the statements $\Gpresentation\Scomposition \freemonoidcounitCX{\dummymoncat}{\freemonoidfunctorCX{\dummymoncat}{\inputobj}}\Scomposition\freemonoidfunctorCX{\dummymoncat}{\orelrepI{1}}=\Gpresentation\Scomposition \freemonoidcounitCX{\dummymoncat}{\freemonoidfunctorCX{\dummymoncat}{\inputobj}}\Scomposition\freemonoidfunctorCX{\dummymoncat}{\orelrepI{2}}$ and $\Gpresentation\Scomposition \freemonoidcounitCX{\dummymoncat}{\freemonoidfunctorCX{\dummymoncat}{\inputobj}}\Scomposition\freemonoidfunctorCX{\dummymoncat}{\exrelrepI{1}}=\Gpresentation\Scomposition \freemonoidcounitCX{\dummymoncat}{\freemonoidfunctorCX{\dummymoncat}{\inputobj}}\Scomposition\freemonoidfunctorCX{\dummymoncat}{\exrelrepI{2}}$ are equivalent. Composition of the latter equation with $\freemonoidfunctorCX{\dummymoncat}{\leftcoproj}$ from the right produces the former. Conversely, if the former holds, i.e., if $\Gpresentation\Scomposition \freemonoidcounitCX{\dummymoncat}{\freemonoidfunctorCX{\dummymoncat}{\inputobj}}\Scomposition\freemonoidfunctorCX{\dummymoncat}{\exrelrepI{1}\Scomposition \leftcoproj}=\Gpresentation\Scomposition \freemonoidcounitCX{\dummymoncat}{\freemonoidfunctorCX{\dummymoncat}{\inputobj}}\Scomposition\freemonoidfunctorCX{\dummymoncat}{\exrelrepI{2}\Scomposition\leftcoproj}$, then the fact that also $\Gpresentation\Scomposition \freemonoidcounitCX{\dummymoncat}{\freemonoidfunctorCX{\dummymoncat}{\inputobj}}\Scomposition\freemonoidfunctorCX{\dummymoncat}{\exrelrepI{1}\Scomposition \rightcoproj}=\Gpresentation\Scomposition \freemonoidcounitCX{\dummymoncat}{\freemonoidfunctorCX{\dummymoncat}{\inputobj}}=\Gpresentation\Scomposition \freemonoidcounitCX{\dummymoncat}{\freemonoidfunctorCX{\dummymoncat}{\inputobj}}\Scomposition\freemonoidfunctorCX{\dummymoncat}{\exrelrepI{2}\Scomposition\rightcoproj}$ implies that $\Gpresentation\Scomposition \freemonoidcounitCX{\dummymoncat}{\freemonoidfunctorCX{\dummymoncat}{\inputobj}}\Scomposition\freemonoidfunctorCX{\dummymoncat}{\exrelrepI{1}}=\Gpresentation\Scomposition \freemonoidcounitCX{\dummymoncat}{\freemonoidfunctorCX{\dummymoncat}{\inputobj}}\Scomposition\freemonoidfunctorCX{\dummymoncat}{\exrelrepI{2}}$ since $(\freemonoidfunctorCX{\dummymoncat}{\leftcoproj},\freemonoidfunctorCX{\dummymoncat}{\rightcoproj})$ are jointly epic because coprojections are jointly epic and because $\freemonoidfunctorC{\dummymoncat}$, being left\-/adjoint, preserves colimits.
    \end{proof}
  }
}

  \subsection{Induced presentations}
    \label{division:via_generators_and_relations-induced_presentations}
In the following, let  $\themod\in\Sintegersp$ and let $\context$ be   any  strict symmetric monoidal category   satisfying the assumptions $\genrelsass$. Then, as shown in the following,  the endofunctor $\ThlfunctorOC{\themod}{\context}$ of $\SmonfunctorcatX{\Sintegersnn}{\context}$ can be extended to act on presentations of $\Sintegersnn$\-/graded monoid objects in $\context$ generated in degree $1$. 
  
\subsubsection{Regularity of the category of graded objects}
\label{division:via_generators_and_relations-induced_presentations-regularity_of_the_category_of_graded_objects}
The assumptions $\genrelsass$ made about the symmetric monoidal category $\context$ carry over to the monoidal category     $\SfunctorcatX{\Sintegersnn}{\context}$ of  $\Sintegersnn$\-/graded objects of $\context$.
  \begin{remark}
    \label{result:assumptions_carry_over_to_graded_objects}
    $\SfunctorcatX{\Sintegersnn}{\context}$ satisfies the assumptions $\genrelsass$.
  \end{remark}
  \begin{proof}
  {
    \newcommand{\anymorph}{f}
The claim follows from the following facts:  The functors $(\Tcomponentfunctor{\context}{\Glength})_{\Glength\in\Sintegersnn}$ jointly create all limits and colimits (that exist in $\context$). Moreover, each individual $\Tcomponentfunctor{\context}{\Glength}$ preserves all limits and colimits. Any morphism $\anymorph$ of $\SfunctorcatX{\Sintegersnn}{\context}$ is a regular epimorphism or monomorphism in $\SfunctorcatX{\Sintegersnn}{\context}$ if and only if $\Tcomponentfunctor{\context}{\Glength}(\anymorph)$ is a regular epimorphism respectively monomorphism in $\context$ for every $\Glength\in\Sintegersnn$. 
    }
  \end{proof}
  As a consequence of the preceding remark, both for monoid objects in $\context$ and for monoid objects in $\SfunctorcatX{\Sintegersnn}{\context}$ the well\-/behaved theory of generators and relations detailed in Sec\-tion~\ref{division:generators_and_relations_for_abstract_monoids} is available. Since the assumptions $\genrelsass$ about $\context$ ensure the existence and strong monoidality of the total objects functor $\Sxfromto{\coprodmakerC{\context}}{\SfunctorcatX{\Sintegersnn}{\context}}{\context}$ monoid objects in $\SfunctorcatX{\Sintegersnn}{\context}$ induce monoid objects in $\context$. Thus, it is important to know that a generators\-/and\-/relations description in $\SfunctorcatX{\Sintegersnn}{\context}$ remains valid in $\context$.
  \par 
  The equality
  $\coprodmakerC{\context}\Scomposition \forgetterC{\SfunctorcatX{\Sintegersnn}{\context}}=\forgetterC{\context}\Scomposition \SmonfunctorcatX{\Sterminalmoncat}{\coprodmakerC{\context}}$ is a consequenc of the i\-den\-ti\-fi\-ca\-tion  $\SmonfunctorcatX{\Sintegersnn}{\context}\cong \SmonfunctorcatX{\Sterminalmoncat}{\SfunctorcatX{\Sintegersnn}{\context}}$.  
  Moreover, the  functors  $\SmonfunctorcatX{\Sterminalmoncat}{\coprodmakerC{\context}}\Scomposition \freemonoidfunctorC{\SfunctorcatX{\Sintegersnn}{\context}}$ and $ \freemonoidfunctorC{\context}\Scomposition \coprodmakerC{\context}$ are naturally isomorphic by the associativity of coproducts. By combining these two facts one obtains a natural isomorphism 
 between $\coprodmakerC{\context}\Scomposition \forgetterC{\SfunctorcatX{\Sintegersnn}{\context}}\Scomposition \freemonoidfunctorC{\SfunctorcatX{\Sintegersnn}{\context}}$ and $\forgetterC{\context}\Scomposition \freemonoidfunctorC{\context}\Scomposition \coprodmakerC{\context}$.
  {
    \newcommand{\genobj}{G}
    \newcommand{\Galias}{\mathcal{A}}
    \newcommand{\relrel}{\mathsf{R}}
    \begin{remark}
      \label{result:ungraded_universality}
  For any presentation $(\genobj,\relrel)$ and any object $\Galias$ of $\SmonfunctorcatX{\Sintegersnn}{\context}$ the pair $(\coprodmakerC{\context}(\genobj),\SinducedrelX{\SdirimgXX{\coprodmakerC{\context}}{\relrel}})$ is a presentation of $\SmonfunctorcatX{\Sterminalmoncat}{\coprodmakerC{\context}}(\Galias)$ if one identifies $\coprodmakerC{\context}( \forgetterC{\SfunctorcatX{\Sintegersnn}{\context}}( \freemonoidfunctorC{\SfunctorcatX{\Sintegersnn}{\context}}(\genobj)))$ and $\forgetterC{\context}( \freemonoidfunctorC{\context}( \coprodmakerC{\context}(\genobj)))$.
\end{remark}
\begin{proof}
  \newcommand{\newrel}{\mathsf{S}}  
  \newcommand{\relrepI}[1]{r_{#1}}
  \newcommand{\relrepobj}{R}  
  \newcommand{\pres}{\mathcal{p}}
  \newcommand{\copriso}{\mathbf{h}_{\context}}
  \newcommand{\coprisoX}[1]{(\copriso)_{#1}}
  Let $\copriso$ be the natural isomorphism $\Stwofromto{\SmonfunctorcatX{\Sterminalmoncat}{\coprodmakerC{\context}}\Scomposition \freemonoidfunctorC{\SfunctorcatX{\Sintegersnn}{\context}}}{ \freemonoidfunctorC{\context}\Scomposition \coprodmakerC{\context}}$. Then, it can be checked that
  \begin{IEEEeqnarray*}{rCl}
    (\freemonoidcounitC{\context}\Scomposition\SmonfunctorcatX{\Sterminalmoncat}{\coprodmakerC{\context}})\Sverticalcomposition(\copriso\Scomposition \forgetterC{\SfunctorcatX{\Sintegersnn}{\context}})=\SmonfunctorcatX{\Sterminalmoncat}{\coprodmakerC{\context}}\Scomposition \freemonoidcounitC{\SfunctorcatX{\Sintegersnn}{\context}},\IEEEyesnumber\label{eq:ungraded_universality}
  \end{IEEEeqnarray*}
  where $\Sverticalcomposition$ is vertical composition.
  \par
  The assumption that $(\genobj,\relrel)$ presents $\Galias$ guarantees the existence of a coequalizer $\Sxfromto{\pres}{\freemonoidfunctorCX{\SfunctorcatX{\Sintegersnn}{\context}}{\genobj}}{\Galias}$ of $(\freemonoidcounitCX{\SfunctorcatX{\Sintegersnn}{\context}}{\freemonoidfunctorCX{\SfunctorcatX{\Sintegersnn}{\context}}{\genobj}}\Scomposition \freemonoidfunctorCX{\SfunctorcatX{\Sintegersnn}{\context}}{\relrepI{\Gcounter}})_{\Gcounter\in\SYnumbers{2}}$ in $\SmonfunctorcatX{\Sintegersnn}{\context}$ for any  endospan $(\relrepI{1},\relrepI{2})$  on $\forgetterCX{\SfunctorcatX{\Sintegersnn}{\context}}{\freemonoidfunctorCX{\SfunctorcatX{\Sintegersnn}{\context}}{\genobj}}$ whose span class induces $\relrel$.
  \par
  According to \cite{Kelly1974}, the fact that $\coprodmakerC{\context}$  is strong monoidal ensures that, along with $\coprodmakerC{\context}$, also $\SmonfunctorcatX{\Sterminalmoncat}{\coprodmakerC{\context}}$ is left adjoint.  Since $\SmonfunctorcatX{\Sterminalmoncat}{\coprodmakerC{\context}}$, being left\-/adjoint, preserves colimits this makes $\SmonfunctorcatX{\Sterminalmoncat}{\coprodmakerC{\context}}(\pres)$ a coequalizer of $(\SmonfunctorcatX{\Sterminalmoncat}{\coprodmakerC{\context}}(\freemonoidcounitCX{\SfunctorcatX{\Sintegersnn}{\context}}{\freemonoidfunctorCX{\SfunctorcatX{\Sintegersnn}{\context}}{\genobj}}\Scomposition \freemonoidfunctorCX{\SfunctorcatX{\Sintegersnn}{\context}}{\relrepI{\Gcounter}}))_{\Gcounter\in\SYnumbers{2}}$
  in $\SmonfunctorcatX{\Sterminalmoncat}{\context}$.
  \par
  Consequently, if $\relrepobj$ is the common domain of $(\relrepI{1},\relrepI{2})$, then $\SmonfunctorcatX{\Sterminalmoncat}{\coprodmakerC{\context}}(\pres)\Scomposition (\coprisoX{\genobj})\SinverseP$ is a coequalizer of the pair
  $(\coprisoX{\genobj}\Scomposition \SmonfunctorcatX{\Sterminalmoncat}{\coprodmakerC{\context}}(\freemonoidcounitCX{\SfunctorcatX{\Sintegersnn}{\context}}{\freemonoidfunctorCX{\SfunctorcatX{\Sintegersnn}{\context}}{\genobj}}\Scomposition \freemonoidfunctorCX{\SfunctorcatX{\Sintegersnn}{\context}}{\relrepI{\Gcounter}})\Scomposition (\coprisoX{\relrepobj})\SinverseP)_{\Gcounter\in\SYnumbers{2}}$. By   \eqref{eq:ungraded_universality}, moreover,
  \begin{IEEEeqnarray*}{rCl}
    \IEEEeqnarraymulticol{3}{l}{
      \coprisoX{\genobj}\Scomposition \SmonfunctorcatX{\Sterminalmoncat}{\coprodmakerC{\context}}(\freemonoidcounitCX{\SfunctorcatX{\Sintegersnn}{\context}}{\freemonoidfunctorCX{\SfunctorcatX{\Sintegersnn}{\context}}{\genobj}}\Scomposition \freemonoidfunctorCX{\SfunctorcatX{\Sintegersnn}{\context}}{\relrepI{\Gcounter}})\Scomposition (\coprisoX{\relrepobj})\SinverseP
    }\\
    \hspace{1em}&=&\coprisoX{\genobj}\Scomposition\freemonoidcounitCX{\context}{\SmonfunctorcatX{\Sterminalmoncat}{\coprodmakerC{\context}}(\freemonoidfunctorCX{\SfunctorcatX{\Sintegersnn}{\context}}{\genobj})}\Scomposition \coprisoX{\forgetterCX{\SfunctorcatX{\Sintegersnn}{\context}}{\freemonoidfunctorCX{\SfunctorcatX{\Sintegersnn}{\context}}{\genobj}}}\\
    &&\hspace{11em}{} \Scomposition \SmonfunctorcatX{\Sterminalmoncat}{\coprodmakerC{\context}}( \freemonoidfunctorCX{\SfunctorcatX{\Sintegersnn}{\context}}{\relrepI{\Gcounter}})\Scomposition (\coprisoX{\relrepobj})\SinverseP\\
    &=&\coprisoX{\genobj}\Scomposition\freemonoidcounitCX{\context}{\SmonfunctorcatX{\Sterminalmoncat}{\coprodmakerC{\context}}(\freemonoidfunctorCX{\SfunctorcatX{\Sintegersnn}{\context}}{\genobj})}\Scomposition \freemonoidfunctorCX{\context}{\coprodmakerC{\context}(\relrepI{\Gcounter})}\\
    &=&\freemonoidcounitCX{\context}{\freemonoidfunctorCX{\context}{\coprodmakerC{\context}(\genobj)}}\Scomposition \freemonoidfunctorCX{\context}{\forgetterCX{\context}{\coprisoX{\genobj}}\Scomposition \coprodmakerC{\context}(\relrepI{\Gcounter})},
  \end{IEEEeqnarray*}
  where the second step used the naturality of $\copriso$ and the last one that of $\freemonoidcounitC{\context}$.
  \par
  Thus, if $\newrel$ is the relation induced by the span class of $(\forgetterCX{\context}{\coprisoX{\genobj}}\Scomposition \coprodmakerC{\context}(\relrepI{\Gcounter}))_{\Gcounter\in\SYnumbers{2}}$, then  $(\coprodmakerC{\context}(\genobj), \newrel)$ is a presentation of $\SmonfunctorcatX{\Sterminalmoncat}{\coprodmakerC{\context}}(\Galias)$. Since $\forgetterCX{\context}{\coprisoX{\genobj}}$ is an isomorphism this proves the claim.
\end{proof}
\newcommand{\chosendegree}{p}
    \newcommand{\Ganyobj}{X}
    \newcommand{\GanyobjX}[1]{\Ganyobj_{#1}}
    \newcommand{\Ganymorph}{f}    
       \newcommand{\Ganydomobj}{\Ganyobj}
       \newcommand{\Ganycodobj}{Y}
The extension of $\ThlfunctorOC{\themod}{\context}$ to presentations about to be constructed is confined to $\Sintegersnn$\-/graded monoid objects in $\context$ generated in degre $1$.
As one would expect, $\Sintegersnn$\-/graded monoid objects in $\dummymoncat$ freely generated in degree $1$ are in particular freely generated monoid objects in $\SfunctorcatX{\Sintegersnn}{\dummymoncat}$ with respect to $\dayconv$. More precisely, the assumption that $\dummymoncat$ has an initial object, makes the evaluation functor $\Tcomponentfunctor{\dummymoncat}{\chosendegree}$ right adjoint for each $\chosendegree\in\Sintegersnn$.
      One may choose a left adjoint $\Sxfromto{\inclusionfunctorC{\dummymoncat}{\chosendegree}}{\dummymoncat}{\SfunctorcatX{\Sintegersnn}{\dummymoncat}}$ which
      \begin{itemize}
      \item maps any object $\Ganyobj$ of $\dummymoncat$ to the family $\inclusionfunctorC{\dummymoncat}{\chosendegree}(\Ganyobj)$, where $(\inclusionfunctorC{\dummymoncat}{\chosendegree}(\Ganyobj))_{\Glength}$ is $\Ganyobj$ if $\Glength=\chosendegree$ and is an initial object otherwise,  and
      \item likewise assigns to any morphism $\Sxfromto{\Ganymorph}{\Ganydomobj}{\Ganycodobj}$ of $\dummymoncat$ the family $\inclusionfunctorC{\dummymoncat}{\chosendegree}(\Ganymorph)$, where $(\inclusionfunctorC{\dummymoncat}{\chosendegree}(\Ganymorph))_{\Glength}$ is $\Ganymorph$ if $\Glength=\chosendegree$ and is the unique morphism $\Sfromto{(\inclusionfunctorC{\dummymoncat}{\chosendegree}(\Ganydomobj))_{\Glength}}{(\inclusionfunctorC{\dummymoncat}{\chosendegree}(\Ganycodobj))_{\Glength}}$ otherwise.
      \end{itemize}
 The relationship between the two notions of freeness of $\Sintegersnn$\-/graded monoid objects in $\dummymoncat$ can then expressed by saying that $\freefunctorC{\dummymoncat}$ and $\freemonoidfunctorC{\dummymoncat}\Scomposition \inclusionfunctorC{\dummymoncat}{1}$ are naturally isomorphic. 
 Without loss of generality it will be assumed that the natural isomorphism $\freemonoidfunctorC{\SfunctorcatX{\Sintegersnn}{\context}}\Scomposition\inclusionfunctorC{\context}{1}\cong\freefunctorC{\context}$ is an identity.
}
 
  \subsubsection{Stretching}
 \label{division:via_generators_and_relations-induced_presentations-stretching} 
  \newcommand{\onelength}{\ell_{1}}
In the terms of Sec\-tion~\ref{division:the_construction-the_modular_arithmetic_in_the_definition}, the smallest interval of $\Sintegers\Ssetmonoidalproduct\Tcg$ with minimum $(1,1)$ whose horizontal $1$\-/section has a given length $\onelength\in\Sintegersp$ has $\onelength+(\onelength-1)(\themod-1)=(\onelength-1)\themod+1$ elements.
\begin{IEEEeqnarray*}{rCl}
              \begin{tikzpicture}[baseline=.3cm-\MathAxis]
        \def\YTboxsize{0.6cm}
        \tikzset{YTbox/.style={fill=white, draw=black}}
        \tikzset{YTentry/.style={text width=\YTboxsize, align=center, inner sep=0pt, minimum height=\YTboxsize, anchor=south west}}
        \draw [YTbox] ({0.0*\YTboxsize},{0.0*\YTboxsize}) rectangle +({1.0*\YTboxsize},{1.0*\YTboxsize});
        \draw [YTbox] ({0.0*\YTboxsize},{1.0*\YTboxsize}) rectangle +({1.0*\YTboxsize},{1.0*\YTboxsize});
        \draw [YTbox] ({0.0*\YTboxsize},{4.0*\YTboxsize}) rectangle +({1.0*\YTboxsize},{1.0*\YTboxsize});
        \draw [YTbox] ({3.0*\YTboxsize},{0.0*\YTboxsize}) rectangle +({1.0*\YTboxsize},{1.0*\YTboxsize});
        \draw [YTbox] ({3.0*\YTboxsize},{1.0*\YTboxsize}) rectangle +({1.0*\YTboxsize},{1.0*\YTboxsize});
        \draw [YTbox] ({3.0*\YTboxsize},{4.0*\YTboxsize}) rectangle +({1.0*\YTboxsize},{1.0*\YTboxsize});
        \draw [YTbox] ({4.0*\YTboxsize},{0.0*\YTboxsize}) rectangle +({1.0*\YTboxsize},{1.0*\YTboxsize});
        \draw[loosely dotted, thick] ({1.25*\YTboxsize},{.5*\YTboxsize}) to ({2.75*\YTboxsize},{.5*\YTboxsize});
        \draw[loosely dotted, thick] ({1.25*\YTboxsize},{1.5*\YTboxsize}) to ({2.75*\YTboxsize},{1.5*\YTboxsize});
        \draw[loosely dotted, thick] ({1.25*\YTboxsize},{4.5*\YTboxsize}) to ({2.75*\YTboxsize},{4.5*\YTboxsize});
        \draw[loosely dotted, thick] ({.5*\YTboxsize},{2.25*\YTboxsize}) to ({.5*\YTboxsize},{3.75*\YTboxsize});
        \draw[loosely dotted, thick] ({3.5*\YTboxsize},{2.25*\YTboxsize}) to ({3.5*\YTboxsize},{3.75*\YTboxsize});
        \draw[decoration=brace, decorate] ({5.0*\YTboxsize},{-.25*\YTboxsize}) to node[below = {.25*\YTboxsize}] {$\onelength$} ({0.0*\YTboxsize},{-.25*\YTboxsize});
        \draw[decoration=brace, decorate] ({0.0*\YTboxsize},{5.25*\YTboxsize}) to node[above = {.25*\YTboxsize}] {$\onelength-1$} ({4.0*\YTboxsize},{5.25*\YTboxsize});
        \draw[decoration=brace, decorate] ({5.25*\YTboxsize},{1.*\YTboxsize}) to node[anchor=west, align=left,right = {.25*\YTboxsize}] {$1$} ({5.25*\YTboxsize},{.*\YTboxsize});
        \draw[decoration=brace, decorate] ({-.25*\YTboxsize},{1.*\YTboxsize}) to node[anchor=east, align=right,left = {.*\YTboxsize}] {$\themod-1$} ({-.25*\YTboxsize},{5.*\YTboxsize});
      \end{tikzpicture}
\end{IEEEeqnarray*}
Equivalently, for any $\onelength\in\Sintegersp$ the minimal $\Glength\in\Sintegersnn$ with $\TllX{\themod}{\Glength}{1}=\onelength$ is $(\onelength-1)\themod+1$.
With this $\Glength$, moreover, $\TllX{\themod}{\Glength}{\Glayer}=\Glength-1$ for any $\Glayer\in\Tcg$ with $2\leq \Glayer$. Hence, the following is well\-/defined.
{
  \newcommand{\Gobj}{A}
  \newcommand{\inputobj}{X}
  \newcommand{\Gmult}{m}
  \newcommand{\Gsysrel}{\mathsf{R}}
  \newcommand{\newsysrel}{\Gsysrel'}
  \newcommand{\Grelobj}{R}
  \newcommand{\GrelobjX}[1]{\Grelobj_{#1}}  
  \newcommand{\newrelobj}{R'}
  \newcommand{\newrelobjX}[1]{\newrelobj_{#1}}
  \newcommand{\GrelationI}[1]{r_{#1}}
  \newcommand{\GrelationIX}[2]{(\GrelationI{#1})_{#2}}
  \newcommand{\newrelationI}[1]{\GrelationI{#1}'}
  \newcommand{\newrelationIX}[2]{(\newrelationI{#1})_{#2}}    
  \begin{definition}
    Given any object $\inputobj$ of $\context$ and any relation $\Gsysrel$ on $\forgetterCX{\SfunctorcatX{\Sintegersnn}{\context}}{\freefunctorCX{\context}{\inputobj}}$ in $\SfunctorcatX{\Sintegersnn}{\context}$, 
    the \emph{$\themod$\-/stretching} of $\Gsysrel$ with respect to $\inputobj$ is the relation induced by the span class of 
    $(\newrelationI{1},\newrelationI{2})$, where if $(\GrelationI{1},\GrelationI{2})$ represents $\Gsysrel$, if $\Grelobj$ is the common domain of $\GrelationI{1}$ and $\GrelationI{2}$, and if $\newrelobjX{\Glength}$ is given by $\GrelobjX{\TsliceX{\Glength}}\Smonoidalproduct \inputobj^{\Smonoidalproduct (\TsliceX{\Glength}-1)(\themod-1)}$ if $\TlayerX{\Glength}=1$ and by an initial object of $\context$ otherwise, then for any $\Gcounter\in\SYnumbers{2}$ the morphism  $\newrelationIX{\Gcounter}{\Glength}$ is given by
    \begin{IEEEeqnarray*}{rCl}      \SbraidingM{\inputobj,\ldots,\inputobj}{\Ppseudounshuffle{\Glength}{\themod}\SinverseP}\Scomposition(\GrelationIX{\Gcounter}{\TsliceX{\Glength}}\Smonoidalproduct \SidentityO{\inputobj^{\Smonoidalproduct (\TsliceX{\Glength}-1)(\themod-1)}}) 
    \end{IEEEeqnarray*}
    if $\TlayerX{\Glength}=1$ and by the unique morphism $\Sfromto{\newrelobjX{\Glength}}{\inputobj^{\Smonoidalproduct\Glength}}$ otherwise.    
\end{definition}
}

The objective of the remainder of Section~\ref{division:via_generators_and_relations} will be to prove the following result.
\begin{theorem}
  \label{result:genrels_stretching_theorem}
  \newcommand{\Galias}{\mathcal{A}}
  \newcommand{\Grels}{\mathsf{R}}
  \newcommand{\newrels}{\Grels'}
  \newcommand{\Gregepialias}{\mathcal{p}}
  \newcommand{\inputobj}{X}  
    For any object $\Galias$ of $\SmonfunctorcatX{\Sintegersnn}{\context}$ and for any presentation $(\inclusionfunctorC{\context}{1}(\inputobj),\Grels)$ of $\Galias$, if $\newrels$ is the $\themod$\-/stretching of $\Grels$ with respect to $\inputobj$, then $(\inclusionfunctorC{\context}{1}(\inputobj),\newrels)$ is a presentation of $\ThlfunctorOC{\themod}{\context}(\Galias)$. 
  \end{theorem}
  In combination with Re\-mark~\ref{result:ungraded_universality} The\-o\-rem~\ref{result:genrels_stretching_theorem} has in particular the following consequences for the examples from Sec\-tion~\ref{division:examples}.
  \begin{example}
  \newcommand{\Galias}{\mathcal{A}}
  \newcommand{\Grels}{\mathsf{R}}
  \newcommand{\newrels}{\Grels'}
  \newcommand{\Gregepialias}{\mathcal{p}}
  \newcommand{\inputobj}{X}  
      \newcommand{\Grel}{r}
      \newcommand{\fillerindex}[2]{j_{#1,#2}}
      \newcommand{\anyindI}[1]{\anyind^{#1}}
      \newcommand{\anyindIX}[2]{\anyind^{#1}_{#2}}
  \begin{enumerate}
  \item First, let  $\context$ be $\Ssetcat$, and let $\Galias$ be any  $\Sintegersnn$\-/graded monoid generated by a set $\inputobj=\theunknownsasaset$ and subject to a set $\Grels$ of homogeneous relations in $\theunknownsasaset$. The set $\newrels$ presenting $\ThlfunctorOC{\themod}{\Ssetcat}(\Galias)$ over $\theunknownsasaset$ is defined as follows. 
    For any element $\Grel$ of $\Grels$ there are $\Glength\in\Sintegersnn$ and elements $\anyindI{1}$ and $\anyindI{2}$ of  $\theindexset^{\Ssetmonoidalproduct\Glength}$ such that
      \begin{IEEEeqnarray*}{rCl}
        \Grel=(\theunknown{\anyindIX{1}{1}}\cdots \theunknown{\anyindIX{1}{\Glength}},\theunknown{\anyindIX{2}{1}}\cdots \theunknown{\anyindIX{2}{\Glength}}).
      \end{IEEEeqnarray*}
Any such $\Grel$ gives rise to a whole set of likewise homogeneous relations: Equally in both components, $\themod-1$ arbitrary generators $\theunknown{\fillerindex{\Gpos}{1}},\ldots,\theunknown{\fillerindex{\Gpos}{\themod-1}}$ are inserted after the $\Gpos$\-/th generator for each $\Gpos$ with $1\leq \Gpos<\Glength$, producing
  \begin{IEEEeqnarray*}{l}
    \textstyle\left(\left(\prod_{\Gpos=1}^{\Glength-1}\left(\theunknown{\anyindIX{1}{\Gpos}}\hspace{2pt}\theunknown{\fillerindex{\Gpos}{1}}\cdots\theunknown{\fillerindex{\Gpos}{\themod-1}} \right)\right)\theunknown{\anyindIX{1}{\Glength}},\right. \\
\hspace{8em}\textstyle\left.\left(\prod_{\Gpos=1}^{\Glength-1}\left(\theunknown{\anyindIX{2}{\Gpos}}\hspace{2pt}\theunknown{\fillerindex{\Gpos}{1}}\cdots\theunknown{\fillerindex{\Gpos}{\themod-1}} \right)\right)\theunknown{\anyindIX{2}{\Glength}}    \right)
\end{IEEEeqnarray*}
The new relation $\newrels$ contains these pairs for all possible combinations of inserted monomials and original pairs $\Grel$.

    \item 
{
      In the case where $\context$ is $\SvectcatX{\thefield}$, the claim is very similar. For any $\Sintegersnn$\-/graded  $\thefield$\-/algebra $\Galias$ presented by generators $\theunknownsasaset$ and homogeneous relations $\Grels$, the relations $\newrels$ of $\ThlfunctorOC{\themod}{\SvectcatX{\thefield}}(\Galias)$ are obtained as follows. Each  element $\Grel\in\Grels$ of any  degree $\Glength\in\Sintegersnn$,
  \begin{IEEEeqnarray*}{rCl}
    \Grel =\sum_{(\anyindX{1},\ldots,\anyindX{\Glength})\in \theindexset^{\Ssetmonoidalproduct\Glength}} \Grel_{\anyindX{1},\ldots,\anyindX{\Glength}} \hspace{6pt}\theunknown{\anyindX{1}}\cdots\theunknown{\anyindX{\Glength}},
  \end{IEEEeqnarray*}
induces  an entire  family of new relations: Uniformly across all monomials $\theunknown{\anyindX{1}}\cdots\theunknown{\anyindX{\Glength}}$ occurring in $\Grel$ with non\-/zero coefficient, $\themod-1$ arbitrary generators $\theunknown{\fillerindex{\Gpos}{1}},\ldots,\theunknown{\fillerindex{\Gpos}{\themod-1}}$ are placed after the $\Gpos$\-/th generator for each $\Gpos$ with $1\leq \Gpos<\Glength$, leading to
  \begin{IEEEeqnarray*}{rCl}
    \sum_{(\anyindX{1},\ldots,\anyindX{\Glength})\in \theindexset^{\Ssetmonoidalproduct\Glength}} \Grel_{\anyindX{1},\ldots,\anyindX{\Glength}} \hspace{6pt}\left(\prod_{\Gpos=1}^{\Glength-1}\left(\theunknown{\anyindX{\Gpos}}\hspace{2pt}\theunknown{\fillerindex{\Gpos}{1}}\cdots\theunknown{\fillerindex{\Gpos}{\themod-1}}\right)\right)\theunknown{\anyindX{\Glength}}.
  \end{IEEEeqnarray*}
  The set $\newrels$ is comprised of these polynomials for all possible combinations of inserted monomials and original relations $\Grel\in\Grels$.
 } 
    \end{enumerate}
  \end{example}
  
  \subsection{Proof of induced presentations}
  \label{division:genrels-proof_of_induced_presentations}
  The proof of The\-o\-rem~\ref{result:genrels_stretching_theorem} is divided into three steps. 
  \subsubsection{Preservation of regular epimorphisms}  
  \label{division:genrels-proof_of_induced_presentations-preservation_of_regular_epis}
  The first is the recognition that the assumptions $\genrelsass$ cause $\ThlfunctorOC{\themod}{\context}$ to take regular epimorphisms to regular epimorphisms.
  \begin{proposition}
    \label{result:preservation_of_reflexive_coequalizers}
    $\ThlfunctorOC{\themod}{\context}$ preserves  coequalizers of reflexive parallel pairs.
  \end{proposition}
  \begin{proof}
    \newcommand{\Gmorphalias}{\mathcal{j}}
    \newcommand{\Gmorph}{j}
    \newcommand{\GmorphX}[1]{\Gmorph_{#1}}
    \newcommand{\newmorph}{\Gmorph'}
    \newcommand{\newmorphX}[1]{\newmorph_{#1}}
    \newcommand{\Gdomalias}{\mathcal{A}}
    \newcommand{\Gdomobj}{A}
    \newcommand{\GdomobjX}[1]{\Gdomobj_{#1}}
    \newcommand{\Gcodalias}{\mathcal{B}}
    \newcommand{\Gcodobj}{B}
    \newcommand{\GcodobjX}[1]{\Gcodobj_{#1}}
    \newcommand{\pairdomalias}{\mathcal{T}}
    \newcommand{\pairdomobj}{T}
    \newcommand{\leftmorphalias}{\mathcal{r}_1}
    \newcommand{\rightmorphalias}{\mathcal{r}_2}
    \newcommand{\leftmorph}{r_1}
    \newcommand{\leftmorphX}[1]{(\leftmorph)_{#1}}
    \newcommand{\rightmorph}{r_2}
    \newcommand{\rightmorphX}[1]{(\rightmorph)_{#1}}
    \newcommand{\newleftmorph}{r_{1}'}
    \newcommand{\newleftmorphX}[1]{(\newleftmorph)_{#1}}
    \newcommand{\newrightmorph}{r_{2}'}
    \newcommand{\newrightmorphX}[1]{(\newrightmorph)_{#1}}
    Let $(\leftmorphalias,\rightmorphalias)$ be any reflexive pair $\Sfromto{\pairdomalias}{\Gdomalias}$ in $\SmonfunctorcatX{\Sintegersnn}{\context}$ between any $\Sintegersnn$\-/graded monoid objects $\pairdomalias$ and $\Gdomalias$ in $\context$. Moreover, let $\Gcodalias$  be any third $\Sintegersnn$\-/graded monoid object in $\context$ and let $\Sxfromto{\Gmorph}{\Gdomalias}{\Gcodalias}$ be any coequalizer of $(\leftmorphalias,\rightmorphalias)$ in $\SmonfunctorcatX{\Sintegersnn}{\context}$.
    \par
    Since $\SfunctorcatX{\Sintegersnn}{\context}$ satisfies $\genrelsass$ by Re\-mark~\ref{result:assumptions_carry_over_to_graded_objects} and since $\SmonfunctorcatX{\Sterminalmoncat}{\SfunctorcatX{\Sintegersnn}{\context}}\cong \SmonfunctorcatX{\Sintegersnn}{\context}$ the functor $\forgetterC{\SfunctorcatX{\Sintegersnn}{\context}}$ preserves  coequalizers of reflexive parallel pairs by Re\-mark~\hyperref[result:category_of_monoid_objects-properties-forgetter_creates_reflexive_coequalizers]{\ref*{result:category_of_monoid_objects-properties}~\ref*{result:category_of_monoid_objects-properties-forgetter_creates_reflexive_coequalizers}}. Thus, if $\leftmorph\Seqpd\forgetterCX{\SfunctorcatX{\Sintegersnn}{\context}}{\leftmorphalias}$ and $\rightmorph\Seqpd\forgetterCX{\SfunctorcatX{\Sintegersnn}{\context}}{\rightmorphalias}$, then $\Gmorph\Seqpd \forgetterCX{\SfunctorcatX{\Sintegersnn}{\context}}{\Gmorphalias}$ is a coequalizer of $(\leftmorph,\rightmorph)$ in $\SfunctorcatX{\Sintegersnn}{\context}$.
    \par
    Since $\Tcomponentfunctor{\context}{\Glength}$ preserves colimits this makes  $\GmorphX{\Glength}$ a coequalizer of $(\leftmorphX{\Glength},\rightmorphX{\Glength})$ in $\context$ for each $\Glength\in\Sintegersnn$. In particular, for any $\Glength\in\Sintegersnn$ and any $\Glayer\in \Tcg$ the morphism $\GmorphX{\TllX{\themod}{\Glength}{\Glayer}}$ is a coequalizer of the reflexive parallel pair $(\leftmorphX{\TllX{\themod}{\Glength}{\Glayer}},\rightmorphX{\TllX{\themod}{\Glength}{\Glayer}})$ in $\context$.
    \par
    According to Re\-mark~\ref{result:joint_preservation_of_reflexive_coequalizers} this ensures that $\bigotimes_{\Glayer=1}^{\themod}\GmorphX{\TllX{\themod}{\Glength}{\Glayer}}$ is a coequalizer of $(\bigotimes_{\Glayer=1}^{\themod}\leftmorphX{\TllX{\themod}{\Glength}{\Glayer}},\bigotimes_{\Glayer=1}^{\themod}\rightmorphX{\TllX{\themod}{\Glength}{\Glayer}})$ for any $\Glength\in\Sintegersnn$. By the definition of $\ThlfunctorOC{\themod}{\context}$, if $\newmorph\Seqpd \forgetterCX{\SfunctorcatX{\Sintegersnn}{\context}}{\ThlfunctorOC{\themod}{\context}(\Gmorphalias)}$ and likewise $\newleftmorph\Seqpd \forgetterCX{\SfunctorcatX{\Sintegersnn}{\context}}{\ThlfunctorOC{\themod}{\context}(\leftmorphalias)}$ and $\newrightmorph\Seqpd \forgetterCX{\SfunctorcatX{\Sintegersnn}{\context}}{\ThlfunctorOC{\themod}{\context}(\rightmorphalias)}$, then what this means is that $\newmorphX{\Glength}$ is a coequalizer of $(\newleftmorphX{\Glength},\newrightmorphX{\Glength})$ for each $\Glength\in\Sintegersnn$.
    \par
    Because $(\Tcomponentfunctor{\context}{\Glength})_{\Glength\in\Sintegersnn}$ jointly create colimits it follows  that $\newmorph$ is a coequalizer of $(\newleftmorph,\newrightmorph)$ in $\SfunctorcatX{\Sintegersnn}{\context}$. Since $\ThlfunctorOC{\themod}{\context}$  is a functor by The\-o\-rem~\ref{result:construction-monoids_functorial} and since functors preserve reflexivity, the parallel pair $(\newleftmorph,\newrightmorph)$ in $\SfunctorcatX{\Sintegersnn}{\context}$ is still reflexive.
    \par
    Since $\forgetterC{\SmonfunctorcatX{\Sintegersnn}{\context}}$ not only preserves but also reflects  coequalizers of reflexive parallel pairs by Re\-mark~\hyperref[result:category_of_monoid_objects-properties-forgetter_creates_reflexive_coequalizers]{\ref*{result:category_of_monoid_objects-properties}~\ref*{result:category_of_monoid_objects-properties-forgetter_creates_reflexive_coequalizers}} it follows that $\ThlfunctorOC{\themod}{\context}(\Gmorphalias)$ is a coequalizer of $(\ThlfunctorOC{\themod}{\context}(\leftmorphalias),\ThlfunctorOC{\themod}{\context}(\rightmorphalias))$.  As  $(\leftmorphalias,\rightmorphalias)$ and $\Gmorph$ were arbitrary, this proves that $\ThlfunctorOC{\themod}{\context}$ preserves  coequalizers of reflexive parallel pairs.
  \end{proof}

\subsubsection{A factorization lemma}
\label{division:genrels-proof_of_induced_presentations-factorization_lemma}
{
  \newcommand{\anysubset}{S}
  \newcommand{\anyinterval}{C}
  \newcommand{\critlayer}{\hat{\Glayer}}  
The second step and the technical core of the proof of The\-o\-rem~\ref{result:genrels_stretching_theorem} is  the following factorization lemma. In a sense, it concerns a more sophisticated version of  the \enquote{addition} of intervals from Sec\-tion~\ref{division:the_construction-the_modular_arithmetic_in_the_definition-disjoint_union_of_lexicographic_intervals}. Consider any  finite interval $\anyinterval$ of $\Sintegers\Ssetmonoidalproduct\Tcg$ with minimum $(1,1)$ and for any $\critlayer\in\Tcg$ any finite interval $\anysubset$ which is a subset of the horizontal $\critlayer$\-/section of $\anyinterval$. The claim is that  one may always split $\anyinterval$ into the \enquote{sum} of three finite intervals of $\Sintegers\Ssetmonoidalproduct\Tcg$, each with minimum $(1,1)$, such that the middle one has $\anysubset$ as its horizontal $1$\-/section and the minimal size this property permits.
  \begin{IEEEeqnarray*}{C}
    \begin{tikzpicture}[baseline= 1.5*0.6cm-\MathAxis]
              \def\YTboxsize{0.6cm}
        \tikzset{YTbox/.style={fill=white, draw=black}}
        \tikzset{YTentry/.style={text width=\YTboxsize, align=center, inner sep=0pt, minimum height=\YTboxsize, anchor=south west}}
        \tikzset{YTnumber/.style={text width={.5*\YTboxsize}, align=center, inner sep=0pt, minimum height={.5*\YTboxsize}, anchor=south west, gray, xshift={-.5mm}}}                        
        \draw [YTbox] ({0.0*\YTboxsize},{0.0*\YTboxsize}) rectangle +({1.0*\YTboxsize},{1.0*\YTboxsize});
        \draw [YTbox] ({0.0*\YTboxsize},{1.0*\YTboxsize}) rectangle +({1.0*\YTboxsize},{1.0*\YTboxsize});
        \draw [YTbox] ({0.0*\YTboxsize},{2.0*\YTboxsize}) rectangle +({1.0*\YTboxsize},{1.0*\YTboxsize});
        \draw [YTbox] ({1.0*\YTboxsize},{0.0*\YTboxsize}) rectangle +({1.0*\YTboxsize},{1.0*\YTboxsize});
        \draw [fill=lightgray] ({1.0*\YTboxsize},{1.0*\YTboxsize}) rectangle +({1.0*\YTboxsize},{1.0*\YTboxsize});
        \draw [YTbox, pattern = north east lines, pattern color= black] ({1.0*\YTboxsize},{1.0*\YTboxsize}) rectangle +({1.0*\YTboxsize},{1.0*\YTboxsize});
        \draw [YTbox, fill=lightgray] ({1.0*\YTboxsize},{2.0*\YTboxsize}) rectangle +({1.0*\YTboxsize},{1.0*\YTboxsize});
        \draw [YTbox, fill=lightgray] ({2.0*\YTboxsize},{0.0*\YTboxsize}) rectangle +({1.0*\YTboxsize},{1.0*\YTboxsize});
        \draw [fill=lightgray] ({2.0*\YTboxsize},{1.0*\YTboxsize}) rectangle +({1.0*\YTboxsize},{1.0*\YTboxsize});
        \draw [YTbox, pattern = north east lines, pattern color= black] ({2.0*\YTboxsize},{1.0*\YTboxsize}) rectangle +({1.0*\YTboxsize},{1.0*\YTboxsize});
        \draw [YTbox, fill=lightgray] ({2.0*\YTboxsize},{2.0*\YTboxsize}) rectangle +({1.0*\YTboxsize},{1.0*\YTboxsize});
        \draw [YTbox, fill=lightgray] ({3.0*\YTboxsize},{0.0*\YTboxsize}) rectangle +({1.0*\YTboxsize},{1.0*\YTboxsize});
        \draw [fill=lightgray] ({3.0*\YTboxsize},{1.0*\YTboxsize}) rectangle +({1.0*\YTboxsize},{1.0*\YTboxsize});
        \draw [YTbox, pattern = north east lines, pattern color= black] ({3.0*\YTboxsize},{1.0*\YTboxsize}) rectangle +({1.0*\YTboxsize},{1.0*\YTboxsize});        
        \draw [YTbox] ({3.0*\YTboxsize},{2.0*\YTboxsize}) rectangle +({1.0*\YTboxsize},{1.0*\YTboxsize});
        \draw [YTbox] ({4.0*\YTboxsize},{0.0*\YTboxsize}) rectangle +({1.0*\YTboxsize},{1.0*\YTboxsize});
        \draw [YTbox] ({4.0*\YTboxsize},{1.0*\YTboxsize}) rectangle +({1.0*\YTboxsize},{1.0*\YTboxsize});
        \node at ({6.0*\YTboxsize},{1.5*\YTboxsize}) {$=$};
        \node at ({2.5*\YTboxsize},{-1.*\YTboxsize}) {$\anyinterval=C^{11}$};
        \node at ({6.0*\YTboxsize},{-1.*\YTboxsize}) {$\themod=3$};
        \node at ({-1.5*\YTboxsize},{1.5*\YTboxsize}) {$\critlayer=2$};
        \node at ({9.5*\YTboxsize},{-1*\YTboxsize}) {$\anysubset$};
        \draw[white, pattern = north east lines, pattern color = black]  ({10.0*\YTboxsize},{-1.5*\YTboxsize}) rectangle +({1.0*\YTboxsize},{1.0*\YTboxsize});
\begin{scope}[xshift={7*\YTboxsize}]
        \draw [YTbox] ({0.0*\YTboxsize},{0.0*\YTboxsize}) rectangle +({1.0*\YTboxsize},{1.0*\YTboxsize});
        \draw [YTbox] ({0.0*\YTboxsize},{1.0*\YTboxsize}) rectangle +({1.0*\YTboxsize},{1.0*\YTboxsize});
        \draw [YTbox] ({0.0*\YTboxsize},{2.0*\YTboxsize}) rectangle +({1.0*\YTboxsize},{1.0*\YTboxsize});
        \draw [YTbox] ({1.0*\YTboxsize},{0.0*\YTboxsize}) rectangle +({1.0*\YTboxsize},{1.0*\YTboxsize});
      \end{scope}
        \node at ({9.5*\YTboxsize},{1.5*\YTboxsize}) {$\ordinalsumX$};      
      \begin{scope}[xshift={10.5*\YTboxsize}]
        \draw [fill=lightgray] ({0.0*\YTboxsize},{0.0*\YTboxsize}) rectangle +({1.0*\YTboxsize},{1.0*\YTboxsize});
        \draw [YTbox, pattern = north east lines, pattern color= black] ({0.0*\YTboxsize},{0.0*\YTboxsize}) rectangle +({1.0*\YTboxsize},{1.0*\YTboxsize});
        \draw [YTbox, fill=lightgray] ({0.0*\YTboxsize},{1.0*\YTboxsize}) rectangle +({1.0*\YTboxsize},{1.0*\YTboxsize});
        \draw [YTbox, fill=lightgray] ({0.0*\YTboxsize},{2.0*\YTboxsize}) rectangle +({1.0*\YTboxsize},{1.0*\YTboxsize});
        \draw [fill=lightgray] ({1.0*\YTboxsize},{0.0*\YTboxsize}) rectangle +({1.0*\YTboxsize},{1.0*\YTboxsize});
        \draw [YTbox, pattern = north east lines, pattern color= black] ({1.0*\YTboxsize},{0.0*\YTboxsize}) rectangle +({1.0*\YTboxsize},{1.0*\YTboxsize});
        \draw [YTbox, fill=lightgray] ({1.0*\YTboxsize},{1.0*\YTboxsize}) rectangle +({1.0*\YTboxsize},{1.0*\YTboxsize});
        \draw [YTbox, fill=lightgray] ({1.0*\YTboxsize},{2.0*\YTboxsize}) rectangle +({1.0*\YTboxsize},{1.0*\YTboxsize});
        \draw [fill=lightgray] ({2.0*\YTboxsize},{0.0*\YTboxsize}) rectangle +({1.0*\YTboxsize},{1.0*\YTboxsize});
        \draw [YTbox, pattern = north east lines, pattern color= black] ({2.0*\YTboxsize},{0.0*\YTboxsize}) rectangle +({1.0*\YTboxsize},{1.0*\YTboxsize});
      \end{scope}
        \node at ({14.25*\YTboxsize},{1.5*\YTboxsize}) {$\ordinalsumX$};
      \begin{scope}[xshift={15*\YTboxsize}]
        \draw [YTbox] ({0.0*\YTboxsize},{0.0*\YTboxsize}) rectangle +({1.0*\YTboxsize},{1.0*\YTboxsize});
        \draw [YTbox] ({0.0*\YTboxsize},{1.0*\YTboxsize}) rectangle +({1.0*\YTboxsize},{1.0*\YTboxsize});
        \draw [YTbox] ({0.0*\YTboxsize},{2.0*\YTboxsize}) rectangle +({1.0*\YTboxsize},{1.0*\YTboxsize});
      \end{scope}
      \end{tikzpicture}
  \end{IEEEeqnarray*}
}

{
  \newcommand{\critlayer}{\hat{\Glayer}}
  \newcommand{\leftborder}{s_1}
  \newcommand{\rightborder}{s_3}
  \newcommand{\innerlength}{s_2}
  \newcommand{\leftlength}{\GlengthI{1}}
  \newcommand{\midlength}{\GlengthI{2}}
  \newcommand{\rightlength}{\GlengthI{3}}
  \newcommand{\innermorph}{g_{\innerlength}}
  \newcommand{\innerdom}{D_{\innerlength}}
  \newcommand{\mediator}{d_{\Glength}}
  \newcommand{\inputobj}{X}
  \begin{lemma}
    \label{result:genrels_trifactorization}
  For any object $\inputobj$ of $\context$, any $\Glength\in\Sintegersnn$, any $\critlayer\in \SYnumbers{\themod}$ and any elements $\leftborder,\innerlength,\rightborder$ of $\Sintegersnn$  with $\leftborder+\innerlength+\rightborder=\TllX{\themod}{\Glength}{\critlayer}$, if $\midlength=(\innerlength-1)\themod+1$, then there exist elements $\leftlength,\rightlength$ of $\Sintegersnn$ such that $\leftlength+\midlength+\rightlength=\Glength$ and such that for any object $\innerdom$ of $\context$ there exists a  morphism $\mediator$ of $\context$ such that for any morphism $\Sxfromto{\innermorph}{\innerdom}{\inputobj^{\Smonoidalproduct \innerlength}}$ of $\context$
  \begin{IEEEeqnarray*}{rCl}
    \IEEEeqnarraymulticol{3}{l}{
\SbraidingM{\inputobj,\ldots\inputobj}{\Ppseudounshuffle{\Glength}{\themod}\SinverseP}
      \Scomposition
      \left(
        \SidentityO{\inputobj^{\Smonoidalproduct (\sum_{\Glayer=1}^{\critlayer-1}\TllX{\themod}{\Glength}{\Glayer}+\leftborder)}}\Smonoidalproduct\innermorph\Smonoidalproduct\SidentityO{\inputobj^{\Smonoidalproduct (\rightborder+\sum_{\Glayer=\critlayer+1}^{\themod}\TllX{\themod}{\Glength}{\Glayer})}}
  \right)
  }\\
  &=&\left(\SidentityO{\inputobj^{\Smonoidalproduct \leftlength}}\Smonoidalproduct\left(      \SbraidingM{\inputobj,\ldots,\inputobj}{\Ppseudounshuffle{\midlength}{\themod}\SinverseP}
      \Scomposition (\innermorph\Smonoidalproduct \SidentityO{\inputobj^{\Smonoidalproduct(\innerlength-1)(\themod-1)}})
      \right)\Smonoidalproduct\SidentityO{\inputobj^{\Smonoidalproduct \rightlength}}\right)\Scomposition\mediator.
  \end{IEEEeqnarray*}
\end{lemma}
\begin{proof}
  \newcommand{\maintuple}{U}
  \newcommand{\maintupleX}[1]{\maintuple_{#1}}
  \newcommand{\stdtuple}{T}
  \newcommand{\stdtupleX}[1]{\stdtuple_{#1}}
  \newcommand{\dummymorph}{u}
  \newcommand{\dummymorphX}[1]{\dummymorph_{#1}}
  \newcommand{\newpos}{\Gposalt}
  \newcommand{\invdummymorph}{v}
  \newcommand{\invdummymorphX}[1]{\invdummymorph_{#1}}
  \newcommand{\auxmorph}{h}
  \newcommand{\auxmorphX}[2]{\auxmorph_{#1,#2}}
  \newcommand{\freetuple}{T}
  \newcommand{\Gfreemult}{m}
  \newcommand{\GfreemultXX}[2]{\Gfreemult_{#1,#2}}
  \newcommand{\GfreemultXZ}[2]{\Gfreemult^{(#1)}_{#2}}
  \newcommand{\newfreemult}{\Gfreemult'}
  \newcommand{\newfreemultXX}[2]{\newfreemult_{#1,#2}}
  \newcommand{\newfreemultXZ}[2]{(\newfreemult)^{(#1)}_{#2}}
  \newcommand{\largetensor}{\overline{v}}
  \newcommand{\smalltensor}{\overline{u}}
  \newcommand{\isoabbrev}{s}
  \newcommand{\isoabbrevX}[1]{\isoabbrev_{#1}}
  More precisely, the claim is that one may choose $\leftlength\Seqpd\leftborder\themod+\critlayer-1$ and $\rightlength\Seqpd \Glength-\leftlength-\midlength$ and then
  \begin{IEEEeqnarray*}{rCl}
    \mediator&\Seqpd & \left(\SbraidingM{\inputobj,\ldots,\inputobj}{\Ppseudounshuffle{\leftlength}{\themod}\SinverseP}\Smonoidalproduct (\SidentityO{\innerdom}\Smonoidalproduct\SidentityO{\inputobj^{\Smonoidalproduct(\innerlength-1)(\themod-1)}})\Smonoidalproduct\SbraidingM{\inputobj,\ldots,\inputobj}{\Ppseudounshuffle{\rightlength}{\themod}\SinverseP}\right)\\
      &&\hspace{17em}{}\Scomposition(\SbraidingM{\maintupleX{1},\ldots,\maintupleX{3\themod}}{\TwrpermM{3}{\themod}{\leftlength,\midlength}})\SinverseP,
  \end{IEEEeqnarray*}
  where for any $\Gpos\in\SYnumbers{3\themod}$ the object $\maintupleX{\Gpos}$ is given by $\innerdom$ if $\TsliceX{\Gpos}=2$ and $\TlayerX{\Gpos}=1$, and  by $\inputobj^{\Smonoidalproduct\TllX{\themod}{\GlengthI{\TsliceX{\Gpos}}}{\TlayerX{\Gpos}}}$ otherwise.
  \par
  In the following let $\Gfreemult$ and $\newfreemult$ be the multiplications of $\freefunctorCX{\context}{\inputobj}$ and $\ThlfunctorOC{\themod}{\context}(\freefunctorCX{\context}{\inputobj})$, respectively. Furthermore, the abbreviations
  \begin{IEEEeqnarray*}{rCl}
    \largetensor&\Seqpd & \SidentityO{\inputobj^{\Smonoidalproduct (\sum_{\Glayer=1}^{\critlayer-1}\TllX{\themod}{\Glength}{\Glayer}+\leftborder)}}\Smonoidalproduct\innermorph\Smonoidalproduct\SidentityO{\inputobj^{\Smonoidalproduct (\rightborder+\sum_{\Glayer=\critlayer+1}^{\themod}\TllX{\themod}{\Glength}{\Glayer})}}, \\
    \smalltensor &\Seqpd &\SidentityO{\inputobj^{\Smonoidalproduct\leftlength}}\Smonoidalproduct(\innermorph\Smonoidalproduct \SidentityO{\inputobj^{\Smonoidalproduct(\innerlength-1)(\themod-1)}})\Smonoidalproduct\SidentityO{\inputobj^{\Smonoidalproduct\rightlength}}
  \end{IEEEeqnarray*}
  will be used. The proof is divided into four steps.
  \par
  \emph{Step~1: Reassociating $\largetensor$.} The first step consists in proving $\largetensor=\bigotimes_{\Gpos=1}^{3\themod}\invdummymorphX{\Gpos}$ for certain morphisms $\invdummymorphX{1},\ldots,\invdummymorphX{3\themod}$. Namely, for any $\Glayer\in\Tcg$ and any $\Gslice\in \SYnumbers{3}$ let $\auxmorphX{\Glayer}{\Gslice}$ be defined as $\SidentityO{\inputobj^{\Smonoidalproduct \TllX{\themod}{\leftlength}{\Glayer}}}$ if $\Gslice=1$, as $\innermorph$ if $\Gslice=2$ and  $\Glayer=\critlayer$, as $\SidentityO{\inputobj^{\Smonoidalproduct \TllX{\themod}{\midlength}{\TlayerX{\Glayer-\leftlength}}}}$ if $\Gslice=2$ and $\Glayer\neq\critlayer$, and as $\SidentityO{\inputobj^{\Smonoidalproduct \TllX{\themod}{\rightlength}{\TlayerX{\Glayer-\leftlength-\midlength}}}}$ if $\Gslice=3$.  Finally, let $\invdummymorphX{\Gpos}\Seqpd \auxmorphX{\TsliceOX{\Gpos}{3}}{\TlayerOX{\Gpos}{3}}$ for any $\Gpos\in\SYnumbers{3\themod}$.
  \par
    By Lem\-ma~\ref{result:layer-length-addition-formula},
\begin{IEEEeqnarray*}{rCl}
  \IEEEeqnarraymulticol{3}{l}{
    \TllX{\themod}{\Glength}{\Glayer}
  }\\
  \hspace{.5em}&=&\TllX{\themod}{\leftlength}{\Glayer}+\TllX{\themod}{\midlength}{\TlayerX{\Glayer-\leftlength}}+\TllX{\themod}{\rightlength}{\TlayerX{\Glayer-\leftlength-\midlength}} .\IEEEyesnumber\IEEEeqnarraynumspace\label{eq:genrels_trifactorization-2}
\end{IEEEeqnarray*}
Here, if $\Glayer=\critlayer$, then the three summands on the right\-/hand side are $\leftborder,\innerlength,\rightborder$. Indeed, $\TllX{\themod}{\leftlength}{\critlayer}=\leftborder$ since  $\leftlength=((\leftborder+1)-1)\themod+(\critlayer-1)$ if $2\leq \critlayer$  and $\leftlength=(\leftborder-1)\themod+\themod$ if $\critlayer=1$.
Moreover, $\TllX{\themod}{\midlength}{\TlayerX{\critlayer-\leftlength}}=\innerlength$ since $\midlength=(\innerlength-1)\themod+1$ and since
$\TlayerX{\critlayer-\leftlength}=1$ by $\TlayerX{\leftlength}=\TlayerX{\critlayer-1}$.
Hence, \eqref{eq:genrels_trifactorization-2} and the assumption that $\leftborder+\innerlength+\rightborder=\TllX{\themod}{\Glength}{\critlayer} $ imply $\TllX{\themod}{\rightlength}{\TlayerX{\critlayer-\leftlength-\midlength}}=\rightborder$.
\par 
Consequently, 
\begin{IEEEeqnarray*}{rCl}
\largetensor  &=&\textstyle\left(\bigotimes_{\Glayer=1}^{\critlayer-1}\SidentityO{\inputobj^{\Smonoidalproduct \TllX{\themod}{\Glength}{\Glayer}}}\right)\Smonoidalproduct (\SidentityO{\inputobj^{\Smonoidalproduct \leftborder}}\Smonoidalproduct\innermorph\Smonoidalproduct\SidentityO{\inputobj^{\Smonoidalproduct \rightborder}} )\\
&&\textstyle\hspace{16em}{}\Smonoidalproduct\left(\bigotimes_{\Glayer=\critlayer+1}^{\themod}\SidentityO{\inputobj^{\Smonoidalproduct \TllX{\themod}{\Glength}{\Glayer}}}\right)
\\
&=&\bigotimes_{\Glayer=1}^{\themod}
\begin{dcases}
  \begin{rcases}
    \SidentityO{\inputobj^{\Smonoidalproduct \TllX{\themod}{\leftlength}{\critlayer}}}\Smonoidalproduct \innermorph\Smonoidalproduct \SidentityO{\inputobj^{\Smonoidalproduct \TllX{\themod}{\rightlength}{\TlayerX{\critlayer-\leftlength-\midlength}}}} &\Scase \Glayer=\critlayer\\
    \begin{aligned}
&    \SidentityO{\inputobj^{\Smonoidalproduct \TllX{\themod}{\leftlength}{\Glayer}}}\Smonoidalproduct\SidentityO{\inputobj^{\Smonoidalproduct \TllX{\themod}{\midlength}{\TlayerX{\Glayer-\leftlength}}}} \\
&\hspace{8em}      {}\Smonoidalproduct \SidentityO{\inputobj^{\Smonoidalproduct \TllX{\themod}{\rightlength}{\TlayerX{\Glayer-\leftlength-\midlength}}}}      
    \end{aligned}    &\left\vert\vphantom{    \begin{aligned}
&    \SidentityO{\inputobj^{\Smonoidalproduct \TllX{\themod}{\leftlength}{\Glayer}}}\Smonoidalproduct\SidentityO{\inputobj^{\Smonoidalproduct \TllX{\themod}{\midlength}{\TlayerX{\Glayer-\leftlength}}}} \\
&\hspace{8em}      {}\Smonoidalproduct \SidentityO{\inputobj^{\Smonoidalproduct \TllX{\themod}{\rightlength}{\TlayerX{\Glayer-\leftlength-\midlength}}}}      
    \end{aligned}}\right. \Glayer\neq \critlayer
  \end{rcases}
\end{dcases}\\
 &=&\textstyle\bigotimes_{\Glayer=1}^{\themod}\left(\bigotimes_{\Gcounter=1}^3\auxmorphX{\Glayer}{\Gcounter}\right)\\
 &=&\textstyle\bigotimes_{\Gpos=1}^{3\themod}\auxmorphX{\TsliceOX{\Gpos}{3}}{\TlayerOX{\Gpos}{3}} \\
 &=&\textstyle\bigotimes_{\Gpos=1}^{3\themod}\invdummymorphX{\Gpos}.\IEEEyesnumber\label{eq:genrels_trifactorization-3}
\end{IEEEeqnarray*}
\par
\emph{Step~2: Reassociating $\smalltensor$.} Similarly, $\smalltensor=\bigotimes_{\Gpos=1}^{3\themod}\dummymorphX{\Gpos}$ for certain morphisms $\dummymorphX{1},\ldots,\dummymorphX{3\themod}$: Since $\TllX{\themod}{\midlength}{1}=\innerlength$ and $\TllX{\themod}{\midlength}{\Glayer}=\innerlength-1$ for any $\Glayer\in \Tcg$  with $2\leq \Glayer$, and since $\sum_{\Glayer=1}^{\themod}\TllX{\themod}{\leftlength}{\Glayer}=\leftlength$ and $\sum_{\Glayer=1}^{\themod}\TllX{\themod}{\rightlength}{\Glayer}=\rightlength$ by Lem\-ma~\ref{result:sum_of_magic_numbers},
\begin{IEEEeqnarray*}{rCl}
\smalltensor&=&   \textstyle \left(\bigotimes_{\Glayer=1}^{\themod}\SidentityO{\inputobj^{\Smonoidalproduct\TllX{\themod}{\leftlength}{\Glayer}}}\right)\Smonoidalproduct\left(\bigotimes_{\Glayer=1}^{\themod}
    \begin{dcases}
      \begin{rcases}
        \innermorph&\Scase \Glayer=1\\
        \SidentityO{\inputobj^{\Smonoidalproduct(\innerlength-1)}}&\Scase 2\leq \Glayer
      \end{rcases}
    \end{dcases}
  \right)\\
 &&\textstyle\hspace{18em}{}\Smonoidalproduct\left(\bigotimes_{\Glayer=1}^{\themod}\SidentityO{\inputobj^{\Smonoidalproduct\TllX{\themod}{\rightlength}{\Glayer}}}\right)\\
  &=&\bigotimes_{\Gcounter=1}^{3}\left(\bigotimes_{\Glayer=1}^{\themod}
    \begin{dcases}
      \begin{rcases}
        \innermorph&\Scase (\Glayer,\Gcounter)=(1,2)\\
        \SidentityO{\inputobj^{\Smonoidalproduct \TllX{\themod}{\GlengthI{\Gcounter}}{\Glayer}}}&\Scase \text{otherwise}
      \end{rcases}
    \end{dcases}
  \right)\\
  &=&\textstyle\bigotimes_{\Gpos=1}^{3\themod}
  \dummymorphX{\Gpos},
  \IEEEyesnumber\label{eq:genrels_trifactorization-4}
\end{IEEEeqnarray*}
where for any $\Gpos\in\SYnumbers{3\themod}$ the morphism $\dummymorphX{\Gpos}$ is given by $\innermorph$ if $\TsliceX{\Gpos}=2$ and $\TlayerX{\Gpos}=1$ and by $\SidentityO{\inputobj^{\Smonoidalproduct \TllX{\themod}{\GlengthI{\TsliceX{\Gpos}}}{\TlayerX{\Gpos}}}}$ otherwise.
\par 
 \emph{Step~3: Relating $\largetensor$ and $\smalltensor$.} The next step consists in proving  that,  if  $\stdtupleX{\Gpos}\Seqpd \inputobj^{\Smonoidalproduct \TllX{\themod}{\GlengthI{\TsliceX{\Gpos}}}{\TlayerX{\Gpos}}}$ for any $\Gpos\in\SYnumbers{3\themod}$, then
  \begin{IEEEeqnarray*}{l}
(\SbraidingM{\stdtupleX{1},\ldots,\stdtupleX{3\themod}}{\TwrpermM{3}{\themod}{\leftlength,\midlength}})\SinverseP
    \Scomposition \largetensor=
\smalltensor\Scomposition   (\SbraidingM{\maintupleX{1},\ldots,\maintupleX{3\themod}}{\TwrpermM{3}{\themod}{\leftlength,\midlength}})\SinverseP.\IEEEyesnumber\label{eq:genrels_trifactorization-5}
    \end{IEEEeqnarray*}
    \par
    For any $\Gpos\in\SYnumbers{3\themod}$, if $\newpos\Seqpd (\TwrpermM{3}{\themod}{\leftlength,\midlength})\SinverseP(\Gpos)$, then $\invdummymorphX{\Gpos}=\dummymorphX{\newpos}$, as explained hereafter.
    The definition  $\TwrpermM{3}{\themod}{\leftlength,\midlength}=\Punshuffle{3}{\themod}\Scomposition (\SidentityO{\themod}\Smonoidalproduct \Pcycle{\themod}{\leftlength}\Smonoidalproduct \Pcycle{\themod}{\leftlength+\midlength})$ implies
    that
    $\TsliceOX{\newpos}{\themod}=\TlayerOX{\Gpos}{3}$ and that  $\TlayerOX{\newpos}{\themod}$ is given by $\TlayerX{\TsliceOX{\Gpos}{3}}$ if $\TlayerOX{\Gpos}{3}=1$, by $\TlayerX{\TsliceOX{\Gpos}{3}-\leftlength}$ if $\TlayerOX{\Gpos}{3}=2$, and by $\TlayerX{\TsliceOX{\Gpos}{3}-\leftlength-\midlength}$ if $\TlayerOX{\Gpos}{3}=3$. One may now distinguish cases based on the value of $\TlayerOX{\Gpos}{3}$. If $\TlayerOX{\Gpos}{3}=1$, then $\TsliceX{\newpos}=1$ and $\TlayerX{\newpos}=\TsliceOX{\Gpos}{3}$ and thus $\dummymorphX{\newpos}=\SidentityO{\inputobj^{\Smonoidalproduct \TllX{\themod}{\leftlength}{\TsliceOX{\Gpos}{3}}}}=\auxmorphX{\TsliceOX{\Gpos}{3}}{1}=\invdummymorphX{\Gpos}$. Likewise, if $\TlayerOX{\Gpos}{3}=3$, then $\TsliceX{\newpos}=3$ and $\TlayerX{\newpos}=\TlayerX{\TsliceOX{\Gpos}{3}-\leftlength-\midlength}$ and thus $\dummymorphX{\newpos}=\SidentityO{\inputobj^{\Smonoidalproduct \TllX{\themod}{\rightlength}{\TlayerX{\TsliceOX{\Gpos}{3}-\leftlength-\midlength}}}}=\auxmorphX{\TsliceOX{\Gpos}{3}}{3}=\invdummymorphX{\Gpos}$. If $\TlayerOX{\Gpos}{3}=2$, then $\TsliceX{\newpos}=2$, and the number $\TlayerX{\newpos}=\TlayerX{\TsliceOX{\Gpos}{3}-\leftlength}$ is $1$ if and only if $\TsliceOX{\Gpos}{3}=\critlayer$ since  $\TlayerX{\leftlength}=\critlayer-1$. Therefore, if $\TsliceOX{\Gpos}{3}=\critlayer$, then  $\dummymorphX{\newpos}=\innermorph=\auxmorphX{\critlayer}{2}=\invdummymorphX{\Gpos}$. And, in the alternative case that $\TsliceOX{\Gpos}{3}\neq \critlayer$, likewise, $\dummymorphX{\newpos}=\SidentityO{\inputobj^{\Smonoidalproduct \TllX{\themod}{\midlength}{\TlayerX{\TsliceOX{\Gpos}{3}-\leftlength}}}}=\auxmorphX{\TsliceOX{\Gpos}{3}}{2}=\invdummymorphX{\Gpos}$. Thus, $\invdummymorphX{\Gpos}=\dummymorphX{\newpos}$ always.
    \par 
Since $\invdummymorphX{\Gpos}=\dummymorphX{(\TwrpermM{3}{\themod}{\leftlength,\midlength})\SinverseP(\Gpos)}$ Re\-mark~\hyperref[result:main-lemma-symmetry-properties-naturality]{\ref*{result:main-lemma-symmetry-properties}~\ref*{result:main-lemma-symmetry-properties-naturality}}  shows that
\begin{IEEEeqnarray*}{rCl}
\textstyle  (\SbraidingM{\stdtupleX{1},\ldots,\stdtupleX{3\themod}}{\TwrpermM{3}{\themod}{\leftlength,\midlength}})
  \Scomposition  \bigotimes_{\Gpos=1}^{3\themod}\dummymorphX{\Gpos}
&=&\textstyle\bigotimes_{\Gpos=1}^{3\themod}\invdummymorphX{\Gpos}\Scomposition   (\SbraidingM{\maintupleX{1},\ldots,\maintupleX{3\themod}}{\TwrpermM{3}{\themod}{\leftlength,\midlength}}),
\end{IEEEeqnarray*}
from which \eqref{eq:genrels_trifactorization-5} follows by Steps~1 and 2.
\par
\emph{Step~4: Synthesis.} With \eqref{eq:genrels_trifactorization-5} at hand,  the main claim can now be proved using the fact that $\isoabbrev\Seqpd \TuncollatorXX{\themod}{\context}{\freefunctorCX{\context}{\inputobj}}$ is an isomorphism  of $\Sintegersnn$\-/graded monoid objects in $\context$ from $\freefunctorCX{\context}{\inputobj}$ to  $\ThlfunctorOC{\themod}{\context}(\freefunctorCX{\context}{\inputobj})$ by Pro\-po\-si\-tion~\ref{result:free_monoids-fixed_points}.
\par
On the one hand, as $\GfreemultXX{\leftlength}{\midlength}=\SidentityO{\inputobj^{\Smonoidalproduct(\leftlength+\midlength)}}$ and $\GfreemultXX{\leftlength+\midlength}{\rightlength}=\SidentityO{\inputobj^{\Smonoidalproduct((\leftlength+\midlength)+\rightlength)}}$ by definition it follows
that
\begin{IEEEeqnarray*}{rCl}
  \GfreemultXZ{3}{\leftlength,\midlength,\rightlength}&=&\GfreemultXX{\leftlength+\midlength}{\rightlength}\Scomposition (\GfreemultXX{\leftlength}{\midlength}\Smonoidalproduct \SidentityO{\inputobj^{\Smonoidalproduct \rightlength}})=\SidentityO{\inputobj^{\Smonoidalproduct \Glength}}
\end{IEEEeqnarray*}
by $\leftlength+\midlength+\rightlength=\Glength$.
Likewise, for any $\Glayer\in\Tcg$ by \eqref{eq:genrels_trifactorization-2}
\begin{IEEEeqnarray*}{rCl}
  \IEEEeqnarraymulticol{3}{l}{ \GfreemultXZ{3}{\TllX{\themod}{\leftlength}{\Glayer},\TllX{\themod}{\midlength}{\TlayerX{\Glayer-\leftlength}},\TllX{\themod}{\rightlength}{\TlayerX{\Glayer-\leftlength-\midlength}}}
  }\\
  \hspace{3em}  &=&\SidentityO{\inputobj^{\Smonoidalproduct (\TllX{\themod}{\leftlength}{\Glayer},\TllX{\themod}{\midlength}{\TlayerX{\Glayer-\leftlength}},\TllX{\themod}{\rightlength}{\TlayerX{\Glayer-\leftlength-\midlength}})}} 
  =\SidentityO{\inputobj^{\Smonoidalproduct \TllX{\themod}{\Glength}{\Glayer}}}  .
\end{IEEEeqnarray*}
Therefore, Re\-mark~\ref{result:formula_for_iterated_multiplications} shows that
\begin{IEEEeqnarray*}{rCl}
  \IEEEeqnarraymulticol{3}{l}{
    \newfreemultXZ{3}{\leftlength,\midlength,\rightlength}
  }\\
  \hspace{0em}&=&\textstyle\left(\bigotimes_{\Glayer=1}^{\themod}\GfreemultXZ{3}{\TllX{\themod}{\leftlength}{\Glayer},\TllX{\themod}{\midlength}{\TlayerX{\Glayer-\leftlength}},\TllX{\themod}{\rightlength}{\TlayerX{\Glayer-\leftlength-\midlength}}}\right)\Scomposition \SbraidingM{\stdtupleX{1},\ldots,\stdtupleX{3\themod}}{\TwrpermM{3}{\themod}{\leftlength,\midlength}}\\
  &=&\SbraidingM{\stdtupleX{1},\ldots,\stdtupleX{3\themod}}{\TwrpermM{3}{\themod}{\leftlength,\midlength}}
\end{IEEEeqnarray*}
since $\stdtupleX{\Gpos}=\inputobj^{\Smonoidalproduct \TllX{\themod}{\GlengthI{\TsliceX{\Gpos}}}{\TlayerX{\Gpos}}}$ for any $\Gpos\in\SYnumbers{3\themod}$ by definition. 
\par
Hence, $\isoabbrev$ being an isomorphism  implies by Re\-mark~\hyperref[result:iterated_multiplication-properties-3]{\ref*{result:iterated_multiplication-properties}~\ref*{result:iterated_multiplication-properties-3}}
\begin{IEEEeqnarray*}{rCl}
  \SbraidingM{\inputobj,\ldots,\inputobj}{\Ppseudounshuffle{\themod}{\Glength}}&=& \isoabbrevX{\Glength}\Scomposition\GfreemultXZ{3}{\leftlength,\midlength,\rightlength}\\
  &=&\newfreemultXZ{3}{\leftlength,\midlength,\rightlength}\Scomposition (\isoabbrevX{\leftlength}\Smonoidalproduct \isoabbrevX{\midlength}\Smonoidalproduct \isoabbrevX{\rightlength})\\
  &=& \textstyle\SbraidingM{\stdtupleX{1},\ldots,\stdtupleX{3\themod}}{\TwrpermM{3}{\themod}{\leftlength,\midlength}}\Scomposition (\bigotimes_{\Gslice=1}^{3}\SbraidingM{\inputobj,\ldots,\inputobj}{\Ppseudounshuffle{\themod}{\GlengthI{\Gslice}}})
\end{IEEEeqnarray*}
Inverting this identity, composing the result with  $\largetensor$ from the right, and using \eqref{eq:genrels_trifactorization-5} gives
\begin{IEEEeqnarray*}{rCl}  \IEEEeqnarraymulticol{3}{l}{\SbraidingM{\inputobj,\ldots,\inputobj}{\Ppseudounshuffle{\themod}{\Glength}\SinverseP}\Scomposition \largetensor
  }\\
  \hspace{4em}  &=&\textstyle(\bigotimes_{\Gslice=1}^{3}\SbraidingM{\inputobj,\ldots,\inputobj}{\Ppseudounshuffle{\themod}{\GlengthI{\Gslice}}}\SinverseP)\Scomposition(\SbraidingM{\stdtupleX{1},\ldots,\stdtupleX{3\themod}}{\TwrpermM{3}{\themod}{\leftlength,\midlength}})\SinverseP\Scomposition \largetensor\\
  &=&\textstyle(\bigotimes_{\Gslice=1}^{3}\SbraidingM{\inputobj,\ldots,\inputobj}{\Ppseudounshuffle{\themod}{\GlengthI{\Gslice}}}\SinverseP)\Scomposition\smalltensor\Scomposition(\SbraidingM{\maintupleX{1},\ldots,\maintupleX{3\themod}}{\TwrpermM{3}{\themod}{\leftlength,\midlength}})\SinverseP.
\end{IEEEeqnarray*}
Since
\begin{IEEEeqnarray*}{rCl}
  \IEEEeqnarraymulticol{3}{l}{ \textstyle(\bigotimes_{\Gslice=1}^{3}\SbraidingM{\inputobj,\ldots,\inputobj}{\Ppseudounshuffle{\themod}{\GlengthI{\Gslice}}}\SinverseP)\Scomposition\smalltensor
  }\\
 \hspace{1em} &=&\left(\SidentityO{\inputobj^{\Smonoidalproduct \leftlength}}\Smonoidalproduct\left(      \SbraidingM{\inputobj,\ldots,\inputobj}{\Ppseudounshuffle{\midlength}{\themod}\SinverseP}
      \Scomposition (\innermorph\Smonoidalproduct \SidentityO{\inputobj^{\Smonoidalproduct(\innerlength-1)(\themod-1)}})
    \right)\Smonoidalproduct\SidentityO{\inputobj^{\Smonoidalproduct \rightlength}}\right)\\
  &&{}\Scomposition \left(\SbraidingM{\inputobj,\ldots,\inputobj}{\Ppseudounshuffle{\leftlength}{\themod}\SinverseP}\Smonoidalproduct (\SidentityO{\innerdom}\Smonoidalproduct\SidentityO{\inputobj^{\Smonoidalproduct(\innerlength-1)(\themod-1)}})\Smonoidalproduct\SbraidingM{\inputobj,\ldots,\inputobj}{\Ppseudounshuffle{\rightlength}{\themod}\SinverseP}\right)
\end{IEEEeqnarray*}
this proves the claim.
\end{proof}  
}

\subsubsection{Graded universality}
\label{division:via_generators_and_relations-induced_presentations-graded_universality}
{
  \newcommand{\Galias}{\mathcal{A}}
  \newcommand{\inputobj}{X}
  \newcommand{\Grels}{\mathsf{R}}
  \newcommand{\Grelrepobj}{R}
  \newcommand{\GrelrepobjX}[1]{\Grelrepobj_{#1}}
  \newcommand{\GrelrepI}[1]{r_{#1}}
  \newcommand{\GrelrepIX}[2]{(r_{#1})_{#2}}
  \newcommand{\Grelrepleft}{\GrelrepI{1}}
  \newcommand{\Grelrepright}{\GrelrepI{2}}
  \newcommand{\anyeq}{\mathsf{E}}
  \newcommand{\anyeqrepobj}{E}
  \newcommand{\anyeqrepobjX}[1]{\anyeqrepobj_{#1}}
  \newcommand{\anyeqrepI}[1]{e_{#1}}
  \newcommand{\anyeqrepIX}[2]{(\anyeqrepI{#1})_{#2}}
  \newcommand{\anyeqrepleft}{\anyeqrepI{1}}
  \newcommand{\anyeqrepleftX}[1]{\anyeqrepIX{1}{#1}}
  \newcommand{\anyeqrepright}{\anyeqrepI{2}}
  \newcommand{\anyeqreprightX}[1]{\anyeqrepIX{2}{#1}}
  \newcommand{\Ifactor}[1]{d_{#1}}
  \newcommand{\Ilen}[1]{z_{#1}}
  \newcommand{\IlenI}[2]{z_{#1,#2}}
  \newcommand{\Ikind}[1]{b_{#1}}
  \newcommand{\IkindI}[2]{b_{#1,#2}}
  \newcommand{\Icounter}{h}
  \newcommand{\critlayer}{\hat{\Glayer}}
  \newcommand{\leftborder}{s_1}
  \newcommand{\innerlength}{s_2}
  \newcommand{\rightborder}{s_3}
  \newcommand{\leftlength}{\GlengthI{1}}
  \newcommand{\midlength}{\GlengthI{2}}
  \newcommand{\rightlength}{\GlengthI{3}}
  \newcommand{\freeobj}{T}
  \newcommand{\freeobjX}[1]{\freeobj_{#1}}
  \newcommand{\GmultXZ}[2]{\Gmult^{(#1)}_{#2}}
  \newcommand{\GmultZ}[1]{\Gmult^{(#1)}}
  \newcommand{\newrels}{\Grels'}
  \newcommand{\newrelrepobj}{\Grelrepobj'}
  \newcommand{\newrelrepobjX}[1]{\newrelrepobj_{#1}}
  \newcommand{\newrelrepI}[1]{r_{#1}'}
  \newcommand{\newrelrepIX}[2]{(\newrelrepI{#1})_{#2}}
  \newcommand{\newrelrepleft}{\newrelrepI{1}}
  \newcommand{\newrelrepleftX}[1]{\newrelrepIX{1}{#1}}
  \newcommand{\newrelrepright}{\newrelrepI{2}}
  \newcommand{\newrelreprightX}[1]{\newrelrepIX{2}{#1}}
  \newcommand{\Clayer}[1]{\GlayerI{#1}}
  \newcommand{\Ccounter}[1]{\Icounter_{#1}}
  \newcommand{\Gregepi}{p}
  \newcommand{\GregepiX}[1]{\Gregepi_{#1}}
  \newcommand{\anyeqmon}{\mathsf{E}_{\mathrm{m}}}  
  \newcommand{\newpresalias}{\mathcal{p}'}
  \newcommand{\newpres}{p'}
  \newcommand{\newpresX}[1]{\newpres_{#1}}
  \newcommand{\newrelrepmono}{h}
  \newcommand{\newrelrepepi}{g}
  \newcommand{\anycoeq}{\mathcal{e}}
  \newcommand{\anycoeqimg}{\mathcal{B}}
  \newcommand{\firstsymbol}{\scalebox{.666}{$\mathnormal{\sqcup}$}}
  \newcommand{\firstcoprod}{R_{\firstsymbol}}
  \newcommand{\firstcoprodX}[1]{(\firstcoprod)_{#1}}  
  \newcommand{\firstcoprojI}[1]{\varphi_{#1}}
  \newcommand{\firstcoprojIX}[2]{(\firstcoprojI{#1})_{#2}}
  \newcommand{\firstindex}{x}
  \newcommand{\firstmorphI}[1]{r_{\firstsymbol,#1}}  
  \newcommand{\firstmorphIX}[2]{(\firstmorphI{#1})_{#2}}
  \newcommand{\coun}{i}
  \newcommand{\counX}[1]{i_{#1}}
  \newcommand{\Gregepialias}{\mathcal{p}}
\newcommand{\HindexsetX}[1]{\Gamma_{#1}}
\newcommand{\Hindex}{\gamma}
\newcommand{\HindexX}[1]{\gamma_{#1}}
\newcommand{\HcoprX}[2]{\theta_{#1,#2}}
\newcommand{\HrelrepIX}[3]{\omega_{#1,#2,#3}}
\newcommand{\HrelrepobjX}[2]{\Omega_{#1,#2}}
\newcommand{\HmedX}[2]{a_{#1,#2}}
\newcommand{\Iinclusionwitness}{x}
\newcommand{\IinclusionwitnessX}[1]{\Iinclusionwitness_{#1}}
\newcommand{\Ireflexivitywitness}{y}
\newcommand{\IreflexivitywitnessX}[1]{\Ireflexivitywitness_{#1}}
\newcommand{\Itransitvitywitness}[1]{v_{#1}}
\newcommand{\ItransitvitywitnessX}[2]{(\Itransitvitywitness{#1})_{#2}}
\newcommand{\Iinvariancewitness}{u}
\newcommand{\IinvariancewitnessX}[1]{\Iinvariancewitness_{#1}}
\newcommand{\IiteratedpullbackI}[2]{f_{#1,#2}}
\newcommand{\IiteratedpullbackIX}[3]{(\IiteratedpullbackI{#1}{#2})_{#3}}
\newcommand{\Iiteratedpullbackobj}[1]{F_{#1}}
\newcommand{\IiteratedpullbackobjX}[2]{(\Iiteratedpullbackobj{#1})_{#2}}
\newcommand{\Iarity}{k}
\newcommand{\relcounter}{j}
\newcommand{\Ipbc}{i}
\newcommand{\freemult}{m}
\newcommand{\freemultZ}[1]{\freemult^{(#1)}}
\newcommand{\freemultXZ}[2]{\freemult^{(#1)}_{#2}}
\newcommand{\freealias}{\mathcal{T}}
\newcommand{\onemediatorX}[1]{d_{#1}}
\newcommand{\newregepi}{\mathcal{p}'}
\newcommand{\anyeqquo}{q}
\newcommand{\anyeqquomon}{\mathcal{q}}
\newcommand{\adjfirstmorphI}[1]{\hat{\mathcal{r}}_{\firstsymbol, #1}}
\newcommand{\adjnewfirstmorphI}[1]{\hat{\mathcal{r}}'_{\firstsymbol, #1}}
In this section, let $\Galias$ be any $\Sintegersnn$\-/graded monoid object in $\context$, let $\inputobj$ be any object of $\context$, and let $(\inclusionfunctorC{\context}{1}(\inputobj),\Grels)$ be any presentation of $\Galias$. For brevity, let $\freeobj\Seqpd\forgetterCX{\SfunctorcatX{\Sintegersnn}{\context}}{ \freefunctorCX{\context}{\inputobj}}$ and let $\freemult$ be the  multiplication of $\freefunctorCX{\context}{\inputobj}$.
  \par
Furthermore, let $\Gregepialias$ be the quotient morphism $\Sfromto{\freefunctorCX{\context}{\inputobj}}{\Galias}$ of the presentation $(\inclusionfunctorC{\context}{1}(\inputobj),\Grels)$, let $(\Grelrepleft,\Grelrepright)$ be any representative of $\Grels$, and let $\Grelrepobj$ be its common domain. Moreover, let
   $\newrelrepobj$ and $(\newrelrepleft,\newrelrepright)$ be such that for any $\Glength\in\Sintegersnn$ the object $\newrelrepobjX{\Glength}$ is $\GrelrepobjX{\TsliceX{\Glength}}\Smonoidalproduct \inputobj^{\Smonoidalproduct(\TsliceX{\Glength}-1)(\themod-1)}$ if $\TlayerX{\Glength}=1$ and is an initial object of $\context$ otherwise, and such that for any $\Gcounter\in\SYnumbers{2}$ the morphism $\newrelrepIX{\Gcounter}{\Glength}$ is $\SbraidingM{\inputobj,\ldots,\inputobj}{\Ppseudounshuffle{\Glength}{\themod}\SinverseP}\Scomposition(\GrelrepIX{\Gcounter}{\TsliceX{\Glength}}\Smonoidalproduct \SidentityO{\inputobj^{\Smonoidalproduct (\TsliceX{\Glength}-1)(\themod-1)}})$ if $\TlayerX{\Glength}=1$ and is the unique morphism $\Sfromto{\newrelrepobjX{\Glength}}{\inputobj^{\Smonoidalproduct \Glength}}$ otherwise. Then, by definition, the span class of $(\newrelrepleft,\newrelrepright)$ induces the $\themod$\-/stretching $\newrels$ of $\Grels$ with respect to $\inputobj$.
  \par
  Since $\SfunctorcatX{\Sintegersnn}{\context}$ has countable coproducts by Re\-mark~\ref{result:assumptions_carry_over_to_graded_objects} there exists a coproduct $\firstcoprod$ of $(\Grelrepobj,\freeobj)$ in  $\SfunctorcatX{\Sintegersnn}{\context}$ with coprojections $\Sxfromto{\firstcoprojI{1}}{\Grelrepobj}{\firstcoprod}$ and $\Sxfromto{\firstcoprojI{2}}{\freeobj}{\firstcoprod}$. For any $\Gcounter\in\SYnumbers{2}$ let $\firstmorphI{\Gcounter}$ be the unique morphism $\Sfromto{\firstcoprod}{\freeobj}$ of  $\SfunctorcatX{\Sintegersnn}{\context}$ with $\firstmorphI{\Gcounter}\Scomposition\firstcoprojI{1}=\GrelrepI{\Gcounter}$ and $\firstmorphI{\Gcounter}\Scomposition\firstcoprojI{2}=\SidentityO{\freeobj}$. 
  \par
  Finally, let $\newregepi\Seqpd \ThlfunctorOC{\themod}{\context}(\Gregepialias)\Scomposition \TuncollatorXX{\themod}{\context}{\freefunctorCX{\context}{\inputobj}}$, and for any $\Gcounter\in\SYnumbers{2}$ let
  \begin{IEEEeqnarray*}{rCl}
   \adjfirstmorphI{\Gcounter}\Seqpd \freemonoidcounitCX{\SfunctorcatX{\Sintegersnn}{\context}}{\freefunctorCX{\context}{\inputobj}}\Scomposition\freemonoidfunctorCX{\SfunctorcatX{\Sintegersnn}{\context}}{\firstmorphI{\Gcounter}} 
  \end{IEEEeqnarray*}
  as well as
  \begin{IEEEeqnarray*}{rCl}
   \adjnewfirstmorphI{\Gcounter}\Seqpd \TuncollatorXX{\themod}{\context}{\freefunctorCX{\context}{\inputobj}}\SinverseP\Scomposition\ThlfunctorOC{\themod}{\context}(\freemonoidcounitCX{\SfunctorcatX{\Sintegersnn}{\context}}{\freefunctorCX{\context}{\inputobj}}\Scomposition\freemonoidfunctorCX{\SfunctorcatX{\Sintegersnn}{\context}}{\firstmorphI{\Gcounter}}).
  \end{IEEEeqnarray*}
  \begin{lemma}
    \label{result:genrels_coequalizer_lemma}
  The pair $(\adjnewfirstmorphI{1},\adjnewfirstmorphI{2})$ of parallel morphisms of  $\SmonfunctorcatX{\Sintegersnn}{\context}$
  from $\ThlfunctorOC{\themod}{\context}(\freemonoidfunctorCX{\SfunctorcatX{\Sintegersnn}{\context}}{\firstcoprod})$ to $\freefunctorCX{\context}{\inputobj}$ 
   is reflexive, and $\newregepi$
  is a coequalizer of this pair.
\end{lemma}
\begin{proof}
  The pair $(\adjfirstmorphI{1},\adjfirstmorphI{2})$ 
  of parallel morphisms $\Sfromto{\freemonoidfunctorCX{\SfunctorcatX{\Sintegersnn}{\context}}{\firstcoprod}}{\freefunctorCX{\context}{\inputobj}}$  in $\SmonfunctorcatX{\Sintegersnn}{\context}$ is reflexive and   $\Gregepialias$  is a coequalizer of this pair by Re\-mark~\ref{result:genrels_computing_monoid_coequalizers_by_reflexive_closure}. Any functor, if applied componentwise, preserves the property of being a reflexive pair. And,  $\ThlfunctorOC{\themod}{\context}$ preserves coequalizers of reflexive pairs by Pro\-po\-si\-tion~\ref{result:preservation_of_reflexive_coequalizers}. Thus, the pair $(\ThlfunctorOC{\themod}{\context}(\freemonoidcounitCX{\SfunctorcatX{\Sintegersnn}{\context}}{\freefunctorCX{\context}{\inputobj}}\Scomposition\freemonoidfunctorCX{\SfunctorcatX{\Sintegersnn}{\context}}{\firstmorphI{\Gcounter}}))_{\Gcounter\in\SYnumbers{2}}$ is reflexive and  $\ThlfunctorOC{\themod}{\context}(\Gregepialias)$ is a coqualizer of this pair. This proves the claim since  $\TuncollatorXX{\themod}{\context}{\freefunctorCX{\context}{\inputobj}}$ is invertible.
\end{proof}

For any $\Glength\in\Sintegersnn$ let $\HindexsetX{\Glength}$ be the set of all tuples $\Hindex$ of the form 
\begin{IEEEeqnarray*}{rCl}  (\Ifactor{1},\ldots,\Ifactor{\themod},\Ilen{1},\ldots,\Ilen{\themod},\Ikind{1},\ldots,\Ikind{\themod}) 
\end{IEEEeqnarray*}
 where $\Ifactor{\Glayer}\in\Sintegersnn$ and $\Ilen{\Glayer}\in\Sintegersnn^{\Ssetmonoidalproduct\Ifactor{\Glayer}}$ and $\Ikind{\Glayer}\in\SYnumbers{2}^{\Ssetmonoidalproduct\Ifactor{\Glayer}}$ and $\sum_{\Icounter=1}^{\Ifactor{\Glayer}}\IlenI{\Glayer}{\Icounter}=\TllX{\themod}{\Glength}{\Glayer}$ for each $\Glayer\in \Tcg$. And, for each such $\Hindex$ let
\begin{IEEEeqnarray*}{rCl}
  \HcoprX{\Glength}{\Hindex}&\Seqpd& \textstyle
\bigotimes_{\Glayer=1}^{\themod}\left((\freemonoidcoprojXI{\firstcoprod}{\Ifactor{\Glayer}})_{\TllX{\themod}{\Glength}{\Glayer}}\Scomposition \daycoproj{\firstcoprod,\ldots,\firstcoprod}{\IlenI{\Glayer}{1},\ldots,\IlenI{\Glayer}{\Ifactor{\Glayer}}}\Scomposition\bigotimes_{\Icounter=1}^{\Ifactor{\Glayer}}\firstcoprojIX{\IkindI{\Glayer}{\Icounter}}{\IlenI{\Glayer}{\Icounter}}\right)
\end{IEEEeqnarray*}
and let
\begin{IEEEeqnarray*}{rCl}
\HrelrepobjX{\Glength}{\Hindex}& \Seqpd &     \bigotimes_{\Glayer=1}^{\themod}\left(\bigotimes_{\Icounter=1}^{\Ifactor{\Glayer}}
    \begin{dcases}
      \begin{rcases}
        \GrelrepobjX{\IlenI{\Glayer}{\Icounter}}&\Scase \IkindI{\Glayer}{\Icounter}=1 \\
        \inputobj^{\Smonoidalproduct\IlenI{\Glayer}{\Icounter} }&\Scase \IkindI{\Glayer}{\Icounter}=2
      \end{rcases}
    \end{dcases}\right)
\end{IEEEeqnarray*}
as well as for any $\Gcounter\in\SYnumbers{2}$
\begin{IEEEeqnarray*}{rCl}
\HrelrepIX{\Gcounter}{\Glength}{\Hindex}&\Seqpd & \SbraidingM{\inputobj,\ldots,\inputobj}{\Ppseudounshuffle{\Glength}{\themod}\SinverseP}\Scomposition \bigotimes_{\Glayer=1}^{\themod}\left(\bigotimes_{\Icounter=1}^{\Ifactor{\Glayer}}
    \begin{dcases}
      \begin{rcases}
       \GrelrepIX{\Gcounter}{\IlenI{\Glayer}{\Icounter}} &\Scase \IkindI{\Glayer}{\Icounter}=1\\
        \SidentityO{\inputobj^{\Smonoidalproduct\IlenI{\Glayer}{\Icounter}}}&\Scase\IkindI{\Glayer}{\Icounter}=2
      \end{rcases}
    \end{dcases}
  \right).
\end{IEEEeqnarray*}

\begin{lemma}
  \label{result:genrels_coproduct_computation}
  For any $\Glength\in\Sintegersnn$ the object $\Tcomponentfunctor{\context}{\Glength}(\forgetterCX{\SfunctorcatX{\Sintegersnn}{\context}}{\ThlfunctorOC{\themod}{\context}(\freemonoidfunctorCX{\SfunctorcatX{\Sintegersnn}{\context}}{\firstcoprod})})$ of $\context$ is a coproduct in $\context$ of the family $(\HrelrepobjX{\Glength}{\Hindex})_{\Hindex\in\HindexsetX{\Glength}}$ of objects with coprojections $(\HcoprX{\Glength}{\Hindex})_{\Hindex\in\HindexsetX{\Glength}}$. 
\end{lemma}
\begin{proof}
  \newcommand{\Kfactor}{d}
  \newcommand{\Klen}{z}
  \newcommand{\Kkind}{b}
  \newcommand{\Kfirstset}[2]{Z_{\Glength,#1,#2}}
\newcommand{\Kinterset}[1]{\Gamma_{\Glength,#1}}
  \newcommand{\Kobj}[1]{F_{#1}}
  \newcommand{\KobjX}[2]{(\Kobj{#1})_{#2}}
In the following, let $\Kobj{1}\Seqpd \Grelrepobj$ and $\Kobj{2}\Seqpd \freeobj$.
  For any $\Glayer\in \Tcg$, any $\Ifactor{\Glayer}\in\Sintegersnn$,
  any $\Ilen{\Glayer}\in\Sintegersnn^{\Ssetmonoidalproduct\Ifactor{\Glayer}}$ with $\sum_{\Icounter=1}^{\Ifactor{\Glayer}}\IlenI{\Glayer}{\Icounter}=\TllX{\themod}{\Glength}{\Glayer}$,  and any  $\Icounter\in\SYnumbers{\Ifactor{\Glayer}}$ the facts that $\firstcoprod$ is a coproduct of $(\Kobj{1},\Kobj{2})$ in $\SfunctorcatX{\Sintegersnn}{\context}$ with coprojections $(\firstcoprojI{1},\firstcoprojI{2})$ and that  $\Tcomponentfunctor{\context}{\IlenI{\Glayer}{\Icounter}}$ preserves coproducts imply that $\firstcoprodX{\IlenI{\Glayer}{\Icounter}}$ is a coproduct of $(\KobjX{\IkindI{\Glayer}{\Icounter}}{\IlenI{\Glayer}{\Icounter}})_{\IkindI{\Glayer}{\Icounter}\in\SYnumbers{2}}$ in $\context$ with coprojections $(\firstcoprojIX{\IkindI{\Glayer}{\Icounter}}{\IlenI{\Glayer}{\Icounter}})_{\IkindI{\Glayer}{\Icounter}\in\SYnumbers{2}}$.
  \par
Hence and 
  since $\Smonoidalproduct$ distributes  over finite coproducts, for any $\Glayer\in \Tcg$,  any $\Ifactor{\Glayer}\in\Sintegersnn$, and
  any $\Ilen{\Glayer}\in\Sintegersnn^{\Ssetmonoidalproduct\Ifactor{\Glayer}}$ with $\sum_{\Icounter=1}^{\Ifactor{\Glayer}}\IlenI{\Glayer}{\Icounter}=\TllX{\themod}{\Glength}{\Glayer}$ the object $\bigotimes_{\Icounter=1}^{\Ifactor{\Glayer}}\firstcoprodX{\IlenI{\Glayer}{\Icounter}}$ is a coproduct of $(\bigotimes_{\Icounter=1}^{\Ifactor{\Glayer}}\KobjX{\IkindI{\Glayer}{\Icounter}}{\IlenI{\Glayer}{\Icounter}})_{\Ikind{\Glayer}\in\SYnumbers{2}^{\Ssetmonoidalproduct\Ifactor\Glayer}}$ in $\context$ with coprojections $(\bigotimes_{\Icounter=1}^{\Ifactor{\Glayer}}\firstcoprojIX{\IkindI{\Glayer}{\Icounter}}{\IlenI{\Glayer}{\Icounter}})_{\Ikind{\Glayer}\in\SYnumbers{2}^{\Ssetmonoidalproduct\Ifactor{\Glayer}}}$.
  \par
Coproducts are associative. In any rooted tree of objects where each parent is the coproduct of its children, the root is a coproduct of the leaves. If the coprojections label the edges, the flattened coprojections are obtained by composing along the paths. By definition, for any $\Glayer\in \Tcg$ and any $\Ifactor{\Glayer}\in \Sintegersnn$ the object $((\firstcoprod)^{\dayconvX\Ifactor{\Glayer}})_{\TllX{\themod}{\Glength}{\Glayer}}$ is a coproduct of  $(\bigotimes_{\Icounter=1}^{\Ifactor{\Glayer}}\firstcoprodX{\IlenI{\Glayer}{\Icounter}})_{\Ilen{\Glayer}\in\Kfirstset{\Glayer}{\Ifactor{\Glayer}}}$ in $\context$ with $(\daycoproj{\firstcoprod,\ldots,\firstcoprod}{\IlenI{\Glayer}{1},\ldots,\IlenI{\Glayer}{\Ifactor{\Glayer}}})_{\Ilen{\Glayer}\in\Kfirstset{\Glayer}{\Ifactor{\Glayer}}}$ as    coprojections, where $\Kfirstset{\Glayer}{\Ifactor{\Glayer}}$ is the set of all $\Ilen{\Glayer}\in\Sintegersnn^{\Ssetmonoidalproduct\Ifactor{\Glayer}}$ with $\sum_{\Icounter=1}^{\Ifactor{\Glayer}}\IlenI{\Glayer}{\Icounter}=\TllX{\themod}{\Glength}{\Glayer}$. In consequence,
$((\firstcoprod)^{\dayconvX\Ifactor{\Glayer}})_{\TllX{\themod}{\Glength}{\Glayer}}$ is in fact a coproduct of $(\bigotimes_{\Icounter=1}^{\Ifactor{\Glayer}}\KobjX{\IkindI{\Glayer}{\Icounter}}{\IlenI{\Glayer}{\Icounter}})_{(\Ilen{\Glayer},\Ikind{\Glayer})\in\Kfirstset{\Glayer}{\Ifactor{\Glayer}}\Ssetmonoidalproduct\SYnumbers{2}^{\Ssetmonoidalproduct\Ifactor\Glayer}}$ in $\context$ with  
$(\daycoproj{\firstcoprod,\ldots,\firstcoprod}{\IlenI{\Glayer}{1},\ldots,\IlenI{\Glayer}{\Ifactor{\Glayer}}}\Scomposition \bigotimes_{\Icounter=1}^{\Ifactor{\Glayer}}\firstcoprojIX{\IkindI{\Glayer}{\Icounter}}{\IlenI{\Glayer}{\Icounter}})_{(\Ilen{\Glayer},\Ikind{\Glayer})\in\Kfirstset{\Glayer}{\Ifactor{\Glayer}}\Ssetmonoidalproduct\SYnumbers{2}^{\Ssetmonoidalproduct\Ifactor{\Glayer}}}$ as coprojections.
\par
By definition $\forgetterCX{\SfunctorcatX{\Sintegersnn}{\context}}{\freemonoidfunctorCX{\SfunctorcatX{\Sintegersnn}{\context}}{\firstcoprod}}$ is the coproduct of $((\firstcoprod)^{\dayconvX\Kfactor})_{\Kfactor\in\Sintegersnn}$ in $\SfunctorcatX{\Sintegersnn}{\context}$ with coprojections $(\freemonoidcoprojXI{\firstcoprod}{\Kfactor})_{\Kfactor\in\Sintegersnn}$. For any $\Glayer\in \Tcg$ the functor $\Tcomponentfunctor{\context}{\TllX{\themod}{\Glength}{\Glayer}}$ preserves colimits. Hence, $\Tcomponentfunctor{\context}{\TllX{\themod}{\Glength}{\Glayer}}(\forgetterCX{\SfunctorcatX{\Sintegersnn}{\context}}{\freemonoidfunctorCX{\SfunctorcatX{\Sintegersnn}{\context}}{\firstcoprod}})$ is a coproduct of $(((\firstcoprod)^{\dayconvX\Ifactor{\Glayer}})_{\TllX{\themod}{\Glength}{\Glayer}})_{\Ifactor{\Glayer}\in\Sintegersnn}$  in $\context$ with  $((\freemonoidcoprojXI{\firstcoprod}{\Ifactor{\Glayer}})_{\TllX{\themod}{\Glength}{\Glayer}})_{\Ifactor{\Glayer}\in\Sintegersnn}$ as coprojections.
\par
Applying the associativity of coproducts a second time therefore shows that for any $\Glayer\in \Tcg$ the object $\Tcomponentfunctor{\context}{\TllX{\themod}{\Glength}{\Glayer}}(\forgetterCX{\SfunctorcatX{\Sintegersnn}{\context}}{\freemonoidfunctorCX{\SfunctorcatX{\Sintegersnn}{\context}}{\firstcoprod}})$ is a coproduct of 
$(\bigotimes_{\Icounter=1}^{\Ifactor{\Glayer}}\KobjX{\IkindI{\Glayer}{\Icounter}}{\IlenI{\Glayer}{\Icounter}})_{(\Ifactor{\Glayer},\Ilen{\Glayer},\Ikind{\Glayer})\in\Kinterset{\Glayer}}$ in $\context$ with  coprojections
$((\freemonoidcoprojXI{\firstcoprod}{\Ifactor{\Glayer}})_{\TllX{\themod}{\Glength}{\Glayer}}\Scomposition\daycoproj{\firstcoprod,\ldots,\firstcoprod}{\IlenI{\Glayer}{1},\ldots,\IlenI{\Glayer}{\Ifactor{\Glayer}}}\Scomposition \bigotimes_{\Icounter=1}^{\Ifactor{\Glayer}}\firstcoprojIX{\IkindI{\Glayer}{\Icounter}}{\IlenI{\Glayer}{\Icounter}})_{(\Ifactor{\Glayer},\Ilen{\Glayer},\Ikind{\Glayer})\in\Kinterset{\Glayer}}$, where $\Kinterset{\Glayer}$ is the set of all triples $(\Ifactor{\Glayer},\Ilen{\Glayer},\Ikind{\Glayer})$ with $\Ifactor{\Glayer}\in \Sintegersnn$ and $\Ilen{\Glayer}\in\Sintegersnn^{\Ssetmonoidalproduct\Ifactor{\Glayer}}$ and $\Ikind{\Glayer}\in \SYnumbers{2}^{\Ssetmonoidalproduct\Ifactor{\Glayer}}$ and $\sum_{\Icounter=1}^{\Ifactor{\Glayer}}\IlenI{\Glayer}{\Icounter}=\TllX{\themod}{\Glength}{\Glayer}$.
\par
The assumption that  $\Smonoidalproduct$ distributes over countable coproducts  makes $\bigotimes_{\Glayer=1}^{\themod}\Tcomponentfunctor{\context}{\TllX{\themod}{\Glength}{\Glayer}}(\forgetterCX{\SfunctorcatX{\Sintegersnn}{\context}}{\freemonoidfunctorCX{\SfunctorcatX{\Sintegersnn}{\context}}{\firstcoprod}})=\Tcomponentfunctor{\context}{\Glength}(\forgetterCX{\SfunctorcatX{\Sintegersnn}{\context}}{\ThlfunctorOC{\context}{\themod}(\freemonoidfunctorCX{\SfunctorcatX{\Sintegersnn}{\context}}{\firstcoprod})})$ a coproduct of  $(\bigotimes_{\Glayer=1}^{\themod}(\bigotimes_{\Icounter=1}^{\Ifactor{\Glayer}}\KobjX{\IkindI{\Glayer}{\Icounter}}{\IlenI{\Glayer}{\Icounter}}))_{(\Ifactor{1},\ldots,\Ifactor{\themod},\Ilen{1},\ldots,\Ilen{\themod},\Ikind{1},\ldots,\Ikind{\themod})\in \HindexsetX{\Glength}}$, which is to say of $(\HrelrepobjX{\Glength}{\Hindex})_{\Hindex\in\HindexsetX{\Glength}}$, in $\context$ with coprojections $(\bigotimes_{\Glayer=1}^{\themod}((\freemonoidcoprojXI{\firstcoprod}{\Ifactor{\Glayer}})_{\TllX{\themod}{\Glength}{\Glayer}}\Scomposition\break\daycoproj{\firstcoprod,\ldots,\firstcoprod}{\IlenI{\Glayer}{1},\ldots,\IlenI{\Glayer}{\Ifactor{\Glayer}}}\Scomposition \bigotimes_{\Icounter=1}^{\Ifactor{\Glayer}}\firstcoprojIX{\IkindI{\Glayer}{\Icounter}}{\IlenI{\Glayer}{\Icounter}}))_{(\Ifactor{1},\ldots,\Ifactor{\themod},\Ilen{1},\ldots,\Ilen{\themod},\Ikind{1},\ldots,\Ikind{\themod})\in\HindexsetX{\Glength}}=(\HcoprX{\Glength}{\Hindex})_{\Hindex\in \HindexsetX{\Glength}}$ since $\HindexsetX{\Glength}$ is a product of $(\Kinterset{\Glayer})_{\Glayer\in\SYnumbers{\themod}}$. 
\end{proof}

\begin{lemma}
    \label{result:genrels_cocomponents_computation}
For any $\Glength\in\Sintegersnn$, any $\Gcounter\in\SYnumbers{2}$ and any $\Hindex\in\HindexsetX{\Glength}$
  \begin{IEEEeqnarray*}{rCl}
      \Tcomponentfunctor{\context}{\Glength}(\forgetterCX{\SfunctorcatX{\Sintegersnn}{\context}}{\adjnewfirstmorphI{\Gcounter}
      })\Scomposition\HcoprX{\Glength}{\Hindex}
      &=&
      \HrelrepIX{\Gcounter}{\Glength}{\Hindex}.
  \end{IEEEeqnarray*}  
\end{lemma}
\begin{proof}
  \newcommand{\Kcounit}{i}
  \newcommand{\KcounitX}[1]{\Kcounit_{#1}}
  \newcommand{\Kmorphism}[1]{f_{#1}}
  \newcommand{\KmorphismX}[2]{(\Kmorphism{#1})_{#2}}
In this proof, let $\Kcounit\Seqpd \forgetterCX{\SfunctorcatX{\Sintegersnn}{\context}}{\freemonoidcounitCX{\SfunctorcatX{\Sintegersnn}{\context}}{\freefunctorCX{\context}{\inputobj}}}$, and for any $\Gcounter\in\SYnumbers{2}$ let $\Kmorphism{\Gcounter}\Seqpd \forgetterCX{\SfunctorcatX{\Sintegersnn}{\context}}{\freemonoidfunctorCX{\SfunctorcatX{\Sintegersnn}{\context}}{\firstmorphI{\Gcounter}}}$. Then, for any $\Hindex=(\Ifactor{1},\ldots,\Ifactor{\themod},\Ilen{1},\ldots,\Ilen{\themod},\break\Ikind{1},\ldots,\Ikind{\themod})\in\HindexsetX{\Glength}$  the morphism
  \begin{IEEEeqnarray*}{rCl}
\Tcomponentfunctor{\context}{\Glength}(\forgetterCX{\SfunctorcatX{\Sintegersnn}{\context}}{\TuncollatorXX{\themod}{\context}{\freefunctorCX{\context}{\inputobj}}\SinverseP\Scomposition\ThlfunctorOC{\themod}{\context}(\freemonoidcounitCX{\SfunctorcatX{\Sintegersnn}{\context}}{\freefunctorCX{\context}{\inputobj}}\Scomposition \freemonoidfunctorCX{\SfunctorcatX{\Sintegersnn}{\context}}{\firstmorphI{\Gcounter}})})\Scomposition\HcoprX{\Glength}{\Hindex}
  \end{IEEEeqnarray*}
is equal to 
  \begin{IEEEeqnarray*}{l}
    \textstyle \SbraidingM{\inputobj,\ldots,\inputobj}{\Ppseudounshuffle{\Glength}{\themod}\SinverseP}\Scomposition \bigotimes_{\Glayer=1}^{\themod}\big(\KcounitX{\TllX{\themod}{\Glength}{\Glayer}}\Scomposition \KmorphismX{\Gcounter}{\TllX{\themod}{\Glength}{\Glayer}}\\
\hspace{4em}      \textstyle\Scomposition (\freemonoidcoprojXI{\firstcoprod}{\Ifactor{\Glayer}})_{\TllX{\themod}{\Glength}{\Glayer}}\Scomposition\daycoproj{\firstcoprod,\ldots,\firstcoprod}{\IlenI{\Glayer}{1},\ldots,\IlenI{\Glayer}{\Ifactor{\Glayer}}}\Scomposition \bigotimes_{\Icounter=1}^{\Ifactor{\Glayer}}\firstcoprojIX{\IkindI{\Glayer}{\Icounter}}{\IlenI{\Glayer}{\Icounter}}\big).
\end{IEEEeqnarray*}
For any $\Glayer\in \Tcg$ the definitions of $\freemonoidfunctorC{\SfunctorcatX{\Sintegersnn}{\context}}$ and $\freemonoidcounitCX{\SfunctorcatX{\Sintegersnn}{\context}}{\freefunctorCX{\context}{\inputobj}}$ imply  $\Kmorphism{\Gcounter}\Scomposition \freemonoidcoprojXI{\firstcoprod}{\Ifactor{\Glayer}}=\freemonoidcoprojXI{\freeobj}{\Ifactor{\Glayer}}\Scomposition (\firstmorphI{\Gcounter})^{\dayconvX \Ifactor{\Glayer}}$ and $\Kcounit\Scomposition \freemonoidcoprojXI{\freeobj}{\Ifactor{\Glayer}}=\freemultZ{\Ifactor{\Glayer}}$, and thus $\Kcounit\Scomposition \Kmorphism{\Gcounter}\Scomposition \freemonoidcoprojXI{\firstcoprod}{\Ifactor{\Glayer}}=\freemultZ{\Ifactor{\Glayer}}\Scomposition (\firstmorphI{\Gcounter})^{\dayconvX \Ifactor{\Glayer}}$. Hence, the above can also be written as
  \begin{IEEEeqnarray*}{l}
    \textstyle \SbraidingM{\inputobj,\ldots,\inputobj}{\Ppseudounshuffle{\Glength}{\themod}\SinverseP}\Scomposition \bigotimes_{\Glayer=1}^{\themod}\big((\freemultZ{\Ifactor{\Glayer}})_{\TllX{\themod}{\Glength}{\Glayer}}\Scomposition((\firstmorphI{\Gcounter})^{\dayconvX \Ifactor{\Glayer}})_{\TllX{\themod}{\Glength}{\Glayer}}\\
\hspace{12em}      \textstyle{}\Scomposition \daycoproj{\firstcoprod,\ldots,\firstcoprod}{\IlenI{\Glayer}{1},\ldots,\IlenI{\Glayer}{\Ifactor{\Glayer}}}\Scomposition \bigotimes_{\Icounter=1}^{\Ifactor{\Glayer}}\firstcoprojIX{\IkindI{\Glayer}{\Icounter}}{\IlenI{\Glayer}{\Icounter}}\big).
\end{IEEEeqnarray*}
For any $\Glayer\in \Tcg$ it follows immediately from the definition of Day convolution that $((\firstmorphI{\Gcounter})^{\dayconvX \Ifactor{\Glayer}})_{\TllX{\themod}{\Glength}{\Glayer}}\Scomposition \daycoproj{\firstcoprod,\ldots,\firstcoprod}{\IlenI{\Glayer}{1},\ldots,\IlenI{\Glayer}{\Ifactor{\Glayer}}}=\daycoproj{\freeobj,\ldots,\freeobj}{\IlenI{\Glayer}{1},\ldots,\IlenI{\Glayer}{\Ifactor{\Glayer}}}\Scomposition \bigotimes_{\Icounter=1}^{\Ifactor{\Glayer}}\firstmorphIX{\Gcounter}{\IlenI{\Glayer}{\Icounter}}$ and $(\freemultZ{\Ifactor{\Glayer}})_{\TllX{\themod}{\Glength}{\Glayer}}\Scomposition\daycoproj{\freeobj,\ldots,\freeobj}{\IlenI{\Glayer}{1},\ldots,\IlenI{\Glayer}{\Ifactor{\Glayer}}}=\freemultXZ{\Ifactor{\Glayer}}{\IlenI{\Glayer}{1},\ldots,\IlenI{\Glayer}{\Ifactor{\Glayer}}}=\SidentityO{\inputobj^{\Smonoidalproduct \TllX{\themod}{\Glength}{\Glayer}}}$ by the definition of $\freefunctorCX{\context}{\inputobj}=\freemonoidfunctorCX{\SfunctorcatX{\Sintegersnn}{\context}}{\inclusionfunctorC{\context}{1}(\inputobj)}$. In consequence, the above morphism is identical to
  \begin{IEEEeqnarray*}{l}
    \textstyle \SbraidingM{\inputobj,\ldots,\inputobj}{\Ppseudounshuffle{\Glength}{\themod}\SinverseP}\Scomposition \bigotimes_{\Glayer=1}^{\themod}\left(\bigotimes_{\Icounter=1}^{\Ifactor{\Glayer}}\left(\firstmorphIX{\Gcounter}{\IlenI{\Glayer}{\Icounter}}\Scomposition \firstcoprojIX{\IkindI{\Glayer}{\Icounter}}{\IlenI{\Glayer}{\Icounter}}\right)\right).
  \end{IEEEeqnarray*}
  Since for any $\Glayer\in \Tcg$ and any $\Icounter\in\SYnumbers{\Ifactor{\Glayer}}$ the morphism  $\firstmorphI{\Gcounter}\Scomposition \firstcoprojI{\IkindI{\Glayer}{\Icounter}}$ is $\GrelrepI{\Gcounter}$ if $\IkindI{\Glayer}{\Icounter}=1$ and $\SidentityO{\freeobj}$ if $\IkindI{\Glayer}{\Icounter}=2$, the above is exactly $\HrelrepIX{\Gcounter}{\Glength}{\Hindex}$, which concludes the proof.
\end{proof}

Let $\anyeq$ be any $\freefunctorCX{\context}{\inputobj}$\-/invariant equivalence on $\freeobj$ in $\SfunctorcatX{\Sintegersnn}{\context}$ with $\newrels\SrefinesX\anyeq$, let $(\anyeqrepleft,\anyeqrepright)$ be any representative of $\anyeq$, and let $\anyeqrepobj$ be its common domain. Since the span class of $(\newrelrepleft,\newrelrepright)$  induces $\newrels$ and since $\newrels\SrefinesX\anyeq$ there exists a morphism $\Sxfromto{\Iinclusionwitness}{\newrelrepobj}{\anyeqrepobj}$ in $\SfunctorcatX{\Sintegersnn}{\context}$ with $ \newrelrepI{\Gcounter}=\anyeqrepI{\Gcounter}\Scomposition \Iinclusionwitness$ for both $\Gcounter\in\SYnumbers{2}$. Equivalently, for any $\midlength\in\Sintegersnn$ and any $\Gcounter\in\SYnumbers{2}$
\begin{IEEEeqnarray*}{rCl}
 \newrelrepIX{\Gcounter}{\midlength}=\anyeqrepIX{\Gcounter}{\midlength}\Scomposition \IinclusionwitnessX{\midlength}. \IEEEyesnumber\label{eq:genrels_bigproof_inclusion_witness}
\end{IEEEeqnarray*}
 Furthermore, since $\anyeq$ is reflexive, there exists a morphism $\Sxfromto{\Ireflexivitywitness}{\freeobj}{\anyeqrepobj}$ in $\SfunctorcatX{\Sintegersnn}{\context}$ with $ \SidentityO{\freeobj}=\anyeqrepI{\Gcounter}\Scomposition \Ireflexivitywitness$ for both $\Gcounter\in\SYnumbers{2}$. This  is the same as saying that for any $\Glength\in\Sintegersnn$ and any $\Gcounter\in\SYnumbers{2}$
\begin{IEEEeqnarray*}{rCl}
\SidentityO{\inputobj^{\Smonoidalproduct \Glength}}=\anyeqrepIX{\Gcounter}{\Glength}\Scomposition \IreflexivitywitnessX{\Glength} \IEEEyesnumber\label{eq:genrels_bigproof_reflexivity_witness}
\end{IEEEeqnarray*}
Since $\SfunctorcatX{\Sintegersnn}{\context}$ is finitely complete, for each $\Iarity\in\Sintegersnn$ with $2\leq \Iarity$ there exists a $\Iarity$\-/pullback $(\IiteratedpullbackI{\Iarity}{1},\ldots,\IiteratedpullbackI{\Iarity}{\Iarity})$ of $(\anyeqrepI{\TlayerOX{\Ipbc+1}{2}})_{\Ipbc\in\SYnumbers{2\Iarity-2}}$ in $\SfunctorcatX{\Sintegersnn}{\context}$,  with some common domain $\Iiteratedpullbackobj{\Iarity}$. Because the span class of $(\anyeqrepleft\Scomposition\IiteratedpullbackI{\Iarity}{1},\anyeqrepright\Scomposition \IiteratedpullbackI{\Iarity}{\Iarity})$ induces $\anyeq^{\Scomposition \Iarity}$ and because $\anyeq$ is transitive (and thus $\anyeq^{\Scomposition \Iarity}\SrefinesX\anyeq$), there then exists a morphism $\Sxfromto{\Itransitvitywitness{\Iarity}}{\Iiteratedpullbackobj{\Iarity}}{\anyeqrepobj}$ in $\SfunctorcatX{\Sintegersnn}{\context}$ with both $ \anyeqrepleft\Scomposition\IiteratedpullbackI{\Iarity}{1}=\anyeqrepleft\Scomposition \Itransitvitywitness{\Iarity}$ and $\anyeqrepright\Scomposition \IiteratedpullbackI{\Iarity}{\Iarity}=\anyeqrepright\Scomposition \Itransitvitywitness{\Iarity}$. In other words, for any $\Glength\in\Sintegersnn$
\begin{IEEEeqnarray*}{rCl}
 \anyeqrepleftX{\Glength}\Scomposition\IiteratedpullbackIX{\Iarity}{1}{\Glength}=\anyeqrepleftX{\Glength}\Scomposition \ItransitvitywitnessX{\Iarity}{\Glength} \hspace{.5em}\Stand \hspace{.5em}\anyeqreprightX{\Glength}\Scomposition \IiteratedpullbackIX{\Iarity}{\Iarity}{\Glength}=\anyeqreprightX{\Glength}\Scomposition \ItransitvitywitnessX{\Iarity}{\Glength}.\IEEEyesnumber\IEEEeqnarraynumspace\label{eq:genrels_bigproof_transitivity_witness}
\end{IEEEeqnarray*}
Finally, since $\anyeq$ is $\freefunctorCX{\context}{\inputobj}$\-/invariant there exists a morphism $\Sxfromto{\Iinvariancewitness}{\freeobj^{\dayconvX 3}}{\anyeqrepobj}$ with $\freemultZ{3}\Scomposition(\SidentityO{\freeobj}\dayconvX\anyeqrepI{\Gcounter}\dayconvX\SidentityO{\freeobj} )=\anyeqrepI{\Gcounter}\Scomposition \Iinvariancewitness$  for both $\Gcounter\in\SYnumbers{2}$, where $\freemult$ is the multiplication of $\freefunctorCX{\context}{\inputobj}$. In consequence, for any elements $\Glength,\leftlength,\midlength,\rightlength$ of $\Sintegersnn$ with $\leftlength+\midlength+\rightlength=\Glength$ and any $\Gcounter\in\SYnumbers{2}$
\begin{IEEEeqnarray*}{rCl}
\SidentityO{\inputobj^{\Smonoidalproduct \leftlength}}\Smonoidalproduct \anyeqrepIX{\Gcounter}{\midlength}\Smonoidalproduct\SidentityO{\inputobj^{\Smonoidalproduct \rightlength} }=\anyeqrepIX{\Gcounter}{\Glength}\Scomposition \IinvariancewitnessX{\Glength}\Scomposition\daycoproj{\freeobj,\anyeqrepobj,\freeobj}{\leftlength,\midlength,\rightlength}. \IEEEyesnumber\label{eq:genrels_bigproof_invariance_witness}
\end{IEEEeqnarray*}

\begin{lemma}
  \label{result:genrels_iterating_the_trifactorization}
For any $\Glength\in\Sintegersnn$ and any $\Hindex\in\HindexsetX{\Glength}$ there exists a morphism $\Sxfromto{\HmedX{\Glength}{\Hindex}}{\HrelrepobjX{\Glength}{\Hindex}}{\anyeqrepobjX{\Glength}}$ of $\context$ such that $\HrelrepIX{\Gcounter}{\Glength}{\Hindex}=\anyeqrepIX{\Gcounter}{\Glength}\Scomposition \HmedX{\Glength}{\Hindex}$ for both $\Gcounter\in\SYnumbers{2}$.  
\end{lemma}
\begin{proof}
By definition, there exist $\Ifactor{1},\ldots,\Ifactor{\themod},\Ilen{1},\ldots,\Ilen{\themod},\Ikind{1},\ldots,\Ikind{\themod}$ with  $\Ifactor{\Glayer}\in\Sintegersnn$ and $\Ilen{\Glayer}\in\Sintegersnn^{\Ssetmonoidalproduct\Ifactor{\Glayer}}$ and $\Ikind{\Glayer}\in\SYnumbers{2}^{\Ssetmonoidalproduct\Ifactor{\Glayer}}$ and $\sum_{\Icounter=1}^{\Ifactor{\Glayer}}\IlenI{\Glayer}{\Icounter}=\TllX{\themod}{\Glength}{\Glayer}$ for each $\Glayer\in \Tcg$ such that  $ \Hindex=(\Ifactor{1},\ldots,\Ifactor{\themod},\Ilen{1},\ldots,\Ilen{\themod},\Ikind{1},\ldots,\Ikind{\themod})$. Let $\Iarity$ be the number of all pairs $(\Glayer,\Icounter)$ with $\Glayer\in \Tcg$ and $\Icounter\in\SYnumbers{\Ifactor{\Glayer}}$ and $\IkindI{\Glayer}{\Icounter}=1$. Moreover, let $(\Clayer{1},\Ccounter{1}),\ldots,(\Clayer{\Iarity},\Ccounter{\Iarity})$ be any enumeration of those tuples. Three cases will be distinguished based on the value of $\Iarity$.    
    \par 
    \emph{Case~1: No relations at all.} For the following reasons such $\HmedX{\Glength}{\HindexX{\Glength}}$ exist in the trivial case where $\Iarity=0$. 
    Then, by definition, for each $\Gcounter\in\SYnumbers{2}$ the morphism $\HrelrepIX{\Gcounter}{\Glength}{\Hindex}$ is just $\SbraidingM{\inputobj,\ldots,\inputobj}{\Ppseudounshuffle{\Glength}{\themod}\SinverseP}$. Composing \eqref{eq:genrels_bigproof_reflexivity_witness} with the endomorphism $\HrelrepIX{\Gcounter}{\Glength}{\Hindex}$  of $\inputobj^{\Smonoidalproduct\Glength}$ from the right shows that $\HrelrepIX{\Gcounter}{\Glength}{\Hindex}=\anyeqrepIX{\Gcounter}{\Glength}\Scomposition\IreflexivitywitnessX{\Glength}\Scomposition \SbraidingM{\inputobj,\ldots,\inputobj}{\Ppseudounshuffle{\Glength}{\themod}\SinverseP}$ for any $\Gcounter\in\SYnumbers{2}$. Thus, $\HmedX{\Glength}{\Hindex}\Seqpd \IreflexivitywitnessX{\Glength}\Scomposition \SbraidingM{\inputobj,\ldots,\inputobj}{\Ppseudounshuffle{\Glength}{\themod}\SinverseP}$ has the desired property in this case.
    \par
    \emph{Case~2: One single relation.} Next, it will be proved that an $\HmedX{\Glength}{\Hindex}$  exists if $\Iarity=1$. 
    Under these assumptions, if $\critlayer\Seqpd \Clayer{1}$ and $\leftborder\Seqpd \sum_{\Icounter=1}^{\Ccounter{1}-1}\IlenI{\Clayer{1}}{\Icounter}$ and $\innerlength\Seqpd \IlenI{\Clayer{1}}{\Ccounter{1}}$ and $\rightborder\Seqpd \sum_{\Icounter=\Ccounter{1}+1}^{\Ifactor{\Clayer{1}}}\IlenI{\Clayer{1}}{\Icounter}$, then $\leftborder+\innerlength+\rightborder=\TllX{\themod}{\Glength}{\critlayer}$ and  for any $\Gcounter\in\SYnumbers{2}$
    \begin{IEEEeqnarray*}{rCl}
\HrelrepIX{\Gcounter}{\Glength}{\Hindex}&=&\SbraidingM{\inputobj,\ldots,\inputobj}{\Ppseudounshuffle{\Glength}{\themod}\SinverseP}\\
      &&\hspace{1em}{}\Scomposition\left(\SidentityO{\inputobj^{\Smonoidalproduct (\sum_{\Glayer=1}^{\critlayer-1}\TllX{\themod}{\Glength}{\Glayer}+\leftborder)}}\Smonoidalproduct \GrelrepIX{\Gcounter}{\innerlength}\Smonoidalproduct \SidentityO{\inputobj^{\Smonoidalproduct (\rightborder+\sum_{\Glayer=\critlayer+1}^{\themod}\TllX{\themod}{\Glength}{\Glayer})}}\right).
    \end{IEEEeqnarray*}
    Hence, according to Lem\-ma~\ref{result:genrels_trifactorization}, if $\midlength\Seqpd (\innerlength-1)\themod+1$, then there exist elements $\leftlength,\rightlength$ of $\Sintegersnn$ with $\leftlength+\midlength+\rightlength=\Glength$ and a morphism $\onemediatorX{\Glength}$ of $\context$ such that for any $\Gcounter\in\SYnumbers{2}$
    \begin{IEEEeqnarray*}{rCl}
      \IEEEeqnarraymulticol{3}{l}{
       \HrelrepIX{\Gcounter}{\Glength}{\Hindex}
      }\\      \hspace{0em}&=&
      \left(\SidentityO{\inputobj^{\Smonoidalproduct \leftlength}}\Smonoidalproduct (\SbraidingM{\inputobj,\ldots,\inputobj}{\Ppseudounshuffle{\midlength}{\themod}\SinverseP}\Scomposition(\GrelrepIX{\Gcounter}{\Glength}\Smonoidalproduct \SidentityO{\inputobj^{\Smonoidalproduct (\innerlength-1)(\themod-1)}}))\Smonoidalproduct \SidentityO{\inputobj^{\Smonoidalproduct \rightlength}}\right)\Scomposition \onemediatorX{\Glength}\\
      &=&
        \left(\SidentityO{\inputobj^{\Smonoidalproduct \leftlength}}\Smonoidalproduct \newrelrepIX{\Gcounter}{\midlength}\Smonoidalproduct \SidentityO{\inputobj^{\Smonoidalproduct \rightlength}}\right)\Scomposition \onemediatorX{\Glength}.\IEEEyesnumber\IEEEeqnarraynumspace\label{eq:genrels-iterating_the_trifactorization_1}
    \end{IEEEeqnarray*}
    \par 
By composing \eqref{eq:genrels_bigproof_invariance_witness} from the right with $\SidentityO{\inputobj^{\Smonoidalproduct \leftlength}}\Smonoidalproduct \IinclusionwitnessX{\midlength}\Smonoidalproduct \SidentityO{\inputobj^{\Smonoidalproduct \rightlength}}$ one infers
\begin{IEEEeqnarray*}{rCl}
  \IEEEeqnarraymulticol{3}{l}{ \anyeqrepIX{\Gcounter}{\Glength}\Scomposition\IinclusionwitnessX{\Glength}\Scomposition \daycoproj{\freeobj,\anyeqrepobj,\freeobj}{\leftlength,\midlength,\rightlength}\Scomposition   (\SidentityO{\inputobj^{\Smonoidalproduct \leftlength}}\Smonoidalproduct \IinclusionwitnessX{\midlength}\Smonoidalproduct \SidentityO{\inputobj^{\Smonoidalproduct \rightlength}})
    }\\
\hspace{16em}    &=&\SidentityO{\inputobj^{\Smonoidalproduct \leftlength}}\Smonoidalproduct \newrelrepIX{\Gcounter}{\midlength}\Smonoidalproduct \SidentityO{\inputobj^{\Smonoidalproduct \rightlength}}.
\end{IEEEeqnarray*}
Comparing this last identity with \eqref{eq:genrels-iterating_the_trifactorization_1} proves that 
\begin{IEEEeqnarray*}{rcl}
 \HmedX{\Glength}{\Hindex}\Seqpd  \IinvariancewitnessX{\Glength}\Scomposition \daycoproj{\freeobj,\anyeqrepobj,\freeobj}{\leftlength,\midlength,\rightlength}\Scomposition   (\SidentityO{\inputobj^{\Smonoidalproduct \leftlength}}\Smonoidalproduct \IinclusionwitnessX{\midlength}\Smonoidalproduct \SidentityO{\inputobj^{\Smonoidalproduct \rightlength}})\Scomposition \onemediatorX{\Glength} 
\end{IEEEeqnarray*}
satisfies $\HrelrepIX{\Gcounter}{\Glength}{\Hindex}=\anyeqrepIX{\Gcounter}{\Glength}\Scomposition\HmedX{\Glength}{\Hindex}$ for any $\Gcounter\in\SYnumbers{2}$.
\par
\newcommand{\relcounteralt}{i}
\newcommand{\modifiedindex}[1]{\Hindex_{#1}}
\newcommand{\faketransitivitywitness}[1]{q_{#1}}
\newcommand{\helpermorph}[3]{g_{#1,#2,#3}}
\newcommand{\pbmediator}{n}
\emph{Case~3: At least two relations.} Only the case $2\leq \Iarity$ remains. For any $\relcounter\in\SYnumbers{\Iarity}$ let $\modifiedindex{\relcounter}$ be the tuple obtained from $\Hindex$ by replacing $\IkindI{\Glayer}{\Icounter}$ with $2$ for any $\Glayer\in \Tcg$ and $\Icounter\in \SYnumbers{\Ifactor\Glayer}$ except for $(\Glayer,\Icounter)=(\Clayer{\relcounter},\Ccounter{\relcounter})$, where  the value $1$ remains. For any $\relcounter\in\SYnumbers{\Iarity}$ the tuple $\modifiedindex{\relcounter}$ is still an element of $\HindexsetX{\Glength}$ and satisfies by construction
\begin{IEEEeqnarray*}{rCl}
\HrelrepIX{\Gcounter}{\Glength}{\modifiedindex{\relcounter}}&=&  \SbraidingM{\inputobj,\ldots,\inputobj}{\Ppseudounshuffle{\Glength}{\themod}\SinverseP}\Scomposition \bigotimes_{\Glayer=1}^{\themod}\left(\bigotimes_{\Icounter=1}^{\Ifactor{\Glayer}}
    \begin{dcases}
      \begin{rcases}
       \GrelrepIX{\Gcounter}{\IlenI{\Glayer}{\Icounter}} &\Scase (\Glayer,\Icounter)=(\Clayer{\relcounter},\Ccounter{\relcounter})\\
        \SidentityO{\inputobj^{\Smonoidalproduct\IlenI{\Glayer}{\Icounter}}}&\Scase\text{otherwise}
      \end{rcases}
    \end{dcases}
  \right).
\end{IEEEeqnarray*}
Moreover, it follows from Case~2 that for any $\relcounter\in\SYnumbers{\Iarity}$ there exists  $\HmedX{\Glength}{\modifiedindex{\relcounter}}$ such that for both $\Gcounter\in\SYnumbers{2}$
\begin{IEEEeqnarray*}{rCl}  
  \HrelrepIX{\Gcounter}{\Glength}{\modifiedindex{\relcounter}}=\anyeqrepIX{\Gcounter}{\Glength}\Scomposition\HmedX{\Glength}{\modifiedindex{\relcounter}}.\IEEEyesnumber\label{eq:genrels-iterating_the_trifactorization_2}
  \end{IEEEeqnarray*}
\par
In addition, for any $\relcounter\in\SYnumbers{\Iarity}$ letting
\begin{IEEEeqnarray*}{rCl}
  \faketransitivitywitness{\relcounter}&\Seqpd & \HmedX{\Glength}{\modifiedindex{\relcounter}}\Scomposition
  \bigotimes_{\Glayer=1}^{\themod}\left(\bigotimes_{\Icounter=1}^{\Ifactor\Glayer}
\begin{dcases}
    \begin{rcases}
      \GrelrepIX{2}{\IlenI{\Clayer{\relcounteralt}}{\Ccounter{\relcounteralt}}}&\Scase \exists_{\relcounteralt<\relcounter}\Ssuchthat (\Glayer,\Icounter)=(\Clayer{\relcounteralt},\Ccounter{\relcounteralt})\\
\SidentityO{\GrelrepobjX{\IlenI{\Clayer{\relcounter}}{\Ccounter{\relcounter}}}}      &\Scase (\Glayer,\Icounter)=(\Clayer{\relcounter},\Ccounter{\relcounter})\\
\GrelrepIX{1}{\IlenI{\Clayer{\relcounteralt}}{\Ccounter{\relcounteralt}}}      &\Scase \exists_{\relcounteralt>\relcounter}\Ssuchthat (\Glayer,\Icounter)=(\Clayer{\relcounteralt},\Ccounter{\relcounteralt})\\
\SidentityO{\inputobj^{\Smonoidalproduct \IlenI{\Glayer}{\Icounter}}}      &\Scase \text{otherwise}
    \end{rcases}
  \end{dcases}    
 \right)
\end{IEEEeqnarray*}
defines a morphism $\Sfromto{\HrelrepobjX{\Glength}{\Hindex}}{\anyeqrepobjX{\Glength}}$ of $\context$.
For any $\relcounter\in \SYnumbers{\Iarity}$ with $\relcounter\neq \Iarity$, on the one hand, \eqref{eq:genrels-iterating_the_trifactorization_2} with $\Gcounter=2$ then implies that
\begin{IEEEeqnarray*}{rCl}
  \IEEEeqnarraymulticol{3}{l}{
    \anyeqrepIX{2}{\Glength}\Scomposition \faketransitivitywitness{\relcounter}
  }\\  \hspace{.1em}&=& \SbraidingM{\inputobj,\ldots,\inputobj}{\Ppseudounshuffle{\Glength}{\themod}\SinverseP}\Scomposition
  \bigotimes_{\Glayer=1}^{\themod}\left(\bigotimes_{\Icounter=1}^{\Ifactor\Glayer}
\begin{dcases}
    \begin{rcases}
      \GrelrepIX{2}{\IlenI{\Clayer{\relcounteralt}}{\Ccounter{\relcounteralt}}}&\Scase \exists_{\relcounteralt\leq \relcounter}\Ssuchthat (\Glayer,\Icounter)=(\Clayer{\relcounteralt},\Ccounter{\relcounteralt})\\
\GrelrepIX{1}{\IlenI{\Clayer{\relcounteralt}}{\Ccounter{\relcounteralt}}}      &\Scase \exists_{\relcounteralt>\relcounter}\Ssuchthat (\Glayer,\Icounter)=(\Clayer{\relcounteralt},\Ccounter{\relcounteralt})\\
\SidentityO{\inputobj^{\Smonoidalproduct \IlenI{\Glayer}{\Icounter}}}      &\Scase \text{otherwise}
    \end{rcases}
  \end{dcases}    
 \right).
\end{IEEEeqnarray*}
On the other hand,  it follows from \eqref{eq:genrels-iterating_the_trifactorization_2} with $\Gcounter=2$ with $\Gcounter=1$ and with $\relcounter+1$ in place of $\relcounter$ that
\begin{IEEEeqnarray*}{rCl}
  \IEEEeqnarraymulticol{3}{l}{
    \anyeqrepIX{1}{\Glength}\Scomposition \faketransitivitywitness{\relcounter+1}
  }\\  \hspace{.5em}&=& \SbraidingM{\inputobj,\ldots,\inputobj}{\Ppseudounshuffle{\Glength}{\themod}\SinverseP}\Scomposition \bigotimes_{\Glayer=1}^{\themod}\left(\bigotimes_{\Icounter=1}^{\Ifactor{\Glayer}}
    \begin{dcases}
      \begin{rcases}
       \GrelrepIX{1}{\IlenI{\Glayer}{\Icounter}} &\Scase (\Glayer,\Icounter)=(\Clayer{\relcounter+1},\Ccounter{\relcounter+1})\\
        \SidentityO{\inputobj^{\Smonoidalproduct\IlenI{\Glayer}{\Icounter}}}&\Scase\text{otherwise}
      \end{rcases}
    \end{dcases}
  \right)\\
  &&{}\Scomposition \bigotimes_{\Glayer=1}^{\themod}\left(\bigotimes_{\Icounter=1}^{\Ifactor\Glayer}
\begin{dcases}
    \begin{rcases}
      \GrelrepIX{2}{\IlenI{\Clayer{\relcounteralt}}{\Ccounter{\relcounteralt}}}&\Scase \exists_{\relcounteralt<\relcounter+1}\Ssuchthat (\Glayer,\Icounter)=(\Clayer{\relcounteralt+1},\Ccounter{\relcounteralt})\\
\SidentityO{\GrelrepobjX{\IlenI{\Clayer{\relcounter+1}}{\Ccounter{\relcounter+1}}}}      &\Scase (\Glayer,\Icounter)=(\Clayer{\relcounter+1},\Ccounter{\relcounter+1})\\
\GrelrepIX{1}{\IlenI{\Clayer{\relcounteralt}}{\Ccounter{\relcounteralt}}}      &\Scase \exists_{\relcounteralt>\relcounter+1}\Ssuchthat (\Glayer,\Icounter)=(\Clayer{\relcounteralt},\Ccounter{\relcounteralt})\\
\SidentityO{\inputobj^{\Smonoidalproduct \IlenI{\Glayer}{\Icounter}}}      &\Scase \text{otherwise}
    \end{rcases}
  \end{dcases}    
\right),
\end{IEEEeqnarray*}
which, on closer inspection, is the same morphism as $\anyeqrepIX{1}{\Glength}\Scomposition \faketransitivitywitness{\relcounter+1}$.
\par
Since $\Tcomponentfunctor{\context}{\Glength}$ preserves limits and since $\Iarity$\-/pullbacks are limits, the tuple $(\IiteratedpullbackIX{\Iarity}{1}{\Glength},\ldots,\IiteratedpullbackIX{\Iarity}{\Iarity}{\Glength})$ is a  $\Iarity$\-/pullback of $(\anyeqrepIX{\TlayerOX{\Ipbc+1}{2}}{\Glength})_{\Ipbc\in\SYnumbers{2\Iarity-2}}$ in $\context$,  with common domain $\IiteratedpullbackobjX{\Iarity}{\Glength}$.
The fact that $\anyeqrepIX{2}{\Glength}\Scomposition \faketransitivitywitness{\relcounter}=\anyeqrepIX{1}{\Glength}\Scomposition \faketransitivitywitness{\relcounter+1}$ for any $\relcounter\in\SYnumbers{\Iarity}$ with $\relcounter\neq \Iarity$ therefore requires the existence of a morphism $\Sxfromto{\pbmediator}{\HrelrepobjX{\Glength}{\Hindex}}{\IiteratedpullbackobjX{\Iarity}{\Glength}}$ with $\faketransitivitywitness{\relcounter}=\IiteratedpullbackIX{\Iarity}{\relcounter}{\Glength}\Scomposition \pbmediator$ for any $\relcounter\in\SYnumbers{\Iarity}$. Hence, it follows from $\faketransitivitywitness{1}=\IiteratedpullbackIX{\Iarity}{1}{\Glength}\Scomposition \pbmediator$, from \eqref{eq:genrels_bigproof_transitivity_witness} and from \eqref{eq:genrels-iterating_the_trifactorization_2}, the latter with $\Gcounter=1$ and $\relcounter=1$,
\begin{IEEEeqnarray*}{rCl}
  \IEEEeqnarraymulticol{3}{l}{
    \anyeqrepIX{1}{\Glength}\Scomposition\ItransitvitywitnessX{\Iarity}{\Glength}\Scomposition \pbmediator
  }\\
  \hspace{1em}&=&\anyeqrepIX{1}{\Glength}\Scomposition\IiteratedpullbackIX{\Iarity}{1}{\Glength}\Scomposition \pbmediator\\
  &=&\anyeqrepIX{1}{\Glength}\Scomposition\faketransitivitywitness{1}\\
  &=&\SbraidingM{\inputobj,\ldots,\inputobj}{\Ppseudounshuffle{\Glength}{\themod}\SinverseP}\Scomposition \bigotimes_{\Glayer=1}^{\themod}\left(\bigotimes_{\Icounter=1}^{\Ifactor{\Glayer}}
    \begin{dcases}
      \begin{rcases}
       \GrelrepIX{1}{\IlenI{\Glayer}{\Icounter}} &\Scase (\Glayer,\Icounter)=(\Clayer{1},\Ccounter{1})\\
        \SidentityO{\inputobj^{\Smonoidalproduct\IlenI{\Glayer}{\Icounter}}}&\Scase\text{otherwise}
      \end{rcases}
    \end{dcases}
  \right)\\
  &&{}\Scomposition
  \bigotimes_{\Glayer=1}^{\themod}\left(\bigotimes_{\Icounter=1}^{\Ifactor\Glayer}
\begin{dcases}
    \begin{rcases}
      \SidentityO{\GrelrepobjX{\IlenI{\Clayer{1}}{\Ccounter{1}}}}      &\Scase (\Glayer,\Icounter)=(\Clayer{1},\Ccounter{1})\\
\GrelrepIX{1}{\IlenI{\Clayer{\relcounteralt}}{\Ccounter{\relcounteralt}}}      &\Scase \exists_{\relcounteralt>1}\Ssuchthat (\Glayer,\Icounter)=(\Clayer{\relcounteralt},\Ccounter{\relcounteralt})\\
\SidentityO{\inputobj^{\Smonoidalproduct \IlenI{\Glayer}{\Icounter}}}      &\Scase \text{otherwise}
    \end{rcases}
  \end{dcases}    
\right)\\
&=&\SbraidingM{\inputobj,\ldots,\inputobj}{\Ppseudounshuffle{\Glength}{\themod}\SinverseP}\Scomposition \bigotimes_{\Glayer=1}^{\themod}\left(\bigotimes_{\Icounter=1}^{\Ifactor{\Glayer}}
    \begin{dcases}
      \begin{rcases}
       \GrelrepIX{1}{\IlenI{\Glayer}{\Icounter}} &\Scase \IkindI{\Glayer}{\Icounter}=1\\
        \SidentityO{\inputobj^{\Smonoidalproduct\IlenI{\Glayer}{\Icounter}}}&\Scase\IkindI{\Glayer}{\Icounter}=2
      \end{rcases}
    \end{dcases}
  \right)\\
  &=&\HrelrepIX{1}{\Glength}{\Hindex}.
\end{IEEEeqnarray*}
Similarly, combining $\faketransitivitywitness{\Iarity}=\IiteratedpullbackIX{\Iarity}{\Iarity}{\Glength}\Scomposition \pbmediator$ with \eqref{eq:genrels_bigproof_transitivity_witness} and with \eqref{eq:genrels-iterating_the_trifactorization_2}, the latter with $\Gcounter=2$ and $\relcounter=\Iarity$, yields
\begin{IEEEeqnarray*}{rCl}
  \IEEEeqnarraymulticol{3}{l}{
    \anyeqrepIX{2}{\Glength}\Scomposition\ItransitvitywitnessX{\Iarity}{\Glength}\Scomposition \pbmediator
  }\\
  \hspace{1em}&=&\anyeqrepIX{2}{\Glength}\Scomposition\IiteratedpullbackIX{\Iarity}{\Iarity}{\Glength}\Scomposition \pbmediator\\
  &=&\anyeqrepIX{2}{\Glength}\Scomposition\faketransitivitywitness{\Iarity}\\
  &=&\SbraidingM{\inputobj,\ldots,\inputobj}{\Ppseudounshuffle{\Glength}{\themod}\SinverseP}\Scomposition \bigotimes_{\Glayer=1}^{\themod}\left(\bigotimes_{\Icounter=1}^{\Ifactor{\Glayer}}
    \begin{dcases}
      \begin{rcases}
       \GrelrepIX{2}{\IlenI{\Glayer}{\Icounter}} &\Scase (\Glayer,\Icounter)=(\Clayer{\Iarity},\Ccounter{\Iarity})\\
        \SidentityO{\inputobj^{\Smonoidalproduct\IlenI{\Glayer}{\Icounter}}}&\Scase\text{otherwise}
      \end{rcases}
    \end{dcases}
  \right)\\
  &&{}\Scomposition
  \bigotimes_{\Glayer=1}^{\themod}\left(\bigotimes_{\Icounter=1}^{\Ifactor\Glayer}
\begin{dcases}
    \begin{rcases}
      \GrelrepIX{2}{\IlenI{\Clayer{\relcounteralt}}{\Ccounter{\relcounteralt}}}      &\Scase \exists_{\relcounteralt<\Iarity}\Ssuchthat (\Glayer,\Icounter)=(\Clayer{\relcounteralt},\Ccounter{\relcounteralt})\\
      \SidentityO{\GrelrepobjX{\IlenI{\Clayer{\Iarity}}{\Ccounter{\Iarity}}}}      &\Scase (\Glayer,\Icounter)=(\Clayer{\Iarity},\Ccounter{\Iarity})\\      
\SidentityO{\inputobj^{\Smonoidalproduct \IlenI{\Glayer}{\Icounter}}}      &\Scase \text{otherwise}
    \end{rcases}
  \end{dcases}    
\right)\\
&=&\SbraidingM{\inputobj,\ldots,\inputobj}{\Ppseudounshuffle{\Glength}{\themod}\SinverseP}\Scomposition \bigotimes_{\Glayer=1}^{\themod}\left(\bigotimes_{\Icounter=1}^{\Ifactor{\Glayer}}
    \begin{dcases}
      \begin{rcases}
       \GrelrepIX{2}{\IlenI{\Glayer}{\Icounter}} &\Scase \IkindI{\Glayer}{\Icounter}=1\\
        \SidentityO{\inputobj^{\Smonoidalproduct\IlenI{\Glayer}{\Icounter}}}&\Scase\IkindI{\Glayer}{\Icounter}=2
      \end{rcases}
    \end{dcases}
  \right)\\
  &=&\HrelrepIX{2}{\Glength}{\Hindex}.
\end{IEEEeqnarray*}
Thus, for $\HmedX{\Glength}{\Hindex}\Seqpd \ItransitvitywitnessX{\Iarity}{\Glength}\Scomposition \pbmediator$ it has been proved that $\anyeqrepIX{\Gcounter}{\Glength}\Scomposition\HmedX{\Glength}{\Hindex}=\HrelrepIX{\Gcounter}{\Glength}{\Hindex}$. Hence, as claimed, a morphism $\HmedX{\Glength}{\Hindex}$ with this property exists in any case, regardless of $\Iarity$.
\end{proof}

\newcommand{\Hmedmorph}{a}
\newcommand{\HmedmorphX}[1]{\Hmedmorph_{#1}}
\begin{lemma}
  \label{result:genrels-final_lemma}
  $\anyeq$ contains the relation induced by the span class of $\left(\forgetterCX{\SfunctorcatX{\Sintegersnn}{\context}}{\adjnewfirstmorphI{\Gcounter}}\right)_{\Gcounter\in\SYnumbers{2}}$.
\end{lemma}
\begin{proof}
  By Lem\-ma~\ref{result:genrels_iterating_the_trifactorization},  for any $\Glength\in\Sintegersnn$ and any $\Hindex\in \HindexsetX{\Glength}$ there exists  a morphism $\Sxfromto{\HmedX{\Glength}{\Hindex}}{\HrelrepobjX{\Glength}{\Hindex}}{\anyeqrepobjX{\Glength}}$ of $\context$ with $\HrelrepIX{\Gcounter}{\Glength}{\Hindex}=\anyeqrepIX{\Gcounter}{\Glength}\Scomposition \HmedX{\Glength}{\Hindex}$ for both $\Gcounter\in\SYnumbers{2}$.
 Since by Lem\-ma~\ref{result:genrels_coproduct_computation} the object $\Tcomponentfunctor{\context}{\Glength}(\forgetterCX{\SfunctorcatX{\Sintegersnn}{\context}}{\ThlfunctorOC{\themod}{\context}(\freemonoidfunctorCX{\SfunctorcatX{\Sintegersnn}{\context}}{\firstcoprod})})$ is a coproduct of $(\HrelrepobjX{\Glength}{\Hindex})_{\Hindex\in\HindexsetX{\Glength}}$ in $\context$ with coprojections $(\HcoprX{\Glength}{\Hindex})_{\Hindex\in\HindexsetX{\Glength}}$ it follows that there exists a unique morphism $\HmedmorphX{\Glength}$ from $\Tcomponentfunctor{\context}{\Glength}(\forgetterCX{\SfunctorcatX{\Sintegersnn}{\context}}{\ThlfunctorOC{\themod}{\context}(\freemonoidfunctorCX{\SfunctorcatX{\Sintegersnn}{\context}}{\firstcoprod})})$ to $\anyeqrepobjX{\Glength}$ with the property that  for any $\Hindex\in \HindexsetX{\Glength}$
 \begin{IEEEeqnarray*}{rCl}
   \HmedmorphX{\Glength}\Scomposition \HcoprX{\Glength}{\Hindex}=\HmedX{\Glength}{\Hindex}.
 \end{IEEEeqnarray*}
 \par 
For this morphism Lem\-ma~\ref{result:genrels_cocomponents_computation} moreover implies  for any $\Hindex\in\HindexsetX{\Glength}$ and any  $\Gcounter\in\SYnumbers{2}$
\begin{IEEEeqnarray*}{rCl}  
  \IEEEeqnarraymulticol{3}{l}{
    \anyeqrepIX{\Gcounter}{\Glength}\Scomposition \HmedmorphX{\Glength}\Scomposition \HcoprX{\Glength}{\Hindex}
}\\
&=&    \anyeqrepIX{\Gcounter}{\Glength}\Scomposition \HmedX{\Glength}{\Hindex}\\
&=&\HrelrepIX{\Gcounter}{\Glength}{\Hindex}\\
&=&\Tcomponentfunctor{\context}{\Glength}(\forgetterCX{\SfunctorcatX{\Sintegersnn}{\context}}{\adjnewfirstmorphI{\Gcounter}})
\Scomposition\HcoprX{\Glength}{\Hindex}.
  \end{IEEEeqnarray*}  
  By their nature the coprojections $(\HcoprX{\Glength}{\Hindex})_{\Hindex\in\HindexsetX{\Glength}}$ are jointly epic. Hence, this last identity proves that for any $\Gcounter\in\SYnumbers{2}$
  \begin{IEEEeqnarray*}{rCl}
   \anyeqrepIX{\Gcounter}{\Glength}\Scomposition \HmedmorphX{\Glength}&=&\Tcomponentfunctor{\context}{\Glength}(\forgetterCX{\SfunctorcatX{\Sintegersnn}{\context}}{\adjnewfirstmorphI{\Gcounter}}). 
  \end{IEEEeqnarray*}
  \par
Since $\Glength\in\Sintegersnn$ was arbitrary there  then exists a unique morphism $\Hmedmorph$ of $\SfunctorcatX{\Sintegersnn}{\context}$ from $\forgetterCX{\SfunctorcatX{\Sintegersnn}{\context}}{\ThlfunctorOC{\themod}{\context}(\freemonoidfunctorCX{\SfunctorcatX{\Sintegersnn}{\context}}{\firstcoprod})}$ to $\anyeqrepobj$ such that for any $\Gcounter\in\SYnumbers{2}$
  \begin{IEEEeqnarray*}{rCl}
    \anyeqrepI{\Gcounter}\Scomposition \Hmedmorph&=&\forgetterCX{\SfunctorcatX{\Sintegersnn}{\context}}{\adjnewfirstmorphI{\Gcounter}
    }.
  \end{IEEEeqnarray*}
  Since $(\anyeqrepI{\Gcounter})_{\Gcounter\in\SYnumbers{2}}$ represents $\anyeq$ this proves that $\anyeq$ contains the relation induced by the span class of
  $(\forgetterCX{\SfunctorcatX{\Sintegersnn}{\context}}{\adjnewfirstmorphI{\Gcounter}})_{\Gcounter\in\SYnumbers{2}}$, as asserted.
  \end{proof}

\begin{proof}[Proof of Theorem~\ref*{result:genrels_stretching_theorem}]
  \newcommand{\anymoneq}{\anyeq_{\mathrm{m}}}
  \newcommand{\anymoneqrepobj}{\mathcal{E}}
  \newcommand{\anymoneqrep}{\mathcal{e}}
  \newcommand{\anymoneqrepI}[1]{\anymoneqrep_{#1}}
  \newcommand{\monmediator}{\mathcal{h}}
  \newcommand{\monkp}{\mathcal{j}}
  \newcommand{\monkpI}[1]{\monkp_{#1}}
  \newcommand{\comediator}{\mathcal{f}}
  By Re\-mark~\ref{result:equivalent_definitions_of_system_of_monoid_relations}, if $\newrels$ is the $\themod$\-/stretching of $\Grels$, then in order to show that $(\inclusionfunctorC{\context}{1}(\inputobj),\newrels)$ is a presentation of $\ThlfunctorOC{\themod}{\context}(\Galias)$ it is enough to exhibit a regular epimorphism $\Sxfromto{\newregepi}{\freefunctorCX{\context}{\inputobj}}{\ThlfunctorOC{\themod}{\context}(\Galias)}$ of $\SmonfunctorcatX{\Sintegersnn}{\context}$ such that $\newrels$ generates the kernel relation of $\newpres\Seqpd\forgetterCX{\SfunctorcatX{\Sintegersnn}{\context}}{\newregepi}$ as a $\freefunctorCX{\context}{\inputobj}$\-/invariant equivalence on $\freeobj$ in $\SfunctorcatX{\Sintegersnn}{\context}$. By definition, this means showing that any $\freefunctorCX{\context}{\inputobj}$\-/invariant equivalence $\anyeq$ on $\freeobj$ which contains $\newrels$ also contains the kernel relation of $\newpres$. For any such $\anyeq$ there exists an equivalence $\anymoneq$ on $\freefunctorCX{\context}{\inputobj}$ in $\SmonfunctorcatX{\Sintegersnn}{\context}$ with $\SdirimgXX{\forgetterC{\SmonfunctorcatX{\Sintegersnn}{\context}}}{\anymoneq}=\anyeq$ by  Re\-marks~\ref{result:assumptions_carry_over_to_graded_objects} and \ref{result:equivalences_in_category_of_monoid_objects}. And, if $(\anymoneqrepI{\Gcounter})_{\Gcounter\in\SYnumbers{2}}$ is any representative of $\anymoneq$, if $\anymoneqrepobj$ is its common domain, and if $\anyeqrepobj\Seqpd \forgetterCX{\SfunctorcatX{\Sintegersnn}{\context}}{\anymoneqrepobj}$ and $\anyeqrepI{\Gcounter}\Seqpd \forgetterCX{\SfunctorcatX{\Sintegersnn}{\context}}{\anymoneqrepI{\Gcounter}}$ for any $\Gcounter\in\SYnumbers{2}$, then $(\anyeqrepI{\Gcounter})_{\Gcounter\in\SYnumbers{2}}$ has common domain $\anyeqrepobj$ and  represents $\anyeq$.   
Therefore, by Lem\-ma~\ref{result:genrels-final_lemma} there exists a morphism $\Hmedmorph$ of $\SfunctorcatX{\Sintegersnn}{\context}$ from $\forgetterCX{\SfunctorcatX{\Sintegersnn}{\context}}{\ThlfunctorOC{\themod}{\context}(\freemonoidfunctorCX{\SfunctorcatX{\Sintegersnn}{\context}}{\firstcoprod})}$ to $\anyeqrepobj$ such that for any $\Gcounter\in\SYnumbers{2}$
    \begin{IEEEeqnarray*}{rCl}
    \anyeqrepI{\Gcounter}\Scomposition \Hmedmorph&=&\forgetterCX{\SfunctorcatX{\Sintegersnn}{\context}}{\adjnewfirstmorphI{\Gcounter}}.
  \end{IEEEeqnarray*}
  \par
  Since $\SfunctorcatX{\Sintegersnn}{\context}$ is exact by Re\-mark~\ref{result:assumptions_carry_over_to_graded_objects} and since thus $\SmonfunctorcatX{\Sintegersnn}{\context}$ is Barr\-/exact by Re\-mark~\hyperref[result:category_of_monoid_objects-properties-regularity_and_barrexactness]{\ref*{result:category_of_monoid_objects-properties}~\ref*{result:category_of_monoid_objects-properties-regularity_and_barrexactness}} there is a regular epimorphism $\anyeqquomon$ of $\SmonfunctorcatX{\Sintegersnn}{\context}$ such that $(\anymoneqrepI{\Gcounter})_{\Gcounter\in\SYnumbers{2}}$ is a kernel pair of $\anyeqquomon$. In particular, the morphism $\anyeqquo\Seqpd \forgetterCX{\SfunctorcatX{\Sintegersnn}{\context}}{\anyeqquomon}$ satisfies $\anyeqquo\Scomposition \anyeqrepI{1}=\anyeqquo\Scomposition \anyeqrepI{2}$. 
Since $\forgetterC{\SfunctorcatX{\Sintegersnn}{\context}}$ is faithful the fact
  \begin{IEEEeqnarray*}{rCl}
      \anyeqquo\Scomposition \forgetterCX{\SfunctorcatX{\Sintegersnn}{\context}}{\adjnewfirstmorphI{1}}
    &=&   \anyeqquo\Scomposition \anyeqrepI{1}\Scomposition \Hmedmorph\\
    &=&   \anyeqquo\Scomposition \anyeqrepI{2}\Scomposition \Hmedmorph\\
    &=&   \anyeqquo\Scomposition \forgetterCX{\SfunctorcatX{\Sintegersnn}{\context}}{\adjnewfirstmorphI{2}}.
  \end{IEEEeqnarray*}
proves $\anyeqquomon\Scomposition\adjnewfirstmorphI{1}=\anyeqquomon\Scomposition\adjnewfirstmorphI{2}$. Thus, the fact that $\newregepi$ is a coequalizer of 
$(\adjnewfirstmorphI{\Gcounter})_{\Gcounter\in\SYnumbers{2}}$ in $\SmonfunctorcatX{\Sintegersnn}{\context}$ by Lem\-ma~\ref{result:genrels_coequalizer_lemma} requires the existence of a morphism $\monmediator$ of $\SmonfunctorcatX{\Sintegersnn}{\context}$ with $\anyeqquomon=\monmediator\Scomposition\newregepi$.
\par
And, this already proves that $\anyeq$ contains the kernel relation of $\newpres$. Indeed, since $\SfunctorcatX{\Sintegersnn}{\context}$ has pullbacks by Re\-marks~\ref{result:assumptions_carry_over_to_graded_objects} and \hyperref[result:category_of_monoid_objects-properties-regularity_and_barrexactness]{\ref*{result:category_of_monoid_objects-properties}~\ref*{result:category_of_monoid_objects-properties-regularity_and_barrexactness}} there exists a kernel pair $(\monkpI{\Gcounter})_{\Gcounter\in\SYnumbers{2}}$ of $\newregepi$
  in $\SfunctorcatX{\Sintegersnn}{\context}$. It satisfies   $\newregepi\Scomposition \monkpI{1}=\newregepi\Scomposition \monkpI{2}$ and thus $\anyeqquomon\Scomposition \monkpI{1}=\monmediator\Scomposition\newregepi\Scomposition \monkpI{1}=\monmediator\Scomposition\newregepi\Scomposition \monkpI{2}=\anyeqquomon\Scomposition \monkpI{2}$. Since $\anyeqquomon$ is a coequalizer of $(\anymoneqrepI{\Gcounter})_{\Gcounter\in\SYnumbers{2}}$ there must then be some morphism $\comediator$ of $\SfunctorcatX{\Sintegersnn}{\context}$ with $\monkpI{\Gcounter}=\anymoneqrepI{\Gcounter}\Scomposition\comediator$. Because $(\forgetterCX{\SfunctorcatX{\Sintegersnn}{\context}}{\monkpI{\Gcounter}})_{\Gcounter\in\SYnumbers{2}}$ is a kernel pair of $\newpres$ by Re\-marks~\ref{result:assumptions_carry_over_to_graded_objects} and \hyperref[result:category_of_monoid_objects-properties-forgetter_creates_limits]{\ref*{result:category_of_monoid_objects-properties}~\ref*{result:category_of_monoid_objects-properties-forgetter_creates_limits}} this shows that $\anyeq$ contains the kernel relation of $\newpres$. Hence, $(\inclusionfunctorC{\context}{1}(\inputobj),\newrels)$ is a presentation of $\ThlfunctorOC{\themod}{\context}(\Galias)$.
\end{proof}

}

}

{
  \newcommand{\Galias}{\mathcal{A}}
  \newcommand{\Gobj}{A}
  \newcommand{\GobjX}[1]{\Gobj_{#1}}
  \newcommand{\Gmult}{m}
  \newcommand{\GmultXX}[2]{\Gmult_{#1,#2}}
  \newcommand{\GmultXZ}[2]{\Gmult^{(#1)}_{#2}}
  \newcommand{\Gunit}{e}
  \newcommand{\GunitX}[1]{\Gunit_{#1}}
      \newcommand{\newobj}{\Gobj'}
      \newcommand{\newobjX}[1]{\newobj_{#1}}
      \newcommand{\newmult}{\Gmult'}
      \newcommand{\newmultX}[1]{\newmult_{#1}}
      \newcommand{\newmultXX}[2]{\newmult_{#1,#2}}
      \newcommand{\newunit}{\Gunit'}
      \newcommand{\newunitX}[1]{\newunit_{#1}}

      \newcommand{\thedim}{n}
      \newcommand{\Gcompspace}{X}
      \newcommand{\circlegroup}{\mathbb{T}}
\section{Outlook}
\label{division:concluding_remarks}
This article defined a lax pseudoaction $\Thlfunctor$ of multiplicative $\Sintegersp$ on the $2$\-/functor $\SmonfunctorcatX{\Sintegersnn}{\hspace{2pt}{\cdot}\hspace{2pt}}$ which sends any symmetric monoidal category to its category of $\Sintegersnn$\-/graded monoid objects. In a sense, $\Thlfunctor$ describes how Banica and Bichon's liberation functors from \cite[Definition~6.9]{BanicaBichon2017b} affect the holomorphic polynomial hulls of $\circlegroup$\-/invariant nc spaces. 
\par
There are many different ways in which the work in this article could be continued.
Several natural questions about $\Thlfunctor$ itself have not yet been addressed (see Sec\-tion~\ref{division:concluding_remarks-holomorphic_and_invariant}). But one may also vary any or all of the three initial parameters determining $\Thlfunctor$: For example, one may keep the restriction to holomorphic polynomials but allow nc spaces which are not $\circlegroup$\-/invariant (Sec\-tion~\ref{division:concluding_remarks-holomorphic_and_noninvariant}). Then, there is the opposite possibility of sticking with $\circlegroup$\-/invariant spaces but considering more complicated functions than holomorphic polynomials (Sec\-tion~\ref{division:concluding_remarks-nonholomorphic_and_invariant}). Of course, the general case where both restrictions are relaxed simultaneously is still very much open (Sec\-tion~\ref{division:concluding_remarks-nonholomorphic_and_noninvariant}). Beyond that, there are also other liberation functors which one might subject to the same treatment as Banica and Bichon's operation (Sec\-tion~\ref{division:concluding_remarks-other_liberation_functors}).

\subsection{\texorpdfstring{Holomorphic polynomials on $\mathbb{T}$-invariant spaces}{Holomorphic polynomials on T-invariant spaces}}
\label{division:concluding_remarks-holomorphic_and_invariant}
As shown, if attention is confined to $\circlegroup$\-/invariant spaces and if only holomorphic polynomials are considered, Banica and Bichon's functors can be defined in a fairly general setting. Namely, the definition of $\Thlfunctor$ interprets them as a pseudo\-/action of $\Sintegersp$ on $\Sintegersnn$\-/graded monoid objects in symmetric monoidal categories. Choosing this exact level of generality was a practical compromise. There are still things to be said in more specialized contexts (see Sec\-tion~\ref{division:concluding_remarks-holomorphic_and_invariant-application_to_examples}) as well as in more general ones (Sec\-tion~\ref{division:concluding_remarks-holomorphic_and_invariant-higher_versions}).
\subsubsection{Remaining questions}
\label{division:concluding_remarks-holomorphic_and_invariant-application_to_examples}
With a few exceptions, the focus in this article has been on those properties of $\ThlfunctorO{\context}$ which hold in absolutely any symmetric monoidal category $\context$. Consequently, hardly anything is known about  $\ThlfunctorO{\context}$ in more specialized contexts $\context$, which have special properties or extra structure. Questions which arise there include the following examples.
\begin{itemize}
\item The construction $\ThlfunctorC{\context}$ has been shown to leave $\Sintegersnn$\-/graded monoid objects in $\context$ which are freely generated in degree $1$ essentially invariant (The\-o\-rem~\ref{result:free_monoids-subcategory_of-fixed_points}). As a consequence, it is possible to describe $\ThlfunctorC{\context}$ as \enquote{stretching} the relations of regular quotients  of such $\Sintegersnn$\-/graded monoid objects (The\-o\-rem~\ref{result:genrels_stretching_theorem}). But if $\context$ has countable coproducts preserved by $\Smonoidalproduct$ in each variable, then the monoidal category $\SfunctorcatX{\Sintegersnn}{\context}$ of $\Sintegersnn$\-/graded $\context$\-/objects admits a free monoid functor $\Sxfromto{\freemonoidfunctorC{\SfunctorcatX{\Sintegersnn}{\context}}}{\SfunctorcatX{\Sintegersnn}{\context}}{\SmonfunctorcatX{\Sintegersnn}{\context}}$. How does $\ThlfunctorC{\context}$ affect $\Sintegersnn$\-/graded monoid objects that are freely generated in, say, a single degree $N\geq 2$, or even \emph{freely generated in arbitrary degrees}?  How can the effect on regular quotients of such free $\Sintegersnn$\-/graded monoid objects be expressed in terms of generators and relations? 
  
\item
  {
    In certain symmetric monoidal categories $\context$, there are further and often more interesting ways in which already an ungraded monoid object in $\context$ can be \enquote{free}. For example, in the cartesian monoidal category $\Scatcat$ of small categories monoid objects correspond to small strict monoidal categories. Since $\Scatcat$ is cocomplete and closed monoidal, the strong monoidal free monoid object functor $\Sxfromto{\freemonoidfunctorC{\Scatcat}}{\Scatcat}{\SmonfunctorcatX{\Sterminalmoncat}{\Scatcat}}$ exists. Applying it to a category produces the free strict monoidal category over that category. That is not the kind of freeness one is usually interested in when studying strict monoidal categories. Furthermore, since $\Scatcat$ is  not regular, The\-o\-rem~\ref{result:genrels_stretching_theorem} does not even apply to it. Freeness defined around $\freemonoidfunctorC{\Scatcat}$ is simply less useful. Rather, when it comes to generators and relations of strict monoidal categories, \emph{free generation by a $1$\-/polygraph} or \emph{presentation by a $2$\-/polygraph} are more likely what one wants. (Polygraphs were introduced by Burroni in \cite{Burroni1993}. See \cite{AraBurroniGuiraudMalbosMetayerMimram2025} for a recent monograph.) If such a strict monoidal category is $\Sintegersnn$\-/graded, how does $\ThlfunctorC{\Scatcat}$ transform its generators and any potential relations? What are the polygraphic analogs of The\-o\-rem~\ref{result:free_monoids-subcategory_of-fixed_points} and \ref{result:genrels_stretching_theorem}? Can corresponding results be obtained if $\Scatcat$ is replaced by the category $\Senrcat{\context}$ of small categories enriched over a symmetric monoidal category $\context$, equipped with its usual symmetric monoidal category structure?
}
  
  \item
    {
    \newcommand{\Gcomult}{\Delta}
    \newcommand{\GcomultXX}[2]{\Gcomult_{#1,#2}}
    \newcommand{\Gcounit}{\varepsilon}
    \newcommand{\GcounitX}[1]{\Gcounit_{#1}}
    \newcommand{\indeg}{j}
    \newcommand{\indegI}[1]{\indeg_{#1}}
    \newcommand{\middeg}{k}
    \newcommand{\middegI}[1]{\middeg_{#1}}
    \newcommand{\outdeg}{\ell}
    \newcommand{\outdegI}[1]{\outdeg_{#1}}
    An $\Sintegersnn$\-/graded comonoid object in $\context$ can always be defined as an oplax monoidal functor $\Sfromto{\Sintegersnn}{\context}$, in complete analogy to the abstract definition of $\Sintegersnn$\-/graded monoid objects in $\context$. Since $\Sintegersnn$ is discrete this is the same thing as a lax monoidal functor $\Sfromto{\Sintegersnn}{\context\SoppositeP}$. Hence, $\ThlfunctorC{\context\SoppositeP}$ defines an action of $\Sintegersp$ on the category of $\Sintegersnn$\-/graded comonoid objects in $\context$. If $\context$ is enriched over commutative monoid objects, it makes sense to define  \emph{$\Sintegersnn$\-/graded bimonoid objects} as objects $\Gobj$  equipped with both an $\Sintegersnn$\-/graded monoid structure $\Gmult$ and an $\Sintegersnn$\-/graded comonoid structure $\Gcomult$ which satisfy for any elements $\indegI{1},\indegI{2},\outdegI{1},\outdegI{2}$ of $\Sintegersnn$
    \begin{IEEEeqnarray*}{rCl}
      \IEEEeqnarraymulticol{3}{l}{
        \GcomultXX{\outdegI{1}}{\outdegI{2}}\Scomposition \GmultXX{\indegI{1}}{\indegI{2}}
      }\\
      \hspace{3em}      &=&\sum_{\substack{(\middegI{1},\middegI{2},\middegI{3},\middegI{4})\in\Sintegersnn^{\Ssetmonoidalproduct 4}\\ \indegI{1}=\middegI{1}+\middegI{2}\\ \indegI{2}=\middegI{3}+\middegI{4}\\ \outdegI{1}=\middegI{1}+\middegI{3} \\ \outdegI{2}=\middegI{2}+\middegI{4} }} (\GmultXX{\middegI{1}}{\middegI{3}}\Smonoidalproduct\GmultXX{\middegI{2}}{\middegI{4}})
      \\[-4em]
      &&\hspace{8em}{}\Scomposition \SbraidingM{\GobjX{\middegI{1}},\GobjX{\middegI{2}},\GobjX{\middegI{3}},\GobjX{\middegI{4}}}{\Punshuffle{2}{2}}
      \\
      &&\hspace{11em}{}\Scomposition (\GcomultXX{\middegI{1}}{\middegI{2}}\Smonoidalproduct\GcomultXX{\middegI{3}}{\middegI{4}})
      \\[0em]
    \end{IEEEeqnarray*}
    and $\GcounitX{0}\Scomposition \GunitX{0}=\SidentityO{\Smonoidalunit}$, where $\GunitX{0}$ and $\GcounitX{0}$ are the $0$\-/components of the  unit and counit, respectively. For any $\themod\in\Sintegersp$  what is the relationship between $\ThlfunctorOC{\themod}{\context}(\Gobj,\Gmult)$ and  $\ThlfunctorOC{\themod}{\context\SoppositeP}(\Gobj,\Gcomult)$? Do they also form an $\Sintegersnn$\-/graded bimonoid object in $\context$? If not, what else? What becomes of a potential antipode of $(\Gobj,\Gmult,\Gcomult)$?
  }
\item
  {
    \newcommand{\anyobj}{X}
    \newcommand{\freecommfunctor}{\mathbf{s}}
    \newcommand{\freecommfunctorC}[1]{\freecommfunctor_{#1}}
    \newcommand{\freecommfunctorCX}[2]{\freecommfunctor_{#1}(#2)}
    In a sense, the analysis of $\Thlfunctor$ in this article was biased in favor of not necessarily commutative $\Sintegersnn$\-/graded monoid objects with much attention paid to (not necessarily commutative)  $\Sintegersnn$\-/graded monoid objects freely generated in degree $1$. In comparison, the effect of $\Thlfunctor$ on commutative $\Sintegersnn$\-/graded monoid objects has hardly been studied at all. Here, too, a natural starting point would be an analysis of how \emph{commutative $\Sintegersnn$\-/graded monoid objects freely generated in degree $1$} are affected by $\Thlfunctor$.  Such objects do not exist in every symmetric monoidal category $\context$. Instead, they demand a certain level of cocompleteness. A commutative analog $\freecommfunctorC{\context}$ of $\freefunctorC{\context}$ needs to send any object $\anyobj$ of $\context$ to an $\Sintegersnn$\-/graded monoid object $\freecommfunctorCX{\context}{\anyobj}$ whose $\Glength$\-/component is a coequalizer of $(\SbraidingM{\anyobj,\ldots,\anyobj}{\Gperm})_{\Gperm\in\Ssymgrp{\Glength}}$ in $\context$ for each $\Glength\in\Sintegersnn$, equipped with the multiplication descended from that of  $\freefunctorCX{\context}{\anyobj}$. 
    How would such  $\Sintegersnn$\-/graded monoid objects  change under  $\ThlfunctorO{\context}$?
    }
  \end{itemize}
At least some of these questions I am planning to address in a future article.
\subsubsection{Higher versions}
\label{division:concluding_remarks-holomorphic_and_invariant-higher_versions}
{
  \newcommand{\Gass}{a}
  \newcommand{\GassXXX}[3]{\Gass_{#1,#2,#3}}
  \newcommand{\GassXXXOOO}[6]{(\GassXXX{#1}{#2}{#3})_{#4,#5,#6}}  
  \newcommand{\Glun}{l}
  \newcommand{\GlunX}[1]{\Glun_{#1}}
  \newcommand{\GlunXO}[2]{(\GlunX{#1})_{#2}}  
  \newcommand{\Grun}{r}
  \newcommand{\GrunX}[1]{\Grun_{#1}}
  \newcommand{\GrunXO}[2]{(\GrunX{#1})_{#2}}    
  \newcommand{\newass}{\Gass'}
  \newcommand{\newassXXX}[3]{\newass_{#1,#2,#3}}
  \newcommand{\newassXXXOOO}[6]{(\newassXXX{#1}{#2}{#3})_{#4,#5,#6}}
  \newcommand{\newlun}{\Glun'}
  \newcommand{\newlunX}[1]{\newlun_{#1}}
  \newcommand{\newlunXO}[2]{(\newlunX{#1})_{#2}}
  \newcommand{\newrun}{\Grun'}
  \newcommand{\newrunX}[1]{\newrun_{#1}}
  \newcommand{\newrunXO}[2]{(\newrunX{#1})_{#2}}
  \newcommand{\Dobj}{X}
  \newcommand{\DobjX}[1]{\Dobj_{#1}}
  \newcommand{\DobjIX}[2]{\Dobj^{#1}_{#2}}
The way it was defined in this article,  $\Thlfunctor$ is, ca\-te\-go\-ri\-cal\-ly speaking,  a $0.5$\-/di\-men\-sio\-nal operation. From a $\Ssetcat$\-/en\-rich\-ed perspective, the pri\-mary con\-struc\-tion is $\ThlfunctorC{\Ssetcat}$ act\-ing on  $\Sintegersnn$\-/gra\-ded mo\-noids. In the pe\-rio\-dic table of $k$\-/tup\-ly mo\-noi\-dal $n$\-/ca\-te\-go\-ries, mo\-noids are in the $n=0$ column. As explained in Sec\-tion~\ref{division:examples-small_categories}, in the form of $\ThlfunctorC{\Scatcat}$ the construction can also be applied to $\Sintegersnn$\-/graded mo\-noid objects in the cartesian mo\-noi\-dal category $\Scatcat$ of categories. Those are indeed mo\-noi\-dal categories, which would put them into the $n=1$ column. But $\Sintegersnn$\-/graded mo\-noid objects in $\Scatcat$ are necessarily strict mo\-noi\-dal categories. 
Thus, as it stands now, $\Thlfunctor$ is formally not quite an operation on mo\-noi\-dal $1$\-/categories, it is only $0.5$\-/dimensional.
But this restriction is probably not necessary. I believe it should be perfectly possible to extend the definition $\ThlfunctorC{\Scatcat}$ to  $\Sintegersnn$\-/graded  non\-/strict mo\-noi\-dal categories, as sketched in the following.
\par
For any symmetric mo\-noi\-dal category $\context$ an $\Sintegersnn$\-/graded mo\-noi\-dal $\context$\-/enriched category $\Galias$ is the same thing as a (normal) lax mo\-noi\-dal pseudofunctor $\Sfromto{\Sintegersnn}{\Senrcat{\context}}$, where $\Sintegersnn$ is seen as a discrete  mo\-noi\-dal $2$\-/category and where $\Senrcat{\context}$ is the mo\-noi\-dal $2$\-/category of $\context$\-/enriched categories. 
Such an $\Galias$ encompasses first a family $\Gobj$ of $\context$\-/enriched categories $\GobjX{\Glength}$ indexed by all $\Glength\in\Sintegersnn$. Furthermore, there is for any elements $\GlengthI{1},\GlengthI{2}$ of $\Sintegersnn$ a $\context$\-/enriched functor $\Sxfromto{\GmultXX{\GlengthI{1}}{\GlengthI{2}}}{\GobjX{\GlengthI{1}}\Ssetmonoidalproduct\GobjX{\GlengthI{2}}}{\GobjX{\GlengthI{1}+\GlengthI{2}}}$, where $\Ssetmonoidalproduct$ is the mo\-noi\-dal product of $\Senrcat{\context}$, as well as a $\context$\-/enriched functor $\Sxfromto{\GunitX{0}}{\Ssetmonoidalunit}{\GobjX{0}}$, where $\Ssetmonoidalunit$ is the mo\-noi\-dal unit of $\Senrcat{\context}$. So far, this is the same structure as  an $\Sintegersnn$\-/graded monoid object in the underlying mo\-noi\-dal $1$\-/category of $\Senrcat{\context}$ (but with different axioms). For a general $\Sintegersnn$\-/graded mo\-noi\-dal $\context$\-/category, $\Gmult$ is not strictly associative and $\GunitX{0}$ not strictly unital. For simplicity, let $\context$  be strict mo\-noi\-dal. This also makes $\Senrcat{\context}$ a strict mo\-noi\-dal $2$-category. Then, in addition to $\Gmult$ and $\GunitX{0}$, the structure of $\Galias$ also comprises $\context$\-/en\-rich\-ed na\-tu\-ral i\-so\-mor\-phisms $\Stwoxfromto{\GassXXX{\GlengthI{1}}{\GlengthI{2}}{\GlengthI{3}}}{\GmultXX{\GlengthI{1}+\GlengthI{2}}{\GlengthI{3}}\Scomposition (\GmultXX{\GlengthI{1}}{\GlengthI{2}}\Ssetmonoidalproduct\SidentityO{\GobjX{\GlengthI{3}}})}{\GmultXX{\GlengthI{1}}{\GlengthI{2}+\GlengthI{3}}\Scomposition (\SidentityO{\GobjX{\GlengthI{3}}}\Ssetmonoidalproduct\GmultXX{\GlengthI{1}}{\GlengthI{2}})}$ for any three elements $\GlengthI{1},\GlengthI{2},\GlengthI{3}$ of $\Sintegersnn$, the \emph{component cocomponents of the associators},  as well as  $\Stwoxfromto{\GlunX{\Glength}}{\GmultXX{0}{\Glength}\Scomposition(\GunitX{0}\Ssetmonoidalproduct\SidentityO{\GobjX{\Glength}})}{\SidentityO{\GobjX{\Glength}}}$ and $\Stwoxfromto{\GrunX{\Glength}}{\GmultXX{\Glength}{0}\Scomposition(\SidentityO{\GobjX{\Glength}}\Ssetmonoidalproduct\GunitX{0})}{\SidentityO{\GobjX{\Glength}}}$ for any $\Glength\in\Sintegersnn$, the \emph{components of the left} respectively \emph{right unitors}. These need to satisfy certain pentagon and triangle equations.
\par
For any $\themod\in\Sintegersp$ the $\Sintegersnn$\-/graded mo\-noi\-dal $\context$\-/enriched category  $\ThlfunctorOC{\themod}{\Senrcat{\context}}(\Galias)$ could then be constructed as follows. The homogeneous components of $\ThlfunctorOC{\themod}{\Senrcat{\context}}(\Galias)$, i.e., the underlying $\context$\-/enriched categories 
would be defined in exactly the same way as they would be if $\Galias$ was strict. The same goes for the component cocomponents of the multiplication (the $\context$\-/enriched mo\-noi\-dal product functors) 
and the $0$\-/component of the unit (the $\context$\-/enriched mo\-noi\-dal unit functor). 
What is left to specify are the associator $\newass$ and unitors $\newlun$ and $\newrun$. Since $\context$ is strict mo\-noi\-dal, this comes down to declaring that for any three elements $\GlengthI{1},\GlengthI{2},\GlengthI{3}$ of $\Sintegersnn$  the associator component cocomponent should be the $\context$\-/enriched natural isomorphism with component 
\begin{IEEEeqnarray*}{rCl}
  \IEEEeqnarraymulticol{3}{l}{    \newassXXXOOO{\GlengthI{1}}{\GlengthI{2}}{\GlengthI{3}}{(\DobjIX{1}{1},\ldots,\DobjIX{1}{\themod})}{(\DobjIX{2}{1},\ldots,\DobjIX{2}{\themod})}{(\DobjIX{3}{1},\ldots,\DobjIX{3}{\themod})}
  }\\
\hspace{.2em}  &\Seqpd &\bigotimes_{\Glayer=1}^{\themod} \GassXXXOOO{\TllX{\themod}{\GlengthI{1}}{\Glayer}}{\TllX{\themod}{\GlengthI{2}}{\TlayerX{\Glayer-\GlengthI{1}}}}{\TllX{\themod}{\GlengthI{3}}{\TlayerX{\Glayer-\GlengthI{1}-\GlengthI{2}}}}{\DobjIX{1}{\Glayer}}{\DobjIX{2}{\TlayerX{\Glayer-\GlengthI{1}}}}{\DobjIX{3}{\TlayerX{\Glayer-\GlengthI{1}-\GlengthI{2}}}}
\end{IEEEeqnarray*}
for any objects $\DobjIX{1}{1},\ldots,\DobjIX{1}{\themod},\DobjIX{2}{1},\ldots,\DobjIX{2}{\themod},\DobjIX{3}{1},\ldots,\DobjIX{3}{\themod}$ where $\DobjIX{\Gcounter}{\Glayer}$ belongs to $\GobjX{\TllX{\themod}{\GlengthI{\Gcounter}}{\Glayer}}$ for any $\Gcounter\in\SYnumbers{3}$ and $\Glayer\in \Tcg$. Similarly, if $\Glength\in\Sintegersnn$ and if $\DobjX{\Glayer}$ is an object of $\GobjX{\TllX{\themod}{\Glength}{\Glayer}}$ for each $\Glayer\in \Tcg$, then one would define
\begin{IEEEeqnarray*}{rCl}
  \newlunXO{\Glength}{\DobjX{1},\ldots,\DobjX{\themod}}\Seqpd \bigotimes_{\Glayer=1}^{\themod}\GlunXO{\TllX{\themod}{\Glength}{\Glayer}}{\DobjX{\Glayer}} \hspace{1em}\Stand\hspace{1em}  \newrunXO{\Glength}{\DobjX{1},\ldots,\DobjX{\themod}}\Seqpd \bigotimes_{\Glayer=1}^{\themod}\GrunXO{\TllX{\themod}{\Glength}{\Glayer}}{\DobjX{\Glayer}}.
\end{IEEEeqnarray*}
In particular, the symmetries $\Sbraiding$ of $\context$ are never used in the definitions of $\newass,\newlun,\newrun$. They only appear in the multiplication component cocomponents of  $\ThlfunctorOC{\themod}{\Senrcat{\context}}(\Galias)$.
\par
I conjecture, this definition  would produce an action $\ThlfunctorC{\Senrcat{\context}}$ of $\Sintegersp$ on  $\Sintegersnn$\-/graded (not necessarily strict) mo\-noi\-dal $\context$\-/enriched categories. Restricting to strict ones should recover the $0.5$\-/dimensional version of $\ThlfunctorC{\Senrcat{\context}}$.
Maybe  it is possible to go further and turn $\Thlfunctor$ into an operation on $\Sintegersnn$\-/graded mo\-noi\-dal $n$\-/categories enriched over $\context$ for any $n\in\Sintegersnn$. If so, how would $\Thlfunctor$ affect $k$\-/tuply monoidal $n$\-/categories for different $k\in\{0,\ldots,n\}$? For example, what are the higher analogs of Proposition~\ref{result:commutative_monoids-subcategory-lax_fixed_points}? 
}

\subsection{Holomorphic polynomials on arbitrary spaces}
\label{division:concluding_remarks-holomorphic_and_noninvariant}
Understanding Banica and Bichon's operation $\Gcompspace\mapsto \Gcompspace^{\{\themod\}}$ for general closed nc subspaces $\Gcompspace$ of $S^{\thedim-1}_{\Scomps,+}$, even just on the level of nc holomorphic polynomial hulls, seems very difficult to me. There is an algorithmic method of approaching the problem (see Sec\-tion~\ref{division:concluding_remarks-holomorphic_and_noninvariant-algorithmic_approach}). The construction is also more difficult to generalize than for $\circlegroup$\-/invariant $\Gcompspace$ (Sec\-tion~\ref{division:concluding_remarks-holomorphic_and_noninvariant-generalizations}). In one special case, though, a clear way forward presents itself (Sec\-tion~\ref{division:concluding_remarks-holomorphic_and_noninvariant-special_case_of_pros}). 
\subsubsection{Algorithmic approach}
\label{division:concluding_remarks-holomorphic_and_noninvariant-algorithmic_approach}
{
  \newcommand{\Grels}{R}
  \newcommand{\temprels}{\Grels^{\wr}}
  \newcommand{\newrels}{\Grels'}
  \newcommand{\Grel}{r}
  \newcommand{\Gunknown}[2]{z_{#1\vert #2}}
  \newcommand{\newgen}[1]{z'_{#1}}
  \newcommand{\Ggens}{Z^{\wr}}
  \newcommand{\grbas}{B^{\wr}}
  If a presentation of $\mathcal{H}(\Gcompspace)$ is known, there is a general algorithm for finding not just a presentation but a linear basis of $\mathcal{H}(\Gcompspace^{\{\themod\}})$ for any $\themod\in\Sintegersp$, explained in the following.
  \par
  Suppose the set $\Grels$ of non\-/com\-mu\-ta\-ti\-ve polynomials in the holomorphic variables $z_1,\ldots,z_{\thedim}$ is such that $\mathcal{H}(\Gcompspace)$ is given by the quotient algebra 
  of the free algebra $\Scomps\langle z_1,\ldots,z_{\thedim}\rangle$ by the ideal generated by  $\Grels$.   The first objective is to find a set $\newrels$ of non\-/commutative polynomials in the variables $\newgen{1},\ldots,\newgen{\thedim}$ such that   $\Scomps\langle \newgen{1},\ldots,\newgen{\thedim}\rangle$ modulo the ideal generated by $\newrels$ is  $\mathcal{H}(\Gcompspace^{\{\themod\}})$.
  \par
  To this end, let $\Ggens$ be the set of $1+\themod\thedim$ generators $\tau$ and $\Gunknown{\Glayer}{\anyind}$, where $(\Glayer,\anyind)\in\Tcg\Ssetmonoidalproduct\SYnumbers{\thedim}$. In the free algebra $\Scomps \langle\Ggens\cup\{\newgen{1},\ldots,\newgen{\thedim}\} \rangle$ one considers the union $\temprels$ of five subsets. 
  The first part is the set of all relations $\Grel(\Gunknown{\Glayer}{1},\ldots,\Gunknown{\Glayer}{\thedim})$ for any $\Grel\in\Grels$ and any $\Glayer\in \Tcg$. Dividing by these relations would make $\Gunknown{\Glayer}{1},\ldots,\Gunknown{\Glayer}{\thedim}$ generate a copy of $\mathcal{H}(\Gcompspace)$ for each $\Glayer\in\Tcg$. The second part comprises  the single relation $\tau^\themod-1$, which would turn the subalgebra generated by $\tau$ into the group algebra $\Scomps[\Scyclicgroup{\themod}]$. The third part consists of the commutator relations $[\Gunknown{\GlayerI{1}}{\anyindX{1}},\Gunknown{\GlayerI{2}}{\anyindX{2}}]$, where $\GlayerI{1},\GlayerI{2}$ are any two elements of $\Tcg$ with $\GlayerI{1}\neq \GlayerI{2}$ and where $\anyindX{1},\anyindX{2}$ are arbitrary elements of $\SYnumbers{\thedim}$. These would let the $\themod$ copies of $\mathcal{H}(\Gcompspace)$ assemble into the tensor product $\mathcal{H}(\Gcompspace)^{\otimes \themod}$. The fourth part holds the relations $\tau\Gunknown{\Glayer}{\anyind}-\Gunknown{\TlayerX{\Glayer+1}}{\anyind}\tau$ for any $\Glayer\in\Tcg$ and any $\anyind\in\SYnumbers{\thedim}$, which would combine   $\mathcal{H}(\Gcompspace)^{\otimes\themod}$ and $\Scomps[\Scyclicgroup{\themod}]$ into the crossed product $\mathcal{H}(\Gcompspace)^{\otimes \themod}\rtimes\Scyclicgroup{\themod}$. The fifth and final part consists of the relations $\newgen{\anyind}-\Gunknown{1}{\anyind}\tau$ for any $\anyind\in\Tcg$. These would identify the subalgebra generated by $\newgen{1},\ldots,\newgen{\thedim}$ with $\mathcal{H}(\Gcompspace^{\{\themod\}})$.
  \par
  Now, one may choose any elimination order $\theorder$ in the sense of \cite{Nordbeck1998} for $\langle \Ggens\cup\{\newgen{1},\ldots,\newgen{\themod}\}\rangle$ with $\newgen{\anyind}\theorderstrX\tau$ and $\newgen{\anyind}\theorderstrX\Gunknown{\Glayer}{\Gind}$ for any elements $\anyind,\Gind$ of $\SYnumbers{\thedim}$ and any $\Glayer\in\Tcg$. Bergmann's algorithm (extracted from the proof of \cite[Theorem~1.2]{Bergman1978}; a linear version of Knuth\-/Bendix completion)  provides a way of computing the reduced Gröbner basis $\grbas$ of the ideal of $\Scomps \langle\Ggens\cup\{\newgen{1},\ldots,\newgen{\thedim}\} \rangle$  generated by $\temprels$ with respect to $\theorder$. By \cite[Corollary~2 in combination with the last paragraph of Section~4]{Nordbeck1998} then the intersection $\newrels\Seqpd\grbas\cap\Scomps\langle \newgen{1},\ldots,\newgen{\thedim}\rangle$ not only has the desired property of   $\mathcal{H}(\Gcompspace^{\{\themod\}})$ being isomorphic to the quotient of $\Scomps\langle \newgen{1},\ldots,\newgen{\thedim}\rangle$ by the ideal generated by $\newrels$ but it is also the reduced Gröbner basis of this ideal with respect to the restriction of $\theorder$ to $\langle \newgen{1},\ldots,\newgen{\thedim}\rangle$. Simultaneously, one obtains a linear basis of $\mathcal{H}(\Gcompspace^{\{\themod\}})$ in the form of the reduced words.
  \par
The question is:  Given that all but one of the five parts of $\temprels$ are independent of $\Grels$, is it possible to draw general conclusions about $\grbas$ and thus  $\newrels$? In other words, can the rule $\Grels\mapsto \newrels$ be made more explicit? 
}
\subsubsection{Generalizations}
\label{division:concluding_remarks-holomorphic_and_noninvariant-generalizations}
{
  \newcommand{\newgen}[1]{z'_{#1}}
  \newcommand{\Gpres}{\mathcal{p}}
  \newcommand{\Gepis}{\mathbf{E}}
  \newcommand{\Gmonos}{\mathbf{M}}
  \newcommand{\Gmonepis}{\mathbf{E}_{\mathrm{m}}}
  \newcommand{\Gmonmonos}{\mathbf{M}_{\mathrm{m}}}
  \newcommand{\newpres}{\Gpres'}
  \newcommand{\newalias}{\Galias'}  
  \newcommand{\wreathincl}{\mathcal{i}'}
  \newcommand{\inputobj}{Z}
  \newcommand{\GmultZ}[1]{m^{(#1)}}
  \newcommand{\wreathmult}{m^{\wr}}
  \newcommand{\wreathcoproj}[1]{\gamma^{\wr}_{#1}}
  The definition of $\ThlfunctorOC{\themod}{\context}$  was built on the fact that $\mathcal{H}(\Gcompspace^{\{\themod\}})$ could be expressed as a \enquote{twisted} tensor product of the homogeneous components of $\mathcal{H}(\Gcompspace)$ for $\circlegroup$\-/invariant  $\Gcompspace$. Since for general $\Gcompspace$ no such reformulation is available any attempt at generalization from $\SvectcatX{\Scomps}$ to other $\context$ must start from the definition of $\mathcal{H}(\Gcompspace^{\{\themod\}})$ as the complex subalgebra of $\mathcal{H}(\Gcompspace)^{\otimes\themod}\rtimes\Scyclicgroup{\themod}$ generated by $\newgen{1},\ldots,\newgen{\thedim}$, where $\newgen{\anyind}=z_{\anyind}\otimes 1^{\otimes (\themod-1)}\otimes \tau=z_{1\vert\anyind}\tau$ for any $\anyind\in\SYnumbers{\thedim}$.  This seems to demand much more of $\context$ than the definition of $\ThlfunctorOC{\themod}{\context}$ did.
  \par
Certainly, one requirement is that an analog of the construction $\mathcal{H}(\Gcompspace)\mapsto\mathcal{H}(\Gcompspace)^{\otimes \themod}\rtimes\Scyclicgroup{\themod}$ exist.  This is at least the case if $\context$ has finite coproducts and  $\otimes$ distributes over them. For any monoid object $\Galias=(\Gobj,\Gmult)$ in such a $\context$ one can define the crossed product $\Galias^{\Smonoidalproduct \themod}\rtimes \Scyclicgroup{\themod}$ by equipping a $\themod$\-/fold coproduct of $\Gobj^{\Smonoidalproduct \themod}$ (with coprojections $\Sxfromto{\wreathcoproj{\Glayer}}{\Gobj^{\Smonoidalproduct \themod}}{\forgetterCX{\context}{\Galias^{\Smonoidalproduct \themod}\rtimes \Scyclicgroup{\themod}}}$ for any $\Glayer\in\Tcg$) with the multiplication given by the unique morphism $\wreathmult$ of $\context$ with for any elements $\GlayerI{1},\GlayerI{2}$ of $\Tcg$
  \begin{IEEEeqnarray*}{rCl}
   \wreathmult\Scomposition (\wreathcoproj{\GlayerI{1}}\Smonoidalproduct \wreathcoproj{\GlayerI{2}})=\wreathcoproj{\TlayerX{\GlayerI{1}+\GlayerI{2}}}\Scomposition\Gmult^{\Smonoidalproduct \themod}\Scomposition\SbraidingM{\Gobj,\ldots,\Gobj}{\Punshuffle{2}{\themod}\Scomposition (\SidentityO{\themod}\Smonoidalproduct \Pcycle{\themod}{\GlayerI{1}})} .
 \end{IEEEeqnarray*}
 \par 
Since the definition of $\mathcal{H}(\Gcompspace^{\{\themod\}})$ refers to $z_1,\ldots,z_{\thedim}$ it seems necessary that one can speak about \enquote{generators} of monoid objects. Of course, as recalled in Sec\-tion~\ref{division:generators_and_relations_for_abstract_monoids}, this is possible  if $\context$ satisfies assumptions $\genrelsass$. However, important $\context$ like $\Scatcat$ do not (see Sec\-tion~\ref{division:concluding_remarks-holomorphic_and_invariant-application_to_examples}). Hence, in the present discussion, it might be a good idea to adopt weaker assumptions. For now, let the forgetful functor $\forgetterC{\context}$ from the category $\SmonfunctorcatX{\Sterminalmoncat}{\context}$ of monoid objects in $\context$ to $\context$ have a left adjoint $\freemonoidfunctorC{\context}$. (It is not assumed that $\context$ has countable coproducts and $\otimes$ distributes over them. After all, by \cite{Lack2010}, free monoid objects exist under much weaker premises.) Moreover, let $(\Gmonepis,\Gmonmonos)$ be any orthogonal factorization system of $\SmonfunctorcatX{\Sterminalmoncat}{\context}$. (While such a factorization system of $\SmonfunctorcatX{\Sterminalmoncat}{\context}$ might come from a factorization system $(\Gepis,\Gmonos)$ of $\context$, this is not assumed. Nor do $\SmonfunctorcatX{\Sterminalmoncat}{\context}$ or $\context$ have to be regular.) Under these assumptions one could try to expand the operation $\mathcal{H}(\Gcompspace)\mapsto \mathcal{H}(\Gcompspace^{\{\themod\}})$ to monoid objects $\Galias=(\Gobj,\Gmult)$ in $\context$ which are additionally equipped with a morphism $\Sxfromto{\Gpres}{\freemonoidfunctorCX{\context}{\inputobj}}{\Galias}$ of $\Gmonepis$ for some common object $\inputobj$.
  If $\Gunit$ is the unit of $\Galias$, and if  $\freemonoidcounitC{\context}$ and $\freemonoidunitC{\context}$ are the counit respectively unit of $\freemonoidfunctorC{\context}\dashv\forgetterC{\context}$, then
  \begin{IEEEeqnarray*}{rCl}
   \freemonoidcounitCX{\context}{\Galias^{\otimes \themod}\rtimes \Scyclicgroup{\themod}}\Scomposition\freemonoidfunctorCX{\context}{\wreathcoproj{1}\Scomposition(\SidentityO{\Gobj}\Smonoidalproduct \Gunit^{\Smonoidalproduct (\themod-1)})\Scomposition \forgetterCX{\context}{\Gpres}\Scomposition \freemonoidunitCX{\context}{\inputobj} } 
 \end{IEEEeqnarray*}
 is a morphism $\Sfromto{\freemonoidfunctorCX{\context}{\inputobj}}{\Galias^{\otimes\themod}\rtimes\Scyclicgroup{\themod}}$ of monoid objects in $\context$.
By assumption, there then exists a factorization of this morphism into a morphism $\Sxfromto{\newpres}{\freemonoidfunctorCX{\context}{\inputobj}}{\newalias}$ of $\Gmonepis$ followed by a morphism $\Sxfromto{\wreathincl}{\newalias}{\Galias^{\otimes\themod}\rtimes\Scyclicgroup{\themod}}$ of $\Gmonmonos$ for some monoid object $\newalias$ in $\context$. Up to unique isomorphism, this defines an operation $(\Galias,\Gpres)\mapsto (\newalias,\newpres)$ which is exactly  $\mathcal{H}(\Gcompspace)\mapsto \mathcal{H}(\Gcompspace^{\{\themod\}})$ if $\context$ is $\SvectcatX{\Scomps}$, if $\Gmonepis$ are the surjective algebra morphisms, if $\Gmonmonos$ are the injective algebra morphisms, and if the vector space $\inputobj$ has dimension $\thedim$. Thus, once the  $\SvectcatX{\Scomps}$ case is better un\-der\-stood, one might ask which results carry over to other $\context$.
}

\subsubsection{Special case of PROs}
\label{division:concluding_remarks-holomorphic_and_noninvariant-special_case_of_pros}
{
  \newcommand{\inputobj}{Z}
  \newcommand{\Gepis}{\mathbf{E}}
  \newcommand{\Gmonos}{\mathbf{M}}
  \newcommand{\Gmonepis}{\mathbf{E}_{\mathrm{m}}}
  \newcommand{\Gmonmonos}{\mathbf{M}_{\mathrm{m}}}
  \newcommand{\Gpres}{\mathcal{p}}
  \newcommand{\newpres}{\Gpres'}
  \newcommand{\newalias}{\Galias'}  
  Because of its relationship with $\ThlfunctorOC{\themod}{\Scatcat}$ one special case of the construction in the preceding section seems worth pointing out.
  \par
  Since  $\Scatcat$ has countable coproducts and its monoidal product $\Ssetmonoidalproduct$ distributes over them, not only do crossed products with $\Scyclicgroup{\themod}$ make sense in $\Scatcat$ but also does $\Scatcat$ have a free monoid objects functor $\freemonoidfunctorC{\Scatcat}$ which can be defined as in Sec\-tion~\ref{division:generators_and_relations_for_abstract_monoids-free_monoid_adjunction}. Moreover, if $\Gmonepis$ and $\Gmonmonos$ are the categories of strict monoidal functors which are bijective on objects respectively full and faithful, then $(\Gmonepis,\Gmonmonos)$ forms an orthogonal factorization system. (Since the monad induced by  $\freemonoidfunctorC{\Scatcat}\dashv\forgetterC{\Scatcat}$ on $\Scatcat$ preserves bijective\-/on\-/objects functors, the so\-/called bo\-/ff\-/factorization system $(\Gepis,\Gmonos)$ of $\Scatcat$ lifts to the Eilenberg\-/Moore category $\SmonfunctorcatX{\Sterminalmoncat}{\Scatcat}$ of $\forgetterC{\Scatcat}\Scomposition\freemonoidfunctorC{\Scatcat}$ by \cite[Lemma~3.6]{Wissmann2022}.)
  \par
  Furthermore, if $\inputobj$ is the terminal category, i.e., the monoidal unit $\Ssetmonoidalunit$ of $\Scatcat$, then $\freemonoidfunctorCX{\Scatcat}{\inputobj}$ is the discrete strict monoidal category $\Sintegersnn$. A monoid object  $\Galias$ in $\Scatcat$ equipped with a morphism $\Sxfromto{\Gpres}{\Sintegersnn}{\Galias}$ of $\Gmonepis$ is exactly the same thing as a PRO: a strict monoidal category whose object monoid is $\Sintegersnn$. Any PRO which consists exclusively of endomorphisms is canonically an $\Sintegersnn$\-/graded monoid object in $\Scatcat$. Sec\-tion~\ref{division:examples-small_categories} named    $\Sintegersnn$, the braid groupoid $\mathbf{B}$, and the symmetric groupoid $\mathbf{S}$ as examples of such PROs. But general PROs do have heteromorphisms, i.e., morphisms between distinct objects.
  The following examples and many others are listed in \cite[Appendix~C]{AraBurroniGuiraudMalbosMetayerMimram2025}.
        \begin{itemize}
        \item The \emph{augmented simplex category} $\Delta_+$ is the category of finite ordinals with ordinal sum as monoidal product, i.e, the  category of totally ordered finite sets and non\-/decreasing functions between them. Equivalently, it is the strict monoidal category freely generated by a monoid object (see \cite[p.175]{MacLane1978}). Each of the two $1$\-/generators is a heteromorphism. The multiplication is $\Sfromto{2}{0}$, the unit $\Sfromto{0}{1}$.
        \item By \cite[Example~3.13]{Lack2004}, removing the multiplication from the presentation of the previous example restricts $\Delta_+$ to the monoidal subcategory of \emph{non\-/decreasing injections}. Since the unit generator remains, heteromorphisms abound.
          \item Alternatively, also by \cite[Example~3.13]{Lack2004}, omitting the multiplication rather than the unit produces the monoidal subcategory of \emph{non\-/decreasing surjections}.
          \end{itemize}
    \newcommand{\anycat}{X}
    \newcommand{\anycatI}[1]{\anycat^{(i)}}
    \newcommand{\domcat}{\anycat}
    \newcommand{\codcat}{Y}
    \newcommand{\leftcat}{\anycat^1}
    \newcommand{\rightcat}{\anycat^2}
    \newcommand{\leftdomcat}{\domcat^1}
    \newcommand{\rightdomcat}{\domcat^2}
    \newcommand{\leftcodcat}{\codcat^1}
    \newcommand{\rightcodcat}{\codcat^2}
    \newcommand{\Eanyobj}{x}
    \newcommand{\Edomobj}{\Eanyobj}
    \newcommand{\Ecodobj}{y}
    \newcommand{\Eanymorph}{\varphi}
    \newcommand{\leftobj}{\anyobj^1}
    \newcommand{\rightobj}{\anyobj^2}
    \newcommand{\leftdomobj}{\domobj^1}
    \newcommand{\rightdomobj}{\domobj^2}
    \newcommand{\leftcodobj}{\codobj^1}
    \newcommand{\rightcodobj}{\codobj^2}
    \newcommand{\Eleftmorph}{\Eanymorph^1}
    \newcommand{\Erightmorph}{\Eanymorph^2}
    \newcommand{\anygrading}{|\cdot|}
    \newcommand{\anygradingX}[1]{|#1|}
    \newcommand{\grcat}{\mathsf{X}}
    \newcommand{\grcatX}[1]{\grcat_{#1}}
    \newcommand{\grcatI}[1]{\grcat^{#1}}
    \newcommand{\grcatIX}[2]{\grcat^{#1}_{#2}}
    \newcommand{\grmoncat}{A}
    \newcommand{\newmoncat}{\grmoncat'}
    \newcommand{\grmoncatmonprod}{\otimes}
    \newcommand{\grmoncatmonprodX}{\mathbin{\otimes}}
    \newcommand{\grmoncatmonunit}{\Smonoidalunit}
    \newcommand{\newmonprod}{\otimes'}
    \newcommand{\newmonprodX}{\mathbin{\otimes'}}
    \newcommand{\newmonunit}{\Smonoidalunit'}
    \newcommand{\newgrading}{\anygrading'}
    \newcommand{\newgradingX}[1]{\anygradingX{#1}'}
    \newcommand{\Enewobj}{\Eanyobj}
    \newcommand{\EnewobjX}[1]{\Enewobj_{#1}}
    \newcommand{\Enewleftobj}{\Eanyobj^1}
    \newcommand{\EnewleftobjX}[1]{\Enewleftobj_{#1}}
    \newcommand{\Enewrightobj}{\Eanyobj^2}
    \newcommand{\EnewrightobjX}[1]{\Enewrightobj_{#1}}
    \newcommand{\Enewdomobj}{\Edomobj}
    \newcommand{\EnewdomobjX}[1]{\Enewdomobj_{#1}}
    \newcommand{\Enewcodobj}{\Ecodobj}
    \newcommand{\EnewcodobjX}[1]{\Enewcodobj_{#1}}
    \newcommand{\Enewleftdomobj}{\Enewdomobj^1}
    \newcommand{\EnewleftdomobjX}[1]{\Enewleftdomobj_{#1}}
    \newcommand{\Enewleftcodobj}{\Enewcodobj^1}
    \newcommand{\EnewleftcodobjX}[1]{\Enewleftcodobj_{#1}}
    \newcommand{\Enewrightdomobj}{\Enewdomobj^2}
    \newcommand{\EnewrightdomobjX}[1]{\Enewrightdomobj_{#1}}
    \newcommand{\Enewrightcodobj}{\Enewcodobj^2}
    \newcommand{\EnewrightcodobjX}[1]{\Enewrightcodobj_{#1}}
    \newcommand{\Enewmorph}{\Eanymorph}
    \newcommand{\EnewmorphX}[1]{\Enewmorph_{#1}}
    \newcommand{\Enewleftmorph}{\Enewmorph^1}
    \newcommand{\EnewleftmorphX}[1]{\Enewleftmorph_{#1}}
    \newcommand{\Enewrightmorph}{\Enewmorph^2}
    \newcommand{\EnewrightmorphX}[1]{\Enewrightmorph_{#1}}
    \newcommand{\cursedcat}{X}
    \newcommand{\leftcursedcat}{\cursedcat^1}
    \newcommand{\rightcursedcat}{\cursedcat^2}
    \newcommand{\leftgrading}{|\cdot|^{1}}
    \newcommand{\leftgradingX}[1]{|#1|_{1}}
    \newcommand{\rightgrading}{|\cdot|^{2}}
    \newcommand{\rightgradingX}[1]{|#1|_{2}}
    \newcommand{\cursedmoncat}{A}
    \par
    Given any PRO $(\Galias,\Gpres)$, the new pair $(\newalias,\newpres)$ constructed in Sec\-tion~\ref{division:concluding_remarks-holomorphic_and_noninvariant-generalizations}  looks as follows.  It is a PRO too, i.e., its object monoid is $\Sintegersnn$. Importantly, for any elements $\Glength,\Glengthalt$ of $\Sintegersnn$ the set of morphisms $\Glength\to\Glengthalt$ is empty unless $\TlayerX{\Glength}=\TlayerX{\Glengthalt}$, in which case it consists exactly of all tuples  $\Enewmorph=(\EnewmorphX{1},\ldots,\EnewmorphX{\themod})$ where  $\EnewmorphX{\Glayer}$ is a morphism $\Sfromto{\TllX{\themod}{\Glength}{\Glayer}}{\TllX{\themod}{\Glengthalt}{\Glayer}}$ in $(\Galias,\Gpres)$ for any $\Glayer\in\Tcg$. Morphisms are composed in $(\newalias,\newpres)$ by composing their respective components in  $(\Galias,\Gpres)$. For any elements $\GlengthI{1},\GlengthaltI{1},\GlengthI{2},\GlengthaltI{2}$ of $\Sintegersnn$ with $\TlayerX{\GlengthI{1}}=\TlayerX{\GlengthaltI{1}}$ and $\TlayerX{\GlengthI{2}}=\TlayerX{\GlengthaltI{2}}$ and for any morphisms $\Sxfromto{\Enewleftmorph}{\GlengthI{1}}{\GlengthaltI{1}}$ and $\Sxfromto{\Enewrightmorph}{\GlengthI{2}}{\GlengthaltI{2}}$ of $(\newalias,\newpres)$ the monoidal product is defined by  $(\Enewleftmorph\newmonprodX\Enewrightmorph)_{\Glayer}= \EnewleftmorphX{\Glayer}\grmoncatmonprodX\EnewrightmorphX{\TlayerX{\Glayer-\GlengthI{1}}}= \EnewleftmorphX{\Glayer}\grmoncatmonprodX\EnewrightmorphX{\TlayerX{\Glayer-\GlengthaltI{1}}}$ for any $\Glayer\in\Tcg$.
    If $(\Galias,\Gpres)$ has no heteromorphisms, this is exactly how  $\ThlfunctorOC{\themod}{\Scatcat}$ would transform it. The price that needs to be paid for extending $\ThlfunctorOC{\themod}{\Scatcat}$ to arbitrary PROs is that $(\newalias,\newpres)$  never has any morphisms between different congruence classes modulo $\themod$.
    \par
Given how accessible this case is, PROs might be a place where first insights can be won into the effect of the operation $\mathcal{H}(\Gcompspace)\mapsto\mathcal{H}(\Gcompspace^{\{\themod\}})$ on monoid objects that are not $\Sintegersnn$\-/graded. For example, one might seek to understand how  the presentation of a PRO like $\Delta_+$ is transformed. 
}

\subsection{\texorpdfstring{Arbitrary polynomials on $\mathbb{T}$-invariant spaces}{Arbitrary polynomials on T-invariant spaces}}
\label{division:concluding_remarks-nonholomorphic_and_invariant}
While for $\circlegroup$\-/invariant closed nc subspaces $\Gcompspace$ of $S^{\thedim-1}_{\Scomps,+}$ the operation $\Gcompspace\mapsto \Gcompspace^{\{\themod\}}$ is by now well\-/understood on the level of holomorphic polynomials, a description on the level of arbitrary polynomials is  still missing. I claim without proof that  it is  as simple as replacing $\Sintegersnn$ by $\Sintegers$ in the definition of $\ThlfunctorO{\themod}$  (see Sec\-tion~\ref{division:concluding_remarks-nonholomorphic_and_invariant-an_analogous_construction}).  Unrelated to that construction, there is an important special case, though, where immediate progress is possible (Sec\-tion~\ref{division:concluding_remarks-nonholomorphic_and_invariant-ore_extensions}).

\subsubsection{An analogous construction}
\label{division:concluding_remarks-nonholomorphic_and_invariant-an_analogous_construction}
{
  \newcommand{\pathcategory}{\mathbf{P}}
  \newcommand{\anylevel}{p}
  \newcommand{\startlevel}{\anylevel_1}
  \newcommand{\stoplevel}{\anylevel_2}
  \newcommand{\prelevel}{\anylevel_1}
  \newcommand{\midlevel}{\anylevel_2}
  \newcommand{\postlevel}{\anylevel_3}
  \newcommand{\anypath}{f}
  \newcommand{\anypathX}[1]{\anypath(#1)}
  \newcommand{\anypos}{\Gpos}
  \newcommand{\anylength}{\Glength}
  \newcommand{\prelength}{\GlengthI{1}}
  \newcommand{\postlength}{\GlengthI{2}}
  \newcommand{\prepath}{f_1}
  \newcommand{\prepathX}[1]{\prepath(#1)}
  \newcommand{\postpath}{f_2}
  \newcommand{\postpathX}[1]{\postpath(#1)}
 \newcommand{\pathcompositionsymbol}{\raisebox{2pt}{\scalebox{.666}{$\mathnormal{\bullet}$}}}
  \newcommand{\pathcomposition}{\mathnormal{\pathcompositionsymbol}}
  \newcommand{\pathcompositionX}{\mathbin{\pathcompositionsymbol}}
  \newcommand{\transitfunctor}{\mathbf{n}}
  \newcommand{\transitfunctorX}[2]{\mathbf{n}^{#1}_{#2}}
  \newcommand{\transitfunctorXX}[3]{\mathbf{n}^{#1}_{#2}(#3)}
  \newcommand{\anydir}{h}
  \newcommand{\testlevel}{t}
  \newcommand{\testlevelI}[1]{\testlevel_{#1}}  
  \newcommand{\cursedfunctor}{\ThlfunctorOC{\themod}{\context}^{\Sintegers}}
  \newcommand{\goodfunctor}{\ThlfunctorOC{\themod}{\context}^{\Sintegersnn}}    
  As discussed in Sec\-tion~\ref{division:intro-context-as_a_function_of_homogeneous_components}, for any  $\circlegroup$\-/invariant closed nc subspace $\Gcompspace$  of $S^{\thedim-1}_{\Scomps,+}$  the underlying complex algebra of $\mathcal{O}(\Gcompspace)$ is $\Sintegers$\-/graded.
  Just like $\Sintegersnn$, one can regard $\Sintegers$  as a discrete strict monoidal category. Then, \emph{$\Sintegers$\-/graded monoid objects} can be defined in any monoidal category $\context$ as objects of the category $\SmonfunctorcatX{\Sintegers}{\context}$ of lax monoidal functors $\Sfromto{\Sintegers}{\context}$ and monoidal natural transformations between them. Everything said in Sec\-tion~\ref{division:preliminaries-graded_monoid_and_module_objects-graded_monoid_objects} about $\Sintegersnn$\-/graded monoid objects holds true if $\Sintegersnn$ is replaced by $\Sintegers$. In particular, any $\Sintegers$\-/graded monoid object $\Galias=(\Gobj,\Gmult)$ consists of an object $\GobjX{\Glength}$  for any $\Glength\in\Sintegers$ and a morphism $\Sxfromto{\GmultXX{\GlengthI{1}}{\GlengthI{2}}}{\GobjX{\GlengthI{1}}\Smonoidalproduct\GobjX{\GlengthI{2}}}{\GobjX{\GlengthI{1}+\GlengthI{2}}}$  for any pair  $(\GlengthI{1},\GlengthI{2})$ of elements of $\Sintegers$, subject to associativity and unitality conditions.
  \par
  The reader may have noticed that the definition of the numbers $\TllX{\themod}{\Glength}{\Glayer}$ for $\Glayer\in \Tcg$ in No\-ta\-tion~\ref{definition:magic-numbers} permits $\Glength$ to be negative. The same is true of the definition of the twisted shuffle permutation $\Twrperm{\themod}{\Glength}$ in No\-ta\-tion~\ref{definition:twisted_shuffle}. And, Lem\-ma~\ref{result:layer-length-addition-formula} does not require $\GlengthI{1},\GlengthI{2}$ to be non\-/negative either. 
  Thus, replacing $\Sintegersnn$ by $\Sintegers$ everywhere in De\-fi\-ni\-tion~\ref{definition:main_functor-monoid_version} leads to a perfectly well\-/defined operation $\cursedfunctor$ analogous to $\goodfunctor\Seqpd\ThlfunctorOC{\themod}{\context}$. Moreover, one can perform the identical replacement in the proofs of Sec\-tions~\ref{division:the_construction-welldefinedness} and \ref{division:the_construction-functoriality}. In particular, Lem\-ma~\ref{result:main-lemma-helper-permutation-identities}, the combinatorial backbone, already admits negative degrees $\GlengthI{1},\GlengthI{2}$. Thus, $\cursedfunctor$ constitutes an endofunctor of $\SmonfunctorcatX{\Sintegers}{\context}$. 
  \par
  Given that $\ThlfunctorOC{\themod}{\SvectcatX{\Scomps}}^{\Sintegersnn}$ extends the operation $\mathcal{H}(\Gcompspace)\mapsto\mathcal{H}(\Gcompspace^{\{\themod\}})$ for $\circlegroup$\-/invariant $\Gcompspace$, it would only be natural to conjecture that $\ThlfunctorOC{\themod}{\SvectcatX{\Scomps}}^{\Sintegers}$ extended $\mathcal{O}(\Gcompspace)\mapsto\mathcal{O}(\Gcompspace^{\{\themod\}})$ for such $\Gcompspace$. In an upcoming paper, I am going to show that this is indeed true, but for more complicated reasons than in the holomorphic case.

\subsubsection{Localization}
\label{division:concluding_remarks-nonholomorphic_and_invariant-ore_extensions}
{
  \newcommand{\submonoid}{\mathcal{D}}
  \newcommand{\submonoidinclusion}{\mathcal{j}}
  \newcommand{\detmonoid}{D}
  There are $\circlegroup$\-/invariant closed nc subspaces $\Gcompspace$ of $S^{\thedim-1}_{\Scomps,+}$ where understanding $\mathcal{H}(\Gcompspace)$ goes a long way towards comprehending $\mathcal{O}(\Gcompspace)$. Namely, it can happen that the underlying algebra of $\mathcal{O}(\Gcompspace)$ can be written as a Cohn localization of $\mathcal{H}(\Gcompspace)$.
  An example of such an $\Gcompspace$ is (a rescaled version of) the unitary group $U_{m}$ if $m^2=\thedim$. Its underlying algebra is the coordinate algebra of the complex general linear group $GL_{m}$. And, this algebra is precisely the localization of the coordinate algebra of the $m\mathnormal{\times}m$\-/matrix monoid $M_{m}$ by the determinant. The coordinate algebra of $M_m$ is  $\mathcal{H}(U_{m})$ exactly. 
  \par
This raises the question whether for such $\Gcompspace$ the underlying algebra of $\mathcal{O}(\Gcompspace^{\{\themod\}})$ can be written as a Cohn localization of $\mathcal{H}(\Gcompspace^{\{\themod\}})=\ThlfunctorOC{\themod}{\SvectcatX{\Scomps}}(\mathcal{H}(\Gcompspace))$. It will be addressed in a future paper, discussing the $U_m$ example thoroughly.
}
\subsection{Arbitrary polynomials on arbitrary spaces}
\label{division:concluding_remarks-nonholomorphic_and_noninvariant}
{
    \newcommand{\newgen}[1]{z'_{#1}}
  \newcommand{\Gpres}{\mathcal{p}}
  \newcommand{\Gepis}{\mathbf{E}}
  \newcommand{\Gmonos}{\mathbf{M}}
  \newcommand{\Gmonepis}{\mathbf{E}_{\mathrm{m}}}
  \newcommand{\Gmonmonos}{\mathbf{M}_{\mathrm{m}}}
  \newcommand{\newpres}{\Gpres'}
  \newcommand{\newalias}{\Galias'}  
  \newcommand{\wreathincl}{\mathcal{i}'}
  \newcommand{\inputobj}{Z}
  \newcommand{\biobjleft}{\inputobj}
  \newcommand{\bihelpermorph}{f}
  \newcommand{\biobjright}{\overline{Z}}
  \newcommand{\biinputobj}{\biobjleft\sqcup \biobjright}
  \newcommand{\GmultZ}[1]{m^{(#1)}}
  \newcommand{\wreathmult}{m^{\wr}}
  \newcommand{\wreathcoproj}[1]{\gamma^{\wr}_{#1}}
  \newcommand{\biinclleft}{\theta}
  \newcommand{\biinclright}{\overline{\theta}}
  The operation $\mathcal{O}(\Gcompspace)\mapsto \mathcal{O}(\Gcompspace^{\{\themod\}})$ is already difficult to understand even for  $\circlegroup$\-/invariant closed nc subspaces $\Gcompspace$ of $S^{\thedim-1}_{\Scomps,+}$, as explained in Sec\-tion~\ref{division:concluding_remarks-nonholomorphic_and_invariant}. For arbitrary $\Gcompspace$ it is even harder. The same elimination  technique that can be used to investigate the operation on the holomorphic polynomial level (see Sec\-tion~\ref{division:concluding_remarks-holomorphic_and_noninvariant-algorithmic_approach}), can also be employed here. And, if one is interested in generalizations to other categories $\context$ than $\SvectcatX{\thedim}$, one can consider the following variation of the definition from Sec\-tion~\ref{division:concluding_remarks-holomorphic_and_noninvariant-generalizations}. 
\par
Under the same assumptions as in that section, the operation then acts on pairs $(\Galias,\Gpres)$ where  $\Sxfromto{\Gpres}{\freemonoidfunctorCX{\context}{\biinputobj}}{\Galias}$ is a morphism of $\Gmonepis$ for some coproduct $\biinputobj$ in $\context$ of some pair $(\biobjleft,\biobjright)$ of objects of $\context$, with coprojections $\Sxfromto{\biinclleft}{\biobjleft}{\biinputobj}$ and $\Sxfromto{\biinclright}{\biobjright}{\biinputobj}$. And the image $(\newalias,\newpres)$ is obtained by factorizing the morphism $\freemonoidcounitCX{\context}{\Galias^{\Smonoidalproduct \themod}\rtimes\Scyclicgroup{\themod}}\Scomposition \freemonoidfunctorCX{\context}{\bihelpermorph}$,
where $\bihelpermorph$ is the unique morphism $\Sfromto{\biinputobj}{\forgetterCX{\context}{\Galias^{\Smonoidalproduct\themod}\rtimes \Scyclicgroup{\themod}}}$  of $\context$ with
\begin{IEEEeqnarray*}{rCl}
  \bihelpermorph\Scomposition \biinclleft &=&\wreathcoproj{1}\Scomposition (\SidentityO{\Gobj}\Smonoidalproduct \Gunit^{\Smonoidalproduct (\themod-1)})\Scomposition\forgetterCX{\context}{\Gpres}\Scomposition \freemonoidunitCX{\context}{\biinputobj}\Scomposition \biinclleft,\\
  \bihelpermorph\Scomposition \biinclright &=&\wreathcoproj{\TlayerX{-1}}\Scomposition ( \Gunit^{\Smonoidalproduct (\themod-1)}\Smonoidalproduct\SidentityO{\Gobj})\Scomposition\forgetterCX{\context}{\Gpres}\Scomposition \freemonoidunitCX{\context}{\biinputobj}\Scomposition \biinclright.
\end{IEEEeqnarray*}
(By the way, in order to recover the morphisms $\Sfromto{\freemonoidfunctorCX{\context}{\inputobj}}{\Galias}$ and $\Sfromto{\freemonoidfunctorCX{\context}{\inputobj}}{\newalias}$ generalizing $\mathcal{H}(\Gcompspace)$ respectively $\mathcal{H}(\Gcompspace^{\{\themod\}})$, one need only factorize $\Gpres\Scomposition \freemonoidfunctorCX{\context}{\biinclleft}$ respectively $\newpres\Scomposition \freemonoidfunctorCX{\context}{\biinclleft}$.)
}

\subsection{Other liberation functors}
\label{division:concluding_remarks-other_liberation_functors}
Banica and Bichon's construction is evidence that interesting liberation functors can be defined  merely by exploiting the symmetries of the base category $\SvectcatX{\thefield}$. Their particular operation $\Gcompspace\mapsto \Gcompspace^{\{\themod\}}$ is built around an interplay between cyclic permutations $(\Pcycle{\themod}{\Glayer})_{\Glayer\in\SYnumbers{\themod}}$ and perfect shuffles $(\Punshuffle{d}{\themod})_{d\in\Sintegersnn}$.   Thus a natural next question is whether one can also build liberation functors from other permutations. 
\par
{
\newcommand{\pcr}{\sim}
\newcommand{\distset}{D}
  \newcommand{\Grels}{R}
  \newcommand{\temprels}{\Grels^{\wr}}
  \newcommand{\newrels}{\Grels'}
  \newcommand{\Grel}{r}
  \newcommand{\Gunknown}[2]{z_{#1\vert #2}}
  \newcommand{\newgen}[1]{z'_{#1}}
  \newcommand{\Ggens}{Z^{\wr}}
  \newcommand{\grbas}{B^{\wr}}

For simplicity, attention will be confined to the polynomial level. Then, one can generalize Banica and Bichon's construction as follows. Until now, the parameter $\themod$ has always been assumed to be greater than $0$. But it is very much possible and highly desirable to allow $\themod$ to be any element of $\Sintegersnn$, including  $0$. If one defines $\TlayerOX{\Sargph}{0}$ to be the identity on $\Sintegers$, then the mapping $\TlayerOX{\Sargph}{\themod}$  is well\-/defined, regardless of whether $\themod$ is greater than $0$ or not. And, if one lets $\Scyclicgroup{0}\Seqpd \Sintegers$, then $\TlayerOX{\Sargph}{\themod}$ is a group homomorphism $\Sfromto{\Sintegers}{\Scyclicgroup{\themod}}$, irrespective of the value of $\themod$. Besides on $\themod$, the construction also depends on a new, second parameter $\pcr$, which can be any symmetric, antireflexive relation on the set $\Scyclicgroup{\themod}$ invariant under $\TlayerOX{\Sargph}{\themod}$. By \cite[Proposition~4.50]{Mang2022}, any such $\pcr$ is of the form $\{(\GlayerI{1},\GlayerI{2})\in (\Scyclicgroup{\themod})^{\Ssetmonoidalproduct 2}\Ssetbuilder \GlayerI{1}-\GlayerI{2}\in \distset \text{ or }\GlayerI{2}-\GlayerI{1}\in \distset\} $ for some subset $\distset$ of $\{1,\ldots,\lfloor\frac{\themod}{2}\rfloor\}$ if $0<\themod$ and some subset $\distset$ of $\Sintegersp$ if $\themod=0$.
\par
One then considers the crossed graph coproduct $\mathcal{O}(\Gcompspace)^{\ast (\Scyclicgroup{\themod},\sim)}\rtimes\Scyclicgroup{\themod}$. This is the initial $\ast$\-/algebra generated by a $\Scyclicgroup{\themod}$\-/indexed family of copies of $\mathcal{O}(\Gcompspace)$ and by the group algebra $\Scomps[\Scyclicgroup{\themod}]$ such that two distinct copies  of $\mathcal{O}(\Gcompspace)$ commute if their indices are $\pcr$\-/related and such that $\Scyclicgroup{\themod}$ permutes the copies. If $\Gunknown{1}{1},\ldots,\Gunknown{1}{\thedim}$ are the variables generating the copy of $\mathcal{O}(\Gcompspace)$ with label $1$, then it makes sense to talk about the $\ast$\-/subalgebra  of $\mathcal{O}(\Gcompspace)^{\ast (\Scyclicgroup{\themod},\sim)}\rtimes\Scyclicgroup{\themod}$ generated by $\newgen{1},\ldots,\newgen{\thedim}$, where $\newgen{\anyind}\Seqpd \Gunknown{1}{\anyind}\tau$ for any $\anyind$.
\par
It can then be seen that assigning this $\ast$\-/subalgebra to $\mathcal{O}(\Gcompspace)$, as $\Gcompspace$ varies over all closed nc subspaces of $S^{\thedim-1}_{\Scomps,+}$, constitutes an endofunctor of the category of quotient $\ast$\-/algebras of $\mathcal{O}(S^{\thedim-1}_{\Scomps,+})$. The polynomial version of Banica and Bichon's construction corresponds precisely to the case where $0<\themod$ and where $\pcr$ is all of $\SYnumbers{\themod}^{\Ssetmonoidalproduct 2}$.
\par
It was shown in \cite[Chapter~3]{Mang2022} that this generalized operation produces interesting nc spaces if applied to, e.g., the unitary group $U_{m}$ if $m=\thedim^2$. But nothing similar to the main result of the present paper is known at the time of writing.
}

}

}

\printbibliography{}

\end{document}